%% file: elliptics2027-main.tex
\RequirePackage[l2tabu, orthodox]{nag}
\documentclass[a4paper]{memo-l}

\usepackage{todonotes}
\todostyle{alex}{backgroundcolor=white, textcolor=blue, bordercolor=blue, linecolor=blue, caption={AE:}}

\input{preamble/elliptics-packages}
\input{preamble/elliptics-theorem-setup}

\input{preamble/elliptics-definitions}

\input{preamble/elliptics-operators}

\title[Elliptic slices]{Deformation spaces of Kleinian groups generated by two elliptic or parabolic elements}
\author{Alex Elzenaar}
\author{Gaven Martin}
\author{Jeroen Schillewaert}
\address[AE]{School of Mathematics, Monash University, Melbourne, Australia}
\address[GM]{Institute for Advanced Study, Massey University, Auckland, New Zealand}
\address[JS]{Department of Mathematics, The University of Auckland, New Zealand}
\email[AE]{alexander.elzenaar@monash.edu}
\email[GM]{g.j.martin@massey.ac.nz}
\email[JS]{j.schillewaert@auckland.ac.nz}


\date{\today}

\begin{document}
\frontmatter

\begin{abstract}
  Let $ a,b \in \{2,3,\ldots,\infty\} $, not both equal to $2$. We study the set $ \mc{R}^{a,b} \subset \C $ which parametrises the discrete subgroups of
  $ \PSL(2,\C) $ that are free products of two cyclic groups of orders $a$ and $b$, generated by elliptic or parabolic elements, and whose quotient
  surface is a sphere with four cone points or punctures. For $ a=b=\infty $ this is the Riley slice. These are the first deformation spaces of Kleinian groups with
  torsion for which the programme of Keen and Series is carried out.

  For $a,b\geq3$ we identify $\mc R^{a,b}$ with a single quasiconformal deformation
  space, the quotient of the Teichm\"uller space of the four-marked sphere by the
  Dehn twist about the compression curve. Slope and pleating length give coordinates
  on an annulus which extend homeomorphically to the boundary. Explicit polynomials
  determine the rational rays, which are Teichm\"uller quasigeodesics. Irrational
  rays are real-analytic arcs. At the non-real endpoints of rational rays we obtain
  $(2,3)$-cusp estimates and harmonic measure comparable to $\sqrt r$ at scale $r$.
  For all allowed orders the boundary is a Jordan curve and is not a quasicircle.
  When one order is two, the quadratic reduction also transfers the cusp estimates
  to the preimages of the selected non-real cusps of the equal-order slice.
\end{abstract}

\maketitle

\tableofcontents

\mainmatter
\include{sections/00-intro}
\include{sections/01-slices}

\include{sections/02-farey}

\include{sections/03-quasiconformal}
\include{sections/04-peripheral}
\include{sections/05-rational-pleating}
\include{sections/06-irrational-pleating}

\include{sections/07-jordan}

\include{sections/08-cusps}

\include{sections/09-quasigeodesics}
\include{sections/10-conjectures}

\backmatter
\printbibliography
\printindex
\end{document}

%% file: preamble/elliptics-packages.tex
\usepackage{lmodern}
\usepackage{microtype}

\usepackage{amssymb}

\usepackage{booktabs}
\usepackage{mathtools}
\DeclarePairedDelimiter\abs\lvert\rvert
\DeclarePairedDelimiter\norm\lVert\rVert

\usepackage{xcolor}
\usepackage{graphicx}
\usepackage{pinlabel}
\usepackage{tikz}

\usepackage{subcaption}
\usepackage[backend=bibtex, sortcites, backref, isbn=false, maxnames=200]{biblatex}
\AtEveryBibitem{\clearlist{language}}

\usepackage{zref-clever}
\zcsetup{noabbrev,cap}

\usepackage[hidelinks]{hyperref}

\usepackage{bookmark}
\makeindex

%% file: preamble/elliptics-theorem-setup.tex
\numberwithin{figure}{chapter}
\numberwithin{table}{chapter}
\numberwithin{equation}{chapter}
\numberwithin{section}{chapter}

\newcommand{\zctemplate}[3]{
  \AddToHook{env/#1/begin}{\zcsetup{countertype={equation=#1}}}
    \zcRefTypeSetup{#1}{
    Name-sg = #2 ,
    Name-pl = #3 ,
    }
}

\newtheorem{thm}[equation]{Theorem}
\zctemplate{thm}{Theorem}{Theorems}

\newtheorem{mainthm}{Theorem}

\zcRefTypeSetup{mainthm}{
Name-sg = Main Theorem ,
Name-pl = Main Theorems ,
}

\newtheorem{lem}[equation]{Lemma}
\zctemplate{lem}{Lemma}{Lemmata}

\newtheorem{prp}[equation]{Proposition}
\zctemplate{prp}{Proposition}{Propositions}

\newtheorem{cor}[equation]{Corollary}
\zctemplate{cor}{Corollary}{Corollaries}

\newtheorem{conjecture}[equation]{Conjecture}
\zctemplate{conjecture}{Conjecture}{Conjectures}

\zctemplate{claim}{Claim}{Claims}
\newtheorem*{claim*}{Claim}

\theoremstyle{definition}

\newtheorem{defn}[equation]{Definition}
\zctemplate{defn}{Definition}{Definitions}

\newtheorem{hyp}[equation]{Hypothesis}
\zctemplate{hyp}{Hypothesis}{Hypotheses}

\newtheorem{ex}[equation]{Example}
\zctemplate{ex}{Example}{Examples}

\newtheorem{problem}[equation]{Problem}
\zctemplate{problem}{Problem}{Problems}

\zctemplate{qb}{Question}{Questions}

\zctemplate{dictionary}{Dictionary}{Dictionaries}

\theoremstyle{remark}

\newtheorem*{rem}{Remark}
\newtheorem{nrem}[equation]{Remark}
\zctemplate{nrem}{Remark}{Remarks}

\newtheorem*{notation}{Notation}

\newtheorem*{subclaim*}{Subclaim}

%% file: preamble/elliptics-definitions.tex
\newcommand{\union}{\cup}
\newcommand{\inter}{\cap}
\newcommand{\normal}{\vartriangleleft}

\newcommand{\df}[2][]{\ifthenelse{\equal{#1}{}}{\index{#2}}{\index{#1}}\textsl{#2}}

\newcommand{\ms}{\mathcal}
\newcommand{\mc}{\mathcal}
\newcommand{\mb}{\mathbf}
\newcommand{\mf}{\mathfrak}

\newcommand{\orb}{\mathrm{orb}}

\newcommand{\R}{\mathbb{R}}
\newcommand{\C}{\mathbb{C}}
\newcommand{\IH}{\mathbb{H}}
\newcommand{\N}{\mathbb{N}}
\newcommand{\Z}{\mathbb{Z}}
\newcommand{\Q}{\mathbb{Q}}

\newcommand{\ML}{\mathcal{M\mkern-2mu L}}
\newcommand{\PML}{\mathcal{P\mkern-2mu M\mkern-2mu L}}

\renewcommand{\Im}{\operatorname{Im}}
\renewcommand{\Re}{\operatorname{Re}}

\newcommand{\proofpart}[1]{\textsc{Proof of #1.}}
\newcommand{\proofsection}[1]{\textit{#1.}}

%% file: preamble/elliptics-operators.tex
\DeclareMathOperator{\PSL}{PSL}
\DeclareMathOperator{\SL}{SL}
\DeclareMathOperator{\GL}{GL}

\DeclareMathOperator{\id}{id}
\DeclareMathOperator{\inj}{inj}
\DeclareMathOperator{\Isom}{Isom}
\DeclareMathOperator{\Stab}{Stab}

\DeclareMathOperator{\Teich}{Teich}

\DeclareMathOperator{\Rank}{rank}
\DeclareMathOperator{\Mod}{Mod}
\DeclareMathOperator{\QH}{QH}
\DeclareMathOperator{\CC}{CC}

\DeclareMathOperator{\Out}{Out}

\DeclareMathOperator{\Ax}{Ax}
\DeclareMathOperator{\Area}{Area}
\DeclareMathOperator{\IS}{\mathbb{S}}
\DeclareMathOperator{\hconv}{h.\!conv}
\DeclareMathOperator{\Word}{Word}

\DeclareMathOperator{\pl}{pl}
\DeclareMathOperator{\PL}{PL}
\DeclareMathOperator{\trlen}{trlen}
\DeclareMathOperator{\tr}{tr}
\DeclareMathOperator{\adj}{adj}

\DeclareMathOperator{\arccosh}{arccosh}
\DeclareMathOperator{\arcsinh}{arcsinh}
\DeclareMathOperator{\dist}{dist}

%% file: sections/00-intro.tex
\chapter*{Introduction}
A Kleinian group is a discrete nonelementary subgroup of $ \PSL(2,\C) $. If $\Gamma$ is Kleinian then it comes with a natural discontinuous action on $ \IH^3 $ by
isometries so that $ \IH^3/\Gamma $ is a hyperbolic $3$-orbifold. Conversely, if $M$ is a complete orientable hyperbolic $3$-orbifold with non-elementary holonomy then there exists a Kleinian group $\Gamma$
(the holonomy group of $M$) such that $ M $ is isometric to $ \IH^3/\Gamma $. In addition, $ \Gamma $ acts on the Riemann sphere $ \hat{\C} = \mathbb{P}^1 (\C) $ by
fractional linear transformations, and if $ \Omega(\Gamma) \subseteq \hat{\C} $ denotes the maximal region on which this action is discontinuous then
$ \Omega(\Gamma)/\Gamma $ is the (possibly empty or disconnected) conformal boundary orbifold of $\IH^3/\Gamma$.

Kleinian groups are of great interest in hyperbolic geometry and low-dimensional topology due to the programme
introduced by Thurston~\cite{thurstonN,thurston82} to classify $3$-manifolds with finitely generated fundamental
groups. They are also very important examples of complex dynamical systems and in this guise were studied by
Sullivan~\cite{sullivan85,sullivan81} and McMullen~\cite{mcmullen,mcmullen99}. Finally, and most historically (since
this was the motivation for their original introduction by Poincar\'e~\cite{poincare83,poincare}), they are of interest
from the point of view of Riemann surface uniformisation theory~\cite[\S IV.5, \S IV.9]{farkas}. In this paper, we will utilise all of these points of view at one time or
another, and a key theme will be the interplay between them.

\begin{figure}
  \centering
  \includegraphics[width=\textwidth]{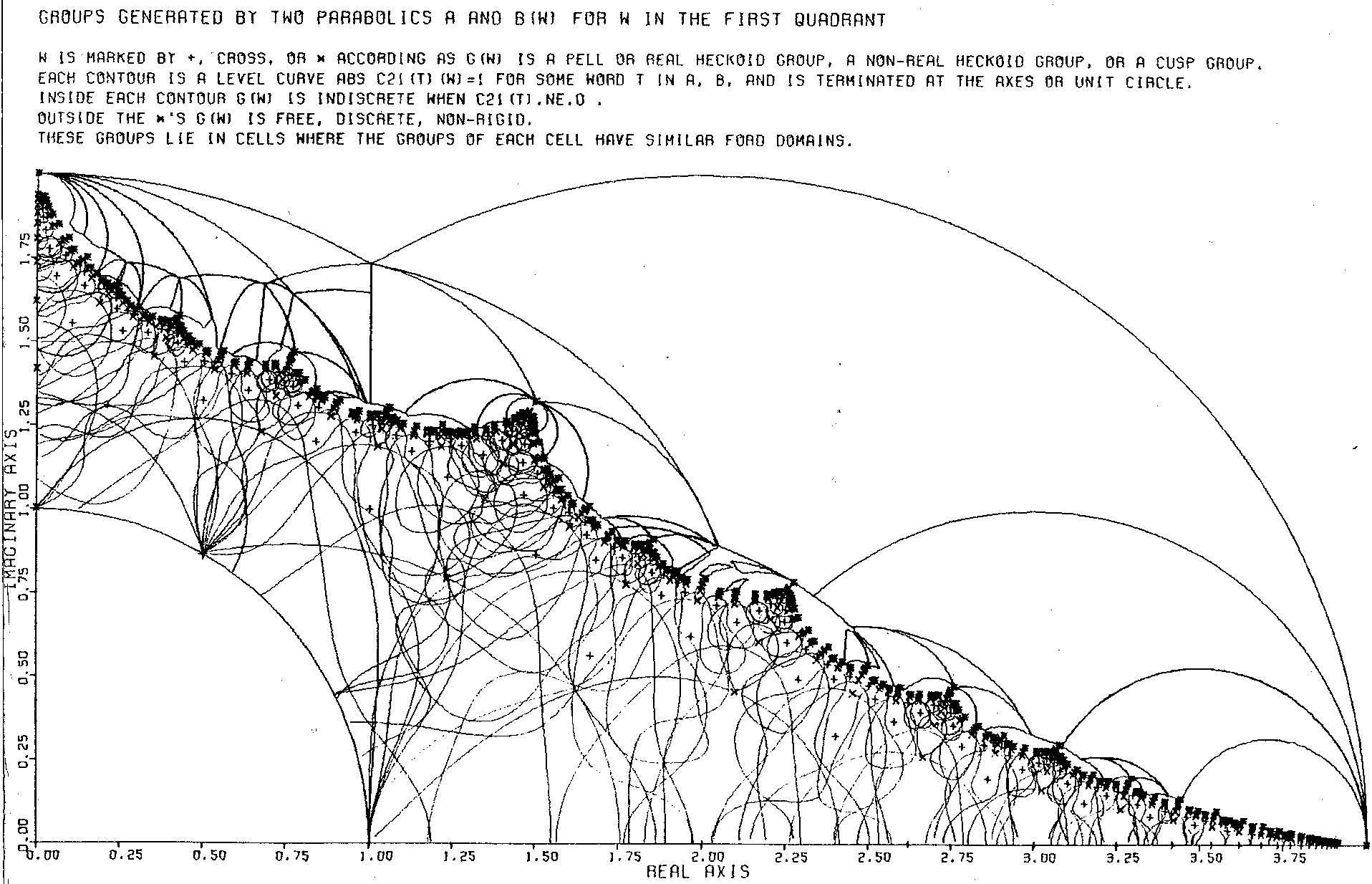}
  \caption{Riley's plot of the parameter space for the groups $ \Gamma_\rho $ in the $(+,+)$ quadrant of $ \C $. The region $ \mc{R} $ is in the upper-right half of the picture, above the jagged diagonal line; the curved lines in $\mc{R}$ show the regions in which he found stable Ford domains. On the other side of the jagged line are seen the various isolated discrete groups. The full picture of $ \rho \in \C $ such that $ \Gamma_\rho$ is discrete is obtained from this one by reflecting across the real and imaginary axes, see \zcref{fig3}.\label{fig:riley}}
\end{figure}

In the 1970s, motivated by the study of $2$-bridge knots and links, Riley considered the groups
\begin{displaymath}
  \Gamma_\rho := \left\langle \begin{pmatrix} 1& 1 \\ 0 & 1 \end{pmatrix}, \begin{pmatrix} 1 & 0 \\ \rho & 1 \end{pmatrix} \right\rangle
\end{displaymath}
for $ \rho \in \C $. He found a large region $ \mc{R} $ called the \df{Riley slice} so that if $ \rho \in \mc{R} $ then $ \Gamma_\rho $ is discrete and free, $ \IH^3/\Gamma_\rho $ is homeomorphic
to the interior of a genus two handlebody, and $ \Omega(\Gamma_\rho)/\Gamma_\rho $ is a sphere with four punctures. He produced the plot shown in \zcref{fig:riley}, which shows
that $ \mc{R} $ is bounded by a fractal set; if $ \rho $ is allowed to cross this region then a `phase change' occurs in the properties of the group $ \Gamma_\rho $,
which becomes generically indiscrete except for isolated points where it is discrete with $ \IH^3/\Gamma_\rho $ related to a $2$-bridge link. These isolated groups
have been the subject of very recent work~\cite{akiyoshi2020classification,aimi2020classification,chesebro}, but our main object of interest is the set $ \mc{R} $ and
its boundary.

The set $ \mc{R} $ is an open subset of $ \C $ which is homeomorphic to an annulus and biholomorphic to a quotient of
the Teichm\"uller space of $ S_{0,4} $~\cite{lyubich88}. In the 1990s, Keen and Series proved that $ \mc{R} $ admits a
natural `pleating ray' coordinate system (see \zcref{fig3}) which is derived from the hyperbolic
geometry of the manifolds $ \IH^3/\Gamma_\rho $. In addition, the fractal set $ \partial \mc{R} $ was shown to be a
Jordan curve by Ohshika and Miyachi~\cite{ohshika10} (in particular, the jagged diagonal set in \zcref{fig:riley} is
actually a curve), showing that the closure $ \overline{\mc{R}} \union \{\infty\} \subset \hat{\C} $ is homeomorphic to
a closed disc.

Motivated by applications previously described in our research announcement~\cite{ems22M}, we extend the work of Riley,
Lyubich and Suvorov, Keen and Series, and Ohshika and Miyachi (as well as many other authors) to the study of the
\df{elliptic slices}: if $ a, b \in \{3,4,\ldots,\infty\} $ then set
\begin{displaymath}
  \Gamma_\rho^{a,b} := \left\langle X= \begin{pmatrix} e^{\pi i/a}& 1 \\ 0 & e^{-\pi i/a} \end{pmatrix}, Y=\begin{pmatrix} e^{\pi i/b} & 0 \\ \rho & e^{-\pi i/b} \end{pmatrix} \right\rangle
\end{displaymath}
and consider the set $ \mc{R}^{a,b} $ of all $\rho \in \C $ such that $ \Gamma_\rho^{a,b} $ is discrete, splits as a free product $ \langle X \rangle * \langle Y \rangle $,
and $ \Omega(\Gamma_\rho^{a,b})/\Gamma_\rho^{a,b} $ is a sphere with four cone points of orders $ a, a, b, b $. (Here and elsewhere, we set $ e^{\pi i/\infty} := 1 $ and interpret
a cone point of order $ \infty $ as a puncture.) The main goal of this paper is to prove generalisations of all of the results for $ \mc{R} $ which we just mentioned for these
more general deformation spaces. This contributes to a growing list of simple deformation spaces for which various combinations of results of this kind are known~\cite{series17,keen93,miyachi03,series10,komori01,komori07}
and is the first family of examples for which torsion is allowed in the groups.
The case that one generator has order $2$ is reduced to these slices in \zcref{sec:quadratic_reduction}: the slice $ \mc{R}^{2,b} $ is
the preimage of $ \mc{R}^{b,b} $ under a quadratic polynomial (\zcref{prp:order-two-reduction}). This gives the Jordan curve theorem
(\zcref{cor:elliptic-jordan}) and the cusp estimates at the non-real cusps (\zcref{cor:order-two-cusp-shape}) for $ \mc{R}^{2,b} $; the
other main results are stated for $ a,b \geq 3 $.

\section*{Main results}
We now list our main results in a concise way; most of them are actually stated and proved in a much more detailed form, which can be found by following the references.

\begin{mainthm}[{\zcref{thm:one-deformation-space}}]
  \textsc{The elliptic slices are quasiconformal deformation spaces.}
  The set $ \mc{R}^{a,b} $ is connected, $ \mc{R}^{a,b} \union \{\infty\} $ is a simply connected domain in $ \hat{\C} $,
  and there is a biholomorphic identification between $\mc{R}^{a,b}$ and $ \Teich(S_{0,4})/\langle T \rangle $, where
  $ T \in \Mod(S_{0,4}) $ is the Dehn twist about the unique essential simple closed curve on $ S_{0,4} $ which bounds a disc in
  $ \IH^3/\Gamma^{a,b}_\rho $ (\zcref{lem:unique-meridian}).
\end{mainthm}

In the next statement $ \Pi $ is the map $ (\theta,\PL) $ of \zcref{prp:coordinate_system} followed by $ (\theta,t) \mapsto e^{t}e^{i\pi\theta} $.
\begin{mainthm}[\zcref{conj:irrational-rays,thm:pleating_ray_structure}]\label{thm:mainthmB}
  \textsc{The elliptic slices admit pleating coordinates.}
  Let $\mc{A}$ be the annulus $\{ z : \abs{z}>1 \} \subset \C $. For each $ \theta \in [0,2\pi) $ let $ \kappa_\theta \subset \mc{A} $ be the coordinate
  ray $ \{ r e^{i\theta} : r \in (1,\infty) \} $. Then there is a homeomorphism $ \Pi : \mc{R}^{a,b} \to \mc{A} $ such that:
  \begin{enumerate}
    \item The preimages $ \mc{P}_\theta = \Pi^{-1} ( \kappa_\theta ) $ are real analytic nonsingular arcs.
    \item If $ \rho \in \mc{P}_\theta $ then the convex core boundary of $ \IH^3/\Gamma^{a,b}_\rho $ is pleated along the
          lamination on $S_{0,4}$ of signed pleating slope $\theta/\pi\in\R/2\Z$,
          in the convention of \zcref{sec:irrational-coordinates}. On the upper
          half of the slice its label in the holomorphic marking is $-\theta/\pi$
          modulo the twist $T$ of Theorem~A (\zcref{prp:slope-conventions}).
  \end{enumerate}
\end{mainthm}

We have some minor results of general interest surrounding the pleating coordinates. Following Parker and
Series~\cite{parkerseries95} we give a formula for the bending angle across the pleating locus in terms of $\rho$,
\zcref{prp:bending-formula} and \zcref{cor:bending-limits}. We also show every rational pleating ray is a quasigeodesic in the Teichm\"uller metric,
with multiplicative constant $32$ for all rays and an additive constant which depends on the slope, \zcref{thm:rational-quasigeodesics}.

\begin{mainthm}[\zcref{cor:elliptic-jordan,pleating-coordinate-extension}]
  \textsc{The boundary is a Jordan curve.} The homeomorphism $\Pi$ of \zcref{thm:mainthmB} extends to a homeomorphism between $ \overline{\mc{R}^{a,b}} $ and $ \overline{\mc{A}} $,
  both closures taken in $ \C $.
\end{mainthm}

The proof uses the Ending Lamination Theorem in the form of \zcref{thm:elt} (see \cite{bowditch-elt}); the places where it
enters are listed at the beginning of \zcref{sec:jordan-proof}.
This theorem is false for general deformation spaces: local connectedness near the boundary often fails in the representation variety~\cite{canary10,bromberg01,andersoncanarymccullough00,bromberg11,ohshika20}.

\begin{mainthm}[\zcref{cor:cusp-shape}]
  \textsc{Rational boundary points are $(2,3)$-cusps.} Let $p/q\in(0,1)$ be reduced and let
  $x=x^{a,b}(p/q)\in\partial\mc{R}^{a,b}$ be the endpoint of the pleating ray of slope $p/q$ in the upper half-plane. There are
  a complex affine coordinate $\zeta=X+iY$ on $\C$ with $\zeta(x)=0$, constants $0<k_-<k_+$ and $\delta'>0$ such that, for
  $0<\abs{\zeta}<\delta'$: every point with $X>0$ and $Y^2<k_-X^3$ lies outside $\overline{\mc{R}^{a,b}}$, and every point with
  $X\leq0$ or $Y^2>k_+X^3$ lies in $\mc{R}^{a,b}$. The same holds at the complex conjugate point $\overline{x}$.
\end{mainthm}

This result is modelled after earlier results by Miyachi~\cite{miyachi03} and Komori and Parkkonen~\cite{komori07}. A minor related result
is the computation of the harmonic measure of the boundary around rational cusps, \zcref{prp:cusp-harmonic-measure}

\section*{Leitfaden}
In \zcref{sec:slices}, we give background on Kleinian groups and in particular Schottky groups (\zcref{sec:schottky}). The Riley slice and generalising elliptic slices are defined
in \zcref{defn:schottky_space}, where we give some computational pictures. Some elementary results on the symmetries of the slices and on global bounds are given in \zcref{sec:symmetries}
and \zcref{sec:bounds}.

The next two chapters are on technical background which is not new but which we include in order to keep the paper self-contained. \zcref{sec:farey-toolkit} is devoted to the connection
between Farey words, the Riley slice, and two-bridge links, and to technical background related to simple closed curves and geodesic laminations on the four-marked sphere.
\zcref{sec:qcdefspace} is devoted to technical background on quasiconformal maps and Teichm\"uller spaces. The main result of this
chapter, \zcref{thm:one-deformation-space}, is that the elliptic slices defined in terms of the properties of the group $ \Gamma^{a,b}_\rho $ are in fact connected and form a single quasiconformal deformation space.

In \zcref{sec:peripheralgps} we define F-peripheral subgroups following Keen and Series and prove in \zcref{lem:pl_ray_is_glued_discs} that the existence of these subgroups in a group can be used to detect
the pleating locus of that group. We also give a formula for the bending angle across the pleating locus in terms of the $\rho $ parameter, \zcref{prp:bending-formula}.
F-peripheral subgroups are the main technical device used in the following chapter, \zcref{sec:rational-pleating}, where we define and study the rational pleating rays in the Keen--Series
coordinate system. This culminates in \zcref{thm:pleating_ray_structure} where these rays are fully described, and in \zcref{cor:cusp-groups} where we describe their landing points on the boundary.
The full Keen--Series coordinate system is developed in \zcref{sec:irrational-pleating}, culminating in \zcref{conj:irrational-rays} and \zcref{prp:coordinate_system}.

In the latter part of the paper we study the shape of the boundaries of elliptic slices as embedded subsets of the complex plane. First in \zcref{sec:jordan-proof} we show that the boundary
is a Jordan curve (\zcref{thm:jordan-boundary}) which has the implications that cusps are dense (\zcref{cor:jordan-consequences}) and that the pleating coordinate homeomorphism between each elliptic
slice with a punctured disc extends to the boundary (\zcref{pleating-coordinate-extension}). In \zcref{sec:pivots} we then study the local geometry of this Jordan curve; highlights
include a proof that the boundary is `cusp shaped' around each rational cusp (completed in \zcref{sec:cusp-shape}) and a computation of the harmonic measure around each
cusp (\zcref{sec:cusp-harmonic-measure}).

Finally in \zcref{sec:pleating-quasigeodesics} we compare the pleating coordinates with the Teichm\"uller metric. In particular, we show that rational rays are quasigeodesics (\zcref{thm:rational-quasigeodesics}).
We discuss in \zcref{sec:qd_irr} the difficulties associated with extending this to the irrational pleating rays.

\section*{Acknowledgments}
The research of all authors was supported in part by the New Zealand Marsden Fund. AE was supported by an Australian Government Research Training Programme stipend during the last three years of the writing process.

Many results appeared in AE's MSc thesis~\cite{elzenaar22}. Following this, some of the work was carried out when that same author was employed by the Max Planck Institute for Mathematics in the
Sciences in Leipzig and he would like to thank Samantha Fairchild and Hisha Nguyen in particular for their input at that time. He would also like to thank Bruno Dular for discussion of Bonahon's
shear-bend coordinates and their relation to Thurston's conjectures on coordinates related to convex core boundaries during a visit to Luxembourg in 2026.

GM would also like to thank Makoto Sakuma for many inspiring conversations that led to some of this work, and the Japanese Society Promotion of Science for funding visits to Hiroshima University. Also thanks to Yasushi Yamashita for allowing us to use (and understand) his wonderful figures which proved motivational. And finally the Humboldt foundation and  Walter Bergweiler at Kiel University for many useful discussions leading to the results on the explicit computation of cusps using our earlier work on Farey polynomials.

We thank Ari Markowitz for helpful discussions about computational methods.

\section*{Generative AI usage}
The first draft of this paper was written before the advent of modern generative AI technology. In the later stages of writing, a generative AI system was used by some of the authors to expand
sketches of arguments and perform editing work, particularly in \zcref{sec:jordan-proof} and \zcref{sec:pivots}. During editing, generative
AI systems were used to produce `referee-style reports' critiquing the drafts but they were not used to directly modify the paper. Following this, the final draft was carefully edited for clarity and correctness
without relying on generative AI tools.

%% file: sections/01-slices.tex
\chapter{Kleinian groups and the deformation spaces}\label{sec:slices}
A \df{Kleinian group} $\Gamma$ is a discrete nonelementary subgroup of $ \PSL(2,\C)$. Here, nonelementary means
$\Gamma$ has no abelian subgroup of finite index. The matrix group $\PSL(2,\C)$ is isomorphic, as a topological group, to
the group $\Isom^+(\mathbb{H}^3)$ of orientation-preserving isometries of hyperbolic $3$-space $\mathbb{H}^3$; here,
\begin{displaymath}
  \IH^3 = \{ (x_1,x_2,x_3) \in \R^3 : x_3 > 0\}
\end{displaymath}
equipped with the Riemannian metric
\begin{displaymath}
  \frac{(dx_1)^2+(dx_2)^2+(dx_3)^2}{x_3^2}.
\end{displaymath}
To see the topological isomorphism $ \PSL(2,\C) \simeq \Isom^+(\IH^3) $, recall first that $ \PSL(2,\C) $ acts on the
Riemann sphere $\hat{\C}=\C\cup\{\infty\}$ by fractional linear transformations,
\begin{displaymath}
  \begin{pmatrix} a & b \\ c & d\end{pmatrix} \cdot z := \frac{az+b}{cz+d}.
\end{displaymath}
These maps are conformal endomorphisms of $ \hat{\C} $, and once we identify $\hat{\C}=\partial \mathbb{H}^3$ they have
unique extensions (the Poincar\'e extension) to isometries of $\mathbb{H}^3$. All this is carefully explained in
Beardon's book~\cite[\S 3.3]{beardon}. We will use these two notions of Kleinian group interchangeably in this paper,
and the two books~\cite{beardon} and~\cite{maskit} as basic references, though of course there are many others.

The elements of a Kleinian group fall into three types. If $f\in \Isom^+(\mathbb{H}^3)$, $f\neq\id $, then we
say $f$ is
\begin{enumerate}
  \item \df[elliptic transformation]{elliptic}: if $\tr^2(f)\in [0,4)$,
  \item \df[parabolic transformation]{parabolic}: if $\tr^2(f)=4$,
  \item \df[loxodromic transformation]{loxodromic}: if $\tr^2(f)\not\in [0,4]$, and sometimes \df[hyperbolic transformation]{hyperbolic} if  $\tr^2(f)>4 $.
\end{enumerate}
Elliptic elements in a discrete group have finite order, and if this order is $q\geq 2$, then
\begin{displaymath}
  \tr^2(f) = 4\cos^2 \frac{p\pi}{q}, \quad \gcd(p,q)=1.
\end{displaymath}
We usually square when dealing with traces as elements of $ \PSL(2,\C) $ are only defined up to sign.

A Kleinian group is \df{Fuchsian} if it is conjugate into a subgroup of $ \PSL(2,\R) $, or equivalently if it acts to
preserve a round disc in $ \hat{\C} $. A third characterisation for two-generated groups comes from a trace condition:

\begin{lem}\label{lem:tech_fuchsian}
  Let $\gamma_1,\gamma_2\in\SL(2,\C)$ and put $G=\langle\gamma_1,\gamma_2\rangle$. Suppose that
  $\tr\gamma_1$, $\tr\gamma_2$ and $\tr\gamma_1\gamma_2$ are real.
  \begin{enumerate}
    \item If $\tr\gamma_1\gamma_2\notin[-2,2]$, then $G$ is conjugate in $\SL(2,\C)$ to a subgroup of $\SL(2,\R)$.
    \item If the image of $G$ in $\PSL(2,\C)$ is discrete and non-elementary, then the image of $G$ in
          $\PSL(2,\C)$ is Fuchsian.
  \end{enumerate}
\end{lem}
\begin{proof}
  (1) The eigenvalues of $\gamma_1\gamma_2$ are real numbers $t$ and $t^{-1}$ with $t\neq t^{-1}$, so after a
  conjugation in $\SL(2,\C)$ we have $\gamma_1\gamma_2=\operatorname{diag}(t,t^{-1})$. Write
  \[
    \gamma_1=\begin{pmatrix} \alpha&\beta\\ \gamma&\delta\end{pmatrix},
    \qquad\text{so that}\qquad
    \gamma_2=\gamma_1^{-1}\operatorname{diag}(t,t^{-1})
            =\begin{pmatrix} \delta t&-\beta t^{-1}\\ -\gamma t&\alpha t^{-1}\end{pmatrix}.
  \]
  The numbers $\alpha+\delta=\tr\gamma_1$ and $t^{-1}\alpha+t\delta=\tr\gamma_2$ are real, and the determinant
  $t-t^{-1}$ of this real linear system in $(\alpha,\delta)$ is non-zero; hence $\alpha$ and $\delta$ are real,
  and so is $\beta\gamma=\alpha\delta-1$. Conjugation by $\operatorname{diag}(\lambda,\lambda^{-1})$ fixes
  $\gamma_1\gamma_2$ and replaces $(\beta,\gamma)$ by $(\lambda^2\beta,\lambda^{-2}\gamma)$. Choose
  $\lambda\in\C\setminus\{0\}$ such that $\lambda^2\beta$ is real if $\beta\neq0$, and such that
  $\lambda^{-2}\gamma$ is real if $\beta=0$. Since $\beta\gamma$ is real, after this conjugation all entries of
  $\gamma_1$ are real, and then all entries of $\gamma_2=\gamma_1^{-1}\gamma_1\gamma_2$ are real.

  (2) By \cite[Lemma~3.5.3]{maclachlan_reid} the trace of every element of $G$ is a polynomial with integer
  coefficients in $\tr\gamma_1$, $\tr\gamma_2$ and $\tr\gamma_1\gamma_2$, and is therefore real. By
  \cite[Theorem~V.G.18]{maskit} a non-elementary discrete group with all traces real is Fuchsian.
\end{proof}

\begin{figure}
  \centering
  \includegraphics[width=.6\textwidth]{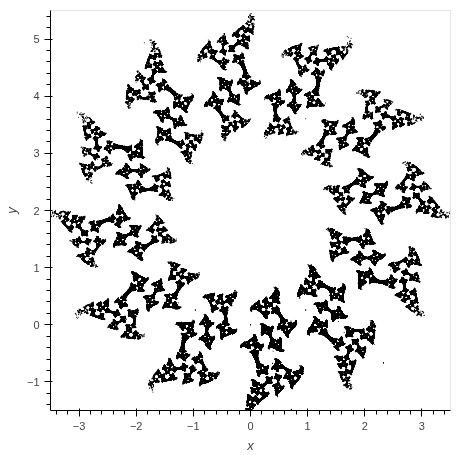}
  \caption{The limit set of a Kleinian group $\Gamma$ generated by one element of order $4$ and one element of order $12$ on the Riemann sphere $\hat{\C}$. The complement  of this Cantor set is the ordinary set $\Omega$ where $\Gamma$ acts properly discontinuously and $\Omega/\Gamma$ is a Riemann surface homeomorphic to the two sphere with $4$ cone points, two of angle $ 2\pi/4 $ and two of angle $ 2\pi/12 $.}\label{fig1}
\end{figure}

If $ \Gamma $ is a Kleinian group, then a point $ x \in \overline{\IH^3} $ is a \df{limit point} for $ \Gamma $ if
there is some $ z \in \overline{\IH^3} $ and a sequence $ (g_j)_{j=1}^\infty $ of distinct elements of $ \Gamma $ with
$ g_j(z) \to x $. As $\Gamma$ is discrete and acts by isometry, it acts properly discontinuously in $\IH^3$ so that all
its limit points lie in $\partial \IH^3=\hat{\C}$. Therefore the \df{limit set}\index{Lambda@$\Lambda(\Gamma)$|see
{limit set (of $\Gamma$)}}
\begin{displaymath}
  \Lambda(\Gamma) = \{ x \in \overline{\IH^3} : x\;\text{is a limit point of}\;\Gamma \}
\end{displaymath}
is a subset of $ \hat{\C} $; for one example see \zcref{fig1}. Here are two alternative characterisations of $\Lambda(\Gamma)$:
\begin{lem}[{\cite[\S\S I.E.3, I.E.4]{maskit}}]
  The limit set of a Kleinian group $\Gamma$ is also:
  \begin{enumerate}
    \item The closure of the set of fixed points of infinite-order elements of $\Gamma$.
    \item The smallest nonempty closed $\Gamma$-invariant subset of $\hat{\C} $. \qed
  \end{enumerate}
\end{lem}
As a consequence, one can prove~\cite[Lemma~2.22]{matsuzaki}:
\begin{lem}\label{lem:normal_limitset}
  If $ G \leq \PSL(2,\C) $ is Kleinian and $ N \trianglelefteq G $ is nontrivial then $ \Lambda(G) = \Lambda(N)$. \qed
\end{lem}

The \df{ordinary set} or \df[domain of discontinuity|see {ordinary set}]{domain of
discontinuity}\index{Omega@$\Omega(\Gamma)$|see {ordinary set (of $\Gamma$)}}
\begin{displaymath}
  \Omega(\Gamma) := \hat{\C} \setminus \Lambda(\Gamma),
\end{displaymath}
is open (possibly empty) and $\Gamma$ acts properly discontinuously on it, so that the quotient
$\Omega(\Gamma)/\Gamma$ is a (possibly disconnected) orbifold Riemann surface, called the \df{quotient surface}
associated to $\Gamma$ and which we denote by $\ms{S}(\Gamma)$.\index{S@$\ms{S}(\Gamma)$|see {quotient surface (of
$\Gamma$)}} The quotient $ \ms{M}(\Gamma) = \mathbb{H}^3/\Gamma $ is a \df{hyperbolic orbifold}, called the
\df{quotient orbifold} associated to $\Gamma$.\index{M@$\ms{M}(\Gamma)$|see {quotient orbifold (of $\Gamma$)}}

The two quotients are related as follows: $(\mathbb{H}^3\cup\Omega(\Gamma))/\Gamma$ is an orbifold with boundary, and
$\ms{S}(\Gamma)$ is naturally identified, as a conformal orbifold, with its boundary, the conformal boundary at
infinity $\partial\ms{M}(\Gamma)$ of $\ms{M}(\Gamma)$.

The \df{convex core} of $\Gamma$ is\index{C@$\mc{C}(\Gamma)$|see {convex core (of $\Gamma$)}}
\begin{displaymath}
  \ms{C}(\Gamma) = \hconv(\Lambda(\Gamma))/\Gamma \subset \ms{M}(\Gamma),
\end{displaymath}
where $\hconv(\Lambda(\Gamma))\subset\IH^3$ denotes the hyperbolic convex hull of the limit set, that is, the smallest
closed convex subset of $\IH^3$ whose closure in $\IH^3\cup\partial\IH^3$ contains $\Lambda(\Gamma)$. If $ M = \IH^3/\Gamma $ then
we also write $ \CC(M) $ for $ \ms{C}(\Gamma) $.

The orbifold $\ms M(\Gamma)$ retracts onto its convex core; in the Fuchsian case the core can be two-dimensional.
We recall the following useful fact. The equivalence of the first two statements is due to Beardon and
Maskit~\cite{BM74} (c.f.\ \cite[\S VI.E.2]{maskit}); the equivalence with the third statement is due to
Thurston, and a proof is given by Bowditch~\cite[Sections~4 and~5, in particular Propositions~4.14 and~5.7]{bowditch93}.
 \begin{lem}\label{fact:geom_finite}
  If $G$ is a Kleinian group, then the following statements are equivalent:
  \begin{itemize}
    \item There exists a finite-sided convex fundamental polyhedron for $G$ in $ \IH^3 $.
    \item Every convex fundamental polyhedron for $G$ in $ \IH^3$ is finite-sided.
     \item For all $\varepsilon>0$, the $\varepsilon$-neighbourhood of the convex core $ \mc{C}(G) $ in
          $ \IH^3/G $ has finite volume.  \qed
  \end{itemize}
\end{lem}
If $G$ satisfies the properties of \zcref{fact:geom_finite} then it is called \df{geometrically finite}.

The boundary $ \partial \mc{C}(G) $ is a so-called `pleated surface':
\begin{defn}
  Let $M$ be a complete hyperbolic $3$-manifold and let $S$ be a complete hyperbolic surface. A
  \df{pleated surface} in $M$ is a map $ f : S \to M $ such that:
  \begin{enumerate}
    \item the map $f$ sends every rectifiable path in $S$ to a rectifiable path in $M$ of the same length;
    \item there is a geodesic lamination $\lambda$ on $S$ (as defined in \zcref{defn:lamination}) such that $f$
          maps every leaf of $\lambda$ onto a geodesic of $M$, and such that the restriction of $f$ to every
          component of $S\setminus\lambda$ is totally geodesic.
  \end{enumerate}
    The \df{pleating locus} of $f$ is the set of points of $S$ which have no open neighbourhood $U$ such that
  the restriction of $f$ to $U$ is totally geodesic. The pleating locus of $f$ is a geodesic lamination on $S$
  for which (2) holds, and the pleating locus of $f$ is contained in every geodesic lamination on $S$ for
  which (2) holds~\cite[Section~5.1]{canary87}.
\end{defn}
For more on pleated surfaces, see Thurston~\cite[Chapter 8]{thurstonN} (\textsc{n.b.},\ Thurston
refers to `pleated surfaces' as `uncrumpled surfaces') and Canary, Epstein, and Green~\cite{canary87}.

Let $G$ be a torsion-free Kleinian group such that $\Lambda(G)$ is not contained in a round circle. For every
component $\Sigma$ of $ \partial \mc{C}(G) $, the path metric induced on $\Sigma$ from $\IH^3/G$ is a complete
hyperbolic metric, and the inclusion of $\Sigma$ into $\IH^3/G$ is a pleated surface~\cite{epsteinCH}. Since
$\mc{C}(G)$ is locally convex, the exterior dihedral angles along the pleating locus $\lambda$ of $\Sigma$ define
a transverse measure on $\lambda$ (as defined in \zcref{defn:transverse_measure}), called the
\df{bending measure} of $\Sigma$~\cite{epsteinCH}. If $G$ has torsion, then the same statements hold for
$\IH^3/G_0$, where $G_0$ is a torsion-free normal subgroup of finite index in $G$, and the pleating locus and the
bending measure are invariant under $G/G_0$; for the groups $\Gamma^{a,b}_\rho$ we take $G_0$ to be the image
of the subgroup $N$ of \zcref{lem:jordan-cover}.

Let $X$ be a topological space. Suppose that $ K_1 \subseteq K_2 \subseteq \cdots $ is a sequence of compact subsets
such that $ \bigcup_i K_i^\circ = X $. Then an \df{end} of $ X $ is a sequence $ U_1 \supseteq U_2 \supseteq \cdots $
of open sets such that $ U_i$ is a connected component of $ X \setminus K_i $ for each $ i$. We write $ \mc{E}(X) $ for
the set of ends. A \df{neighbourhood} of an end $ (U_i) $ is an open set $ V $ such that $ V \supseteq U_i $ for some $ i $.

Let $M=\IH^3/\Gamma$ be a complete hyperbolic $3$-manifold with $\Gamma$
Kleinian and finitely generated. For sufficiently small $\varepsilon$ below
the Margulis constant, remove the open cusp components of the
$\varepsilon$-thin part, retaining the tubes, to obtain $M^0$.
We consider the relative ends $e\in\mc E(M^0)$ as in \cite[\S1.5]{bowditch-elt}.
An end is \df{geometrically finite} if some neighbourhood in $M^0$ meets no
closed geodesic of $M$. Otherwise it is \df{degenerate} or
\df{geometrically infinite}. For examples see~\cite[\S IX.G]{maskit}.

A hyperbolic $3$-manifold $M$ is \df{geometrically tame} if each geometrically
infinite end $E$ is \df{simply degenerate}. Such an end has a product
neighbourhood $S\times[0,\infty)$ in $M^0$ with $S$ compact and admits
a sequence of pleated surfaces in $M$ in the end marking of
$\operatorname{int} S$ exiting $E$.
An arbitrary $3$-manifold is called \df{topologically tame} if it is homeomorphic to the interior of a compact manifold.

Clearly `geometrically tame' implies `topologically tame', and in 1993 Canary~\cite{canary93} proved that the converse
is also true (i.e.\ all geometrically infinite ends of a tame hyperbolic $3$-manifold with finitely generated fundamental
group are `simply degenerate'). Thus we refer to \df{tame} manifolds without any further qualifier. In the early 2000s,
Agol~\cite{agol} and Calegari and Gabai~\cite{calegarigabai} proved the \df{tameness theorem}:
\begin{thm}\label{thm:tameness}
  If $ M $ is a complete hyperbolic 3-manifold with finitely generated holonomy group then $M$ is tame: it is homeomorphic
  to the interior of a compact $3$-manifold, and every end is either geometrically finite or simply degenerate. \qed
\end{thm}

Here is a useful consequence:
\begin{lem}\label{lem:no-parabolic-slice}
  A complete orientable hyperbolic $3$-manifold $ \IH^3/G $, where $G$ is a finitely generated Kleinian group that is free
  of rank $r\geq2$, is homeomorphic to the interior of a handlebody of genus $r$. If $G$ has no parabolics
  and has nonempty ordinary set, the manifold is convex cocompact.
\end{lem}
\begin{proof}
  In the case that $G$ has no parabolics and $ \Omega(G)\neq \emptyset $ then
  it is a theorem of Maskit~\cite[Corollary~X.H.6]{maskit} (originally from~\cite{maskit67})
  that $G$ is Schottky, so $\IH^3/G $ is convex cocompact.

  In general, apply \zcref{thm:tameness} to obtain
  a compact core for $ \IH^3/G$. The loop theorem and
  successive boundary compressions show that an irreducible compact
  $3$-manifold with nonempty boundary and free fundamental group is a
  handlebody~\cite{hempel}.
\end{proof}

\section{Deformation spaces}
The paper is devoted to the study of the quasiconformal deformation spaces of certain Kleinian groups and we now give a
rough overview of this before discussing some motivational problems. We will give some more technical detail in
\zcref{sec:qcdefspace}, and the reader may also refer to Matsuzaki and Taniguchi~\cite[Chapter 5]{matsuzaki}. As above,
fix a Kleinian group $ \Gamma $ and suppose that $ \Omega(\Gamma) \neq \emptyset $. Then there are two natural quotient
spaces associated to $ \Gamma $, namely a conformal orbifold surface $ \Omega(\Gamma)/\Gamma $ and a hyperbolic
$3$-orbifold $ \IH^3/\Gamma $, and we would like to understand how the deformations of $ \Gamma $ inside $ \PSL(2,\C) $
correspond to the deformations of these two quotient structures.

Suppose that $ \Gamma $ is allowed to deform continuously, for instance by perturbing the matrix entries of the
generators of $ \Gamma $ while maintaining the relations. There are a couple of immediate problems. Firstly, such
deformations are not necessarily discrete---in fact, as we will see, the region in which the deformations are discrete
has a highly fractal shape inside the character variety of $ \Gamma $ for even very simple groups. Secondly, it might
be that all small discrete deformations are actually conjugate to $ \Gamma $. This is the setting of the famous
Mostow--Prasad rigidity theorem, which says that an isomorphism between
finite-covolume Kleinian groups is induced by an isometry of
$\IH^3$~\cite[Theorem~3.32]{matsuzaki}.

Because of these difficulties, we restrict ourselves to the deformations of $ \Gamma $ induced by a quasiconformal map.
The actual definition of quasiconformal requires some technical gymnastics due to problems of differentiability and may
be found in \zcref{defn:quasiconformal} below; roughly speaking, a quasiconformal homeomorphism is one which is
`sufficiently differentiable almost everywhere' and whose differential sends circles in the tangent space to ellipses
of uniformly bounded eccentricity.

One motivation for quasiconformal maps comes from Teichm\"uller theory. Let $S$ be a closed Riemann surface. A
\df{marked Riemann surface} modelled on $S$ is a pair $(R,g)$, where $R$ is a Riemann surface and $g:S\to R$ is a
quasiconformal homeomorphism. Two such pairs $(R_1,g_1)$ and $(R_2,g_2)$ are equivalent if there is a conformal
homeomorphism $h:R_1\to R_2$ such that $h\circ g_1$ is isotopic to $g_2$. The set of equivalence classes is the
Teichm\"uller space $\Teich(S)$, which parametrises the conformal structures on $S$ up to isotopy. If $\Gamma$ is a
Kleinian group with $\Omega(\Gamma)\neq\emptyset$, then $\Omega(\Gamma)/\Gamma$ is a (possibly disconnected) Riemann
surface with a discrete set of marked points. This motivated Ahlfors and Bers~\cite{bers60,bers70}, and
Kra~\cite{kra72,kra74}, to define the \df{quasiconformal deformation space} of $\Gamma$ to be the set of all
homomorphisms $\psi:\Gamma\to\PSL(2,\C)$, up to conjugacy in $\PSL(2,\C)$, for which there exists a quasiconformal
homeomorphism $f:\hat{\C}\to\hat{\C}$ such that
\begin{displaymath}
  \psi(\gamma)=f\gamma f^{-1}\quad\text{for all}\;\gamma\in\Gamma.
\end{displaymath}
Every such homomorphism $\psi$ is faithful and has discrete image. If $\Gamma$ is finitely generated, then the
quasiconformal deformation space of $\Gamma$ is a quotient of the Teichm\"uller space of $\Omega(\Gamma)/\Gamma$,
where the quotient is controlled by the compression discs in the topological manifold underlying $\IH^3/\Gamma$
(\zcref{prp:twist-kernel}).

We will also be concerned with behaviour of the groups as we deform them towards the boundary of this deformation
space. In the limit, since fixed points of elements might collide or components of $ \Omega(\Gamma) $ might collapse,
we do not obtain quasiconformal conjugates, but a result of J{\o}rgensen, \zcref{jorg}, says that the limiting groups
are still discrete.

\section{Schottky groups}\label{sec:schottky}
A \df{Schottky group} of rank $k\geq 2$ is a group $\Gamma = \langle g_1, \ldots, g_k \rangle $ such that there exist $ 2k $
pairwise disjoint simple closed curves $ c_1, \ldots, c_k $, $ c'_1, \ldots, c'_k $, bounding a common exterior $ U $,
with $ g_j(c_j) = c'_j $ for all $ j $ and with $ g_j(U) \inter U = \emptyset $ for all $ j $. The set of
generators is part of the data associated to the Schottky group. It follows by the Maskit combination theorems that the
group $ \Gamma $ is purely loxodromic and is freely generated by the given generators. The set $ U $ is a fundamental
domain for the group, $ \Omega(\Gamma)/\Gamma $ is a compact genus $k$ surface, and the limit set $ \Lambda(\Gamma) $
is a Cantor set. Schottky groups and their deformations were extensively studied by Maskit \cite{maskit67}.

Koebe’s retrosection theorem states that \emph{every} closed Riemann surface can be obtained this way with a suitable
choice of Schottky group~\cite{Koebe1910}. This means that every possible conformal structure on a surface of genus $k$
can be realised by this construction. A modern proof of this fact can be found in Bers~\cite{Bers1975}.

Suppose that the loops $ c_j $ and $ c_j' $ are round circles; in this case we say that $ \Gamma $ is a \df[classical
Schottky group]{classical} Schottky group. Now one can easily construct continuous families of deformations of the
Schottky group $\Gamma$ by moving these circles around without allowing them to intersect, and by varying the pairing
M\"obius transformations that pair the circles. However, these elementary deformations do not exhaust the
quasiconformal space of deformations of the Schottky group, and one really does need to allow the $c_j$ to be more
complicated curves in order to exhaust the deformation space---the point is that there exist Schottky groups whose
generating sets cannot pair disjoint circles. An example was first claimed by Zarrow~\cite{zarrow75}, Sato showed that
this example was in fact classical~\cite{sato88}, and a correct example of a non-classical group was given by
Yamamoto~\cite{yamamoto91}.

For Schottky groups there are no relator equations to preserve, but discreteness remains a genuine constraint when
trying to deform. The following result, J{\o}rgensen's algebraic convergence theorem~\cite{jorgensen76}, shows that
algebraic limits of Schottky groups remain discrete.

\begin{thm}\label{jorg}\index{J\o{}rgensen's algebraic convergence theorem}
  Let $G$ be a finitely generated group. For every $n\in\N$ let $r_n:G\to\PSL(2,\C)$ be a faithful
  representation such that $r_n(G)$ is discrete and non-elementary. If the sequence $(r_n)_{n\in\N}$ converges
  algebraically to a representation $r:G\to\PSL(2,\C)$, then $r$ is faithful and $r(G)$ is discrete and
  non-elementary~\cite{jorgensen76,jorgensenklein82}.
\end{thm}

There is also a convenient inequality to prove that certain groups are indiscrete.
\begin{lem}[J\o rgensen's inequality~\cite{jorgensen76}]\label{lem:jinq}\index{J\o{}rgensen's inequality}
  Let $\langle f,g\rangle$ be a discrete nonelementary subgroup of $\PSL(2,\C)$.  Then
  \begin{displaymath}
    \abs{\tr^2(f)-4}+\abs{\tr([f,g])-2}\geq 1
  \end{displaymath}
  where $ [f,g] = fgf^{-1}g^{-1} $ is the commutator.
\end{lem}

An argument involving Maskit's first combination theorem~\cite[Chapter~VII]{maskit} shows that the pairing
elements may also be taken to be parabolic or elliptic of finite order. In this case the curves $c_j$ and $c_j'$
meet exactly in the fixed points of the pairing element $g_j$ (one point if $g_j$ is parabolic, two points if $g_j$
is elliptic), and $c_j\cup c_j'$ bounds a fundamental domain $F_j$ for the action of the cyclic group
$\langle g_j\rangle$ on $\hat{\C}$. If the complements $\hat{\C}\setminus F_j$ are pairwise disjoint, then
$\Gamma=\langle g_1,\ldots,g_k\rangle$ is discrete, the set $U=\bigcap_{j=1}^kF_j$ is a fundamental domain for
$\Gamma$, and $\Gamma$ is the free product of the cyclic groups generated by the pairing elements:
\begin{displaymath}
  \Gamma=\langle g_1\rangle*\cdots*\langle g_k\rangle .
\end{displaymath}
In particular $\Gamma$ is a free group if and only if no pairing element is elliptic. If all generators are
elliptic, then $\ms{S}(\Gamma)$ is a sphere with $2k$ cone points. More generally (if one allows some generators
to remain loxodromic or become parabolic) one obtains a closed surface with cone points and punctures (arising
from fixed points of parabolics).

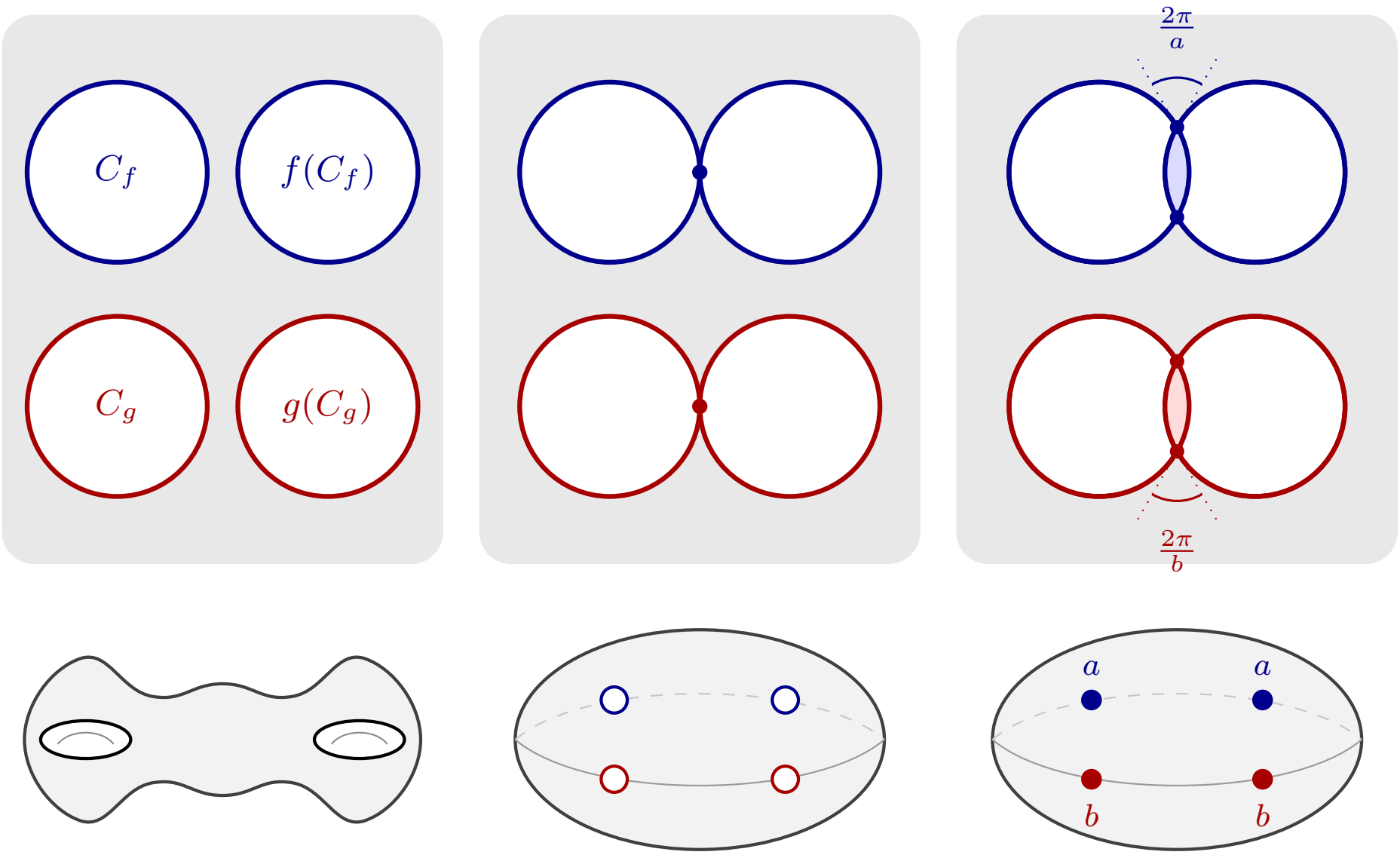
\begin{figure}
  \centering
  \begin{tikzpicture}[
      scale=0.79, line join=round, >=latex,
      Xc/.style={very thick, draw=blue!55!black, fill=white},
      Yc/.style={very thick, draw=red!65!black,  fill=white},
      Xk/.style={blue!55!black},
      Yk/.style={red!65!black},
      srf/.style={thick, draw=black!75, fill=black!5},
      lbl/.style={font=\small, align=center},
      ang/.style={font=\footnotesize}
    ]

    \begin{scope}
      \fill[black!9, rounded corners=8pt] (-2.45,-3.05) rectangle (2.45,3.05);
      \draw[Xc] (-1.17, 1.30) circle (1);
      \draw[Xc] ( 1.17, 1.30) circle (1);
      \draw[Yc] (-1.17,-1.30) circle (1);
      \draw[Yc] ( 1.17,-1.30) circle (1);
      \node[Xk, font=\small] at (-1.17, 1.30) {$C_f$};
      \node[Xk, font=\small] at ( 1.17, 1.30) {$f(C_f)$};
      \node[Yk, font=\small] at (-1.17,-1.30) {$C_g$};
      \node[Yk, font=\small] at ( 1.17,-1.30) {$g(C_g)$};
      \begin{scope}[shift={(0,-5.00)}]      
        \draw[srf] plot[smooth cycle, tension=0.8] coordinates {
            (-2.20,0) (-1.58,0.90) (-0.78,0.48) (0,0.62) (0.78,0.48) (1.58,0.90)
            (2.20,0) (1.58,-0.90) (0.78,-0.48) (0,-0.62) (-0.78,-0.48) (-1.58,-0.90)};
        \draw[thick, fill=white] (-1.52,0) ellipse (0.50 and 0.21);
        \draw[thick, fill=white] ( 1.52,0) ellipse (0.50 and 0.21);
        \draw[thin, black!45] (-1.83,-0.05) .. controls (-1.70,0.12) and (-1.34,0.12) .. (-1.21,-0.05);
        \draw[thin, black!45] ( 1.83,-0.05) .. controls ( 1.70,0.12) and ( 1.34,0.12) .. ( 1.21,-0.05);
      \end{scope}
      \node[lbl, anchor=north] at (0,-6.50)
      {\textbf{(a)} $f,g$ loxodromic\\ $\ms{S}(\Gamma)$: genus $2$};
    \end{scope}

    \begin{scope}[shift={(5.30,0)}]
      \fill[black!9, rounded corners=8pt] (-2.45,-3.05) rectangle (2.45,3.05);
      \draw[Xc] (-1.00, 1.30) circle (1);
      \draw[Xc] ( 1.00, 1.30) circle (1);
      \draw[Yc] (-1.00,-1.30) circle (1);
      \draw[Yc] ( 1.00,-1.30) circle (1);
      \fill[Xk] (0, 1.30) circle (0.085);
      \fill[Yk] (0,-1.30) circle (0.085);
      \begin{scope}[shift={(0,-5.00)}]      
        \draw[srf] (0,0) ellipse (2.05 and 1.22);
        \draw[thin, black!40] (-2.05,0) .. controls (-1.25,-0.68) and (1.25,-0.68) .. (2.05,0);
        \draw[thin, black!22, dashed] (-2.05,0) .. controls (-1.25,0.68) and (1.25,0.68) .. (2.05,0);
        \foreach \x in {-0.95,0.95} {
            \draw[Xk, thick, fill=white] (\x, 0.44) circle (0.145);
            \draw[Yk, thick, fill=white] (\x,-0.44) circle (0.145);
          }
      \end{scope}
      \node[lbl, anchor=north] at (0,-6.50)
      {\textbf{(b)} $f,g$ parabolic\\ $\ms{S}(\Gamma)=S_{0,4}$};
    \end{scope}

    \begin{scope}[shift={(10.60,0)}]
      \fill[black!9, rounded corners=8pt] (-2.45,-3.05) rectangle (2.45,3.05);
      \draw[Xc] (-0.8660, 1.30) circle (1);
      \draw[Xc] ( 0.8660, 1.30) circle (1);
      \draw[Yc] (-0.8660,-1.30) circle (1);
      \draw[Yc] ( 0.8660,-1.30) circle (1);
      \begin{scope}                          
        \clip (-0.8660, 1.30) circle (1);
        \fill[blue!14] ( 0.8660, 1.30) circle (1);
      \end{scope}
      \begin{scope}
        \clip (-0.8660,-1.30) circle (1);
        \fill[red!14]  ( 0.8660,-1.30) circle (1);
      \end{scope}
      \draw[Xc, fill=none] (-0.8660, 1.30) circle (1);
      \draw[Xc, fill=none] ( 0.8660, 1.30) circle (1);
      \draw[Yc, fill=none] (-0.8660,-1.30) circle (1);
      \draw[Yc, fill=none] ( 0.8660,-1.30) circle (1);
      \fill[Xk] (0, 1.80) circle (0.08);
      \fill[Xk] (0, 0.80) circle (0.08);
      \fill[Yk] (0,-1.80) circle (0.08);
      \fill[Yk] (0,-0.80) circle (0.08);
      \draw[thin, dotted, Xk] (0, 1.80) --++(60:0.95);
      \draw[thin, dotted, Xk] (0, 1.80) --++(120:0.95);
      \draw[semithick, Xk] ([shift={(0, 1.80)}]60:0.55) arc[start angle=60, end angle=120, radius=0.55];
      \node[ang, Xk, anchor=south] at (0, 2.52) {$\tfrac{2\pi}{a}$};
      \draw[thin, dotted, Yk] (0,-1.80) --++(240:0.95);
      \draw[thin, dotted, Yk] (0,-1.80) --++(300:0.95);
      \draw[semithick, Yk] ([shift={(0,-1.80)}]240:0.55) arc[start angle=240, end angle=300, radius=0.55];
      \node[ang, Yk, anchor=north] at (0,-2.52) {$\tfrac{2\pi}{b}$};
      \begin{scope}[shift={(0,-5.00)}]      
        \draw[srf] (0,0) ellipse (2.05 and 1.22);
        \draw[thin, black!40] (-2.05,0) .. controls (-1.25,-0.68) and (1.25,-0.68) .. (2.05,0);
        \draw[thin, black!22, dashed] (-2.05,0) .. controls (-1.25,0.68) and (1.25,0.68) .. (2.05,0);
        \foreach \x in {-0.95,0.95} {
            \fill[Xk] (\x, 0.44) circle (0.115);
            \fill[Yk] (\x,-0.44) circle (0.115);
            \node[ang, Xk, anchor=south] at (\x, 0.56) {$a$};
            \node[ang, Yk, anchor=north] at (\x,-0.56) {$b$};
          }
      \end{scope}
      \node[lbl, anchor=north] at (0,-6.50)
      {\textbf{(c)} $f,g$ elliptic, orders $a,b$\\ $\ms{S}(\Gamma)$: four cone points};
    \end{scope}

  \end{tikzpicture}
  \caption{The three configurations for a rank two Schottky group $\Gamma=\langle f,g\rangle$ acting on $\hat{\C}$ (upper row), together with the quotient
  Riemann surface $\ms{S}(\Gamma)=\Omega(\Gamma)/\Gamma$ (lower row).  In each case $f$ pairs the first two circles and $g$ the other two, the two pairs are
  disjoint from one another, and the shaded exterior of the four discs is a fundamental domain.  In \textbf{(a)} the circles of a pair are disjoint and the
  generators are loxodromic;  their fixed points lie in the limit set and $\ms{S}(\Gamma)$ is a closed surface of genus two.  In \textbf{(b)} the circles of
  a pair are tangent at the fixed point of the parabolic generator pairing them. The fundamental domain has two ends at each point of tangency, giving two
  punctures each, and $\ms{S}(\Gamma)$ is the four times punctured sphere $S_{0,4}$. In \textbf{(c)} the circles of a pair cross at the two fixed points of
  the generator pairing them, at the angle $2\pi/a$, respectively $2\pi/b$.  The generators are now elliptic of orders $a$ and $b$, and $\ms{S}(\Gamma)$ is
  a sphere with four cone points, two of order $a$ and two of order $b$. As the angles shrink to $0$ the picture degenerates to that of (b).}\label{fig2}
\end{figure}

We will use the term `Schottky group' loosely to include cases where some of the finitely many generators are elliptic.
Maskit's combination theorem shows that every nontrivial torsion element is conjugate to a power of an elliptic generator. The limit set
continues to be a Cantor subset of $\hat{\C}$.

\section{The Riley slice of Schottky space and the elliptic slices}\label{defn:schottky_space}
Beyond doubly connected domains (annuli), whose conformal equivalence classes are determined by a single real parameter
(the modulus) and whose fundamental group is $\Z$, the simplest hyperbolic surfaces admitting a one-complex-dimensional
moduli space are the four-punctured sphere $S_{0,4}$ and the closely related once-punctured torus. The three times
punctured sphere $S_{0,3}\approx \C\setminus \{0,1\}$ is \emph{rigid}, that is it admits a unique complex
structure~\cite[\S IX.C]{maskit}

To investigate the moduli space of $S_{0,4}$ we consider a pair of parabolic transformations of $\hat{\C}$ with
disjoint fixed point sets and normalise via conjugacy so that one fixes $\infty$ and maps $0\mapsto 1$, and the other
fixes $0$.

Therefore we set $\Gamma_\rho=\langle X,Y_\rho \rangle$ with
\begin{displaymath}
  X = \begin{pmatrix} 1& 1 \\ 0 & 1 \end{pmatrix},\quad Y_\rho = \begin{pmatrix} 1 & 0 \\ \rho & 1 \end{pmatrix}.
\end{displaymath}
The M\"obius transformations represented by $X$ and $Y_\rho$ are parabolic. The linear fractional transformation $\phi_\rho:z\mapsto \frac{z}{\rho z+1}$ induced by $Y_\rho$ pairs the two circles
\begin{displaymath}
  c_\rho = \{z:\abs{\rho z +1}=1\}\; \text{and}\; C_\rho = \{z:\abs{\rho z -1}=1\}
\end{displaymath}
which are tangent at $0$.  These particular circles are called \df{isometric circles} for $ Y_\rho $ as  $\abs{\phi_\rho'}=1$ on $c_\rho$ and $\abs{(\phi_\rho^{-1})'}=1$ on $C_\rho$.

Notice that $X$ acts as $z\mapsto z+1$ on $\hat{\C}$,  so any strip of ``horizontal width'' $1$ is a fundamental domain for the cyclic group $\langle X\rangle$,  while the
complement (in $\hat{\C}$) of the two disks bounded by $c$ and $C$ is a fundamental domain for $\langle Y_\rho \rangle$ acting on $\hat{\C}\setminus\{0\}$. By the
Klein combination theorem~\cite[Theorem VII.A.13]{maskit} this implies that $\Gamma_\rho$ is discrete and isomorphic to the free group of rank
two as soon as $c$ and $C$ lie in such a strip.  In particular this is easily seen to be the case if $\abs{\rho}\geq 4$,  and if $\abs{\rho}>4$ we see the pairs of tangent circles are
disjoint and
\begin{equation}\label{rsdef}
  \Omega(\Gamma_\rho)/\Gamma_\rho \approx_{\text{homeo.}} S_{0,4}.
\end{equation}
That the group $ \Gamma_\rho $ is free for $ \abs{\rho}>4 $ was known already to Brenner in 1955~\cite{brenner55} (and that the group $ \Gamma_4 $ is free was known even earlier to Sanov~\cite{sanov47}).

There is also recent work addressing the converse question: for which values is $\Gamma_\rho$ \emph{not} free? In
particular Choi, Jo, Kim and Lee~\cite{nonfree} address the conjecture that for every rational $\rho\in (-4,4)$ the
group $\Gamma_\rho$ is not free. 

The discrete groups with $\rho\in(-4,4)\setminus\{0\}$ are exactly those with $\pm\rho=4\cos^2(\pi/n)$ for an integer
$n\geq3$. Indeed $\Gamma_\rho$ and $\Gamma_{-\rho}$ are conjugate by $z\mapsto-z$, and for $\rho=-\lambda^2<0$ the group
$\Gamma_\rho$ is conjugate to the subgroup $\langle T_\lambda,JT_\lambda J^{-1}\rangle$ of index at most two of the Hecke group
$\langle T_\lambda,J\rangle$, where $T_\lambda(z)=z+\lambda$ and $J(z)=-1/z$; 
by Hecke's theorem~\cite{hecke36} (see also \cite[Section~11.3]{beardon}) the group
$\langle T_\lambda,J\rangle$ with $0<\lambda<2$ is discrete if and only if $\lambda=2\cos(\pi/n)$ for an integer $n\geq3$.
For these parameters $\Gamma_\rho$ is the triangle group $\Delta(2,n,\infty)$ when $n$ is odd and the triangle group
$\Delta(n/2,\infty,\infty)$ when $n$ is even; in particular $\Gamma_{\pm1}=\PSL(2,\Z)$, and none of these groups is free.

\begin{figure}
  \centering
  \includegraphics[width=\textwidth]{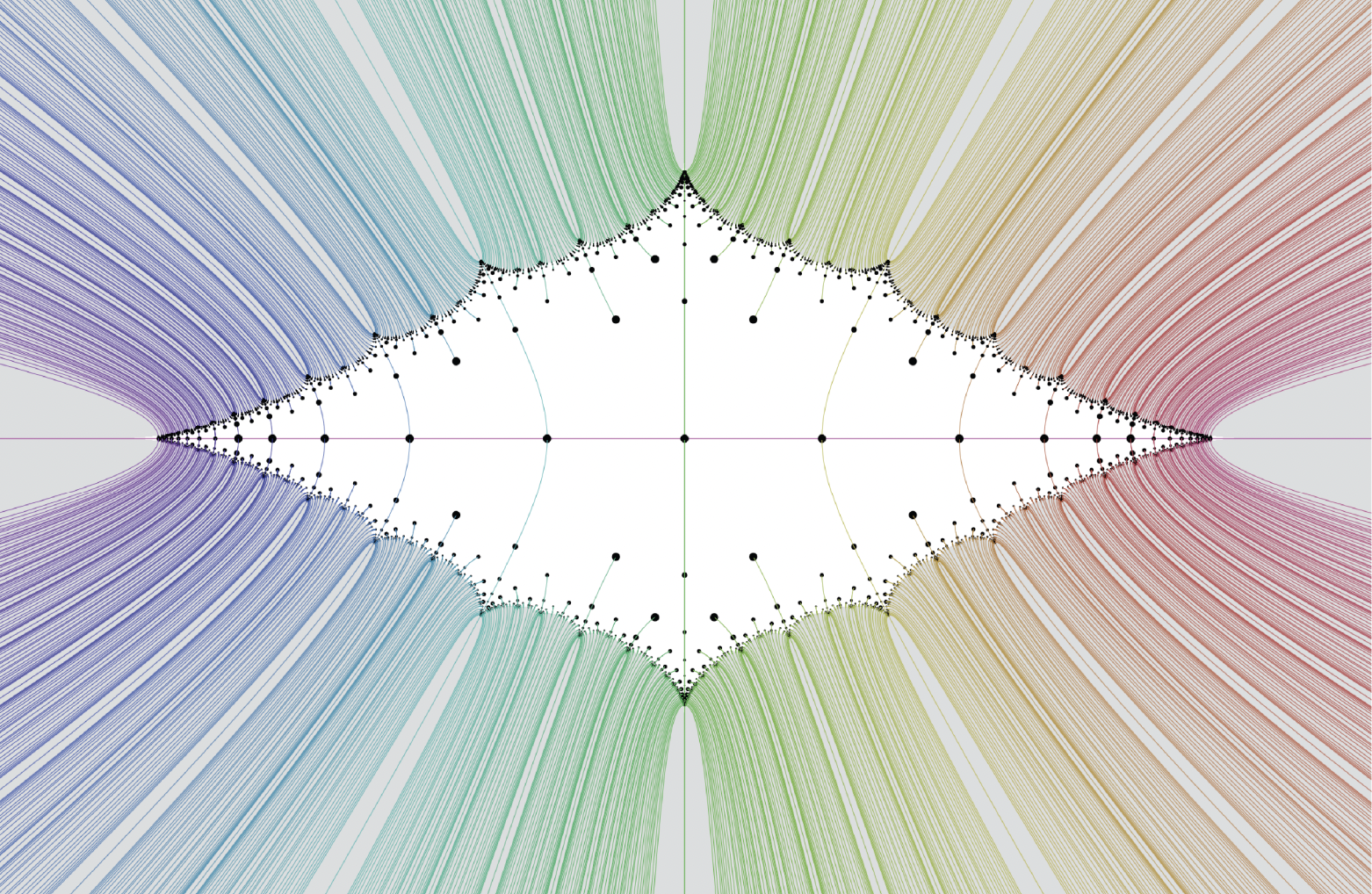}
  \caption{The Riley slice and its complement. The Riley slice is the open unbounded region foliated by the Keen--Series pleating rays. Its boundary consists of
  two kinds of groups. At the ends of the pleating rays are geometrically finite cusp groups whose quotient surfaces are the disjoint union of two three times
  punctured spheres. The other boundary points are geometrically infinite groups whose limit set is $ \hat{\C} $. Inside the complement are points (lying on an
  extension of a pleating ray) which identify the complete set of ``parabolic Heckoid groups'', including all two-bridge knots and links~\cite{aimi2020classification,akiyoshi2020classification}.
  Picture courtesy of Yasushi Yamashita.}\label{fig3}
\end{figure}

In any case, we define, following Keen and Series~\cite{keen94}:
\begin{defn}\label{defn:riley_slice}
  The \df{Riley slice}, denoted ${\mathcal R}$\index{R@$\mc{R}$|see {Riley slice}}, is the set of $\rho\in\C$
  such that
  \begin{enumerate}
    \item the group $\Gamma_\rho$ is discrete,
    \item the group $\Gamma_\rho$ is free on the generators $X$ and $Y_\rho$, and
    \item the surface $\Omega(\Gamma_\rho)/\Gamma_\rho$ is homeomorphic to $S_{0,4}$.
  \end{enumerate}
\end{defn}
We plot the Riley slice in \zcref{fig3}. It is named after Robert Riley who was the first to study the set $\{ \rho \in \C : \Gamma_\rho\text{ is discrete}\} $ from the point
of view of geometric topology. It was Riley who first observed that there are strong connections between $\mc{R}$ and the set of holonomy representations of $2$-bridge link
complements; this connection motivates some of our work~\cite{ems22M} but we will not spend a lot of time on it in this paper due to the excellent recent work of Chesebro~\cite{chesebro}
who discusses it in extensive detail. It was proved by Lyubich and Suvorov~\cite{lyubich88}, using the deformation theory of Ahlfors, Bers, and Kra mentioned above, that $ \mc{R} $
is an open set, homeomorphic to an annulus, and biholomorphic to $ \Teich(S_{0,4})/\langle T \rangle $ where $T\in \Mod(S_{0,4}) $ is a Dehn twist.

Notice we already have proved $\{4<\abs{z}<\infty \} \subset {\mathcal R}$ just above \eqref{rsdef}. On the other hand,
Jorgensen's inequality, \zcref{lem:jinq} implies here that $\langle X,Y_\rho\rangle$ is not Kleinian
if $\abs{\rho}<1$ as $\tr^2(X)-4=0$ and $\tr([X,Y_\rho])-2=\rho^2$. Hence ${\mathcal R}$ is \emph{not} simply connected. It requires more work to prove it is a
topological annulus, conformally equivalent to a punctured disk and with boundary a Jordan curve. We discuss this
problem in \zcref{sec:jordan-proof}.

In 1994, Keen and Series~\cite{keen94} introduced a natural coordinate system for ${\mathcal R}$, based on their
earlier work on the Maskit slice of once-punctured tori~\cite{keen93}; minor corrections to the details of their paper
were given by Komori and Series~\cite{komoriseries98}. Our first goal in this paper is to establish the existence of a
similar coordinate system for generalisations of the Riley slice for elliptic generators defined in
\zcref{defn:elliptic_rs} below; we will complete this in \zcref{sec:irrational-pleating}. We also reconcile explicitly
the two points of view of the Riley slice: the classical point of view where the slice arises as a quasiconformal
deformation space of groups generated by two parabolic or elliptic elements (this point of view actually predates
Riley), and a modern point of view where the slice arises from the study of unknotting tunnels of two-bridge links.

We will see that the theory of quasiconformal mappings arises naturally in these questions since as we vary $\rho \in
  {\mathcal R}$ we induce a holomorphically parameterised isotopic motion of the limit sets of these groups (this
requires theory and argument, but is standard). This isotopy is realised by a quasiconformal isotopy of $ \hat{\C}$.
But much more is true. Since $\mathcal R$ is a planar domain whose complement contains at least three points, the
uniformisation theorem implies that its universal cover is conformally equivalent to the unit disk~\cite{Abikoff1981}.
In particular, $\mathcal R$ admits a complete hyperbolic metric, say $d_{\mathrm{hyp.}}^{\mathcal R}$. 
We obtain a clean bound: there is a $K$-quasiconformal map of $\hat\C$ conjugating $\Gamma_\rho$ to $\Gamma_{\rho'}$ with
  $K\leq\exp d^{\mc R}_{\mathrm{hyp.}}(\rho,\rho')$, where the hyperbolic
metric has curvature $-1$. The marked elliptic version, with the same constant, is proved in \zcref{prp:qc-distance}.

By convention, we take $ \pi i/\infty := 0 $ and $ C_\infty := \Z $ in the following definition.

\begin{defn}\label{defn:elliptic_rs}
  Let $ a,b \in \{2,3,\ldots,\infty\} $ with $ \max\{a,b\} \geq 3 $. Define $ \Gamma_\rho^{a,b} $ to be the subgroup of $ \PSL(2,\C) $ generated by the two matrices
  \begin{equation}\label{abgens}
    X = \pm\begin{pmatrix} e^{i\pi/a} & 1 \\ 0 & e^{-i\pi/a} \end{pmatrix}, Y_\rho =\pm \begin{pmatrix} e^{i\pi/b}& 0 \\ \rho & e^{-i\pi/b} \end{pmatrix}.
  \end{equation}
  We will view the group $ \Gamma_\rho^{a,b} $ interchangably as a subgroup of $\PSL(2,\C)$ and as a group of hyperbolic isometries.
  In what follows we will almost always drop the $\pm$ signs. The restriction $ \max\{a,b\} \geq 3 $ is necessary as a group generated by two elements of order $2$ is always virtually abelian.

  Let $C_a*C_b=\langle x\rangle*\langle y\rangle$, where $x$ has order $a$ and $y$ has order $b$, and let
  \begin{displaymath}
    \varphi_\rho:C_a*C_b\to\PSL(2,\C),\qquad \varphi_\rho(x)=X,\quad \varphi_\rho(y)=Y_\rho,
  \end{displaymath}
  be the \df{marked representation} with parameter $\rho$. The \df{elliptic slice}, denoted by
  $ \mc{R}^{a,b} $, is the set of $ \rho \in \C $ such that\index{Rab@$\mc{R}^{a,b}$|see {elliptic slice}}
  \begin{enumerate}
    \item the group $ \Gamma^{a,b}_\rho $ is discrete,
    \item the marked representation $\varphi_\rho$ is faithful, and
    \item the orbifold $ \ms{S}(\Gamma^{a,b}_\rho)= \Omega(\Gamma^{a,b}_\rho)/\Gamma^{a,b}_\rho $ is
          homeomorphic to a sphere with four marked points, two of order $a$ and two of order $b$, where a marked
          point of order $\infty$ is a puncture.
  \end{enumerate}
The third condition is illustrated in \zcref{fig2}(c).
\end{defn}

For $a=b=\infty$ the matrices \eqref{abgens} are the matrices $X$ and $Y_\rho$ of \zcref{sec:schottky}, and
conditions (1)--(3) of \zcref{defn:elliptic_rs} are conditions (1)--(3) of \zcref{defn:riley_slice}; hence
$\mc R^{\infty,\infty}=\mc R$.

\begin{figure}
  \centering
  \includegraphics[width=.4\textwidth]{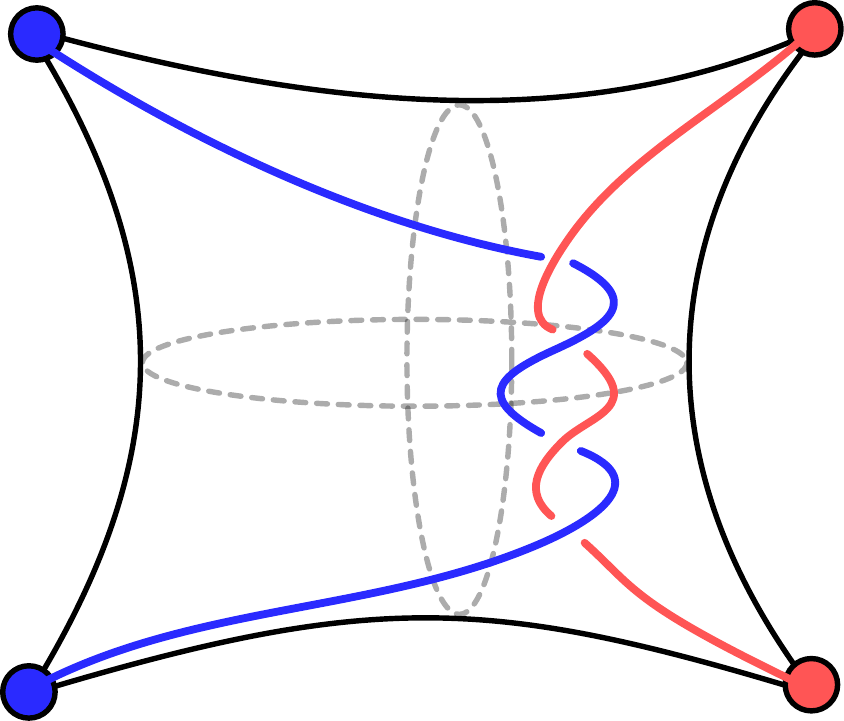}
  \caption{The orbit space $\big(\overline{\mathbb{H}^3} \setminus \Lambda(\Gamma_\rho^{a,b})\big)/\Gamma_\rho^{a,b}$.
  Topologically this is a closed $3$-ball with two cone arcs terminating in the boundary. The boundary itself is a Riemann
  sphere with $4$-cone points---two of order $a$ and two of order $b$. \label{fig:twoconearcs}}
\end{figure}

If $3\leq a\leq b\leq\infty$ and $ \rho \in \mc{R}^{a,b} $, then the orbifold $ \IH^3/\Gamma^{a,b}_\rho $ has a
compact orbifold core which is a ball with two cone arcs, one of order $a$ and one of order $b$, where a cone arc
of infinite order is an arc removed from the ball (\zcref{lem:standard-core}). We show an example in
\zcref{fig:twoconearcs}.

\begin{figure}
  \centering
  \begin{subfigure}{.32\textwidth}
    \centering
    \includegraphics[width=\textwidth]{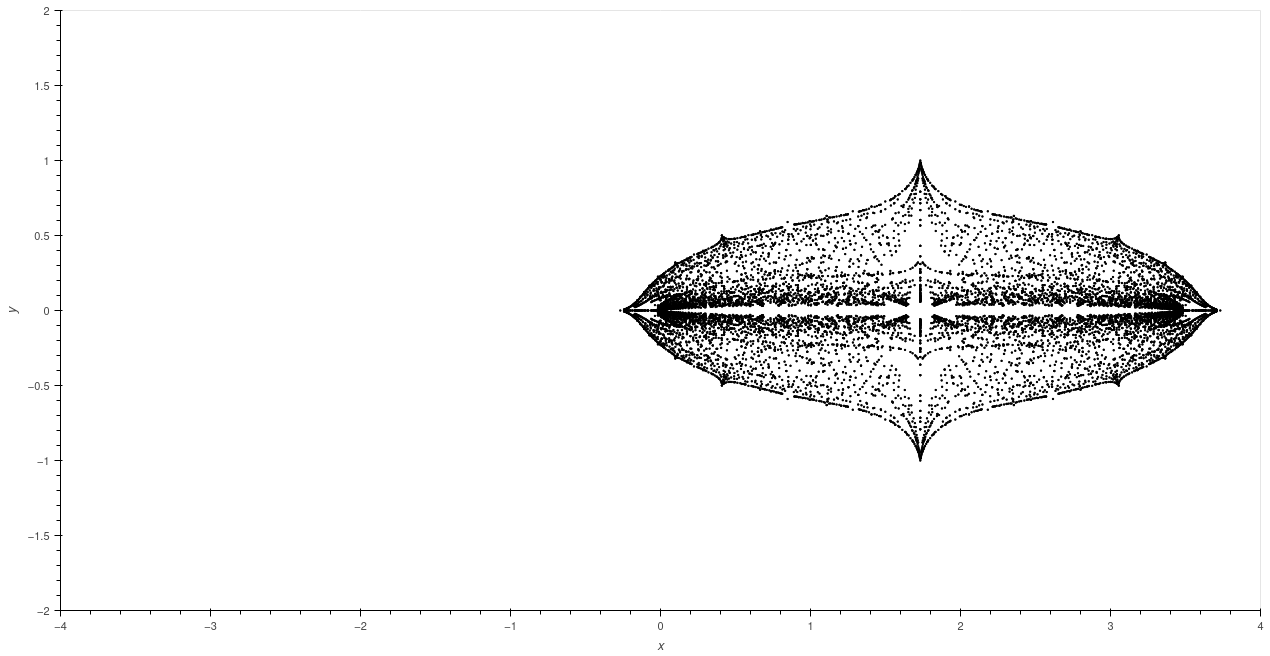}
    \caption{$(2,3)$}
  \end{subfigure}%
  \begin{subfigure}{.32\textwidth}
    \centering
    \includegraphics[width=\textwidth]{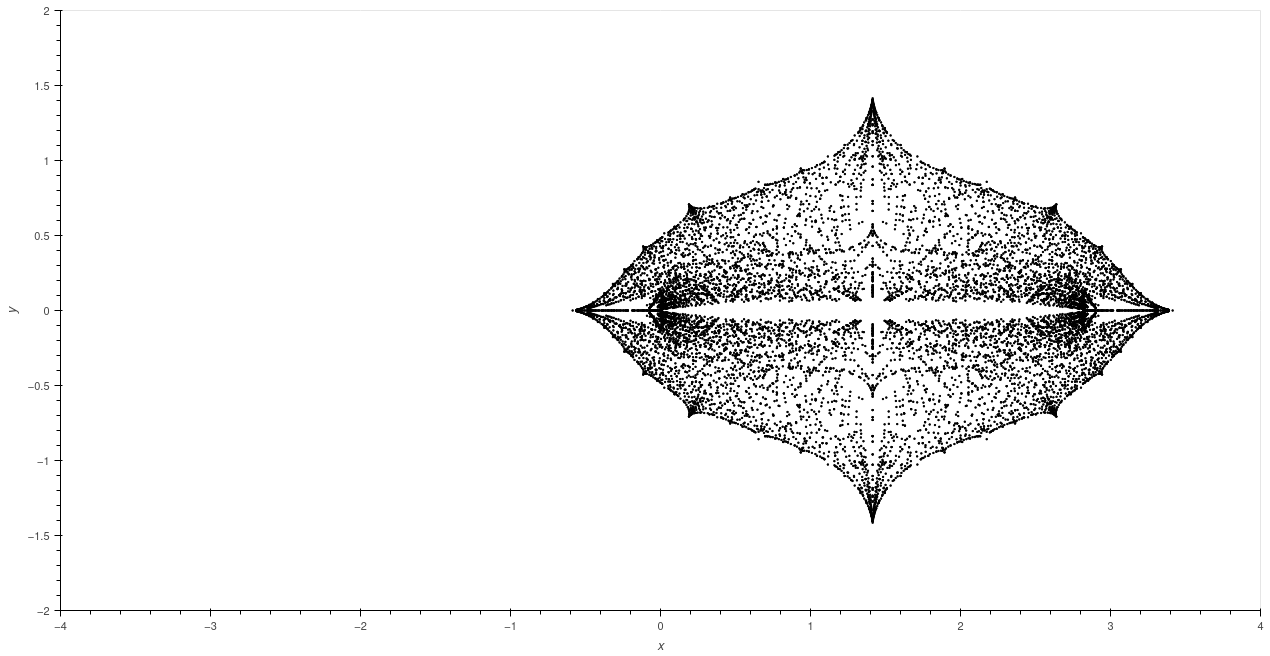}
    \caption{$(2,4)$}
  \end{subfigure}%
  \begin{subfigure}{.32\textwidth}
    \centering
    \includegraphics[width=\textwidth]{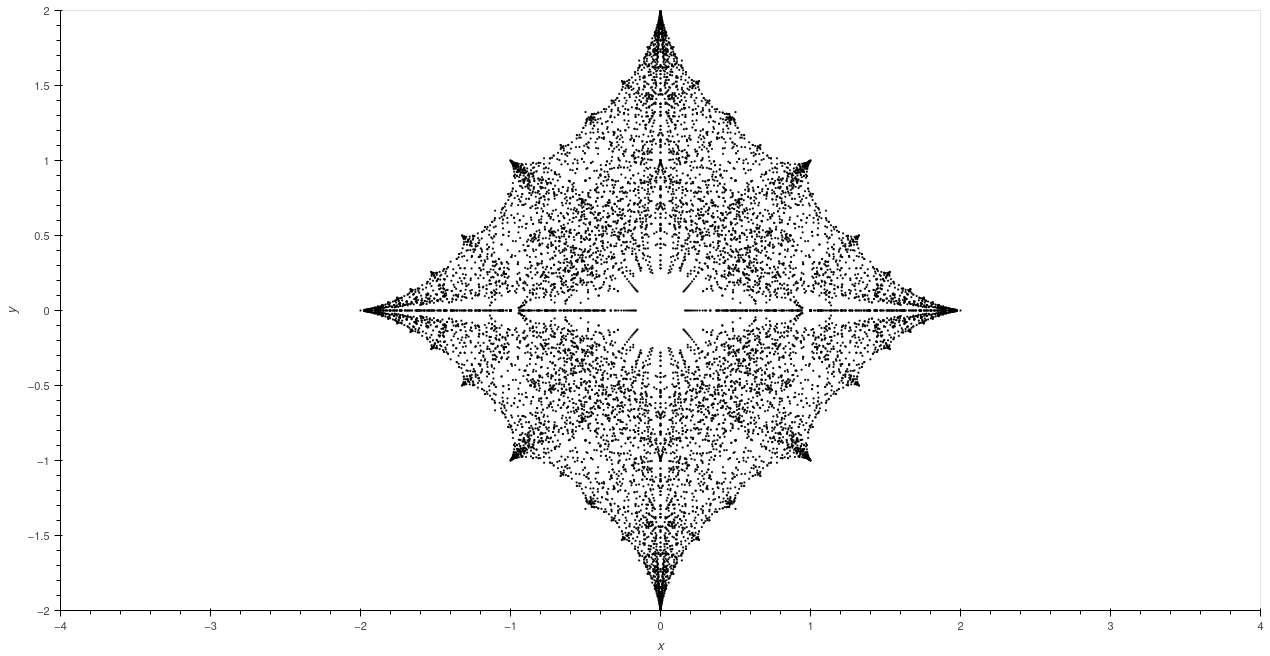}
    \caption{$(2,\infty)$}
  \end{subfigure}\\
  \begin{subfigure}{.32\textwidth}
    \centering
    \includegraphics[width=\textwidth]{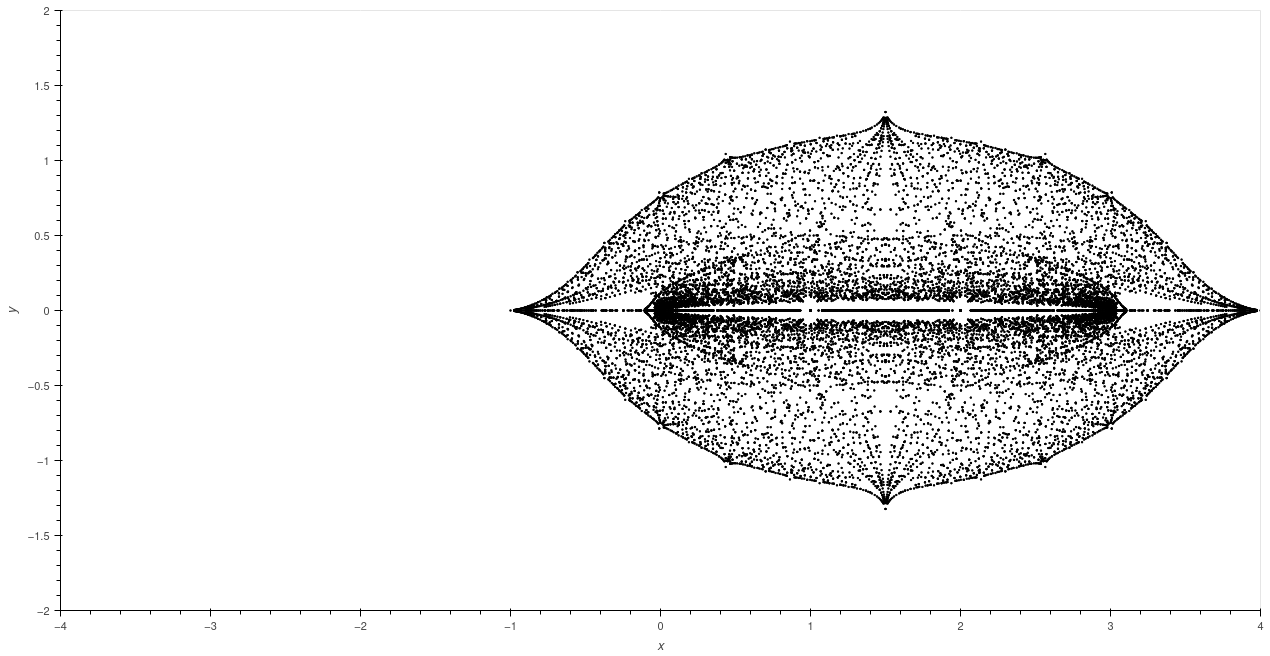}
    \caption{$(3,3)$}
  \end{subfigure}%
  \begin{subfigure}{.32\textwidth}
    \centering
    \includegraphics[width=\textwidth]{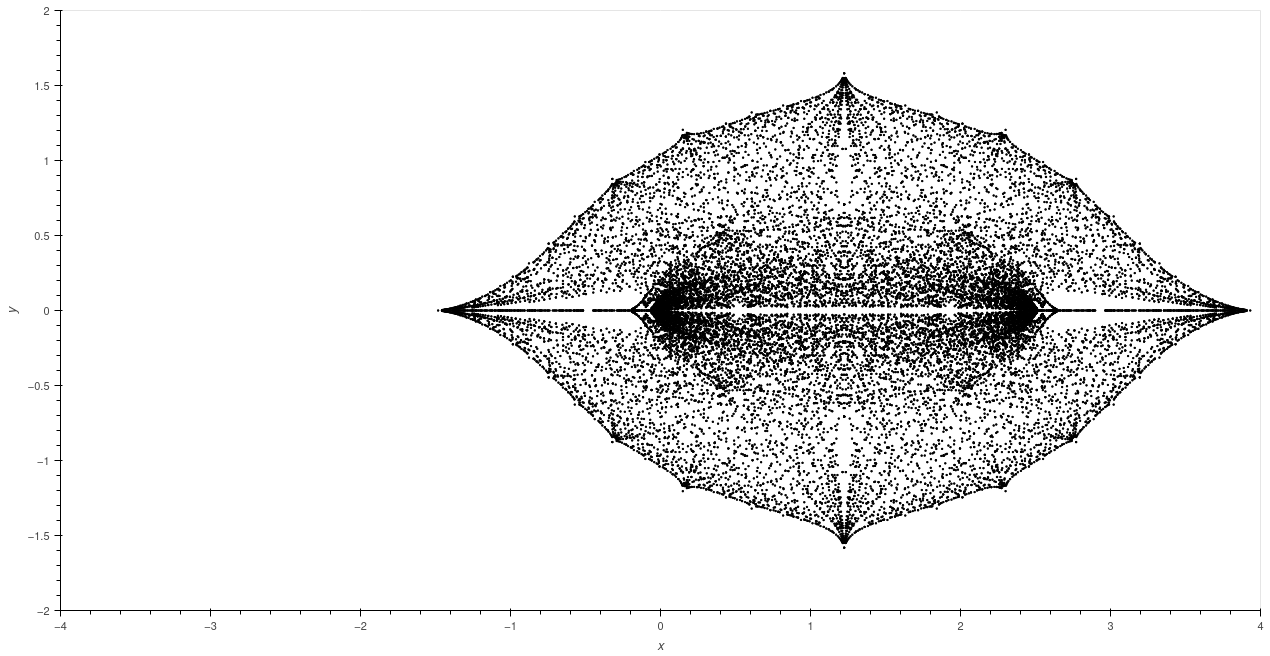}
    \caption{$(3,4)$}
  \end{subfigure}%
  \begin{subfigure}{.32\textwidth}
    \centering
    \includegraphics[width=\textwidth]{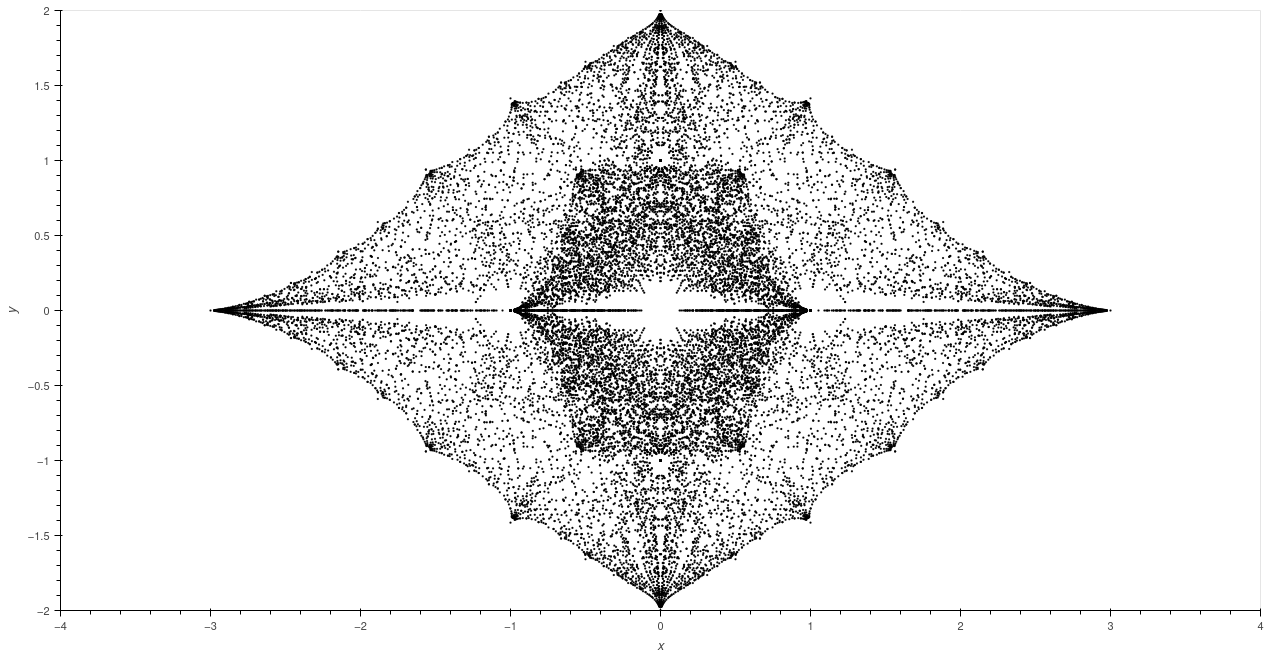}
    \caption{$(3,\infty)$}
  \end{subfigure}\\
  \begin{subfigure}{.32\textwidth}
    \centering
    \includegraphics[width=\textwidth]{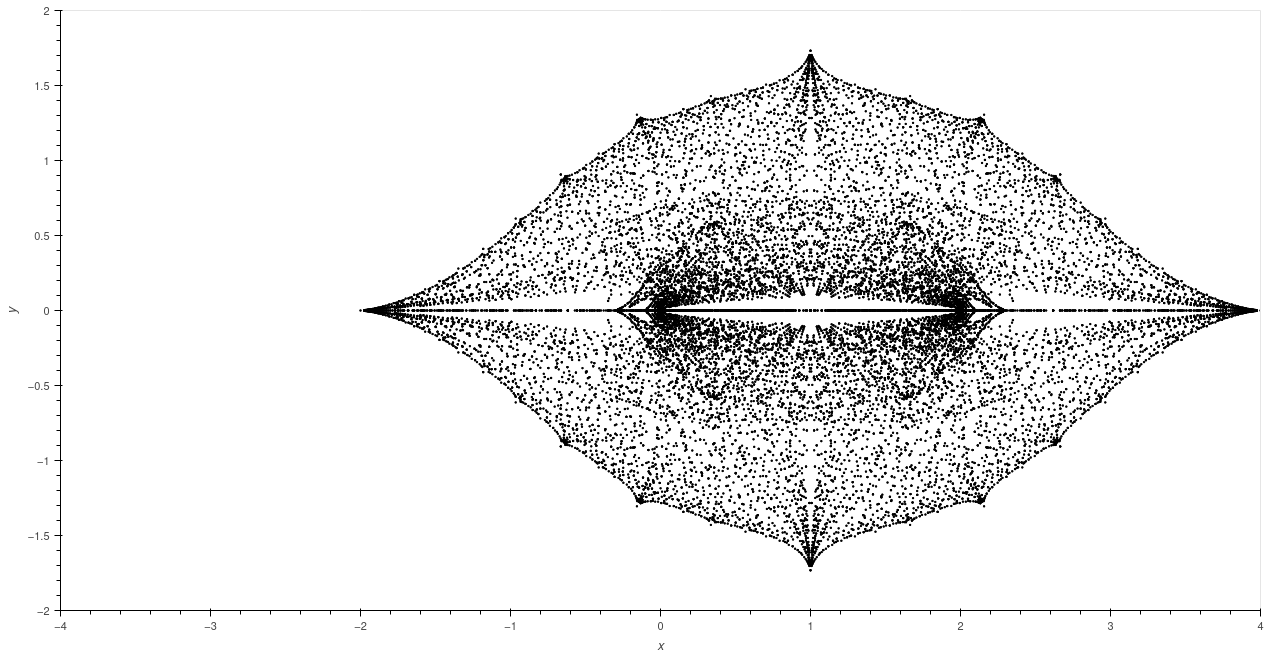}
    \caption{$(4,4)$}
  \end{subfigure}%
  \begin{subfigure}{.32\textwidth}
    \centering
    \includegraphics[width=\textwidth]{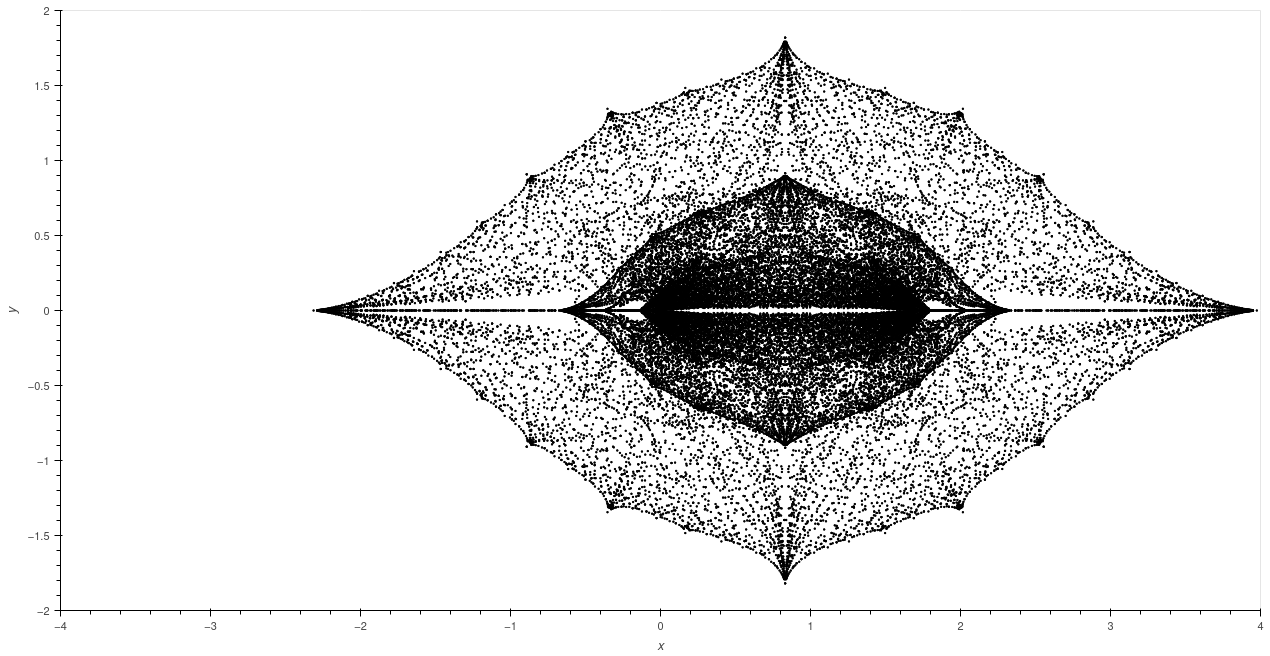}
    \caption{$(4,5)$}
  \end{subfigure}%
  \begin{subfigure}{.32\textwidth}
    \centering
    \includegraphics[width=\textwidth]{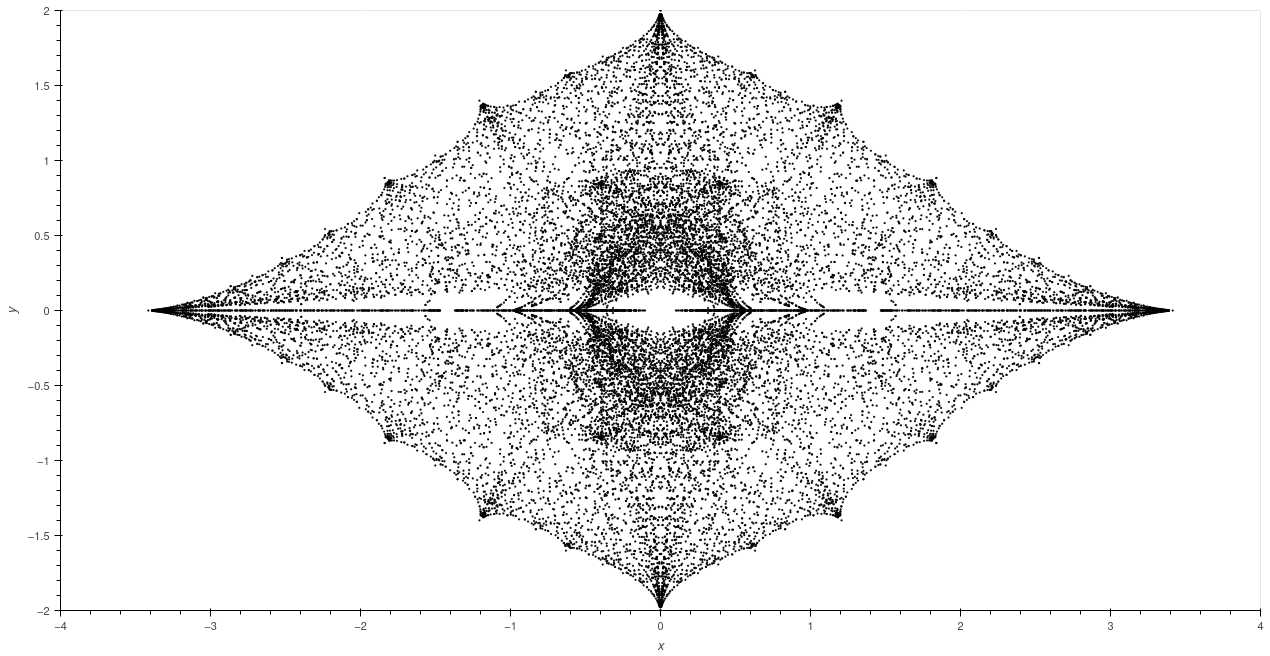}
    \caption{$(4,\infty)$}
  \end{subfigure}\\
  \begin{subfigure}{.32\textwidth}
    \centering
    \includegraphics[width=\textwidth]{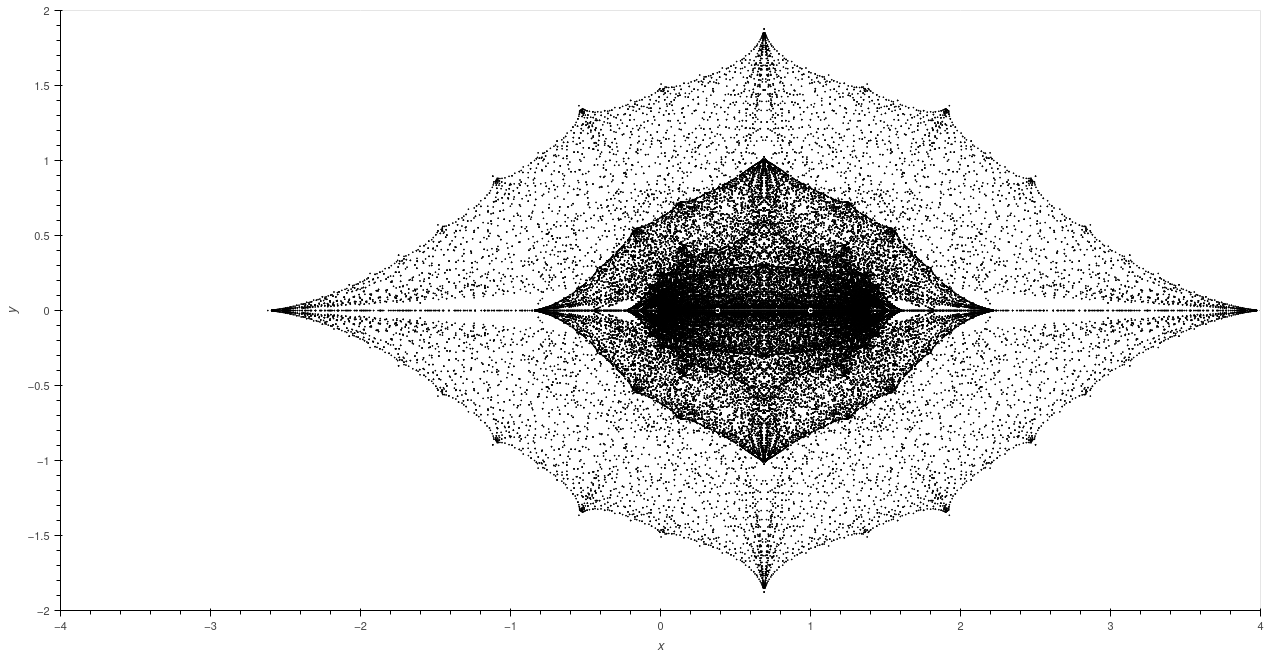}
    \caption{$(5,5)$}
  \end{subfigure}%
  \begin{subfigure}{.32\textwidth}
    \centering
    \includegraphics[width=\textwidth]{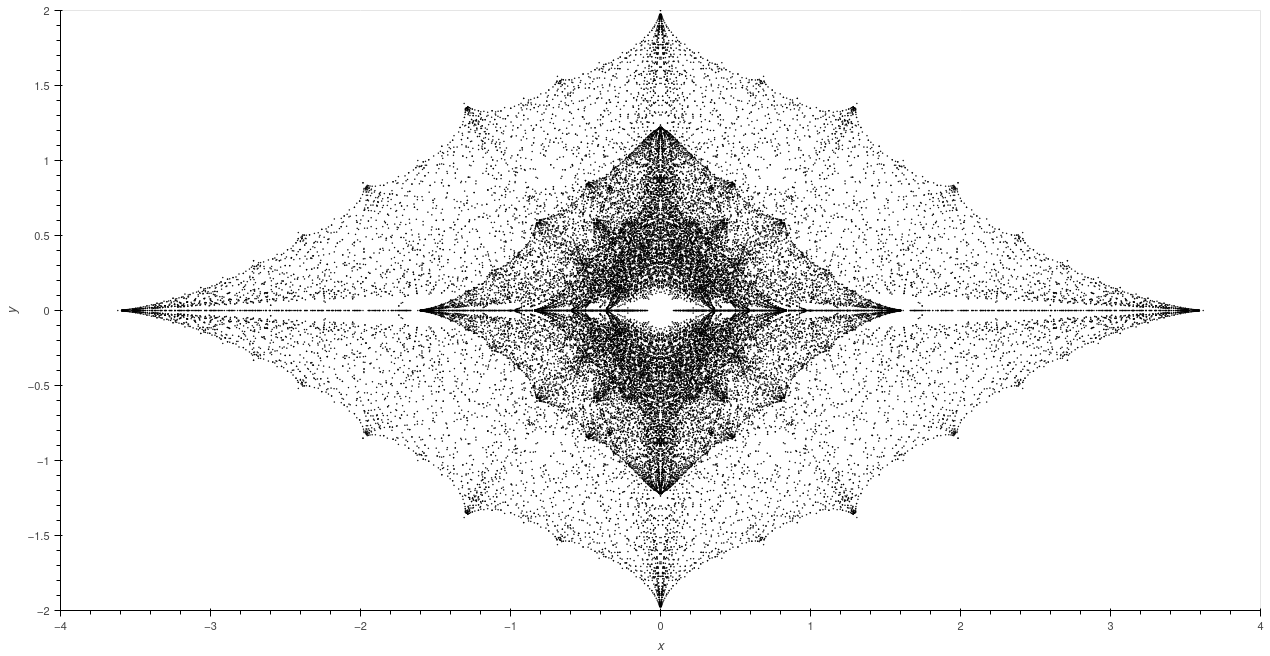}
    \caption{$(5,\infty)$}
  \end{subfigure}%
  \begin{subfigure}{.32\textwidth}
    \centering
    \includegraphics[width=\textwidth]{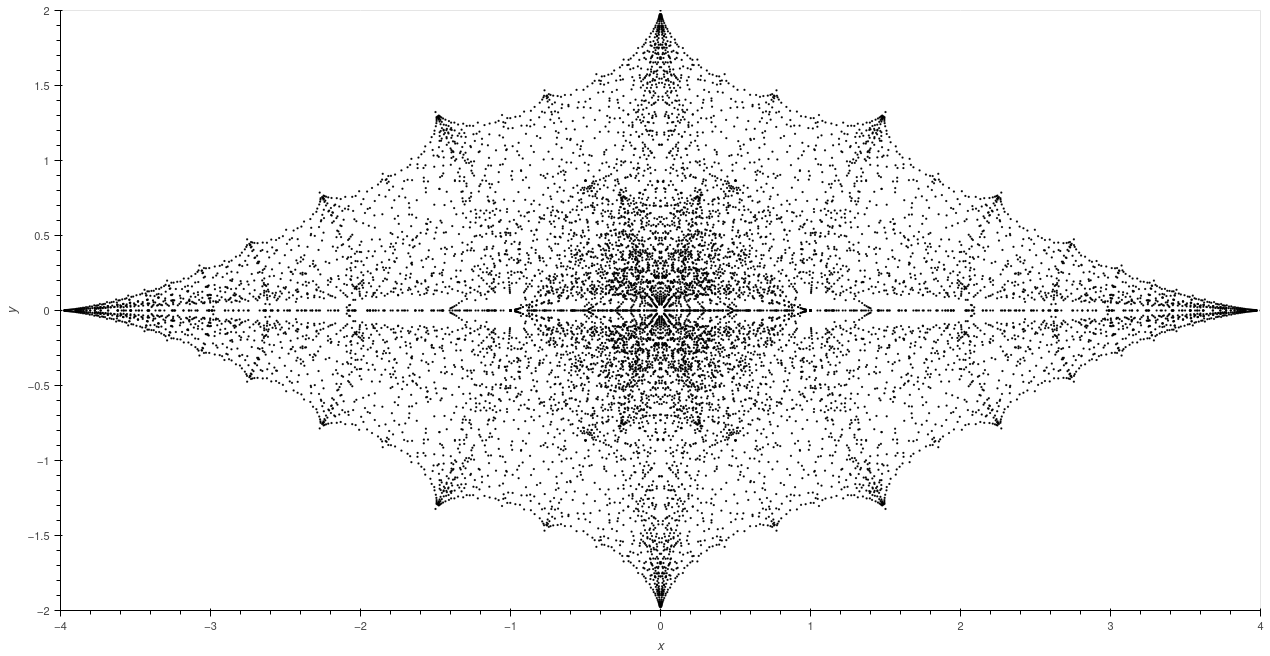}
    \caption{$(\infty,\infty)$}
  \end{subfigure}\\
  \caption{Numerical pictures of elliptic slices for cone point orders $ (a,b) $.\label{fig:riley_slice_elliptic}}
\end{figure}

Some illustrations of the complements of elliptic slice exteriors can be found as \zcref{fig:riley_slice_elliptic}.
Some earlier work towards understanding these elliptic slices was carried out in~\cite{zhang10}. These figures were
obtained by plotting the roots of the equation $\Phi_{p/q}(z)=-2$ where $\Phi_{p/q}=\tr(W_{p/q})$ are Farey polynomials
(defined at \eqref{fareypoly}).

\begin{figure}
  \centering
  \includegraphics[width=\textwidth]{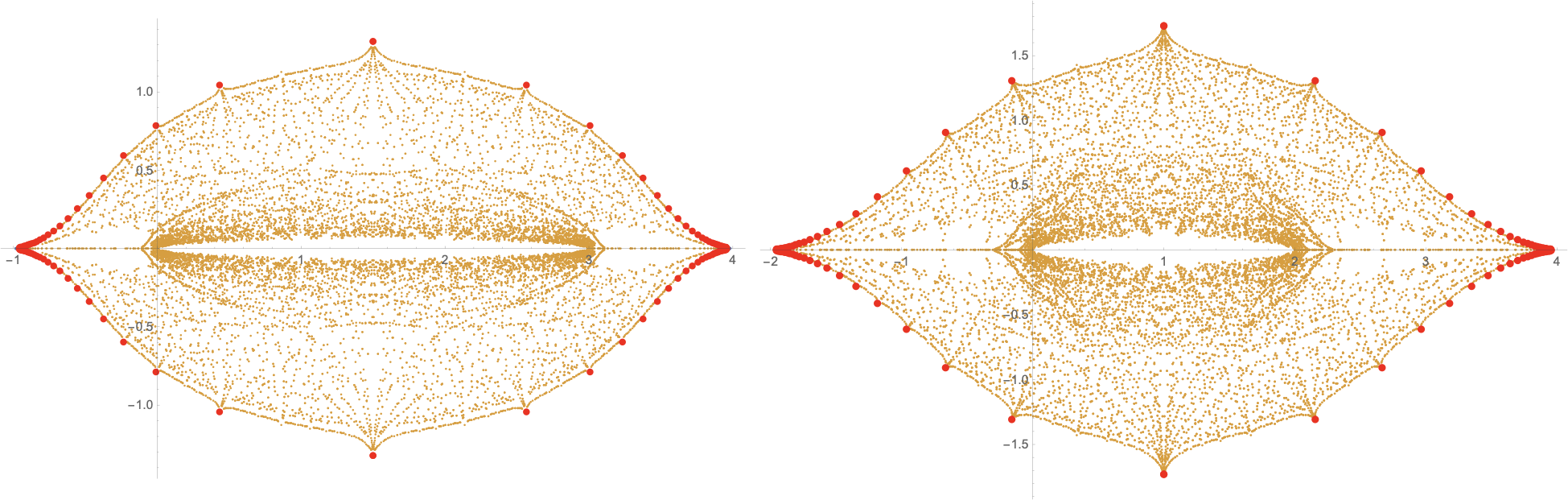}
  \caption{The exterior of $\mc{R}^{3,3}$ (left) and  $\mc{R}^{4,4}$ (right). Also illustrated are the specific cusp groups $\frac{p}{q}=\frac{1}{n},\frac{n-1}{n}$, $n\leq 50$, subsequently described. \label{fig6} }
\end{figure}

Our goal is also to establish that the prominent features of the Riley slice, such as the nature of the cusps and the
structure of the boundary are also observed in the elliptic slices. Two examples showing these similarities are
illustrated below in \zcref{fig6}.

Based on drawing many pictures, we make the following conjecture.

\begin{conjecture}
  The spaces $\mc{R}^{a,b}$ for $2\leq a\leq b\leq \infty$, $\max\{a,b\}\geq 3$ are all quasiconformally equivalent. That is, there is a quasiconformal
  homeomorphism $h:\hat{\C}\to\hat{\C}$, $h(\infty)=\infty$, with $\mc{R}^{a,b}=h(\mc{R})$.
\end{conjecture}

\section{Trace coordinates, marking and symmetries}\label{sec:symmetries}

Put $A=\pi/a$, $B=\pi/b$, $c=4\sin A\sin B$, with $\pi/\infty=0$. Throughout this section $X$ and $Y_\rho$ denote
the matrices in $\SL(2,\C)$ displayed in \eqref{abgens} with the signs $+$, so that $\tr X=2\cos A$ and
$\tr Y_\rho=2\cos B$. Direct multiplication and the Fricke identity~\cite[\S I.3 (4)]{fenchel} give the useful
identities
\begin{equation}\label{eq:parameter-dictionary}
  \begin{aligned}
    \tr(XY_\rho)      & =\rho+2\cos(A+B),                \\
    \tr(XY_\rho^{-1}) & =2\cos(A-B)-\rho,                \\
    4\cos A \cos B = \tr X \tr Y_\rho  &= \tr(XY_\rho) + \tr(XY_\rho^{-1}),\\
    \tr\,[X,Y_\rho]-2   &=\rho(\rho-c)\\
                      &= \tr^2 X + \tr^2 Y + \tr^2 XY_\rho - \tr X \tr Y \tr XY_\rho - 4.
  \end{aligned}
\end{equation}

\begin{prp}\label{prp:marked-traces}
  Let $A=\pi/a$, $B=\pi/b$ and $c=4\sin A\sin B$, and for $\rho\in\C$ let $X,Y_\rho\in\SL(2,\C)$ be the
  matrices of \eqref{abgens} with the signs $+$.
  \begin{enumerate}
    \item Let $(X_1,Y_1)$ and $(X_2,Y_2)$ be pairs of matrices in $\SL(2,\C)$ such that $(X_1,Y_1)$ is
          irreducible. If
          \begin{displaymath}
            (\tr X_1,\tr Y_1,\tr X_1Y_1)=(\tr X_2,\tr Y_2,\tr X_2Y_2),
          \end{displaymath}
          then there is $g\in\SL(2,\C)$ such that $gX_1g^{-1}=X_2$ and $gY_1g^{-1}=Y_2$.
    \item The pair $(X,Y_\rho)$ is irreducible if and only if $\rho(\rho-c)\neq0$.
    \item Let $(X',Y')$ be an irreducible pair of matrices in $\SL(2,\C)$ with $\tr X'=2\cos A$ and
          $\tr Y'=2\cos B$. Then there is exactly one $\rho\in\C$ such that $(X',Y')$ is simultaneously conjugate
          in $\SL(2,\C)$ to $(X,Y_\rho)$, namely $\rho=\tr(X'Y')-2\cos(A+B)$.
  \end{enumerate}
\end{prp}
\begin{proof}
  Statement (1) is the standard two-generator trace classification \cite{gehring94,porti}; in particular the
  pair $(X_2,Y_2)$ in (1) is also irreducible. A pair $(X_1,Y_1)$ of matrices in $\SL(2,\C)$ is reducible if and
  only if $\tr\,[X_1,Y_1]=2$, so (2) follows from the identity $\tr\,[X,Y_\rho]-2=\rho(\rho-c)$ of
  \eqref{eq:parameter-dictionary}.

  For (3), put $\rho=\tr(X'Y')-2\cos(A+B)$. By \eqref{eq:parameter-dictionary} the pairs $(X',Y')$ and
  $(X,Y_\rho)$ have the same trace triple, so (1) shows that $(X',Y')$ is simultaneously conjugate to
  $(X,Y_\rho)$. Conversely, if $(X',Y')$ is simultaneously conjugate to $(X,Y_{\rho'})$ for some $\rho'\in\C$,
  then $\tr(X'Y')=\tr(XY_{\rho'})=\rho'+2\cos(A+B)$, so $\rho'=\rho$.
\end{proof}

We will label the parameters of \zcref{prp:marked-traces} temporarily by
\begin{equation}\label{eq:rho_to_trace}
  (u,v,t) = (2\cos A, 2\cos B, \rho+2\cos(A+B));
\end{equation}
the change of parameters $ (A,B,\rho) \Longleftrightarrow (u,v,t) $ comes directly from \eqref{eq:parameter-dictionary}.

\begin{cor}\label{cor:slice-symmetries}
  The slice has the symmetries
  \[
    \rho\in\mc R^{a,b}\quad\Longleftrightarrow\quad
    c-\rho\in\mc R^{a,b}\quad\Longleftrightarrow\quad
    \bar\rho\in\mc R^{a,b}.
  \]
\end{cor}
\begin{proof}
  If $\rho\in\{0,c\}$, then the pair $(X,Y_\rho)$ is reducible by \zcref{prp:marked-traces}(2), so
  $\Gamma^{a,b}_\rho$ is solvable. Since $C_a*C_b$ is not solvable, the marked representation $\varphi_\rho$ is
  not faithful, and $\rho\notin\mc R^{a,b}$. The set $\{0,c\}$ is invariant under $\rho\mapsto c-\rho$ and under
  $\rho\mapsto\bar\rho$, so we may assume that $\rho\notin\{0,c\}$.

  The pair $(X,Y_\rho^{-1})$ is irreducible, $\tr Y_\rho^{-1}=2\cos B$, and by \eqref{eq:parameter-dictionary}
  \begin{displaymath}
    \tr(XY_\rho^{-1})=2\cos(A-B)-\rho=(c-\rho)+2\cos(A+B).
  \end{displaymath}
  By \zcref{prp:marked-traces}(3) the pair $(X,Y_\rho^{-1})$ is simultaneously conjugate to $(X,Y_{c-\rho})$.
  Hence $\varphi_{c-\rho}$ is conjugate in $\PSL(2,\C)$ to $\varphi_\rho\circ\sigma$, where $\sigma$ is the
  automorphism of $C_a*C_b$ with $\sigma(x)=x$ and $\sigma(y)=y^{-1}$.

  Let $j(z)=\bar z$. The M\"obius transformations $jXj^{-1}$ and $jY_\rho j^{-1}$ are represented by the entrywise
  complex conjugates $\overline X$ and $\overline{Y_\rho}$. The pair $(\overline X,\overline{Y_\rho})$ is
  irreducible, $\tr\overline X=2\cos A$, $\tr\overline{Y_\rho}=2\cos B$ and
  $\tr(\overline X\,\overline{Y_\rho})=\bar\rho+2\cos(A+B)$. By \zcref{prp:marked-traces}(3) the pair
  $(\overline X,\overline{Y_\rho})$ is simultaneously conjugate to $(X,Y_{\bar\rho})$. Hence $\varphi_{\bar\rho}$
  is conjugate in $\PSL(2,\C)$ to $j\varphi_\rho j^{-1}$.

  Conditions (1)--(3) of \zcref{defn:elliptic_rs} are invariant under conjugation in $\PSL(2,\C)$, under
  conjugation by $j$, and under precomposition of the marked representation with an automorphism of $C_a*C_b$
  which preserves the orders of $x$ and $y$. Therefore $\rho\in\mc R^{a,b}$ if and only if $c-\rho\in\mc R^{a,b}$,
  and if and only if $\bar\rho\in\mc R^{a,b}$.
\end{proof}

In the parabolic case $c=0$ and these are the familiar symmetries
$\rho\mapsto-\rho$ and $\rho\mapsto\bar\rho$.

Two real parameters recur throughout. With $\alpha=e^{iA}$ and $\beta=e^{iB}$, put
\begin{equation}\label{eqn:fuchsian_cusps}
  \begin{gathered}
    \mb L^{a,b}:=-2-\alpha\beta-\frac{1}{\alpha\beta}
    =-2-2\cos(A+B),\\
    \mb R^{a,b}:=2+\frac{\alpha}{\beta}+\frac{\beta}{\alpha}
    =2+2\cos(A-B).
  \end{gathered}
\end{equation}
In particular,
\begin{displaymath}
  \mb L^{\infty,\infty}=-4,\qquad
  \mb R^{\infty,\infty}=4,\qquad
  \mb L^{a,b}+\mb R^{a,b}=c.
\end{displaymath}
By \zcref{lem:realriley}, the interval $[\mb L^{a,b},\mb R^{a,b}]$ does not intersect $\mc R^{a,b}$. The
significance of the parameters $\mb L^{a,b}$ and $\mb R^{a,b}$ will be explained further in
\zcref{prp:fuchsian-rays} and \zcref{cor:fuchsian_pleats} for $a\geq3$; for $a=2$, use the index-two reduction of
\zcref{prp:order-two-reduction}.

\section{Uniform bounds}\label{sec:bounds}
It is fairly straightforward to give a uniform bound on all slices.
\begin{lem}\label{lem:large-rho}
  Let $2\leq a\leq b\leq\infty, b\geq 3$.  If $\abs{\rho}>4$ then $\rho\in\mc R^{a,b}$.
\end{lem}
\begin{proof}
  From \eqref{abgens}, $X(z)=e^{2iA}z+e^{iA}$ is the rotation through $2A=2\pi/a$
  about $z_X=i/(2\sin A)$.  Let $D_X$ be the closed wedge of angle $2A$ with
  vertex $z_X$ bisected by the ray from $z_X$ through $0$;  it is a fundamental
  domain for $\langle X\rangle$, $X$ pairs its two sides, and each side lies at
  distance $\abs{z_X}\sin A=\tfrac12$ from $0$.  When $a=\infty$, and so also
  $b=\infty$, the generator $X(z)=z+1$ is parabolic and there is no finite
  vertex;  take for $D_X$ instead the strip $\abs{\Re z}\leq\tfrac12$, whose two
  sides $X$ pairs and which again lie at distance $\tfrac 12$ from $0$.  The
  rest of the argument is the same in both cases.  The isometric circles of $Y_\rho$
  and $Y_\rho^{-1}$ have radius $1/\abs{\rho}$ and centres $-e^{-iB}/\rho$ and
  $e^{iB}/\rho$;  they pass through the two fixed points $0$ and $2i\sin B/\rho$
  of $Y_\rho$ (a single fixed point when $b=\infty$), meeting there at angle
  $2B$, and the closed exterior $D_Y$ of the two discs they bound is a
  fundamental domain for $\langle Y_\rho\rangle$ whose two sides $Y_\rho$
  pairs.  Both discs lie in $\{\abs{z}\leq2/\abs{\rho}\}$, which for $\abs{\rho}>4$ is
  contained in the interior of $D_X$.  Thus the complement of each fundamental
  domain lies in the interior of the other, and the Klein combination theorem
  \cite[VII.A.10]{maskit} shows that
  $\Gamma^{a,b}_\rho=\langle X\rangle*\langle Y_\rho\rangle$ is discrete with
  fundamental domain $D_X\inter D_Y$.  This is the configuration of
  \zcref{fig2}(c):  the two pairs of circles are disjoint, and the quotient
  $\ms S(\Gamma^{a,b}_\rho)$ is a sphere with four cone points of orders
  $a,a,b,b$ (punctures when $b=\infty$).  Hence $\rho\in\mc R^{a,b}$.  A
  general statement of this kind is in~\cite{GMM96}.
\end{proof}

This is the precise form of the assertion that everything we study below---the exterior of the slice, its boundary, the
cusp groups and the landing points of the pleating rays---lies in a bounded part of the parameter plane. It also
sharpens the crude statement that all sufficiently large $\abs{\rho}$ lie in the slice.

\section{One finite cover for all representations}
Write $G=C_a*C_b$, with $C_\infty=\Z$, and put
\begin{displaymath}
  d_a=\begin{cases}a,&a<\infty,\\1,&a=\infty,\end{cases}
  \qquad
  d_b=\begin{cases}b,&b<\infty,\\1,&b=\infty.\end{cases}
\end{displaymath}
Define a map $ p : G\to C_{d_a}\times C_{d_b} $ by sending finite order generators to themselves and killing infinite
order generators; i.e.\ finite cyclic factors map identically to the corresponding factor in the quotient and an
infinite cyclic factor maps trivially.
\begin{lem}\label{lem:jordan-cover}
  Suppose $ 2 \leq a \leq b \leq \infty $ and $ (a,b) \neq (2,2) $. Set $N = \ker p $, $ D = G/N $, and $ d = d_a d_b $. Then $N$ is torsion-free, free, and
  \begin{displaymath}
    \Rank  N = \begin{cases} (a-1)(b-1) & a \leq b < \infty,\\ a & a < b =\infty, \\ 2 & a=b=\infty. \end{cases}
  \end{displaymath}
\end{lem}
\begin{proof}
  Every torsion element of a free product is conjugate into a finite
  factor~\cite[Corollary~1 to Proposition~I.1.2]{serreT}. Thus $N$ is torsion-free. By the Kurosh subgroup theorem~\cite[\S I.5.5]{serreT} it
  is a free product of a free group and subgroups of the infinite cyclic
  factors, so it is free. Multiplicativity of Euler characteristic gives
  \[
    [G:N]=d,\qquad
    \Rank N=1+d(1-1/a-1/b)
  \]
  and this gives the rank claimed.
\end{proof}

When neither order is two, the specified generator traces are nonzero. A conjugacy in $\PSL(2,\C)$ therefore respects
their specified $\SL(2,\C)$ lifts, and equality of marked representations gives equality of $\rho$ by the parameter
dictionary. The order-two cases will instead be recovered by the quadratic map of \zcref{prp:order-two-reduction}.

As one indication of the usefulness of $N$ we may prove the following algebraic closedness theorem for $ \mc{R}^{a,b}
$.

\begin{lem}
  \label{lem:jordan-algebraic-closedness}
  Let $2\leq a\leq b\leq\infty$ with $b\geq3$. Let $(\rho_j)_{j\in\N}$ be a sequence in $\mc R^{a,b}$ which
  converges to $\rho_*\in\C$. Then the marked representations $\varphi_{\rho_j}$ converge algebraically to the
  marked representation $\varphi_{\rho_*}$, the representation $\varphi_{\rho_*}$ is faithful, and the group
  $\Gamma^{a,b}_{\rho_*}$ is discrete. If $a=\infty$, then $X$ is parabolic, and if $b=\infty$, then
  $Y_{\rho_*}$ is parabolic.
\end{lem}
\begin{proof}
  The entries of $X$ and $Y_\rho$ are polynomials in $\rho$, so $\varphi_{\rho_j}$ converges algebraically to
  $\varphi_{\rho_*}$. For every $j$ the representation $\varphi_{\rho_j}$ is faithful and
  $\Gamma^{a,b}_{\rho_j}$ is discrete. The group $\Gamma^{a,b}_{\rho_j}$ contains the non-abelian free group
  $\varphi_{\rho_j}(N)$, where $N$ is the subgroup of \zcref{lem:jordan-cover}, so $\Gamma^{a,b}_{\rho_j}$ has no
  abelian subgroup of finite index and is nonelementary. By \zcref{jorg} the representation $\varphi_{\rho_*}$ is
  faithful and $\Gamma^{a,b}_{\rho_*}$ is discrete. A generator of infinite order has trace $\pm2$ and is not the
  identity, because $\varphi_{\rho_*}$ is faithful; hence this generator is parabolic.
\end{proof}

\begin{lem}
  \label{lem:reducible-separated}
  Let $2\leq a\leq b\leq\infty$ with $b\geq3$, and let $c=4\sin(\pi/a)\sin(\pi/b)$. Then neither $0$ nor $c$ lies in
  the closure of $\mc R^{a,b}$ in $\C$. In particular, neither $0$ nor $c$ lies in $\partial\mc R^{a,b}$.
\end{lem}
\begin{proof}
  Let $\rho_0\in\{0,c\}$. By \zcref{prp:marked-traces}(2) the pair $(X,Y_{\rho_0})$ is reducible, so
  $\Gamma^{a,b}_{\rho_0}$ is conjugate in $\PSL(2,\C)$ to a group of upper triangular matrices and is therefore
  solvable. The group $C_a*C_b$ contains the non-abelian free group $N$ of \zcref{lem:jordan-cover}, so $C_a*C_b$ is
  not solvable. Hence the marked representation $\varphi_{\rho_0}$ is not faithful. If $\rho_0$ were in the closure
  of $\mc R^{a,b}$ in $\C$, then $\varphi_{\rho_0}$ would be faithful by \zcref{lem:jordan-algebraic-closedness}.
\end{proof}

%% file: sections/02-farey.tex
\chapter{Farey words and laminations on the four-marked sphere}\label{sec:farey-toolkit}
We first explain how Riley's work on representations of two-bridge links gives rise naturally to the parameterisation of representations that includes
the Riley slice and the elliptic slices (\zcref{thm:main}). This is purely motivational, as it gives topological meaning to the Farey polynomials
and the associated words, but the remainder of the paper depends only on the subsequent discussion of simple closed curves on the four-marked sphere and
the space of laminations parameterised by slopes.

\section{Two-bridge links}\label{sec:two_bridge}

If $ \mf{k} \subset \mathbb{S}^3 $ is a link, then an \df{unknotting tunnel} for $ \mf{k} $ is an arc
$ \tau \subset \mathbb{S}^3 $ with $ \tau \inter \mf{k} = \partial\tau $ such that the complement in
$ \mathbb{S}^3 $ of an open regular neighbourhood of $ \mf{k} \union \tau $ is a handlebody.

\begin{figure}
  \centering
  \includegraphics[width=.6\textwidth]{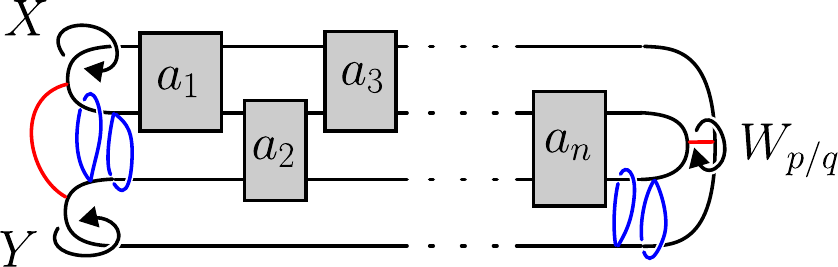}
  \caption{A two-bridge link with its unknotting tunnels; the shaded boxes represent twist regions. The upper and lower tunnels (in red) are unknotting tunnels for links of
  both $1$ and $2$ components; the other four are tunnels only when the link is a knot.\label{fig:2bridge_braided}}
\end{figure}

A \df{two-bridge link} is a link which admits a diagram in $ \R^2 $ with exactly two local maxima in the $x$-ordinate~\cite[Chapter~12]{burde3e}.
Up to isotopy, every two-bridge knot has at most six unknotting tunnels~\cite{kobayashi99,goda00} (and
the isotopy classes within these six are classified by Morimoto--Sakuma~\cite[Theorem~5.2]{morimoto91}),
and every nontrivial two-bridge link of two components has exactly two unknotting tunnels~\cite{adams96}. These tunnels are shown in \zcref{fig:2bridge_braided}.

Schubert~\cite{schubert56} and Conway~\cite{conway70} observed that $2$-bridge links are classified by a rational number, the \df{slope}
\begin{displaymath}
  \frac{p}{q} = \cfrac{1}{a_1 + \cfrac{1}{a_2 + \cfrac{1}{\cdots + \cfrac{1}{a_n}}}}
\end{displaymath}
where $ a_1, \ldots, a_n $ are the number of twists in each twist region when the link is presented by taking four strands and braiding them as in \zcref{fig:2bridge_braided}.

\begin{defn}\label{defn:word-conventions}
  Let $p$ and $q$ be coprime integers with $q>0$. Set
  \begin{equation}\label{alsoRileywords}
    \varepsilon_i=(-1)^{i+1+\lfloor ip/q\rfloor},\qquad 1\leq i<q,
  \end{equation}
  and define the \df{Riley word}
  \begin{equation}\label{Rileywords}
    R_{p/q} = R_{p/q}(x,y) =y^{\varepsilon_1}x^{\varepsilon_2}y^{\varepsilon_3}\cdots
  \end{equation}
  where the product is finite, ending after $q-1$ letters. For $q=1$ it is the empty word.
  Define the \df{Farey word}
  \begin{equation}\label{fareyword}
    W_{p/q} = W_{p/q}(x,y)=R_{p/q} A R_{p/q}^{-1}x^{-1},\qquad
    A=\begin{cases}
      x,      & q\;\text{even},                 \\
      y,      & q\;\text{odd},\ p\;\text{even}, \\
      y^{-1}, & p,q\;\text{odd}.
    \end{cases}
  \end{equation}
  Finally set  $W_{1/0}=1$.
\end{defn}

In tables of abstract words, capitals denote inverses: $X=x^{-1}$ and $Y=y^{-1}$. Matrix evaluation $W_{p/q}(M,N)$
always means the substitution $x\mapsto M$, $y\mapsto N$, with the indicated matrices in $\SL(2,\C)$. Thus the sign of
the trace is fixed, rather than chosen separately at each parameter. In particular, $W_{0/1}=yx^{-1}$ and
$W_{1/1}=y^{-1}x^{-1}$.

We show the Farey words for small denominators, using these conventions, in \zcref{tab:words}.

\begin{table}
  \centering
  \caption{Farey words $W_{p/q}$ and $W_{-p/q}$ for small $q$.}
  \label{tab:words}
  \begin{tabular}{lll}
    \toprule
    $p/q$ & $W_{p/q}$      & $W_{-p/q}$     \\
    \midrule
    $0/1$ & $yX$           & $yX$           \\
    $1/1$ & $YX$           & $YX$           \\
    $1/2$ & $yxYX$         & $YxyX$         \\
    $1/3$ & $yXYxYX$       & $YxYXyX$       \\
    $2/3$ & $yxyXYX$       & $YXyxyX$       \\
    $1/4$ & $yXyxYxYX$     & $YxYxyXyX$     \\
    $3/4$ & $yxyxYXYX$     & $YXYxyxyX$     \\
    $1/5$ & $yXyXYxYxYX$   & $YxYxYXyXyX$   \\
    $2/5$ & $yXYxyXyxYX$   & $YxyXyxYXyX$   \\
    $3/5$ & $yxYXYxyXYX$   & $YXyxYXYxyX$   \\
    $4/5$ & $yxyxyXYXYX$   & $YXYXyxyxyX$   \\
    $1/6$ & $yXyXyxYxYxYX$ & $YxYxYxyXyXyX$ \\
    $5/6$ & $yxyxyxYXYXYX$ & $YXYXYxyxyxyX$ \\
    \bottomrule
  \end{tabular}
\end{table}

Riley~\cite{Riley1972} showed that if $ \mf{b}_{p/q} $ is the $2$-bridge link of slope $p/q $ then
\begin{displaymath}
  \pi_1(\mathbb{S}^3 \setminus \mf{b}_{p/q} ) = \langle x, y : W_{p/q}(x,y) = \id  \rangle
\end{displaymath}
where $ W_{p/q} $ is the Farey word and where the two generators are loops around the two bridges of the knot; the topological interpretation
is that the word $W_{p/q}$ represents a loop around the lower unknotting tunnel, again as shown in \zcref{fig:2bridge_braided}. We generalise
his work to describe the representations of $\mf{b}_{p/q}$ into $ \PSL(2,\C) $ so that the two generators are sent to elliptics.

Let $F_2=\langle x,y\rangle$ be the free group. We prove the following generalisation of Theorem~2 of Riley~\cite{Riley1972}.

\begin{thm}\label{thm:main}
  Let $p$ and $q$ be coprime integers with $q>0$, let $\mf{b}_{p/q}$ be the two-bridge link of slope $p/q$, and let
  $\Gamma_{p/q}=\langle x,y : W_{p/q}(x,y)=\id \rangle$ be the presentation of
  $\pi_1(\mathbb{S}^3\setminus \mf{b}_{p/q})$ in which $W_{p/q}$ is the Farey word of slope $p/q$. Let
  $\alpha,\beta\in\C^*$ and $\rho\in\C$, and let $\psi:F_2\to\SL(2,\C)$ be the homomorphism with
  \begin{equation}\label{eq:rho}
    \psi(x)=\begin{pmatrix}\alpha&1\\ 0&\alpha^{-1}\end{pmatrix},\qquad
    \psi(y)=\begin{pmatrix}\beta&0\\ \rho&\beta^{-1}\end{pmatrix}.
  \end{equation}
  If $q$ is odd, assume that $\alpha+\alpha^{-1}=\beta+\beta^{-1}$. Assume that the pair $(\psi(x),\psi(y))$ is
  irreducible, that is, $\tr\,[\psi(x),\psi(y)]\neq2$, or equivalently
  \begin{equation}\label{eq:irred}
    \rho\Bigl(\rho+\alpha\beta+\frac1{\alpha\beta}-\frac{\alpha}{\beta}-\frac{\beta}{\alpha}\Bigr)\neq0 .
  \end{equation}
  Then the following statements are equivalent:
  \begin{enumerate}
    \item the homomorphism $\psi$ induces a homomorphism $\Gamma_{p/q}\to\SL(2,\C)$;
    \item $\psi(W_{p/q})=I$;
    \item $\tr\psi(W_{p/q})=2$.
  \end{enumerate}
\end{thm}

\begin{lem}\label{lem:word}
  Let $p$ and $q$ be coprime integers with $q>0$, and let $R=R_{p/q}$ and $A$ be the words of \zcref{defn:word-conventions}.
  Let $\theta$ be the automorphism of $F_2$ defined by
  \begin{displaymath}
    \bigl(\theta(x),\theta(y)\bigr)=
    \begin{cases}
      (x^{-1},y^{-1}), & q\;\text{even},                 \\
      (y,x),           & p,q\;\text{odd},                \\
      (y^{-1},x^{-1}), & q\;\text{odd},\ p\;\text{even}.
    \end{cases}
  \end{displaymath}
  Then $\theta^2=\id$ and
  \[
    \theta(R)=R^{-1},\qquad \theta(A)=x^{-1},\qquad \theta(x)=A^{-1}.
  \]
\end{lem}
\begin{proof}
  In each of the three cases $\theta^2$ fixes $x$ and $y$, so $\theta^2=\id$. By \zcref{defn:word-conventions}, $A=x$ if $q$ is
  even, $A=y^{-1}$ if $p$ and $q$ are odd, and $A=y$ if $q$ is odd and $p$ is even; in each case the definition of $\theta$
  gives $\theta(A)=x^{-1}$ and $\theta(x)=A^{-1}$.

  Write $R=\ell_1\ell_2\cdots\ell_{q-1}$, where $\ell_j=y^{\varepsilon_j}$ for odd $j$ and $\ell_j=x^{\varepsilon_j}$ for even $j$.
  The $j$-th letter of $R^{-1}$ is $\ell_{q-j}^{-1}$, so the identity $\theta(R)=R^{-1}$ is equivalent to
  \begin{equation}\label{eq:theta-letters}
    \theta(\ell_j)=\ell_{q-j}^{-1}\qquad(1\leq j\leq q-1).
  \end{equation}
  For $1\leq j\leq q-1$ the number $jp/q$ is not an integer, hence
  $\lfloor(q-j)p/q\rfloor=p-1-\lfloor jp/q\rfloor$ and
  \begin{displaymath}
    \varepsilon_{q-j}=(-1)^{(q-j)+1+\lfloor(q-j)p/q\rfloor}=(-1)^{p+q+1}\,\varepsilon_j .
  \end{displaymath}

  If $q$ is even, then $p$ is odd, $\varepsilon_{q-j}=\varepsilon_j$, and $j$ and $q-j$ have the same parity; hence
  $\ell_{q-j}=\ell_j$ and $\theta(\ell_j)=\ell_j^{-1}=\ell_{q-j}^{-1}$.

  If $p$ and $q$ are odd, then $\varepsilon_{q-j}=-\varepsilon_j$, and $j$ and $q-j$ have opposite parity. For odd $j$,
  $\theta(\ell_j) = \theta(y)^{\varepsilon_j} = x^{\varepsilon_j} = x^{-\varepsilon_{q-j}} = \ell_{q-j}^{-1}$; for even $j$,
  $\theta(\ell_j) = \theta(x)^{\varepsilon_j} = y^{\varepsilon_j} = y^{-\varepsilon_{q-j}} = \ell_{q-j}^{-1}$.

  If $q$ is odd and $p$ is even, then $\varepsilon_{q-j}=\varepsilon_j$, and $j$ and $q-j$ have opposite parity. For odd $j$,
  $\theta(\ell_j) = \theta(y)^{\varepsilon_j} = x^{-\varepsilon_j} = x^{-\varepsilon_{q-j}} = \ell_{q-j}^{-1}$; for even $j$,
  $\theta(\ell_j) = \theta(x)^{\varepsilon_j} = y^{-\varepsilon_j} = y^{-\varepsilon_{q-j}} = \ell_{q-j}^{-1}$.

  This proves \eqref{eq:theta-letters} in all cases.
\end{proof}

\begin{lem}\label{lem:S}
  Assume \eqref{eq:irred}, and $\tr\psi(x)=\tr\psi(y)$ if $q$ is odd.  Then there is $S\in\GL(2,\C)$
  with
  \[
  S \psi(g) S^{-1}=\psi(\theta(g))\quad(g\in F_2),\qquad \tr S=0 .
  \]
\end{lem}

\begin{proof}
  Put $a=\tr\psi(x)$, $b=\tr\psi(y)$, $c_0=\tr\psi(xy)$.  In $\SL(2,\C)$ we have
  $\tr(g^{-1}h^{-1})=\tr(hg)=\tr(gh)$.  Hence the pair $(\psi\theta(x),\psi\theta(y))$ has trace triple
  $(a,b,c_0)$ if $q$ is even and $(b,a,c_0)$ otherwise; since $a=b$ for $q$ odd, the triple is always $(a,b,c_0)$.
  This pair generates $\psi(F_2)$, so it is irreducible. By \zcref{prp:marked-traces}, irreducible pairs in $\SL(2,\C)$
  with the same trace triple are conjugate.

  This gives $S$, unique up to a scalar factor, since a matrix commuting with the irreducible group
  $\psi(F_2)$ is scalar.  Each of the three maps in \zcref{lem:word} squares to the identity on
  $x$ and $y$, so $\theta^2=\id $.  Hence $S^2$ conjugates $\psi(g)$ to $\psi(\theta^2 g)=\psi(g)$,
  that is, $S^2$ commutes with $\psi(F_2)$, and so $S^2=c I$ with $c\neq0$: $S$ is an involution
  in $\mathrm{PGL}(2,\C)$.  If $S$ were scalar, then $\psi(\theta(x))=\psi(x)$, that is, $x^{-1}=x$,
  or $y=x$, or $y^{-1}=x$ in $\SL(2,\C)$, and each of these contradicts irreducibility.
  So $S$ is not scalar, its eigenvalues are $\pm\sqrt c$, and $\tr S=0$.
\end{proof}

\begin{lem}\label{lem:key}
  Let $S\in\GL(2,\C)$ with $\tr S=0$, and put $c=-\det S\neq0$, so that $S^2=cI$.
  Let $r,a,b\in\SL(2,\C)$ satisfy
  \[
  SrS^{-1}=r^{-1},\qquad SaS^{-1}=b^{-1},\qquad SbS^{-1}=a^{-1},
  \]
  and put $W=r a r^{-1}b^{-1}$.  Then $ra-br=\lambda S$ for some $\lambda\in\C$, and
  \[
  \tr W-2=\lambda^2c .
  \]
  In particular, $\tr W=2$ if and only if $W=I$.
\end{lem}

\begin{proof}
  For $g\in\SL(2,\C)$ we have $g^{-1}=\adj g=(\tr g)I-g$; the map $\adj$ is linear and
  $\adj(gh)=\adj(h)\adj(g)$.  Put $C=ra-br$.  Then
  \[
  SCS^{-1}=r^{-1}b^{-1}-a^{-1}r^{-1}=\adj(br)-\adj(ra)=-\adj(C)=C-(\tr C) I .
  \]
  Taking traces gives $\tr C=0$, hence $SCS^{-1}=C$.  The matrix $S$ is not scalar, so its centraliser is
  $\C I\oplus\C S$; thus $C=\mu I+\lambda S$, and $\tr C=\tr S=0$ forces $\mu=0$.
  Now $W-I=(ra-br) r^{-1}b^{-1}=C r^{-1}b^{-1}$, so
  \[
  2-\tr W=\det(W-I)=\det C=\lambda^2\det S=-\lambda^2c .
  \]
  As $c\neq0$: $\tr W=2$ iff $\lambda=0$ iff $C=0$ iff $W=I$.
\end{proof}

\begin{proof}[Proof of Theorem~\ref{thm:main}]
  Since $\Gamma_{p/q}=F_2/\langle\!\langle W_{p/q}\rangle\!\rangle$, statements (1) and (2) are equivalent.
  Put $r=\psi(R)$, $m=\psi(A)$ and $n=\psi(x)$, so that $\psi(W_{p/q})=r m r^{-1}n^{-1}$, and let $S$ be as in
  Lemma~\ref{lem:S}.  By Lemma~\ref{lem:word},
  \begin{gather*}
    SrS^{-1}=\psi(\theta R)=r^{-1},\qquad SmS^{-1}=\psi(\theta A)=n^{-1},\\
    SnS^{-1}=\psi(\theta x)=m^{-1}.
  \end{gather*}
  By Lemma~\ref{lem:key}, applied to $(r,m,n)$ in place of $(r,a,b)$, statements (2) and (3) are equivalent.
\end{proof}

\begin{rem}\label{rem:formula}
  By Lemma~\ref{lem:key}, $\tr\psi(W_{p/q})-2=\lambda^2c$.  Let $\Delta=\tr\,[\psi(x),\psi(y)]-2$, which is the
  left side of \eqref{eq:irred}.  For $q$ even one may take
  \[
    S=\begin{pmatrix} \rho&-(\beta-\beta^{-1})\\ -\rho(\alpha-\alpha^{-1})&-\rho\end{pmatrix},
  \]
  which satisfies $S\psi(x)=\psi(x)^{-1}S$, $S\psi(y)=\psi(y)^{-1}S$, $S^2=\Delta I$ and $\det S=-\Delta$
  (so $\det S\neq0$ is exactly condition \eqref{eq:irred}).  Here $A=x$, and comparing the upper-left entries
  of $\psi(R)\psi(x)-\psi(x)\psi(R)=\lambda S$ gives $\lambda=-R_{21}/\rho$, where $R_{21}$ is the lower-left
  entry of $\psi(R)$.  Hence
  \[
    \tr\psi(W_{p/q})=2+\frac{R_{21}^{2}}{\rho^{2}}\,\Delta\qquad(q\;\text{even}).
  \]
\end{rem}

\begin{rem}
  (a) For $q$ odd the hypothesis $\tr\psi(x)=\tr\psi(y)$ is necessary: if $\psi(W_{p/q})=I$ then
  $\psi(x)=r\,\psi(A)\,r^{-1}$, where $r=\psi(R)$, is conjugate to $\psi(y)^{\pm1}$, whereas for unequal traces
  $\tr\psi(W_{p/q})=2$ can have irreducible solutions with $\psi(W_{p/q})\neq I$
  (trefoil, $p/q=1/3$, $(\alpha,\beta)=(2,3)$).

  (b) In $\PSL(2,\C)$ one also has the extension $\psi(W_{p/q})=-I$, which forces $\tr\psi(x)=0$, i.e.\ $\alpha^2=-1$.
  So for $\alpha^2\neq-1$ the theorem holds verbatim in $\PSL(2,\C)$, and for $\alpha^2=-1$ it is to be read for the lift \eqref{eq:rho}
  (e.g.\ $W_{1/2}=yxYX$, $\alpha=\beta=i$, $\rho=2$).
\end{rem}

We refer to Chesebro~\cite{chesebro} for more detailed discussion of $2$-bridge link representations.

\section{The Farey polynomials}
The matrices $X,Y_\rho$ are those of \eqref{abgens}; in the abstract word definition below they are substituted for
$x,y$, respectively. As in \zcref{sec:slices} we write $\alpha=e^{i\pi/a}$, $\beta=e^{i\pi/b}$ and
$c=4\sin(\pi/a)\sin(\pi/b)$, with $\pi/\infty=0$.

\begin{defn}
  The \df{Farey polynomial} of slope $p/q$, for groups with generator orders $ a $ and $ b $, is the polynomial
  \begin{equation}\label{fareypoly}
    \Phi_{p/q}^{a,b}(\rho) = \tr W_{p/q}^{a,b}(\rho).
  \end{equation}
\end{defn}
A few Farey polynomials are listed in \zcref{tab:fareys}.
\begin{table}
  \centering
  \caption{Farey polynomials for small $ q $.\label{tab:fareys}}
  \begin{tabular}[h]{rl}
    \toprule
    $p/q$ & $\Phi^{a,b}_{p/q}(\rho)$                                                                                                                                                                                                                                                                                              \\\midrule
    $0/1$ & $ \frac\alpha\beta + \frac\beta\alpha - \rho$                                                                                                                                                                                                                                                                         \\
    $1/1$ & $\alpha\beta + \frac{1}{\alpha\beta} +\rho$                                                                                                                                                                                                                                                                           \\
    $1/2$ & $2 + \left(\alpha\beta -\frac\alpha\beta - \frac\beta\alpha + \frac{1}{\alpha\beta}\right)\rho + \rho^2$                                                                                                                                                                                                                 \\
    $1/3$ & $\begin{aligned}[t]\frac{1}{\alpha\beta} + \alpha\beta &+ \left( 3 -\frac{1}{\alpha^2} - \alpha^2 - \frac{1}{\beta^2} - \beta^2 + \frac{\alpha^2}{\beta^2} + \frac{\beta^2}{\alpha^2} \right)\rho\\&+ \left(\alpha\beta -2\frac\alpha\beta - 2\frac\beta\alpha + \frac{1}{\alpha\beta}\right)\rho^2 + \rho^3 \end{aligned}$ \\
    $2/3$ & $\begin{aligned}[t]\frac\alpha\beta + \frac\beta\alpha &+ \left(-3 + \alpha^2 + \frac{1}{\alpha^2}  - \frac{1}{\alpha^2 \beta^2} - \alpha^2 \beta^2 + \beta^2 + \frac{1}{\beta^2}\right)\rho\\&+ \left(-2 \alpha \beta -\frac{2}{\alpha\beta} + \frac\alpha\beta + \frac\beta\alpha\right)\rho^2 - \rho^3\end{aligned}$     \\
   \bottomrule
  \end{tabular}
\end{table}

The polynomial records the trace of the chosen matrix lift. Its geometric interpretation is that it roughly measures
the hyperbolic length of the corresponding Farey curve on the four-marked sphere, so long as $ \rho $ lies on a
so-called `geometric component' of $ (\Phi_{p/q}^{a,b})^{-1}( (-\infty,-2) ) $. More precisely:

\begin{defn}\label{defn:trlen}
  Let $f\in\PSL(2,\C)$ be loxodromic. The \df{complex translation length}
  $\trlen f$\index{trlen@$\trlen$|see {complex translation length}} of $f$ is the element of $\C/2\pi i\Z$
  determined by
  \begin{displaymath}
    \tr^2f=4\cosh^2\!\bigl(\trlen(f)/2\bigr),\qquad
    \Re\trlen(f)>0.
  \end{displaymath}
  The real part of $\trlen f$ is the hyperbolic translation length of $f$, and the imaginary part of $\trlen f$,
  which is defined modulo $2\pi$, is the rotation angle of $f$~\cite[\S IV.2]{fenchel}.
\end{defn}
The complex translation length is defined only modulo $2\pi i$. In \zcref{sec:irrational-pleating} we need a holomorphic
function of $\rho$ whose value is a representative of $\trlen W_{p/q}(X,Y_\rho)$, so we must choose a branch on a
specified domain of parameters; this is done in \zcref{lem:branch-normalisation}.

When $W_{p/q}(X,Y_\rho)$ is loxodromic, its trace determines
its complex translation length. For $3\leq a\leq b\leq\infty$
and reduced $0<p/q<1$, we call the two conjugate pleating rays
of \zcref{thm:pleating_ray_structure} the
\df[geometric component]{geometric components} of
$(\Phi^{a,b}_{p/q})^{-1}((-\infty,-2))$. For $p/q=0,1$ each
polynomial gives just one real ray (\zcref{prp:fuchsian-rays}).

We may deduce various symmetries of the Farey polynomials:
\begin{prp}\label{prp:farey_symmetries}
  Let $ p/q \in \Q $ and $ n \in \Z $. Then, for all $\rho\in\C$:
  \begin{enumerate}
    \item $ \Phi^{a,b}_{n-p/q}(\rho) = \Phi^{a,b}_{n+p/q}(\rho) $;
    \item if $ n $ is even, then $ \Phi^{a,b}_{n+p/q}(\rho) = \Phi^{a,b}_{p/q}(\rho) $, and if $ n $ is odd, then
          $ \Phi^{a,b}_{n+p/q}(\rho) = \Phi^{a,b}_{p/q}(c-\rho) $.
  \end{enumerate}
\end{prp}
These trace symmetries are established in~\cite[Proposition~2.6]{ems22b}. The identity
\begin{displaymath}
  c=\alpha\beta^{-1}+\beta\alpha^{-1}-\alpha\beta-\alpha^{-1}\beta^{-1}
\end{displaymath}
shows that the symmetry $\rho\mapsto c-\rho$ exchanges the polynomials $\Phi^{a,b}_{0/1}$ and $\Phi^{a,b}_{1/1}$
of \zcref{tab:fareys}.
These trace symmetries are established in~\cite[Proposition~2.6]{ems22b}.

If $ p/q $ and $ r/s $ are reduced fractions with $ \abs{ps-qr} = 1 $, then we say that $p/q$ and $r/s$ are
\df{Farey neighbours}, and we define the \df{Farey sum} and the \df{Farey difference} of $p/q$ and $r/s$ by
\begin{displaymath}
  (p/q) \oplus (r/s) = (p+r)/(q+s),\qquad (p/q)\ominus(r/s)=(p-r)/(q-s).
\end{displaymath}
Here a fraction with negative denominator is rewritten with positive denominator, and $1/0=-1/0$; we put
$W_{1/0}=\id$, so that $\Phi^{a,b}_{1/0}=2$.

These operations are fundamental to the structure of the space of
$2$-bridge link representations. For instance, $ p/q $ and $ r/s $ are Farey neighbours if and only if the
corresponding curves have geometric intersection number $2$. This is the standard identification of the curve graph of
the four-punctured sphere with the Farey graph; see \cite[Section~2]{Minsky2000}. Define a simplicial complex from this
relation; this complex is two-dimensional and the maximal simplices are triples of curves with mutual geometric
intersection number $2$. The one-skeleton is the \df{Farey graph}; its dual is the trivalent \df{Farey tree}, and the
two simplices containing $ p/q $ and $ r/s $ are obtained by adjoining either $ (p/q) \oplus (r/s) $ or $ (p/q) \ominus (r/s) $. The triples of Farey polynomials in adjacent simplices are related by a formula which we recall now from Theorem~4.4
of~\cite{ems22b}.

\begin{thm}\label{recursion}
  Let $2\leq a\leq b\leq\infty$, and let $p/q,r/s\in\Q$ be Farey neighbours with $q,s\geq1$. Then the following
  identities of polynomials in $\rho$ hold.
  \begin{enumerate}
    \item If $q+s$ is even, then
          \begin{displaymath}
            \Phi^{a,b}_{p/q}\Phi^{a,b}_{r/s}+\Phi^{a,b}_{p/q\oplus r/s}+\Phi^{a,b}_{p/q\ominus r/s}
              =4\cos^2\frac{\pi}{a}+4\cos^2\frac{\pi}{b}.
          \end{displaymath}
    \item If $q+s$ is odd, then
          \begin{displaymath}
            \Phi^{a,b}_{p/q}\Phi^{a,b}_{r/s}+\Phi^{a,b}_{p/q\oplus r/s}+\Phi^{a,b}_{p/q\ominus r/s}
              =8\cos\frac{\pi}{a}\cos\frac{\pi}{b}.
          \end{displaymath}
  \end{enumerate}
\end{thm}
The right sides in \zcref{recursion} are $\tr^2X+\tr^2Y_\rho$ and $2\tr X\tr Y_\rho$ respectively. In this form the
two identities are purely algebraic and hold for arbitrary $\alpha,\beta\in\C^*$ in \eqref{abgens}.

\begin{lem}\label{lem:leading-coefficient}
  For reduced $p/q\in[0,1]$ the Farey polynomial $\Phi^{a,b}_{p/q}$ has degree
  $q$ in $\rho$ and leading coefficient $(-1)^{p+1}$.
\end{lem}
\begin{proof}
  From \eqref{abgens}, $\Phi_{0/1}(\rho)=\tr(Y_\rho^{-1}X)=2\cos(A-B)-\rho$ and
  $\Phi_{1/1}(\rho)=\tr(Y_\rho X)=2\cos(A+B)+\rho$, of degree $1$ with leading
  coefficients $-1=(-1)^{0+1}$ and $+1=(-1)^{1+1}$;  and $W_{1/0}=1$, so
  $\Phi_{1/0}=2$ has degree $0$.  Let $p/q\in(0,1)$ have Farey parents
  $r_1/s_1<p/q<r_2/s_2$, so that $p=r_1+r_2$, $q=s_1+s_2$ and
  $(r_1/s_1)\ominus(r_2/s_2)=(r_2-r_1)/(s_2-s_1)$ is the third vertex of a
  Farey triangle, a reduced fraction in $[0,1]$ or $1/0$, of denominator
  $\abs{s_2-s_1}<q$.  By \zcref{recursion},
  $\Phi_{p/q}=C-\Phi_{r_1/s_1}\Phi_{r_2/s_2}-\Phi_{(r_2-r_1)/(s_2-s_1)}$ with $C$
  a constant, and by induction on $q$ the product has degree $s_1+s_2=q$ with
  leading coefficient $(-1)^{r_1+1}(-1)^{r_2+1}=(-1)^{p}$, while the last term
  has smaller degree.  Hence $\Phi_{p/q}$ has degree $q$ and leading
  coefficient $-(-1)^p=(-1)^{p+1}$.
\end{proof}

\begin{lem}\label{lem:farey-infinite-order}
  For every reduced $p/q$ with $q\geq1$, the Farey word $W_{p/q}$ has infinite order in
  $C_a*C_b$. Consequently, in any discrete faithful representation of
  $C_a*C_b$ the image of $W_{p/q}$ is loxodromic or parabolic; it is
  neither elliptic nor $\pm I$.
\end{lem}
\begin{proof}
  By the torsion theorem for free products~\cite[Corollary~1 to Proposition~I.1.2]{serreT}, every element of finite order is
  conjugate into one of the factors so its cyclically reduced form has syllable length one.  We check
  that $W_{p/q}$ has cyclically reduced syllable length $2q$. By \zcref{defn:word-conventions}, $R_{p/q}$ is an alternating word
  $y^{\varepsilon_1}x^{\varepsilon_2}y^{\varepsilon_3}\cdots$ of $q-1$ letters,
  so its last letter is a $y$ when $q$ is even and an $x$ when $q$ is odd;  in
  the two cases $A$ is $x$, respectively $y^{\pm1}$.  Hence $R_{p/q}A$
  alternates, and since $R_{p/q}^{-1}$ begins with the inverse of the last
  letter of $R_{p/q}$ and ends with a $y^{\mp1}$, the whole word
  $W_{p/q}=R_{p/q}AR_{p/q}^{-1}x^{-1}$ alternates between $x^{\pm1}$ and
  $y^{\pm1}$ and has $(q-1)+1+(q-1)+1=2q$ letters.  Every exponent is $\pm1$
  and $a,b\geq2$, so every letter is nontrivial in its factor and the word is
  reduced.  For $q\geq2$ it begins with a $y$ and ends with $x^{-1}$, so it is
  also cyclically reduced;  for $q=1$ it is $W_{0/1}=yx^{-1}$ or
  $W_{1/1}=y^{-1}x^{-1}$, again cyclically reduced of syllable length two.
  Thus $W_{p/q}$ is cyclically reduced of syllable length $2q\geq2$, so it has
  infinite order in $C_a*C_b$ and is not conjugate into $\langle x\rangle$ or
  $\langle y\rangle$.  In a discrete group an elliptic element, and $\pm I$,
  have finite order, which gives the second assertion.
\end{proof}

The Farey graph admits a natural embedding into $ \mathbb{H}^2 $, by taking the vertices to be the elements of
$\hat{\Q} \subset \partial \mathbb{H}^2 $ and by taking the edges to be hyperbolic geodesics. This \df{Farey
triangulation} of $ \mathbb{H}^2 $ will be denoted by $ \mc{D} $; see~\cite[Section~2]{Minsky2000}.

\section{Curve coding in a Riley orbifold}\label{sec:geodesic_coding}
In discussing the coordinate system on $ \mathcal{R}^{\infty,\infty} $ introduced in~\cite{keen94} and in generalising
this to the case where we allow elliptic generators, it is necessary to be able to easily connect elements of the group
$ \Gamma_\rho^{a,b} $ to geodesics on the surface $ \Omega(\Gamma_\rho^{a,b})/\Gamma_\rho^{a,b} $. The basic ideas are
well known and date back to the developments of Dehn's algorithm on surfaces (see for instance Chapter~6
of~\cite{stillwell}) via the work of Birman and Series~\cite{seriesESH} on geodesic coding on hyperbolic surfaces. Our
treatment below also draws from a similar discussion for the moduli space of once-punctured tori in Chapter~1
of~\cite{akiyoshi}. All of the results which we give below appear, in the parabolic case, in~\cite{keen94} with some
corrections in~\cite{komoriseries98}.

The connection to the results earlier in this chapter is that the complement of the $2$-bridge link $ \mf{b}_{p/q} $
is obtained by taking a genus two handlebody $ \mc{H} $, with marked handle cores $X$ and $Y$ homotopic to curves on the boundary $ \partial \mc{H} $,
and then gluing a $2$-handle to $ \mc{H} $ along the curve of slope $ p/q $ (to be defined in a moment) on the four-holed sphere $ \partial \mc{H} \setminus (X \cup Y) $.

\begin{figure}
  \centering
  \includegraphics[width=.4\textwidth]{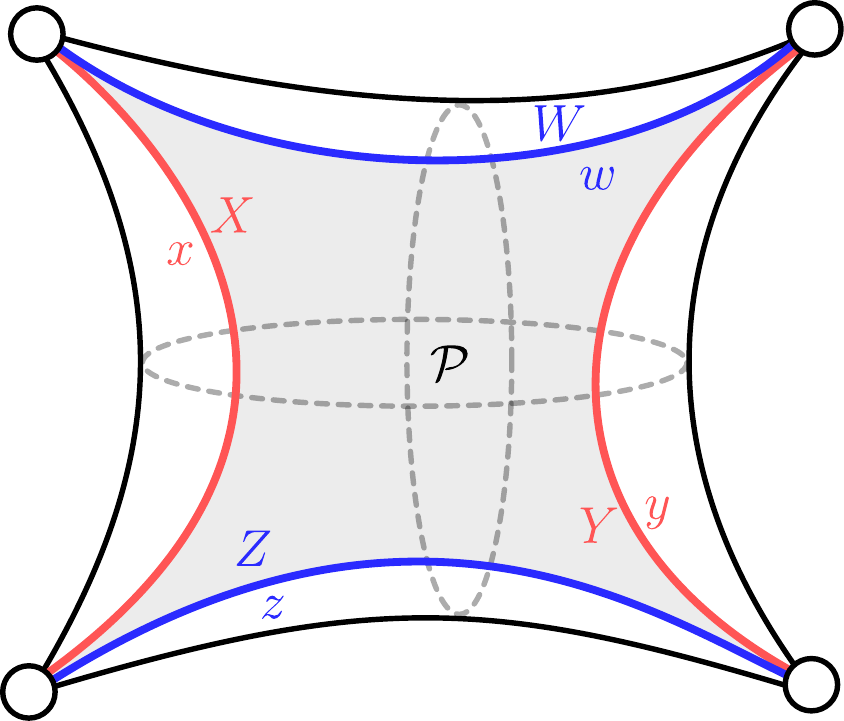}
  \caption{A labelled ideal quadrilateral on the 4-marked sphere.\label{fig:sph_marking}}
\end{figure}

Draw an ideal quadrilateral $ \mathcal{P} $ on the $4$-marked sphere $ S_{0,4} $, as in \zcref{fig:sph_marking}; $ \mathcal{P} $
defines a polygonal complex on $ S_{0,4} $ with two faces. In the figure, we have labelled each face-edge
pair so that every edge is labelled with a single letter in a different case on each face; this is done compatibly, so
on one face the edges are labelled $ X, Y, W, Z $ and on the other $ x, y, w, z $. Let $ \alpha $ be a
non-boundary-parallel curve on $ S_{0,4} $ (so $ S_{0,4} \setminus \alpha $ is (topologically) a disjoint union of two
twice-marked discs); there is a unique geodesic of minimal length in the same homotopy class as $ \alpha $ (we denote
the set of all of these geodesics bounding pairs of marked points by $ C(S_{0,4} ) $~\cite[\S 1.2]{farb}). Let $ P $
be a point on this geodesic which lies in the interior of a face, and choose an orientation of the geodesic; now walk
along the geodesic from $ P $, writing down at every edge-crossing the label associated to the face you are entering.
The result is a word in the symbols $ \{X,x,Y,y,W,w,Z,z\} $.

Let $\rho\in\mc R^{a,b}$ and $\Gamma=\Gamma^{a,b}_\rho$. Use the free boundary
$S_{0,4}$ of the marked model $M[a,b]$ of \zcref{sec:marked-extension}, taking
paring circles as punctures. Let $\omega$ represent the boundary of the standard
separating disc. Cutting along the disc gives the two cyclic factors. Thus the
map from the orbifold fundamental group of $S_{0,4}$ to $\Gamma$ induced by
inclusion and the marking has kernel the normal closure of $\omega$, so
\begin{displaymath}
  \Gamma\simeq\pi_1(S_{0,4})/\langle\langle\omega\rangle\rangle
\end{displaymath}
(for $a\geq3$ this is proved in \zcref{lem:standard-core}). Every closed curve on $S_{0,4}$ which avoids the marked
points determines a conjugacy class in $\pi_1(S_{0,4})$, and hence a conjugacy class in $\Gamma$. Two closed curves
which are freely homotopic on $S_{0,4}$ determine the same conjugacy class in $\Gamma$. The converse is false: if
$\alpha$ is an essential simple closed curve on $S_{0,4}$ which is not homotopic to the compressible curve, then the
image of $\alpha$ under the Dehn twist about the compressible curve is not homotopic to $\alpha$ on $S_{0,4}$, but
determines the same conjugacy class in $\Gamma$ as $\alpha$. For $a\geq3$, \zcref{lem:farey-primitive} determines
which essential simple closed curves on $S_{0,4}$ determine the same conjugacy class in $\Gamma$ up to inversion.

Every edge of $\ms{P}$ has two labels, one for each of the two faces adjacent to the edge: a capital letter and the
corresponding lower case letter. Suppose that the labelling of $\ms{P}$ has been chosen such that the edge with labels
$X,x$ joins the two marked points of $S_{0,4}$ around which a small loop represents a conjugate of the matrix
$X^{\pm1}$ in $\Gamma$, and such that the edge with labels $Y,y$ joins the two marked points of $S_{0,4}$ around which
a small loop represents a conjugate of the matrix $Y_\rho^{\pm1}$ in $\Gamma$.

For a fixed $ \rho \in \mathcal{R}^{a,b} $, define a map $ \Word_{\ms{P}} : C(S_{0,4} ) \to \Gamma_\rho^{a,b} $ by
sending $(X,x,Y,y) \mapsto ((X^{a,b})^{-1},X^{a,b},(Y^{a,b}_\rho)^{-1},Y^{a,b}_\rho)$
, sending $ (W,w,Z,z) \mapsto
  (1,1,1,1) $, and then declaring the image of two concatenated words to be the product of the images of the adjoined
words.

Choose the two vertical edges so that, before deleting any arc, they cobound
disjoint discs with the corresponding arcs in the model ball. Orient the
meridians as in the marking. Crossings of these discs read the meridian letters.
As in \zcref{defn:word-conventions}, capitals denote inverses.

If the cutting sequence of $ \alpha \in C(S_{0,4} ) $ does not reduce to the identity under
$ \Word_{\ms{P}} $, then $ \Word_{\ms{P}}(\alpha) $ is the element of $ \Gamma $ that represents the homotopy class of
$ \alpha $. The exceptional class is that of the compression curve, which is killed by $ \Word_{\ms{P}} $.

We see therefore that $ \Word_{\ms{P}}(\alpha) $ is defined independently of $ \ms{P} $, and is defined up to cyclic
permutation in $ \Gamma $. We make a consistent choice of this permutation (this is equivalent to choosing a base-point
for $ \pi_1 $ and an orientation for each curve) below. We drop the $ \ms{P} $ from our notation.

\begin{rem}
  A finite-order generator is \df{primitive} when its rotation angle
  has the smallest positive magnitude in its cyclic subgroup.
  In the elliptic case, it really is necessary here for the chosen generators to be primitive. If $ X $ or $ Y $ is not
  primitive, then the corresponding cutting sequence does not represent a simple closed curve (it will go `around' one of the marked points too many times and intersect itself there).
\end{rem}

\begin{figure}
  \centering
  \includegraphics[width=0.5\textwidth]{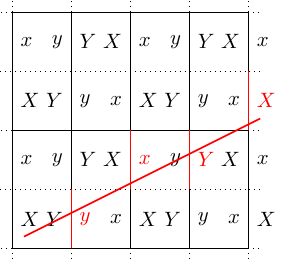}
  \caption[Topological cover of the 4-marked sphere induced by an ideal quadrilateral.]{Topological cover of the 4-marked sphere induced by the polygonal complex of \zcref{fig:sph_marking},
    together with (in red) a line segment of slope $ 1/2 $ which projects
    exactly onto a simple closed non-boundary-parallel curve on $ S_{0,4} $ and which allows us to read off from the red labels that $ \Word(1/2) = yxYX $.\label{fig:development}}
\end{figure}

We now enumerate simple closed non-boundary-parallel geodesics by $\hat{\Q}:=\Q\cup\{\infty\}$. The quotient of a torus
by its elliptic involution is a sphere with four branch points. Removing these points gives an unbranched double cover
of $S_{0,4}$ by a four-punctured torus. Lifting further to the plane with the corresponding lattice points removed
gives a planar topological covering. One way of seeing this more explicitly is to cut $S_{0,4}$ along three of the four
arcs in an ideal quadrilateral, giving a hexagon. This hexagon can be identified with the polygon in $ \R^2 $ with
vertex set
\begin{displaymath}
  \{(0,0),\, (0,1),\, (0,2),\, (1,2),\, (1,1),\, (1,0)\}
\end{displaymath}
labelling the edges of this hexagon according to the face-edge labelling on $ S_{0,4} $; then tessellate
$ \R^2 $ according to the induced edge pairing (e.g.\ the edge labelled $ X $ is glued to that labelled $ x $), as in \zcref{fig:development}. (We will not worry about
whether the vertices of the tiling are deleted or marked in any way: when we `lift' geodesics, they will always be lifted away from the vertex lattice.)

\begin{figure}
  \centering
  \includegraphics[width=.4\textwidth]{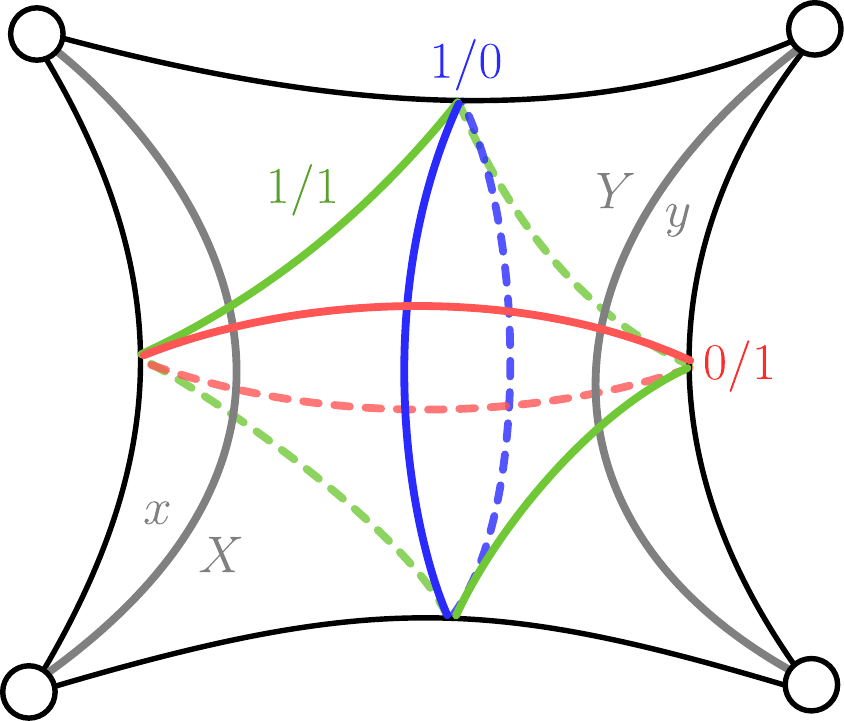}
  \caption[Three rational curves on the sphere.]
  {Three of the simplest rational curves on the sphere: $ \gamma(0/1) $, $ \gamma(1/1) $, and $ \gamma(1/0) $.\label{fig:three_curves}}
\end{figure}

Define now a map $ \gamma : \hat{\Q} \to C(S_{0,4}) $ as follows: if $ p/q \in \hat{\Q} $, then pick a point $ P \in (0,1)^2 $
such that the line $ L $ in $ \R^2 $ of slope $ p/q $ which passes through $ P $ does not hit any points of $ \Z^2 $;
then $ L $ projects down to a curve on $ S_{0,4} $ which bounds two marked points (namely, the curve with the
same cutting sequence on $ S_{0,4} $ as $ L $ has on the lifted grid) and there is a unique geodesic $ \gamma(p/q) $ in
$ C(S_{0,4}) $ in the same homotopy class; some examples are seen in \zcref{fig:three_curves}. Conversely, every simple
closed curve arises in this way. Indeed, the two lifts of an essential curve to the torus double cover have the same
primitive homology class up to sign. Choose a homology basis $\{A,B\}$ of the closed torus compatible with the picture,
so that this class is $pA+qB$, with $p,q$ coprime and with simultaneous sign change ignored. The resulting slope $p/q$
classifies the original curve. This homology calculation takes place on the torus, not on the four-marked sphere.

\begin{lem}\label{lem:cutting-word}
  Let $2\leq a\leq b\leq\infty$ with $b\geq3$, let $\rho\in\mc R^{a,b}$, and let $p$ and $q$ be coprime integers with
  $q\geq1$. For a suitable choice of the starting point and of the orientation of $\gamma(p/q)$,
  \begin{displaymath}
    \Word(\gamma(p/q))=W_{p/q}(X,Y_\rho),
  \end{displaymath}
  where $W_{p/q}$ is the Farey word of \zcref{defn:word-conventions}.
\end{lem}
\begin{proof}
  Put $L_i=x$ for even $i$ and $L_i=y$ for odd $i$. In the covering of \zcref{fig:development}, a crossing from left
  to right of the line $\{i\}\times\R$ between the heights $n$ and $n+1$ contributes the letter
  $L_i^{(-1)^{i+1+n}}$, and crossings of horizontal lines contribute the identity.

  Let $L$ be the line through $(0,\frac1{2q})$ of slope $p/q$. The line $L$ does not meet $\Z^2$. The covering group
  is generated by the half-turns about the points of $\Z^2$, and the stabiliser of $L$ in the covering group is
  generated by the translation by $(2q,2p)$. Hence $\gamma(p/q)$ is represented by the segment of $L$ which starts just
  to the right of $\{0\}\times\R$ and crosses the lines $\{i\}\times\R$ for $1\leq i\leq 2q$. The height of $L$ at
  $\{i\}\times\R$ is $\frac{ip}q+\frac1{2q}$, and the integer part of this height is $\lfloor ip/q\rfloor$. The word of
  the segment is therefore
  \begin{equation}\label{eq:cutting-word}
    L_1^{e_1}L_2^{e_2}\cdots L_{2q}^{e_{2q}},\qquad e_i=(-1)^{i+1+\lfloor ip/q\rfloor}.
  \end{equation}
  The first $q-1$ letters of \eqref{eq:cutting-word} form $R_{p/q}$. The letter with $i=q$ is $L_q^{(-1)^{q+1+p}}=A$,
  and the letter with $i=2q$ is $x^{-1}$. For $1\leq j\leq q-1$ we have
  $\lfloor(2q-j)p/q\rfloor=2p-1-\lfloor jp/q\rfloor$, so $e_{2q-j}=-e_j$, and $L_{2q-j}=L_j$; hence the letters with
  $q<i<2q$ form $R_{p/q}^{-1}$. The word \eqref{eq:cutting-word} is therefore $R_{p/q}AR_{p/q}^{-1}x^{-1}=W_{p/q}$.
\end{proof}

\section{Laminations and measures}\label{sec:laminations_on_s04}
We recall some basic definitions from Kapovich~\cite[Chapter~11]{kapovich} and Kleineidam and
Souto~\cite{kleineidamsouto03}.

\begin{defn}\label{defn:lamination}
  Let $S$ be a complete hyperbolic surface, possibly with cone points. A (geodesic) \df{lamination} on $S$ is a closed
  subset of $S$ which contains no cone point of $S$ and which is a union of pairwise disjoint simple complete geodesics,
  called \df{leaves}. The empty set is a lamination.
\end{defn}
A simple geodesic can pass through a cone point only if that cone point has order two, so the condition on cone points
is a restriction only for surfaces with cone points of order two.

Let $S$ be as in \zcref{defn:lamination} and let $\lambda$ be a lamination on $S$. Write $A_\lambda$ (for `arcs') for the
set of compact smooth arcs in $S$ which contain no cone point of $S$, which are transverse to $\lambda$, and which have
endpoints in $S\setminus\lambda$.
\begin{defn}\label{defn:transverse_measure}
  A \df{transverse measure} on $\lambda$ is a family $\mu=(\mu_\alpha)_{\alpha\in A_\lambda}$, where $\mu_\alpha$ is a
  finite Borel measure on $\alpha$, such that:
  \begin{itemize}
    \item for every $\alpha\in A_\lambda$ the support of $\mu_\alpha$ is $\alpha\inter\lambda$;
    \item if $\alpha,\alpha'\in A_\lambda$ and $\alpha'\subset\alpha$, then $\mu_{\alpha'}$ is the restriction of
          $\mu_\alpha$ to $\alpha'$;
    \item every holonomy map $h:B\to B'$ obtained by sliding along
          leaves between Borel subsets of $\alpha\cap\lambda$
          and $\alpha'\cap\lambda$ satisfies
          $h_*(\mu_\alpha|_B)=\mu_{\alpha'}|_{B'}$.
  \end{itemize}
  We write $\mu(\alpha)=\mu_\alpha(\alpha)$ for the total mass of $\mu_\alpha$. A \df{measured lamination} on $S$ is a
  lamination on $S$ equipped with a transverse measure. The space of measured laminations on $S$ is denoted $ \ML(S) $
  and comes equipped with the \df{weak topology}.\index{ML@$\ML(S)$|see {measured laminations}} We write $0$ for the
  empty lamination in $\ML(S)$. The group $\R_{>0}$ acts on $\ML(S)\setminus\{0\}$ by scaling the transverse measures,
  and the quotient of $\ML(S)\setminus\{0\}$ by this action is the space of \df{projective measured laminations},
  $ \PML(S) $.\index{PML@$\PML(S)$|see {projective measured laminations}} Write $\ML_0(S)$ for the set
  of \df[compactly supported measured laminations]{compactly supported} measured laminations on
  $S$,\index{ML0@$\ML_0(S)$|see {compactly supported measured laminations}} and $ \PML_0(S) $ for the image of
  $\ML_0(S)\setminus\{0\}$ in $\PML(S)$.
\end{defn}

Thurston observed that $\PML_0(S)$ compactifies $\Teich(S) $; we write $\overline{\Teich}^{\mathrm{Th.}}(S) $ for this
\df{Thurston compactification}, see \cite[Expos\'e 8]{FLP} and \cite[Theorem~3.19]{imayoshi_taniguchi}.\index{TeichTh@$\overline{\Teich}^{\mathrm{Th.}}(S)$|see {Thurston
compactification}}

Let $C(S)$ denote the simple closed geodesics with transverse counting measure.
Put $i(\alpha,\alpha)=0$ and $i(\alpha,\beta)=\abs{\alpha\inter\beta}$ for distinct
$\alpha,\beta\in C(S)$. Extend by weighted sums to multicurves $\mathcal{MC}(S)$.
The continuous, separately homogeneous extension
$i:\ML_0(S)\times\ML_0(S)\to\R$ is the \df{geometric intersection number}~\cite{bonahon86}.
\index{i@$i(\cdot,\cdot)$|see {geometric intersection number}}
Hyperbolic length extends continuously to a \df[length of measured lamination]{length}
function $\ell:\Teich(S)\times\ML_0(S)\to\R$ with $\ell(z,t\alpha)=t\ell(z,\alpha)$
for $t\geq0$. Normally
we write $ \ell_z(\gamma) := \ell(z,\gamma) $ for $ z \in \Teich(S) $.\index{l@$\ell_z(\gamma)$|see {length of measured lamination}}

We now recall some technical results on spaces of measured laminations.

\begin{defn}\label{hyp:cntcnvcore}
  Let $D\subset\C$ be a connected open set and let $z_0\in D$. A \df{holomorphic family of Kleinian groups with a
  distinguished component} over $(D,z_0)$ consists of the following data.
  \begin{enumerate}
    \item A finitely generated group $H$ and, for every $z\in D$, a faithful representation
          $\varphi_z:H\to\PSL(2,\C)$ with discrete image $G(z)=\varphi_z(H)$, such that $\Omega(G(z))\neq\emptyset$
          and such that $z\mapsto\varphi_z(h)$ is holomorphic on $D$ for every $h\in H$.
    \item For every $z\in D$ a quasiconformal homeomorphism $f_z:\hat\C\to\hat\C$, depending continuously on $z$,
          such that $f_{z_0}=\id$ and $f_z\circ\varphi_{z_0}(h)=\varphi_z(h)\circ f_z$ for all $h\in H$.
    \item A connected component $\Omega^*_{z_0}$ of $\Omega(G(z_0))$. For $z\in D$ we put
          $\Omega^*_z=f_z(\Omega^*_{z_0})$, which is a connected component of $\Omega(G(z))$, and we write $G^*(z)$ for
          the stabiliser of $\Omega^*_z$ in $G(z)$.
  \end{enumerate}
  For $z\in D$ we write $\Sigma_z$ for the quotient by $G^*(z)$ of the component of $\partial\hconv\Lambda(G(z))$
  which faces $\Omega^*_z$, with the following convention if $\Lambda(G(z))$ is contained in a round circle $C$. If
  $\Lambda(G(z))=C$, then $\partial\hconv\Lambda(G(z))$ is the two-sided hyperbolic plane spanned by $C$, and we use
  the side of this plane which faces $\Omega^*_z$. If $\Lambda(G(z))\subsetneq C$, then $\partial\hconv\Lambda(G(z))$
  is the double of the Nielsen region of $G(z)$, which is connected; in this case the bending measure of $\Sigma_z$
  is the measure which assigns the weight $\pi$ to each boundary geodesic of the Nielsen region.

  The \df{base surface} of the family is $S=\Omega^*_{z_0}/G^*(z_0)$. For $z\in D$ the \df{marking} of $\Sigma_z$ is
  the homotopy class of the map
  \begin{displaymath}
    m_z=r_z\circ\bar f_z:S\longrightarrow\Sigma_z,
  \end{displaymath}
  where $\bar f_z:S\to\Omega^*_z/G^*(z)$ is the homeomorphism induced by $f_z$ and
  $r_z:\Omega^*_z/G^*(z)\to\Sigma_z$ is the map induced by the nearest point retraction, which is homotopic to a
  homeomorphism~\cite{epsteinCH}. We use $m_z$ to transport the path metric of $\Sigma_z$ and the bending measure of
  $\Sigma_z$ to $S$; for $\nu\in\ML_0(S)$ we write $\ell_{\Sigma_z}(\nu)$ for the length of $\nu$ in the
  transported metric, and $\beta_z\in\ML_0(S)$ for the transported bending measure.
\end{defn}

\begin{rem}
  The conjugacies of \zcref{hyp:cntcnvcore}(2) are needed only locally here.
  For the slices they are constructed over discs in the proof of
  \zcref{thm:pl-continuity}. For
  every $z\in D$ the surfaces $\Omega^*_z/G^*(z)$ and $\Sigma_z$ have the same topological type, but the hyperbolic
  metric of $\Omega^*_z/G^*(z)$ and the path metric of $\Sigma_z$ are in general not isometric.
\end{rem}

In the following two theorems of Keen and Series~\cite[Section~4]{keenseriesCCHB}
we assume $H$ torsion-free. For the groups with torsion considered here, we
apply the theorems on the torsion-free cover and descend the invariant data
as in \zcref{sec:cont_pl}.
\begin{thm}\label{thm:mlcontinuity}
  Let $(\varphi_z,f_z,\Omega^*_z)_{z\in D}$ be a holomorphic family of Kleinian groups with a distinguished component
  over $(D,z_0)$, with base surface $S$ (\zcref{hyp:cntcnvcore}). Then the class in $\Teich(S)$ of the metric
  transported from $\Sigma_z$ by $m_z$ depends continuously on $z\in D$, and the map
  \[
    (z,\nu)\longmapsto\ell_{\Sigma_z}(\nu),
    \qquad D\times\ML_0(S)\longrightarrow[0,\infty),
  \]
  is continuous.
\end{thm}
\begin{thm}\label{thm:mlcontinuity2}
  Let $(\varphi_z,f_z,\Omega^*_z)_{z\in D}$ be a holomorphic family of Kleinian groups with a distinguished component
  over $(D,z_0)$, with base surface $S$ (\zcref{hyp:cntcnvcore}). Then the map $D\to\ML_0(S)$, $z\mapsto\beta_z$, is
  continuous.
\end{thm}

Slopes parametrize projective measured laminations on the topological four-marked sphere. An essential simple closed
curve separates the marked points into two pairs, since a curve surrounding only one marked point is peripheral.
\begin{thm}\label{thm:ml_correspondence}
  For the four-marked sphere the \df{slope} parametrisation is
  a homeomorphism
  \begin{displaymath}
    \gamma:\hat{\R}\longrightarrow\PML_0(S_{0,4}).
  \end{displaymath}
  For $p/q\in\hat\Q$ let $\gamma_{p/q}$ denote the simple closed
  curve of \zcref{sec:geodesic_coding} with transverse counting
  measure, so $\gamma(p/q)=[\gamma_{p/q}]$. For reduced
  $p/q,r/s\in\hat\Q$ with nonnegative denominators,
  \begin{displaymath}
    i(\gamma_{p/q}, \gamma_{r/s})=2\abs{ps-qr},
    \qquad i(\gamma_{p/q},\gamma_{1/0})=2q.
  \end{displaymath}
\end{thm}
\begin{proof}
  This is standard:  the slope description and the intersection formula follow
  from the corresponding statements on the torus
  \cite[\S1.2.2]{farb} by way of the natural bijection between the
  essential simple closed curves of $S_{0,4}$ and those of $T^2$
  \cite[\S2.2]{farb}. See also~\cite[Chapter~1]{akiyoshi}.
  For the extension, normalise the sum of the intersections with
  $\gamma_{0/1}$ and $\gamma_{1/0}$ to $2$. The resulting intersection
  with $\gamma_{r/s}$ is $2\abs{ps-qr}/(\abs p+q)$. These coordinates
  extend continuously and separate slopes. The result follows by
  compactness, density of weighted simple curves on this surface
  and determination by intersection numbers. We also write $\gamma(p/q)$
  for the curve itself when no projective class is intended.
\end{proof}

In the slope and pleating arguments on punctured surfaces we abbreviate
$\ML_0,\PML_0$ to $\ML,\PML$ unless otherwise indicated.

By \zcref{lem:cutting-word}, the composition of $\gamma:\hat\Q\to C(S_{0,4})$ and $\Word:C(S_{0,4})\to\Gamma^{a,b}_\rho$
sends $p/q\in\Q$ to $W_{p/q}(X,Y_\rho)$. We denote this composition by $W_{(\cdot)}$.
Observe that $ W_\infty = 1 $; this is
because we have chosen our marking so that this is the word corresponding to the unique compression disc boundary in
the $3$-orbifold bounded by $ S_{0,4} $.

%% file: sections/03-quasiconformal.tex
\chapter{Marked quasiconformal deformations}\label{sec:qcdefspace}
The main result of this chapter, \zcref{thm:one-deformation-space}, is that when $ 3 \leq a \leq b \leq \infty $,
$ \mc{R}^{a,b} $ has a single connected component which can be identified with the quasiconformal deformation space of
any of its elements. The difficulty is in extracting topological information about $ \IH^3/\Gamma^{a,b}_\rho $ for
$ \rho \in \mc{R}^{a,b} $, since \textit{a priori} we only have information about $ \Omega(\Gamma^{a,b}_\rho)/\Gamma^{a,b}_\rho$.

The first two sections, \zcref{sec:qcmaps} and \zcref{sec:elt}, cover background information before we begin
specifically studying the groups in $ \mc{R}^{a,b} $.

\section{Quasiconformal mappings}\label{sec:qcmaps}
The following version of the definition of quasiconformal map can be found in
\cite[Theorem~2.5.4]{astala_iwaniec_martin}.
\begin{defn}\label{defn:quasiconformal}
  Let $U$ and $V$ be domains in $\mathbb C$. A homeomorphism $f:U\to V$ is \df{quasiconformal} if the following three
  conditions hold.
  \begin{enumerate}
    \item The homeomorphism $f$ is orientation-preserving.
    \item The homeomorphism $f$ belongs to the Sobolev space $W^{1,2}_{\mathrm{loc}}(U)$: the distributional
          derivatives $\partial_z f$ and $\partial_{\bar z} f$ are functions which are square-integrable on every
          compact subset of $U$.
    \item There is a measurable function $\mu_f:U\to\mathbb C$ with $\norm{\mu_f}_\infty<1$ such that the
          \df{Beltrami equation}
          \begin{displaymath}
            \partial_{\bar z} f(z) =\mu_f(z)\, \partial_z f(z)
          \end{displaymath}
          holds for almost every $z\in U$.
  \end{enumerate}
  The function $\mu_f$ is the \df{Beltrami coefficient} of $f$; the function $\mu_f$ is determined by $f$ up to a set of
  measure zero, because $\partial_z f\neq 0$ almost everywhere on $U$ \cite[Theorem~5.3.2 ff.]{astala_iwaniec_martin}.
  The \df{maximal dilatation} of $f$ is
  \begin{displaymath}
    K(f)=\frac{1+\norm{\mu_f}_\infty}{1-\norm{\mu_f}_\infty}.
  \end{displaymath}
  For $K\geq 1$, the homeomorphism $f$ is \df{$K$-quasiconformal} if $K(f)\leq K$.
\end{defn}

The same definitions apply on Riemann surfaces using local conformal coordinates; at infinity one uses reciprocal coordinates in both domain and range as appropriate.

The following \df{normalised measurable Riemann mapping theorem} is proved in
\cite[Theorem~5.3.4]{astala_iwaniec_martin} but is originally due to Ahlfors and Bers~\cite{ahlforsbers}.
\begin{thm}\label{existthm}
  Let $\mu$ be a measurable Beltrami coefficient on the sphere with
  $\norm{\mu}_\infty<1$. There is a unique quasiconformal solution fixing
  $0,1,\infty$. On a domain $U$, two homeomorphic solutions $f,g$
  with the same coefficient differ by a conformal postcomposition
  $\Psi:f(U)\to g(U)$, so $g=\Psi\circ f$.

  If a family $\mu_\eta$, $\eta\in\mathbb D=\{\abs{\eta}<1\}$, depends holomorphically on $\eta$ as an $L^\infty$-valued
  function, with norm bounded below $1$ on compact parameter subsets, then the normalised sphere solutions $f^\eta(z)$
  depend holomorphically on $\eta$ for each fixed $z$.
\end{thm}

If $\mu$ is a measurable Beltrami coefficient on a domain $U$ with $\norm{\mu}_\infty<1$, then the
extension of $\mu$ by zero to $\widehat{\mathbb C}\setminus U$ has a normalised sphere solution, and
the restriction of this solution to $U$ solves the Beltrami equation on $U$.

\begin{lem}\label{compact}
  If $f:U\to V$ and $g:V\to W$ are quasiconformal, then
  \begin{displaymath}
    K(f^{-1})=K(f),\qquad K(g\circ f)\le K(g)K(f).
  \end{displaymath}
  For fixed $K$, sphere homeomorphisms with dilatation at most $K$ fixing $0,1,\infty$ form a compact family in the
  uniform spherical topology. \qed
\end{lem}
(The fixed bound on $K$ and a nondegenerate normalisation are essential.)

\begin{prp}\label{prp:invariant-beltrami}
  Let $\Gamma$ be Kleinian and $f$ a quasiconformal sphere homeomorphism.
  Then $f\Gamma f^{-1}$ is a M\"obius group if and only if
  \begin{equation}\label{autgamma}
    \mu_f(\gamma z)\frac{\overline{\gamma'(z)}}{\gamma'(z)}
    =\mu_f(z)\quad\text{a.e., for every }\gamma\in\Gamma.
  \end{equation}
  In that case $f\Gamma f^{-1}$ is a Kleinian group.
\end{prp}
\begin{proof}
  If $f\gamma=\hat\gamma f$ with $\hat\gamma$ M\"obius, comparison of
  Beltrami coefficients gives \eqref{autgamma}. Conversely, that equality
  says $f\gamma$ and $f$ have the same coefficient, so uniqueness up to
  conformal postcomposition gives $f\gamma=\hat\gamma f$.
  The conformal sphere map $\hat\gamma=f\gamma f^{-1}$ is M\"obius.
  Conjugation is a homeomorphism of the sphere-homeomorphism group, so
  it preserves discreteness; it also preserves non-elementarity.
\end{proof}

\section{The ending lamination theorem}\label{sec:elt}
The classification of geometrically finite groups (in the sense of giving a complete characterisation of parameters for
their deformations) was given by Marden~\cite{marden74} (in the torsion-free setting) and Tukia~\cite{tukia85}
(allowing torsion).
\begin{thm}\label{thm:mardeniso}
  Let $\Gamma,\Gamma'$ be geometrically finite non-elementary groups
  with nonempty ordinary sets, and let $\phi:\Gamma\to\Gamma'$ be a
  type-preserving isomorphism. A $\phi$-equivariant quasiconformal
  homeomorphism of their ordinary sets extends to an equivariant
  quasiconformal sphere homeomorphism. \qed
\end{thm}

The ending lamination theorem generalises \zcref{thm:mardeniso}.
Here is the manifold formulation, with $\mc E_*(M)$ denoting
the ends of the non-cuspidal part $M^0$.

\smallskip

\begin{center}
  \begin{minipage}{0.9\textwidth}\itshape\centering
    A complete hyperbolic $3$-manifold $M$ with finitely generated
    fundamental group is determined up to isometry by the marked
    topology of $M^0$ and the \df{end invariants} of the ends in
    $\mc E_*(M)$.
  \end{minipage}
\end{center}

\smallskip

If $G$ has no ends, or all ends are tori, then $ G$ has finite covolume and so is determined by the homeomorphism type
of $ \IH^3/G $ by the Mostow--Prasad rigidity theorem~\cite[Theorem~3.32]{matsuzaki}. If $G$ is geometrically finite,
then each relative end corresponds to $\Omega^*/\operatorname{Stab}_G(\Omega^*)$
for a component $\Omega^*$ of $\Omega(G)$, and the
end invariants are just the Teichm\"uller points of these Riemann surfaces; the ending lamination theorem in this case
reduces to Marden's isomorphism theorem, \zcref{thm:mardeniso}.

The first main difficulty in proving the ending lamination conjecture was to understand exactly what end invariants to
assign to the geometrically infinite ends. 

It was conjectured by Thurston, and proved by Bonahon~\cite{bonahon86} for incompressible ends and by
Canary~\cite{canary93} in general, that a geometrically infinite end has a geodesic lamination as end invariant. We
state this in the form given by Bowditch~\cite[\S1.5]{bowditch-elt}.

Let $M$ be a complete hyperbolic $3$-manifold with finitely generated holonomy group, and let $\varepsilon$ be a
Margulis constant. The \df{non-cuspidal part} $M^0$ of $M$ is the complement in $M$ of the union of the components of
the $\varepsilon$-thin part of $M$ which are neighbourhoods of cusps. Let $E\in\mc{E}(M^0)$. By \zcref{thm:tameness},
the end $E$ has a neighbourhood $U_E\subseteq M^0$ homeomorphic to $S_E\times[0,\infty)$, where $S_E$ is a compact
surface~\cite[Theorem~1.4.4]{bowditch-elt}; identify $S_E$ with $S_E\times\{0\}\subset U_E$. A simple closed curve on
$S_E$ is \df{non-peripheral} if the curve is neither homotopic to a point nor homotopic into $\partial S_E$.

Suppose that the end $E$ is geometrically infinite. Then the following two statements hold.
\begin{itemize}
  \item There are a constant $L>0$, a sequence $(\alpha_i)_{i=1}^\infty$ of non-peripheral simple closed curves on
        $S_E$, and a sequence $(c_i)_{i=1}^\infty$ of closed curves in $U_E$, such that for every $i$ the curve $c_i$
        is homotopic in $U_E$ to $\alpha_i$ and has length at most $L$, and such that every neighbourhood of $E$ in
        $M^0$ contains $c_i$ for all but finitely many $i$~\cite[Propositions~1.5.2 and~3.1.2]{bowditch-elt}.
  \item Let $L>0$ be any constant and let $(\alpha_i)$ and $(c_i)$ be any sequences with the properties in the first
        statement, and let $\beta_\infty$ be a measured lamination on $S_E$ such that a subsequence of $(\alpha_i)$
        converges in $\PML(S_E)$ to the projective class of $\beta_\infty$; at least one such $\beta_\infty$ exists
        because $\PML(S_E)$ is compact. The geodesic lamination $\lambda_E=\abs{\beta_\infty}$, the support of
        $\beta_\infty$, does not depend on $L$, on the sequences $(\alpha_i)$ and $(c_i)$, or on the
        subsequence~\cite[Propositions~1.5.3, 3.7.2 and~3.7.3]{bowditch-elt}.
\end{itemize}
The geodesic lamination $\lambda_E$ on $S_E$ is the \df{ending lamination} of $E$.
\begin{rem}\label{rem:ending-ambiguity}
  \begin{enumerate}
    \item In~\cite{bowditch-elt} the second statement is formulated as follows: the sequence $(\alpha_i)$ converges
          to a point of the Gromov boundary of the curve graph of $S_E$, and this point does not depend on the choices.
          The points of this boundary correspond to the minimal filling geodesic laminations on $S_E$, and if a
          sequence of simple closed curves converges to the boundary point which corresponds to a lamination
          $\lambda$, then every accumulation point of the sequence in $\PML(S_E)$ has support
          $\lambda$~\cite[Theorems~1.3 and~1.4]{klarreich}. This gives the formulation in $\PML(S_E)$ stated above. In
          particular $\lambda_E$ is minimal and filling.
    \item If $S_E$ is compressible in $M$, then $\lambda_E$ is the support of a measured lamination in the Masur
          domain of $S_E$~\cite[\S1.5]{bowditch-elt}.
    \item The lamination $\lambda_E$ is determined on the surface $S_E\subset M$ itself, also if $S_E$ is compressible
          in $M$, because the homotopies between $\alpha_i$ and $c_i$ are taken in $U_E$. If $S_E$ is compressible in
          $M$ and $S_E$ is identified with a reference surface $\Sigma$ by means of a homotopy equivalence of $M$
          only, then the image of $\lambda_E$ on $\Sigma$ is determined only up to the action of the group of isotopy
          classes of homeomorphisms of $S_E$ which extend to homeomorphisms of $M$ homotopic to the identity. The same
          holds for the conformal structure at infinity of a geometrically finite end. For this reason
          \zcref{thm:elt} is stated for \emph{proper} homotopy equivalences.
  \end{enumerate}
\end{rem}
\begin{thm}\index{ending lamination theorem}\label{thm:elt}
  Let $G$ and $H$ be finitely generated torsion-free Kleinian groups, let $M_G=\IH^3/G$ and $M_H=\IH^3/H$, and let
  $M_G^0$ and $M_H^0$ be the non-cuspidal parts. For every end $E\in\mc{E}(M_G^0)$, with neighbourhood
  $U_E\cong S_E\times[0,\infty)$, define the \df{end invariant} $\nu_G(E)$ as follows, and define $\nu_H$ in the same
  way.
  \begin{enumerate}
    \item If $E$ is geometrically finite, let $X_E$ be the component of $\Omega(G)/G$ such that $U_E\cup X_E$ is a
          neighbourhood of $X_E$ in $(\IH^3\cup\Omega(G))/G$, and let $h_E$ be a homeomorphism from the interior of
          $S_E$ onto $X_E$ which is homotopic in $U_E\cup X_E$ to the inclusion of the interior of $S_E$; the
          homeomorphism $h_E$ exists and is unique up to isotopy. Then $\nu_G(E)\in\Teich(S_E)$ is the isotopy class
          of the pull-back under $h_E$ of the complete hyperbolic metric of $X_E$.
    \item If $E$ is geometrically infinite, then $\nu_G(E)=\lambda_E$ is the ending lamination of $E$.
  \end{enumerate}
  Let $f:M_G^0\to M_H^0$ be a proper homotopy equivalence, with induced bijection $E\mapsto f(E)$ from
  $\mc{E}(M_G^0)$ to $\mc{E}(M_H^0)$. For every $E\in\mc{E}(M_G^0)$ there is $t_E\geq 0$ such that
  $f(S_E\times\{t\})\subset U_{f(E)}$ for all $t\geq t_E$; let $f_E:S_E\to S_{f(E)}$ be a homeomorphism such that the
  composition of $f_E$ with the inclusion of $S_{f(E)}$ in $U_{f(E)}$ is homotopic in $U_{f(E)}$ to the map
  $x\mapsto f(x,t_E)$. The homeomorphism $f_E$ exists and is unique up to isotopy. Write $(f_E)_*$ for the push-forward
  by $f_E$ of isotopy classes of hyperbolic metrics and of geodesic laminations. Suppose that, for every
  $E\in\mc{E}(M_G^0)$, the end $E$ is geometrically finite if and only if the end $f(E)$ is geometrically finite, and
  that $(f_E)_*\nu_G(E)=\nu_H(f(E))$.

  Then there is an isometry $g:M_G\to M_H$ such that $g(M_G^0)=M_H^0$ and such that the restriction of $g$ to $M_G^0$
  is properly homotopic to $f$~\cite[Theorem~1.5.4]{bowditch-elt}. In particular, the groups $G$ and $H$ are conjugate
  in $\Isom(\IH^3)$; if the isometry $g$ is orientation-preserving, then $G$ and $H$ are conjugate in $\PSL(2,\C)$.
\end{thm}

The Ending Lamination Theorem is due to Minsky~\cite{minsky10} and Brock, Canary, and Minsky~\cite{brock12},
building on Minsky's earlier proof for manifolds with `bounded geometry'~\cite{minsky01} (see also
Minsky~\cite{minsky03}). The papers~\cite{minsky10,brock12} give the proof for manifolds all of whose ends are
incompressible. Complete written proofs of the general case, which includes the compressible ends that occur in this
monograph, are due to Bowditch~\cite{bowditch-elt} and Rees~\cite{rees04}; the statement of \zcref{thm:elt} is that
of~\cite[Theorem~1.5.4]{bowditch-elt}.

All of the proofs have the same rough strategy: one first constructs a `model Riemannian metric' which depends only
on the end invariants, and then one exhibits a bi-Lipschitz map between $\IH^3/G$ and this model manifold; the result
follows by Sullivan's rigidity theorem~\cite{sullivan81}. The difficulty is in constructing a model manifold that has
geometry which is within `bounded distance' of the original hyperbolic metric using only end invariants.

In the special case of groups $ \Gamma_\rho $ for $ \rho \in \mc{R}^{\infty,\infty} $, the ending lamination theorem
was proved directly by Ohshika and Miyachi~\cite{ohshika10} following an earlier direct construction of model manifolds
for punctured torus groups due to Minsky~\cite{minsky99}. We draw upon Ohshika and Miyachi's work extensively in this
paper.

For groups with torsion, such as the groups $\Gamma^{a,b}_\rho$, we apply \zcref{thm:elt} to a torsion-free normal
subgroup of finite index and return to the whole group by means of the following lemma.
\begin{lem}\label{lem:normal-subgroup-rigidity}
  Let $G$ be a group, let $N\trianglelefteq G$ be a normal subgroup, and let $\varphi_1,\varphi_2:G\to\PSL(2,\C)$ be
  homomorphisms such that $\varphi_1|_N=\varphi_2|_N$ and such that $\varphi_1(N)$ contains two loxodromic elements without
  a common fixed point. Then $\varphi_1=\varphi_2$.
\end{lem}
\begin{proof}
  Write $\psi=\varphi_1|_N=\varphi_2|_N$. For $g\in G$, $n\in N$ and $i\in\{1,2\}$ we have
  $\varphi_i(g)\psi(n)\varphi_i(g)^{-1}=\psi(gng^{-1})$, so $\varphi_2(g)^{-1}\varphi_1(g)$ commutes with every element of
  $\psi(N)$. A M\"obius transformation which commutes with a loxodromic element fixes both fixed points of that element.
  Hence $\varphi_2(g)^{-1}\varphi_1(g)$ fixes at least three points of $\hat\C$ and is the identity.
\end{proof}

If instead the complete end invariants of $\varphi_2$ agree with those of $\varphi_1$ after the orientation of one of
the two orbifolds is reversed, the same argument applies to $\varphi_1$ and the complex conjugate representation
$\overline{\varphi_2}$, obtained by conjugating the matrix entries, which realises the mirror image: $\varphi_1$ is
conjugate to $\overline{\varphi_2}$. For the marked pairs \eqref{abgens}, with traces $2\cos A$, $2\cos B$ and
$\rho+2\cos(A+B)$, this says that the two parameters are complex conjugate.

\section{Normalising a marked deformation}
Fix $\Gamma=\Gamma_\rho^{a,b}=\langle X,Y_\rho\rangle$ in $ \mc{R}^{a,b}$, with $X$ and $Y_\rho$ as in \eqref{abgens},
and let $f$ be a quasiconformal homeomorphism of $\hat{\mathbb C}$ with $f\gamma f^{-1}\in\PSL(2,\C)$ for all
$\gamma\in\Gamma$. We always use the forward convention $f\,\Gamma f^{-1}$. Put $X'=fXf^{-1}$ and $Y'=fY_\rho f^{-1}$.
Then $f(\infty)$ is fixed by $X'$ and $f(0)$ is fixed by $Y'$.

Since $f$ is invertible, $ X'$ has the same order as $X$ and the same number of fixed points. Hence if $X$ is elliptic
then $ X'$ rotates about $ f(\infty) $ through the same signed angle as $ X $ does about $ \infty $ (signed, since $f$
is orientation-preserving), and if $X$ is parabolic then $X'$ is also parabolic. Hence $X'$ has a unique lift to
$\SL(2, \mathbb C)$ whose eigenvalue belonging to $f(\infty)$ is $\alpha=e^{iA}$. Likewise $Y'$ has a unique lift whose
eigenvalue belonging to $f(0)$ is $\beta^{-1}=e^{-iB}$. We use these lifts below.

Our first result is that the quasiconformal conjugate $ f\, \Gamma f^{-1} $ is conjugate to a group in $ \mc{R}^{a,b}
$.
\begin{prp}\label{prp:qc_def_normalisation}
  Let $2\leq a\leq b\leq\infty$ with $b\geq3$, let $\rho\in\mc R^{a,b}$ and $\Gamma=\Gamma^{a,b}_\rho$, and let $f$ be a
  quasiconformal homeomorphism of $\hat\C$ such that $f\gamma f^{-1}\in\PSL(2,\C)$ for every $\gamma\in\Gamma$. Let
  $X'\in\SL(2,\C)$ be the lift of $fXf^{-1}$ whose eigenvalue at the fixed point $f(\infty)$ is $\alpha=e^{iA}$, and let
  $Y'\in\SL(2,\C)$ be the lift of $fY_\rho f^{-1}$ whose eigenvalue at the fixed point $f(0)$ is $\beta^{-1}=e^{-iB}$.
  Then there is a M\"obius transformation $g$ such that $g X' g^{-1}=X$ and $gY'g^{-1}=Y_{\tilde\rho}$ in \eqref{abgens}, where
  \[
    \tilde\rho=\tr(X'Y')-2\cos(A+B).
  \]
  If $a\geq3$, then $\tilde\rho$ depends only on the homomorphism $\gamma\mapsto f\gamma f^{-1}$ and not on $f$.
\end{prp}

\begin{proof}
  Let $g_0$ be a M\"obius map with $g_0f(\infty)=\infty$ and $g_0f(0)=0$; these
  points are distinct since $f$ is injective. Then
  \[
    g_0X'g_0^{-1}=\begin{pmatrix}\alpha&d\\0&\alpha^{-1}\end{pmatrix},
    \qquad
    g_0Y'g_0^{-1}=\begin{pmatrix}\beta&0\\e&\beta^{-1}\end{pmatrix}.
  \]
  A common fixed point of $X'$ and $Y'$ would be mapped by $f^{-1}$ to a common fixed point of $X$ and $Y_\rho$, which
  does not exist since $\Gamma$ is irreducible. If $d=0$, both matrices fix $0$; if $e=0$, both fix $\infty$. Hence
  $d\ne0$ and $e\ne0$. Conjugating by $z\mapsto z/d$ replaces $d$ by $1$ and $e$ by $de$, which gives
  $(X,Y_{\tilde\rho})$ with $\tilde\rho=de$. Since $\tr(XY_{\tilde\rho})=\alpha\beta+\tilde\rho+\alpha^{-1}\beta^{-1}$,
  we get $\tilde\rho=\tr(X'Y')-2\cos(A+B)$, because the trace is invariant under conjugation.

  For $3\leq a\leq b\leq\infty$ both prescribed traces
  $2\cos A$ and $2\cos B$ are nonzero. The representation
  therefore determines both lifts and hence $\tilde\rho$.
\end{proof}

Fixing three points removes the M\"obius transformation freedom but does not make the quasiconformal conjugacy unique.
If $a=2$, both fixed points of $X'$ have the same multiplier, and the representation does not single out $f(\infty)$.
Exchanging them replaces the lift of $X'$ by its negative and hence $\tr(X'Y')$ by $-\tr(X'Y')$, so $\tilde\rho$
changes. The same applies to $b=2$. This manifests itself in later parts of this paper in the sense that we will need
to treat groups with order two generators separately.

We now describe how $\tilde\rho$ varies. Let $\mu\in L^\infty(\hat{\mathbb C})$ with $\norm{\mu}_\infty<1$ be
\df[group-invariant measurable function]{$\Gamma$-invariant}, that is,
\[
  \mu(\gamma z)\,\frac{\overline{\gamma'(z)}}{\gamma'(z)}=\mu(z)
  \quad\text{for almost every}\; z\in\hat{\mathbb C}\;\text{and all}\;\gamma\in\Gamma.
\]
Let $f^\mu$ be the unique quasiconformal homeomorphism of $\hat{\mathbb C}$ with $\partial_{\bar z}f^\mu=\mu\partial_z f^\mu$
almost everywhere, fixing $0$, $1$ and $\infty$. For $\gamma\in\Gamma$ the maps
$f^\mu\circ\gamma$ and $f^\mu$ have the same Beltrami coefficient, so $f^\mu\gamma(f^\mu)^{-1}$ is $1$-quasiconformal,
hence M\"obius. Thus $f=f^\mu$ is a conjugacy as in the proposition. Since $f^\mu$ fixes $\infty$ and $0$, we have
$X'=f^\mu X(f^\mu)^{-1}$ fixing $\infty$ and $Y'=f^\mu Y_\rho(f^\mu)^{-1}$ fixing $0$, so $g_0=\id $ in the
proof, and the fixed point choice is the one made in the definition of the lifts.

Write $\tilde\rho(\mu)$ for the parameter given by the proposition for $f=f^\mu$. By \zcref{existthm}, $f^\mu(z)$
depends holomorphically on $\mu$ in the unit ball of $L^\infty$, for each fixed $z$.

We compute $\tilde\rho(\mu)$. By the proof of \zcref{prp:qc_def_normalisation} with $g_0=\id$, the chosen lifts are
\[
  X'=\begin{pmatrix}\alpha&d\\0&\alpha^{-1}\end{pmatrix},
  \qquad
  Y'=\begin{pmatrix}\beta&0\\e&\beta^{-1}\end{pmatrix},
  \qquad \tilde\rho(\mu)=de,
\]
with $d\neq0$ and $e\neq0$. Evaluating $X'f^\mu=f^\mu X$ at the point $0$ and $Y'f^\mu=f^\mu Y_\rho$ at the point
$\infty$ gives
\[
  \alpha d=X'(0)=f^\mu(X(0))=f^\mu(\alpha),
  \qquad
  \frac{\beta}{e}=Y'(\infty)=f^\mu(Y_\rho(\infty))=f^\mu\Bigl(\frac{\beta}{\rho}\Bigr).
\]
Hence
\begin{equation}\label{eq:rho-tilde-formula}
  \tilde\rho(\mu)=\frac{\beta\,f^\mu(\alpha)}{\alpha\,f^\mu(\beta/\rho)}.
\end{equation}
The points $\alpha$ and $\beta/\rho$ are different from $0$ and $\infty$, so $f^\mu(\alpha)$ and $f^\mu(\beta/\rho)$
are different from $0$ and $\infty$. By \zcref{existthm}, the function $t\mapsto\tilde\rho(\mu_t)$ is therefore
holomorphic for every holomorphic family $\{\mu_t\}$ of $\Gamma$-invariant Beltrami coefficients.

We now show that every quasiconformal conjugate $f\,\Gamma f^{-1}$ of the group $\Gamma=\Gamma^{a,b}_\rho$ is conjugate
in $\PSL(2,\C)$ to the group $f_1\Gamma f_1^{-1}$ of a holomorphic one-parameter family $(f_t\,\Gamma f_t^{-1})_{t}$ of
quasiconformal conjugates of $\Gamma$ with $f_0=\id$, and that the parameter $\tilde\rho$ of
\zcref{prp:qc_def_normalisation} is a holomorphic function of $t$.
\begin{prp}\label{prp:riley_is_qc_deform}
  Let $f$ be a quasiconformal conjugacy of $\Gamma=\Gamma_\rho^{a,b}$ with
  invariant Beltrami coefficient $\mu$, and let $f_t$ be the normalised
  solution for $t\mu$. Then $\tilde\rho(t)$ from
  \zcref{prp:qc_def_normalisation} is holomorphic near $[0,1]$, with
  $\tilde\rho(0)=\rho$ and $\tilde\rho(1)$ the parameter of $f\,\Gamma f^{-1}$
  (with the fixed-point choice of $f$ if $a=2$ or $b=2$).
\end{prp}
\begin{proof}
  The invariance condition is $\mathbb C$-linear in $\mu$, so $t\mu$ is
  $\Gamma$-invariant for $\abs{t}<1/\norm{\mu}_\infty$. Thus $f_t\Gamma f_t^{-1}$ is
  M\"obius, and, $f_t$ being an orientation-preserving conjugacy fixing $0$
  and $\infty$, it has the same $a,b,A,B$ and fixed-point choice for all $t$.
  Hence \zcref{prp:qc_def_normalisation} applies and holomorphy is the
  holomorphic dependence on $t\mu$. Clearly $f_0=\id $. Finally $f_1\circ f^{-1}$
  is $1$-quasiconformal, hence M\"obius, so $f_1$ and $f$ give the same
  marked representation up to M\"obius conjugacy.
\end{proof}

\zcref{prp:riley_is_qc_deform} shows, in part, that the path-components of $ \mc{R}^{a,b} $ are the quasiconformal deformation spaces
of the group parameterised by any element of that component. The remainder of this section is dedicated to showing that there is a unique
connected component. The point is, roughly, that the Marden--Tukia isomorphism theorem (\zcref{thm:mardeniso}) shows that the deformation space of every geometrically
finite group consists of a number of connected components, indexed by homeomorphism types of quotient orbifolds, where each component is a quasiconformal
deformation space. We know only \textit{a priori} that if $ \rho \in \mc{R}^{a,b} $ then $ \Omega(\Gamma^{a,b}_\rho)/\Gamma^{a,b}_\rho $
is a four-marked sphere, and so we need to prove (i) that $\Gamma^{a,b}_\rho$ is geometrically finite, and (ii) that there is only one possible
homeomorphism type for $ \IH^3/\Gamma^{a,b}_\rho $. This is then used to deduce that $\mc{R}^{a,b}$ is connected, in \zcref{thm:one-deformation-space}.

\section{Extending a marked map}\label{sec:marked-extension}
Suppose that $ \abs{\rho} > 4 $. The proof of \zcref{lem:large-rho} furnishes us with an explicit fundamental domain
for $ \Gamma^{a,b}_\rho $ from which we can determine the topology of the quotient orbifold $ \IH^3/\Gamma^{a,b}_\rho
$.

Write $M=M[a,b]$ for the \df{standard core}: a closed ball containing two\index{Mab@$M[a,b]$|see {standard core}}
disjoint properly embedded arcs $\kappa_a,\kappa_b$, simultaneously boundary parallel and carrying cone angles $2\pi/a$
and $2\pi/b$, as in \zcref{fig:twoconearcs}. When an order is infinite the corresponding arc is deleted: we remove an
open regular neighbourhood of it and record its frontier, an annulus whose core is a meridian loop of the arc, as a
paring annulus, so that $M$ is a pared orbifold in the sense of Thurston~\cite{thurston86hs1}. Write $S=S[a,b]$ for the
\df[free boundary of the standard core]{free boundary} of the standard core, the sphere with\index{Sab@$S[a,b]$|see
{free boundary of the standard core}} cone points of orders $a,a,b,b$, a cone point of infinite order being a puncture
(on the standard core, a boundary circle of a paring annulus). Thus $\pi_1^{\mathrm{orb}}(M)=G=C_a*C_b$, generated by
the meridians $x,y$ of the two arcs, and we write $\delta\subset S$ for the boundary of the compression disc, the curve
separating the two cone points of order $a$ from the two of order $b$. In the slope convention of
\zcref{sec:geodesic_coding} it is the curve of slope $1/0$, and $W_{1/0}=1$. Cutting $M$ along its compression disc
leaves two pieces: for a finite order a ball with one unknotted cone arc, and for an infinite order a pared solid
torus, that is a solid torus with one paring annulus whose core generates its fundamental group.

\begin{lem}\label{lem:unique-meridian}
  Let $3\leq a\leq b\leq\infty$, $M=M[a,b]$, $S=S[a,b]$ and let $\delta\subset S$ be the boundary of the compression
  disc. An essential simple closed curve $\gamma\subset S$ disjoint from the cone points bounds a disc in $M$ disjoint
  from the singular locus if and only if $\gamma$ is isotopic to $\delta$.
\end{lem}
\begin{proof}
  By \zcref{thm:ml_correspondence} every essential simple closed curve on $S$ is
  isotopic to $\gamma_s$ for a unique $s\in\hat\Q$, and by
 \zcref{lem:cutting-word} the class of $\gamma_s$ in $G$ is the Farey word
  $W_s$. Any compressing disc disjoint from the singular locus
  makes its boundary trivial in $G$. Conversely the standard
  separating disc has boundary $\delta$. Now $W_{1/0}=1$, while
  $W_{p/q}$ has infinite order in $G$ for every finite slope by
  \zcref{lem:farey-infinite-order}---whose proof uses only that $R_{p/q}$ has
  $q-1$ alternating letters, hence applies to every reduced $p/q$ with
  $q\geq1$. So $\gamma_{1/0}=\delta$ is the only compressible class.  When an
  order is infinite the same argument applies on the free boundary of the
  pared core, compressing discs being disjoint from the paring annuli.
\end{proof}

A compressible essential simple closed curve on the boundary of a $3$-manifold as in \zcref{lem:unique-meridian} is called a \df{meridian}, c.f.\ McCullough and Miller~\cite{mccullough}.

\begin{lem}\label{lem:extension-criterion}
  Let $M=M[a,b]$ be the standard core, with free boundary $S=S[a,b]$ and compression curve $\delta$. Let $h:S\to S$ be
  a homeomorphism which carries cone points to cone points of the same order. Then $h$ extends to a homeomorphism
  $M\to M$ if and only if $h(\delta)$ is isotopic to $\delta$.
\end{lem}
\begin{proof}
  An extension of $h$ carries compressible curves to compressible curves, so $h(\delta)$ is compressible and
  \zcref{lem:unique-meridian} gives $h(\delta)\simeq\delta$.

  Conversely, suppose that $h(\delta)\simeq\delta$. An isotopy of $S$ which preserves the cone points extends to an
  isotopy of $M$ supported in a collar of $S$, so we may assume that $h(\delta)=\delta$. Then $h$ permutes the two
  components of $S\setminus\delta$. Extend $h$ over the compression disc of $M$ by coning. Cutting $M$ along the
  compression disc leaves two pieces, and the map constructed so far is defined on the boundary of each piece, except
  on the paring annulus of a piece of infinite order. Since $h$ preserves the orders of the cone points, the map
  carries the boundary of each piece into the boundary of a piece of the same order.

  A piece of finite order is a ball with a single boundary parallel cone arc, hence is homeomorphic to the cone over
  the boundary sphere, with the cone arc corresponding to the cone over the two cone points. A homeomorphism between
  the boundary spheres of two such pieces which carries the cone points to the cone points therefore extends over the
  balls by coning.

  A piece of infinite order is a pared solid torus $V$ whose boundary is the union of two annuli: the annulus $Q$
  formed by a copy of the compression disc and the part of $S$ on that side, which is a disc with two holes, and the
  paring annulus $A$ joining the two holes. Let $V_1$ be the piece whose boundary contains the image of $Q$, and let
  $Q_1$ and $A_1$ be the corresponding annuli of $\partial V_1$. Let $m_V$ and $m_{V_1}$ be meridians of $V$ and of
  $V_1$. The map $Q\to Q_1$ constructed so far is a homeomorphism of annuli, so its restriction to
  $\partial Q=\partial A$ either preserves the boundary orientations of both boundary circles or reverses both, and
  therefore extends to a homeomorphism $A\to A_1$; the resulting map $\varphi:\partial V\to\partial V_1$ is a
  homeomorphism. Two such extensions over $A$ differ, up to isotopy, by a power of the Dehn twist about the core of
  $A$. The meridian $m_V$ meets the core of $A$ in exactly one point, so the curve $\varphi(m_V)$ meets the core of
  $A_1$ in exactly one point, and so does the meridian $m_{V_1}$. Two simple closed curves on the torus
  $\partial V_1$ which each meet the core of $A_1$ in exactly one point differ, up to isotopy, by a power of the Dehn
  twist about the core of $A_1$. Hence the extension over $A$ can be chosen such that $\varphi(m_V)$ is isotopic to
  $m_{V_1}$. A homeomorphism between the boundaries of two solid tori which carries a meridian to a curve isotopic
  to a meridian extends over the solid tori. Reassembling the pieces gives the extension of $h$ to $M$.
\end{proof}

\begin{lem}\label{lem:model-symmetries}
  Let $M=M[a,b]$ be the standard core, with $\pi_1^{\mathrm{orb}}(M)=G=C_a*C_b$ generated by the meridians $x$ and $y$.
  \begin{enumerate}
    \item There are homeomorphisms $\sigma_a$ and $\sigma_b$ of $M$ which induce on $G$, up to inner automorphisms, the
          automorphisms $x\mapsto x^{-1}$, $y\mapsto y$ and $x\mapsto x$, $y\mapsto y^{-1}$ respectively.
    \item If $a=b$, there is a homeomorphism $\tau$ of $M$ which induces on $G$, up to an inner automorphism, the
          automorphism $x\mapsto y$, $y\mapsto x$.
  \end{enumerate}
  The restrictions of $\sigma_a$ and $\sigma_b$ to $S[a,b]$ are the half-twists which exchange the two cone points on
  one side of $\delta$, and $\sigma_a^2$ and $\sigma_b^2$ both restrict to the Dehn twist $T_\delta$.
\end{lem}
\begin{proof}
  Write $P_a$ and $P_b$ for the two components of $S\setminus\delta$, each a disc with two cone points of equal order.
  The half-twist of $P_a$ which exchanges the two cone points of $P_a$, the half-twist of $P_b$, and, if $a=b$, a
  homeomorphism of $S$ which exchanges $P_a$ and $P_b$, are orientation-preserving, carry cone points to cone points
  of the same order, and preserve $\delta$. By \zcref{lem:extension-criterion} they extend to homeomorphisms
  $\sigma_a$, $\sigma_b$ and $\tau$ of $M$. Present
  \begin{displaymath}
    \pi_1^{\mathrm{orb}}(S)=\langle x_1,x_2,y_1,y_2 : x_i^{a}=y_j^{b}=x_1x_2y_1y_2=1\rangle
  \end{displaymath}
  with the cone points in this cyclic order, so that $\delta=x_1x_2$, and take the quotient map to $G$ to be
  $x_1\mapsto x$, $x_2\mapsto x^{-1}$, $y_1\mapsto y$, $y_2\mapsto y^{-1}$. The half-twist of $P_a$ acts by
  $x_1\mapsto x_1x_2x_1^{-1}$, $x_2\mapsto x_1$ and fixes $y_1,y_2$; pushing forward gives $x\mapsto x^{-1}$,
  $y\mapsto y$. The same computation applies to $P_b$, and the exchange acts by $x_i\mapsto y_i$, $y_i\mapsto x_i$,
  which gives $x\mapsto y$, $y\mapsto x$.
\end{proof}

That every group of the slice $ \mc{R}^{a,b} $ has this core, with the marking given by its generators, is the content
of the next theorem, and the rest of this section rests on it. We recall that the definition of $\mc{R}^{a,b}$ allows us
only to assume \textit{a priori} the type of $ \Omega(\Gamma^{a,b}_\rho)/\Gamma^{a,b}_\rho $, and so this theorem gives
us the additional knowledge of $ \IH^3/\Gamma^{a,b}_\rho $.

\begin{thm}\label{lem:standard-core}
  Let $3\leq a\leq b\leq\infty$, let $\rho\in\mc R^{a,b}$ and write
  $\Gamma=\Gamma^{a,b}_\rho$.
  \begin{enumerate}
    \item The group $\Gamma$ is geometrically finite, and $\Gamma$ is convex cocompact if $a,b<\infty$. The parabolic
          elements of $\Gamma$ are exactly the conjugates in $\Gamma$ of the non-trivial powers of those of the
          generators $X$, $Y_\rho$ which have infinite order. In particular $W_{p/q}(X,Y_\rho)$ is loxodromic for
          every reduced $p/q$ with $q\geq1$.
    \item Removing from the orbifold $(\IH^3\union\Omega(\Gamma))/\Gamma$ disjoint open standard neighbourhoods of the cusps of $(\IH^3\union\Omega(\Gamma))/\Gamma$
          leaves a compact pared orbifold homeomorphic to $M[a,b]$, by a homeomorphism which carries the truncated
          $\Omega(\Gamma)/\Gamma$ onto $S[a,b]$ and induces the marking $x\mapsto X$, $y\mapsto Y_\rho$ up to an inner
          automorphism.
    \item Hence $\Omega(\Gamma)$ is connected, and $\Omega(\Gamma)\to\Omega(\Gamma)/\Gamma$ is the orbifold covering
          corresponding to the kernel of the surjection $\pi_1^{\mathrm{orb}}(S[a,b])\to G$, which is normally generated by
          $\delta$.
  \end{enumerate}
\end{thm}
\begin{proof}
  \proofpart{(1)}  Let $K\trianglelefteq\Gamma$ be the image of the normal subgroup $N$ of
  \zcref{lem:jordan-cover}---the kernel of the map $C_a*C_b\to C_{d_a}\times C_{d_b}$
  which is the identity on each finite factor and trivial on an infinite one,
  with $d_a=a$ or $1$, $d_b=b$ or $1$ according as the order is finite or
  infinite. This subgroup is free of rank $r=1+d(1-1/a-1/b)$, has index $d=d_ad_b$, and $\Omega(K)=\Omega(\Gamma)$.  The
  group $D=\Gamma/K$ acts on $\Omega/K$, possibly disconnected, with quotient
  the orbifold $\Omega/\Gamma$, and point stabilisers of $\Gamma$ in $\Omega$ are
  finite and inject into $D$.  So the orbifold Euler characteristic gives
  $\chi(\Omega/K)=d\chi^{\mathrm{orb}}(\Omega/\Gamma)=-2d(1-1/a-1/b)=2-2r$,
  and each puncture of $\Omega/\Gamma$ has at most $d$ preimages:  $\Omega/K$ has
  at most $2d$ punctures when $a<b=\infty$, at most four when $a=b=\infty$,
  and none when $a,b<\infty$.

  By the tameness theorem (\zcref{thm:tameness}) $\IH^3/K$ has a
  relative compact core $(C,P)$.
  By \zcref{lem:no-parabolic-slice}, $C$ is a handlebody of genus $r$. The paring locus  $P\subset\partial C$ consists of disjoint annuli, one for
  each cusp, all of rank one because $K$ is free;  and each component $F_E$ of
  $\partial C\setminus P$ faces a relative end $E$ which is either
  geometrically finite, its conformal boundary being a component of $\Omega/K$
  homeomorphic to the interior of $F_E$, or simply degenerate, contributing
  nothing to $\Omega/K$. Every component of
  $\Omega/K$ arises in this way.  A degenerate end has non-elementary fundamental group,
  so $\chi(F_E)<0$ for it.  As the annuli have Euler characteristic $0$,
  \begin{align*}
    2-2r=\chi(\partial C)=\sum_E\chi(F_E)
     & =\chi(\Omega/K)+\sum_{E\ \mathrm{degenerate}}\chi(F_E) \\
     & =2-2r+\sum_{E \mathrm{degenerate}}\chi(F_E),
  \end{align*}
  so there is no degenerate end:  $K$, and with it $\Gamma$, is geometrically
  finite, and $\Omega/K$ is the interior of $\partial C\setminus P$, with $2\abs{P}$
  punctures.  The inherited cusps are the $K$-classes of maximal parabolic
  subgroups conjugate in $\Gamma$ into $\langle Y_\rho\rangle$ or $\langle X\rangle$.
  When $a<b=\infty$ the subgroup $\langle y\rangle$ is its own normaliser
  and there are $\abs{N\backslash G/\langle y\rangle}=d$ of them. When $ a = b = \infty $ there are two of them. Each
  contributes an annulus to $P$, while $2\abs{P}$ is at most the number of
  punctures bounded above;  so every cusp of $K$ is inherited.  A
  parabolic $g\in\Gamma$ has a power in $K$, conjugate to a power of $Y_\rho$
  or $X$;  $g$ commutes with it, and the centraliser in $G$ of a non-trivial
  element of an infinite cyclic factor is that factor.  This gives the description of the parabolic elements. Let
  $p/q$ be reduced with $q\geq1$. The marked representation of $G$ is discrete and faithful by the definition of
  $\mc R^{a,b}$, so $W_{p/q}(X,Y_\rho)$ is loxodromic or parabolic by \zcref{lem:farey-infinite-order}. The Farey word
  $W_{p/q}$ involves both letters and is not conjugate into a factor, so $W_{p/q}(X,Y_\rho)$ is not parabolic.

  \proofpart{(2)}  Let $O$ be the compact pared orbifold of the statement.  Its boundary
  is the truncation $S^\circ$ of $\Omega/\Gamma$ together with one paring
  annulus for each infinite-order generator, joining the boundary circles at
  the two punctures of that order, whose core represents that generator up to
  conjugacy and inversion.  Its local groups are the finite subgroups of $G$,
  cyclic and conjugate into $\langle x\rangle$ or $\langle y\rangle$, which are
  their own normalisers;  so no loxodromic element stabilises an elliptic
  axis, distinct conjugates have disjoint axes, and an axis has both endpoints
  in $\Omega$.  Indeed an elliptic fixed point is not a parabolic fixed point,
  whose stabiliser is torsion-free by (1), and it is not a conical limit point:  a ray along
  the axis towards such a point would return infinitely often to a compact
  part of the convex core, where the singular locus is a finite union of
  segments, and would close up.  Thus the singular locus of $O$ is one arc
  for each finite-order generator, joining the two cone points of that order.

  Fill each paring annulus by gluing $D^2\times[0,1]$, with a cone arc $\{0\}\times[0,1]$ of order $m$, for a fixed integer $m\geq3$, along
  $\partial D^2\times[0,1]$. The result, $\hat O$, is a compact orbifold bounded by a sphere $\hat S$ with four cone
  points, of orders $a',a',b',b'$ with $a'=a$ or $m$ and $b'=b$ or $m$; its orbifold fundamental group is
  $G'=C_{a'}*C_{b'}$, obtained from $G$ by killing the $m$-th powers of the infinite-order generators, and its local
  groups inject. So $\hat O$ is covered by the compact $3$-manifold $\hat U$ corresponding to the torsion-free kernel of
  $G'\to C_{a'}\times C_{b'}$, on which $D'=C_{a'}\times C_{b'}$ acts.

  The boundary of $\hat U$ consists of closed surfaces of genus at least two, whose groups do not embed in the free group $\pi_1(\hat U)$, so it is
  compressible~\cite{hempel}, and the equivariant loop theorem~\cite{meeks-yau-equivariant} gives a compressing disc
  $\hat\Delta$ with $g\hat\Delta=\hat\Delta$ or $g\hat\Delta\inter\hat\Delta=\emptyset$ for every $g\in D'$. No $g$
  preserves $\hat\Delta$ exchanging its sides: it would act on it as a reflection, fixing a diameter contained in a
  singular axis, $g$ would be the half-turn about that axis, and the rotation of order at least three about the same axis
  would carry $\hat\Delta$ to a different disc meeting it along the diameter. For the same reason $\hat\Delta$ meets the
  singular axes at most in the centre of the rotations by which its stabiliser acts. So
  $\Delta=\hat\Delta/\mathrm{Stab}(\hat\Delta)$ is a disc in $\hat O$ meeting the singular locus at most once,
  transversally, and $\partial\Delta$ is essential in $\hat S$: a curve bounding a disc with at most one cone point lifts
  to inessential curves.

  If $\Delta$ did not separate, $G'$ would be an HNN extension and would map onto $\Z$, whereas
  its abelianisation is finite. So $\Delta$ separates the four cone points two and two. A singular arc crossing $\Delta$
  would have its endpoints on opposite sides, and the other arc would then put three cone points on one side; so $\Delta$
  misses the singular locus, and each side contains one arc with both its endpoints. By van Kampen
  $G'=\pi_1^{\mathrm{orb}}(\hat O_1)*\pi_1^{\mathrm{orb}}(\hat O_2)$, and by the uniqueness of free product
  decompositions the factors are conjugates of $C_{a'}$ and $C_{b'}$. Each piece $\hat O_i$ is then bounded by a sphere
  with two cone points of order $n$ and has orbifold fundamental group $C_n$; its universal cover is a compact simply
  connected $3$-manifold bounded by a sphere and is hence a ball by the Poincar\'e conjecture~\cite{morgan_tian}. The
  group $C_n$ acts on this universal cover with an arc as fixed set, and after doubling, the Smith
  conjecture~\cite{morgan-bass} and Dehn's lemma show that this arc is unknotted. So $\hat O$ is a ball with two
  simultaneously boundary parallel cone arcs.

  Finally $\Delta$ misses the added arcs, hence a thin regular neighbourhood
  of them, and removing such a neighbourhood recovers $O$, by uniqueness of regular neighbourhoods; from a piece with an
  added arc it leaves a pared solid torus. Thus $O$ is homeomorphic to $M[a,b]$.

  For the marking, a homeomorphism $O\to M[a,b]$ composed with the marking gives an automorphism $\alpha$ of $G$. As $X$
  is elliptic of rotation angle $\pm2\pi/a$, or parabolic and primitive when $a=\infty$, $\alpha(x)$ is conjugate to
  $x^{\pm1}$, or to $y^{\pm1}$ when $a=b$, and likewise for $y$. Composing with the half-twists and, when $a=b$, the
  interchange---which are induced by homeomorphisms of $M[a,b]$ (\zcref{lem:model-symmetries})---and with an inner
  automorphism, we may assume $\alpha(x)=x$ and $\alpha(y)=x^iw'yw'^{-1}x^{-i}$, where $w'$ is trivial or a reduced word
  beginning with a power of $y$ and ending with a power of $x$. If $w'\neq1$, a reduced product of powers of $x$ and of
  $u=w'yw'^{-1}$ involving $u$ has length at least $2\abs{w'}+1\geq5$, since the powers $u^k=w'y^kw'^{-1}$ begin and end with
  powers of $y$ and are separated by non-trivial powers of $x$; so $y\notin\langle x,u\rangle$, against surjectivity of
  $\alpha$. Hence $\alpha$ is conjugation by $x^i$, and the homeomorphism can be chosen to induce the marking.

  \proofpart{(3)}  For $M[a,b]$ the map $\pi_1^{\mathrm{orb}}(S[a,b])\to G$ is onto, with
  kernel normally generated by $\delta$:  $M[a,b]$ is obtained from a collar of
  $S[a,b]$ by adding a $2$-handle along $\delta$ and filling each resulting
  sphere with two cone points of finite order by a ball orbifold, which does
  not change the orbifold fundamental group;  on a side of infinite order the
  paring annulus is parallel to the remaining boundary annulus.  The
  preimage of the truncated $\Omega/\Gamma$ in the universal cover of $O$ has
  one component for each coset of the image, so $\Omega(\Gamma)$ is connected,
  and it is the covering corresponding to the kernel.
\end{proof}

Let $\varphi:G\to\PSL(2,\C)$ be a representation of $G=C_a*C_b$, and let $g\in G$ be such that $\varphi(g)$ is
parabolic. The element $\varphi(g)$ is an \df{inherited parabolic} if $g$ is conjugate in $G$ into one of the two
factors, which is then necessarily infinite cyclic, and $\varphi(g)$ is an \df{accidental parabolic} if $g$ is not
conjugate in $G$ into either factor. By \zcref{lem:standard-core}(1), a group $\Gamma^{a,b}_\rho$ with
$\rho\in\mc R^{a,b}$ and $3\leq a\leq b\leq\infty$ has no accidental parabolic.

\begin{cor}\label{lem:gf-boundary-accidental}
  Let $3\leq a\leq b\leq\infty$, and let $\rho_*\in\overline{\mc R^{a,b}}\setminus\mc R^{a,b}$ be such that
  $\Gamma^{a,b}_{\rho_*}$ is geometrically finite. Then $\Gamma^{a,b}_{\rho_*}$ contains an accidental parabolic.
\end{cor}
\begin{proof}
  Choose $\rho_k\in\mc R^{a,b}$ with $\rho_k\to\rho_*$, and write $\varphi_k=\varphi_{\rho_k}$,
  $\varphi_*=\varphi_{\rho_*}$, $\Gamma_k=\varphi_k(G)$, $\Gamma_*=\varphi_*(G)$, $K_k=\varphi_k(N)$ and
  $K_*=\varphi_*(N)$, where $N\trianglelefteq G$ is the torsion-free subgroup of index $d$ of
  \zcref{lem:jordan-cover}. By \zcref{lem:jordan-algebraic-closedness}, $\varphi_*$ is discrete and faithful and the
  generators of infinite order remain parabolic. Suppose that $\Gamma_*$ contains no accidental parabolic.

  \emph{Stability on the cover.} The group $K_*$ is torsion-free and geometrically finite, since $K_*$ has finite
  index in $\Gamma_*$. By the assumption and by \zcref{lem:standard-core}(1), an element $n\in N$ has parabolic image
  under $\varphi_*$ if and only if $n$ has parabolic image under $\varphi_k$, so the isomorphisms
  $\varphi_k\circ\varphi_*^{-1}:K_*\to K_k$ are type-preserving, and they converge to the identity. Geometrically
  finite torsion-free groups are quasiconformally stable~\cite{marden74}: for all sufficiently large $k$ there is a
  quasiconformal homeomorphism $f_k$ of $\hat\C$ with $f_k\,\varphi_*(n)\,f_k^{-1}=\varphi_k(n)$ for every $n\in N$.
  Fix such a $k$. Then $\Omega(\Gamma_*)=\Omega(K_*)=f_k^{-1}(\Omega(K_k))$ is non-empty and connected by
  \zcref{lem:standard-core}(3), and $f_k$ induces a homeomorphism from $\Omega(K_*)/K_*$ to $\Omega(K_k)/K_k$.

  \emph{Cone points.} A point of $\Omega(\Gamma_*)$ with non-trivial stabiliser in $\Gamma_*$ is a fixed point of a
  conjugate of $X$ or of $Y_{\rho_*}$ of finite order, because every finite subgroup of $G$ is conjugate into a
  factor. Suppose that $a<\infty$. The two fixed points of $X$ lie in $\Omega(\Gamma_*)$: the argument in the proof of
  \zcref{lem:standard-core}(2) applies, since that argument uses only that the group is geometrically finite and that
  the parabolic elements are inherited. The stabiliser in $\Gamma_*$ of each of the two fixed points is a finite
  cyclic group which contains $\langle X\rangle$, hence is $\langle X\rangle$. If $\gamma\in\Gamma_*$ maps one fixed
  point of $X$ to a fixed point of $X$, then $\gamma X\gamma^{-1}\in\langle X\rangle$, so
  $\gamma\in\langle X\rangle$, because $\langle x\rangle$ is self-normalising in $G$; hence the two fixed points of
  $X$ are not equivalent under $\Gamma_*$. The same holds for $Y_{\rho_*}$ if $b<\infty$, and no fixed point of $X$
  is equivalent to a fixed point of $Y_{\rho_*}$, because no non-trivial element of $\langle x\rangle$ is conjugate in
  $G$ into $\langle y\rangle$. Hence $\Omega(\Gamma_*)/\Gamma_*$ has exactly two cone points of order $a$ if
  $a<\infty$ and exactly two cone points of order $b$ if $b<\infty$, and no other cone points.

  \emph{Punctures.} The stabiliser in $\Gamma_*$ of a parabolic fixed point is the image of a conjugate of an
  infinite cyclic factor of $G$, and every such conjugate is contained in $N$. Hence the orbifold covering
  $\Omega(K_*)/K_*\to\Omega(\Gamma_*)/\Gamma_*$ of degree $d$ is unramified over the punctures, and the number of
  punctures of $\Omega(K_*)/K_*$ is $d$ times the number of punctures of $\Omega(\Gamma_*)/\Gamma_*$. The same holds
  for $K_k$ and $\Gamma_k$. Since $\Omega(K_*)/K_*$ and $\Omega(K_k)/K_k$ are homeomorphic,
  $\Omega(\Gamma_*)/\Gamma_*$ and $\Omega(\Gamma_k)/\Gamma_k$ have the same number of punctures.

  \emph{Genus.} The orbifold Euler characteristics satisfy
  \[
    \chi^{\mathrm{orb}}(\Omega(\Gamma_*)/\Gamma_*)=\tfrac1d\,\chi(\Omega(K_*)/K_*)
    =\tfrac1d\,\chi(\Omega(K_k)/K_k)=\chi^{\mathrm{orb}}(\Omega(\Gamma_k)/\Gamma_k).
  \]
  The connected orbifolds $\Omega(\Gamma_*)/\Gamma_*$ and $\Omega(\Gamma_k)/\Gamma_k$ have the same cone points, the
  same number of punctures and the same orbifold Euler characteristic, so they have the same genus, which is $0$.

  Therefore $\Omega(\Gamma_*)/\Gamma_*$ is a sphere with two cone points or punctures of order $a$ and two of order
  $b$. Since $\varphi_*$ is discrete and faithful, $\rho_*\in\mc R^{a,b}$, which contradicts the choice of $\rho_*$.
\end{proof}

Now that we understand the orbifold topology, the remainder of this section is devoted to understanding the marking
data---in particular, the compression disc boundary. Namely, we show that the quotient manifolds for groups in $\mc{R}^{a,b} $
are quasiconformally conjugate if and only if they have `the same' compressible curve on their conformal
quotient surfaces. 

\begin{prp}\label{prp:marked-extension}
  Let $3\leq a\leq b\leq\infty$, let $\rho,\rho'\in\mc R^{a,b}$, and write $\Gamma=\Gamma^{a,b}_\rho$ and
  $\Gamma'=\Gamma^{a,b}_{\rho'}$. Let $\delta_\Gamma$ be a simple closed curve on $\Omega(\Gamma)/\Gamma$, disjoint
  from the cone points, which corresponds to the compression curve $\delta$ of $S[a,b]$ under the homeomorphism of
  \zcref{lem:standard-core}(2), and define $\delta_{\Gamma'}$ on $\Omega(\Gamma')/\Gamma'$ in the same way. Let
  $h:\Omega(\Gamma)/\Gamma\to\Omega(\Gamma')/\Gamma'$ be a quasiconformal homeomorphism which carries cone points to
  cone points of the same order and such that $h(\delta_\Gamma)$ is isotopic to $\delta_{\Gamma'}$ in the complement
  of the cone points. Then there is a quasiconformal homeomorphism $\tilde h$ of $\hat\C$ such that
  $\tilde h\,\Gamma\,\tilde h^{-1}=\Gamma'$ and such that $\tilde h$ induces $h$ on the quotients.
\end{prp}
\begin{proof}
  Let $O$ and $O'$ be the compact pared orbifolds of $\Gamma$ and $\Gamma'$, and let $\theta:O\to M[a,b]$ and
  $\theta':O'\to M[a,b]$ be the homeomorphisms of \zcref{lem:standard-core}(2). The homeomorphism $h$ is isotopic,
  in the complement of the cone points, to a homeomorphism $h_0$ which carries the truncation of
  $\Omega(\Gamma)/\Gamma$ onto the truncation of $\Omega(\Gamma')/\Gamma'$. The homeomorphism
  $k=\theta'\circ h_0\circ\theta^{-1}$ of $S[a,b]$ carries cone points to cone points of the same order, and
  $k(\delta)$ is isotopic to $\delta$. By \zcref{lem:extension-criterion}, $k$ extends to a homeomorphism $\kappa$ of
  $M[a,b]$. Then $\Phi=\theta'^{-1}\circ\kappa\circ\theta:O\to O'$ is a homeomorphism of pared orbifolds which extends
  $h_0$. Let $\phi:\Gamma\to\Gamma'$ be an isomorphism induced by $\Phi$. Since $\Phi$ carries the paring annuli of $O$
  to the paring annuli of $O'$, \zcref{lem:standard-core}(1) shows that $\phi$ is type-preserving.

  By \zcref{lem:standard-core}(1) and~(3), the groups $\Gamma$ and $\Gamma'$ are geometrically finite, the sets
  $\Omega(\Gamma)$ and $\Omega(\Gamma')$ are connected, and $\Omega(\Gamma)\to\Omega(\Gamma)/\Gamma$ is the orbifold
  covering which corresponds to the kernel of
  $\pi_1^{\mathrm{orb}}(\Omega(\Gamma)/\Gamma)\to\Gamma$; the same holds for $\Gamma'$. The homeomorphisms $h$ and
  $h_0$ induce the same isomorphism of orbifold fundamental groups up to inner automorphisms, and since $h_0$ extends
  to $\Phi$, this isomorphism carries the kernel for $\Gamma$ onto the kernel for $\Gamma'$. Hence $h$ lifts to a
  $\phi$-equivariant homeomorphism $\Omega(\Gamma)\to\Omega(\Gamma')$. The lift is quasiconformal because $h$ is
  quasiconformal and the two coverings are holomorphic. By \zcref{thm:mardeniso} the lift extends to a
  $\phi$-equivariant quasiconformal homeomorphism $\tilde h$ of $\hat\C$.
\end{proof}

\section{The twist group}\label{sec:twist-kernel}
Let $\Mod^{+}(S)$ denote the group of isotopy classes of orientation-preserving self-homeomorphisms of $S$ preserving
the cone orders, let $\Mod^{\mathrm{ext}}(S)\leq\Mod^{+}(S)$ be the subgroup of classes that extend over $M$, and let
\[
  \Mod_0=\ker\bigl(\Mod^{\mathrm{ext}}(S)\longrightarrow\Out(G)\bigr).
\]
By \zcref{lem:extension-criterion}, $\Mod^{\mathrm{ext}}(S)$ is the stabiliser of $[\delta]$.

The following result is a version of Example~5.28 of Matsuzaki and Taniguchi~\cite{matsuzaki}. The group $
  \Mod_0 $ is usually called the \df{twist group}~\cite{mccullough85,mccullough}.
\begin{prp}\label{prp:twist-kernel}
  Let $3\leq a\leq b\leq\infty$. Then $\Mod_0=\langle T_\delta\rangle$, and
  $T_\delta$ acts on the slope circle by $s\mapsto s+2$. Consequently
  \[
    \Teich(S[a,b])/\Mod_0=\IH^2/\langle z\mapsto z+2\rangle.
  \]
\end{prp}
\begin{proof}
  Let $\sigma_a$, $\sigma_b$ and, if $a=b$, $\tau$ be the mapping classes of $S$ given by
  \zcref{lem:model-symmetries}, and use the presentation of $\pi_1^{\mathrm{orb}}(S)$ and the quotient map to $G$ from
  the proof of that lemma. Since $T_\delta=\sigma_a^2$ induces an inner automorphism of $G$, we have
  $T_\delta\in\Mod_0$.

  Now let $h\in\Mod_0$. The positively oriented peripheral loops at the four cone points map to the conjugacy classes of
  $x$, $x^{-1}$, $y$ and $y^{-1}$ in $G$, and these four classes are distinct: by the normal form, an element of a free
  factor is conjugate in $G$ only to elements of that factor conjugate to it there, so $x$ is not conjugate to
  $y^{\pm1}$, and $x$ is conjugate to $x^{-1}$ only if $x^2=1$, which $a\geq3$ excludes, $a=\infty$ included. Since $h$
  preserves orientation it carries the positive peripheral class at each cone point to that at the image point, and since
  it acts on $G$ by an inner automorphism it preserves each of the four classes; so $h$ fixes every cone point. By
  \zcref{lem:extension-criterion} and \zcref{lem:unique-meridian}, $h(\delta)\simeq\delta$; after an isotopy
  $h(\delta)=\delta$, with each side preserved, as $h$ fixes the cone points. Cut $S$ along $\delta$ and replace each of
  the two new boundary circles by a marked point. This gives two spheres with three marked points, and the cutting
  homomorphism from the stabiliser of the oriented curve $\delta$ to the mapping class group of the cut surface has
  kernel $\langle T_\delta\rangle$~\cite[\S3.6]{farb}. The image of $h$ fixes all six marked points, and the pure mapping
  class group of a sphere with three marked points is trivial~\cite[\S2.2]{farb}. Hence $h\in\langle T_\delta\rangle$,
  and $\Mod_0=\langle T_\delta\rangle$.

  The same argument describes $\Mod^{\mathrm{ext}}(S)$, the stabiliser of $[\delta]$ by \zcref{lem:extension-criterion}.
  An element of it permutes the cone points, preserving their orders and the partition into the two sides of $\delta$;
  composing it with a word in $\sigma_a,\sigma_b$, and $\tau$ when $a=b$, which realises the same permutation, we obtain
  an element fixing every cone point and preserving $\delta$, which lies in $\langle
    T_\delta\rangle=\langle\sigma_a^2\rangle$ by the cutting argument. So $\Mod^{\mathrm{ext}}(S)$ is generated by
  $\sigma_a,\sigma_b$, and $\tau$ when $a=b$, and its image $\Theta$ in $\Out(G)$ by $x\mapsto x^{-1}$, $y\mapsto y^{-1}$
  and, when $a=b$, the interchange. (Capping the cut curves by marked points, as above, is what kills $T_\delta$; an
  exact sequence with target the mapping class groups of the two twice-marked discs relative to their boundaries would
  not, since the boundary twist is non-trivial there.)

  Finally the slope action. $T_\delta$ fixes $\delta$, hence fixes the slope $1/0$, and acts on $\hat\Q$ through the
  mapping class group; so it is $s\mapsto s+k$ for some integer $k$. Take $\alpha=\gamma_{0/1}$. By
  \zcref{thm:ml_correspondence}, $i(\alpha,\delta)=2$, and the twist estimate
  $\abs{i(T_\delta\alpha,\alpha)-i(\alpha,\delta)^2} \leq i(\alpha,\alpha)=0$ gives
  $i(T_\delta\alpha,\alpha)=4$. On the other hand $T_\delta\alpha=\gamma_{k/1}$ and $i(\gamma_{k/1},\gamma_{0/1})=2\abs{k}$.
  Hence $\abs{k}=2$, and the orientation convention fixes the sign.
\end{proof}

\begin{rem}
  \zcref{prp:farey_symmetries}(2) says that a shift of the slope by two
  preserves the trace polynomial, while a shift by one replaces $\rho$ by
  $c-\rho$. This is exactly the action of $ T_\delta$ in \zcref{prp:twist-kernel}: $T_\delta=\sigma_a^2$
  shifts by two and acts trivially on the parameter, whereas the half-twists
  shift by one and induce $x\mapsto x^{-1}$, respectively $y\mapsto y^{-1}$,
  which by \zcref{cor:slice-symmetries} is the involution $\rho\mapsto c-\rho$.
\end{rem}

If $a=2$ then $x\mapsto x^{-1}$ is the identity automorphism of $C_2$, so $\sigma_a$ itself lies in $\Mod_0$
and $\Mod_0=\langle\sigma_a\rangle$ contains $\langle T_\delta\rangle$ with
index two. The half-twist acts by $s\mapsto s+1$, while $T_\delta$ still acts by
$s\mapsto s+2$. The slope quotient is therefore $\R/\Z$. This is the structural reason the order-two
slices are reached through the index-two reduction of
\zcref{prp:order-two-reduction} rather than directly, and it is visible in the
square appearing there.

\section{The slice is one marked deformation space}\label{sec:one-deformation-space}
For $\rho\in\mc R^{a,b}$ write $\QH(\rho)$ for the set of parameters $\rho''\in\mc R^{a,b}$ such that some
quasiconformal homeomorphism of $\hat\C$ conjugates $\Gamma^{a,b}_\rho$ to $\Gamma^{a,b}_{\rho''}$ and carries $X$ to
$X$ and $Y_\rho$ to $Y_{\rho''}$; that is, respects the marking. These \df{marked deformation classes} are the classes
of an equivalence relation and so partition the slice. Write $\Theta$ for the image of $\Mod^{\mathrm{ext}}(S)$ in
$\Out(G)$, which by \zcref{prp:twist-kernel} is generated by $x\mapsto x^{-1}$ and $y\mapsto y^{-1}$, together with the
interchange of $x$ and $y$ when $a=b$; for $\theta\in\Theta$ let $\theta\cdot\rho$ denote the parameter of
$\Gamma^{a,b}_\rho$ re-marked by $\theta$.

\begin{lem}\label{lem:twisted-conjugacy}
  Let $3\leq a\leq b\leq\infty$ and let $\rho,\rho'\in\mc R^{a,b}$. Then
  $\rho'\in\QH(\theta\cdot\rho)$ for some $\theta\in\Theta$. Moreover $\Theta$
  acts on parameters through the two element group
  $\{\id , \rho\mapsto c-\rho\}$, so that
  \begin{displaymath}
    \mc R^{a,b}=\QH(\rho)\union\QH(c-\rho)
    \qquad\text{for every}\;\rho\in\mc R^{a,b}.
  \end{displaymath}
\end{lem}
\begin{proof}
  Both quotients $\ms S(\Gamma^{a,b}_\rho)$ and $\ms S(\Gamma^{a,b}_{\rho'})$
  are spheres with cone points of orders $a,a,b,b$, so there is an
  orientation-preserving quasiconformal homeomorphism $h_0$ between them
  carrying cone points to cone points of the same order. Since $h_0$ preserves
  the orders, $h_0(\delta)$ and $\delta'$ both separate the two cone points of
  order $a$ from the two of order $b$; by the change of coordinates principle
  \cite{farb} there is an orientation-preserving, order-preserving
  homeomorphism $g$ of the target with $g(h_0(\delta))=\delta'$, and we may
  take $g$ quasiconformal. Then $h=g\circ h_0$ satisfies the hypotheses of
  \zcref{prp:marked-extension}, which produces a quasiconformal homeomorphism of
  $\hat\C$ conjugating $\Gamma^{a,b}_\rho$ to $\Gamma^{a,b}_{\rho'}$. Comparing
  the induced isomorphism with the two markings gives an element
  $\theta\in\Out(G)$, and $\theta$ lies in $\Theta$ because it is induced by a
  homeomorphism which extends over the core. Re-marking by $\theta$ therefore
  places $\rho'$ in $\QH(\theta\cdot\rho)$.

  For the action on parameters, use the trace determination of \zcref{prp:marked-traces}. Inverting either generator
  replaces the trace triple $(u,v,t)$ by $(u,v,2\cos(A-B)-\rho)$, by \zcref{cor:slice-symmetries}, which is the triple at
  $c-\rho$; inverting both returns $\rho$; and when $a=b$ the interchange replaces $(u,v,t)$ by $(v,u,t)=(u,v,t)$ and so
  fixes $\rho$. Hence the action factors through $\{\id ,\rho\mapsto c-\rho\}$ and the displayed identity follows.
\end{proof}

\begin{lem}\label{lem:qh-open}
  Let $3\leq a\leq b\leq\infty$. Each $\QH(\rho)$ is open in $\C$.
\end{lem}
\begin{proof}
  Fix $\rho$ and let $\ms B$ be the unit ball of $\Gamma^{a,b}_\rho$-invariant
  Beltrami coefficients supported on $\Omega(\Gamma^{a,b}_\rho)$. By
  \zcref{prp:invariant-beltrami} each $\mu\in\ms B$ has normalised solution
  $f^\mu$ conjugating $\Gamma^{a,b}_\rho$ to a Kleinian group, and by
  \zcref{prp:qc_def_normalisation} that group has a well defined marked
  parameter $\tilde\rho(\mu)$; by \zcref{existthm} the map $\tilde\rho:\ms B\to\C$ is
  holomorphic along every complex line, and its image is exactly $\QH(\rho)$:
  a quasiconformal conjugacy has Beltrami coefficient supported on
  $\Omega(\Gamma^{a,b}_\rho)$ up to a null set, because the limit set of $\Gamma^{a,b}_\rho$ has measure zero by
  Ahlfors' theorem for geometrically finite groups~\cite{ahlfors66}; the group $\Gamma^{a,b}_\rho$ is geometrically
  finite by \zcref{lem:standard-core}(1), and $\Omega(\Gamma^{a,b}_\rho)$ is non-empty.

  Suppose $\tilde\rho$ were constant, so that $\QH(\rho)=\{\rho\}$. Re-marking by $x\mapsto x^{-1}$ identifies
  $\Gamma^{a,b}_\rho$ with $\Gamma^{a,b}_{c-\rho}$ up to conjugacy, by \zcref{cor:slice-symmetries}, and carries a marked
  quasiconformal deformation of the one with parameter $\rho''$ to a marked quasiconformal deformation of the other with
  parameter $c-\rho''$; hence $\QH(c-\rho)=c-\QH(\rho)=\{c-\rho\}$, and \zcref{lem:twisted-conjugacy} would make $\mc
    R^{a,b}\subseteq\{\rho,c-\rho\}$. But $\mc R^{a,b}$ contains $\{\abs{\rho}>4\}$ by \zcref{lem:large-rho}. So $\tilde\rho$ is not
  constant.

  The ball $\ms B$ is convex, so if $\tilde\rho$ were constant on every complex line through a given $\mu_1$ it would be
  constant on $\ms B$. Hence for every $\mu_1\in\ms B$ there is a complex line through $\mu_1$ on which $\tilde\rho$ restricts
  to a nonconstant holomorphic function of one variable, and the image of that line already contains a neighbourhood of
  $\tilde\rho(\mu_1)$. Therefore $\QH(\rho)=\tilde\rho(\ms B)$ is open.
\end{proof}

We may now prove the main result of this chapter.
\begin{thm}\label{thm:one-deformation-space}
  Let $3\leq a\leq b\leq\infty$. Then $\mc R^{a,b}=\QH(\rho)$ for every
  $\rho\in\mc R^{a,b}$. Consequently $\mc R^{a,b}$ is connected,
  $\mc R^{a,b}\union\{\infty\}$ is a simply connected domain in $\hat\C$, and
  \[
    \mc R^{a,b} \cong \Teich(S[a,b])/\Mod_0 = \IH^2/\langle z\mapsto z+2\rangle.
  \]
\end{thm}
\begin{proof}
  Every group of the slice has the standard marked core and is geometrically
  finite (\zcref{lem:standard-core});  this is what \zcref{lem:twisted-conjugacy}
  and \zcref{lem:qh-open} use, for every $\rho$ and not only for one component.
  Choose $\rho_0$ with $\abs{\rho_0}>8$. Since $\abs{c}=4\sin A\sin B\leq4$ we also
  have $\abs{c-\rho_0}>4$, so both $\rho_0$ and $c-\rho_0$ lie in the set
  $E=\{\abs{\rho}>4\}$, which by \zcref{lem:large-rho} is contained in
  $\mc R^{a,b}$ and is connected.

  By \zcref{lem:twisted-conjugacy}, $E\subseteq\QH(\rho_0)\union\QH(c-\rho_0)$. These two classes are equal or disjoint,
  and both are open by \zcref{lem:qh-open}. If they were disjoint then $E$ would be the union of two disjoint open sets,
  each nonempty because $\rho_0\in\QH(\rho_0)\inter E$ and $c-\rho_0\in\QH(c-\rho_0)\inter E$, contradicting
  connectedness of $E$. Hence $\QH(\rho_0)=\QH(c-\rho_0)$, and \zcref{lem:twisted-conjugacy} gives $\mc
    R^{a,b}=\QH(\rho_0)$. As the classes partition the slice, every class equals the whole slice.

  For the consequences, $\QH(\rho_0)$ is the image of the connected ball $\ms B$ under $\tilde\rho$, so the slice is
  connected. The identification of the slice with $\IH^2/\langle z\mapsto z+2\rangle$ is obtained in three steps.
  \begin{enumerate}
    \item The group $\Gamma^{a,b}_{\rho_0}$ is geometrically finite and $\Omega(\Gamma^{a,b}_{\rho_0})$ is connected
          (\zcref{lem:standard-core}). For such a group, Ahlfors--Bers theory, in the form due to Bers, Maskit and
          Kra which is valid for groups with torsion~\cite{maskit71,kra72}, identifies the marked deformation space
          with $\Teich\bigl(\ms S(\Gamma^{a,b}_{\rho_0})\bigr)$ modulo the classes acting trivially on the marked
          group, that is with $\Teich(S[a,b])/\Mod_0$. In the torsion-free pared setting this covering, with deck
          group the orientation-preserving classes pared homotopic to the identity,
          is~\cite[Theorem~4.3]{namazi2012nonrealizability}, and invariant Beltrami coefficients on the cover of
          \zcref{lem:jordan-cover} give the equivariant version, the kernel still having to be computed downstairs.
    \item By \zcref{prp:twist-kernel}, $\Mod_0=\langle T_\delta\rangle$.
    \item By \zcref{prp:twist-kernel}, there is a coordinate $\Teich(S[a,b])\cong\IH^2$ in which $T_\delta$ acts by
          $z\mapsto z+2$, so that $\Teich(S[a,b])/\Mod_0=\IH^2/\langle z\mapsto z+2\rangle$.
  \end{enumerate}
  Finally $\IH^2/\langle z\mapsto z+2\rangle$ is conformally a punctured disc. Hence $\mc R^{a,b}$ is a doubly
  connected domain in $\hat\C$, exactly one of the two components of $\hat\C\setminus\mc R^{a,b}$ is a single point,
  and this point corresponds to the puncture. By \zcref{lem:large-rho} the set $\{\abs{\rho}>4\}$ is contained in
  $\mc R^{a,b}$, so $\infty$ is an isolated point of $\hat\C\setminus\mc R^{a,b}$ and $\{\infty\}$ is a component of
  $\hat\C\setminus\mc R^{a,b}$. Therefore the puncture corresponds to $\rho=\infty$, the set
  $\hat\C\setminus(\mc R^{a,b}\union\{\infty\})$ is connected, and $\mc R^{a,b}\union\{\infty\}$ is a simply connected
  domain.
\end{proof}

\begin{figure}
  \centering
  \includegraphics[width=\textwidth]{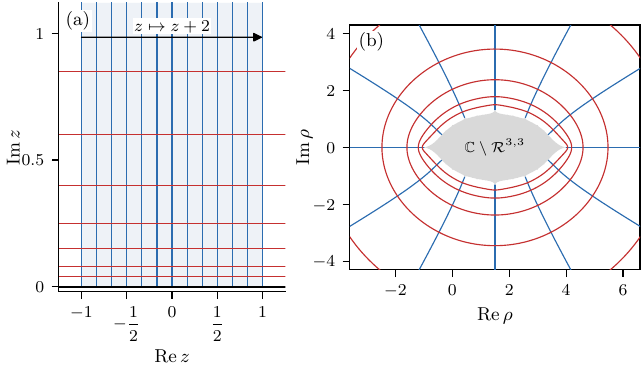}
  \caption{The covering $\IH^2\to\IH^2/\langle z\mapsto z+2\rangle\cong\mc R^{3,3}$ of
    \zcref{thm:one-deformation-space}, normalised as in \zcref{prp:jordan-marking}. (a) The geodesics $\Re z=k/6$,
    $k\in\Z$ (blue), and the horocycles $\Im z=0.04$, $0.08$, $0.15$, $0.25$, $0.4$, $0.6$, $0.85$ (red). (b) Their
    images in $\mc R^{3,3}$; the complement of the slice is shaded. Computed numerically from the boundary values
    given by \zcref{thm:jordan-boundary}.\label{fig:uniformisation}}
\end{figure}

The covering $\IH^2\to\mc R^{a,b}$ of \zcref{thm:one-deformation-space} is shown in \zcref{fig:uniformisation} for $a=b=3$.

\begin{cor}\label{prp:qc-distance}
  Let $3\leq a\leq b\leq\infty$, and equip $\mc R^{a,b}$ with its
  Poincar\'e metric of curvature $-1$.  For $\rho,\rho'\in\mc R^{a,b}$
  there is a quasiconformal map $h:\hat\C\to\hat\C$ conjugating the
  marked generators of $\Gamma^{a,b}_\rho$ to those of
  $\Gamma^{a,b}_{\rho'}$, with
  \begin{displaymath}
    K(h)\leq\exp d_{\mathrm{hyp}}^{\mc R^{a,b}}(\rho,\rho').
  \end{displaymath}
\end{cor}
\begin{proof}
  Use the covering
  $\Teich(S[a,b])=\IH\to\mc R^{a,b}$ of
  \zcref{thm:one-deformation-space}.  With the convention
  $d_T=\frac12\log K$, the Teichm\"uller metric of the four-marked
  sphere is half the curvature $-1$ hyperbolic metric~\cite{imayoshi_taniguchi}.  Choose lifts
  $z,z'$ of $\rho,\rho'$ realising the quotient hyperbolic distance;
  the minimum over the translates $z'+2n$ is attained, since their
  distances from $z$ tend to infinity as $\abs{n}\to\infty$.
  The extremal map between these marked conformal boundaries has
  dilatation
  \begin{displaymath}
    \exp(2d_T(z,z'))=\exp d_{\mathrm{hyp}}^{\mc R^{a,b}}(\rho,\rho').
  \end{displaymath}
  Lift its Beltrami coefficient to $\Omega(\Gamma^{a,b}_\rho)$ and extend it by zero on the limit set. It is group
  invariant and has the same essential supremum. Solving the Beltrami equation therefore gives a sphere conjugacy with
  this dilatation; the Ahlfors--Bers identification in \zcref{thm:one-deformation-space} identifies the resulting marked
  group with $\Gamma^{a,b}_{\rho'}$. The deck transformations are in $\Mod_0$, so the choice of lift does not change the
  marked group. Finally a M\"obius normalisation gives the stated generators without changing dilatation.
\end{proof}

One consequence will be needed in \zcref{sec:rational-pleating}: the limit set varies continuously across the slice.

\begin{lem}\label{lem:limit-set-continuity}
  Let $3\leq a\leq b\leq\infty$.  The map $\rho\mapsto\Lambda(\Gamma^{a,b}_\rho)$
  is continuous on $\mc R^{a,b}$ for the Hausdorff metric on closed subsets of
  $\hat\C$.  More precisely, for every $\rho_0\in\mc R^{a,b}$ and every
  $\rho\in\mc R^{a,b}$ near $\rho_0$ there is a quasiconformal
  $f_\rho:\hat\C\to\hat\C$ with $f_\rho Xf_\rho^{-1}=X$,
  $f_\rho Y_{\rho_0}f_\rho^{-1}=Y_\rho$, hence
  $\Lambda(\Gamma^{a,b}_\rho)=f_\rho(\Lambda(\Gamma^{a,b}_{\rho_0}))$, and
  $f_\rho\to\id $ uniformly on $\hat\C$ as $\rho\to\rho_0$.
\end{lem}
\begin{proof}
  Fix $\rho_0\in\mc R^{a,b}$. By \zcref{prp:qc-distance}, for every $\rho\in\mc R^{a,b}$ there is a quasiconformal
  homeomorphism $f_\rho$ of $\hat\C$ with $f_\rho Xf_\rho^{-1}=X$ and $f_\rho Y_{\rho_0}f_\rho^{-1}=Y_\rho$ whose maximal
  dilatation is at most $\exp d^{\mc R^{a,b}}_{\mathrm{hyp}}(\rho_0,\rho)$, which tends to $1$ as $\rho\to\rho_0$. The map
  $f_\rho$ fixes the fixed point $\infty$ of $X$ at which the eigenvalue of $X$ is $\alpha$, fixes the fixed point $0$ of
  $Y_{\rho_0}$ and $Y_\rho$ at which the eigenvalue is $\beta^{-1}$, and commutes with $X$; hence $f_\rho$ also fixes
  $X(0)=\alpha$. Quasiconformal homeomorphisms of $\hat\C$ which fix three given points and whose maximal dilatations tend
  to $1$ converge uniformly to the identity: by \zcref{compact} every sequence of such homeomorphisms has a uniformly
  convergent subsequence, and the limit of the subsequence is a M\"obius transformation which fixes three points. Since
  $\Lambda(\Gamma^{a,b}_\rho)=f_\rho(\Lambda(\Gamma^{a,b}_{\rho_0}))$, the limit sets converge in the Hausdorff metric.
\end{proof}

%% file: sections/04-peripheral.tex
\chapter{Peripheral geometry}\label{sec:peripheralgps}

For each rational slope, the Farey word admits two canonical factorisations into conjugates of the original generators. The main result of
this chapter, \zcref{lem:pl_ray_is_glued_discs}, states that peripherality of the two resulting subgroups determines the entire convex-core
boundary: it consists of their Nielsen orbifolds, glued along the Farey geodesic. The theorem also provides a sufficient condition for
membership in the Riley slice. We identify the subgroups topologically and express the shear and bending along their common boundary in
terms of two Farey traces. These results will be used to identify rational pleating rays and to estimate their geometry near cusps.

Throughout this chapter $3\leq a\leq b\leq\infty$, with $C_\infty=\Z$ and $1/\infty=0$. The order-two cases are obtained from the index-two
subgroup of type $(b,b)$ in \zcref{prp:order-two-reduction}.

\begin{defn}\label{defn:peripheral}
  Let $\Gamma$ be a Kleinian group. A non-elementary subgroup $F\leq\Gamma$ is \df{F-peripheral} if there is an open round
  disc $\Delta\subset\Omega(\Gamma)$ such that $F$ preserves $\Delta$ and acts on $\Delta$ as a Fuchsian group. Such a disc
  $\Delta$ is called a \df{peripheral disc} of $F$. The subgroup $F$ is \df{strongly F-peripheral} if $F$ has a
  peripheral disc $\Delta$ with
  \[
    \partial\Delta\cap\Lambda(\Gamma)=\Lambda(F).
  \]
  Whenever an F-peripheral subgroup $F$ is considered, one peripheral disc $\Delta(F)$ of $F$ is fixed. The plane in
  $\IH^3$ spanned by $\partial\Delta(F)$ is denoted by $H(F)$, and $N(F)=\hconv \Lambda(F)\subset H(F)$ is the \df{Nielsen region}
  of $F$. The interior of $N(F)$ always means the interior of $N(F)$ relative to $H(F)$.
\end{defn}

\begin{figure}
  \includegraphics[width=.5\linewidth]{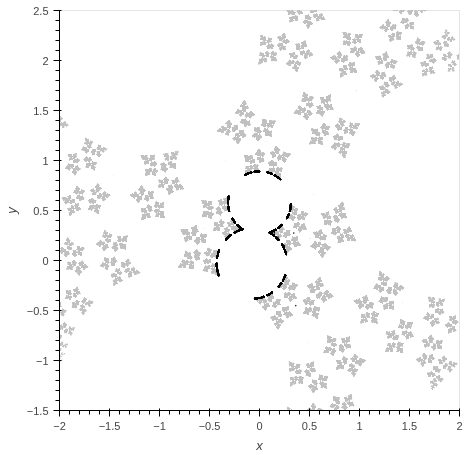}
  \caption{The limit set of $ \Gamma^{3,3}_{\rho} $, where $ \rho \approx 0.415764 + 1.092i$ lies on the $2/3 $ pleating ray, together with two highlighted F-peripheral discs.\label{fig:ks_motivating_limit_set}}
\end{figure}

Two examples of F-peripheral groups are shown in \zcref{fig:ks_motivating_limit_set}. They were originally introduced by Keen and Series~\cite{keen94}
as a replacement for the original combinatorial theory of circle patterned limit sets that they used for their study of the Maskit slice~\cite{keen93}.
There are still many interesting questions about the combinatorics of the patterns of circles which arise from F-peripheral subgroups, see Mumford, Series, and Wright~\cite{indras_pearls}
and the references in Elzenaar~\cite[\S 2]{elzenaar25a}.

\begin{figure}
  \centering
  \includegraphics[width=.86\textwidth]{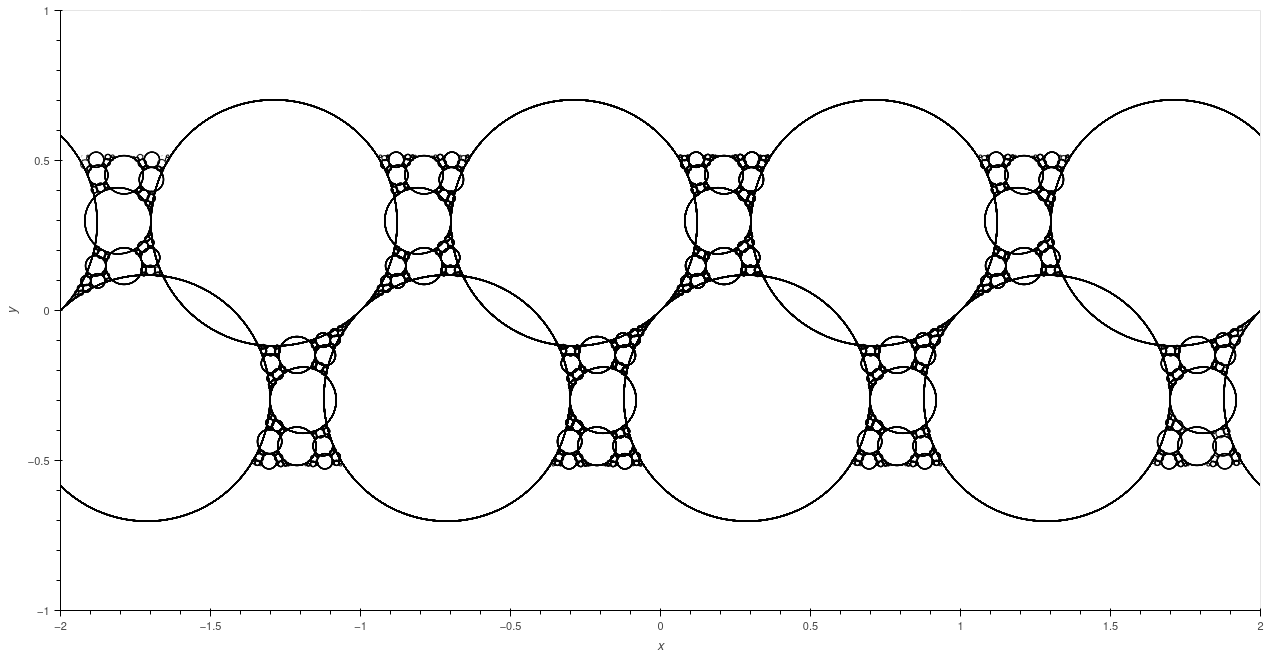}
  \caption{The convex-hull boundary for a point on the $2/3$ pleating
    ray of $\mc R^{\infty,\infty}$, with
    $\rho\approx-1.68004+1.65754i$.}\label{fig:hconv}
\end{figure}

The main result of this chapter (\zcref{lem:pl_ray_is_glued_discs}) is essentially a local-to-global result: existence of a pair of non-conjugate F-peripheral groups in a discrete representation $\Gamma_\rho^{a,b}$
of $ C_a * C_b $ that are glued along a Farey word certifies membership $ \rho \in \mc{R}^{a,b} $ and determines the structure of the convex core boundary $ \partial \ms{C}(\Gamma) $.
The point is essentially that the combinatorics of the entire circle pattern supporting $ \hconv \Lambda(\Gamma_\rho^{a,b}) $ (as depicted in \zcref{fig:hconv}) are entirely determined
by the geometric group theory of an adjacent pair of disc stabilisers.

We also prove a bending formula (\zcref{prp:bending-formula}) that computes the dihedral angle across the bending angle of the convex core boundary of groups in the elliptic slices whose pleating locus
is a simple closed curve, generalising results of Parker and Series~\cite{parkerseries95}.

\section{Construction of F-peripheral subgroups}

We start with a criterion in the Fuchsian case. A \df{boundary hyperbolic} is a primitive generator of the stabiliser of a boundary
geodesic of a Nielsen region.

\begin{figure}
  \centering
  \includegraphics[width=.55\textwidth]{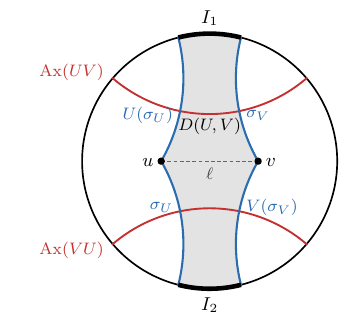}
  \caption{The fundamental domain $D(U,V)=D_U\inter D_V$ of \zcref{lem:sign} for $m=n=3$, in the disc model of $\IH^2$,
    with the fixed points $u$ and $v$ at distance $1.6$, so that $\tr(UV)\approx-3.37$. The region $D_U$ is bounded by
    the rays $\sigma_U$ and $U(\sigma_U)$ from $u$, and $D_V$ by the rays $\sigma_V$ and $V(\sigma_V)$ from $v$; the
    thick arcs $I_1$ and $I_2$ are the two arcs of part (4) of the lemma. The geodesics $\Ax(UV)$ and $\Ax(VU)$ are
    boundary geodesics of the Nielsen region of $F$.\label{fig:fuchsian_domain}}
\end{figure}

The fundamental domain constructed in the following lemma is shown in \zcref{fig:fuchsian_domain}.

\begin{lem}\label{lem:sign}\label{lem:disc_quotient}
  \label{lem:primitive_trace}\label{lem:elliptic_elliptic_putative_domain}
  \label{lem:parabolic_putative_domain}
  Let $m,n\in\{3,4,\ldots,\infty\}$, put $1/\infty=0$, and let $U,V\in\SL(2,\R)\setminus\{I\}$ with
  $\tr U=2\cos(\pi/m)$ and $\tr V=2\cos(\pi/n)$. Let $F$ be the subgroup of $\PSL(2,\R)$ generated by the images of $U$
  and $V$. The following conditions are equivalent:
  \begin{enumerate}
    \item $\tr(UV)<-2$;
    \item $F$ is discrete, $F$ is the free product of the cyclic groups generated by the image of $U$ and by the image of
          $V$, and the quotient by $F$ of the Nielsen region of $F$ is a disc with two cone points (punctures for infinite
          order) of orders $m$ and $n$, which are the images of the fixed points of $U$ and of $V$, and with one geodesic
          boundary component, whose stabiliser in $F$ is generated by the image of $UV$.
  \end{enumerate}
  Suppose that (1) and (2) hold. Then $\IH^2/F$ is the union of the quotient by $F$ of the Nielsen region of $F$ and of
  one funnel, and the image of $UV^{-1}$ does not generate the stabiliser in $F$ of a boundary geodesic of the Nielsen
  region of $F$. Moreover, let $u$ and $v$ be the fixed points of $U$ and of $V$ in $\IH^2\union\R\union\{\infty\}$, and
  let $\ell$ be the geodesic which joins $u$ and $v$. Let $D_U\subset\IH^2$ be the open region which is symmetric about
  $\ell$, contains the part of $\ell$ between $u$ and $v$, and is bounded by two geodesics $\sigma_U$ and $U(\sigma_U)$:
  two rays from $u$ which form the angle $2\pi/m$ if $m<\infty$, and two geodesics which end at $u$ if $m=\infty$. Define
  $D_V$ in the same way. Then:
  \begin{enumerate}
    \item[(3)] $u\neq v$, the sets $\IH^2\setminus D_U$ and $\IH^2\setminus D_V$ are disjoint, and $D(U,V)=D_U\inter D_V$
          is a fundamental domain for $F$ on $\IH^2$;
    \item[(4)] the intersection of the closures of $D_U$ and $D_V$ in $\hat\C$ meets $\R\union\{\infty\}$ in two closed
          arcs which contain no limit point of $F$, and in those of the points $u$, $v$ which are fixed points of
          parabolic elements;
    \item[(5)] the endpoints of the four geodesics which bound $D_U$ and $D_V$ are continuous functions of the pair
          $(U,V)$ on the set of all pairs which satisfy (1) for the given $m$ and $n$.
  \end{enumerate}
\end{lem}
\begin{proof}
  For $\theta\in\R$ write $R_\theta=\begin{psmallmatrix}\cos\theta&\sin\theta\\-\sin\theta&\cos\theta\end{psmallmatrix}$,
  and put $\alpha=\pi/m$, $\beta=\pi/n$. The transformation $R_\theta$ fixes $i$ and has derivative $e^{2i\theta}$ at
  $i$.

  \emph{Reductions.} Both conditions are symmetric in $U$ and $V$, because $VU=U^{-1}(UV)U$. Both conditions are
  unchanged if $(U,V)$ is replaced by $(U^{-1},V^{-1})$, because $U^{-1}V^{-1}=(VU)^{-1}$, and unchanged under
  simultaneous conjugation in $\SL(2,\R)$. If $u=v$, then $F$ is abelian, so (2) fails, and
  $\tr(UV)\in\{2\cos(\alpha+\beta),2\cos(\alpha-\beta)\}$ is greater than $-2$, so (1) fails. Hence we may assume
  $u\neq v$, and after these operations the pair $(U,V)$ has one of the following three forms, with
  $\epsilon\in\{1,-1\}$.
  \begin{itemize}
    \item $m,n<\infty$: $U=R_\alpha$ and $V=AR_{\epsilon\beta}A^{-1}$ with
          $A=\begin{psmallmatrix}e^{d/2}&0\\0&e^{-d/2}\end{psmallmatrix}$, where $d>0$ is the hyperbolic distance of
          $u=i$ and $v=e^di$. Then
          \[
            \tr(UV)=2\cos\alpha\cos\beta-2\epsilon\sin\alpha\sin\beta\cosh d .
          \]
    \item $m<n=\infty$: $U=R_\alpha$ and $V=\begin{psmallmatrix}1&\epsilon t\\0&1\end{psmallmatrix}$ with $t>0$, so
          $u=i$, $v=\infty$. Then $\tr(UV)=2\cos\alpha-\epsilon t\sin\alpha$.
    \item $m=n=\infty$: $U=\begin{psmallmatrix}1&t\\0&1\end{psmallmatrix}$ and
          $V=\begin{psmallmatrix}1&0\\-\epsilon s&1\end{psmallmatrix}$ with $t,s>0$, so $u=\infty$, $v=0$. Then
          $\tr(UV)=2-\epsilon ts$.
  \end{itemize}
  In all three forms $\tr(UV)>-2$ if $\epsilon=-1$, and $\tr(UV)<2$ if $\epsilon=1$. For $\epsilon=1$, condition (1) is
  equivalent to
  \begin{equation}\label{eq:sign-inequalities}
    \cosh d>\frac{1+\cos\alpha\cos\beta}{\sin\alpha\sin\beta},\qquad
    t>2\cot(\alpha/2),\qquad ts>4
  \end{equation}
  in the three forms respectively.

  \emph{The domains.} Let $\epsilon=1$. In all three forms $\ell$ lies on the imaginary axis. In the first form $D_U$ is
  the wedge at $i$ of angle $2\alpha$ which opens upwards and $D_V$ is the wedge at $e^di$ of angle $2\beta$ which opens
  downwards. By the dual law of cosines, the two bounding rays in $\{\Re z>0\}$ meet in $\IH^2\union\R$ if and only if
  $\sin\alpha\sin\beta\cosh d\leq1+\cos\alpha\cos\beta$. In the second form the rays which bound $D_U$ end at
  $\pm\cot(\alpha/2)$ and $D_V=\{\abs{\Re z}<t/2\}$. In the third form $D_U=\{\abs{\Re z}<t/2\}$ and $D_V$ is the
  complement in $\IH^2$ of the two closed half-discs with diameters $[0,2/s]$ and $[-2/s,0]$. Hence, in each form,
  \eqref{eq:sign-inequalities} holds if and only if the geodesics which bound $D_U$ are disjoint from the geodesics
  which bound $D_V$ and have no common endpoint with them. This implies that $\IH^2\setminus D_U$ and
  $\IH^2\setminus D_V$ are disjoint. Assertion (5) follows, since $u$, $v$ and the bounding geodesics are determined
  continuously by $(U,V)$.

  \emph{(1) implies (2), (3) and (4).} Suppose (1). Then $\epsilon=1$ and \eqref{eq:sign-inequalities} holds. The
  regions $D_U$ and $D_V$ are fundamental domains for the cyclic groups generated by the images of $U$ and $V$, and
  $\IH^2\setminus D_U$ and $\IH^2\setminus D_V$ are disjoint. By Klein's combination theorem~\cite[\S VII.A]{maskit}
  (see also \cite[Theorem~2.3(ii), Propositions~4.1--4.2]{knapp69}), the group $F$ is discrete, $F$ is the free product
  of these two cyclic groups, and $D=D_U\inter D_V$ is a fundamental domain for $F$. This is (3). The closure of $D$ in
  $\hat\C$ meets $\R\union\{\infty\}$ in two closed arcs $I_1,I_2$ of positive length and in the fixed points of the
  parabolic generators. In each of the three forms the arcs can be labelled such that $I_1$ joins $p$ to $q$ and $I_2$ joins $U(p)$ to
  $V^{-1}(q)$, where $p$ is an endpoint of $\sigma_U$ or of $U(\sigma_U)$ and $q$ is an endpoint of $\sigma_V$ or of
  $V(\sigma_V)$.
  The side pairings $U$ and $V$ of $D$ glue $D_U$ to a disc with one cone point or puncture, and likewise $D_V$; hence
  $\IH^2/F$ is a sphere with two cone points or punctures, of orders $m$ and $n$, and with one further end, and the
  arcs $I_1$, $I_2$ are glued to a circle which compactifies this end. Therefore the points of $I_1\union I_2$ are not
  limit points of $F$, which is (4), the further end is a funnel, and the quotient of the Nielsen region is a disc with
  two cone points or punctures and one geodesic boundary component. The arc $I_1\union V(I_2)$ joins $p$ to $VU(p)$, so
  the component $J$ of $(\R\union\{\infty\})\setminus\Lambda(F)$ which contains $I_1$ is invariant under $VU$, and
  $I_1\union V(I_2)$ is a fundamental arc for the stabiliser of $J$ in $F$. Hence this stabiliser is generated by the
  image of $VU$. The boundary geodesic of the Nielsen region which has the same endpoints as $J$ has the same
  stabiliser, and every boundary geodesic of the Nielsen region is a translate of this one. Since $UV=U(VU)U^{-1}$,
  this proves (2), and it proves the statement about the funnel.

  \emph{(2) implies (1).} Suppose (2). Then $u\neq v$ and we are in one of the three forms. Suppose that
  $\tr(UV)\geq-2$. If $\epsilon=1$, then $\tr(UV)\in[-2,2)$, so the image of $UV$ is elliptic, parabolic or trivial. If
  $\epsilon=-1$, then the pair $(U,V^{-1})$ has $\epsilon=1$, and the same conclusion holds for the image of $UV^{-1}$
  unless $\tr(UV^{-1})<-2$. An elliptic or trivial element of the discrete group $F$ has finite order, and a parabolic
  element of $F$ is conjugate into the stabiliser of a puncture, that is, into one of the two cyclic factors. The
  elements $UV$ and $UV^{-1}$ of the free product are cyclically reduced of length two, so they have infinite order and
  are not conjugate into a factor. Hence $\epsilon=-1$ and $\tr(UV^{-1})<-2$. By the implication already proved,
  applied to $(U,V^{-1})$, the stabiliser of a boundary geodesic of the Nielsen region is generated by the image of
  $UV^{-1}$. By (2) the same holds for $UV$, and the quotient has only one boundary component, so $UV$ is conjugate in
  $F$ to $UV^{-1}$ or to $VU^{-1}$. Two cyclically reduced words of a free product are conjugate only if they are
  cyclic permutations of each other, and neither $V=V^{-1}$ nor $U=U^{-1}$ holds, because $m,n\geq3$. This contradiction
  proves (1).

  \emph{The element $UV^{-1}$.} Suppose that (1) and (2) hold and that the image of $UV^{-1}$ generates the stabiliser
  of a boundary geodesic. Then (2) holds for the pair $(U,V^{-1})$, hence $\tr(UV^{-1})<-2$ by the implication just
  proved. This contradicts
  \begin{equation}\label{eq:trace-sum}
    \tr(UV)+\tr(UV^{-1})=\tr U\,\tr V=4\cos(\pi/m)\cos(\pi/n)>0 .\qedhere
  \end{equation}
\end{proof}

\begin{lem}\label{lem:conjugates-converge}
  Let $g\in\PSL(2,\C)$ and let $(f_k)_{k\geq1}$ be a sequence of homeomorphisms of $\hat\C$ such that $f_k\to\id$
  uniformly on $\hat\C$ and such that $g_k=f_kgf_k^{-1}$ is a M\"obius transformation for every $k$. Then $g_k\to g$ in
  $\PSL(2,\C)$. Moreover, let $\tilde g\in\SL(2,\C)$ be a lift of $g$ and let $\tilde g_k\in\SL(2,\C)$ be lifts of $g_k$
  with $\tilde g_k\to\tilde g$. If $g$ is parabolic, or if $g$ is elliptic of finite order, then
  $\tr\tilde g_k=\tr\tilde g$ for all sufficiently large $k$.
\end{lem}
\begin{proof}
  Since $d_{\mathrm{sph}}(f_k^{-1}(z),z)=d_{\mathrm{sph}}(w,f_k(w))$ for $w=f_k^{-1}(z)$, the homeomorphisms $f_k^{-1}$
  converge to $\id$ uniformly. As $g$ is uniformly continuous on $\hat\C$, it follows that $g_k\to g$ uniformly on
  $\hat\C$, hence in $\PSL(2,\C)$. The transformation $g_k$ is conjugate to $g$ by a homeomorphism, so $g_k$ has the
  same order and the same number of fixed points as $g$. If $g$ has finite order $m$, then $\tilde g_k^{\,m}=\pm I$, so
  $\tr\tilde g_k$ lies in the finite set $\{2\cos(\pi j/m):j\in\Z\}$. If $g$ is parabolic, then $g_k$ has exactly one
  fixed point, so $g_k$ is parabolic and $\tr\tilde g_k\in\{2,-2\}$. In both cases the numbers $\tr\tilde g_k$ lie in
  a finite set and converge to $\tr\tilde g$, so $\tr\tilde g_k=\tr\tilde g$ for all sufficiently large $k$.
\end{proof}

\begin{lem}\label{lem:horodisc-survives}
  Let $h$ be a homeomorphism of $\hat\C$ such that $h(\infty)=\infty$ and such that $h$ commutes with the translation
  $z\mapsto z+1$. Suppose that $\abs{\Im h(x)}<1$ for every $x\in[0,1]$ and that $\Im h(2i)>1$. Then
  \[
    \{z\in\C:\Im z>1\}\subset h(\IH^2).
  \]
\end{lem}
\begin{proof}
  Since $h$ commutes with $z\mapsto z+1$, we have $\abs{\Im h(x)}<1$ for every $x\in\R$. Hence the connected set
  $\{z\in\C:\Im z>1\}$ does not meet $h(\R\union\{\infty\})=h(\R)\union\{\infty\}$. The complement of
  $h(\R\union\{\infty\})$ in $\hat\C$ is the disjoint union of the two open sets $h(\IH^2)$ and
  $h(\hat\C\setminus\overline{\IH^2})$, and the point $h(2i)$ lies in $\{z\in\C:\Im z>1\}$ and in $h(\IH^2)$.
\end{proof}

\begin{lem}\label{lem:deform_peripheral}
  Let $T$ be a topological space and let $t_0\in T$. For every $t\in T$ let $f_t$ be a homeomorphism of $\hat\C$, with
  $f_{t_0}=\id$. Suppose that $f_t\to\id$ uniformly on $\hat\C$ as $t\to t_0$: for every $\varepsilon>0$ there is a
  neighbourhood $W_\varepsilon$ of $t_0$ in $T$ such that $d_{\mathrm{sph}}(f_t(z),z)<\varepsilon$ for all
  $t\in W_\varepsilon$ and all $z\in\hat\C$, where $d_{\mathrm{sph}}(z,w)=\dfrac{2\abs{z-w}}{\sqrt{1+\abs z^2}\,\sqrt{1+\abs w^2}}$ is the chordal metric of
$\hat\C$, extended to $\infty$ by continuity.

  Let $\Gamma$ be a Kleinian group such that, for every $t\in T$, the group $\Gamma_t=f_t\Gamma f_t^{-1}$ consists of
  M\"obius transformations. Let $F\leq\Gamma$ be a strongly F-peripheral subgroup of $\Gamma$ which is generated by two
  elements $U$ and $V$, each of which is a primitive elliptic element of order at least $3$ or a parabolic element, such
  that the positive-trace lifts $\tilde U,\tilde V\in\SL(2,\C)$ of $U$ and $V$ satisfy $\tr(\tilde U\tilde V)<-2$.
  Suppose that, for every $t\in T$, the group $F_t=f_tFf_t^{-1}$ is Fuchsian.

  Then there is a neighbourhood $W$ of $t_0$ in $T$ such that $F_t$ is F-peripheral in $\Gamma_t$ for every $t\in W$.
\end{lem}
\begin{proof}
  If the conclusion fails, then for every $k\geq1$ the neighbourhood $W_{1/k}$ contains a point $t_k$ such that
  $F_{t_k}$ is not F-peripheral in $\Gamma_{t_k}$, and $f_{t_k}\to\id$ uniformly on $\hat\C$. It therefore suffices to
  prove that $F_{t_k}$ is F-peripheral in $\Gamma_{t_k}$ for all large $k$, for every sequence $(t_k)_{k\geq1}$ in $T$
  such that $f_{t_k}\to\id$ uniformly on $\hat\C$. Fix such a sequence and write $f_k$, $\Gamma_k$, $F_k$ for
  $f_{t_k}$, $\Gamma_{t_k}$, $F_{t_k}$; put $U_k=f_kUf_k^{-1}$, $V_k=f_kVf_k^{-1}$, and $f_0=\id$, $\Gamma_0=\Gamma$,
  $F_0=F$, $U_0=U$, $V_0=V$. Let $\Delta_0\subset\Omega(\Gamma_0)$ be the disc of \zcref{defn:peripheral} for $F_0$ and
  let $C_0=\partial\Delta_0$. Since $f_k$ conjugates $\Gamma_0$ to $\Gamma_k$, we have
  $\Lambda(\Gamma_k)=f_k(\Lambda(\Gamma_0))$, $\Omega(\Gamma_k)=f_k(\Omega(\Gamma_0))$ and
  $\Lambda(F_k)=f_k(\Lambda(F_0))$. All assertions about an index $k\geq1$ are claimed for large $k$.

  \emph{The polygons converge.} By \zcref{lem:conjugates-converge}, $U_k\to U_0$ and $V_k\to V_0$, and the lifts
  $\tilde U_k\to\tilde U_0$, $\tilde V_k\to\tilde V_0$ have the traces of $\tilde U_0$ and $\tilde V_0$. The number
  $\tr(\tilde U_k\tilde V_k)$ is real, because $F_k$ is Fuchsian, and converges to $\tr(\tilde U_0\tilde V_0)<-2$; hence
  $\tr(\tilde U_k\tilde V_k)<-2$. The invariant circle $C_k$ of $F_k$ is the circle through the images under $f_k$ of
  three fixed points of $\Lambda(F_0)$, so $C_k\to C_0$; let $\Delta_k$ be the disc bounded by $C_k$ which contains a
  fixed point of $\Delta_0$. After conjugation of $\Delta_k$ to $\IH^2$, \zcref{lem:sign} applies to
  $(\tilde U_k,\tilde V_k)$. Let $D_k=D_{U_k}\inter D_{V_k}$ be the fundamental domain for $F_k$ on $\Delta_k$ of
  \zcref{lem:sign}(3), let $E_k$ be the intersection of the closures of $D_{U_k}$ and $D_{V_k}$ in $\hat\C$, and let
  $P_k$ be the set of the fixed points of those of $U_k$, $V_k$ which are parabolic. By \zcref{lem:sign}(5), every
  limit of points $z_k\in E_k$ lies in $E_0$. By \zcref{lem:sign}(4), the set $(E_0\inter C_0)\setminus P_0$ contains no
  point of $\Lambda(F_0)$. Since $F_0$ is strongly F-peripheral, $\Delta_0\subset\Omega(\Gamma_0)$ and
  $C_0\inter\Lambda(\Gamma_0)=\Lambda(F_0)$, and therefore
  \begin{equation}\label{eq:deform-base}
    E_0\inter\Lambda(\Gamma_0)=P_0 .
  \end{equation}

  \emph{Horodiscs at the parabolic vertices.} Suppose that $V_0$ is parabolic with fixed point $v$, and choose
  $w\in\Lambda(F_0)\setminus\{v\}$. For $k\geq0$ let $M_k$ be the M\"obius transformation which maps $f_k(v)$, $f_k(w)$,
  $f_k(V_0(w))$ to $\infty$, $0$, $\varepsilon$, where $\varepsilon\in\{1,-1\}$ is chosen such that
  $M_0(\Delta_0)=\IH^2$. Then $M_k\to M_0$. The three points $f_k(v)$, $f_k(w)$, $f_k(V_0(w))=V_k(f_k(w))$ lie on
  $C_k$, so $M_k(C_k)=\R\union\{\infty\}$ and $M_k(\Delta_k)=\IH^2$; the parabolic transformation $M_kV_kM_k^{-1}$
  fixes $\infty$ and maps $0$ to $\varepsilon$, so $M_kV_kM_k^{-1}(z)=z+\varepsilon$. Hence $h_k=M_kf_kM_0^{-1}$ fixes
  $\infty$, commutes with $z\mapsto z+1$, and converges to $\id$ uniformly on $\hat\C$. For large $k$ the homeomorphism
  $h_k$ satisfies the hypotheses of \zcref{lem:horodisc-survives}, so $\{\Im z>1\}\subset h_k(\IH^2)=M_k(f_k(\Delta_0))$.
  Thus the horodisc $B_k=M_k^{-1}(\{\Im z>1\})$ of $\Delta_k$ at $f_k(v)$ satisfies
  \begin{equation}\label{eq:deform-horodisc}
    B_k\subset f_k(\Delta_0)\subset f_k(\Omega(\Gamma_0))=\Omega(\Gamma_k).
  \end{equation}
  By the definition of $D_{V_k}$ in \zcref{lem:sign}, $M_k(D_{V_k})=\{z\in\IH^2:x_k<\Re z<x_k+1\}$ with $x_k\to x_0$.
  The same applies to $U_0$ if $U_0$ is parabolic.

  \emph{The polygon contains no limit point.} We claim that $E_k\inter\Lambda(\Gamma_k)\subset P_k$ for large $k$.
  Otherwise, after passing to a subsequence, there are $z_k\in(E_k\inter\Lambda(\Gamma_k))\setminus P_k$ with
  $z_k\to z$. Then $z\in E_0$, and $z\in\Lambda(\Gamma_0)$ because $f_k^{-1}(z_k)\in\Lambda(\Gamma_0)$ and
  $f_k^{-1}(z_k)\to z$. By \eqref{eq:deform-base}, $z\in P_0$; say $z=v$ is the fixed point of the parabolic element
  $V_0$. Then $M_k(z_k)\to M_0(v)=\infty$, while $M_k(z_k)\neq\infty$ and $x_k\leq\Re M_k(z_k)\leq x_k+1$. Hence
  $\Im M_k(z_k)\to\infty$, so $z_k\in B_k\subset\Omega(\Gamma_k)$ for large $k$ by \eqref{eq:deform-horodisc}, a
  contradiction.

  \emph{Conclusion.} The closure of $D_k$ in $\Delta_k$ is contained in $E_k\setminus P_k\subset\Omega(\Gamma_k)$. The
  $F_k$-translates of this closure cover $\Delta_k$ and $\Omega(\Gamma_k)$ is $F_k$-invariant, so
  $\Delta_k\subset\Omega(\Gamma_k)$. Since $F_k$ is non-elementary and acts on $\Delta_k$ as a Fuchsian group, $F_k$ is
  F-peripheral in $\Gamma_k$.
\end{proof}

\begin{defn}\label{defn:circle_chain}
  For a reduced $p/q\in(0,1)$, the $p/q$-\df{circle chain}
  $\ms U^{a,b}_{p/q}(\rho)$ is the set of F-peripheral subgroups
  of $\Gamma^{a,b}_\rho$ admitting generators $U_1,U_2$ such that:
  \begin{enumerate}
    \item $U_1,U_2$ are primitive elliptics or parabolics;
    \item for odd $q$, their orders are $a,b$ in some order; for even $q$, both have order $a$ or both have order $b$;
    \item $U_1U_2$ is conjugate to $W_{p/q}(X,Y_\rho)^{\pm1}$,
          and $\tr(U_1U_2)<-2$ for the positive-trace generator lifts.
  \end{enumerate}
\end{defn}

Members of the circle chain are underlying subgroups; a generating pair is \df[normalised generating pair]{normalised} if its product is $W_{p/q}(X,Y_\rho)$.
Conjugation and, if necessary, replacement of $(U,V)$ by $(V^{-1},U^{-1})$ give a normalised pair. By \zcref{lem:sign}, their Nielsen
quotients are discs with two cone points or punctures and one geodesic boundary, represented by $U_1U_2$. The parity in (2) records whether
$\gamma(p/q)$ separates the two $a$-points from the two $b$-points, or separates each pair. For the canonical pairs below the product lift
is the prescribed Farey word, so (3) reads $\Phi^{a,b}_{p/q}(\rho)<-2$.

\begin{figure}
  \centering
  \includegraphics[width=.62\textwidth]{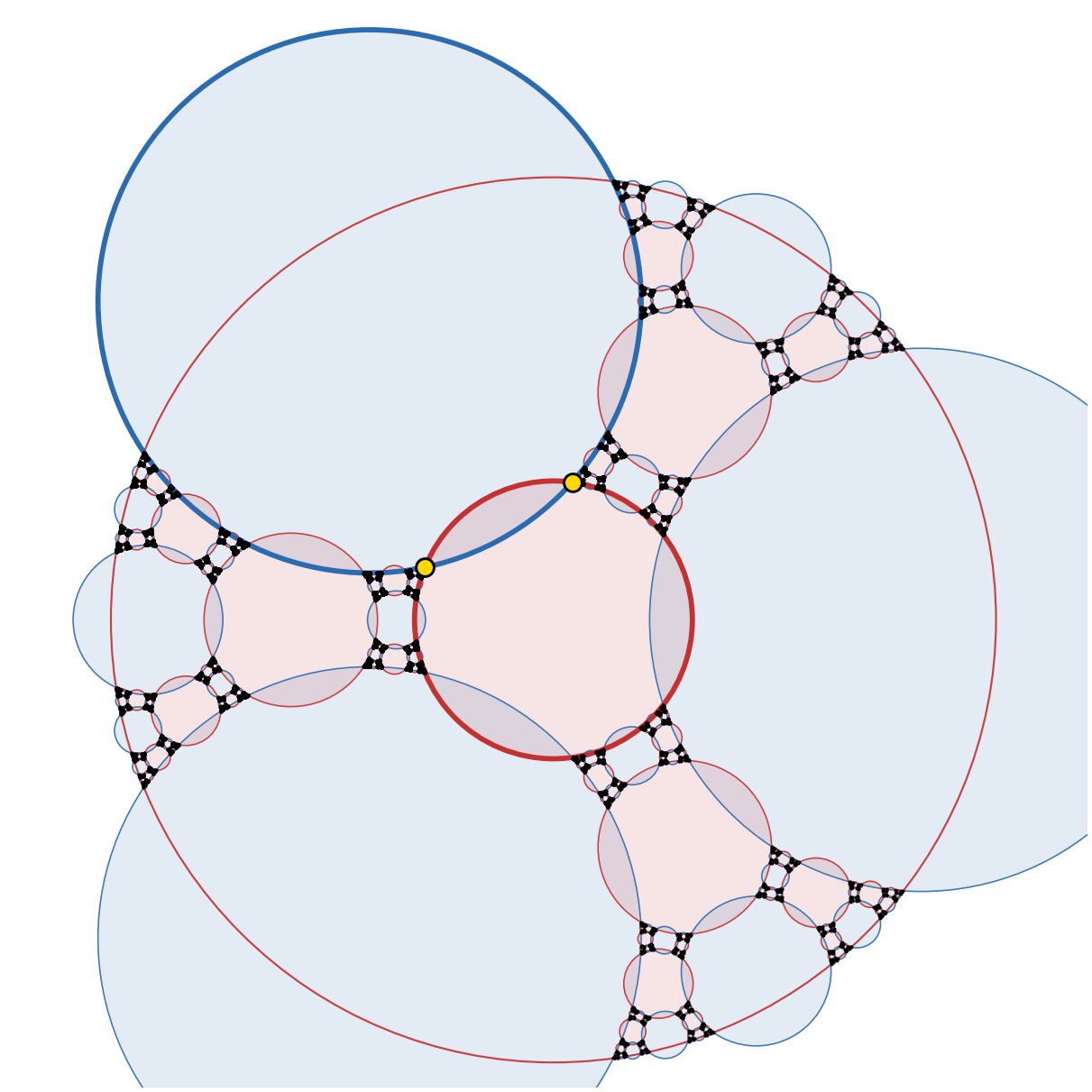}
  \caption{The peripheral discs of the members of the circle chain $\ms U^{3,3}_{1/2}(\rho)$ for
    $\rho=\frac32+\frac{\sqrt{11}}{2}i$, a point of the pleating ray of slope $1/2$ at which $\Phi^{3,3}_{1/2}(\rho)=-3$,
    drawn in the coordinate $1/z$. The two discs with thick boundaries are peripheral discs of the groups $P_1$ (blue)
    and $P_2$ (red) of \zcref{lem:peripheral-pair}, and the other discs are their translates under $\Gamma^{3,3}_\rho$;
    the large red circle bounds a disc which contains $\infty$. The limit set of $\Gamma^{3,3}_\rho$ is black, and the two
    marked points are the fixed points of $W_{1/2}(X,Y_\rho)$.\label{fig:circle_chain}}
\end{figure}

The peripheral discs of the members of a circle chain are shown in \zcref{fig:circle_chain}.

We use the words and lifts of \zcref{defn:word-conventions}. Throughout the algebraic arguments below, $G=C_a*C_b=\langle x\rangle*\langle
  y\rangle$, where $3\leq a\leq b\leq\infty$ and $C_\infty=\Z$.

\begin{lem}\label{lem:riley_words}
  Let $p/q\in(0,1)$ be reduced and write
  $W_{p/q}=w_1\cdots w_{2q}$, where $w_i=L_i^{e_i}$,
  $L_i=y$ for odd $i$ and $L_i=x$ for even $i$.
  \begin{enumerate}
    \item The exponent sequence is $2q$-periodic and satisfies
          \begin{equation}\label{eq:farey-exponents}
            e_i=(-1)^{i+1+\lfloor ip/q\rfloor}.
          \end{equation}
          Replacing $p$ by $-p$ reverses every exponent except those in positions
          $q$ and $2q$.
    \item The Riley word $R_{p/q}=w_1\cdots w_{q-1}$ satisfies
          \begin{equation}\label{eq:riley-splitting}
            W_{p/q}=R_{p/q}AR_{p/q}^{-1}x^{-1},\qquad
            A=\begin{cases*}
                x & $q$ even,\\
                y^{(-1)^p} & $q$ odd.
            \end{cases*}
          \end{equation}
          In particular the prefix of length $2q-1$ is conjugate to $A$.
  \end{enumerate}
\end{lem}
\begin{proof}
  These are \cite[Lemmas~2.2--2.4]{ems22b} in the conventions of
  \zcref{defn:word-conventions}. The expression in
  \eqref{eq:farey-exponents} is the formula \eqref{alsoRileywords}
  continued through the second half of the word.
\end{proof}

Write $R_{-p/q}$ for $R_{p/q}$ with all exponents reversed.

\begin{lem}\label{lem:riley_words_conjugates}
  Let $p/q\in(0,1)$ be reduced.
  \begin{enumerate}
    \item If $q$ is odd, let $s\in\{0,\ldots,2q-1\}$ be even with $sp\equiv-1\pmod q$, and let $J=w_1\cdots w_s$. Then
          \begin{equation}\label{eq:riley-splitting-reflected}
            J^{-1}W_{p/q}J=W_{-p/q}=R_{-p/q}AR_{-p/q}^{-1}x^{-1}.
          \end{equation}
    \item If $q$ is even, let $1\leq k<2q$ satisfy $kp\equiv-1\pmod{2q}$, let $J=w_1\cdots w_k$, and obtain $S$ from $R_{-p/q}$ by interchanging
          $x,y$. Then
          \begin{equation}\label{eq:riley-splitting-even}
            J^{-1}W_{p/q}J=SyS^{-1}y^{-1}.
          \end{equation}
  \end{enumerate}
\end{lem}
\begin{proof}
  Put $t_0=s$ for odd $q$ and $t_0=k$ for even $q$, and write
  $t_0p=Lq-1$. In either case $t_0+L$ is odd. Since
  \[
    \lfloor(t_0+j)p/q\rfloor=L+\lfloor(jp-1)/q\rfloor,
  \]
  the exponent $e_{t_0+j}$ equals $-e_j$ unless $q\mid j$, when it equals $e_j$. The letter type is unchanged for odd $q$ and interchanged
  for even $q$. Applying these observations to \eqref{eq:riley-splitting} gives both identities, as identities of free words and hence of the
  prescribed matrix lifts.
\end{proof}

For even $q$, reflection alone does not give the second factorisation: $R_{p/q}$ is a palindrome, $R_{-p/q}=R_{p/q}^{-1}$, and
$W_{-p/q}=R_{p/q}^{-1}W_{p/q}^{-1}R_{p/q}$.

\begin{lem}\label{lem:farey-primitive}
  For every reduced $p/q\in[0,1]$, the element $W_{p/q}\in G$ is primitive, and
  \[
    C_G(W_{p/q})=N_G(\langle W_{p/q}\rangle)=\langle W_{p/q}\rangle.
  \]
  For rational $s,t$, the words $W_s,W_t$ are conjugate up to inversion if and only if $s\equiv\pm t\pmod2$. Thus distinct slopes in $[0,1]$
  give distinct unoriented conjugacy classes.
\end{lem}
\begin{proof}
  The cyclic word $W_{p/q}$ has $2q$ alternating syllables, with exponents
  given by \eqref{eq:farey-exponents}. Consecutive floors differ by zero
  or one, so
  \[
    \#\{i\bmod2q:e_{i+1}=e_i\}=2p.
  \]
  The syllable length $2q$ and the number $2p$ of positions $i\bmod 2q$ with $e_{i+1}=e_i$ are unchanged under cyclic
  permutation and under inversion of the cyclic word; the exponents $e_i\in\{1,-1\}$ are determined by the cyclic word,
  because the orders of $x$ and $y$ exceed two.
  If $W_{p/q}=V^h$ with $h\geq2$, cyclic reduction expresses its cyclic word as $h$ repetitions of an alternating cyclic word of even
  length $2d$. This root word has an even number $2c$ of equal adjacent signs, since its number of sign changes is even. Hence $q=hd$ and
  $p=hc$, contrary to $\gcd(p,q)=1$.

  The centraliser acts by translations on the Bass--Serre axis of $W_{p/q}$. Trivial edge stabilisers make it cyclic, generated by a root of
  $W_{p/q}$, so it is $\langle W_{p/q}\rangle$. An axis-reversing normaliser would have order two, since its square fixes an edge. At its
  fixed axis vertex it exchanges the two incident axis edges, so it is conjugate to the intervening syllable $x^{\pm1}$ or $y^{\pm1}$, whose
  order exceeds two. This is impossible.

  The free-product conjugacy theorem~\cite[Corollary~1 to Proposition~I.1.2]{serreT} now recovers $q,p$ from the two cyclic invariants for slopes in $[0,1]$.
   For every rational $s$ we have $W_{s+2}=W_s$, because the exponents \eqref{eq:farey-exponents} do not change when
  $p$ is replaced by $p+2q$. Moreover $W_{-s}$ is conjugate to $W_s$ if $q$ is odd, by
  \eqref{eq:riley-splitting-reflected}, and to $W_s^{-1}$ if $q$ is even, by the identity
  $W_{-p/q}=R_{p/q}^{-1}W_{p/q}^{-1}R_{p/q}$ stated after \zcref{lem:riley_words_conjugates}. Hence $W_s$ and $W_t$ are
  conjugate up to inversion whenever $s\equiv\pm t\pmod 2$. Every rational slope is equivalent under $s\mapsto s+2$ and
  $s\mapsto-s$ to exactly one slope in $[0,1]$. This proves the last assertion.
\end{proof}

We will utilise some basic notions from Bass--Serre theory, so we recall some definitions and remarks. More comprehensive references
can be found in Serre~\cite{serreT}, Bridson and Haefliger~\cite{bridson_haefliger}, and Kapovich~\cite[Chapter~10]{kapovich}.

\begin{defn}\label{defn:bass-serre-tree}
    Let $a,b\in\{2,3,\ldots,\infty\}$ and let $G=C_a*C_b=\langle x\rangle*\langle y\rangle$, with $C_\infty=\Z$. Write
  $G_0=\langle x\rangle$ and $G_1=\langle y\rangle$. The \df{Bass--Serre tree} $\ms{T}$ of $G$ is the following
  graph~\cite[\S I.3]{serreT}.
  \begin{itemize}
    \item The vertex set of $\ms T$ is the disjoint union of the two sets of left cosets
          \begin{displaymath}
            \{ g G_0 : g \in G \} \quad\text{and}\quad \{ g G_1 : g \in G \}.
          \end{displaymath}
    \item The edge set of $\ms T$ is
          \begin{displaymath}
            \big\{ e_g = \{ g G_0, g G_1 \} : g \in G \big\}.
          \end{displaymath}
  \end{itemize}
  The graph $\ms T$ is a tree~\cite[\S I.4, Theorem~7]{serreT}. The group $G$ acts on $\ms T$ by left multiplication,
  $h\cdot(gG_i)=(hg)G_i$ for $i\in\{0,1\}$. Write $v_0$ and $v_1$ for the vertices $G_0$ and $G_1$. Then
  $\Stab_G(v_0)=\langle x\rangle$ and $\Stab_G(v_1)=\langle y\rangle$, and more generally
  $\Stab_G(g\,v_i)=g\,G_i\,g^{-1}$ for every $g\in G$ and $i\in\{0,1\}$.
\end{defn}
\begin{lem}\label{lem:conjugacy_result}
  The action of $G = \langle x \rangle * \langle y \rangle$ on $\ms T$ has trivial edge stabilisers, and:
  \begin{enumerate}
    \item[(a)] No nontrivial element of $\langle x\rangle$ is conjugate
          into $\langle y\rangle$.
    \item[(b)] An element fixes a vertex if and only if it is conjugate
          into a factor. A cyclically reduced word of at least two syllables
          fixes no vertex.
    \item[(c)] If $w$ is reduced with $n$ syllables, then
          $\dist(v_0,wv_1)\geq n-1$, with $\dist(v_0,wv_1)=n+1$ when $w$ begins in
          $\langle y\rangle$ and ends in $\langle x\rangle$.
  \end{enumerate}
  More generally, let a group act without inversions on a tree with
  trivial edge stabilisers. If $v\ne w$ have nontrivial stabilisers
  $A,B$, then $P=\langle A,B\rangle=A*B$, with minimal invariant subtree
  \[
    T_P=\bigcup_{g\in P}g[v,w].
  \]
  The segment $[v,w]$ is a fundamental domain, with endpoint stabilisers $A,B$ and trivial interior stabilisers. Every nontrivial element of
  $P$ fixing a vertex is $P$-conjugate into $A$ or $B$, and
  \[
    \{z\in Pw:\dist(v,z)=\dist(v,w)\}=Aw.
  \]
\end{lem}
\begin{proof}
  The first assertions follow from the free-product normal form~\cite[\S I.4]{serreT};
  the path read from $w$ has length $n+1$, $n$,
  or $n-1$ according to its endpoint factors.
  For the general assertion, a nonidentity endpoint stabiliser cannot
  fix the first edge of $[v,w]$. Translates indexed by a reduced
  alternating word therefore concatenate without backtracking. This
  proves $P=A*B$ and the stated fundamental domain, hence its stabiliser
  and distance assertions. A nonidentity element fixes at most one
  vertex; projecting an ambient fixed vertex to $T_P$ shows that it
  lies in $T_P$. For nonidentity $a\in A,b\in B$, the segment $[v,w]$
  lies on the axis of $ab$. Every invariant subtree contains that axis
  and all its $P$-translates, proving minimality.
\end{proof}

\begin{lem}\label{lem:peripheral-pair}
  Let $3\leq a\leq b\leq\infty$, let $G=C_a*C_b=\langle x\rangle*\langle y\rangle$, and let $p/q\in(0,1)$ be reduced.
  Let $R_{p/q}$ and $A$ be as in \eqref{eq:riley-splitting}, let $R_{-p/q}$ be the word $R_{p/q}$ with all exponents
  reversed, and let $J$ and $S$ be as in \zcref{lem:riley_words_conjugates}. In $G$ put
  \[
    U_1=R_{p/q}AR_{p/q}^{-1},\qquad V_1=x^{-1},
  \]
  and
  \begin{align*}
    U_2 & =JR_{-p/q}AR_{-p/q}^{-1}J^{-1}, &
    V_2 & =Jx^{-1}J^{-1}                  &     & (q\;\text{odd}),                       \\
    U_2 & =JSyS^{-1}J^{-1},               & V_2 & =Jy^{-1}J^{-1}  &  & (q\;\text{even}).
  \end{align*}
  For $i\in\{1,2\}$ write $P_i=\langle U_i,V_i\rangle$. Then:
  \begin{enumerate}
    \item $U_1V_1=U_2V_2=W_{p/q}$. If $q$ is odd, then $U_1$ and $U_2$ have order $b$ and $V_1$ and $V_2$ have order
          $a$. If $q$ is even, then $U_1$ and $V_1$ have order $a$ and $U_2$ and $V_2$ have order $b$.
    \item For $i\in\{1,2\}$ the group $P_i$ is the free product $\langle U_i\rangle*\langle V_i\rangle$, and every
          non-trivial element of $P_i$ which fixes a vertex of the Bass--Serre tree $\ms T$ of
          \zcref{defn:bass-serre-tree} is conjugate in $P_i$ into $\langle U_i\rangle$ or into $\langle V_i\rangle$.
    \item Let $\rho\in\C$ be such that the marked representation $\varphi_\rho:G\to\Gamma^{a,b}_\rho$ is faithful.
          Then (1) and (2) hold for the images of $U_i$, $V_i$ and $P_i$ under $\varphi_\rho$. For $i\in\{1,2\}$, each
          of the elements $\varphi_\rho(U_i)$ and $\varphi_\rho(V_i)$ is a primitive elliptic element if the order of
          the element is finite, and a parabolic element if the order is infinite; the lifts of $\varphi_\rho(U_i)$ and
          $\varphi_\rho(V_i)$ to $\SL(2,\C)$ given by \zcref{defn:word-conventions} have positive trace, and the product
          of these two lifts is the lift $W_{p/q}(X,Y_\rho)$ of \zcref{defn:word-conventions}.
  \end{enumerate}
\end{lem}
\begin{proof}
  The product identities are \eqref{eq:riley-splitting},
  \eqref{eq:riley-splitting-reflected}, and
  \eqref{eq:riley-splitting-even}. Each generator is conjugate to
  $x^{\pm1}$ or $y^{\pm1}$ as indicated by the formulas.
  The two cyclic factors of $P_1$, and of $J^{-1}P_2J$, are full
  stabilisers of vertices at distance $q$: their conjugating word has
  $q-1$ alternating syllables and begins and ends outside the respective
  endpoint factors. The remaining assertions follow from
  \zcref{lem:conjugacy_result}.
\end{proof}

\begin{lem}\label{lem:peripheral_pair_nonconjugacy}
  Let $3\leq a\leq b\leq\infty$, let $G=C_a*C_b$, let $p/q\in(0,1)$ be reduced, and let $P_1,P_2\leq G$ and the pairs
  $(U_1,V_1)$, $(U_2,V_2)$ be as in \zcref{lem:peripheral-pair}. Then the subgroups $P_1$ and $P_2$ are not conjugate
  in $G$. Consequently, let $\rho\in\C$ be such that the marked representation $\varphi_\rho:G\to\Gamma^{a,b}_\rho$ is faithful
  and such that $\Phi^{a,b}_{p/q}(\rho)<-2$. If $\varphi_\rho(P_1)$ and $\varphi_\rho(P_2)$ are F-peripheral in
  $\Gamma^{a,b}_\rho$, then $\varphi_\rho(P_1)$ and $\varphi_\rho(P_2)$ are elements of the circle chain
  $\ms U^{a,b}_{p/q}(\rho)$ which are not conjugate in $\Gamma^{a,b}_\rho$, and the pairs
  $(\varphi_\rho(U_1),\varphi_\rho(V_1))$ and $(\varphi_\rho(U_2),\varphi_\rho(V_2))$ are normalised generating pairs
  of $\varphi_\rho(P_1)$ and of $\varphi_\rho(P_2)$.
\end{lem}
\begin{proof}
  Suppose first that $q$ is even. By \zcref{lem:peripheral-pair}(1) and~(2), every non-trivial element of $P_1$ which
  fixes a vertex of $\ms T$ is conjugate in $G$ into $\langle x\rangle$, whereas $P_2$ contains a conjugate of $y$. A
  conjugate of $x$ fixes a vertex in the orbit $Gv_0$ and no other vertex, and a conjugate of $y$ fixes a vertex in the
  orbit $Gv_1$ and no other vertex; these two orbits are different. Hence $P_1$ and $P_2$ are not conjugate in $G$.

  Suppose now that $q$ is odd. Put $R_\pm=R_{\pm p/q}$ and $w_\pm=R_\pm v_1$, so that
  $\Stab_G(w_\pm)=R_\pm\langle y\rangle R_\pm^{-1}$. Then
  \[
    P_1=\langle\Stab_G(v_0),\Stab_G(w_+)\rangle,\qquad
    P_2'=J^{-1}P_2J=\langle\Stab_G(v_0),\Stab_G(w_-)\rangle .
  \]
  Suppose that $hP_2'h^{-1}=P_1$ for some $h\in G$. Then $h\Stab_G(v_0)h^{-1}=\Stab_G(hv_0)$ is a subgroup of $P_1$
  which fixes the vertex $hv_0$, so by \zcref{lem:peripheral-pair}(2) the vertex $hv_0$ lies in the $P_1$-orbit of
  $v_0$. After multiplying $h$ on the left by an element of $P_1$, we may assume that $hv_0=v_0$, that is,
  $h\in\Stab_G(v_0)\subset P_1$. Thus $P_2'=P_1$, and $w_-\in P_1w_+$. Both vertices $w_-$ and $w_+$ have distance $q$
  from $v_0$, so the final part of \zcref{lem:conjugacy_result} gives $w_-=x^jw_+$ for some $j$, that is,
  \begin{displaymath}
    R_+^{-1}x^{-j}R_-\in\langle y\rangle.
  \end{displaymath}
  If $x^j\ne1$, the left side is a reduced word of length $2q-1\geq3$, which is not an element of $\langle y\rangle$.
  If $x^j=1$, then $R_-=R_+y^k$ for some $k$. This is impossible: the word $R_-$ begins with $y^{-1}$, whereas the word
  $R_+$ begins with $y$ and ends with a power of $x$, and $y\ne y^{-1}$ because $b\geq3$. Hence $P_1$ and $P_2$ are not
  conjugate in $G$.

  For the consequence, the groups $\varphi_\rho(P_1)$ and $\varphi_\rho(P_2)$ are not conjugate in
  $\Gamma^{a,b}_\rho$ because $\varphi_\rho$ is an isomorphism onto $\Gamma^{a,b}_\rho$. By
  \zcref{lem:peripheral-pair}(1) and~(3), the pair $(\varphi_\rho(U_i),\varphi_\rho(V_i))$ satisfies conditions (1)
  and (2) of \zcref{defn:circle_chain}, and the product of the two elements is $W_{p/q}(X,Y_\rho)$, with trace
  $\Phi^{a,b}_{p/q}(\rho)<-2$ for the positive-trace lifts. This is condition (3) of \zcref{defn:circle_chain}, and
  the pair is normalised.
\end{proof}

\begin{lem}\label{lem:generate}
  Let $M=M[a,b]$ be the standard marked pared orbifold, with free
  boundary $\mathcal S=S[a,b]$ as in \zcref{lem:standard-core}, and
  $\pi_1^{\mathrm{orb}}(M)=G$ with meridians $x,y$.
  For reduced $p/q\in(0,1)$, the closures $D_1,D_2$ of the components
  of $\mathcal S\setminus\gamma(p/q)$ admit base paths for which
  \[
    \operatorname{im}\bigl(\pi_1^{\mathrm{orb}}(D_i)\longrightarrow G\bigr)
    =P_i.
  \]
  Their based cone or puncture loops give exactly the pairs $U_i,V_i$ of \zcref{lem:peripheral-pair}, with both boundary words equal to
  $W_{p/q}$ and with the prescribed matrix lifts. Consequently $\langle P_1,P_2\rangle=G$.
\end{lem}
\begin{proof}
  Use the topological `pillowcase' model $\mathcal S=(\R^2/2\Z^2)/(\zeta\sim-\zeta)$ of \zcref{sec:geodesic_coding},
  with coordinates $\zeta=(\xi,\eta)$ on $\R^2$. The image of a lattice point $(i,j)\in\Z^2$ is a cone point of order
  $a$ if $i$ is even and of order $b$ if $i$ is odd; images of lattice points of infinite order are deleted.
  Put $v=(q,p)$ and $d(\zeta)=\det(v,\zeta)=q\eta-p\xi$. The line $\{d=1/2\}$ represents $\gamma(p/q)$; the
  complementary components of $\gamma(p/q)$ in $\mathcal S$ are the quotients of the strips $\{\abs{d}<1/2\}$ and
  $\{\abs{d-1}<1/2\}$. Since $v$ is primitive, the stabilisers of these two strips in the topological branched-cover
  group are generated by the half-turns about $0$ and $v$, respectively about $\zeta_0$ and $\zeta_0+v$, where
  $\zeta_0\in\Z^2$ satisfies $d(\zeta_0)=1$. Each quotient is a disc with those two marked points.

  By the proof of \zcref{lem:cutting-word}, a path which crosses the vertical line $\{\xi=i\}$ from left to right at a
  height $\eta$ with $n<\eta<n+1$, $n\in\Z$, contributes the letter $L_i^{(-1)^{i+1+n}}$, where $L_i=x$ for even $i$
  and $L_i=y$ for odd $i$, and reading along $\{d=1/2\}$ from just beyond $\{\xi=0\}$ through one period $2v$ gives
  the word $W_{p/q}=w_1\cdots w_{2q}$, the crossing of $\{\xi=i\}$ contributing the letter $w_i$.
  For the first disc take clockwise meridians. The path along $\{d=1/2\}$ to just before $\xi=q$, above $v$, has word $R_{p/q}$.
  The meridian at $v$ lifts to a semicircle which crosses $\{\xi=q\}$ above height $p$, hence has word
  $A=L_q^{(-1)^{q+1+p}}$. The meridian at $0$ crosses $\{\xi=0\}$ below height $0$ from right to left, giving
  $x^{-1}$. Returning along the inverse path gives the first pair $(R_{p/q}AR_{p/q}^{-1},x^{-1})$.

  Take $t=s$ for odd $q$ and $t=k$ for even $q$, as in \zcref{lem:riley_words_conjugates}, and write $tp=lq-1$ with
  $l\in\Z$. Then $\zeta_0=(t,l)$, and $t+l$ is odd. The path along $\{d=1/2\}$ to just beyond $\{\xi=t\}$ has word
  $J$. The second disc lies above the line $\{d=1/2\}$; use counterclockwise meridians, so that the boundary of the
  second disc reads $J^{-1}W_{p/q}J$. The path to just before $\xi=t+q$, below $\zeta_0+v$, has word $T=w_{t+1}\cdots w_{t+q-1}$.
  The meridian at $\zeta_0+v$ crosses $\{\xi=t+q\}$ below height $l+p$, and the meridian at $\zeta_0$ crosses
  $\{\xi=t\}$ above height $l$, giving
  \[
    L_{t+q}^{(-1)^{t+q+l+p}},\qquad
    L_t^{-(-1)^{t+1+l}}=L_t^{-1}.
  \]
  These two letters are $A$ and $x^{-1}$ if $q$ is odd, and $y$ and $y^{-1}$ if $q$ is even. The exponent computation
  in the proof of \zcref{lem:riley_words_conjugates} gives $T=R_{-p/q}$ if $q$ is odd and $T=S$ if $q$ is even.
  Conjugation by $J$ gives precisely the second pair. The matrix lifts follow by substitution in these exact words.

  Finally $\pi_1^{\mathrm{orb}}(\mathcal S)\to G$ is surjective, so the Seifert--van Kampen theorem for orbifolds~\cite[{III.$\mc{G}$, 3.10(4)}]{bridson_haefliger} applied to $\mathcal S=D_1\cup D_2$ gives $\langle
    P_1,P_2\rangle=G$.
\end{proof}

\begin{defn}\label{defn:axis_of_farey}
  Put $W=W_{p/q}$ and extend its letters periodically by
  $w_{i+2q}=w_i$. Let $\ell_i\in\{x,y\}$ be the generator of the
  factor containing $w_i$, and let $v(i)\in\{v_0,v_1\}$ be the
  vertex fixed by that factor. Define $J_t=w_1\cdots w_t$ for
  $t\geq0$, extend by $J_{t+2q}=WJ_t$, and put
  $z_t=J_tv(t+1)$ for $t\in\Z$.
\end{defn}

The vertices $(z_t)_{t\in\Z}$ form the axis of $W$ in $\ms T$. Indeed the edge $J_{t+1}$ joins $z_t,z_{t+1}$, successive edges do not
backtrack, and $Wz_t=z_{t+2q}$. Moreover
\begin{equation}\label{eq:axis-stab}
  \Stab_G(z_t)=J_t\langle\ell_{t+1}\rangle J_t^{-1}.
\end{equation}

\begin{lem}\label{lem:four_centres}
  Call $m\in\Z$ a centre if
  $w_{m+i}=w_{m-i}^{-1}$ for $1\leq i<q$. Put $t_0=s$ for odd
  $q$ and $t_0=k$ for even $q$. There are precisely four centre
  classes modulo $2q$, represented by $0,q,t_0,t_0+q$.
  For each centre, the generator
  $g_m=J_{m-1}w_mJ_{m-1}^{-1}$ of $\Stab_G(z_{m-1})$ satisfies
  \begin{equation}\label{eq:reflection}
    g_mz_{m-1-j}=z_{m-1+j}\qquad(0\leq j\leq q),
  \end{equation}
  and $g_mg_{m-q}=W$.
\end{lem}
\begin{proof}
  The centre condition is equivalent to
  $e_{m+i}=-e_{m-i}$ for $1\leq i<q$. Write $mp=cq+r_0$ and
  $ip=a_iq+b_i$, with $0\leq r_0<q$ and $1\leq b_i<q$.
  The parity of the relevant floor difference is
  \[
    \lfloor(m+i)p/q\rfloor-\lfloor(m-i)p/q\rfloor
    \equiv[b_i\geq q-r_0]+[b_i>r_0]\pmod2,
  \]
  where brackets denote indicators. It is odd for every $i$ precisely when $r_0=0$ or $q-1$: these two values work, whereas for $1\leq
    r_0\leq q-2$ one may choose $i$ with $b_i=1$. Thus $mp\equiv0,-1\pmod q$, giving the stated four classes.

  For $0\leq j\leq q$, cancellation of the reflected letters gives
  \[
    g_mz_{m-1-j}
    =J_{m-1}w_m(w_{m-j}\cdots w_{m-1})^{-1}v(m-j)
    =J_{m+j-1}v(m+j)=z_{m-1+j}.
  \]
  The same cancellation in $g_mg_{m-q}$ gives $W$.
\end{proof}

\begin{thm}\label{thm:circle-chain-classification}
  Let $p/q\in(0,1)$ be reduced, and suppose that nontrivial
  $U,V\in G$, each conjugate into a factor, satisfy $UV=W_{p/q}$.
  Up to simultaneous conjugation by a power of $W_{p/q}$, the pair
  $(U,V)$ is one of
  \[
    (U_1,V_1),\quad (U_1V_1U_1^{-1},U_1),\quad
    (U_2,V_2),\quad (V_2,V_2^{-1}U_2V_2).
  \]
  In particular $\langle U,V\rangle$ is $P_1$ or $P_2$.
\end{thm}
\begin{proof}
  The elements $U,V$ fix unique vertices $u,v$ of $\ms T$.
  Trivial edge stabilisers make $[v,u]\cup U[u,v]$ a geodesic
  from $v$ to $Wv$, with midpoint $u$. The midpoint lies on the
  axis $\mathcal A$ of $W$. Also
  $\dist(u,Wu)=\dist(u,Vu)=2\dist(u,v)$, so the translation length
  $2q$ gives $\dist(u,v)=q$. The identity
  $\dist(z,Wz)=2q+2\dist(z,\mathcal A)$ puts $v$ on the axis as
  well. Thus $v=z_j$, $u=z_{j+q}$, and $U$ maps the first half of
  $[z_j,z_{j+2q}]$ onto its second half.

  Put $m=j+q+1$. Comparing the two incident edges at $u$ gives $U=J_{m-1}w_mJ_{m-1}^{-1}=g_m$. Comparing successive edges gives
  $w_{m+i}=w_{m-i}^{-1}$ for $1\leq i<q$. Hence $m$ is a centre and $V=g_{m-q}$. Represent its four possible classes by $q,2q,t_0+q,t_0$. The
  identities
  \[
    g_q=U_1,\quad g_0=V_1,\quad g_{t_0+q}=U_2,\quad g_{t_0}=V_2,
    \quad g_{j+2q}=Wg_jW^{-1}
  \]
  give the four listed pairs. Changing the representative conjugates the pair by a power of $W$. Each generated subgroup contains $W$, so its
  underlying group is exactly $P_1$ or $P_2$.
\end{proof}

For the two-letter word $yx$, the same axis argument gives adjacent fixed vertices and the generators of their full stabilisers. Thus every
factor-conjugate pair with product $yx$ generates $G$.

\begin{cor}\label{cor:circle-chain-classification_consequences}
  Let $\rho\in\mc R^{a,b}$ and let $U,V\in\Gamma_\rho^{a,b}$
  be nontrivial elliptics or parabolics whose product is conjugate
  to $W_{p/q}^{\pm1}$. Then $\langle U,V\rangle$ is conjugate
  to $P_1$ or $P_2$, and each of $U,V$ is conjugate to one of
  $X^{\pm1},Y_\rho^{\pm1}$. In particular every circle-chain member
  is conjugate to $P_1$ or $P_2$, and any two non-conjugate normalised
  members are $P_1,P_2$ themselves.
\end{cor}
\begin{proof}
  Conjugate the pair so that its product is $W=W_{p/q}$; if its
  product is $W^{-1}$, replace $(U,V)$ by $(V^{-1},U^{-1})$.
  Elliptic generators are conjugate into finite factors, and parabolic
  generators into infinite factors by \zcref{lem:standard-core}(1).
  Apply \zcref{thm:circle-chain-classification} and
  \zcref{lem:peripheral_pair_nonconjugacy}.
\end{proof}


\section{Peripheral stabilisers and the gluing theorem}\label{sec:peripheral-theorems}

We prove that the two peripheral Nielsen regions exhaust the convex-core boundary and determine the conformal quotient. The argument
follows \cite[Lemmas~3.12--3.14]{elzenaar2025peripheral}; the full-stabiliser assertion below supplies the additional step needed for
elliptic groups.

\begin{hyp}[Standing hypotheses for \zcref{sec:peripheral-theorems}]\label{hyp:standing}
  Throughout this section:
  \begin{enumerate}
    \item[(a)] $3\leq a\leq b\leq\infty$ and $p/q\in(0,1)$ is reduced;
    \item[(b)] $\rho\notin\R$, and the marked representation
          $C_a*C_b\to\Gamma=\Gamma^{a,b}_\rho$ is discrete and faithful;
    \item[(c)] $F_1,F_2\in\ms U^{a,b}_{p/q}(\rho)$ are normalised and
          non-conjugate, and each generator of their chosen pairs is conjugate
          into an original cyclic factor.
  \end{enumerate}
\end{hyp}

The last condition holds for the canonical pairs. For parameters in $\mc R^{a,b}$ it follows from the torsion theorem for free products~\cite[Corollary~1 to Proposition~I.1.2]{serreT} and
\zcref{lem:standard-core}(1). Applying \zcref{thm:circle-chain-classification} to the faithful marking gives $\{F_1,F_2\}=\{P_1,P_2\}$; hence
$\langle F_1,F_2\rangle=\Gamma$ by \zcref{lem:generate}. In particular $\Phi^{a,b}_{p/q}(\rho)<-2$.

Write $W=W_{p/q}(X,Y_\rho)$, $\ell=\Ax(W)$ and $\Delta_i=\Delta(F_i)$. Let $H_i$ be the plane bounded by $\partial\Delta_i$ and put
$N_i=\hconv_{H_i}\Lambda(F_i)$. By \zcref{lem:sign}, $N_i/F_i$ is a disc with two cone points (punctures for order $\infty$) and one
geodesic boundary, represented by $W$. Every boundary geodesic of $N_i$ is an $F_i$-translate of $\ell$ \cite[Theorem~10.3.7]{beardon}.

\begin{lem}\label{lem:strongly_peripheral}
  Under \zcref{hyp:standing}, the circles $\partial\Delta_1$ and
  $\partial\Delta_2$ cross at the fixed points of $W$, and
  $\partial\Delta_i\cap\Lambda(\Gamma)=\Lambda(F_i)$ for $i=1,2$; i.e.
  both $ F_i $ are strongly F-peripheral.
\end{lem}
\begin{proof}
  If the two circles agreed, $\Gamma=\langle F_1,F_2\rangle$ would
  preserve that circle. Its elliptic or parabolic generators preserve
  each side, since their orders are at least three. Thus $\Gamma$
  would be conjugate into $\PSL(2,\R)$, contrary to
  $\tr(XY_\rho)=2\cos(\pi/a+\pi/b)+\rho\notin\R$.
  Both circles contain the fixed points of $W$, so they cross there.

  The arc of $\partial\Delta_1$ contained in $\Delta_2$ has endpoints in $\Lambda(F_1)$ and contains no point of $\Lambda(\Gamma)$. It is
  therefore an interval of discontinuity of $F_1$. All such intervals are $F_1$-equivalent, because $N_1/F_1$ has one boundary component.
  None contains a point of $\Lambda(\Gamma)$, which proves the assertion for $F_1$. Interchanging the indices proves it for $F_2$.
\end{proof}

Put $C=\hconv\Lambda(\Gamma)$, the universal cover of the convex core $ \ms{C}(\Gamma)$. In the Klein model, $H_i$ supports the Euclidean convex hull of the compact ideal set $\Lambda(\Gamma)$. A
convex combination lies in a supporting plane only when every term of positive weight lies in that plane. Consequently
\[
  C\cap H_i
  =\hconv_{H_i}\bigl(\Lambda(\Gamma)\cap\partial\Delta_i\bigr)=N_i.
\]
In particular, two translated Nielsen regions sharing a relative interior point have the same supporting plane and are the same face.

\begin{lem}\label{prob:peripheral}
  Under \zcref{hyp:standing}, for $i=1,2$:
  \begin{enumerate}
    \item $\Stab_\Gamma(N_i)=\Stab_\Gamma(\Delta_i)=F_i$;
    \item the relative interior of $N_i$ is precisely invariant under $F_i$ in $\Gamma$.
  \end{enumerate}
\end{lem}
\begin{proof}
  Put $S=\Stab_\Gamma(N_i)$. Every element of $S$ preserves $H_i$,
  since $N_i$ has nonempty relative interior. It preserves the side
  $\Delta_i$, which contains no limit points, whereas the other side
  does. Conversely an element preserving $\Delta_i$ preserves
  $\Lambda(\Gamma)\cap\partial\Delta_i=\Lambda(F_i)$ and its convex
  hull. Thus $S=\Stab_\Gamma(\Delta_i)$ acts orientation-preservingly
  on $H_i$.

  The boundary geodesics of $N_i$ form one $F_i$-orbit, so $S=F_i\Stab_S(\ell)$. An element of $\Stab_S(\ell)$ preserves the side containing
  $N_i$, hence the direction of $\ell$. Discreteness makes this stabiliser infinite cyclic; by \zcref{lem:farey-primitive}, its generator is
  $W$. Therefore $S=F_i$. For (2), intersecting relative interiors force equality of the translated faces, and (1) then gives the assertion.
\end{proof}

\begin{thm}\label{lem:pl_ray_is_glued_discs}
  Let $3\leq a\leq b\leq\infty$, let $p/q\in(0,1)$ be reduced, and let $\rho\in\C\setminus\R$ be such that the marked
  representation $C_a*C_b\to\Gamma=\Gamma^{a,b}_\rho$ is discrete and faithful. Let $F_1,F_2\in\ms U^{a,b}_{p/q}(\rho)$ be
  two subgroups which are not conjugate in $\Gamma$, with normalised generating pairs each element of which is conjugate
  in $\Gamma$ into $\langle X\rangle$ or into $\langle Y_\rho\rangle$. Put $W=W_{p/q}(X,Y_\rho)$, $\ell=\Ax(W)$ and
  $C=\hconv\Lambda(\Gamma)$, and for $i=1,2$ let $H_i$ be the plane spanned by $\partial\Delta(F_i)$ and
  $N_i=\hconv\Lambda(F_i)\subset H_i$. Then:
  \begin{enumerate}
    \item $N_i=C\cap H_i$ is a flat piece of $\partial C$;
          $H_1\cap H_2=\ell$, a boundary geodesic of both $N_i$;
    \item $\Omega(\Gamma)$ is connected and $\Omega(\Gamma)/\Gamma$
          is a sphere with cone orders $a,a,b,b$, with infinite orders
          interpreted as punctures. In particular $\rho\in\mc R^{a,b}$;
    \item the orbifolds $N_i/F_i$ embed with disjoint interiors in $\partial\ms C(\Gamma)$, by local isometries for the intrinsic hyperbolic metrics,
          and
          \[
            \partial\ms C(\Gamma)
            =(N_1/F_1)\cup_{\ell/\langle W\rangle}(N_2/F_2);
          \]
    \item the whole pleating locus is the closed geodesic $\widehat\gamma(p/q)$ represented by $W$, and its bending angle belongs to $(0,\pi)$.
  \end{enumerate}
\end{thm}
\begin{proof}
  Because the intersection $C\cap H_i$ is exactly the convex hull, within $H_i$, of the points of the limit set that lie on the circle boundary of $\Delta_i$,
  we obtain (1), since the
  support circles cross at the endpoints of $\ell$.
  Near a point of $\ell$, the two half-disc collars in $N_1,N_2$
  form an embedded disc in $\partial C$. Invariance of domain shows
  that they fill a neighbourhood of that point.

  Coincident translates have the same full stabiliser. Thus \zcref{prob:peripheral} and non-conjugacy give injectivity on the interior of each
  $N_i/F_i$ and disjointness of the two interior images. Suppose $g\in\Gamma$ carries $z\in\ell$ into $N_i$. If $gz$ is an interior point,
  its unique supporting plane gives $gN_i=N_i$. Otherwise $gz\in h\ell$ for some $h\in F_i$. The collar observation says that the only face
  germs there are $N_i$ and $hN_j$, $j\ne i$. Hence $gN_i=N_i$ or $gN_i=hN_j$. The former gives $g\in F_i$; the latter would conjugate $F_i$
  to $F_j$. Thus the boundary maps are injective. Their common boundary is parametrised by $\ell/\langle W\rangle$.

  Glue the complete bordered hyperbolic orbifolds along this boundary:
  \[
    S=(N_1/F_1)\cup_{\ell/\langle W\rangle}(N_2/F_2).
  \]
  The induced map $S\to\partial C/\Gamma$ is an injective local isometry, including at the seam by the collar observation. Completeness,
  including at the cusp ends, makes it a covering of a component; injectivity identifies it with that component. This may equivalently be
  checked in a torsion-free finite cover. The full lift $\Sigma=\Gamma(N_1\cup N_2)$ is connected, since $F_i$ preserves $N_i$ and $F_1,F_2$
  generate $\Gamma$. Thus $\Sigma$ is one component of $\partial C$, with quotient $S$. The orders in \zcref{defn:circle_chain}(2) give $S$
  the signature of a sphere with cone orders $a,a,b,b$.

  The overlapping discs $\Delta_1,\Delta_2$ lie in one ordinary component $\Omega_0$. Each $F_i$ preserves it, so $\Gamma$ preserves it. The
  conformally natural homeomorphism from the ordinary set to the facing convex-hull boundary, equivariantly homotopic to the nearest-point
  retraction, identifies $\Omega_0/\Gamma$ with $S$ \cite[Theorem~1.1 and the discussion preceding Corollary~1.3]{bridgemancanary13}. Indeed
  a normal ray based at an interior point of $N_i$ has endpoint in $\Delta_i$, determining the corresponding component.

  Let $N\triangleleft C_a*C_b$ be the torsion-free subgroup of \zcref{lem:jordan-cover}, of index $d$ and free rank $r=1+d(1-1/a-1/b)$, and
  let $\Gamma_N$ be its image under the marking. The conformal hyperbolic area of its invariant component is
  \[
    \Area(\Omega_0/\Gamma_N)
    =-2\pi d\chi^{\mathrm{orb}}(S)
    =4\pi d(1-1/a-1/b)=4\pi(r-1).
  \]
  This equals Bers' upper bound for the total area of $\Omega(\Gamma_N)/\Gamma_N$ \cite{bers67}. Every further component would contribute
  positive area. Hence $\Omega(\Gamma)=\Omega_0$, and the conformal signature gives $\rho\in\mc R^{a,b}$. The boundary correspondence also
  gives $S=\partial\ms C(\Gamma)$.

  There is no bending in the face interiors. Along their common boundary the distinct support planes meet with bending angle in $(0,\pi)$.
  Thus the entire pleating locus is the projection of $\Gamma\ell$, namely $\widehat\gamma(p/q)$.
\end{proof}

\begin{figure}
  \centering
  \includegraphics[width=.92\textwidth]{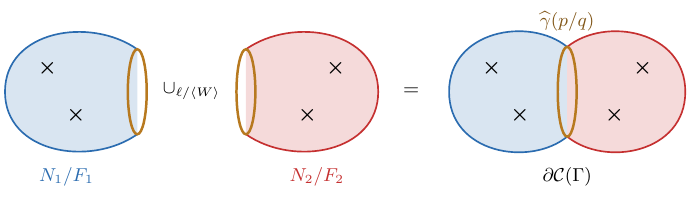}
  \caption{The decomposition of $\partial\ms C(\Gamma)$ in \zcref{lem:pl_ray_is_glued_discs}(3) (schematic). Each of the
    orbifolds $N_1/F_1$ and $N_2/F_2$ is a disc with two cone points or punctures, marked by crosses, and one geodesic
    boundary component, which is the image of $\ell$; gluing the two discs along these boundary components gives
    $\partial\ms C(\Gamma)$, and the common curve is the pleating locus $\widehat\gamma(p/q)$.\label{fig:gluing_discs}}
\end{figure}

Part (3) of \zcref{lem:pl_ray_is_glued_discs} is illustrated in \zcref{fig:gluing_discs}.

\section{The bending formula}\label{sec:bending-formula}

We express the shear and bending along the common boundary in terms of two Farey traces, extending the classical formula of Parker--Series
\cite{parkerseries95}. The two Nielsen pieces may have unequal widths when $q$ is even and $a\ne b$.

Assume \zcref{hyp:standing} with the canonical pairs $F_i=P_i=\langle U_i,V_i\rangle$ and $U_1V_1=U_2V_2=W$. Let $L_i\subset H_i$ be the
common perpendicular of $\ell$ and the adjacent boundary geodesic $U_i^{-1}\ell$, oriented from $\ell$ into $N_i$. Put
\[
  U=V_2V_1^{-1}=U_2^{-1}U_1.
\]
Then $U$ maps $U_1^{-1}\ell$ to $U_2^{-1}\ell$, and \zcref{lem:neighbour-word} identifies its trace.
\begin{lem}\label{lem:neighbour-word}
  Let $t=s$ for odd $q$ and $t=k$ for even $q$, with $s,k$ as in
  \zcref{lem:riley_words_conjugates}, and put $r=(tp+1)/q$.
  Then $r/t\in(0,1)$ is reduced and $rq-pt=1$.
  The word $U$ is a cyclic permutation of $W_{r/t}^{-1}$, and
  $\tr U=\Phi^{a,b}_{r/t}(\rho)$ for the prescribed lifts.
\end{lem}
\begin{proof}
  Write $J'=w_1\cdots w_{t-1}$. The last letter of $J$ is
  $x^{-1}$ for odd $q$ and $y^{-1}$ for even $q$, so
  \[
    U=J'CJ'^{-1}x,\qquad
    C=\begin{cases*}
        x^{-1} & $q$ odd,  \\
        y^{-1} & $q$ even.
    \end{cases*}
  \]
  For $1\leq j<t$, the difference $jr/t-jp/q=j/(qt)$ is less than $1/q$, so $\lfloor jr/t\rfloor=\lfloor jp/q\rfloor$. Thus $J'=R_{r/t}$. If
  $t$ is even, the central letter of $W_{r/t}$ is $x$; if $t$ is odd, $q$ is even and $r=(kp+1)/q$ is even, so it is $y$. The splitting
  \eqref{eq:riley-splitting} proves the word identity and hence the trace identity, with no change of lift. Finally $t\geq2$ and
  $0<r/t-p/q=1/(qt)<1/q\leq1-p/q$, proving the range.
\end{proof}

\begin{defn}\label{defn:complex-shear}
  Let $3\leq a\leq b\leq\infty$, let $p/q\in(0,1)$ be reduced, and let $\rho\in\C\setminus\R$ be such that
  \zcref{hyp:standing} holds for $F_1=\varphi_\rho(P_1)$ and $F_2=\varphi_\rho(P_2)$ with the pairs $(U_1,V_1)$ and
  $(U_2,V_2)$ of \zcref{lem:peripheral-pair}. Let $W=W_{p/q}(X,Y_\rho)$ and $\ell=\Ax(W)$, and for $i=1,2$ let
  $L_i\subset H_i$ be the common perpendicular of $\ell$ and $U_i^{-1}\ell$, oriented from $\ell$ into $N_i$. For each
  of the two orientations of $\ell$ there is a unique $\tau\in\C/2\pi i\Z$ such that the M\"obius transformation with
  axis $\ell$ and complex translation length $\tau$ along the oriented geodesic $\ell$ maps the oriented geodesic $L_1$
  onto the oriented geodesic $L_2$; reversing the orientation of $\ell$ replaces $\tau$ by $-\tau$. By
  \zcref{lem:pl_ray_is_glued_discs}(1), $H_1\inter H_2=\ell$, so after parallel transport along $\ell$ the directions of $L_1$
  and $L_2$ are neither equal nor opposite. Thus exactly one of the two orientations of $\ell$ gives a class with a representative
  \[
    \tau=\sigma+i\alpha,\qquad \sigma\in\R,\quad 0<\alpha<\pi .
  \]
  
    The complex number $\tau=\tau^{a,b}_{p/q}(\rho)$ is the \df{complex shear} of $\Gamma^{a,b}_\rho$ along
  $\gamma(p/q)$, and the real number $\sigma$ is the \df{shear}.
\end{defn}

The angle $\alpha$ is the interior angle of $\hconv\Lambda(\Gamma^{a,b}_\rho)$ along $\ell$, and $\beta=\pi-\alpha$ is
the bending angle. Indeed, for $i=1,2$ let $H_i^+$ be the closed half-plane of $H_i$ which is bounded by $\ell$ and
contains $N_i$. The geodesic $L_i$ is perpendicular to $\ell$ and is oriented into $H_i^+$, so the rotation about
$\ell$ through the angle $\alpha\in(0,\pi)$ or through the angle $-\alpha$ maps $H_1^+$ onto $H_2^+$; hence $\alpha$
is the dihedral angle of the wedge of angle less than $\pi$ bounded by $H_1^+$ and $H_2^+$. By
\zcref{lem:pl_ray_is_glued_discs}(1) the planes $H_1$ and $H_2$ are support planes of the convex set
$\hconv\Lambda(\Gamma^{a,b}_\rho)$, which therefore lies in that wedge.

\begin{figure}
  \centering
  \includegraphics[width=\textwidth]{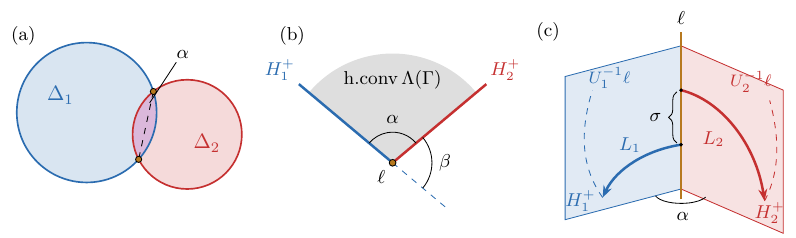}
  \caption{The complex shear $\tau=\sigma+i\alpha$ of \zcref{defn:complex-shear} (schematic). (a) The peripheral discs
    $\Delta_1$ and $\Delta_2$; their boundary circles meet at the endpoints of $\ell$, at the angle $\alpha$. (b) A
    cross-section perpendicular to $\ell$: the half-planes $H_1^+$ and $H_2^+$ bound the wedge of angle $\alpha$ which
    contains $\hconv\Lambda(\Gamma)$, and $\beta=\pi-\alpha$ is the bending angle. (c) The geodesics $L_1\subset H_1^+$
    and $L_2\subset H_2^+$ are perpendicular to $\ell$; the translation along $\ell$ through the distance $\sigma$
    followed by the rotation about $\ell$ through the angle $\alpha$ maps $L_1$ onto $L_2$.\label{fig:bending_shear}}
\end{figure}

The angles $\alpha$ and $\beta$ and the shear $\sigma$ are illustrated in \zcref{fig:bending_shear}.

\begin{prp}\label{prp:bending-formula}
  Let $3\leq a\leq b\leq\infty$, let $p/q\in(0,1)$ be reduced, and let $\rho\in\C\setminus\R$ be such that
  \zcref{hyp:standing} holds for $F_1=\varphi_\rho(P_1)$ and $F_2=\varphi_\rho(P_2)$ with the pairs $(U_1,V_1)$ and
  $(U_2,V_2)$ of \zcref{lem:peripheral-pair}. Let $w=\tr W_{p/q}(X,Y_\rho)=\Phi^{a,b}_{p/q}(\rho)$, let $r_i=\tr U_i$
  and $s_i=\tr V_i$ for $i=1,2$, and let $U=V_2V_1^{-1}=U_2^{-1}U_1$, all traces being those of the matrix words of
  \zcref{lem:peripheral-pair}. Let $\tau=\sigma+i\alpha$ be the complex shear of \zcref{defn:complex-shear}. Then
  $w<-2$,
  \[
    \kappa_i=\tr\,[U_i,V_i]-2
    =w^2+r_i^2+s_i^2-wr_is_i-4>0\qquad(i=1,2),
  \]
  and, with the positive square root of $\kappa_1\kappa_2$,
  \begin{equation}\label{eq:bending-formula-general}
    2\sqrt{\kappa_1\kappa_2}\cosh\tau
    =(w^2-4)\tr U-w(r_1s_2+r_2s_1)+2(r_1r_2+s_1s_2).
  \end{equation}
\end{prp}
\begin{proof}
  The Fricke identity gives the expression for $\kappa_i$.
  Writing $r_i=2\cos\theta_i$, $s_i=2\cos\varphi_i$, we obtain
  \[
    \kappa_i=(w-2\cos(\theta_i+\varphi_i))
    (w-2\cos(\theta_i-\varphi_i))>0.
  \]
  The ordered trace pairs agree for odd $q$, and $r_i=s_i$ for even $q$. In either case $ r_1s_2=r_2s_1$.

  Conjugate $W$ to $\operatorname{diag}(k,k^{-1})$, $k<-1$, and put $D=k-k^{-1}$, so $D^2=w^2-4$. Writing $U_i=\left(\begin{smallmatrix}a_i&b_i\\c_i&d_i\end{smallmatrix}\right)$,
  the equations $\tr U_i=r_i$, $\tr(U_i^{-1}W)=s_i$ give
  \[
    a_i=\frac{r_ik-s_i}{D}>0,\qquad
    d_i=\frac{s_i-r_i/k}{D}<0,\qquad
    b_ic_i=-\frac{\kappa_i}{D^2}.
  \]
  Multiplication of $U_2^{-1}U_1$ yields
  \begin{equation}\label{eq:trace-U-matrix}
    D^2\tr U=w(r_1s_2+r_2s_1)-2(r_1r_2+s_1s_2)
    +\kappa_1\frac{b_2}{b_1}+\kappa_2\frac{b_1}{b_2}.
  \end{equation}
  The endpoints of $U_i^{-1}\ell$ are
  $p_i=-b_i/a_i$, $q_i=-d_i/c_i$, on the same ray from $0$.
  The signed radial coordinate of the foot of $L_i$ is
  \[
    \zeta_i=p_i\sqrt{q_i/p_i}.
  \]
  Its modulus is the height of that foot and its argument is the direction into $N_i$. Thus $\tau\equiv\pm\log(\zeta_2/\zeta_1)\pmod{2\pi i}$,
  with the sign chosen so that $0<\Im\tau<\pi$.
  Moreover
  \[
    \frac{\zeta_2}{\zeta_1}
    =\frac{b_2}{b_1}\sqrt{\frac{\kappa_1}{\kappa_2}}
    \sqrt{\frac{a_1d_2}{a_2d_1}},\qquad
    a_1d_2-a_2d_1=\frac{r_1s_2-r_2s_1}{D}=0.
  \]
  Hence, with $Q=(b_2/b_1)\sqrt{\kappa_1/\kappa_2}$, $2\cosh\tau=Q+Q^{-1}$. Substitution in \eqref{eq:trace-U-matrix} proves the formula.
\end{proof}



%% file: sections/05-rational-pleating.tex
\chapter{Rational pleating rays and cusp parameters}\label{sec:rational-pleating}

Keen and Series developed pleating coordinates for the classical Riley slice, with the slope identification corrected
by Komori and Series \cite{keen94,komoriseries98}. In this chapter, we give elliptic analogues for the rational
pleating rays, which form a dense set of coordinate lines. The irrational pleating rays, which complete the coordinate
lines, are discussed in \zcref{sec:irrational-pleating}.

Unless specified otherwise, assume $3\leq a\leq b\leq\infty$ in this chapter.
The \df{rational pleating rays} of $ \mc{R}^{a,b} $ will correspond to the fibres of the pleating coordinate $
  \Pi^{a,b} $ (the global coordinate map of \zcref{prp:coordinate_system}, constructed for these orders in
\zcref{sec:irrational-coordinates}) for a single geodesic on the surface; we will see that this is exactly the curve in
$ \mc{R}^{a,b} $ such that the convex core boundary $ \partial \ms{C}(\Gamma_\rho^{a,b}) $ has two flat pieces, both
2-marked discs, glued along the projection of the axis of some Farey word (in the classical examples of
\zcref{sec:peripheralgps}, the group $ \Gamma^{\infty,\infty}_{4i} $ lies on the $ 1/2$ pleating ray). A singular arc or cusp annulus in the core
pairs the two marks belonging to each generator. For even $q$ one disc carries the two points of
order $a$ and the other the two of order $b$, and for odd $q$ each disc carries one point of each order
(\zcref{defn:circle_chain}(2)). The pleating locus of $ \partial \mc{C}(\Gamma_\rho^{a,b}) $ is a single curve $ \gamma(p/q) $
separating these two discs. This gluing is \zcref{lem:pl_ray_is_glued_discs}.

Deforming $ \Gamma_{\rho}^{a,b} $ along a rational pleating ray corresponds to pinching in or pulling out the geodesic
corresponding to the bending locus (that is changing the length of the geodesic to obtain a new complex structure in
the moduli space); along the pleating ray the corresponding Farey polynomial is real-valued, and this value (being the
trace of the word representing the geodesic) gives another representation of the length of the gluing curve. In fact,
the image under $ \Phi_{p/q}^{a,b} $ of the rational pleating ray corresponding to the geodesic enumerated by $ p/q $
is exactly $ (-\infty,-2) $. As the curve is pinched down to length 0, in the limit the word $ W_{p/q} $ becomes
parabolic and we obtain a cusp group; each ray lands at a cusp group (\zcref{thm:pleating_ray_structure}), and the cusp
groups are dense in the boundary $ \partial\mc{R}^{a,b} $ (\zcref{cor:jordan-consequences}).

\section{Pleating rays and pleating locus}\label{sec:pl_defn}
Given some $ \rho \in \mc{R}^{a,b} $, we write $ \pl(\rho) $ (or $ \pl^{a,b}(\rho) $ if we need to emphasise $ a $ and
$ b $) for the \df{pleating locus} of $ \partial\mc{C}(\Gamma^{a,b}_\rho) $, i.e.\ the closed set underlying the pleating
lamination of the surface.\index{pl@$\pl$|see {pleating locus}}

By \zcref{lem:pl_ray_is_glued_discs}, if $\rho\notin\R$ and $ \Gamma_{\rho}^{a,b} $ has two non-conjugate F-peripheral
groups in $ \ms{U}^{a,b}_{p/q} $, then $ \pl(\rho) = \hat{\gamma}(p/q)$ where $ \hat\gamma(p/q) $ is the geodesic
in $ \IH^3/\Gamma^{a,b}_\rho$ which is represented by the element $ W_{p/q} $.

We discuss the case that $ \rho \in \R $ (which turns out to be equivalent to $ \Gamma_{\rho}^{a,b} $ being Fuchsian) in \zcref{sec:fuchsian_case} below.

\begin{defn}\label{defn:rpr}
  Let $ p/q \in \Q $. The \df{rational pleating ray} of slope $p/q$ is the set
  \begin{displaymath}
    \mathcal{P}^{a,b}_{p/q} := \{ \rho \in \mc{R}^{a,b} : \pl(\rho) = \hat\gamma(p/q) \}
  \end{displaymath}
\end{defn}
The word $ W_{p/q} $ is always loxodromic for $ \rho \in \mc{R}^{a,b}$ (\zcref{lem:standard-core}(1)) as it represents a non-boundary-parallel simple closed curve on $ \Omega(\Gamma^{a,b}_\rho)/\Gamma^{a,b}_\rho $ and
by our determination of the topology of $\IH^3/\Gamma^{a,b}_\rho$ in \zcref{sec:qcdefspace} none of these curves are isotopic onto the cone arcs or deleted arcs and
the only compressible simple closed curve is that corresponding to $ p/q = \infty \not\in \Q $.

If $ p/q, r/s \in [0,1] $ are distinct then the corresponding rational pleating rays are disjoint, because the pleating lamination of the convex core boundary of any manifold
is supported on disjoint geodesics and $ \gamma(p/q) \inter \gamma(r/s) \neq \emptyset $ (e.g.\ by the intersection number computation in \zcref{thm:ml_correspondence}).
We can restrict ourselves to the interval $ [0,1] $ because, by \zcref{lem:farey-primitive}, the words $ W_s $ and $ W_t $ are conjugate
up to inversion if and only if $ s \equiv \pm t \pmod 2 $. Thus the geodesic $ \hat\gamma(s) $ only depends on the class of $ s $ under
$ s \mapsto s+2 $ and $ s \mapsto -s $, and every rational number is equivalent to exactly one element of $ [0,1] $.

\begin{prp}\label{lem:pl_hyperbolic}
  Let $\rho\in\mc R^{a,b}\setminus\R$ and let $p/q\in(0,1)$ be reduced.  The following are equivalent.
  \begin{enumerate}
    \item $\rho\in\ms P^{a,b}_{p/q}$.
    \item $\Gamma=\Gamma^{a,b}_\rho$ contains two non-conjugate F-peripheral subgroups in $\ms U^{a,b}_{p/q}(\rho)$.
    \item $P_1$ and $P_2$ of \zcref{lem:peripheral-pair} are F-peripheral and $ \tr W_{p/q}(X,Y_\rho) = \Phi^{a,b}_{p/q}(\rho)<-2$.
  \end{enumerate}
\end{prp}
\begin{proof}
  We proved (3)$\implies$(2) as \zcref{lem:peripheral_pair_nonconjugacy}. The converse (2)$\implies$(3) was proved as \zcref{cor:circle-chain-classification_consequences}.
  We also already proved that (2)$\implies$(1) in \zcref{lem:pl_ray_is_glued_discs}. It remains to prove (1)$\implies$(2).

  Let $ \Sigma, \Sigma' $ be the two connected components of $ \partial \ms{C}(\Gamma) \setminus \hat\gamma(p/q) $, and let $ \tilde\Sigma $
  be a connected component of the lift of $ \Sigma $ to $ \mathbb{H}^3 $.  Since $\Sigma$ is a flat piece, $\tilde\Sigma$ spans a hyperbolic plane $H$ whose boundary circle
  bounds a disc $\Delta$ disjoint from $\Lambda(\Gamma)$, and the stabiliser $F$ of $\tilde\Sigma$ in $\Gamma$ preserves $H$. Any Kleinian group preserving a round
  disc is Fuchsian, so $F$ is Fuchsian and F-peripheral. Moreover $F\in\ms U^{a,b}_{p/q}(\rho)$. Indeed $\tilde\Sigma/F=\Sigma$ is a disc
  with two cone points or punctures, of orders $a,b$ when $q$ is odd and $a,a$ or $b,b$ when $q$ is even (\zcref{lem:generate}), and one
  geodesic boundary. So $F$ is generated by two primitive elliptic or parabolic elements $U_1,U_2$ of these orders whose product
  generates the stabiliser of a boundary geodesic of $\tilde\Sigma$. The boundary of $\Sigma$ is $\hat\gamma(p/q)$, so this stabiliser
  is generated by a conjugate of $W_{p/q}(X,Y_\rho)$ (\zcref{lem:farey-primitive}), and $\tr(U_1U_2)<-2$ for the positive-trace lifts
  by \zcref{lem:sign}.

  Running the same argument for $ \Sigma' $ gives a second F-peripheral group $F' \in \ms{U}^{a,b}_{p/q}(\rho) $.
  We claim that $F'$ is not conjugate to $F$. Indeed choose the lifts so that $\tilde\Sigma$ and $\tilde\Sigma'$ are the two flat pieces
  adjacent along a lift $\ell$ of $\hat\gamma(p/q)$, and let $h$ generate the stabiliser of $\ell$, so that $h\in F\inter F'$.
  If $gFg^{-1}=F'$ then $g\tilde\Sigma$ is a flat piece stabilised by $F'\ni h$, so its plane contains the axis
  $\ell$ of $h$ and $g\tilde\Sigma$ is $\tilde\Sigma$ or $\tilde\Sigma'$, these being the only flat pieces along $\ell$.
  The first gives $F=F'$, impossible for two non-elementary Fuchsian groups preserving distinct planes; the second gives $\Sigma=\Sigma'$.
\end{proof}

\begin{figure}
  \centering
  \includegraphics[width=.55\textwidth]{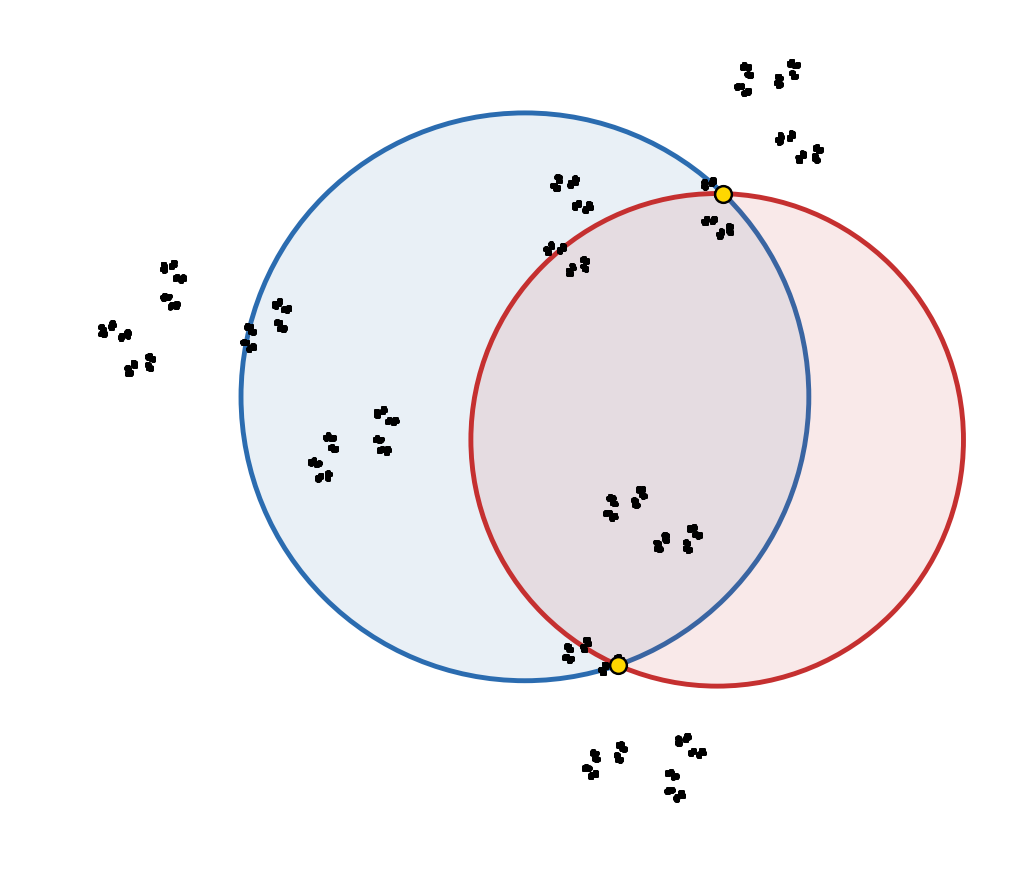}
  \caption{The limit set (black) of $\Gamma^{3,3}_\rho$ for $\rho\approx-0.0986+1.4414i$, at which
    $\Phi^{3,3}_{1/4}(\rho)=-30$. The groups $P_1$ and $P_2$ of \zcref{lem:peripheral-pair} for $p/q=1/4$ are Fuchsian
    and preserve the blue and the red circle respectively; both circles pass through the fixed points of
    $W_{1/4}(X,Y_\rho)$, which are marked. The limit set has points on both sides of each circle, so neither $P_1$ nor
    $P_2$ is F-peripheral and $\rho\notin\ms P^{3,3}_{1/4}$. Numerically, $\rho$ lies in $\mc R^{3,3}$ between the
    pleating rays of slopes $17/24$ and $39/55$.\label{fig:not_peripheral}}
\end{figure}

An example in which $\Phi^{a,b}_{p/q}(\rho)<-2$ but $P_1$ and $P_2$ are not F-peripheral is shown in \zcref{fig:not_peripheral}.

\begin{lem}\label{lem:compconj}
  Let $p/q\in[0,1]$ be reduced, and let $j(\rho)=\overline\rho$ and $\sigma(\rho)=c-\rho$
  be the symmetries of \zcref{cor:slice-symmetries} where $c=4\sin A\sin B$.  Then
  \begin{enumerate}
    \item $j(\ms P^{a,b}_{p/q})=\ms P^{a,b}_{p/q}$;
    \item $\sigma(\ms P^{a,b}_{p/q})=\ms P^{a,b}_{1-p/q}$, and $\sigma$ carries the
          closure of $\ms P^{a,b}_{p/q}$ in $\C$ onto that of $\ms P^{a,b}_{1-p/q}$.
  \end{enumerate}
\end{lem}
\begin{proof}
  The two symmetries of \zcref{cor:slice-symmetries} are both induced by hyperbolic isometries. Thus
  to compute the pleating locus of the image group it suffices to check where the Farey word goes under the two isometries.

  It remains to identify the words, and here the unoriented class only matters. Write $W_{p/q}$ as the
  cyclic word of length $2q$ with exponents $e_i=(-1)^{i+1+\lfloor ip/q\rfloor}$, $i\in\Z/2q$, of
  \eqref{eq:farey-exponents}. Since $\lfloor-ip/q\rfloor=-\lfloor ip/q\rfloor-1$ when $q\nmid i$, we have $e_{-i}=-e_i$
  for $q\nmid i$ and $e_{-i}=e_i$ for $q\mid i$; so $W_{p/q}^{-1}$, the cyclic word with exponents $-e_{-i}$, has
  exponents $e_i$ except at the positions $q$ and $2q$, where they are $-e_i$, and the substitution $x\mapsto x^{-1}$,
  $y\mapsto y^{-1}$ turns it into the word with exponents $-e_i$ except at $q$ and $2q$, which is $W_{-p/q}$
  \cite[Lemma~2.2(2)]{ems22b}. Hence $W_{p/q}(x^{-1},y^{-1})$ is conjugate to $W_{-p/q}^{-1}$, and $W_{-p/q}$ is a cyclic
  permutation of $W_{p/q}$ for odd $q$ and of $W_{p/q}^{-1}$ for even $q$~\cite[Lemma~2.3]{ems22b}. Likewise the
  substitution $y\mapsto y^{-1}$ alone turns $W_{p/q}$ into $W_{1+p/q}$~\cite[Lemma~2.2(1)]{ems22b}, a cyclic permutation
  of $W_{1-p/q}$ for odd $q$ and of $W_{1-p/q}^{-1}$ for even $q$ \cite[Lemma~2.3]{ems22b}. (These are the trace
  symmetries of \zcref{prp:farey_symmetries} at the level of words.) Therefore
  $\pl(\overline\rho)=\hat\gamma(p/q)$ if and only if $\pl(\rho)=\hat\gamma(p/q)$, which is (1), and
  $\pl(c-\rho)=\hat\gamma(1-p/q)$ if and only if $\pl(\rho)=\hat\gamma(p/q)$, which is (2); for the real rays this says
  that $j$ fixes them and $\sigma$ interchanges them, $c-\mb R^{a,b}=\mb L^{a,b}$. The statement about closures holds
  because $\sigma$ is a homeomorphism of $\C$.
\end{proof}

\section{Fuchsian groups}\label{sec:fuchsian_case}
Suppose that $ \Gamma_\rho^{a,b} $ is Fuchsian. Then the entire group is F-peripheral, and $ \hconv \Lambda(\Gamma_\rho^{a,b}) $ is degenerate:
it is a surface, not a 3-manifold. We still consider the convex core boundary as being a pair of 2-punctured discs glued along a boundary curve
represented by a Farey word by viewing $ \hconv \Lambda(\Gamma_\rho^{a,b}) $ as a pleated surface with two faces (the two sides of the hyperbolic convex hull in
$ \mathbb{H}^3 $) and a single pleating curve with bending angle $ \pi $ (the edge of the disc); one should think of it
as being the deformation retract of the 4-times punctured sphere obtained by `deflating' it to a disc such that the
paired punctures are aligned.

The real parameters $\mb L^{a,b}=-2-2\cos(A+B)$ and $\mb R^{a,b}=2+2\cos(A-B)$ of \eqref{eqn:fuchsian_cusps} are the
endpoints of the real rays; the slope-$1/1$ endpoint is $\mb L^{a,b}$ and the slope-$0/1$ endpoint is $\mb R^{a,b}$.

\begin{lem}\label{lem:realriley}
    Let $2\leq a\leq b\leq\infty$ with $b\geq3$, and let $\rho\in\R$.
  \begin{enumerate}
    \item If $\mb{L}^{a,b}<\rho<\mb{R}^{a,b}$ then at least one of $Y_\rho X$, $Y_\rho^{-1}X$ has trace in $[-2,2]$, and is
          elliptic or parabolic.
    \item If $\rho\in\{\mb{L}^{a,b},\mb{R}^{a,b}\}$ then one of $Y_\rho X$, $Y_\rho^{-1}X$ is parabolic.
  \end{enumerate}
  In particular $[\mb L^{a,b},\mb R^{a,b}]\inter\mc R^{a,b}=\emptyset$.
\end{lem}
\begin{proof}
  With the lifts \eqref{abgens}, $\tr(Y_\rho X)=2\cos(A+B)+\rho$ and
  $\tr(Y_\rho^{-1}X)=2\cos(A-B)-\rho$, so for real $\rho$
  \begin{gather*}
    \tr(Y_\rho X)\in[-2,2]\iff\rho\in[\mb L^{a,b},\mb L^{a,b}+4],\\
    \tr(Y_\rho^{-1}X)\in[-2,2]\iff\rho\in[\mb R^{a,b}-4,\mb R^{a,b}],
  \end{gather*}
  and the two intervals cover $[\mb L^{a,b},\mb R^{a,b}]$ because
  $\mb R^{a,b}-\mb L^{a,b}=4+4\cos A\cos B\leq8$.  Neither product is $\pm1$,
  their upper right entries being $e^{\pm iB}\neq0$;  so a trace in $(-2,2)$
  makes the product elliptic and a trace $\pm2$ makes it parabolic, and the
  traces at $\rho=\mb L^{a,b}$ and $\rho=\mb R^{a,b}$ are
  $\tr(Y_\rho X)=-2$ and $\tr(Y_\rho^{-1}X)=-2$ respectively.  This proves (1)
  and (2).  
    For the last assertion, suppose that $\rho\in[\mb L^{a,b},\mb R^{a,b}]\inter\mc R^{a,b}$. By (1) and (2) there is
  $\varepsilon\in\{1,-1\}$ such that $Y_\rho^\varepsilon X$ is elliptic or parabolic. The word $y^\varepsilon x$ is
  cyclically reduced of syllable length two, so $y^\varepsilon x$ has infinite order in $C_a*C_b$
  (\zcref{lem:farey-infinite-order}). Since $\varphi_\rho$ is faithful, $Y_\rho^\varepsilon X$ has infinite order, and
  since $\Gamma^{a,b}_\rho$ is discrete, $Y_\rho^\varepsilon X$ is not elliptic. Hence $Y_\rho^\varepsilon X$ is
  parabolic.

  If $a\geq3$, then by \zcref{lem:standard-core}(1) every parabolic element of $\Gamma^{a,b}_\rho$ is conjugate in
  $\Gamma^{a,b}_\rho$ into $\langle X\rangle$ or $\langle Y_\rho\rangle$. This contradicts the fact that
  $y^\varepsilon x$ is cyclically reduced of syllable length two.

  If $a=2$, then $X^{-1}=X$ in $\PSL(2,\C)$, so
  $(Y_\rho^\varepsilon X)^2=Y_\rho^\varepsilon\cdot XY_\rho^\varepsilon X^{-1}$. By \zcref{prp:order-two-reduction}
  and the proof of \zcref{prp:order-two-reduction}, the subgroup
  $\langle Y_\rho\rangle*\langle XY_\rho X^{-1}\rangle$ of $\Gamma^{2,b}_\rho$ is conjugate in $\PSL(2,\C)$ to a
  group of the slice $\mc R^{b,b}$, with the two free factors corresponding to the two generators. By
  \zcref{lem:standard-core}(1), applied with orders $(b,b)$, every parabolic element of this subgroup is conjugate
  in this subgroup into one of the two free factors. This contradicts the fact that
  $Y_\rho^\varepsilon\cdot XY_\rho^\varepsilon X^{-1}$ is cyclically reduced of syllable length two.
\end{proof}
For related discreteness criteria see Knapp~\cite{knapp69} and Brenner~\cite{brenner55}.

\begin{lem}\label{lem:real_interval}
  Let $3\leq a\leq b\leq\infty$.  Then
  \begin{equation}\label{eq:fuchsian-rays-in-slice}
    (-\infty,\mb L^{a,b})\union(\mb R^{a,b},\infty)\subseteq\mc R^{a,b}.
  \end{equation}
  If $ \rho $ lies in either interval of \eqref{eq:fuchsian-rays-in-slice} then $ \Gamma^{a,b}_\rho $ is Fuchsian.
\end{lem}
\begin{proof}
  Direct calculation from the definition shows
  \begin{align*}
    \Phi^{a,b}_{0/1}(\rho) & =\tr(Y_\rho^{-1}X) = \frac\alpha\beta + \frac\beta\alpha - \rho=2\cos(A-B)-\rho, \\
    \Phi^{a,b}_{1/1}(\rho) & =\tr(Y_\rho X) = \alpha\beta + \frac{1}{\alpha\beta} + \rho=2\cos(A+B)+\rho,
  \end{align*}
  the traces being those of the lifts \eqref{abgens}, for which
  $\tr X=2\cos A$ and $\tr Y_\rho=2\cos B$.  In particular
  \begin{displaymath}
    \rho \in \R \iff \Phi^{a,b}_{0/1}(\rho) \in \R \iff \Phi^{a,b}_{1/1}(\rho) \in \R,
  \end{displaymath}
  and by \eqref{eqn:fuchsian_cusps}, for real $\rho$,
  \begin{displaymath}
    \rho<\mb L^{a,b}\iff\Phi^{a,b}_{1/1}(\rho)<-2,\qquad
    \rho>\mb R^{a,b}\iff\Phi^{a,b}_{0/1}(\rho)<-2.
  \end{displaymath}

  Let $\rho<\mb L^{a,b}$; the case $\rho>\mb R^{a,b}$ is identical with $Y_\rho^{-1}$ in place of $Y_\rho$ and
  $\Phi^{a,b}_{0/1}$ in place of $\Phi^{a,b}_{1/1}$. The pair $(X,Y_\rho)$ is irreducible, as
  $\tr\,[X,Y_\rho]=\rho(\rho-c)+2\neq2$ for $\rho\notin\{0,c\}$, and $0$ and $c=\mb L^{a,b}+\mb R^{a,b}$ lie in $(\mb
    L^{a,b},\mb R^{a,b})$; it is conjugate into $\SL(2,\R)$ by \zcref{lem:tech_fuchsian}, and $\tr(XY_\rho)<-2$ excludes the compact alternative. We may therefore take
  $X,Y_\rho\in\SL(2,\R)$ with $\tr X=2\cos(\pi/a)$, $\tr Y_\rho=2\cos(\pi/b)$ and
  $\tr(XY_\rho)=\Phi^{a,b}_{1/1}(\rho)<-2$. These are the normalised lifts of \zcref{lem:sign}, whose (1)$\Rightarrow$(2)
  gives: $\Gamma=\Gamma^{a,b}_\rho=\langle X\rangle*\langle Y_\rho\rangle$ is discrete, so that the marked representation
  is faithful, and $\IH^2/\Gamma$ is a disc with cone points of orders $a$ and $b$ (punctures for $\infty$) and one
  funnel, whose boundary geodesic is the projection of the axis of $XY_\rho$. So $\Gamma$ is a Fuchsian group of the
  second kind with a single funnel: $\Lambda(\Gamma)$ is a Cantor subset of $\hat\R$, $\Omega(\Gamma)$ is connected, and
  $\Omega(\Gamma)/\Gamma$ is the double of $\IH^2/\Gamma$ across the ideal boundary circle of the funnel, a sphere with
  two cone points of order $a$ and two of order $b$. Hence $\rho\in\mc R^{a,b}$, which proves
  \eqref{eq:fuchsian-rays-in-slice}.
\end{proof}

\begin{prp}\label{prp:fuchsian-rays}
  Let $3\leq a\leq b\leq\infty$. If $\rho$ lies in the region of \eqref{eq:fuchsian-rays-in-slice}, then
  \begin{equation}\label{eq:fuchsian_pl}
    \pl(\rho) = \begin{cases}
      \hat\gamma(1/1) & \rho<\mb L^{a,b}, \\
      \hat\gamma(0/1) & \rho>\mb R^{a,b}.
    \end{cases}
  \end{equation}

  Moreover the following are equivalent for $ \rho \in \mc{R}^{a,b} $:
  \begin{enumerate}
    \item $ \Gamma_\rho^{a,b} $ is Fuchsian;
    \item $ \rho \in \R $;
    \item $ \rho \in \ms{P}_{0/1}^{a,b} \union \ms{P}_{1/1}^{a,b} $.
  \end{enumerate}
\end{prp}
\begin{proof}
  To prove \eqref{eq:fuchsian_pl}, first suppose $\rho<\mb L^{a,b}$. Then $\hconv\Lambda(\Gamma)$ is the Nielsen region $N$
  of $\Gamma$, the convex hull of $\Lambda(\Gamma)$ in the plane $\IH^2$,
  and with the convention above its two faces are the two sides of $N$ and
  its pleating locus is $\partial N$, with bending angle $\pi$.  Since
  $\IH^2/\Gamma$ has a single funnel, $\partial N$ is a single
  $\Gamma$-orbit of geodesics, that of the axis of $XY_\rho$, and
  $\partial N/\Gamma$ is the closed geodesic represented by $XY_\rho=W_{1/1}(X,Y_\rho)^{-1}$.  Hence $\pl(\rho)=\hat\gamma(1/1)$ and
  $\rho\in\ms P^{a,b}_{1/1}$.  We stress that both $Y_\rho X$ and
  $Y_\rho^{-1}X$ are hyperbolic here, since by \eqref{eq:trace-sum}
  $\Phi^{a,b}_{0/1}(\rho)=4\cos A\cos B-\Phi^{a,b}_{1/1}(\rho)>2$;  it is
  \zcref{lem:sign} that singles out the product with trace less than $-2$
  as the one whose axis bounds the Nielsen region.  The axis of
  $Y_\rho^{-1}X$ lies in $N$ and projects to a non-simple closed geodesic,
  the disc with two cone points and one funnel having no essential simple
  closed curve other than its boundary. For $\rho>\mb R^{a,b}$ apply the same
  argument with $Y_\rho^{-1}$ in place of $Y_\rho$, using
  $XY_\rho^{-1}=W_{0/1}(X,Y_\rho)^{-1}$.

  We now prove the equivalence of (1)--(3).

  To see (1)$\Rightarrow$(2), observe that if $\Gamma^{a,b}_\rho$ is Fuchsian then $\tr(XY_\rho)=\Phi^{a,b}_{1/1}(\rho)$
  is real, so $\rho$ is real.

  To see (2)$\Rightarrow$(1), if $\rho\in\mc R^{a,b}$ is real then $\rho\notin[\mb L^{a,b},\mb R^{a,b}]$ by
  \zcref{lem:realriley} and so the group is Fuchsian by \zcref{lem:real_interval}. In addition, by \eqref{eq:fuchsian_pl}
  we see that (3) holds, so (2)$\Rightarrow$(3).

  It remains to show that (3)$\Rightarrow$(2). Let $\rho\in\ms P^{a,b}_{1/1}$ and suppose that $\rho\notin\R$. The
  argument of \zcref{lem:pl_hyperbolic}, (1)$\Rightarrow$(2), applies to the slope $1/1$: the stabiliser
  $F$ of a lift of one of the two flat pieces of $\partial\ms C(\Gamma)$ is a Fuchsian group $\langle U_1,U_2\rangle$
  with $U_1$, $U_2$ elliptic or parabolic, hence conjugate into $\langle X\rangle$ or $\langle Y_\rho\rangle$, and with
  $U_1U_2$ generating the stabiliser of a lift of $\hat\gamma(1/1)$. That stabiliser is a conjugate of $\langle Y_\rho
    X\rangle$, since an element of cyclic syllable length two in $ C_a* C_b$ is not a proper power, so after conjugating we
  may take $U_1U_2=(yx)^{\pm1}$ in $\langle x\rangle*\langle y\rangle$. The proof of
  \zcref{thm:circle-chain-classification} applies verbatim to the two-letter word $yx$, every position of which is a
  centre: the fixed vertices of $U_1$ and $U_2$ are adjacent vertices on the axis of $yx$, and $(U_1,U_2)$ or
  $(U_2^{-1},U_1^{-1})$ is $(y,x)$ or $(yxy^{-1},y)$. In either case $F=\Gamma$, so $\Gamma$ is Fuchsian and $\rho\in\R$
  by (1)$\Rightarrow$(2), a contradiction. The slope $0/1$ is the same with $y^{-1}x$ in place of $yx$.
\end{proof}

\begin{cor}\label{cor:fuchsian_pleats}
  There are exactly two Fuchsian pleating rays, namely
  \begin{align*}
    \ms{P}^{a,b}_{1/1} = (-\infty, \mb{L}^{a,b}) &  & \ms{P}^{a,b}_{0/1} = (\mb{R}^{a,b}, \infty).
  \end{align*}
  In particular, the two pleating rays are non-empty, 1-dimensional manifolds.
\end{cor}
\begin{proof}
  By \zcref{prp:fuchsian-rays} and \zcref{lem:realriley},
  $\ms P^{a,b}_{1/1}\union\ms P^{a,b}_{0/1}=\mc R^{a,b}\inter\R
    =(-\infty,\mb L^{a,b})\union(\mb R^{a,b},\infty)$, the proposition
  assigns $(-\infty,\mb L^{a,b})$ to the slope $1/1$ and
  $(\mb R^{a,b},\infty)$ to the slope $0/1$, and the two rays are disjoint.
  The endpoints $\mb L^{a,b}$ and $\mb R^{a,b}$ are not in $\mc R^{a,b}$ by
  \zcref{lem:realriley}, so each is the one boundary point in the closure of
  its ray.
\end{proof}
We write $ x^{a,b}(1/1) = \mb{L}^{a,b} $ and $ x^{a,b}(0/1) = \mb{R}^{a,b} $ for the endpoints of the two Fuchsian pleating rays.

Finally for future reference we record the additional anticonformal involution which exists for Fuchsian groups.
\begin{lem}\label{lem:fuchsian_involution}
  Let $ \rho_0>\mb R^{a,b} $ and set  $\Gamma_0=\Gamma^{a,b}_{\rho_0}$.
  There exists an involution $ \iota $ which commutes with every element of $ \Gamma_0 $
  and which induces an involution on $ \IH^3/\Gamma_0 $ that preserves the curve of slope $0$
  and which acts on slopes $ s \in \hat{\R} $ (identified with the laminaton completion of the
  curve graph of $ S_{0,4} $) by $ s \mapsto -s $. Any other
  orientation-reversing class inducing the identity of $G$ differs from
  $\iota$ by an element of $\langle T_\delta\rangle$.
\end{lem}
\begin{proof}
  Since $\Gamma_0$ is Fuchsian by \zcref{prp:fuchsian-rays} it preserves a round circle $C$. Let $ \iota$ be the
  reflection in $C$. It commutes with $\Gamma_0$ and fixes the seam of the double.
  By \zcref{prp:fuchsian-rays,lem:farey-primitive} the seam has slope $0$ modulo $2$.
  Choose the marking up to a power of $T_\delta$ so that its slope is $0$.
  Reflection preserves the unique meridian $\delta$, so its orientation-reversing
  projective action fixes $0$ and $\infty$ and, being an integral unimodular
  action, is $s\mapsto-s$. Composing any other such class with $\iota$ gives an
  element of $\Mod_0=\langle T_\delta\rangle$ by \zcref{prp:twist-kernel}.
\end{proof}

\section{Asymptotics of pleating rays}
\begin{figure}
  \centering
  \includegraphics[width=.8\textwidth]{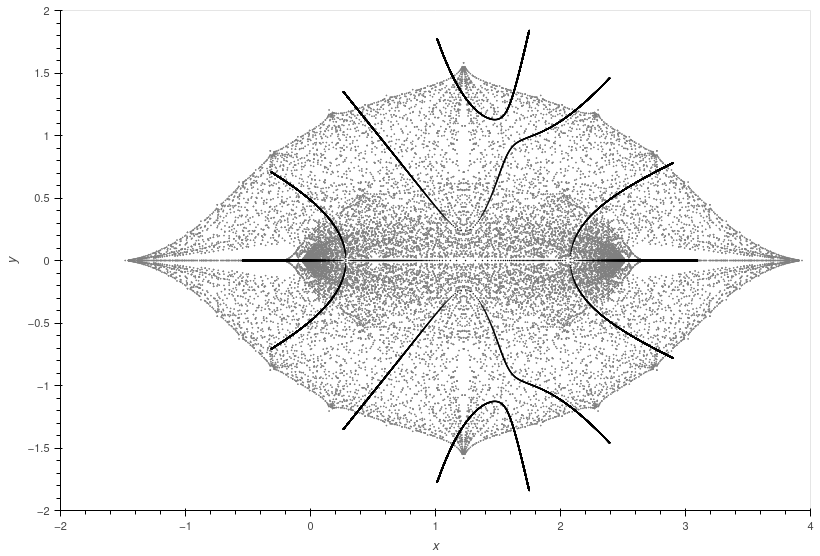}
  \caption{The preimage of $ \R $ under $ \Phi_{3/7}^{3,4} $ superimposed on $ \mc{R}^{3,4} $.\label{fig:hyperlocus}}
\end{figure}

By part (3) of \zcref{lem:pl_hyperbolic}, for all $ \rho \in \ms{P}^{a,b}_{p/q} $ we have $ \Phi^{a,b}_{p/q}(\rho) \in \R $. Thus
we would like to study the shape of the preimage of $\R$ under $\Phi^{a,b}_{p/q}$. An example is shown in \zcref{fig:hyperlocus}.

\begin{lem}\label{lem:asymptotics}
  Let $ p/q \in [0,1] $ be reduced, $ q \geq 1 $, and let $\Phi(\rho)=\Phi^{a,b}_{p/q}(\rho)$. Then,
  for some constants $ R, R'>0$, there exist pairwise disjoint injective real-analytic arcs indexed
  by $ k \in \{0,\ldots,2q-1\} $, $\eta_k\colon(R,\infty)\to\mathbb{C} $, satisfying
  \begin{gather*}
    \lim_{t \to \infty} \frac{\eta_k(t)}{t} = \exp\Big( \frac{ik\pi}{q} \Big),\\
    \Phi(\eta_k(t))=(-1)^{p+1+k}t^q,\;\text{and}\\
    \{ z \in \Phi^{-1}(\R) : \abs{z} > R' \} \subseteq \bigcup_k \eta_k((R,\infty)).
  \end{gather*}
  Hence $\Phi^{-1}(\mathbb{R})$ has exactly $2q$ ends, each asymptotic to some direction $k\pi/q$ for $ k \in \{0,\ldots,2q-1\} $, and $\Phi(\rho)\to-\infty$ along such an end if and only if $k\equiv p\pmod2$.
\end{lem}
\begin{proof}
  Put $c_p=(-1)^{p+1}$. By \zcref{lem:leading-coefficient},
  \begin{displaymath}
    \Phi(\rho) = c_p \rho^q + \sum_{i=0}^{q-1} a_i\rho^i = c_p \rho^q\big(1 + \sum_{i=0}^{q-1} (a_i/c_p)\rho^{i-q}\big)
  \end{displaymath}
  for some coefficients $ a_0,\ldots, a_{q-1} $. Set
  \begin{displaymath}
    \varepsilon(w) = \sum_{i=0}^{q-1} (a_i/c_p)w^{q-i} = \sum_{j=1}^{q} (a_{q-j}/c_p)w^{j}.
  \end{displaymath}
  Then $ \varepsilon $ is a polynomial in $w$ vanishing at $0$ and $\Phi(\rho)=c_p\rho^q(1+\varepsilon(1/\rho))$

  Now set $\varphi(\rho):=\rho(1+\varepsilon(1/\rho))^{1/q}$ (where we take the principal branch for the fractional power).
  For $ \abs{\rho} $ large, $ \varphi $ is holomorphic and satisfies
  \begin{displaymath}
    \Phi(\rho)=c_p\varphi(\rho)^q \;\text{and}\; \lim_{\rho\to\infty} \frac{\varphi(\rho)}{\rho} = 1.
  \end{displaymath}
  Because $h(w)=1/\varphi(1/w)$ extends holomorphically to $w=0$ with $h(0)=0$ and $h'(0)=1$,
  $\varphi$ is injective on $ \{ \rho \in \C : \abs{\rho} > 1/\delta \} $ and its image contains $\{\abs{\rho}>1/\delta'\}$
  for some constants $ \delta,\delta' > 0 $. Set $ R = 1/\delta' $ and let $\Psi$ be the inverse of $\varphi$ on $\{\rho \in \C : \abs{\rho}>R\}$; then $\Psi(\rho)/\rho\to1$.

  Since $c_p\in\mathbb{R}$, for $\abs{\rho}>1/\delta$ we have $\Phi(\rho)\in\mathbb{R}$ if and only if
  $\varphi(\rho)^q\in\mathbb{R}$, i.e.\ $\arg\varphi(\rho)\in(\pi/q)\mathbb{Z}$. Set $\eta_k(t)=\Psi(te^{ik\pi/q})$.
  These are real-analytic, injective, pairwise disjoint (as $\Psi$ is injective), and $\eta_k(t)/t\to e^{ik\pi/q}$.
  Also $\Phi(\eta_k(t))=c_p (te^{ik\pi/q})^q=(-1)^{p+1+k}t^q$, which is negative if and only if $k\equiv p\pmod2$.
  Finally, if $\abs{\rho}>R':=\max(1/\delta,2R)$ and $\Phi(\rho)\in\mathbb{R}$, then $\abs{\varphi(\rho)}\ge\abs{\rho}/2>R$ for
  $\abs{\rho}$ large (enlarge $R'$ if necessary) and $\varphi(\rho)$ lies on one of the $2q$ rays, so
  $\rho=\Psi(\varphi(\rho))\in\bigcup_k\eta_k$. The tails of the $\eta_k$ are disjoint with distinct asymptotic
  directions, which gives exactly $2q$ ends.
\end{proof}

As a corollary we obtain the structure of $ \Phi^{-1}(\R) $ as a graph.
\begin{lem}\label{lem:real-locus-graph}
  Let $ p/q \in [0,1] $ be reduced, $ q \geq 1 $, and let $\Phi(\rho)=\Phi^{a,b}_{p/q}(\rho)$.
  Let $\mc{G} = \mc{G}^{a,b}_{p/q} = \Phi^{-1}(\R)\subset\C$.  Then:
  \begin{enumerate}
    \item $\mc{G}$ is a locally finite graph:  at a critical point $\rho_0\in\mc G$ of $\Phi$
          of order $n$ (a zero of $\Phi'$ of order $n-1$) $\mc{G}$ consists of $2n$ analytic
          arcs from $\rho_0$, along which $\Phi-\Phi(\rho_0)$ is alternately positive
          and negative;  every other point is interior to a single analytic arc along
          which $\Phi$ is strictly monotone.
    \item Outside a sufficiently large disc, $\mc{G}$ consists of $2q$ disjoint arcs, one asymptotic to each direction $k\pi/q$,
          $0\leq k<2q$, and $\Phi\to-\infty$ along the arcs with $k\equiv p\pmod2$. We call the arcs with $k\equiv p\pmod2$ the \df{negative ends} $E_k$.
    \item $\mc{G}$ is a finite graph together with the $2q$ ends of (2), the
          vertices of $\mc{G}$ being the critical points of $\Phi$ with real critical value.  Every maximal path in $\mc{G}$
          along which $\Phi$ is strictly decreasing (increasing) eventually runs
          along an end, and $\Phi\to-\infty$ ($\Phi\to+\infty$) along that end.  Two
          decreasing paths starting from the same point along distinct arcs never
          meet again.
  \end{enumerate}
\end{lem}
\begin{proof}
  For (1), write $\Phi=\Phi(\rho_0)+w^n$ in a local coordinate $w$. Part (2) is just \zcref{lem:asymptotics}.
  Thus we need only prove (3).

  First, $\mc{G}\inter\{\abs{\rho}\leq R\}$ is a compact real-analytic set, hence a finite graph, and outside a large disc $\mc{G}$ is
  the union of the $2q$ ends. A monotone path traverses each edge at most once and never terminates, since at every
  vertex there are $n\geq1$ arcs in each direction; so after finitely many edges it enters an end, along which $\Phi$ is
  monotone with $\abs{\Phi}\to\infty$. If two decreasing paths from $\rho_0$ along distinct arcs met again at $\rho_1$, the
  closed curve they form would bound a bounded region $D$ on whose boundary $\Im\Phi=0$; by the maximum principle
  $\Im\Phi\equiv0$ on $D$, so $\Phi$ would be real on an open set, which is absurd.
\end{proof}

\section{Continuity of the pleating locus}\label{sec:cont_pl}
The structure of the pleating rays is given in terms of the pleating
invariant $\pl$, whose continuity we prove in this section, and in terms of the negative half of the hyperbolic locus,
\begin{equation}\label{eq:neg-hyperbolic-locus}
  \ms H^{a,b}_{p/q}:=\{\rho\in\mc R^{a,b}:\Phi^{a,b}_{p/q}(\rho)<-2\},
\end{equation}
which contains $\ms P^{a,b}_{p/q}$ by part (3) of \zcref{lem:pl_hyperbolic}.

We can identify $ \pl(\rho) $ with an element of $ \PML(S_{0,4})$, with the caveat that we need to pick a way of transporting
laminations from $ \partial \mc{C}(\Gamma^{a,b}_\rho) $ to some fixed test copy of $ S_{0,4} $ so that the laminations for
different $ \rho $ can be compared. More precisely, given a fixed basepoint $ \rho_0 \in \mc{R}^{a,b} $ choose a path from $ \rho $ to $ \rho_0 $,
this induces a quasiconformal homeomorphism $ \Omega(\Gamma^{a,b}_\rho)/\Gamma^{a,b}_\rho \to \Omega(\Gamma^{a,b}_{\rho_0})/\Gamma^{a,b}_{\rho_0} $,
and measure the image of the lamination $ \pl(\rho) $ under this homeomorphism. Because $ \pi_1(\mc{R}^{a,b}) = \Z $ (\zcref{thm:one-deformation-space}), there is some indeterminacy
here in the choice of path, which corresponds to the fact that the pleating locus $ \pl(\rho) $ only determines an element of $ \PML(S_{0,4}) $
modulo the action of the twist $ T_\delta $.

By \zcref{prp:twist-kernel}, $T_\delta$ acts trivially on $\Gamma^{a,b}_\rho$ and by $s\mapsto s+2$ on slopes. The slope $1/0$ of
$\delta$ is never a pleating slope ($\delta$ is null-homotopic in $\IH^3/\Gamma^{a,b}_\rho$, so it is not homotopic to a closed geodesic), so $\pl$ takes values in $\R$
and descends to a single-valued map $\mc R^{a,b}\to\mathbb R/2\mathbb Z$. (The point $1/0$ must be removed because $\hat{\mathbb R}/(s\mapsto s+2)$ is not Hausdorff there. Essentially we are identifying
$\Teich S_{0,4} $ with $ \IH^2 $ and $ \hat{\R} $ with the boundary of the Teichm\"uller compactification; then $ s \mapsto s+2 $ acts as a parabolic isometry on $ \IH^2 $ with fixed point $ \infty $.)

By \zcref{thm:one-deformation-space}, the marking changes by $T_\delta^n$ around a closed path in $\mc R^{a,b}$, where
$n$ is its winding number about the compact connected set $\mathbb C\setminus\mc R^{a,b}$. We will perform a branch cut to make
the map onto $ \PML(S_{0,4}) $ single-valued.
\begin{notation}
  Let $\mathbb{H}^+ $ and $\mathbb{H}^- $ denote the open upper and lower half-planes of $ \C $, and $\overline{\IH^\pm}$ their closures. Given a set $ A \subseteq \C $,
  write $ A^+ $ and $ A^- $ for $ A \inter\mathbb{H}^+ $ and $ A \inter\mathbb{H}^- $ respectively. Let $U=\mc R^{a,b}\cap\overline{\mathbb H^+}$.\index{U@$U$ (upper half of $ \mc{R}^{a,b}$)}
\end{notation}
A closed path in $U$ has winding number $0$ about the real point $c/2\in[\mb L^{a,b},\mb R^{a,b}] \subseteq\mathbb C\setminus\mc R^{a,b}$
(\zcref{lem:realriley}), because $\overline{\mathbb H^+}\setminus\{c/2\}$ is contractible. Hence the marking is single-valued on $U$,
and $\pl|_U$ lifts to a map into $\mathbb R$ once it is continuous.

\begin{lem}\label{lem:upper_connected}
  $\mc R^{a,b}\cap\mathbb H^+$ is connected.
\end{lem}
\begin{proof}
  Given $\rho\in\mc R^{a,b}\cap\mathbb H^+$, join
  it to $10i$ by a path in $\mc R^{a,b}$, fold it into $\overline{\mathbb H^+}$ by complex
  conjugation (\zcref{cor:slice-symmetries}), and translate it upwards by a small
  $\varepsilon>0$, which keeps it in the open set $\mc R^{a,b}$ by compactness. Then $U$ is
  connected, since each real point of $U$ is a limit of points of $\mc R^{a,b}\cap\mathbb H^+$.
\end{proof}

\begin{lem}\label{lem:compact-pleating}
  For every $\rho\in\mc R^{a,b}$ the pleating locus of
  $\partial\ms C(\Gamma^{a,b}_\rho)$ is compact;  when $b=\infty$ the pleating locus misses a neighbourhood
  of each puncture, in which $\partial\ms C(\Gamma^{a,b}_\rho)$ is flat.  In
  particular the bending measure $\beta_\rho$ lies in $\ML_0$.
\end{lem}
\begin{proof}
  For real $\rho$ the pleating locus is a closed geodesic (\zcref{prp:fuchsian-rays}), and for $b<\infty$
  the surface is closed. In both cases we get compact support for free.

  Suppose $\rho\notin\R$ and $b=\infty$. Treat each infinite-order generator
  in turn, denoting it by $T$ and its fixed point by $v$. By
  \zcref{lem:standard-core}(1)--(2), the rank-one cusp of $T$ gives two
  punctures of $\Omega/\Gamma^{a,b}_\rho$. They have neighbourhoods lifting
  to disjoint $\langle T\rangle$-invariant horodiscs at $v$ contained in $\Omega$.
  Normalise $v=\infty$ with $T(z)=z+1$. The two horodiscs are the
  half-planes $\{\Im z>h_1\}$ and $\{\Im z<-h_2\}$, so
  $\Lambda(\Gamma^{a,b}_\rho)\setminus\{\infty\}$ lies in the closed strip
  between them.  It is closed and invariant under $z\mapsto z+1$, so
  $h^+=\max\{\Im z:z\in\Lambda\setminus\{\infty\}\}$ is attained, at $z_0$ say.
  The vertical plane $P^+$ over the line $\Im z=h^+$ is a support plane of
  $C=\hconv\Lambda$, and $P^+\inter C$ contains the hyperbolic convex hull in
  $P^+$ of the vertical geodesics over the points $z_0+n$, $n\in\Z$, hence
  every point of $P^+$ of Euclidean height greater than $\tfrac12$.  Such a
  point is a relative interior point of the flat piece $P^+\inter C$, so
  $P^+$ is its only support plane and no bending line passes through it.  The
  nearest-point retraction carries the horodisc $\{\Im z>h\}$,
  $h=\max(h_1,h^++\tfrac12)$, into this region (the horoball at such a $z$
  first meets $C$ on $P^+$, at height $\Im z-h^+>\tfrac12$), and that horodisc
  projects onto a punctured neighbourhood of one puncture;  the other is treated with the plane
  over $\Im z=\min\Im\Lambda$.
\end{proof}

The main point of this section is now the following theorem, which is proved
using the Keen--Series continuity result in that we stated in \zcref{thm:mlcontinuity2}.
The only difficulty is that we need to pass to a torsion-free cover.
\begin{thm}\label{thm:pl-continuity}
  Let $3\leq a\leq b\leq\infty$.  The map $\pl:\mc R^{a,b}\to\R/2\Z$ is continuous, and $\pl$ has
  a continuous lift to $\R\subset\hat\R\cong\PML(S_{0,4})$ along any path in $\mc R^{a,b}$ and on
  $\mc R^{a,b}\inter\overline{\IH^+}$. If $ \rho \in \R $ then the pleating locus
  is the boundary geodesic of the doubled Nielsen region, with $ \pl(\rho) = 1/1 $
  for $\rho<\mb L^{a,b}$ and $ \pl(\rho) = 0/1$ for $\rho>\mb R^{a,b}$.
\end{thm}
\begin{proof}
  Let $N\trianglelefteq C_a* C_b$ be the torsion-free normal subgroup of \zcref{lem:jordan-cover}, let $r$ be its rank and let $ d = [G:N] $.
  Let $ K_\rho $ be the image of $ N $ under the canonical map $ G \to \Gamma^{a,b}_\rho $. By \zcref{lem:normal_limitset}, $ \Lambda(K_\rho) = \Lambda(\Gamma^{a,b}_\rho)$.
  Let $ C_\rho = \hconv\Lambda(\Gamma^{a,b}_\rho)$. Hence $K_\rho$ and $\Gamma^{a,b}_\rho$ have the same domain of discontinuity $\Omega=\Omega(\Gamma^{a,b}_\rho)=\Omega(K_\rho)$. Let $ \widetilde{S} = \Omega/K_\rho$
  and $S = \Omega/\Gamma^{a,b}_\rho $.
 
   Let $ \pi:\widetilde S\to S $ be the orbifold cover induced by the inclusion $ K_\rho\leq\Gamma^{a,b}_\rho $. The bending measure of
  $ \partial C_\rho $ is invariant under $ \Gamma^{a,b}_\rho $. Write $ \beta_\rho $ for the measure which it induces on
  $ \partial C_\rho/\Gamma^{a,b}_\rho $ and $ \tilde\beta_\rho $ for the measure which it induces on $ \partial C_\rho/K_\rho $.
  The nearest-point retraction $ \Omega\to\partial C_\rho $ is equivariant with respect to $ \Gamma^{a,b}_\rho $, so the induced
  identifications of $ \partial C_\rho/K_\rho $ with $ \widetilde S $ and of $ \partial C_\rho/\Gamma^{a,b}_\rho $ with $ S $ carry the
  cover $ \partial C_\rho/K_\rho\to\partial C_\rho/\Gamma^{a,b}_\rho $ to $ \pi $. Hence $ \tilde\beta_\rho=\pi^*\beta_\rho $, the
  preimage lamination with the pulled-back transverse measure.
  
  For $\rho \in \R$, the group $K_\rho$ is Fuchsian of the second kind, $C_\rho$ is the
  Nielsen region $N_\rho$ of $\Gamma^{a,b}_\rho$ (\zcref{prp:fuchsian-rays}), and
  (recalling our convention that the bending angle is $\pi$) $\partial C_\rho/K_\rho$ is
  the double of $N_\rho/K_\rho$ along its boundary geodesics, the lifts of the
  boundary geodesic of $N_\rho/\Gamma^{a,b}_\rho$, with bending measure $\pi$
  on each; again $\tilde\beta_\rho=\pi^*\beta_\rho$.

  Now set up a transportation of markings along paths in $ \mc{R}^{a,b} $ so that we can identify $ \beta_\rho $ with a point
  in $\ML_0(S_{0,4}) $ and we can identify $\tilde\beta_\rho$ with a point in $\ML_0(\widetilde S)$ (passing to the set of \emph{compactly supported}
  laminations by \zcref{lem:compact-pleating}).

  The lift $\pi^*:\ML(S_{0,4})\to\ML(\widetilde S)$ is continuous in the measure topology, homogeneous, and
  injective, since $\mu$ is recovered from $\pi^*\mu$ by projecting its support and reading its transverse measure on
  lifted arcs; so it descends to a continuous injection $\PML(S_{0,4})\to\PML(\widetilde S)$, a homeomorphism onto its
  image because $\PML(S_{0,4})$ is compact. Hence $\pl=[\beta_\rho]$ is continuous if and only if
  $\rho\mapsto[\tilde\beta_\rho]$ is.

  Fix $\rho_0\in\mc R^{a,b}$. By \zcref{thm:one-deformation-space}, choose a
  marked quasiconformal conjugacy to another parameter and let $\mu$ be its
  Beltrami coefficient. By \zcref{prp:riley_is_qc_deform}, the parameter for
  $t\mu$ is holomorphic near $[0,1]$ and nonconstant. Use the holomorphic
  scaling of \zcref{prp:qc_def_normalisation} and rescale a small disc about
  $0$ to the unit disc. The local form of a nonconstant holomorphic map gives
  \begin{itemize}
    \item a holomorphic map $\varphi$ from the unit disc onto a neighbourhood of $\rho_0$ such that $\varphi(0)=\rho_0$,
    \item quasiconformal maps $f_t$ conjugating $\Gamma^{a,b}_{\rho_0}$ to $ \Gamma^{a,b}_{\varphi(t)} $ which depend holomorphically on $t$, and
    \item for $\rho$ near $\rho_0$ a choice $t(\rho)\to0$ with $\varphi(t(\rho))=\rho$.
  \end{itemize}
  Restricted to $N$, the groups $K_{\varphi(t)}=f_tK_{\rho_0}f_t^{-1}$ for $\abs{t}<1$ form a holomorphic family of finitely generated torsion-free
  Kleinian groups and continuously varying invariant component in the sense of \zcref{hyp:cntcnvcore}, where the invariant component is the entire (connected)
  domain of discontinuity and where the marking of the groups is one transported along the short path $\varphi([0,t])$, hence agrees with the
  path-transported marking for $\rho$ near $\rho_0$. Now \zcref{thm:mlcontinuity2} states that the bending measure of the convex hull boundary of such a family varies continuously
  in $\ML(\widetilde S)$. The members whose limit set lies in a circle, i.e.\ the groups where $ \rho \in \R $, are included
  with bending angle $\pi$.

  Hence $\tilde\beta_\rho=\tilde\beta_{\varphi(t(\rho))}\to\tilde\beta_{\rho_0}$ as $\rho\to\rho_0$, and
  the transported bending measure is continuous on each such marked neighbourhood. Finally $\tilde\beta_\rho\neq0$ for
  every $\rho$: for real $\rho$ by the convention, and for $\rho\notin\R$ because a connected pleated surface with zero
  bending measure lies in a hyperbolic plane, whose boundary circle would then contain $\Lambda(\Gamma^{a,b}_\rho)$,
  making $\Gamma^{a,b}_\rho$ Fuchsian and $\rho$ real. Projectivising a continuous nowhere-vanishing map gives a
  continuous local map to $\PML(\widetilde S)$. Inverting $\pi^*$ on its
  projective image gives local slopes. On connected overlaps these differ
  by $2n$ by \zcref{prp:twist-kernel}, hence give a continuous map to
  $\R/2\Z$. The indicated lifts exist along paths and on the simply connected
  upper half of the slice including its two real rays.
\end{proof}

The slopes $ s $ and $ -s $ determine the same geodesic of $ \IH^3/\Gamma^{a,b}_\rho $, since $ W_s $ and $ W_{-s} $ are conjugate up to
inversion (\zcref{lem:farey-primitive}). From now on, for $ \lambda \in [0,1] $ we write $ \pl(\rho) = \lambda $ if $ \pl(\rho) $ is the
class of $ \lambda $ or of $ -\lambda $ in $ \R/2\Z $; in other words we also write $ \pl $ for the continuous map
$ \mc{R}^{a,b} \to [0,1] $ which sends $ \rho $ to the distance from $ \pl(\rho) $ to $ 2\Z $. With this convention
$ \ms{P}^{a,b}_{p/q} = \pl^{-1}(p/q) $ for every rational $ p/q \in [0,1] $.

\begin{cor}\label{lem:ray-nonempty}
  For every $r>4$ and every $\lambda\in(0,1)$ there is a point
  $\rho$ with $\abs{\rho}=r$, $\Im\rho>0$ and $\pl(\rho)=\lambda$.  In particular
  $\ms P^{a,b}_{p/q}\neq\emptyset$ for every rational $p/q\in(0,1)$.
\end{cor}
\begin{proof}
  The closed semicircle $S_r=\{\abs{\rho}=r,\ \Im\rho\geq0\}$ lies in $\mc R^{a,b}$ by
  \zcref{lem:large-rho}, and $\pl:S_r\to[0,1]$ is continuous with $\pl(r)=0$
  and $\pl(-r)=1$ by \zcref{thm:pl-continuity}. The intermediate value theorem gives every value in
  $(0,1)$ on the open semicircle.
\end{proof}

\section{The rational ray theorem}\label{sec:rational-inputs}
Throughout this section $3\leq a\leq b\leq\infty$ and $p/q\in(0,1)$ is reduced; $\ms P=\ms P^{a,b}_{p/q}$,
$\Phi=\Phi^{a,b}_{p/q}$, $\ms H=\ms H^{a,b}_{p/q}$ as in \eqref{eq:neg-hyperbolic-locus}, $W=W_{p/q}(X,Y_\rho)$, and
$P_1(\rho),P_2(\rho)$ are the subgroups of \zcref{lem:peripheral-pair}, with the generating pairs $(U_i,V_i)$ lifted as
in condition (3) of \zcref{defn:circle_chain}.

By \zcref{prp:fuchsian-rays} and \zcref{lem:pl_hyperbolic},
\begin{equation}\label{eq:ray-criterion}
  \ms P=\{\rho\in\ms H\setminus\R:\ P_1(\rho)\;\text{and}\;P_2(\rho)\;\text{are F-peripheral in}\;\Gamma^{a,b}_\rho\},
\end{equation}
For every $\rho\in\ms H$ the group $P_i(\rho)$ is conjugate
into $\PSL(2,\R)$ by Lemma \ref{lem:tech_fuchsian}(2) and is discrete by Lemma \ref{lem:sign},
equal to $\langle U_i\rangle*\langle V_i\rangle$, with $W$ a boundary
hyperbolic;  write $C_i(\rho)$ for its invariant circle and
$D_i(\rho)$ for the Klein combination domain $D_{U_i}\inter D_{V_i}$ of
\zcref{lem:sign}, a fundamental domain for $P_i(\rho)$ on either disc
bounded by $C_i(\rho)$.  The only thing that could fail in the definition of F-peripheral along $\ms H$ is
whether one of the two discs bounded by $C_i(\rho)$ misses $\Lambda(\Gamma^{a,b}_\rho)$.

\begin{lem}\label{lem:ray-open}
  Let $3\leq a\leq b\leq\infty$ and let $p/q\in(0,1)$ be reduced. Then $\ms P$ is open in $\ms H$.
\end{lem}
\begin{proof}
  Fix $ \rho_0 \in \ms{P} $. By \zcref{lem:strongly_peripheral}, each $ P_i(\rho_0) $ is strongly F-peripheral.
  By \zcref{lem:limit-set-continuity}, for $ \rho \in \mc{R}^{a,b} $ near $ \rho_0 $ there are quasiconformal maps $ f_\rho $ conjugating
  $ X $ to $ X $ and $ Y_{\rho_0} $ to $ Y_\rho $, hence $ P_i(\rho_0) $ to $ P_i(\rho) $, with $ f_\rho \to \id $ uniformly on $ \hat\C $ as
  $ \rho \to \rho_0 $; we take $ f_{\rho_0} = \id $. For $ \rho \in \ms{H} $ the groups $ P_i(\rho) $ are Fuchsian.
  Hence we can apply \zcref{lem:deform_peripheral} to the family $ f_\rho $ with $ \rho \in \ms{H} $ near $ \rho_0 $: the groups
  $ P_i(\rho) $ are F-peripheral in $ \Gamma^{a,b}_\rho $ for every $ \rho \in \ms{H} $ sufficiently close to $ \rho_0 $. Such $ \rho $ are
  not real, as $ \rho_0 \notin \R $, so they lie in $ \ms{P} $ by \eqref{eq:ray-criterion}.
\end{proof}

The closedness is proved in a strong form: a sequence on the ray cannot leave the slice while $W$ is still hyperbolic.
The first step handles real limits.
\begin{lem}\label{lem:no-real-limits}
  Let $3\leq a\leq b\leq\infty$ and let $p/q\in(0,1)$ be reduced.
  Let $\rho_n\in\ms P$ with $\rho_n\to\rho_\infty\in\C$ and
  $\Phi(\rho_\infty)<-2$.  Then $\rho_\infty\notin\R$.
\end{lem}
\begin{proof}
  Put $\Gamma_n=\Gamma^{a,b}_{\rho_n}$ and $\Gamma_\infty=\Gamma^{a,b}_{\rho_\infty}$.
  By \zcref{lem:jordan-algebraic-closedness}, $\Gamma_\infty$ is Kleinian and
  the marked representation is faithful.

  Suppose $\rho_\infty\in\R$.  Then $\rho_\infty\notin(\mb L^{a,b},\mb R^{a,b})$. Indeed,
  if it was then by \zcref{lem:realriley} one of $Y_{\rho_\infty}X$, $Y_{\rho_\infty}^{-1}X$ has
  trace in $[-2,2]$. If the trace is in $ (-2,2) $ then it's elliptic and thus the group
  either has a new finite order element or is indiscrete. If the trace is $ \pm 2 $ then $\rho_\infty\in\{\mb L,\mb L+4,\mb R-4,\mb R\}$, and at
  $\mb L+4$ and $\mb R-4$ the other product has trace $4\cos A\cos B-2\in(-2,2)$
  (when $a=b=\infty$ these two points coincide at $\rho_\infty=0$, where $Y_0=1$ contradicts faithfulness).

  So either $\rho_\infty\in(-\infty,\mb L)\union(\mb R,\infty)$ and
  $\Gamma_\infty$ is a Fuchsian group of the second kind by
  \zcref{prp:fuchsian-rays}, or $\rho_\infty\in\{\mb L,\mb R\}$ and
  $\Gamma_\infty$ is the $(a,b,\infty)$ triangle group, of the first kind.

  Conjugate the limiting group to preserve $\IH^2$. Since $\Phi(\rho_\infty)<-2$,
  \zcref{lem:sign} gives two twice-marked Nielsen discs with geodesic boundary
  at the limit. The planes of $P_i(\rho_n)$ converge to $\IH^2$, by following
  three distinct loxodromic fixed points of each limiting subgroup. The inward
  half-planes bounded by $\ell_n=\Ax(W(\rho_n))$ converge as well, since they
  contain $U_i(\rho_n)^{-1}\ell_n$ and the two geodesics remain disjoint with
  distinct endpoints at the limit. The limiting interior angle is $0$ or $\pi$.

  If the dihedral angle goes to $\pi$ then $N_1(\rho_\infty)$ and $N_2(\rho_\infty)$ lie on opposite sides of their common boundary geodesic,
  the axis $\ell_\infty$ of $W(\rho_\infty)$. The half-plane bounded by $\ell_\infty$ which does not contain $N_i(\rho_\infty)$ is precisely
  invariant under $\langle W(\rho_\infty)\rangle$ in $P_i(\rho_\infty)$, so by the first combination theorem~\cite[\S VII.C]{maskit} the
  orbifolds $N_1(\rho_\infty)/P_1(\rho_\infty)$ and $N_2(\rho_\infty)/P_2(\rho_\infty)$ embed with disjoint interiors in the quotient of
  $ \IH^2 $ by $\langle P_1(\rho_\infty),P_2(\rho_\infty)\rangle$, which is $\Gamma_\infty$ by \zcref{lem:generate}. Their images lie in $N(\Gamma_\infty)/\Gamma_\infty$ because $N_i(\rho_\infty)=\hconv \Lambda(P_i(\rho_\infty))\subseteq N(\Gamma_\infty)$.
  Comparing areas via an Euler characteristic calculation as in \zcref{lem:pl_ray_is_glued_discs}, $2\cdot2\pi(1-1/a-1/b)\leq2\pi(1-1/a-1/b)$, a contradiction.

  On the other hand, if the dihedral angle goes to $0$ then $\Lambda(\Gamma_\infty)$ lies in one of the two closed arcs of the invariant circle
  of $\Gamma_\infty$ bounded by the fixed points of $W(\rho_\infty)$. Indeed $\hconv\Lambda(\Gamma_n)$ lies in the wedge between the two half-planes
  bounded by the axis of $W(\rho_n)$ which contain $N_1(\rho_n)$ and $N_2(\rho_n)$ (\zcref{lem:pl_ray_is_glued_discs}), these wedges converge
  to a half-plane bounded by the axis $\ell_\infty$ of $W(\rho_\infty)$, and every loxodromic fixed point of $\Gamma_\infty$ is a limit of
  loxodromic fixed points of the groups $\Gamma_n$. This cannot occur if the limiting group $ \Gamma_\infty $
  is a triangle group, since its limit set is the whole circle. If
  the limiting group $ \Gamma_\infty $ is a twice-marked disc group then $\ell_\infty$ is a boundary geodesic of its Nielsen region,
  represented by $ W_{0/1} $ or $ W_{1/1} $ (\zcref{prp:fuchsian-rays}), and since the Farey words represent distinct curve classes
  this also gives us a contradiction.
\end{proof}

\begin{lem}\label{lem:ray-closed}
  Let $3\leq a\leq b\leq\infty$ and let $p/q\in(0,1)$ be reduced.
  Let $\rho_n\in\ms P$ with $\rho_n\to\rho_\infty\in\C$ and
  $\Phi(\rho_\infty)<-2$.  Then $\rho_\infty\in\ms P$;  in particular
  $\rho_\infty\in\mc R^{a,b}$. Consequently $\ms P$ is closed in $\ms H$, and
  if $\rho_n\in\ms P$ converge to a point outside $\mc R^{a,b}$ then
  $\Phi(\rho_n)\to-2$.
\end{lem}
\begin{proof}
  By \zcref{lem:jordan-algebraic-closedness}, $\Gamma_\infty=\Gamma^{a,b}_{\rho_\infty}$
  is discrete with faithful marking, and $\rho_\infty\notin\R$ by \zcref{lem:no-real-limits}.
  The groups $P_i(\rho_\infty)$ are Fuchsian since they are discrete faithful limits of Fuchsian groups.
  Their preserved discs $\Delta_i(\rho_n)$ limit onto discs $\Delta_i(\rho_\infty)$ of positive radius. No
  loxodromic fixed point of $\Gamma_\infty$ can lie in the interior of $\Delta_i(\rho_\infty)$: the loxodromic
  fixed points move algebraically (hence continuously) with the parameter $\rho$, so such a point would be a limit of
  loxodromic fixed points of the groups $\Gamma^{a,b}_{\rho_n}$ lying in the discs $\Delta_i(\rho_n)$, which contain no limit points.
  Since loxodromic fixed points are dense in the limit set, the groups $P_i(\rho_\infty)$ are F-peripheral. Further the groups $P_i(\rho_\infty)$ are non-conjugate by \zcref{lem:peripheral_pair_nonconjugacy}.
  Hence the conditions of \zcref{hyp:standing} are satisfied and \zcref{lem:pl_ray_is_glued_discs} concludes
  that $\rho_\infty\in\ms P$.
\end{proof}

Recall that $ \ms P^{\pm} = \ms{P} \inter \IH^{\pm} $.

\begin{lem}\label{lem:meets_infty}
  Let $3\leq a\leq b\leq\infty$ and let $p/q\in(0,1)$ be reduced. Let $K$ be a component of $\ms P^+ $.
  Then $ \Phi(K)=(-\infty,-2) $.
\end{lem}
\begin{proof}
  From a point of $K$ follow a maximal decreasing path in $\mc{G}=\Phi^{-1}(\R)$ via \zcref{lem:real-locus-graph}(3).  Along it $\Phi<-2$;  it cannot leave
  $\mc R^{a,b}$, for at the exit point $\rho^*\in\partial\mc R^{a,b}$ we would
  have $\Phi(\rho^*)\leq\Phi<-2$, contradicting
  \zcref{lem:ray-closed}, and it cannot meet $\R$ by \zcref{lem:no-real-limits}.  So the path stays in
  $K$, and $K$ contains a negative end $E_k$ with $0<k<q$.  Likewise
  $\sup\Phi(K)=-2$:  along a maximal increasing path from a point of $K$,
  $\Phi\to+\infty$ by \zcref{lem:real-locus-graph}(3)) while $\Phi\neq-2$ on
  $\mc R^{a,b}$, so the path must leave $\mc R^{a,b}$, and by
  \zcref{lem:ray-closed} it can only do so at a point where $\Phi=-2$;  until
  then it stays in $K$, as before.  Since $\Phi(K)$ is open (by
  \zcref{lem:real-locus-graph}(1)) and connected, $\Phi(K)=(-\infty,-2)$.
\end{proof}

We will prove our main result \zcref{thm:pleating_ray_structure} by an induction on the Farey tree. The following
lemma is an important part of the induction step.
\begin{lem}\label{lem:rational_barrier}
  Let $3\leq a\leq b\leq\infty$ and let $p/q\in(0,1)$ be reduced.
  Suppose that each $\ms P^+_{r/s} $ with $r/s\in(0,1)$ reduced and $s<q$ is a properly embedded arc in $ \mc R^{a,b}\inter\IH^+ $, and is a connected component of
  $\ms H^{a,b}_{r/s}\inter\IH^+$ which contains the end of $(\Phi^{a,b}_{r/s})^{-1}(\R)$ of asymptotic direction $\pi r/s$.
  Then each such $\ms P^+_{r/s} $ separates $ \mc R^{a,b}\inter\IH^+ $ into two components. Further if $ r/s < r'/s' $ are consecutive elements
  of the Farey sequence of order $q-1$ then
  \begin{equation}\label{eq:ivt-region}
    \text{for every}\;\lambda\in(r/s,r'/s')\;\text{there is}\;
    z\in\Omega(r/s,r'/s')\;\text{with}\;\pl(z)=\lambda.
  \end{equation}
  where $\Omega(r/s,r'/s')$ is the component of
  \begin{displaymath}
    (\mc R^{a,b}\inter\IH^+) \setminus (\ms{P}_{r/s} \cup \ms{P}_{r'/s'})
  \end{displaymath}
  whose closure meets both $\ms{P}_{r/s}$ and $\ms{P}_{r'/s'}$.
\end{lem}
\begin{proof}
  By \zcref{thm:one-deformation-space} $\mc R^{a,b}\union\{\infty\}$ is simply connected, and its intersection
  with $\hat\R$ is the single arc $(-\infty,\mb L)\union\{\infty\}\union(\mb R,\infty)$
  by \zcref{prp:fuchsian-rays}. Hence $\mc R^{a,b}\inter\IH^+$ is an open disc. By \zcref{lem:meets_infty} $\ms P^+_{r/s}$ is a properly embedded arc whose two endpoints
  are at $ \infty $ and on $ \partial \mc{R}^{a,b} $, so it is separating.

  Let $r/s<r'/s'$ be as in the statement. Each non-real barrier meets
  every sufficiently large semicircle $S_t$ exactly once. Indeed, with
  $u=(-\Phi_{r/s})^{1/s}$, the Laurent expansion of \zcref{lem:asymptotics}
  gives $\rho(u)=u e^{i\pi r/s}+O(1)$ and
  $\rho'(u)=e^{i\pi r/s}+O(u^{-2})$, so $d\abs{\rho}/du\to1$.
  For a real barrier take the corresponding endpoint of $S_t$. The intervening
  open arc lies in $\Omega(r/s,r'/s')$ and its endpoint angles tend to
  $\pi r/s$ and $\pi r'/s'$. Hence every limiting direction in this region
  lies in that closed angular interval. Along the arc, by continuity
  (\zcref{thm:pl-continuity}) $\pl$ runs from $r/s$ to $r'/s'$
  so \eqref{eq:ivt-region} holds by the intermediate value theorem.
\end{proof}

We may now prove the main theorem of this chapter. For the real slopes $0/1$ and $1/1$ there is one ray and one real endpoint
each, \zcref{cor:fuchsian_pleats}.
\begin{thm}[Elliptic rational pleating rays]\label{thm:pleating_ray_structure}
  Let $3\leq a\leq b\leq\infty$ and let $p/q\in(0,1)$ be reduced.
  \begin{enumerate}
    \item $\ms P\inter\R=\emptyset$, and $\ms P^-=j(\ms P^+)$, where $j$ is complex conjugation.
    \item $\ms P^+$ is the unique connected component of $\ms H\inter\IH^+$ which contains the
          end of the trace-real locus $\Phi^{-1}(\R)$ of asymptotic direction $\pi p/q$ (\zcref{lem:asymptotics}).
    \item $\ms P^+$ contains no critical point of $\Phi$, and $\Phi:\ms P^+\to(-\infty,-2)$ is
          a real-analytic diffeomorphism.  Thus $\ms P^+$ is a properly embedded real-analytic arc
          in $\mc R^{a,b}\inter\IH^+$, with asymptotic slope $\pi p/q$ and along which
          $\rho\sim(-\Phi(\rho))^{1/q}e^{i\pi p/q}$ as $\Phi(\rho)\to-\infty$.
    \item $\overline{\ms P^+}\setminus\ms P^+$ is a single point $x\in\partial\mc R^{a,b}\inter\IH^+$,
          at which $\Phi(x)=-2$;  the set
          \begin{displaymath}
            \partial\mc R^{a,b}\inter\overline{\ms P^{a,b}_{p/q}}
            =\{x,\ j(x)\}
          \end{displaymath}
          consists of two distinct complex conjugate points.
    \item If $\rho_n\in\ms P$ and $\rho_n\to\rho_\infty\notin\mc R^{a,b}$ then $\Phi(\rho_n)\to-2$ and $\rho_\infty$ is one of
          the two points of (4).
  \end{enumerate}
\end{thm}
The point $x$ of \zcref{thm:pleating_ray_structure}(4) is the \df{cusp point} $x^{a,b}(p/q)$,\index{xabpq@$x^{a,b}(p/q)$|see {cusp point}}
and the set of the two points $x^{a,b}(p/q)$ and $j(x^{a,b}(p/q))$ is the \df{cusp set}.
\begin{proof}
  To prove (1), by \zcref{lem:ray-open} and \zcref{lem:ray-closed} $\ms P$ is
  open and closed in $\ms H$, and $\ms P\inter\R=\emptyset$;  so $\ms P^\pm$
  is a union of connected components of $\ms H\inter\IH^\pm$. Finally
  $\ms P^-=j(\ms P^+)$ by \zcref{lem:compconj}.

  To prove (2)--(4) we argue by induction. The inductive hypothesis is that the statements hold for every reduced
  $r/s\in(0,1)$ with $s<q$, and the base case is $q=2$. We use the notation $ \Omega(r/s,r'/s') $ from
  \zcref{lem:rational_barrier}, which provides most of the inductive step.

  Let $r_1/s_1<p/q<r_2/s_2$ be the Farey parents of $p/q$, $s_1+s_2=q$. By \eqref{eq:ivt-region} there is
  $z\in\Omega(r_1/s_1,r_2/s_2)$ with $\pl(z)=p/q$. Its component $K$ of $\ms P^+$ is connected and disjoint from the two
  rays $ \ms{P}_{r_i/s_i} $, so lies in $\Omega(r_1/s_1,r_2/s_2)$; it contains a negative end $E_k$, whose direction
  $k\pi/q$ then lies in $[\pi r_1/s_1,\pi r_2/s_2]$. The open Farey interval contains no fraction of denominator less
  than $q$ and only the mediant $p/q$ of denominator $q$, and an endpoint $r_i/s_i$ equals some $k/q$ with $0<k<q$ only
  if $s_i\mid q=s_1+s_2$, that is $s_i\mid s_{3-i}$, which for Farey neighbours forces $s_i=1$ and $k\in\{0,q\}$; so
  $k=p$.

  Let $E_k$ be a negative end with $0<k<q$, $k\neq p$, and suppose $E_k\subseteq\ms P$ far out (by open-closedness of
  $\ms P$ in $\ms H$ this is the only alternative to $E_k\inter\ms P=\emptyset$ far out). Write $k/q=k'/q'$ in lowest
  terms, so $q'\leq q$ and $k'/q'\neq p/q$. Far out $E_k$ is a connected arc in $\mc R^{a,b}\inter\IH^+$ disjoint from
  every barrier, distinct rays being disjoint, and asymptotic to the direction $\pi k'/q'$; so it lies far out in one
  region $\Omega(r/s,r'/s')$, with $k'/q'\in[r/s,r'/s']$: the Farey interval of order $q-1$ of which $k/q$ is the mediant
  when $q'=q$, and one of the two intervals with endpoint $k'/q'$ when $q'<q$. In either case $p/q\notin[r/s,r'/s']$: the
  endpoints have denominators less than $q$ or equal $k'/q'$, and a fraction of denominator at most $q$ in the open
  interval can only be its mediant, of denominator $s+s'\geq q$. When $q'=q$ the mediant is $k/q$; when $q'<q$ it is
  $(r+k')/(s+q')$ with $s+q'\neq q$, for $s+q'=q=dq'$ would give $s=(d-1)q'$ and $1=\abs{rq'-sk'}=q'\abs{r-(d-1)k'}$, so $q'=1$
  and $k/q\in\Z$. Choose $\lambda\in(r/s,r'/s')$. By \eqref{eq:ivt-region} there is $z'\in\Omega(r/s,r'/s')$ with
  $\pl(z')=\lambda$; join a point $z\in E_k$, where $\pl(z)=p/q$, to $z'$ by an arc in the connected open set
  $\Omega(r/s,r'/s')$. As $p/q\notin[r/s,r'/s']$ and $\lambda\in(r/s,r'/s')$, one of $r/s$, $r'/s'$ lies strictly between
  $p/q$ and $\lambda$, so the arc contains a point of $\ms P_{r/s}\union\ms P_{r'/s'}$---impossible inside
  $\Omega(r/s,r'/s')$.

  Now we may prove (2)--(4):
  \begin{enumerate}
    \item[(2)]
          Every component of $\ms P^+$ contains a negative end,
          and the only negative end in $\ms P^+$ is $E_p$;  so $\ms P^+$ is connected,
          equal to the component $K$ of $\ms H\inter\IH^+$ containing $E_p$, and $E_p$
          is its only end at infinity.

    \item[(3)]
          If $K$ contained a critical
          point $\rho_0$ of $\Phi$, of order $n\geq2$, then by (1) and (2) of
          \zcref{lem:real-locus-graph} the two maximal decreasing paths from
          $\rho_0$ along two of its decreasing arcs would stay in $K$ (as shown
          above), be disjoint beyond $\rho_0$, and, by
          \zcref{lem:real-locus-graph}(2), run far out along two distinct negative
          ends---but $K$ has only one.  So $K$ contains no critical point:  it is a
          connected real-analytic $1$-manifold on which $\Phi$ is a local
          diffeomorphism, hence strictly monotone, and $K\cong\R$ with
          $\Phi:K\to\Phi(K)=(-\infty,-2)$ a diffeomorphism.  The asymptotic form
          $\rho\sim(-\Phi)^{1/q}e^{i\pi p/q}$ is that of the end $E_p$
          (\zcref{lem:asymptotics}).

    \item[(4)]
          $K$ is closed in $\mc R^{a,b}\inter\IH^+$
          (\zcref{lem:ray-closed}, together with $\Phi\neq-2$ on $\mc R^{a,b}$:  a
          slice group has no accidental parabolics, \zcref{lem:standard-core}(1)).  As $\Phi\to-2$
          along $K$ the points remain bounded and leave every compact subset of
          $\mc R^{a,b}$, so they accumulate on $\partial\mc R^{a,b}\inter\overline{\IH^+}$
          at points where $\Phi=-2$.  The accumulation set of the end of a
          properly embedded arc is connected, and $\{\Phi=-2\}$ is finite;  so $K$
          lands at a single point $x^{a,b}(p/q)$.  It is not real: a real
          accumulation point $\rho^*$ of slice points is discrete and faithful by J\o rgensen's theorem, \zcref{jorg}, hence lies in $(-\infty,\mb L]\union[\mb R,\infty)$ by
          the computation in the proof of \zcref{lem:no-real-limits}, where $W_{p/q}$ is
          hyperbolic (\zcref{prp:fuchsian-rays} for the open rays;  in the triangle
          groups at $\mb L$, $\mb R$ every element of infinite order not conjugate
          into a cusp subgroup is hyperbolic, and by \zcref{lem:farey-primitive}
          $W_{p/q}$ is conjugate into none of $\langle YX\rangle$,
          $\langle Y^{-1}X\rangle$, $\langle X\rangle$, $\langle Y\rangle$).  With (1), the cusp set is
          $\{x^{a,b}(p/q),j(x^{a,b}(p/q))\}$, two distinct points.
  \end{enumerate}

  This concludes the induction, and it remains to prove (5). To see this, if $\rho_n\in\ms P$ converge to
  $\rho_\infty\notin\mc R^{a,b}$ then $\Phi(\rho_n)\to-2$ by \zcref{lem:ray-closed}, and $\rho_\infty$ is in the closure
  of $\ms P$, hence one of the two cusp points.
\end{proof}

\begin{rem}
In the parabolic case, \zcref{thm:pleating_ray_structure} is Theorem 2.4 of~\cite{komoriseries98} (correcting Theorems
3.7 and 4.1 of~\cite{keen94}), where the asymptotic directions are written $-e^{\pm\pi ip/q}$; the missing openness
step noted there is supplied in~\cite{keenseries04}, whose Lemma 38 is our part (5).
\end{rem}

We now proceed to study the cusp groups. For this we will need an area estimate which follows from the Bers area
inequality.
\begin{lem}\label{lem:area_estimate_cusp}
  Let $x=x^{a,b}(p/q)$. Then $\Gamma^{a,b}_x$ is discrete with faithful marking, and $W_{p/q}(X,Y_x)$ is parabolic.
  Further, $ \Omega(\Gamma^{a,b}_x)/\Gamma^{a,b}_x $ is a union of two thrice-marked spheres with total area
  \begin{displaymath}
    4\pi(1-1/a-1/b).
  \end{displaymath}
  Finally, $ \partial \hconv \Lambda(\Gamma^{a,b}_x)$ is the
  union of the planes $gH_i$, and $\mc{C}(\Gamma^{a,b}_x)$ is bounded by the two totally
  geodesic finite-area orbifolds $\hconv \partial \Delta_1/P_1(x)$ and $\hconv \partial \Delta_2/P_2(x)$
  ($ P_i $ are as defined in \zcref{lem:peripheral-pair}).
\end{lem}
\begin{proof}
  Let $\rho_n\in\ms P^+$ with $\rho_n\to x$, and write $\Gamma_x=\Gamma^{a,b}_x$.  Discreteness and
  faithfulness are \zcref{lem:jordan-algebraic-closedness}, and $\tr W=\Phi(x)=-2$ with $W\neq1$.
  Put $(s_{2i-1},s_{2i})=(\operatorname{ord} U_i,\operatorname{ord} V_i)$
  for $i=1,2$. The pair $(U_i,V_i)(x)$ has real character with
  $\tr(U_iV_i)=-2$. By faithfulness and \zcref{lem:tech_fuchsian}(2),
  $P_i(x)$ is Fuchsian. Its primitive generators and their parabolic product
  give the $(s_{2i-1},s_{2i},\infty)$ triangle group~\cite{knapp69},
  of the first kind, with invariant circle
  $C_i=\Lambda(P_i(x))=\lim C_i(\rho_n)$.  As in the proof of
  \zcref{lem:ray-closed}, one of the two discs bounded by $C_i$, the limit
  $\Delta_i$ of the peripheral discs $\Delta_i(\rho_n)$, contains no limit
  point of $\Gamma_x$;  since $\partial\Delta_i=\Lambda(P_i(x))\subseteq
    \Lambda(\Gamma_x)$, $\Delta_i$ is a component of $\Omega(\Gamma_x)$, and the
  plane $H_i$ over $C_i$ is a supporting plane of $C_x=\hconv\Lambda(\Gamma_x)$
  with $C_x\inter H_i=H_i$.

  We claim that for $g\in\Gamma_x$, $g\Delta_1\neq\Delta_2$, and $g\Delta_1=\Delta_1$ only if $g\in P_1(x)$; likewise for
  $\Delta_2$. Let $S$ be the stabiliser of $\Delta_i$ in $\Gamma_x$. It is a Fuchsian group containing the triangle group $P_i(x)$,
  so $P_i(x)$ has finite index in $S$ and the two groups have the same parabolic fixed points. Let $\xi$ be the fixed point of $W$ and
  let $s\in S$. Then $s\xi$ is a parabolic fixed point of $P_i(x)$, hence a $P_i(x)$-translate of $\xi$ or of the fixed point of a
  parabolic generator $U_i$ or $V_i$. The latter is impossible: a conjugate of $W$ would have the same fixed point as a conjugate of
  $X$ or $Y_x$ of infinite order and so commute with it, but the centraliser in $C_a*C_b$ of a nontrivial element of a factor is that
  factor, and $W_{p/q}$ is not conjugate into a factor (\zcref{lem:conjugacy_result}). So $ps\xi=\xi$ for some $p\in P_i(x)$. Then
  $psW(ps)^{-1}$ is a parabolic element fixing $\xi$, so it commutes with $W$, and $ps\in\langle W\rangle$ by
  \zcref{lem:farey-primitive}. Hence $S=P_i(x)$. Finally if $g\Delta_1=\Delta_2$ then $gP_1(x)g^{-1}=P_2(x)$, contradicting
  \zcref{lem:peripheral_pair_nonconjugacy}.

  Hence $\Gamma_x\cdot(\Delta_1\union\Delta_2)$ is a union of components of $\Omega(\Gamma_x)$ whose quotient is
  $\Delta_1/P_1(x)\sqcup\Delta_2/P_2(x)$, of area
  \begin{displaymath}
    2\pi(1-1/s_1-1/s_2)+2\pi(1-1/s_3-1/s_4)=4\pi(1-1/a-1/b)
  \end{displaymath}
  and Bers' area
  inequality on the torsion-free cover, exactly as in the proof of
  \zcref{lem:pl_ray_is_glued_discs}(2), shows that this is all of
  $\Omega(\Gamma_x)$.  Consequently $C_x$ is the intersection of the closed
  half-spaces bounded by the $\Gamma_x$-translates of $H_1$ and $H_2$ on the
  side of $\Lambda(\Gamma_x)$:  a point outside $C_x$ lies in an open
  half-space missing $C_x$, whose disc at infinity lies in a component of
  $\Omega(\Gamma_x)$, that is in some $g\Delta_i$.  So $\partial C_x$ is the
  union of the planes $gH_i$, and $C_x/\Gamma_x$ is bounded by the two totally
  geodesic finite-area orbifolds $H_1/P_1(x)$, $H_2/P_2(x)$.
\end{proof}

\begin{thm}\label{cor:cusp-groups}
  Let $x=x^{a,b}(p/q)$. The group $\Gamma^{a,b}_x$ is geometrically finite, and the primitive parabolic
  elements of $\Gamma^{a,b}_x$ are, up to conjugacy, $W_{p/q}(X,Y_x)^{\pm1}$, together with $ X^{\pm 1} $ if $ a=\infty $ and $ Y_x^{\pm 1} $ if $ b=\infty $.
\end{thm}
\begin{proof}
  From \zcref{lem:area_estimate_cusp} we know that the geometrically finite ends of $ \mc{M}(\Gamma^{a,b}_x) $ consist
  of two thrice-marked spheres. We now show that these are \emph{all} the ends,
  thus proving geometric finiteness.

  Let $ K \leq \Gamma_x $ be the image of the normal
  subgroup $N$ of \zcref{lem:jordan-cover}, free of rank $g=1+d(1-1/a-1/b)$ and
  of index $d$, and let $M=\IH^3/K$. By \zcref{lem:no-parabolic-slice}, $M$ is homeomorphic to the interior
  of a handlebody $ \overline M $ of genus $g$. Each rank $1$ cusp corresponds to a simple closed curve on $ \partial\overline M $;
  delete a small annular neighbourhood of each of these curves to obtain an open surface $ \partial\overline M^* $. Deleting
  an annulus does not change Euler characteristic so $ \chi(\partial\overline M) = \chi(\partial\overline M^*) $ and hence by Gauss-Bonnet the
  area of a complete hyperbolic structure on $\partial\overline M^*$ (with all boundaries becoming hyperbolic cusps) is
  \begin{displaymath}
    -2\pi \chi(\partial\overline M^*) = 2\pi (2g-2).
  \end{displaymath}
  By \zcref{lem:area_estimate_cusp}, $\Omega(\Gamma_x)/K$ (which is a $d$-fold
  cover of $\Omega(\Gamma_x)/\Gamma_x$) also has area
  \begin{displaymath}
    d\cdot4\pi(1-1/a-1/b)=2\pi(2g-2).
  \end{displaymath}
  Each component of $\partial\overline M^*$ faces an end of $M$ which is either geometrically finite, its conformal boundary being a
  component of $\Omega(\Gamma_x)/K$ homeomorphic to it, or degenerate, and a component facing a degenerate end has negative Euler
  characteristic (see the proof of \zcref{lem:standard-core}(1)). By the two computations of area the geometrically finite ends
  already have total Euler characteristic $\chi(\partial\overline M^*)$, so there is no degenerate end. Hence $K$ is geometrically
  finite, and so is $\Gamma_x$, which contains it with finite index.

  By faithfulness, there are no rank two parabolics in $ \Gamma_x $. Thus every parabolic would be visible as a rank $1$ cusp neighbouring $ \Omega(\Gamma_x)/\Gamma_x $.
  The only such cusps are the ones mentioned: the Farey word and (possibly) the generators $ X $ or $ Y_x $.
\end{proof}

\begin{figure}
  \centering
  \begin{subfigure}{\textwidth}
    \includegraphics[width=\textwidth]{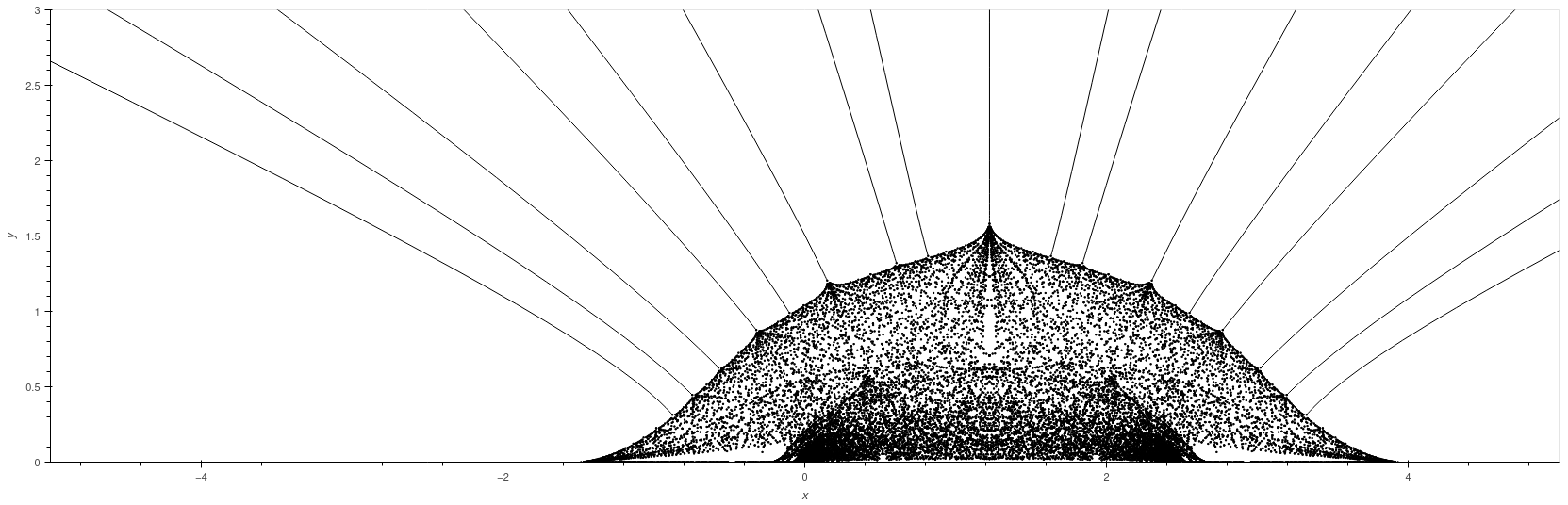}
    \caption{$\mc{R}^{3,4}$}
  \end{subfigure}\\
  \begin{subfigure}{\textwidth}
    \includegraphics[width=\textwidth]{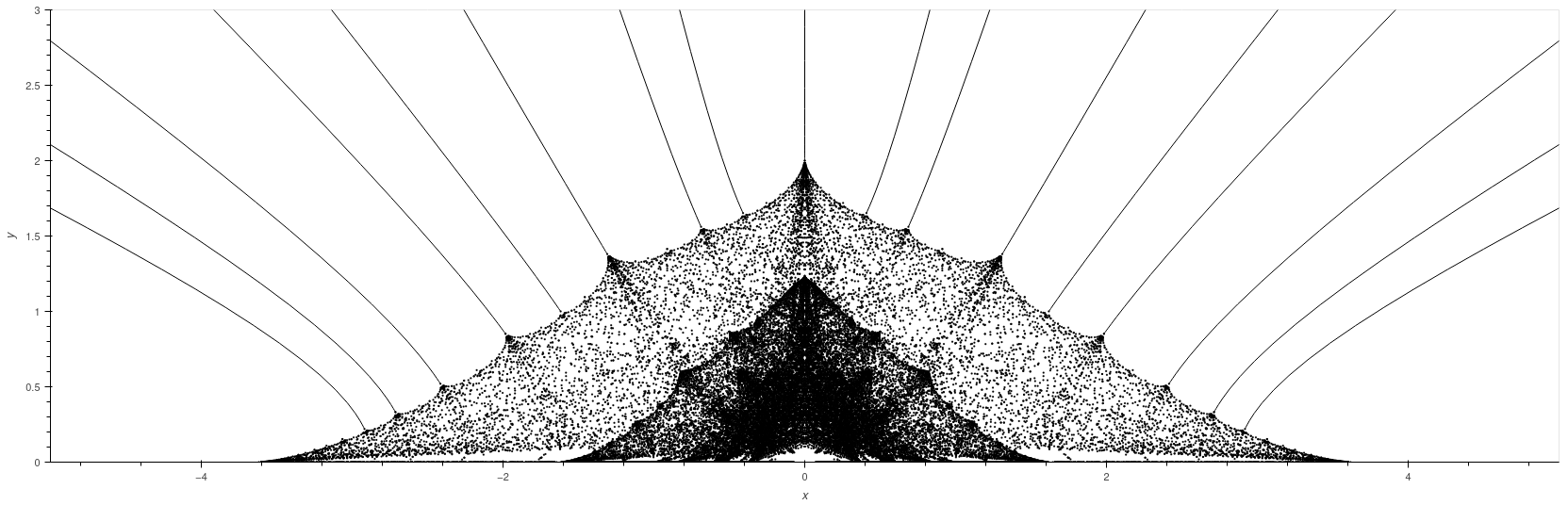}
    \caption{$\mc{R}^{5,\infty}$}
  \end{subfigure}\\
  \begin{subfigure}{\textwidth}
    \includegraphics[width=\textwidth]{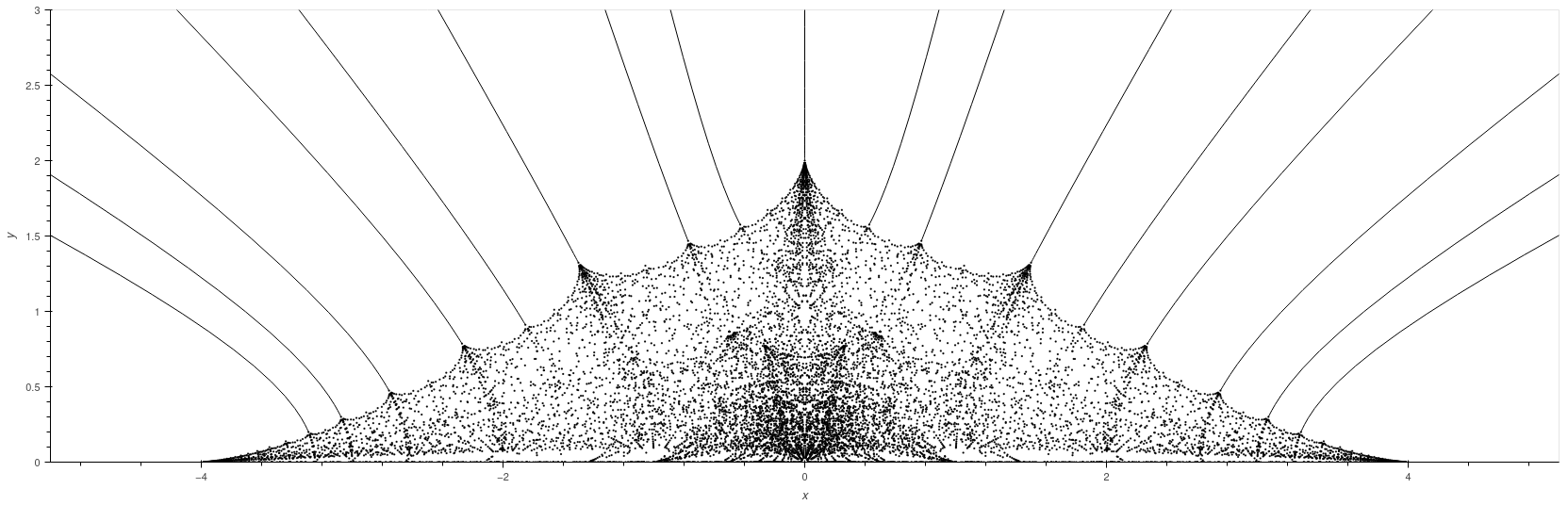}
    \caption{$\mc{R}^{\infty,\infty}$}
  \end{subfigure}
  \caption{Rational pleating rays of denominator at most $7$, computed numerically with Newton's method.\label{fig:pleating_rays}}
\end{figure}

Fix $ p/q \in \Q $. By \zcref{thm:pleating_ray_structure}, the pleating ray is determined by being the inverse sheet of
$ \Phi_{p/q} $ with asymptotic behavior $\rho_{p/q}(T)\sim(-T)^{1/q}e^{i\pi p/q}$ as $T\to-\infty$. Following this
branch through $ T \in (-\infty,-2) $ gives the ray itself, which lands (when $T=-2$) at $x^{a,b}(p/q)$.
\zcref{fig:pleating_rays} and \zcref{tab:cusps} show rays and cusp parameters computed by following this ray
numerically (via Newton's method) from a large negative $T$ to $T=-2$.

\begin{table}
  \centering
  \caption{Cusp parameters $x^{a,b}(p/q)$, computed numerically with Newton's method.\label{tab:cusps}}
  \begin{tabular}{lllll}\toprule
    $a$      & $b$      & $0/1$                 & $1/2$                 & $1/3$                 \\\midrule
    $3$      & $3$      & $4.0$                 & $1.5 + 1.32288i$      & $2.5652 + 1.04343i$   \\
    $3$      & $4$      & $3.93185$             & $1.22474 + 1.58114i$  & $2.30058 + 1.2045i$   \\
    $3$      & $\infty$ & $3.0$                 & $2.0i$                & $1.0 + 1.41421i$      \\
    $4$      & $4$      & $4.0$                 & $1.0 + 1.73205i$      & $2.1573 + 1.30515i$   \\
    $4$      & $\infty$ & $3.41421$             & $2.0i$                & $1.20711 + 1.39897i$  \\
    $\infty$ & $\infty$ & $4.0$                 & $2.0i$                & $1.5 + 1.32288i$      \\\midrule
    $a$      & $b$      & $1/4$                 & $1/5$                 & $2/5$                 \\\midrule
    $3$      & $3$      & $3.00811 + 0.7867i$   & $3.23511 + 0.595525i$ & $2.13718 + 1.12604i$  \\
    $3$      & $4$      & $2.77081 + 0.877175i$ & $3.02106 + 0.627149i$ & $1.84178 + 1.3204i$   \\
    $3$      & $\infty$ & $1.56432 + 0.939565i$ & $1.88465 + 0.589743i$ & $0.5 + 1.65831i$      \\
    $4$      & $4$      & $2.66497 + 0.906508i$ & $2.96541 + 0.612807i$ & $1.66411 + 1.42938i$  \\
    $4$      & $\infty$ & $1.83882 + 0.883616i$ & $2.23648 + 0.543454i$ & $0.630379 + 1.60081i$ \\
    $\infty$ & $\infty$ & $2.27202 + 0.786151i$ & $2.75577 + 0.474477i$ & $0.773301 + 1.46771i$ \\\bottomrule
  \end{tabular}
\end{table}

\begin{figure}
  \centering
  \begin{subfigure}{\textwidth}
    \includegraphics[width=\textwidth]{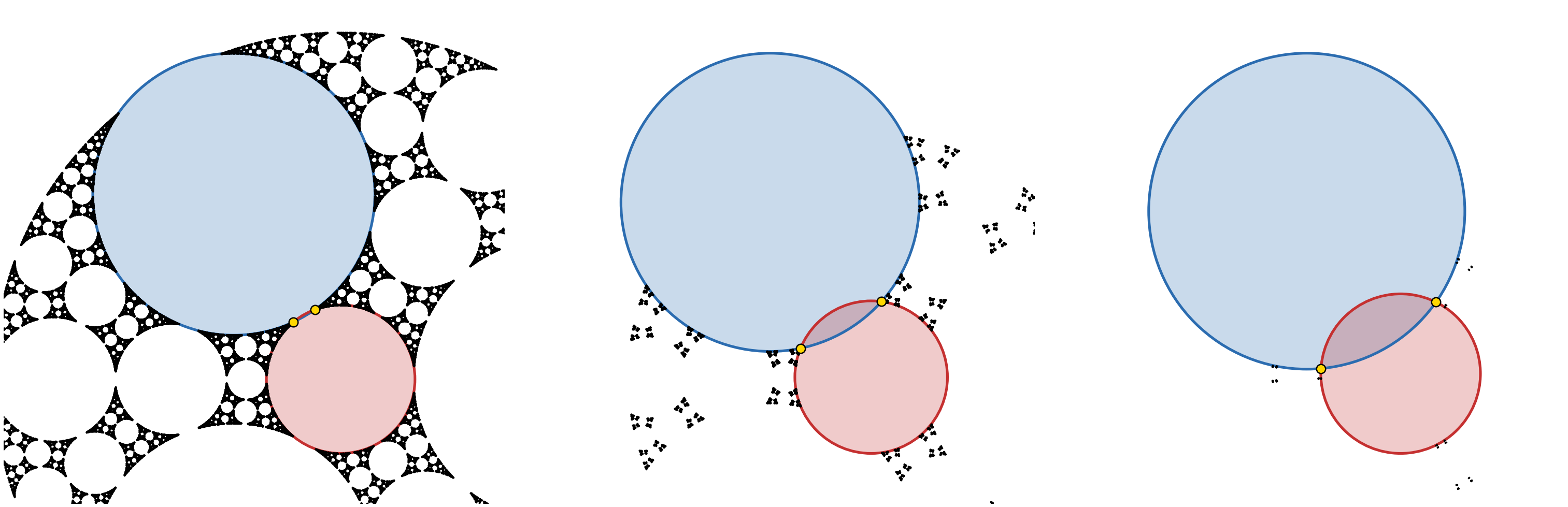}
    \caption{The limit set of $\Gamma^{3,3}_\rho$ (black) and peripheral discs of $P_1$ (blue) and $P_2$ (red), in the
      coordinate $1/z$, at the points $\rho$ of the ray with $\Phi^{3,3}_{1/2}(\rho)=-2.04$, $-3$ and $-14$ (from left to
      right), where $\beta(\rho)\approx2.88$, $2.16$ and $1.73$.}
  \end{subfigure}\\
  \begin{subfigure}{\textwidth}
    \centering
    \includegraphics[width=.72\textwidth]{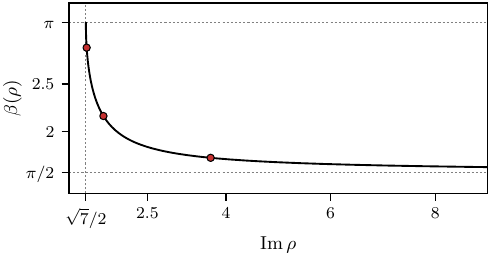}
    \caption{The bending angle $\beta(\rho)$, computed from \eqref{eq:bending-formula-general}; the three points of (a)
      are marked.}
  \end{subfigure}
  \caption{The pleating ray $\ms P^+_{1/2}$ of $\mc R^{3,3}$, which is the half-line from
    $x^{3,3}(1/2)=\frac32+\frac{\sqrt7}{2}i$ in the direction of $i$; compare
    \zcref{cor:bending-limits}.\label{fig:ray_limit_sets}}
\end{figure}

The bending formula of \zcref{prp:bending-formula} now gives the behaviour of the bending angle along a ray.
An example is shown in \zcref{fig:ray_limit_sets}.

\begin{cor}[Limiting bending angles]\label{cor:bending-limits}
  Let $\beta(\rho)\in(0,\pi)$
  be the bending angle of $\partial\ms C(\Gamma^{a,b}_\rho)$ along $\gamma(p/q)$
  for $\rho\in\ms P^+_{p/q}$, in the convention of \zcref{sec:bending-formula}.
  Then
  \begin{enumerate}
    \item $\beta(\rho)\to\pi$ as $\rho\to x^{a,b}(p/q)$, and
    \item $\beta(\rho)\to\pi/q$ as $\abs{\rho}\to\infty$ along the ray.
  \end{enumerate}
\end{cor}
\begin{proof}
  Write $w=\tr W=\Phi_{p/q}(\rho)$, $r_i$, $s_i$, $\kappa_i$ as in
  \zcref{prp:bending-formula}, and let $\tau=\sigma+i\alpha$, $\alpha=\pi-\beta$, be
  as in \zcref{sec:bending-formula}.

  \proofpart{(1)} As $\rho\to x^{a,b}(p/q)$ along the ray, $w\to-2$ while
  $\kappa_i\to(r_i+s_i)^2\neq0$ and $\tr U$ stays bounded, so the right side of
  \eqref{eq:bending-formula-general} tends to $2(r_1+s_1)(r_2+s_2)$, the limit
  of $2\sqrt{\kappa_1\kappa_2}$:  $\cosh\tau\to1$.  Now $\cosh\tau=
    \cosh\sigma\cos\alpha+i\sinh\sigma\sin\alpha$ with $\alpha\in(0,\pi)$.  If $\sigma$ did
  not tend to $0$, then along a subsequence $\abs{\sinh\sigma}$ would be bounded
  below, the imaginary part would force $\sin\alpha\to0$ and $\abs{\cos\alpha}\to1$,
  and the real part $\cosh\sigma\cos\alpha$ would then have modulus bounded below
  by a number greater than $1$, a contradiction.  So $\sigma\to0$, $\cosh\sigma\to1$
  and $\cos\alpha\to1$, that is $\alpha\to0$:  the two flat pieces become the
  tangent discs of \zcref{cor:cusp-groups}.

  \proofpart{(2)} As $\abs{\rho}\to\infty$ along the ray, $w\to-\infty$,
  $\sqrt{\kappa_1\kappa_2}/(w^2-4)\to1$, and the last two terms of
  \eqref{eq:bending-formula-general} are $O(\abs{w})$, so
  $\cosh\tau=\cosh\lambda(U)(1+o(1))+o(1)$, where $\tr U=2\cosh\lambda(U)$ with
  $\Re\lambda(U)\geq0$.  By \zcref{lem:neighbour-word},
  $\tr U=\Phi_{r/t}(\rho)$ with $rq-pt=1$, so $\abs{\tr U}\to\infty$ by
  \zcref{lem:leading-coefficient};  hence $\Re\lambda(U)\to\infty$, both sides
  tend to infinity, $\abs{\sigma}\to\infty$, and $\cosh\tau/\cosh\lambda(U)\to1$ gives
  $\tau=\epsilon\lambda(U)+o(1)$ modulo $2\pi i$ with $\epsilon=\pm1$;  as
  $\abs{\sigma}\to\infty$ the sign of $\sigma$ is eventually constant, and
  $\epsilon=\operatorname{sgn}\sigma$.  Thus $\alpha\equiv\epsilon \Im\lambda(U)+o(1)$
  modulo $2\pi$, and since $2\cosh\lambda(U)=e^{\lambda(U)}(1+e^{-2\lambda(U)})$
  with $\Re\lambda(U)\to\infty$, $\Im\lambda(U)\equiv\arg\tr U+o(1)$ modulo
  $2\pi$.  Now write $\rho=Re^{i\varphi}$.  By \zcref{lem:leading-coefficient},
  $\tr W=(-1)^{p+1}R^qe^{iq\varphi}(1+o(1))$ and
  $\tr U=(-1)^{r+1}R^te^{it\varphi}(1+o(1))$, and by
  \zcref{thm:pleating_ray_structure}(3) $\varphi\to\pi p/q$.  The first
  expression is real and negative, consistent with $q\varphi\to\pi p$;  the
  second gives, using $tp=rq-1$,
  \begin{displaymath}
    \arg\tr U\longrightarrow\pi(r+1)+t\pi p/q=\pi(2r+1)-\pi/q\equiv\pi-\pi/q
    \pmod{2\pi}.
  \end{displaymath}
  So $\alpha\equiv\pm(\pi-\pi/q)+o(1)$ modulo $2\pi$; the class of $-(\pi-\pi/q)$ has no representative in $(0,\pi)$, and
  $\alpha\in(0,\pi)$, so $\alpha\to\pi-\pi/q$, that is $\beta\to\pi/q$, the exterior angle of a regular $2q$-gon.
\end{proof}

%% file: sections/06-irrational-pleating.tex
\chapter{Irrational pleating rays}\label{sec:irrational-pleating}
In order to find a full coordinate system on $ \mc{R}^{a,b} $, we need to find suitable analytic rays which interpolate between the rational
pleating rays. As a sequence of rational numbers approaches an irrational, the degrees of the corresponding Farey polynomials blow up and so
we cannot simply take a na\"ive limit of the analytic functions which we already have. Instead, we consider the normalised lengths
$ L_{p/q}(\rho) = \trlen W_{p/q}(X,Y_\rho)/2q $ (\zcref{defn:normalised_length}); we will show that these functions of $\rho$ have well-defined
limits as the slopes approach an irrational number (\zcref{prp:two-sided-agreement}). The imaginary part of $ L_\lambda(\rho) $ gives local coordinates
on  $\mc{R}^{a,b} $ centred on the pleating ray $ \ms{P}_\lambda $.

Our theory is based on that developed for the Riley slice by Keen and Series~\cite[Theorem~5.3]{keen94} and Komori and Series~\cite{komoriseries98},
but instead of following the Keen--Series proof that the pleating rays are nonsingular we pass to a manifold cover and work in Bonahon's shear-bend coordinates.
Parts of this chapter are based on the (unpublished) MSc thesis of the first author~\cite[\S7.4]{elzenaar22}.

\begin{notation}
  Throughout this chapter $3\leq a\leq b\leq\infty$, $U=\mc R^{a,b}\inter\IH^+$
  is the open disc of the proof of \zcref{thm:pleating_ray_structure}, $\overline U=\mc R^{a,b}\inter\overline{\IH^+}$, and the
  marking of laminations by $ \hat{\R}$ is normalised so that
  $\pl:\overline U\to[0,1]$ is continuous (\zcref{thm:pl-continuity}) with $\pl=0$ on
  $\ms P^+_{0/1}=(\mb R^{a,b},\infty) $, $\pl = 1 $ on
  $\ms P^+_{1/1}=(-\infty,\mb L^{a,b})$ and $\pl(U)\subseteq(0,1)$.
\end{notation}

\begin{defn}
  For $\lambda\in(0,1)$ define the \df{positive pleating ray} for slope $\lambda$ by\index{P+@$\ms{P}^+_\lambda$|see {positive pleating ray}}
  \begin{displaymath}
    \ms P^+_\lambda=\{\rho\in U:\pl(\rho)=\lambda\}
  \end{displaymath}
  and the \df{pleating ray} by\index{P@$\ms{P}_\lambda$|see {pleating ray}}
  \begin{displaymath}
    \ms P_\lambda=\ms P^+_\lambda\union j(\ms P^+_\lambda)
  \end{displaymath}
  where $j$ is complex conjugation.
\end{defn}

\section{Pleating length for rational slopes}\label{sec:normalised-length}
In this section we define the pleating length $ \PL(\rho) $ of the convex core bending of a group $ \Gamma^{a,b}_\rho $ for $ \rho \in \mc{R}^{a,b} $
and prove its continuity, and we define the normalised length $ L_{p/q}(\rho) $ of the fixed curve $ \gamma_{p/q} $.

\begin{lem}\label{lem:branch-normalisation}
  Let $3\leq a\leq b\leq\infty$ and let $p/q\in[0,1]$ be reduced.
  \begin{enumerate}
    \item There is a unique continuous function $\lambda_{p/q}$ on $\overline U$ which is holomorphic on $U$, with $2\cosh(\lambda_{p/q}/2)=-\Phi^{a,b}_{p/q}$,
          $\Re\lambda_{p/q}>0$, and $\lambda_{p/q}$ real on $\ms P^+_{p/q}$. The function $\lambda_{p/q}$ extends holomorphically to $U\union D$
          for every open disc $D\subset\mc R^{a,b}$ centred at a point of one of the two real rays.
    \item On the real rays,
          \[
            \Im\lambda_{p/q}=
              \begin{cases}
                -2\pi p & \text{on}\;(\mb R^{a,b},\infty),\\
                 2\pi(q-p) & \text{on}\;(-\infty,\mb L^{a,b}).
              \end{cases}
          \]
  \end{enumerate}
\end{lem}
\begin{proof}
  We begin with (1). If there exists a holomorphic function with the given properties then it is unique by the identity theorem~\cite[Theorem~II.3.2]{langCA}.
  We claim that $ \lambda_{p/q}(\rho) = \trlen W_{p/q}(X,Y_\rho)$ where $\trlen$ is complex translation length as in \zcref{defn:trlen} is such a function;
  it is enough to check that it is holomorphic everywhere, more precisely that any branching occurs outside of $U$ and the two real rays.

  Since $W_{p/q}$ is loxodromic at every point of $\mc R^{a,b}$, $-\Phi_{p/q}/2$ takes values in $\C\setminus[-1,1]$, where $\arccosh$
  has local holomorphic branches with positive real part, any two of which differ locally by a constant in $2\pi i\Z$. Thus the choice of branch of $ \arccosh$ in \zcref{defn:trlen}
  can be made globally on the simply connected set $U$. On $\ms P^+_{p/q}$ we
  have $\Phi_{p/q}<-2$ by \zcref{lem:pl_hyperbolic},
  so $\cosh(\lambda/2)>1$ and $\Im\lambda\in4\pi\Z$ for every such branch;  the positive ray
  is connected by \zcref{thm:pleating_ray_structure}(3), so requiring
  $\lambda_{p/q}$ real at one point of it makes it real on all of it and fixes
  the branch.  The lift $-W_{p/q}$ has trace $-\Phi_{p/q}=2\cosh(\lambda_{p/q}/2)$,
  so its eigenvalues are $e^{\pm\lambda_{p/q}/2}$, which gives the description
  of real and imaginary parts.  Since $W_{p/q}$ is loxodromic on the whole
  slice, the branch continues holomorphically along every path in
  $\mc R^{a,b}$, in particular across the real rays.

  For (2), on a real ray $\Phi_{p/q}$ is real with $\abs{\Phi_{p/q}}>2$ by \zcref{prp:fuchsian-rays},
  so $\cosh(\lambda_{p/q}/2)$ is real of modulus greater than one and $\Im\lambda_{p/q}\in2\pi\Z$;  being continuous on the
  connected ray it is constant there, and we compute it far out.  By
  \zcref{thm:pleating_ray_structure}(3) and its proof (far out the ray is a
  negative end of $\Phi_{p/q}$ along which $\abs{\rho}$ is strictly monotone), for
  large $r$ the ray $\ms P^+_{p/q}$ meets the semicircle
  $S_r=\{re^{i\varphi}:0\leq\varphi\leq\pi\}$ in exactly one point
  $re^{i\varphi_r}$, with $\varphi_r\to\pi p/q$.  By
  \zcref{lem:leading-coefficient}, $\Phi_{p/q}(\rho)=(-1)^{p+1}\rho^q(1+O(\abs{\rho}^{-1}))$,
  so on $S_r$
  \[
    w(\varphi):=-\frac12\Phi_{p/q}(re^{i\varphi})=\frac12r^qe^{i(q\varphi+\pi p)}\bigl(1+\varepsilon(\varphi)\bigr),
    \quad\abs{\varepsilon(\varphi)}\leq C/r,
  \]
  and $\arccosh w=\log\bigl(w+\sqrt{w^2-1}\bigr)=\log(2w)+O(\abs{w}^{-2})$ for continuous branches along the
  arc. Hence along $S_r$, for a fixed integer $k$ depending on $r$,
  \[
    \Im\lambda_{p/q}(re^{i\varphi})=2\bigl(q\varphi+\pi p+\arg(1+\varepsilon(\varphi))\bigr)+4\pi k+O(r^{-2q}).
  \]
  At $\varphi=\varphi_r$ the left side is $0$, so $4\pi k=-2q\varphi_r-2\pi p+o(1)\to-4\pi p$, and $k=-p$ for $r$ large.
  Then at $\varphi=0$ and $\varphi=\pi$,
  \begin{gather*}
    \Im\lambda_{p/q}(r)=2\pi p-4\pi p+o(1)=-2\pi p+o(1),\\
    \Im\lambda_{p/q}(-r)=2\pi q+2\pi p-4\pi p+o(1)=2\pi(q-p)+o(1),
  \end{gather*}
  and both values lie in $2\pi\Z$, so the $o(1)$ terms vanish.  (For
  $p/q=0/1$ and $1/1$ the same computation applies with $\varphi_r=0$,
  respectively $\pi$.)
\end{proof}
For unit-weight curves on the four-marked sphere, $i(\gamma_{p/q},\gamma_\infty)=2q$ by \zcref{thm:ml_correspondence}.

\begin{defn}\label{defn:normalised_length}
  We define the \df{normalised complex length} by $L_{p/q}=\lambda_{p/q}/2q$.
\end{defn}
Thus $\abs{\Im L_{p/q}}\leq\pi$ on both real rays, with strict inequality when $0<p<q$.

The extension to the lower half-plane by $L_{p/q}(\bar\rho)=\overline{L_{p/q}(\rho)}$ differs
from the continuation across a real ray by an imaginary constant in $\pi i\Z/q$; only the real part enters the pleating
length, so this is harmless.

Write $\ell_\rho$ for the length of a measured lamination on the pleated surface $\partial\ms C(\Gamma^{a,b}_\rho)$
with its intrinsic metric, and $i(\cdot,\cdot)$ for the intersection number; since all laminations of interest to us
miss the cone points, we can pass to a torsion-free cover and use all the results from the usual theory of measured
laminations on hyperbolic surfaces.

Let $\beta_\rho$ be the bending measure of $\partial\ms C(\Gamma^{a,b}_\rho)$, with the same convention at real $\rho$ as \zcref{sec:fuchsian_case},
i.e.\ that the convex core of a Fuchsian group has two flat pieces with bending angle $\pi$. Then $i(\gamma_\infty,\beta_\rho)>0$: on $S_{0,4}$
a measured lamination has zero intersection number with the curve $\gamma_\infty$ only if it is a multiple of
$\gamma_\infty$, and $\gamma_\infty$ is never the pleating locus.

\begin{defn}\label{defn:pleating_length}
  The \df{pleating length} is\index{PL@$\PL$|see {pleating length}}
  \begin{displaymath}
    \PL (\rho)=\ell_\rho\Big( \frac{\beta_\rho}{i(\gamma_\infty,\beta_\rho)} \Big),
  \end{displaymath}
  the length of the bending measure normalised to meet the compression curve once.
\end{defn}

\begin{prp}\label{prp:pl-continuous}
  Let $3\leq a\leq b\leq\infty$.
  \begin{enumerate}
    \item $\PL :\mc R^{a,b}\to(0,\infty)$ is continuous.
    \item For reduced $p/q\in[0,1]$, $\PL =L_{p/q}$ on $\ms P^+_{p/q}$, and $\PL :\ms P^+_{p/q}\to(0,\infty)$ is a real-analytic
          bijection.
  \end{enumerate}
\end{prp}
\begin{proof}
   Part (1) follows as in \zcref{thm:pl-continuity} from continuity of the length $ \ell_\rho $ (\zcref{thm:mlcontinuity}),
  of the bending measure (\zcref{thm:mlcontinuity2}), and of the geometric intersection number
  $i:\ML_0(S)\times\ML_0(S)\to\R$~\cite{bonahon86}, after lifting to a torsion-free cover.
 
  To prove (2), first recall that on $\ms P^+_{p/q}$ with $p/q\in(0,1)$, $\beta_\rho=\theta \delta_{\gamma(p/q)}$
  where $\theta$ is the bending angle (which lies in $(0,\pi)$ by \zcref{lem:pl_ray_is_glued_discs}),
  so $\PL (\rho)=\ell_\rho(\gamma(p/q))/2q$.  Since $ \gamma(p/q)$
  is the projection of the axis of $W_{p/q}$, its intrinsic length is the real translation length $\Re \trlen W_{p/q}$.
  But if we are on $ \ms P^+_{p/q} $ then $ \Re \trlen W_{p/q} = \trlen W_{p/q} = \lambda_{p/q} $.
  On a real ray, $\beta_\rho=\pi \delta_{\gamma(0/1)}$ (say) and $i(\gamma_\infty,\gamma(0/1))=2$, which gives $\PL =\ell_\rho(\gamma(0/1))/2=L_{0/1}$.

  Finally, the fact that $\PL $ is a real-analytic diffeomorphism was part (3) of \zcref{thm:pleating_ray_structure} for rays with slope in $ (0,1) $
  and follows from \zcref{lem:real_interval} for real rays.
\end{proof}

\section{Uniform estimates on normalised lengths}
In this section we prove that normalised lengths form a normal family (\zcref{cor:normal-family}) and give growth estimates
along the pleating rays (\zcref{lem:uniform-growth})

\begin{lem}\label{lem:farey_bound}
  Fix $ 3 \leq a \leq b \leq \infty $ and a bounded set $K\subset\mc R^{a,b}$, and choose $M_K\geq1$
  bounding the operator norms of $X^{\pm1}$ and $Y_\rho^{\pm1}$ for $\rho\in K$.
  For every reduced $p/q\in[0,1]$, on $K$,
  \[
    \abs{\Phi_{p/q}(\rho)} \leq 2M_K^{2q},\quad
    0<\Re L_{p/q}(\rho)\leq2\log M_K.
  \]
  Consequently, for every closed disc $\overline D\subset\mc R^{a,b}$ of radius $R$ and centre $\zeta$ on which the $L_{p/q}$
  are holomorphic,
  \[
    \abs{L_{p/q}(z)-L_{p/q}(\zeta)}\leq\frac{2r}{R-r} 2\log M_{\overline D}
    \quad(\abs{z-\zeta}\leq r<R),
  \]
  uniformly in $p/q$.
\end{lem}
\begin{proof}
  The Farey word has $2q$ letters, so submultiplicativity gives
  $\norm{W_{p/q}}\leq M_K^{2q}$ and $\abs{\tr W_{p/q}}\leq2\norm{W_{p/q}}$.  If $\xi$ is
  the eigenvalue of modulus greater than one then $\abs{\xi}\leq\norm{W_{p/q}}$ and
  $\Re\lambda_{p/q}=2\log\abs{\xi}$, which gives the bound on $\Re L_{p/q}$ after
  division by $2q$.  The last assertion is the Borel--Carath\'eodory
  inequality $\abs{f(z)-f(\zeta)}\leq\frac{2r}{R-r}\sup_{\abs{z-\zeta}=R}\bigl(\Re f-\Re f(\zeta)\bigr)$~\cite[Theorem XII.3.1]{langCA},
  with $0<\Re L_{p/q}\leq2\log M_{\overline D}$.
\end{proof}
Thus the family $(L_{p/q})$ has uniformly bounded oscillation on compact
subsets of $U$;  it is locally bounded exactly when it is bounded at one
point, and such a point is given by \zcref{lem:branch-normalisation}.

Recall that a set $F$ of holomorphic maps is called a \df{normal family} with respect to $ V \subseteq\C$ if the
elements of $F$ are uniformly bounded on every compact subset of $ V $, or equivalently that every sequence of elements
of $ F $ has a subsequence which converges uniformly on compact sets~\cite[Theorem~15 of Chapter~5]{ahlfors}.

\begin{cor}\label{cor:normal-family}
  The set $\{L_{p/q}:p/q\in[0,1]\cap\Q\}$ is a normal family on $U$.
\end{cor}
\begin{proof}
  Choose a closed disc $\overline D\subset\mc R^{a,b}$ centred at a point $\zeta$
  of $(\mb R^{a,b},\infty)$;  the $\lambda_{p/q}$ are holomorphic on it by
  \zcref{lem:branch-normalisation}(1), and $\abs{\Im L_{p/q}(\zeta)}\leq\pi$,
  $0<\Re L_{p/q}(\zeta)\leq2\log M_{\overline D}$ by \zcref{lem:branch-normalisation}(2)
  and \zcref{lem:farey_bound}.  The oscillation bound of \zcref{lem:farey_bound}
  bounds the family at a point $z_0\in U\inter D$.  A compact subset of $U$
  is covered by a finite chain of discs in $U$ starting at $z_0$, along which
  the oscillation bound propagates the bound.  Montel's theorem gives
  normality~\cite{Montel27}.
\end{proof}

The upper bound of \zcref{lem:farey_bound} has a matching lower bound far out in the slice, uniform in the slope; this
is what the leading-term asymptotics of \zcref{lem:leading-coefficient}, whose error terms depend on $q$, cannot give.

\begin{lem}\label{lem:uniform-growth}
  Let $3\leq a\leq b\leq\infty$ and let $\rho\in\C$ with $\abs{\rho}>4$.  For every reduced $p/q\in[0,1]$,
  \[
    \Re\lambda_{p/q}(\rho)\geq2q\log(\abs{\rho}-3),\quad\text{that is}\quad
    \Re L_{p/q}(\rho)\geq\log(\abs{\rho}-3),
  \]
  and the same bound holds for the translation length of every element
  \[
    Y_\rho^{\varepsilon_1}X^{j_1}\cdots Y_\rho^{\varepsilon_q}X^{j_q}\quad\text{with}\quad
    \varepsilon_i\in\{-1,1\}\;\text{and}\;j_i\not\equiv0\pmod a
  \]
  ($j_i\neq0$ if $a=\infty$). Consequently $\PL (\rho)\geq\log(\abs{\rho}-3)$ on every locus $\ms P^+_\lambda$,
  $\lambda\in(0,1)$, and along $\ms P^+_\lambda$, $\PL \to\infty$ if and only if $\abs{\rho}\to\infty$.
\end{lem}
\begin{proof}
  Let $\overline D=\{\abs{z}\leq2/\abs{\rho}\}$.  The isometric circles of
  $Y_\rho^{\pm1}$ have radius $1/\abs{\rho}$ and centres $\mp e^{\mp iB}/\rho$ of
  modulus $1/\abs{\rho}$, so the closed discs they bound lie in $\overline D$, and
  $Y_\rho^{\pm1}$ maps the exterior of its isometric circle, hence
  $\C\setminus\overline D$, into the closed disc bounded by the isometric
  circle of $Y_\rho^{\mp1}$, hence into $\overline D$.  The map
  $X(z)=e^{2iA}z+e^{iA}$ is a Euclidean isometry (a rotation about
  $i/(2\sin A)$; a translation when $a=\infty$), and for $j\not\equiv0\pmod a$,
  $\abs{X^j(0)}=\abs{\sin(jA)}/\sin A\geq1$ (respectively $\abs{j}\geq1$);  so
  $X^j(\overline D)$ is a closed disc of radius $2/\abs{\rho}$ centred at distance
  at least $1$ from $0$, contained in $\{\abs{z}\geq1-2/\abs{\rho}\}$, which is
  disjoint from $\overline D$ because $\abs{\rho}>4$.  On $\{\abs{z}\geq1-2/\abs{\rho}\}$,
  $\abs{(Y_\rho^{\pm1})'(z)}=\abs{\rho z\pm e^{\mp iB}}^{-2}\leq(\abs{\rho}-3)^{-2}$.  Let
  $W=Y_\rho^{\varepsilon_1}X^{j_1}\cdots Y_\rho^{\varepsilon_q}X^{j_q}$ with
  $\varepsilon_i\in\{-1,1\}$ and $j_i\not\equiv0\pmod a$.  Applying the letters from
  the right, each $X^{j_i}$ carries $\overline D$ isometrically onto a subset
  of $\{\abs{z}\geq1-2/\abs{\rho}\}$, and each $Y_\rho^{\varepsilon_i}$ carries that set
  into $\overline D$ with derivative of modulus at most $(\abs{\rho}-3)^{-2}$;  so
  $W(\overline D)\subseteq\overline D$ and $\abs{W'}\leq(\abs{\rho}-3)^{-2q}<1$ on the
  convex set $\overline D$.  Hence $W$ has a unique fixed point $w^+$ in
  $\overline D$, at which $\abs{W'(w^+)}\leq(\abs{\rho}-3)^{-2q}<1$;  a M\"obius
  transformation with such a fixed point is loxodromic with $w^+$ as
  attracting fixed point, and $\abs{W'(w^+)}=e^{-\Re\lambda(W)}$.  A Farey word
  alternates the letters $y$ and $x$ with exponents $\pm1$
  (\zcref{lem:riley_words}), so up to a cyclic permutation, which does not
  change the translation length, it is of the form considered.  The
  statement for $\PL $ follows from $\PL =L_{p/q}$ on $\ms P^+_{p/q}$
  (\zcref{prp:pl-continuous}) and $\PL =\lim L_{r_n}$ on $\ms P^+_\lambda$
  (\zcref{thm:irrational-length}, whose proof does not use the present lemma);  the converse direction of the last
  assertion is \zcref{lem:farey_bound}.
\end{proof}

\section{Pleating length for irrational slopes}
In this section, we will show that if $ (\alpha_i)_{i=1}^\infty $ is a sequence of rational numbers that approaches $ \lambda \in \R \setminus \Q $ then
the normalised lengths $ L_{\alpha_i} $ converge to a well-defined holomorphic function $ L_\lambda $.

\begin{defn}
  If $ \lambda \in (0,1) $, then define \df[left half of $U$]{left} and \df[right half of $U$]{right halves} of $U$ by
  \begin{displaymath}
    A_\lambda=\{\rho\in U:\pl(\rho)<\lambda\}\;\text{and}\;
    B_\lambda=\{\rho\in U:\pl(\rho)>\lambda\}
  \end{displaymath}
  respectively. Then $U=A_\lambda\sqcup\ms P^+_\lambda\sqcup B_\lambda$.
\end{defn}

\begin{lem}\label{lem:irrational-first-properties}
  Let $\lambda\in(0,1)$ be irrational.
  \begin{enumerate}
    \item $\ms P^+_\lambda$ is non-empty, meets every semicircle $S_r$ with $r>4$,
          and is closed in $U$;  $\ms P_\lambda\inter\R=\emptyset$, $j(\ms P_\lambda)=\ms P_\lambda$
          and $\sigma(\ms P_\lambda)=\ms P_{1-\lambda}$ for $\sigma(\rho)=c-\rho$.
    \item $A_\lambda$ and $B_\lambda$ are non-empty, open and connected.
    \item $\partial A_\lambda\inter U$ and $\partial B_\lambda\inter U$ are
          uncountable closed subsets of $\ms P^+_\lambda$, and
          $\ms P^+_\lambda=(\partial A_\lambda\union\partial B_\lambda\union\operatorname{int}\ms P^+_\lambda)\inter U$.
  \end{enumerate}
\end{lem}
\begin{proof}
  Part (1) is just a restatement of things we have already proved. The first two assertions are \zcref{lem:ray-nonempty}.
  The pleating ray is closed in $U$ because it is the inverse image of a point under the continuous map $ \pl $. It is invariant under
  complex conjugation by definition. For the statement on $\sigma$ we argue as in the rational case in \zcref{lem:compconj}: by the proof
  of \zcref{cor:slice-symmetries} the symmetries $j$ and $\sigma$ are induced by conjugating $\Gamma^{a,b}_\rho$ by $z\mapsto\bar z$ and by
  replacing the generator $Y_\rho$ by $Y_\rho^{-1}$, so they carry pleating loci to pleating loci, and the induced maps on slopes in $[0,1]$,
  which are $p/q\mapsto p/q$ and $p/q\mapsto1-p/q$ on rational slopes, are $\lambda\mapsto\lambda$ and $\lambda\mapsto1-\lambda$ by continuity.

  We prove (2) for $ A_\lambda $ (the proof for $ B_\lambda$ just differs by swapping some inequalities). For rational $ r \in (0,1) $, the ray $\ms P^+_r$ is a properly embedded arc
  in the open disc $U$ which meets the boundary at both ends by \zcref{thm:pleating_ray_structure}. Thus
  by continuity of $ \pl $, it separates $U$ into exactly two components, $ \{\rho \in U: \pl(\rho) < r\} $
  and $\{\rho \in U: \pl(\rho) > r\} $. Now $A_\lambda=\bigcup_{r<\lambda} \{\rho \in U: \pl(\rho) < r\}$
  where the union is taken over rational $r$, this is an increasing union of connected open sets, hence
  is connected and nonempty because $\pl$ takes every value in $(0,1)$ by \zcref{lem:ray-nonempty}.

  To prove the uncountability statement of (3), let $ \rho \in \partial A_\lambda\inter U $. Then $ \rho $ is a limit of elements of $ A_\lambda $
  which does not lie in $ A_\lambda $, so $ \pl(\rho) = \lambda $. If $ \partial A_\lambda\inter U $
  were countable then the complement $U \setminus \partial A_\lambda $ would be connected, since in round disc coordinates any two remaining
  points can be joined by two segments through a point off the countably many
  lines joining either endpoint to a deleted point. It suffices therefore to show that $ A_\lambda $, which is a proper subset of $ U \setminus \partial A_\lambda $,
  is a connected component. Indeed, $ A_\lambda$ is open in $U$ hence in $ U \setminus \partial A_\lambda $,
  and is also closed in $ U \setminus \partial A_\lambda $ since $\overline{A_\lambda}\inter(U\setminus\partial A_\lambda)=A_\lambda$.

  Finally a point of $\ms P^+_\lambda$ in neither $\partial A_\lambda$ nor $\partial B_\lambda$ has a
  neighbourhood missing $A_\lambda\union B_\lambda$, i.e.\ that is contained in $\ms P^+_\lambda$.
\end{proof}

\begin{lem}\label{lem:one-sided-approximation}
  Let $\lambda\in(0,1)$ be irrational and $\rho\in U$.  Then $\rho\in\partial A_\lambda$
  if and only if for every sequence of rationals $r_n\uparrow\lambda$ there are
  $\rho_n\in\ms P^+_{r_n}$ with $\rho_n\to\rho$;  and $\rho\in\partial B_\lambda$ if
  and only if the same holds for every sequence $r_n\downarrow\lambda$.
\end{lem}
\begin{proof}
  If $\rho_n\in\ms P^+_{r_n}\subseteq A_\lambda$ converge to $\rho$ then
  $\rho\in\overline{A_\lambda}$, and $\pl(\rho)=\lim r_n=\lambda$ puts $\rho$
  outside $A_\lambda$;  so $\rho\in\partial A_\lambda$.  Conversely let
  $\rho\in\partial A_\lambda$ and $r_n\uparrow\lambda$.  For $k\geq k_0$ the disc
  $D_k$ of radius $1/k$ about $\rho$ lies in $U$;  choose $z_k\in D_k\inter A_\lambda$
  and put $\mu_k=\pl(z_k)<\lambda$.  For every $n$ with $r_n>\mu_k$ the segment
  $[z_k,\rho]\subset D_k$ has $\pl=\mu_k<r_n$ at one end and $\pl=\lambda>r_n$ at
  the other, so by \zcref{thm:pl-continuity} and the intermediate value
  theorem it contains a point of $\ms P^+_{r_n}\inter D_k$.  Choose integers
  $N_{k_0}<N_{k_0+1}<\cdots$ with $r_n>\mu_k$ for $n\geq N_k$, take
  $\rho_n\in\ms P^+_{r_n}\inter D_k$ for $N_k\leq n<N_{k+1}$, and $\rho_n\in\ms P^+_{r_n}$
  arbitrary for $n<N_{k_0}$ (\zcref{lem:ray-nonempty});  then $\rho_n\to\rho$.
  The statement for $B_\lambda$ is the same with the inequalities reversed.
\end{proof}

\begin{thm}\label{thm:one-sided-limits}
  Let $\lambda\in(0,1)$ be irrational.
  \begin{enumerate}
    \item For every sequence of rationals $r_n\uparrow\lambda$ the functions $L_{r_n}$ converge locally uniformly on $U$ to a
          holomorphic function $L^-_\lambda$, which does not depend on the sequence, and $L^-_\lambda=\PL $ on $\partial
            A_\lambda\inter U$.
    \item For every sequence $r_n\downarrow\lambda$ the functions $L_{r_n}$ converge locally uniformly on $U$ to a holomorphic
          function $L^+_\lambda$, independent of the sequence, and $L^+_\lambda=\PL $ on $\partial B_\lambda\inter U$.
  \end{enumerate}
\end{thm}
\begin{proof}
  The proofs of (1) and (2) are essentially the same, except that (1) is in terms of $A_\lambda$ and (2) is in terms of $B_\lambda$.
  Thus we only prove (1) in detail.

  Let $r_n\uparrow\lambda$ and let $f$ be the limit of a locally uniformly convergent subsequence $(L_{r_{n_k}})$, which
  exists by \zcref{cor:normal-family}. For $\rho\in\partial A_\lambda\inter U$, \zcref{lem:one-sided-approximation}
  applied to the increasing sequence $(r_{n_k})$ gives $\rho_k\in\ms P^+_{r_{n_k}}$ with $\rho_k\to\rho$, and then
  \[
    f(\rho)=\lim_{k \to \infty} L_{r_{n_k}}(\rho_k)=\lim_{k \to \infty} \PL (\rho_k)=\PL (\rho)
  \]
  by local uniform convergence of $L_{r_{n_k}}(\rho_k)$ and \zcref{prp:pl-continuous}. So every subsequential
  limit agrees with $\PL $ on $\partial A_\lambda\inter U$. This set is uncountable and closed in $U$
  by \zcref{lem:irrational-first-properties}, so it has an accumulation point in $U$.
  By the identity theorem~\cite[Theorem~II.3.2]{langCA} all subsequential limits
  coincide, so the whole sequence converges, to $L^-_\lambda$ say. Two increasing sequences merge into one increasing
  sequence, of which both are subsequences; so the limit does not depend on the sequence.
\end{proof}

The two one-sided limits $ L^{\pm}_\lambda $ agree on $\partial A_\lambda\inter\partial B_\lambda$, where both equal $\PL $. We will now
show that they agree everywhere. The following proposition shows that it reduces to a statement about the set $\ms P^+_\lambda$ alone.

\begin{prp}\label{prp:two-sided-agreement}
  Let $\lambda\in(0,1)$ be irrational and suppose that $\ms P^+_\lambda$ has empty
  interior.  Then $L^+_\lambda=L^-_\lambda=:L_\lambda$, the functions $L_{r_n}$
  converge locally uniformly on $U$ to $L_\lambda$ for every sequence of
  rationals $r_n\to\lambda$, and $L_\lambda=\PL $ on $\ms P^+_\lambda$.
\end{prp}
\begin{proof}
  Write $A=A_\lambda$, $B=B_\lambda$, $\ms P=\ms P^+_\lambda$, take all
  boundaries within $U$, and put $C=\partial A\inter\partial B$.
  We claim that $C$ is uncountable.  Since $\ms P$ has empty interior,
  $\ms P=(\partial A\union\partial B)\inter U$ by \zcref{lem:irrational-first-properties}.
  Put $A'=A\union(\partial A\setminus\partial B)$ and $B'=B\union(\partial B\setminus\partial A)$,
  subsets of $U$.  Then $A'\inter B'=\emptyset$ and $A'\union B'=U\setminus C$.
  Both are open:  a point $x\in\partial A\setminus\partial B$ is not in
  $\overline B$, so it has a neighbourhood $V$ with $V\inter\overline B=\emptyset$,
  whence $V\subseteq A\union(\ms P\setminus\partial B)=A\union(\partial A\setminus\partial B)=A'$;
  and similarly for $B'$.  Both are non-empty.  If $C$ were countable,
  $U\setminus C$ would be connected, contradicting $U\setminus C=A'\sqcup B'$.

  Now $L^+_\lambda-L^-_\lambda$ is holomorphic on $U$ and vanishes on $C$, where both functions equal $\PL $
  (\zcref{thm:one-sided-limits}). As in the proof of \zcref{thm:one-sided-limits}, the uncountable set $C$, closed in
  $U$, has an accumulation point in $U$, so $L^+_\lambda=L^-_\lambda$. For an arbitrary sequence $r_n\to\lambda$, every
  subsequence has a monotone subsequence, along which $L_{r_n}$ converges to $L_\lambda$; hence the whole sequence does.
  Finally $L_\lambda=\PL $ on $\partial A\union\partial B=\ms P$.
\end{proof}

Thus it will suffice to prove that $\ms P^+_\lambda$ has empty interior for irrational $\lambda$. We will prove this in
\zcref{prp:empty-interior} below, but before this we need to introduce some machinery. The notion of a `quakebend' is
originally due to Thurston~\cite[\S 8.7]{thurstonN} but was formalised by Kourouniotis~\cite{kourouniotis91} and
Epstein and Marden~\cite[\S3]{epsteinCH}. We base our discussion on the summary in Keen and
Series~\cite[\S7]{keenseries04}.

\begin{defn}
  Fix a hyperbolic structure $\sigma$ on a four-marked orbifold $S_{0,4}$. For any measured lamination $\mu$ on
  the surface and any $ z \in \C $, the \df{quakebend} $Q_{z\mu}(\sigma)$ is a representation of
  $\pi_1^{\mathrm{\orb}}(S_{0,4})$ into $\PSL(2,\C)$ (well defined up to conjugacy). For $z = s \in \R$, it is
  the Fuchsian group of the \df{earthquake} $E_{s\mu}(\sigma)$ defined by cutting $ S_{0,4} $ along $\mu$
  and then regluing after shifting by a distance $s$. For $z=it \in i\R$, it is the holonomy of the pleated
  surface obtained by bending $\sigma$ along $t\mu$. Finally, for $ z = s + it $ the quakebend
  $Q_{(s+it)\mu}(\sigma)$ is the composition of the earthquake given by the real part and the bend given by the imaginary part.
\end{defn}
The representation $ Q_{z\mu}(\sigma) $ depends holomorphically on $z$.
Every pleated surface can be obtained by a quakebend from the Fuchsian group corresponding to its intrinsic
hyperbolic metric~\cite[\S3]{epsteinCH}.

\begin{lem}\label{lem:pl_fibres_ctbl}
  Let $3\leq a\leq b\leq\infty$ and let $\lambda\in(0,1)$ be irrational. Suppose that $V\subseteq\ms P^+_\lambda$ is an open disc. Then the fibres of $\PL $ on $V$ are countable.
\end{lem}
\begin{proof}
  Let $\mu$ be the measured lamination of slope $\lambda$ normalised by
  $i(\gamma_\infty,\mu)=1$.  For $\rho\in V$ the bending measure is
  $\beta_\rho=t(\rho)\mu$ with $t(\rho)=i(\gamma_\infty,\beta_\rho)>0$, so
  $\beta_\rho/i(\gamma_\infty,\beta_\rho)=\mu$ and
  \[
    \PL (\rho)=\ell_{\sigma_\rho}(\mu),
  \]
  where $\sigma_\rho\in\Teich(S_{0,4})$ is the intrinsic hyperbolic structure of $\partial\ms C(\Gamma^{a,b}_\rho)$ with
  its marking and $\ell_\sigma(\mu)$ is the length of $\mu$ in the structure $\sigma$.

  The pleated surface $\partial\ms C(\Gamma^{a,b}_\rho)$ is the bending of $\sigma_\rho$ along $t(\rho)\mu$, so the
  marked group $\Gamma^{a,b}_\rho$, as a representation of $\pi_1^{\mathrm{\orb}}(S_{0,4})$ in which $\gamma_\infty$ is
  trivial, is conjugate to $Q_{it(\rho)\mu}(\sigma_\rho)$. In particular $\rho\mapsto(\sigma_\rho,t(\rho))$ is injective
  on $V$: the pair determines the marked group up to conjugacy, and $\rho=\Phi_{1/1}(\rho)-2\cos(A+B)$ is a conjugacy
  invariant of the marked group.

  For $\sigma\in\Teich(S_{0,4})$ let $H_\sigma(z)$ be the holonomy of $\gamma_\infty$ in $Q_{z\mu}(\sigma)$, a
  holomorphic function of $z\in\C$ with values in $\PSL(2,\C)$. At $z=0$ it is the holonomy of $\gamma_\infty$ in the
  Fuchsian orbifold group of $\sigma$, which is hyperbolic because $\gamma_\infty$ is an essential non-peripheral simple
  closed curve. Hence $H_\sigma\not\equiv1$, and $Z(\sigma)=\{z\in\C:H_\sigma(z)=1\}$ is a discrete subset of $\C$.

  The function $\sigma\mapsto\ell_\sigma(\mu)$ on the two-dimensional real-analytic manifold $\Teich(S_{0,4})$ is
  real-analytic~\cite{kerckhoff83,kerckhoff85} and non-constant (it is strictly convex along an earthquake path along a
  curve crossing $\mu$), and it is invariant under the earthquakes $E_{s\mu}$, since by Kerckhoff's derivative
  formula~\cite[\S3]{kerckhoff83} its derivative along $E_{s\mu}$ is an integral over the transverse intersections of
  $\mu$ with itself, of which there are none. So each level set $Z_c=\{\sigma:\ell_\sigma(\mu)=c\}$ is a locally finite
  union of real-analytic arcs and points, and is a union of orbits $\{E_{s\mu}(\sigma):s\in\R\}$. Each orbit is the
  injective continuous image of $\R$ ($E_{s\mu}(\sigma)=\sigma$ only for $s=0$, the length of a curve crossing $\mu$
  being strictly convex along the orbit), so it is a connected subset of $Z_c$ with more than one point and contains a
  non-degenerate open sub-arc of one of the arcs; distinct orbits are disjoint, and an arc contains only countably many
  disjoint open sub-arcs. Hence $Z_c$ is the union of countably many orbits, with base points $\sigma_j$, $j\in J_c$,
  say.

  Let $c>0$ and let $\rho\in V$ with $\PL (\rho)=c$.  Then $\sigma_\rho\in Z_c$, so
  $\sigma_\rho=E_{s\mu}(\sigma_j)$ for some $j\in J_c$ and a unique $s\in\R$, and
  $\Gamma^{a,b}_\rho$ is conjugate to the bend of $E_{s\mu}(\sigma_j)$ by
  $t(\rho)\mu$, that is to $Q_{(s+it(\rho))\mu}(\sigma_j)$, in which
  $\gamma_\infty$ is trivial:  $s+it(\rho)\in Z(\sigma_j)$.  Since $\rho$ is
  determined by $(\sigma_\rho,t(\rho))$, hence by $(j,s,t(\rho))$, the fibre
  $\PL ^{-1}(c)\inter V$ injects into $\bigsqcup_{j\in J_c}Z(\sigma_j)$, which is
  countable.
\end{proof}

We may now prove that the hypothesis of \zcref{prp:two-sided-agreement} holds.
\begin{prp}\label{prp:empty-interior}
  For every irrational $\lambda\in(0,1)$ the set $\ms P^+_\lambda$ has empty
  interior.
\end{prp}
\begin{proof}
  Suppose that $V\subseteq\ms P^+_\lambda$ is a non-empty open set, which we may take to be a disc.
  By \zcref{prp:pl-continuous}, $\PL $ is continuous on $V$. By \zcref{lem:pl_fibres_ctbl} every fibre in $V$ is countable,
  so $\PL$ cannot be constant on a non-empty open subset of $V$. Choose $x,y\in V$ with $\PL (x)<\PL (y)$ and $c$ strictly between. The
  fibre $Z=\PL^{-1}(c)\inter V$ is closed in $V$ and countable, so $V\setminus Z$ is connected, and a path from $x$ to $y$ in
  $V\setminus Z$ takes the value $c$ by the intermediate value theorem---a contradiction.
\end{proof}

\begin{thm}\label{thm:irrational-length}
  Let $\lambda\in(0,1)$ be irrational.  There is a holomorphic function
  $L_\lambda$ on $U$ such that $L_{r_n}\to L_\lambda$ locally uniformly on $U$
  for every sequence of rationals $r_n\to\lambda$, and
  \[
    L_\lambda=\PL \quad\text{on }\ms P^+_\lambda.
  \]
  The function
  $L_\lambda$ extends holomorphically across the real rays, with $\Im L_\lambda=-\pi\lambda$ on $(\mb R^{a,b},\infty)$
  and $\Im L_\lambda=\pi(1-\lambda)$ on $(-\infty,\mb L^{a,b})$; in particular $L_\lambda$ is not constant, and $\ms
    P^+_\lambda$ is contained in the real-analytic set $\{\Im L_\lambda=0\}\inter U$.
\end{thm}
\begin{proof}
  The first two assertions are \zcref{prp:two-sided-agreement} with
  \zcref{prp:empty-interior}.  On a disc $D\subset\mc R^{a,b}$
  centred on a real ray the family $(L_{p/q})$ is normal, by the proof of
  \zcref{cor:normal-family}, so the limits along $D\inter U$ extend to $D$,
  and on the ray $\Im L_{r_n}=-\pi p_n/q_n\to-\pi\lambda$, respectively
  $\pi(q_n-p_n)/q_n\to\pi(1-\lambda)$, by \zcref{lem:branch-normalisation}(2).
\end{proof}
In particular, for every $\rho\in\ms P^+_\lambda$ and every $r_n\to\lambda$, $L_{r_n}(\rho)\to \PL (\rho)$: the
translation lengths of $W_{r_n}(X,Y_\rho)$ divided by $2q_n$ converge to the normalised length of the pleating
lamination, and the rotation angles, in the branches of \zcref{lem:branch-normalisation}, are $o(q_n)$.

\begin{figure}
  \centering
  \includegraphics[width=\textwidth]{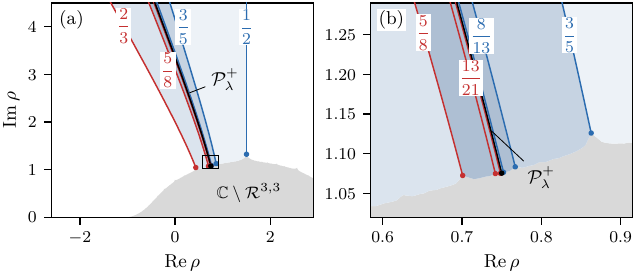}
  \caption{\zcref{prp:sandwich} for $a=b=3$ and $\lambda=(\sqrt5-1)/2$. (a) The rays $\ms P^+_r$ for the continued
    fraction convergents $r=\frac12,\frac35,\frac{8}{13},\frac{21}{34}$ (blue, $r<\lambda$) and
    $r=\frac23,\frac58,\frac{13}{21},\frac{34}{55}$ (red, $r>\lambda$) of $\lambda$. The shaded regions are
    $\Omega(\frac12,\frac23)\supset\Omega(\frac35,\frac23)\supset\Omega(\frac35,\frac58)\supset\Omega(\frac{8}{13},\frac58)$,
    and the black arc is the ray of slope $55/89$, which cannot be distinguished from $\ms P^+_\lambda$ at this scale.
    The complement of $\mc R^{3,3}$ is grey. (b) An enlargement of the rectangle in (a), near the endpoints of the rays.
    Computed numerically with Newton's method.\label{fig:sandwich}}
\end{figure}

The rational rays on either side of an irrational slope confine its locus, which settles its behaviour at $\infty$
and at $ \partial \mc{R}^{a,b} $.
An example is shown in \zcref{fig:sandwich}.

\begin{prp}\label{prp:sandwich}
  Let $\lambda\in(0,1)$ be irrational, and for rationals $r<\lambda<r'$ let
  \begin{displaymath}
    \Omega(r,r')=\{\rho\in U:r<\pl(\rho)<r'\}
  \end{displaymath}
  be the region of $U$ between the rays $\ms P^+_r$ and $\ms P^+_{r'}$.  Then
  \begin{enumerate}
    \item $\ms P^+_\lambda=\bigcap_{r<\lambda<r'}\Omega(r,r')$
    \item $\ms P^+_\lambda$ is unbounded, and for every $\varepsilon>0$ there is
          $R$ with
          \begin{displaymath}
            \ms P^+_\lambda\inter\{\rho \in U : \abs{\rho}\geq R\}\subseteq\{\rho \in U : \abs{\arg\rho-\pi\lambda}<\varepsilon\}.
          \end{displaymath}
    \item The set of accumulation points of $\ms P^+_\lambda$ in $\C\setminus U$ lies in
          \begin{displaymath}
            \partial\mc R^{a,b}\inter \bigcap_{r<\lambda<r'}\overline{\Omega(r,r')}
          \end{displaymath}
  \end{enumerate}
\end{prp}
Conclusion (2) says that the pleating ray has \df{asymptotic direction} $\pi\lambda$.
\begin{proof}
  To prove (1), recall that in the proof of \zcref{lem:irrational-first-properties} we showed
  that the two sides of the arc $\ms P^+_r $ for $ r \in \Q $ are $\{\rho \in U : \pl(\rho)<r\}$ and $\{\rho \in U : \pl(\rho)>r\}$.
  Hence
  \begin{displaymath}
    \Omega(r,r') = \{\rho \in U : \pl(\rho)>r\} \inter \{\rho \in U : \pl(\rho)<r'\}
  \end{displaymath}
  is the region between the two rays, and a point $ \rho $ lies in every $\Omega(r,r')$ exactly when $\pl(\rho)=\lambda$.

  The unboundedness part of (2) was proved in \zcref{lem:irrational-first-properties}. To prove the asymptotic
  direction claim, fix $ \varepsilon>0 $ and choose rationals $r<\lambda<r'$ with
  $\pi r>\pi\lambda-\varepsilon/2$ and $\pi r'<\pi\lambda+\varepsilon/2$.  As in the
  proof of \zcref{lem:rational_barrier}, for $R$ large each of
  $\ms P^+_r$, $\ms P^+_{r'}$ meets every semicircle $S_{R'}$, $R'\geq R$, in
  exactly one point, at an angle within $\varepsilon/2$ of $\pi r$,
  respectively $\pi r'$. Hence the set $\Omega(r,r')\inter\{\abs{\rho}\geq R\}$
  lies in the sector $\abs{\arg\rho-\pi\lambda}<\varepsilon$, so the set
  $\ms P^+_\lambda\inter\{\abs{\rho}\geq R\}$ also lies in the sector.

  To prove (3), observe that if an accumulation point of $\ms P^+_\lambda$ does
  not lie in $U$ then it does not lie in $\mc R^{a,b}$. Indeed, to end up on the real
  rays or in the lower half-plane, the pleating locus would have to limit onto or across $ 0/1 $ or $1/1$,
  which is impossible as it is fixed at $\lambda$.  So it lies in $\partial\mc R^{a,b}$, and in every $\overline{\Omega(r,r')}$.
\end{proof}

\section{Strong closedness theorems}\label{sec:closedness_finite}
We need an irrational form of \zcref{lem:ray-closed} to pin down the landing point of the pleating ray on the
boundary. The reason that \zcref{prp:sandwich} is not strong enough is that the cusps $x^{a,b}(r)$, $r\uparrow\lambda$,
and $x^{a,b}(r')$, $r'\downarrow\lambda$, need not converge to a common point, and even if they do then the boundary
between them need not shrink to it.

We use the small-bending estimate of Lecuire~\cite[Lemme~A.1]{lecuire06} (see also~\cite[Claim~4.3]{lecuire25}). Fix one
bending threshold $0<\epsilon_0<\pi/2$ in that estimate. Its constants $C_{\epsilon_0},A_{\epsilon_0}$ are then fixed;
replacing $C_{\epsilon_0}(\ell+A_{\epsilon_0})$ by $A_0(\ell+1)$, where $A_0=C_{\epsilon_0}\max\{1,A_{\epsilon_0}\}$, gives
the uniform form needed here:
\begin{lem}[Lecuire's estimate]
  If $u$ is a closed geodesic of the convex core boundary of a hyperbolic
  $3$-manifold $M$ with bending measure $\beta$ and $i(u,\beta)<\epsilon_0$,
  then
  \begin{equation}\label{eq:small-bending}
    \ell_{\partial\CC(M)}(u)\leq A_0\bigl(\ell_M(u)+1\bigr),
  \end{equation}
  where $\ell_M(u)$ is the translation length of the corresponding element
  of $\pi_1(M)$. \qed
\end{lem}

\begin{figure}
  \labellist
  \small\hair 2pt
  \pinlabel {$\Gamma_\rho^{a,\infty}$} [r] at 0 666
  \pinlabel {$\infty$} [l] at 225 670
  \pinlabel {$a$} [r] at 126 668
  \pinlabel {$a$ rank $1$ cusps}  at 170 316
  \pinlabel {$K_\rho$} [r] at 0 392
  \pinlabel {pared manifold} [b] at 689 454
  \pinlabel {$\iota$: inclusion of the white region} [t] at 689 328
  \pinlabel {$\ker \iota_*$} [r] at 0 106
  \pinlabel {$\pi$} [r] at 171 527
  \endlabellist
  \includegraphics[height=.4\textheight]{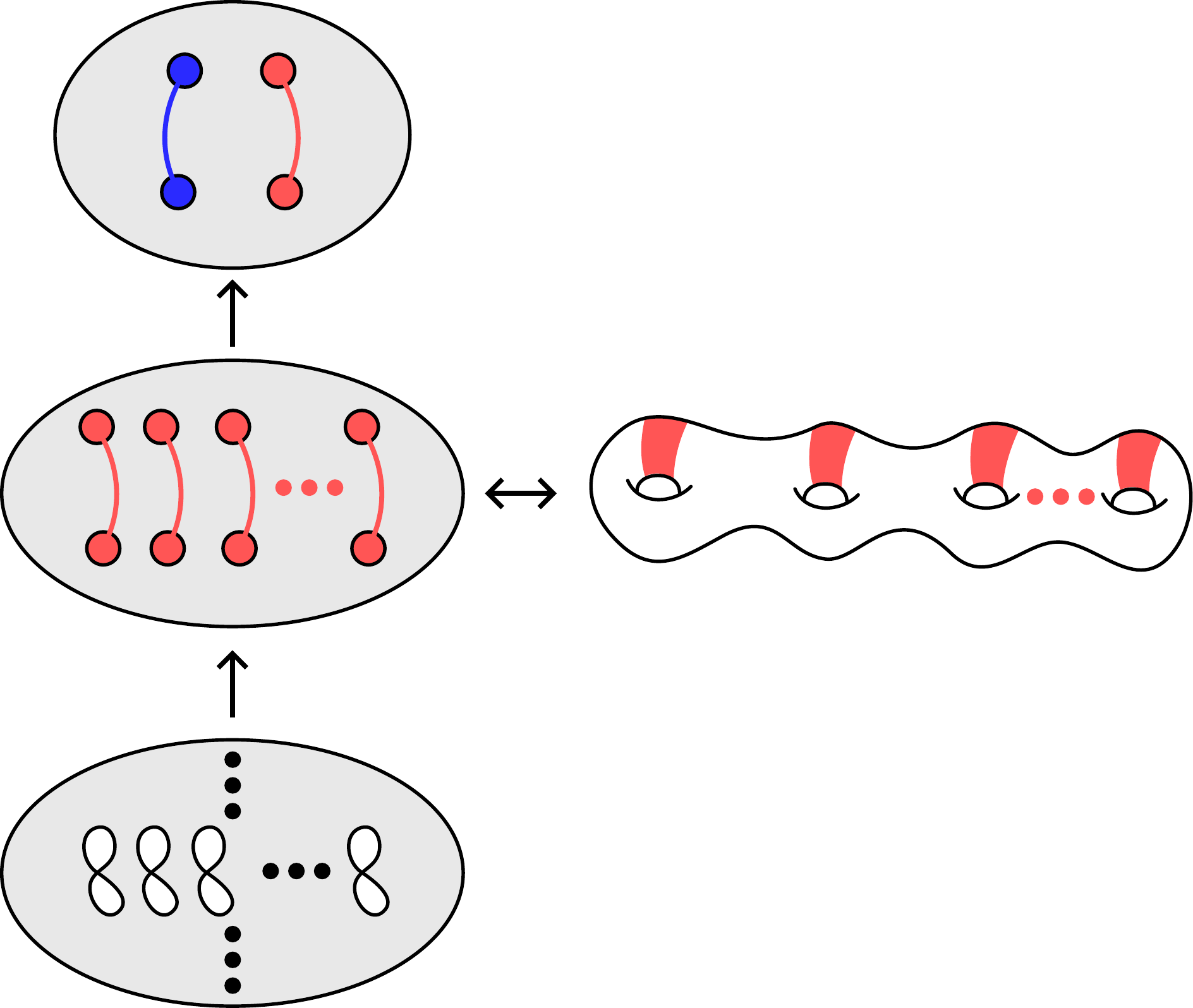}
  \caption{The covers appearing in \zcref{sec:closedness_finite} when $ a < b = \infty $. The cover whose fundamental group is $ \ker \iota_* $ is a cover only on the level of
  surfaces; over each puncture of $\widetilde S$ this cover contains infinitely many embedded horodiscs. The cover $\pi$ is a cover of the whole $3$-orbifold.}\label{fig:covers}
\end{figure}
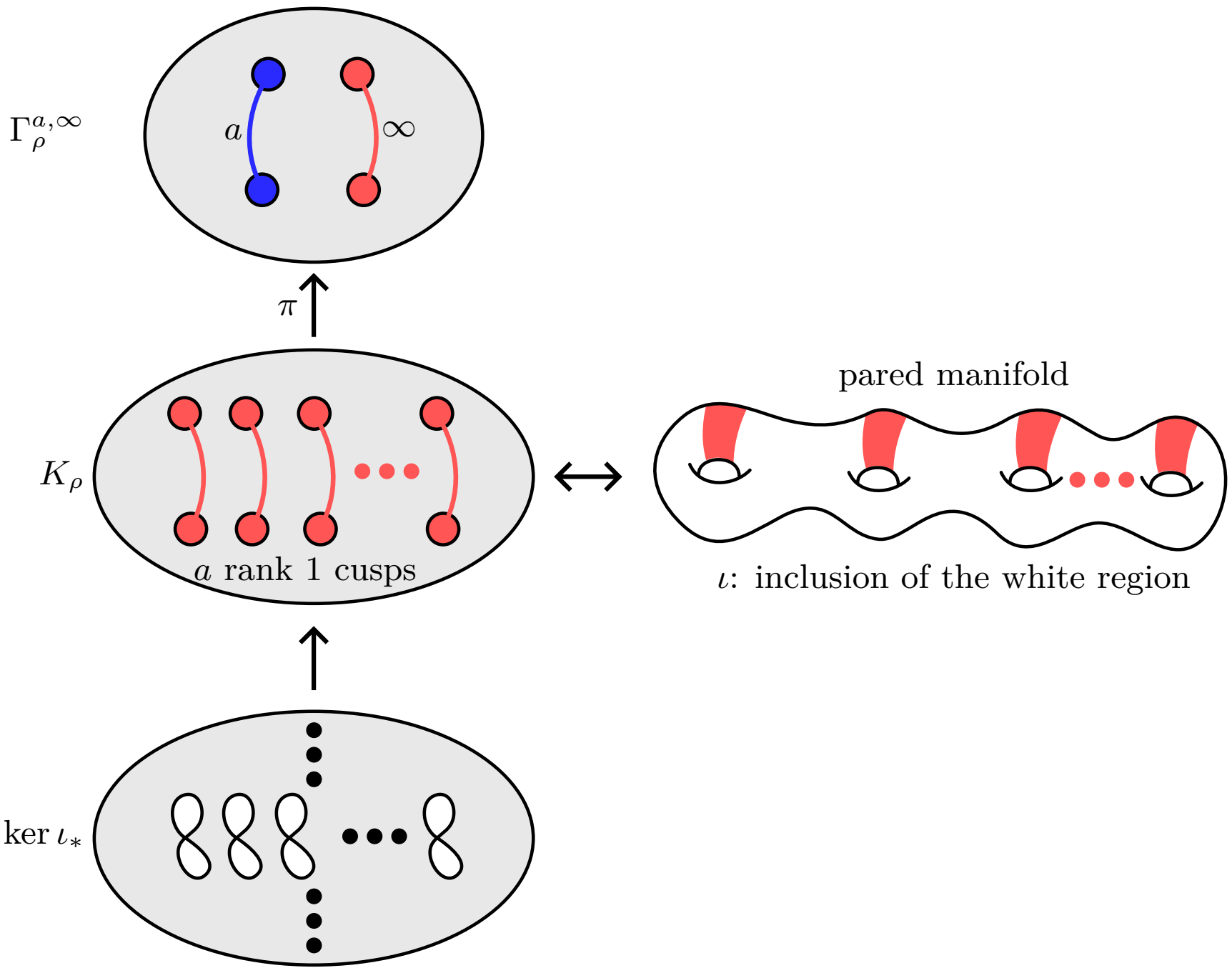

We now introduce a few covering spaces. We draw a schematic in \zcref{fig:covers} which may be helpful.

Let $N\trianglelefteq C_a* C_b$ be the torsion-free normal subgroup of \zcref{lem:jordan-cover}, and let $K_\rho$ be its
image in $\Gamma^{a,b}_\rho $ for each $\rho$. Set $\pi:\widetilde S\to S$ the covering of degree $d$ of the four-marked sphere;
thus $ \tilde{S} $ is a torsion-free, finite-area covering space of $ S $ which may still have punctures.

By \zcref{lem:no-parabolic-slice}, $ H_\rho = \IH^3/K_\rho$ is homeomorphic to a handlebody.
Its compact core is a pared handlebody $(H,P)$ where $P\subset\partial H$ is a
union of zero (if $ a $ and $ b $ are both finite), $a$ (if $ a < b = \infty $) or $2$ (if $ a = b = \infty $)
disjoint annuli, one for each cusp. The complement $\partial H \setminus P $ is homeomorphic to $ \widetilde{S} $, and
as in the proof of \zcref{cor:cusp-groups}, we obtain the Euler characteristic
\begin{equation}\label{eq:cusped-euler}
  \abs{\chi(\widetilde S)} =2d (1-1/a-1/b),\quad 1/\infty=0.
\end{equation}

Now some notation on laminations. Let $\lambda\in(0,1)$ be irrational, let $\mu$ be the measured lamination of slope $\lambda$
normalised by $i(\gamma_\infty,\mu)=1$, and let $\nu=\pi^*\mu$. For $\rho\in\ms P^+_\lambda$ the bending measure of
$\partial\ms C(\Gamma^{a,b}_\rho)$ is $\beta_\rho=t(\rho)\mu$ with $t(\rho)=i(\gamma_\infty,\beta_\rho)$ (as in the proof of
\zcref{lem:pl_fibres_ctbl}), so that the bending measure of $\widetilde S$ is $t(\rho)\nu$, and if $s_\rho$ is the intrinsic
hyperbolic metric of $\widetilde S$ then
\begin{equation}\label{eq:lifted-lengths}
  \ell_{s_\rho}(\nu)=d \PL (\rho),\quad
  \ell_{s_\rho}(t(\rho)\nu)=t(\rho) \ell_{s_\rho}(\nu)=d t(\rho)\PL (\rho).
\end{equation}

We will need a further cover which is aparabolic. The boundary inclusion $ \iota : \widetilde{S} \subset H_\rho $
induces a surjection
\begin{displaymath}
  \iota_*: \pi_1(\widetilde S)\twoheadrightarrow N \simeq K_\rho.
\end{displaymath}

\begin{lem}\label{lem:cusped-dome}
  Let $3\leq a\leq b\leq\infty$, let $\lambda\in(0,1)$ be irrational. Set $\nu=\pi^*\mu$, where $\mu$ is the lamination
  of slope $\lambda$ normalised by $i(\gamma_\infty,\mu)=1$.

  Let $\rho\in\ms P^+_\lambda$, so that the bending measure of $\widetilde S$ (the convex core boundary of $ H_\rho $)
  is $t(\rho)\nu$, and let $\widehat S_\rho=\partial \hconv(\Lambda(K_\rho))\subset\IH^3$
  be the boundary of the convex hull with its path metric. Write $s_\rho$ for the intrinsic hyperbolic metric of $\widetilde S$ (marked by the inclusion into $H_\rho$ for which the bending measure of $\widetilde S$ is $t(\rho)\nu$; this is the normalisation of $\pl$ fixed at the head of the chapter).
  \begin{enumerate}
    \item $\widehat S_\rho$ is a complete hyperbolic surface without cusps:  $\widehat S_\rho$
          is the cover of $(\widetilde S,s_\rho)$ corresponding to $\ker\iota_*$, and
          every non-trivial element of $\ker\iota_*$ is hyperbolic in the Fuchsian
          uniformisation of $(\widetilde S,s_\rho)$.  The closed geodesics of $\widehat S_\rho$ are the
          closed geodesics of $(\widetilde S,s_\rho)$ which are trivial in $K_\rho$,
          the set of lengths of closed geodesics of $\widehat S_\rho$ is discrete, and if $\delta_\rho$ is the infimum of
          the $s_\rho$-lengths of the meridians of $(H,P)$, then
          \[
            \inj(\widehat S_\rho)\geq\frac12\min\{\delta_\rho, 2\arcsinh1\}.
          \]
    \item $i(t(\rho)\nu,m)\geq2\pi$ for every meridian $m$ of $(H,P)$.
  \end{enumerate}
\end{lem}
\begin{proof}
  \proofpart{(1)}
  The path metric of $\widehat S_\rho$ is a complete hyperbolic metric, and $K_\rho$ acts on $\widehat S_\rho$ freely and
  isometrically with quotient $\partial\CC(H_\rho)=(\widetilde S,s_\rho)$, so
  $\widehat S_\rho$ is the cover of $\widetilde S$ corresponding to the kernel
  of $\pi_1(\widetilde S)\to K_\rho$, which is $\ker\iota_*$ as $N\to K_\rho$
  is an isomorphism.

  In the Fuchsian uniformisation of $(\widetilde S,s_\rho)$
  any parabolic elements are exactly the peripheral classes, which map to
  non-trivial parabolic elements of $K_\rho$ and so do not lie in
  $\ker\iota_*$;  every other element is hyperbolic.  Hence each non-trivial
  free homotopy class of $\widehat S_\rho$ contains a closed geodesic, which
  projects to a closed geodesic of $\widetilde S$ of the same length that is
  trivial in $K_\rho$, and conversely.  A complete hyperbolic surface of
  finite area has only finitely many closed geodesics of length below any
  bound. Applying this to $ \widetilde{S}_\rho $ and lifting, we see the length
  spectrum of $\widehat{S}_\rho$ is discrete and it has a shortest closed geodesic
  $\hat m$.

  For $x\in\widehat S_\rho$ with lift $\tilde x$ to the universal cover $\IH^2$ of $\widehat S_\rho$, the injectivity radius at $x$ is
  \begin{displaymath}
    \inj(\widehat S_\rho, x) = \frac{1}{2} \min_{\substack{g \in \ker\iota_* \\ g \neq \id }} \dist(\tilde x, g\tilde x),
  \end{displaymath}
  and the displacement of a hyperbolic element is at least its translation length,
  so $\inj(\widehat S_\rho)\geq\frac12\ell(\hat m)$.

  It remains to show $\ell(\hat m)\geq\min\{\delta_\rho,2\arcsinh1\}$.
  First, $\hat m$ is simple on $\widehat S_\rho$;  if $\ell(\hat m)<2\arcsinh1$,
  the collar lemma on the complete surface $\widehat S_\rho$ makes $\hat m$
  disjoint from each of its translates $g\hat m$, $g\in K_\rho\setminus\{1\}$,
  and no such $g$ preserves $\hat m$ (the curve $\hat m$ is compact and $K_\rho$ acts properly discontinuously,
  so the stabiliser of $\hat m$ is finite, hence trivial because $K_\rho$ is torsion-free), so $\hat m$ projects injectively to a simple closed geodesic
  $m$ of $(\widetilde S,s_\rho)$ of the same length which is trivial in
  $K_\rho$;  $m$ is essential and non-peripheral, being a closed geodesic, so
  it is a meridian of $(H,P)$ and $\ell(\hat m)=\ell_{s_\rho}(m)\geq\delta_\rho$.

  \proofpart{(2)}  Let $m$ be a meridian.  Its class lies in $\ker\iota_*$, so by part (1) its
  lift to $\widehat S_\rho$ is a closed curve with a closed geodesic
  representative of length $\ell_{s_\rho}(m)$. This representative is a closed
  rectifiable curve in $\IH^3$, geodesic in $\IH^3$ where it crosses the flat
  pieces of $\widehat S_\rho$ and turning, where it crosses the bending
  lamination, by at most the bending it crosses, in total by at most
  $i(t(\rho)\nu,m)$~\cite{epsteinCH}.  A closed curve in $\IH^3$ has total curvature at least $2\pi$.
\end{proof}

The main goal of the next result is an upper bound on pleating length, Equation~\eqref{eq:bending-length-bound}.
\begin{lem}\label{lem:injectivity_of_covers}
  Let $3\leq a\leq b\leq\infty$, let $\lambda\in(0,1)$ be irrational, and let
  $\rho_k\in\ms P^+_\lambda$. Suppose that there exists a bound $B$ satisfying
  \begin{equation}\label{eq:pl-upper}
    \ell_{s_{\rho_k}}(\nu)=d \PL (\rho_k)\leq B\quad\text{for all}\;k.
  \end{equation}
  Then there is $\delta>0$, depending only on $a$, $b$, $\lambda$ and $B$, such that
  \begin{equation}\label{eq:dome-inj}
    \inj\bigl(\partial \hconv(\Lambda(K_{\rho_k}))\bigr)\geq r_0:=\frac12\min\{\delta,1\}
    \quad\text{for all}\;k.
  \end{equation}

  Further,
  \begin{equation}\label{eq:bending-length-bound}
    d t(\rho_k)\PL (\rho_k)=\ell_{s_{\rho_k}}(t(\rho_k)\nu)\leq C\quad\text{for all}\;k
  \end{equation}
  where
  \begin{displaymath}
    C = 2d\Bigl(1-\frac{1}{a}-\frac{1}{b}\Bigr)\Biggl(S\log\Bigl(\frac{1}{r_0}\Bigr)+T\Biggr)
  \end{displaymath}
  for two universal constants $S$ and $T$. In particular, if $c>0$ and $\PL (\rho_k)\geq c/2$ for all $k$ then $t(\rho_k)\leq T_0:=2C/(dc)$ for all $k$.
\end{lem}
\begin{proof}
  Write $s_k=s_{\rho_k}$, $t_k=t(\rho_k)$. We first prove \eqref{eq:dome-inj}.
  Since pleating rays are nonempty by \zcref{lem:ray-nonempty} we can choose $\rho^\circ\in\ms P^+_\lambda$.
  If $t^\circ=t(\rho^\circ)$, then \zcref{lem:cusped-dome}(2) at $\rho^\circ$ gives
  \begin{displaymath}
    i(\nu,m)\geq\eta:=2\pi/t^\circ>0\quad\text{for every meridian}\;m.
  \end{displaymath}
  the meridians and the intersection numbers being
  topological.  For a meridian $m$, the collar theorem~\cite[Chapter~4]{buser} gives $m$ an embedded collar of width $w(\ell_{s_k}(m))$ in the finite-area surface
  $(\widetilde S,s_k)$, which every leaf of $\nu$ crossing $m$ traverses, so
  $\ell_{s_k}(m)\geq\delta$ with $\delta=2\arcsinh(1/\sinh(B/2\eta))$, uniformly in $k$ and $m$.
  The desired equation \eqref{eq:dome-inj} now follows from \zcref{lem:cusped-dome}(1).

  We now prove \eqref{eq:bending-length-bound}.
  By \cite[Theorem~1]{bridgemancanary05}, for a hyperbolic $3$-manifold
  $M$ with finitely generated non-abelian fundamental group whose convex hull
  boundary has injectivity radius at least $r_0\in(0,1]$, the length of the
  bending lamination of $\partial\CC(M)$ in its intrinsic metric is at most
  $\abs{\chi(\partial\CC(M))}(S\log(1/r_0)+T)$, with $S,T$ universal. Combining
  the three formulae \eqref{eq:dome-inj}, \eqref{eq:lifted-lengths}, and \eqref{eq:cusped-euler},
  we obtain the desired \eqref{eq:bending-length-bound} and the final statement bounding $ t_k $ is immediate.
\end{proof}

We now have dispensed with enough preliminaries to prove the main result of this section, a `strong closedness'
result for irrational pleating rays.
\begin{thm}\label{thm:irrational-closedness}
  Let $3\leq a\leq b\leq\infty$, let $\lambda\in(0,1)$ be irrational, and let
  $\rho_k\in\ms P^+_\lambda$ converge to $\rho_*\in\C$ with
  $\inf_k\PL (\rho_k)>0$ or $\sup_kt(\rho_k)<\infty$.  Then $\rho_*\in\mc R^{a,b}$, hence
  $\rho_*\in\ms P^+_\lambda$.
\end{thm}
\begin{proof}
  Fix a bounded set containing the $\rho_k$.  By \zcref{lem:farey_bound},
  which passes to the limit $L_\lambda=\PL $, there is $B$ satisfying \eqref{eq:pl-upper}, so \eqref{eq:dome-inj} holds
  by \zcref{lem:injectivity_of_covers}. If $\sup_kt(\rho_k)<\infty$ put $T_0=\sup_kt(\rho_k)$. Otherwise $\inf_k\PL (\rho_k)>0$ and, passing
  to a subsequence if necessary, $\PL (\rho_k)\to c>0$; discarding finitely many terms, $\PL (\rho_k)\geq c/2$ and so
  $t(\rho_k)\leq T_0$ for all $k$, with the constant $T_0$ of \zcref{lem:injectivity_of_covers}. Write $s_k=s_{\rho_k}$, $t_k=t(\rho_k)$, and $M_k=H_{\rho_k}$.

  On the four-cone sphere, $i(\gamma_{p/q},\gamma_{r/s})=2\abs{ps-qr}$, so the normalisation
  $i(\gamma_\infty,\mu)=1$ gives
  \begin{displaymath}
    i(\mu,\gamma_{p/q})=\abs{q\lambda-p},\quad
    i(\nu,\pi^*\gamma_{p/q})=d \abs{q\lambda-p}.
  \end{displaymath}
  Let $p/q$ and $p'/q'$ be two consecutive Farey convergents of $\lambda$, chosen
  so far along that $T_0 d \abs{q\lambda-p}$ and $T_0 d \abs{q'\lambda-p'}$ are
  less than $\epsilon_0$;  they are Farey neighbours, so $\gamma_{p/q}$ and
  $\gamma_{p'/q'}$ meet twice and cut $S$ into four discs each containing one
  cone point or puncture.  The preimage under $\pi$ of a disc containing a cone point
  is a union of branched discs, and that of a punctured disc is a
  union of $d$ disjoint once-punctured discs. Let $\mc F$ consist of
  the components of $\pi^*\gamma_{p/q}$ and the components of
  $\pi^*\gamma_{p'/q'}$, taken separately. These simple closed curves
  fill $\widetilde S$.

  Now for $u\in\mc F$ and every $k$,
  $i(u,t_k\nu)=t_k i(u,\nu)\leq T_0 d \abs{q\lambda-p}<\epsilon_0$ (or the
  same with $p'/q'$), so \eqref{eq:small-bending} applies:
  $\ell_{s_k}(u)\leq A_0(\ell_{M_k}(u)+1)$.  Each $u\in\mc F$ is a fixed
  non-trivial element of $N$, and $\rho_k\to\rho_*$, so $\ell_{M_k}(u)$ is
  bounded;  hence the $s_k$-lengths of the finite filling family $\mc F$ are
  bounded. This implies that $(s_k)$ lies in a compact subset of $\Teich(\widetilde S)$.
  Indeed, suppose not; then a subsequence would converge in Thurston's
  compactification to a projective measured lamination $[\xi]$ with
  $\ell_{s_k}(u)\to\infty$ for every simple closed curve $u$ with
  $i(u,\xi)>0$; but since $ \mc{F} $ is filling, we can take $ u \in \mc{F} $
  contradicting boundedness of $\ell_{s_k}(u)$ for such $ u $.

  Let $X_k$ be the conformal structure at infinity of $M_k$,
  the finite-area surface $\Omega/K_{\rho_k}$, marked by the homotopy inverse
  of the nearest point retraction $\partial_\infty M_k\to\partial\CC(M_k)$,
  which is a proper homotopy equivalence~\cite{bridgemancanary03} and so
  respects the punctures. Now Corollary~1.3 of~\cite{bridgemancanary13}
  states that, for an arbitrary hyperbolic $3$-manifold $M'$, if
  $\hat\nu>0$ is a lower bound for the injectivity radius of the boundary of
  the convex hull of the limit set, then the retraction admits a bounded homotopy
  to a $K(\hat\nu)$-quasiconformal map $\partial_\infty M'\to\partial\CC(M')$.
  With \eqref{eq:dome-inj},
  \begin{displaymath}
    d_{\Teich(\widetilde S)}(X_k,s_k)\leq\frac12\log K(r_0),
  \end{displaymath}
  so $(X_k)$ is precompact in $\Teich(\widetilde S)$ by the previous paragraph, and lies in the
  closed subset $\Teich(\widetilde S)^D=\Teich(S[a,b])$ of $D$-invariant
  structures, the Teichm\"uller space of the sphere with two cone points of
  order $a$ (two punctures when $a=\infty$) and two cone points of order $b$ (or two punctures when $b=\infty$).  By
  \zcref{thm:one-deformation-space},  the slice is
  the marked deformation space $\Teich(S[a,b])/\Mod_0$ of $\Gamma^{a,b}_{\rho_k}$,
  the point corresponding to $\rho_k$ being $X_k/D$ with the marking induced
  from $M_k$ (\zcref{prp:twist-kernel}), so $(\rho_k)$ lies in a compact
  subset of $\mc R^{a,b}$ and $\rho_*\in\mc R^{a,b}$. So
  $\pl(\rho_*)=\lambda$ by \zcref{thm:pl-continuity}, and $\rho_*\in U$ because $\pl\in\{0,1\}$ on the real rays.
\end{proof}

\begin{cor}\label{cor:boundary-end-length}
  Let $3\leq a\leq b\leq\infty$ and let $\lambda\in(0,1)$ be irrational.
  \begin{enumerate}
    \item If $\rho_k\in\ms P^+_\lambda$ converge to a point of $\partial\mc R^{a,b}$, then $\PL (\rho_k)\to0$ and
          $t(\rho_k)\to\infty$.
    \item On every bounded subset of $\ms P^+_\lambda$, $t(\rho)\PL (\rho)\leq C/d$ with $C$ as in
          \eqref{eq:bending-length-bound}; in particular $\PL (\rho)\leq C/(d t(\rho))$.
  \end{enumerate}
\end{cor}
\begin{proof}
  In part (1), $\PL (\rho_k)\to0$ is the contrapositive of \zcref{thm:irrational-closedness}.  If $t(\rho_k)$
  were bounded along a subsequence, \zcref{thm:irrational-closedness} applied to that subsequence
  would make $\rho_*$ interior.

  Part (2) is just a restatement of \zcref{lem:injectivity_of_covers}.
\end{proof}

\section{Admissible laminations and the Masur domain}
We will use the following definition from Kleineidam and Souto~\cite{kleineidamsouto03} following Masur~\cite{masur86handlebodies} and Otal~\cite{otal-thesis}.
\begin{defn}
  Recall that if $S$ is a compressible surface in a $3$-manifold $M$, then a \df{meridian} is an essential simple closed curve on $S$ which is homotopically trivial
  in $M$ (and hence bounds a compression disc). The set of projective classes of weighted multicurves of
  meridians in $ \PML(S) $ will be denoted $ \mc{M} $ and its closure in $ \PML(S) $ by $ \mc{M}' $. It is possible to characterise
  the support of laminations in $ \mc{M}' $, see~\cite[Lemma~3.1]{kleineidamsouto03}.

  Restrict to the case that $M$ is a hyperbolic compression body with compression end $S$. The compression body is called \df{small}~\cite[\S 2.2]{kleineidamsouto03} if there is a properly
  embedded essential disc $ (D, \partial D) \subset (M,S) $ such that $ M \setminus D $ is either a thickened surface or a union of two thickened surfaces. Now the
  \df{Masur domain}~\cite[Definition~3.2]{kleineidamsouto03} $ \mc{O}(S) $ of $ S $ is defined in the following way:
  \begin{itemize}
    \item If $M$ is not small, then
          \begin{displaymath}
            \mc{O}(S) = \{ \alpha \in \PML(S) : i(\alpha,\omega) > 0\; \text{for all}\; \omega \in \mc{M}' \}.
          \end{displaymath}
    \item If $M$ is small, then say $ \omega \in \PML(S) $ is \df{$\mc{M}'$-parallel} if there exists $ \omega' \in \mc{M}' $ with $ i(\omega,\omega') =0 $. Then
          \begin{displaymath}
            \mc{O}(S) = \{ \alpha \in \PML(S) : i(\alpha,\omega) > 0\; \text{for all}\;\mc{M}'\text{-parallel}\; \omega \in \PML(S) \}.
          \end{displaymath}
  \end{itemize}
  The \df{parabolic Masur domain}~\cite[Definition~3.11]{kleineidamsouto03} $ \mc{O}_P(S) $ is the set of laminations in $ \mc{O}(S) $ which have positive intersection
  with all simple closed curves on $S$ represented by parabolic elements of the holonomy group of $M$.
\end{defn}

We now return to the specific setting that we introduced in \zcref{sec:closedness_finite} above. Briefly, let
$ \widetilde{S} $ be the convex core boundary of $H_\rho$ and let $\pi:\widetilde S\to S[a,b]$
be the induced branched covering. For a measured lamination $\mu$ on $S[a,b]$ write $\widetilde\mu=\pi^{-1}(\mu)$,
with the transferred transverse measure. The lift is continuous for the weak
topology, positively homogeneous and linear on measures on a fixed lamination.
For each irrational $s\in\R/2\Z$ choose a real representative and put
$\nu_s=\widetilde\mu_s$, where $\mu_s$ has that slope.

\begin{lem}\label{lem:lift-fills}
  Let $s\in \R/2\Z $ be irrational. Every complementary region of
  $\nu_s$ in $\widetilde S$ is a disc, or a once-punctured disc
  over a point of infinite order; in particular $\nu_s$ is
  arational. Moreover $i(\nu_s,c)>0$ for every essential simple closed curve $c$ on $\widetilde S$, that is every non-trivial non-peripheral one; hence
  $i(\nu_s,\partial E)>0$ for every essential disc and every essential annulus $E$ in the cover whose
  boundary lies in the free surface $\widetilde S$ (recall, if $X$ or $ Y_\rho$ is parabolic then $\widetilde S$ is not the whole boundary of
  $H$).
\end{lem}
\begin{proof}
  The complementary regions of $\mu_s$ in $S[a,b]$ are four once-marked
  discs, one about each marked point. The preimage of such a region is a cyclic
  branched cover of a disc branched over its centre, hence a disc, when the
  order is finite, and a once-punctured disc when it is infinite. This gives the
  first assertion.

  For the second, let $c$ be essential with $i(\nu_s,c)=0$ and realise both geodesically, so
  $\nu_s\inter c=\emptyset$. If $\pi(c)$ met $\mu_s$ at a point $z$, a preimage of $z$ lying on $c$
  would belong to $\pi^{-1}(\mu_s)=\nu_s$, contradicting disjointness. So $\pi(c)$ lies in a
  complementary once-marked disc and its class in $\pi_1^{\orb}(S[a,b])$ is a power of the corresponding cone generator
  $u$. Now $\pi_1(\widetilde S)$ is the kernel of $\pi_1^{\orb}(S[a,b])\to D$, and $u$ maps to a generator of its factor,
  so the only power of $u$ in $\pi_1(\widetilde S)$ is trivial when the order is finite; when it is infinite, $c$ is
  peripheral. Either way $c$ is not essential.
\end{proof}

\begin{lem}\label{lem:lift-minimal}
  For irrational $s$ the support of $\nu_s$ is a minimal lamination without
  closed leaves;  so every non-zero measured lamination supported in
  $\abs{\nu_s}$ has support $\abs{\nu_s}$.
\end{lem}
\begin{proof}
  The support of a compactly supported measured lamination is a finite union
  of minimal components and closed leaves;  there are no closed leaves,
  since $\nu_s$ is arational (\zcref{lem:lift-fills}).  If $\nu^1\neq\nu^2$ were
  minimal components, let $Y$ be the essential subsurface filled by $\nu^2$.
  Every other minimal component misses $\partial Y$. Indeed a leaf crossing
  into $Y$ must enter a crown of $\nu^2$. In a lift of the crown it cannot
  cross the same boundary line twice, nor can it cross a side of $\nu^2$.
  Its forward endpoint is therefore an ideal vertex or an endpoint of the
  boundary line. Its closure then contains a leaf of $\nu^2$ or the boundary
  geodesic, both impossible. Nor can a different minimal component lie
  entirely in an ideal polygon or crown. Thus $Y$ is proper and an essential
  boundary curve misses $\abs{\nu_s}$, contrary to \zcref{lem:lift-fills}.
\end{proof}

The twist $T_\delta$ and the reflection of \zcref{lem:fuchsian_involution}
act on slopes by $s\mapsto s+2$ and $s\mapsto-s$. Both extend over the core
and induce the trivial outer automorphism of $G$. They lift to the fixed
cover, preserving meridians and peripheral classes, hence also the parabolic
Masur domain. For \zcref{prp:masur-admissible} we may therefore take
$0<s<1$. Fix such an irrational $s$ and choose $\rho^\circ\in\ms P_s^+$
by \zcref{lem:irrational-first-properties}, and on the fixed cover write $M^\circ=\IH^3/\varphi_{\rho^\circ}(N)$ and $\Sigma^\circ$ for the free boundary of its convex core, with
its intrinsic hyperbolic metric: a finite-area surface identified with $\widetilde S$ by the marking
(\zcref{thm:pl-continuity}), whose bending measure is $t^\circ\nu_s$ with $t^\circ>0$. For an infinite order its
support is compact (\zcref{lem:compact-pleating}).

\begin{lem}\label{lem:straight-realisation}
  Every leaf of $\abs{\nu_s}$, and every complete geodesic of $\Sigma^\circ$ which is diagonal in a
  complementary region of $\abs{\nu_s}$ is carried by the pleating map to a geodesic of
  $\IH^3$, isometrically for the intrinsic metric.
\end{lem}
\begin{proof}
  Bending lines are ambient geodesics.  The complement of the support of the
  bending measure consists of flat pieces, so each complementary region of
  $\abs{\nu_s}$---an ideal polygon or a once-punctured ideal polygon
  (\zcref{lem:lift-fills})---lies in one totally geodesic plane, and its
  intrinsic geodesics, the diagonals in particular, are ambient geodesics.
  This includes the diagonals of the lifted polygons which are not lifts of
  diagonals downstairs.
\end{proof}

\begin{prp}\label{prp:masur-admissible}
  For every irrational $s\in \R/2\Z $ the lamination $\nu_s$ is filling and
  arational, and the projective class of $\nu_s$ lies in the parabolic Masur domain.
\end{prp}
\begin{proof}
  Filling and arationality are \zcref{lem:lift-fills}, and so is the condition which distinguishes the parabolic Masur domain,
  positive intersection number with every essential simple closed curve represented by a parabolic element; it remains to
  show that $[\nu_s]$ lies in the Masur domain.  If $[\nu_s]$ were not in
  the Masur domain, the alternative of~\cite[Lemma~6.1]{namazi2012nonrealizability} for the filling lamination
  $\nu_s$ would give meridians $m_j\subset\widetilde S$ converging in
  $\ms{PML}(\widetilde S)$ to a measured lamination with the support of $\nu_s$.
  Realise them as geodesics of $\Sigma^\circ$.  Simple closed geodesics of a
  finite-area surface avoid its standard cusp neighbourhoods, so the $m_j$ lie
  in a fixed compact part of $\Sigma^\circ$, and after passing to a subsequence
  they converge in the Hausdorff topology to a geodesic lamination $L$, with
  $\abs{\nu_s}\subseteq L$ by weak convergence.  Every other leaf of $L$ lies in a
  complementary region of $\abs{\nu_s}$ and, by compactness, does not run into a
  cusp, so it is a diagonal.  By \zcref{lem:straight-realisation} the pleating
  map carries every leaf of $L$ isometrically onto a geodesic of $\IH^3$:  the
  whole Hausdorff completion is realised, not only its measured part.

  Hausdorff convergence of geodesic laminations in a compact part of $\Sigma^\circ$ implies convergence of tangent
  directions---a contrary subsequential tangent would produce a geodesic segment in $L$ crossing a leaf of $L$---so for
  every $R$ and $\epsilon>0$ there is $j_0$ such that for $j\geq j_0$ every subarc of $m_j$ of length $R$ is
  $\epsilon$-close, with its arclength parametrisation, to a segment of a leaf of $L$. The pleating map is $1$-Lipschitz
  and isometric on the leaves of $L$, so each lift of such a subarc to $\IH^3$ is $\epsilon$-close to a geodesic segment
  of length $R$. For $R$ large and $\epsilon$ small these lifted paths are uniform local quasi-geodesics, hence global
  quasi-geodesics. But $m_j$ is a meridian, so it lifts to a closed curve on the convex hull boundary in $\IH^3$, of length
  tending to infinity, and a closed curve is not a quasi-geodesic of length larger than a constant depending only on the
  quasi-geodesic constants. This contradiction proves the proposition.
\end{proof}

\section{Bonahon's shear-bend coordinates}
Fix a surface $S$ of finite type with a complete finite-area metric, and fix a maximal geodesic lamination $ \mu $
on $ S $. A homomorphism $\psi:\pi_1(S)\to\PSL(2,\C)$ is a \df[realisation (of pleated surface)]{realisation} of
$ \mu $ if there is a $\psi$-equivariant pleated surface $\tilde f:\IH^2\to\IH^3$ (totally
geodesic on the complement of the lift of $\mu$, isometric on its
leaves) with pleating locus contained in $\mu$. Write $\mc R(\mu)$ for the set
of conjugacy classes of such realisations, and write $ \mc{R}_c(\mu) $ for the subset where all peripheral elements of $ \pi_1(S) $
are sent to parabolic elements.

We will need some results from Bonahon's theory of shear-bend coordinates~\cite{bonahon96} in
this general setting.

Let $ \mc H_c(\mu,\R) $ and $\mc H_c(\mu;\R/2\pi\Z)$ be the spaces of transverse cocycles valued in $\R$ and $ \IS^1$
respectively which satisfy the following additional \df{cusp condition}: the integral of the cocycle around any puncture
is zero.

Both these cocycle spaces have the same dimension as the Teichm\"uller space of the
punctured surface. A pleated surface $f:\IH^2\to\IH^3$, equivariant for a homomorphism $\psi$ of the surface group and
realising $\mu$, is now required to have complete finite-area pull-back metric; its bending cocycle then lies
in $\mc H_c(\mu;\R/2\pi\Z)$ when the peripheral holonomy is parabolic, by the following computation, which we
shall use directly. Normalise the fixed point of the peripheral element $\psi(g)$ at $\infty$; the plaques of
$\mu$ meeting the cusp are mapped to ideal triangles with a vertex at $\infty$, regions of vertical planes
bounded by two vertical lines and a semicircle, and a horocyclic loop about the cusp is mapped to a broken line in a
horizontal plane, straight in each plaque, which runs from a point $x$ to $\psi(g)x$ with final direction the
$\psi(g)$-image of its initial direction, so that its total turning---the bending integrated around the cusp---is a
multiple of $2\pi$ when $\psi(g)$ is a translation.

Bonahon states~\cite[\S12.3]{bonahon96} that with these conventions, his general shear-bend results extend to the surface $S$.
We collect in the precise statements which we will use in the following proposition.

\begin{prp}[Bonahon's shear-bend coordinates]\label{hyp:bonahon}\leavevmode
  \begin{enumerate}
    \item[(B1)]  The pleated surface realising $\mu$ for $[\psi]\in\mc R_c(\mu)$
          is unique up to the marked reparametrisation of \cite[Lemma~29]{bonahon96},
          $\mc R_c(\mu)$ is open in the space of conjugacy classes of
          homomorphisms with parabolic peripheral holonomy
          \cite[Lemma~30]{bonahon96}, and the pleated
          surface depends continuously on $\psi$, uniformly on compact subsets of
          $\IH^2$~\cite[p.~288]{bonahon96}.
    \item[(B2)]  The shear-bend cocycle $\sigma_\psi+i\beta_\psi\in\mc H_c(\mu;\C/2\pi i\Z)$
          is a biholomorphic coordinate on $\mc R_c(\mu)$
          \cite[Theorem~31]{bonahon96}.
    \item[(B3)]  For $\alpha\in\mc H_c(\mu;\R)$ the length $\ell_\psi(\alpha)$
          and the rotation number are defined, the change of the rotation number
          along a path in $\mc R_c(\mu)$ is $\tau(\alpha,\Delta\beta)$
          \cite[Theorem~35]{bonahon96}, and their differentials combine
          to a closed holomorphic $1$-form~\cite[p.~292]{bonahon96}.
  \end{enumerate}
\end{prp}

We also require the following convergence result.
\begin{lem}\label{lem:realised-length-continuity}
  Let $(\Sigma,m)$ be a complete hyperbolic surface of finite area, let
  $\psi:\pi_1(\Sigma)\to\PSL(2,\C)$ be a homomorphism, and let
  $f:\widetilde\Sigma\to\IH^3$ be a $\psi$-equivariant pleated surface
  with pull-back metric $m$.

  Suppose that weighted simple closed multicurves $\alpha_n$ converge
  to $\alpha$ in $\ML(\Sigma)$, that their supports stay in a fixed
  compact subset, and that their supports converge in the Hausdorff
  topology to a geodesic lamination, every leaf of which is
  mapped geodesically by $f$.  If
  \[
    \ell^{\mathrm{amb}}_\psi\Big(\sum_j t_j\gamma_j\Big)
    =\sum_jt_j \ell_{\IH^3}(\psi(\gamma_j))
  \]
  denotes the weighted sum of ambient translation lengths, then
  \[
    \ell^{\mathrm{amb}}_\psi(\alpha_n)\longrightarrow\ell_m(\alpha).
  \]
  Moreover let $f':\widetilde\Sigma\to\IH^3$ be a second $\psi$-equivariant pleated surface, with pull-back metric $m'$, let $L$ be a
  compactly supported geodesic lamination of $(\Sigma,m)$ and let $L'$ be the geodesic lamination of $(\Sigma,m')$ isotopic to $L$.
  If $f$ maps every leaf of $L$ geodesically and $f'$ maps every leaf of $L'$ geodesically, then $f$ and $f'$ map corresponding
  lifted leaves of $L$ and $L'$ onto the same geodesic of $\IH^3$.
\end{lem}
\begin{proof}
  Fix $T>5$.  Hausdorff convergence of geodesic laminations in a compact
  part of a hyperbolic surface also gives convergence of their tangent
  lines.  The unit tangent bundle over the limiting lamination is compact.
  Consequently, uniformly over all starting points and components of
  $\alpha_n$, the $f$-image of a segment of length $2T$ converges, as
  $n\to\infty$, to a parametrised geodesic segment of length $2T$.
  Here one lifts the starting points into finitely many compact flow
  boxes; equivariance removes the choice of lift, and continuity of $f$
  on compact sets gives the assertion.  Thus for all sufficiently large
  $n$, the images $v_j=f(c(jT))$ along any lifted component $c$ satisfy
  \[
    d(v_j,v_{j+1})\geq T-1,\quad
    \angle(v_{j-1},v_j,v_{j+1})\geq5\pi/6.
  \]

  For completeness, a polygonal chain with steps at least $4$ and these angles satisfies
  \[
    d(v_0,v_k)\geq\sum_{j=0}^{k-1}d(v_j,v_{j+1})-(k-1)\log4.
  \]
  Indeed, inductively the angle at $v_j$ between the segments to $v_0$ and to $v_{j-1}$ is at most $\pi/6$. The next
  hinge therefore has angle at least $2\pi/3$. For its side lengths $a,b,c$, with $c$ opposite the hinge, the hyperbolic
  cosine rule gives $\cosh c\geq\cosh a\cosh b\geq e^{a+b}/4$, hence $c\geq a+b-\log4$. The sine rule then gives, at the
  new endpoint, an acute angle whose sine is at most $4e^{-b}/(1-e^{-2c})<1/2$; here $a,b\geq4$. The angle is therefore
  at most $\pi/6$, which closes the induction.

  Apply this to arbitrarily many periods of a lifted closed geodesic $\gamma$. A final segment of length less than $T$
  contributes only a bounded error. Dividing by the number of periods, and using that stable displacement of an isometry
  of $\IH^3$ is its translation length, gives
  \[
    \left(1-\frac{1+\log4}{T}\right)\ell_m(\gamma)
    \leq\ell_{\IH^3}(\psi(\gamma))\leq\ell_m(\gamma).
  \]
  The upper bound follows because a pleated map is $1$-Lipschitz. The lower bound is uniform over the components of
  $\alpha_n$, so it persists after multiplying by their weights and summing. Intrinsic hyperbolic length is continuous on
  $\ML(\Sigma)$; first let $n\to\infty$, then $T\to\infty$, to obtain the asserted limit.

  For the last assertion, identify two marked metrics by a map isotopic to the identity and straighten the leaves. Lifts
  of corresponding leaves stay at bounded distance in the two surface metrics. In the cusped case this comparison takes
  place over a compact neighbourhood of the supports. Two maps equivariant for the same $\psi$ are at bounded distance
  there, since their pointwise distance descends to that compact set. As pleated maps are $1$-Lipschitz, the two geodesic
  images of a corresponding leaf have finite Hausdorff distance in $\IH^3$, and hence are the same geodesic. This
  argument, like the length estimate, does not use injectivity of $\psi$.
\end{proof}

\section{Pleating rays are real-analytic manifolds}
In this section we will prove that irrational pleating rays are smooth analytic curves.
The bulk of this section is devoted to a proof of the following `local analyticity' theorem:
\begin{thm}\label{thm:local-real-locus}
  Let $3\leq a\leq b\leq\infty$, let $\lambda\in(0,1)$ be irrational, and let
  $\rho_0\in\ms P^+_\lambda$.  There is a disc $\mc N\subset U$ about $\rho_0$
  with
  \[
    \ms P^+_\lambda\inter\mc N=\{\rho\in\mc N:\Im L_\lambda(\rho)=0\}.
  \]
\end{thm}

From \zcref{thm:local-real-locus}, we can deduce the global result.
\begin{thm}\label{thm:irrational-arcs}
  Let $3\leq a\leq b\leq\infty$ and let $\lambda\in(0,1)$ be irrational.  Then:
  \begin{enumerate}
    \item $\ms P^+_\lambda$ is a union of connected components of the real
          locus $\{\rho\in U:\Im L_\lambda(\rho)=0\}$;
    \item $\ms P^+_\lambda$ is a properly embedded real-analytic arc in $U$
          containing no critical point of $L_\lambda$, along which $L_\lambda=\PL $ is
          strictly monotone;  one end goes to $\infty$, with $\PL \to\infty$, and the
          other accumulates on $\partial\mc R^{a,b}\inter\overline{\IH^+}$, with
          $\PL \to0$;
    \item $\partial_U A_\lambda=\partial_U B_\lambda=\ms P^+_\lambda$.
  \end{enumerate}
\end{thm}
\begin{proof}
  \proofpart{(1)}  $\ms P^+_\lambda$ is contained in the real locus $\mc G_\lambda$
  (\zcref{thm:irrational-length}), open in it (\zcref{thm:local-real-locus}) and
  closed in $U$ (\zcref{lem:irrational-first-properties}(1)).

  \proofpart{(2)}  $\mc G_\lambda$ is the zero set of a non-constant harmonic function on $U$:  a
  closed, locally finite graph whose edges are real-analytic arcs, whose
  vertices are the critical points of $L_\lambda$ on $\mc G_\lambda$, a critical point of
  order $n-1$ having degree $2n$, and which has no vertex of degree one.  So
  $\ms P^+_\lambda$, a union of its components, is such a graph too, with
  empty interior.  $U\setminus\ms P^+_\lambda=A_\lambda\sqcup B_\lambda$ has
  exactly two components (\zcref{lem:irrational-first-properties}(2)), both
  unbounded, each containing rational rays.  $\ms P^+_\lambda$ contains no
  cycle:  a cycle bounds a disc in $U$, and a component of
  $U\setminus\ms P^+_\lambda$ meeting that disc lies in it, hence is bounded.
  So each component $\mc T$ of $\ms P^+_\lambda$ is a tree without leaves,
  properly embedded in $U$.  If $\mc T$ had a vertex $v$, of degree $\geq4$, two
  of the branches at $v$ would contain a properly embedded arc $\alpha$
  through $v$, which separates $U$ into two components, and a third branch a
  proper ray $\beta$ from $v$ into one of them, which it separates again;
  each of the three components of $U\setminus(\alpha\union\beta)$ meets
  $U\setminus\ms P^+_\lambda$, so $U\setminus\ms P^+_\lambda$ would have at
  least three components.  The same count shows that $\ms P^+_\lambda$ has
  only one component, a leafless tree without vertices, with exactly two
  ends:  a properly embedded real-analytic arc containing no critical point
  of $L_\lambda$.  Along it $L_\lambda$ is real with non-vanishing derivative,
  so $L_\lambda=\PL $ is strictly monotone.  Its ends accumulate on
  $\partial U\union\{\infty\}$, and not on the real rays, where $\pl\in\{0,1\}$
  and $\pl$ is continuous;  $\ms P^+_\lambda$ is unbounded
  (\zcref{lem:irrational-first-properties}(1)), so one end goes to $\infty$,
  where $\PL \to\infty$ by \zcref{lem:uniform-growth};  by monotonicity the other
  end cannot also go to $\infty$, so it accumulates on
  $\partial\mc R^{a,b}\inter\overline{\IH^+}$, and $\PL $ decreases along it to
  $c_\lambda:=\inf_{\ms P^+_\lambda}\PL $.

  Finally $c_\lambda=0$: if $c_\lambda>0$, the boundary end is bounded (\zcref{lem:uniform-growth}, $\PL $ being bounded
  along it), so it has a limit point $\rho_*\in\partial\mc R^{a,b}$ approached with $\PL \geq c_\lambda$, against
  \zcref{thm:irrational-closedness}.

  \proofpart{(3)}  The arc has $A_\lambda$ on one side and $B_\lambda$ on the other.
\end{proof}

As promised, the remainder of this section is devoted to a proof of \zcref{thm:local-real-locus} which concludes in \zcref{lem:analytic_step_5}.
We continue to use the various covers which we introduced in \zcref{sec:closedness_finite}. To briefly recap these, $N\trianglelefteq G=\Z_a*\Z_b$ is the
torsion-free normal subgroup of \zcref{lem:jordan-cover}, and $K_\rho$ is the image of $N$ in $\Gamma^{a,b}_\rho$.
If $ C_\rho = \hconv\Lambda(\Gamma^{a,b}_\rho)$ then $\widetilde S=\partial C_\rho/K_\rho$
is a complete finite-area surface without cone singularities and which covers $S$ via the degree $d$ projection $\pi$.
The homomorphism $\iota_*:\pi_1(\widetilde S)\twoheadrightarrow N$ induced by inclusion $ \widetilde{S} \to \IH^3/K_\rho$
gives the aparabolic cover $\widehat S=\IH^2/\ker\iota_*$, which for $\rho\in\ms P^+_\lambda$ is the dome $\partial C_\rho$ (\zcref{lem:cusped-dome}).
For $h\in N$ we write $\rho(h)$ for the image $\varphi_\rho(h)$ of $h$ in $K_\rho$, and $\psi_\rho=\rho\circ\iota_*:\pi_1(\widetilde S)\to\PSL(2,\C)$.

\begin{defn}\label{defn:hat_lambda}
  If $\mu$ is the measured lamination of slope $\lambda$ with
  $i(\gamma_\infty,\mu)=1 $ then $\tilde\mu=\pi^*\mu$ is compactly supported,
  with complementary regions the ideal polygons $\Pi$, namely $2d/a$ ideal $a$-gons if $a<\infty$ and $2d/b$ ideal $b$-gons
  if $b<\infty$, each invariant under an element of $D$ of
  order $a$, respectively $b$, permuting the vertices of $\Pi$ cyclically, and the once-punctured monogons $R$, one about each puncture. Cutting a
  once-punctured monogon along the geodesic $\delta_R$ from its ideal vertex into the puncture leaves a region of area
  $\pi$ with three ideal vertices, an ideal triangle; in the universal cover, $R$ is an ideal triangle $(e_1,e_2,\xi)$
  with the sides $e_1\xi$ and $e_2\xi$ identified by the parabolic deck transformation $g_R$ fixing $\xi$ and sending
  $e_1$ to $e_2$, the side $e_1e_2$ being the boundary leaf. In each polygon $\Pi$ with at least four sides
  choose diagonals which cut $\Pi$ into ideal triangles (no such choice is $D$-invariant). We fix the maximal lamination
  \[
    \hat\lambda=\abs{\tilde\mu} \union \{\text{the chosen diagonals of the}\; \Pi\} \union \{\delta_R\},
  \]
  which has exactly one leaf entering each cusp, so that a loop about a puncture meets $\hat\lambda$ once, on $\delta_R$.
\end{defn}

When $ a $ and $ b $ are both finite, the set $ \{\delta_R\} $ is empty and the surface $\widetilde S$ is closed; the second paragraph of the proof of
\zcref{lem:analytic_step_2} and the arguments about deep points in the proofs of
\zcref{lem:subclaim_5b,lem:subclaim_5c,lem:subclaim_5d} are then not needed.

\begin{lem}\label{lem:analytic_step_1}
  Let $3\leq a\leq b\leq\infty$, let $\lambda\in(0,1)$ be irrational, and let
  $\rho_0\in\ms P^+_\lambda$. Let $ \mu $ and $ \hat{\lambda} $ be as defined in \zcref{defn:hat_lambda}.

  There exists a disc $ \mc{N}_1 \subset U $ about $ \rho_0 $
  with  $[\psi_\rho]\in\mc R_c(\hat\lambda)$ for all $\rho\in\mc N_1$.
  Further, for $ \rho \in \mc{N}_1 $ let $f_\rho:\IH^2\to\IH^3$ be the pleated surface. Then
  $ f_\rho $ descends to an $N$-equivariant map $\hat f_\rho:\widehat S\to\IH^3$, with
  $\hat f_{\rho_0}$ the inclusion of $\partial C_{\rho_0}$
\end{lem}
\begin{proof}
  Every $\psi_\rho=\rho\circ\iota_*$, $\rho\in U$, has
  parabolic peripheral holonomy.  At $\rho_0$ the
  dome $\partial C_{\rho_0}$ realises $\hat\lambda$:  it is bent along
  $t_0\tilde\mu$, flat on the polygons $\Pi$, and flat on the regions $R$,
  whose lifts are, by the proof of \zcref{lem:compact-pleating}, the regions of
  vertical planes above a $\langle\rho_0(g_R)\rangle$-invariant chain of
  semicircles, in which the lifts of $\delta_R$ are vertical geodesics;  its
  pull-back metric is $s_{\rho_0}$, complete of finite area.  So
  $[\psi_{\rho_0}]\in\mc R_c(\hat\lambda)$, and \zcref{hyp:bonahon}(B1) gives the disc $\mc N_1$,
  the pleated surfaces $f_\rho$, $\rho\in\mc N_1$, and their descents
  $\hat f_\rho:\widehat S\to\IH^3$, $N$-equivariant, with $\hat f_{\rho_0}$ the
  inclusion of $\partial C_{\rho_0}$.
\end{proof}

From here to the end of this section, for $\rho\in\mc N_1$ the symbol $\beta_\rho$ denotes the bending cocycle in
$\mc H_c(\hat\lambda;\R/2\pi\Z)$ of the pleated surface $f_\rho$ of \zcref{lem:analytic_step_1}, and no longer the bending measure of
$\partial\ms C(\Gamma^{a,b}_\rho)$; for $\rho=\rho_0$ this cocycle is the class of $t(\rho_0)\tilde\mu$ modulo $2\pi$.
\begin{lem}\label{lem:analytic_step_2}
  Let $3\leq a\leq b\leq\infty$, let $\lambda\in(0,1)$ be irrational, and let
  $\rho_0\in\ms P^+_\lambda$. Let $ \mu $ and $ \hat{\lambda} $ be as defined in \zcref{defn:hat_lambda}.

  There exists a disc $ \mc{N}_2 \subset U $ about $ \rho_0 $, contained within the disc $ \mc{N}_1 $
  of \zcref{lem:analytic_step_1}, such that for every $\rho\in\mc N_2$:
  \begin{enumerate}
    \item $\beta_\rho$ vanishes on the diagonals of $ \hat\lambda $ and on the $\delta_R$ and is $D$-invariant;
    \item $f_\rho$ maps every component of the preimage in $\IH^2$ of a complementary region of $\abs{\tilde\mu}$ isometrically, for the
          pull-back metric of $f_\rho$, onto a convex subset of a totally geodesic plane of $\IH^3$;
    \item $\beta_\rho\equiv t(\rho_0)\tilde\mu+\Delta\beta_\rho\pmod{2\pi}$, where $\rho\mapsto\Delta\beta_\rho$ is a continuous map from
          $\mc N_2$ to the space $V\subset\mc H_c(\hat\lambda;\R)$ of $D$-invariant transverse cocycles supported on $\abs{\tilde\mu}$,
          with $\Delta\beta_{\rho_0}=0$, and $\dim V=2$.
  \end{enumerate}
\end{lem}
\begin{proof}
  Since $\abs{\tilde\mu}$ is compactly supported,
  the final assertion of \zcref{lem:realised-length-continuity}
  applies on a compact neighbourhood of its support. Compare a realisation with its transforms under the
  orbifold group $\widehat G=\pi_1^{\mathrm{\orb}}(S)$, acting on
  $\IH^3$ through its quotient $G$.  Corresponding geodesic images agree, so
  the realised leaves and their endpoints are equivariant for
  that group.  Write $e^\pm(\ell,\rho)$ for the endpoints of a
  realised leaf and $e(v)$ for the image of an ideal vertex.
  The latter is well defined: asymptotic sides have images with
  the same endpoint, since the pleated map is $1$-Lipschitz.
  The endpoints lie in $\Lambda(\Gamma^{a,b}_\rho)$,
  because the images of these leaves stay at bounded distance from
  a $K_\rho$-orbit (this uses compact support).
  The images of the vertices of each polygon $\Pi$ therefore form
  a cyclic orbit of the corresponding stabiliser, of order
  $a$ or $b$ as appropriate. With axis endpoints $0,\infty$ each orbit
  lies on a circle centred at $0$. At $\rho_0$ the vertices are distinct.
  After shrinking to $\mc N_2\subseteq\mc N_1$, their cyclic order persists,
  and each triangulation maps onto the flat convex ideal polygon they span.

  For a once-punctured monogon $R$ with lift the triangle $(e_1,e_2,\xi)$ and deck transformation $g=g_R$: the limit of
  $f_\rho$ along $\delta_R$ into the cusp is fixed by the parabolic $\psi_\rho(g)$, since $f_\rho$ is $1$-Lipschitz for
  the pull-back metric and the displacement of $g$ tends to $0$ up the cusp, so it is the fixed point $\xi_\rho$ of
  $\psi_\rho(g)$, and $f_\rho$ maps the triangle onto the ideal triangle $\Delta=(e(e_1),e(e_2),\xi_\rho)$ with
  $e(e_2)=\psi_\rho(g)e(e_1)$. Normalise $\xi_\rho=\infty$ and $\psi_\rho(g)(z)=z+w$: the triangles
  $\psi_\rho(g)^n\Delta=(e(e_1)+nw,e(e_1)+(n+1)w,\infty)$ all lie in the vertical plane $P_R$ over the line $e(e_1)+\R w$,
  and they tile the region of $P_R$ above the chain of semicircles joining consecutive points $e(e_1)+nw$, which is
  convex in $P_R$. So $f_\rho$ maps the universal cover of $R$ (the union of the $g^n$-translates of the triangle, which
  is the component of the preimage of $R$ in $\widehat S$, since $\pi_1(R)\inter\ker\iota_*=1$) isometrically onto this
  region, with zero bending along $\delta_R$, and $\hat f_\rho$ restricted to this component is an isometric embedding
  for the pull-back metric. Precompose $f_\rho$ by a lift of a deck
  transformation in $D$ and postcompose by the inverse of the corresponding
  ambient isometry. The result still has holonomy $\psi_\rho$ and realises
  $\hat\lambda$, since every diagonal of a flat polygon is realised and the
  cusp leaf is canonical. By \zcref{hyp:bonahon}(B1) it agrees with $f_\rho$
  up to marked reparametrisation. Thus the bending cocycle on
  $\abs{\tilde\mu}$ is $D$-invariant.

  Now $ \beta_\rho $ lies in the image of the subspace
  $V\subset\mc H_c(\hat\lambda;\R)$ of $D$-invariant cocycles supported on $\abs{\tilde\mu}$, which is the space of transverse
  cocycles of the lamination $\abs{\mu}$ on the four-marked sphere. ($V$ lies in $ \mc H_c $ and not merely in $ \mc H $ since a loop about a puncture meets $\hat\lambda$ only on
  $\delta_R$.) By Bonahon's formula~\cite[p.~294]{bonahon96}, $\dim\mc H(\abs{\mu};\R)=\abs{\chi(\abs{\mu})}+n_o(\abs{\mu})$ with $n_o$ the number of transversely orientable components;
  a train track carrying $\abs{\mu}$ has four monogon complementary regions, so $\chi=-2$, and a
  lamination with a monogon complementary region is not transversely orientable: $\dim V=2$. $V$ contains $\tilde\mu$ and
  is cut out by integral linear conditions, so a continuous lift of a path in the image of $V$ in $\mc H_c(\hat\lambda;\R/2\pi\Z)$ starting at $0$ stays in $V$.
  We write $\Delta\beta_\rho\in V$ for the lift of $\beta_\rho-\beta_{\rho_0}$ which is continuous in $\rho$ with $\Delta\beta_{\rho_0}=0$;
  since $\beta_{\rho_0}\equiv t(\rho_0)\tilde\mu$ modulo $2\pi$, this is (3).
\end{proof}

\begin{lem}\label{lem:analytic_step_3}
  Let $3\leq a\leq b\leq\infty$, let $\lambda\in(0,1)$ be irrational, and let
  $\rho_0\in\ms P^+_\lambda$. Let $ \mu $ and $ \hat{\lambda} $ be as defined in \zcref{defn:hat_lambda}.

  Let $\tau$ be the Thurston symplectic form on $\mc H(\hat\lambda;\R)$.  In the region $\mc N_2 $ defined in \zcref{lem:analytic_step_2},
  \begin{equation}\label{eq:rot-formula}
    d\cdot\Im L_\lambda(\rho)=\tau(\tilde\mu,\Delta\beta_\rho).
  \end{equation}
\end{lem}

\begin{proof}
  Use \zcref{hyp:bonahon}(B3) with $\alpha=\tilde\mu\in V\subset\mc H_c(\hat\lambda;\R)$ and \zcref{lem:realised-length-continuity}.  The simple closed geodesics
  $\pi^*\gamma_{r_n}$ stay outside fixed sufficiently small cusp
  neighbourhoods.  Indeed, in a lift of a cusp normalised by
  $z\mapsto z+1$, a semicircular geodesic reaching height greater
  than $1/2$ intersects its unit translate, which is impossible for
  a lift of a simple closed geodesic.  Their supports therefore
  stay in a fixed compact part of the surface.  Every Hausdorff
  subsequential limit consists of $\abs{\tilde\mu}$ and leaves in the
  flat regions $\Pi$ and $R$, all realised geodesically by \zcref{lem:analytic_step_2}.

  Bonahon defines, for a transverse cocycle $\alpha$ of $\hat\lambda$, the
  length $\ell_\psi(\alpha)$ in the pull-back metric of the pleated surface
  and a rotation number, whose change along a short path from $\psi$ to
  $\psi'$ is $\tau(\alpha,\Delta\beta)$~\cite[Theorem~35]{bonahon96}.
  Their differentials give a closed holomorphic $1$-form on $\mc R(\hat\lambda)$
  \cite[p.~292]{bonahon96}, whose integral from $\rho_0$ along paths in
  the disc $\mc N_2$ is a holomorphic function $L^{\mathrm B}$ with
  $\Re L^{\mathrm B}(\rho)=\ell_\rho(\tilde\mu)-\ell_{\rho_0}(\tilde\mu)$ and
  $\Im L^{\mathrm B}(\rho)=\tau(\tilde\mu,\Delta\beta_\rho)$.  On the other hand, if $r_n=p_n/q_n\to\lambda$, then
  $\Re L_{r_n}(\rho)$ is the \emph{ambient} translation length of
  $W_{r_n}(X,Y_\rho)$ divided by $2q_n$.  Put
  $\alpha_n=\pi^*\gamma_{r_n}/(2q_n)$.  The covering degrees of the
  components of $\pi^*\gamma_{r_n}$ sum to $d$, and translation length
  is multiplied by the degree of a lifted closed curve.  Hence
  \[
    d\cdot\Re L_{r_n}(\rho)=\ell^{\mathrm{amb}}_{\psi_\rho}(\alpha_n).
  \]
  This is not in general the intrinsic length of $\alpha_n$ on the fixed pleated surface $f_\rho$. We have
  $\alpha_n\to\tilde\mu$ in $\ML(\widetilde S)$. Every subsequence has a further subsequence whose supports converge in
  the Hausdorff topology; its limiting lamination consists of $\abs{\tilde\mu}$ and possibly diagonals in its complementary
  polygons. All these leaves are realised geodesically by \zcref{lem:analytic_step_2}. Applying \zcref{lem:realised-length-continuity} to each
  such subsequence, and using the convergence of the normalised holomorphic lengths, gives $d\cdot\Re
    L_\lambda(\rho)=\ell_\rho(\tilde\mu)$ on $\mc N_2$. Thus $d\cdot L_\lambda-L^{\mathrm B}$ is holomorphic with constant real
  part and is constant. Its value at $\rho_0$ is $d\cdot L_\lambda(\rho_0)$, a real number by \zcref{thm:irrational-length};
  its imaginary part is therefore zero. This proves \eqref{eq:rot-formula}.
\end{proof}

\begin{lem}\label{lem:analytic_step_4}
  Let $3\leq a\leq b\leq\infty$, let $\lambda\in(0,1)$ be irrational, and let
  $\rho_0\in\ms P^+_\lambda$. Let $\mu$ be the measured lamination of slope $\lambda$ with
  $i(\gamma_\infty,\mu)=1$.

  After shrinking the disc $\mc N_2$ of \zcref{lem:analytic_step_2} if necessary, for every $\rho$ in the real locus
  $Z=\{\Im L_\lambda=0\}\inter\mc N_2$ the map $f_\rho$ is a locally convex pleated
  surface with bending measure $t(\rho)\tilde\mu$ for some $t(\rho)>0$.
\end{lem}
\begin{proof}
  $\tau$ restricted to
  the two-dimensional space $V$ is not zero:  otherwise $\Im L_\lambda\equiv0$
  on $\mc N_2$ by \eqref{eq:rot-formula}, and $L_\lambda$ would be constant.  An
  antisymmetric non-zero form on a plane is non-degenerate, so
  $\{v\in V:\tau(\tilde\mu,v)=0\}=\R\tilde\mu$, and \eqref{eq:rot-formula}
  gives, for $\rho\in\mc N_2$,
  \[
    \Im L_\lambda(\rho)=0\iff\Delta\beta_\rho\in\R\tilde\mu.
  \]
  On this locus write $\Delta\beta_\rho=s(\rho)\tilde\mu$ and set
  $t(\rho)=t_0+s(\rho)$. Then $t$ is continuous and
  $\beta_\rho\equiv t(\rho)\tilde\mu\pmod{2\pi}$.
  Shrink $\mc N_2$ so that $t>0$. For $\rho$ in the real locus
  $Z=\{\Im L_\lambda=0\}\inter\mc N_2$, bending the surface $\widetilde S$ with the pull-back metric of $f_\rho$ along $t(\rho)\tilde\mu$
  gives a locally convex pleated surface which realises $\hat\lambda$ and has the same shear-bend cocycle as $f_\rho$, so it is
  $f_\rho$ by \zcref{hyp:bonahon}(B2) and (B1). We conclude:  for $\rho\in Z$, $f_\rho$ is a locally convex pleated
  surface with bending measure $t(\rho)\tilde\mu$.
\end{proof}

Let $\mc N \subset \mc{N}_2$ be an open disc containing $ \rho_0$ so
that $Z=\{\Im L_\lambda=0\}\inter\mc N$ is the union of the finitely many analytic arcs of the real locus
through $\rho_0$, which is connected. Our next goal is to prove that for $ \rho \in Z $, $ f_\rho $ is the convex
core boundary of $\Gamma^{a,b}_\rho$, from which \zcref{thm:local-real-locus} follows easily.

Let $\rho_1\in Z \inter \ms{P}^+_\lambda$, so that $\hat f_{\rho_1}$ is the
inclusion of $\partial C_{\rho_1}=\widehat S$ by \zcref{hyp:bonahon}(B1), and let $\rho\in Z$ be close
to $\rho_1$.  Write $d_\rho$ for the pull-back metric of $f_\rho$ on
$\widetilde S$ and its lift to $\widehat S$;  by \zcref{hyp:bonahon}(B2) it varies continuously
in $\Teich(\widetilde S)$, so there are homeomorphisms of $\widetilde S$
isotopic to the identity, isometric in the cusps, which are
$L_\rho$-bi-Lipschitz from $d_{\rho_1}$ to $d_\rho$ with $L_\rho\to1$;  we
use them to identify the metrics up to a constant close to $1$ and to fix
the following data at $\rho_1$ once and for all.  Fix $\varepsilon>0$ smaller
than the Margulis constants of $\IH^2$ and $\IH^3$ and than half the
systole of $(\widetilde S,d_{\rho_1})$, and let $\widetilde S_\varepsilon$ be the
$\varepsilon$-thick part (minimum nontrivial deck displacement at least
$\varepsilon$), a compact surface with boundary whose complement
consists of the cusp neighbourhoods, one for each puncture.  Its preimage
$\widehat S_\varepsilon\subset\widehat S$ is $N$-invariant with compact
quotient;  let $F_\varepsilon\subset\widehat S_\varepsilon$ be a compact
fundamental domain for $N$.  The complement $\widehat S\setminus\widehat S_\varepsilon$
is the union of the deep parts of the cusp regions, the components of the
preimages of the $R$, on each of which $\hat f_\rho$ is an isometric
embedding into a plane by \zcref{lem:analytic_step_2}.  For $\rho$ near $\rho_1$ the
$\varepsilon$-thick part of $d_\rho$ lies between the $\varepsilon/L_\rho$-
and the $\varepsilon L_\rho$-thick parts of $d_{\rho_1}$, so a compact
fundamental domain for it can be taken inside a fixed compact set
$F'_\varepsilon\subset\widehat S$;  the statements below are made for the
thick part of $d_\rho$ itself, with $F_\varepsilon$ read as $F'_\varepsilon$.

\begin{lem}\label{lem:subclaim_5a}
  Let $3\leq a\leq b\leq\infty$, let $\lambda\in(0,1)$ be irrational, let $\rho_0\in\ms P^+_\lambda$, and let $\rho_1$, $d_\rho$ and
  $\widehat S_\varepsilon$ be as introduced after \zcref{lem:analytic_step_4}.
  There are a neighbourhood $\mc V$ of $\rho_1$ and a function $\kappa:[0,\infty)\to[0,\infty)$ such that
  $d_\rho(x,y)\leq\kappa(\dist(\hat f_\rho(x),\hat f_\rho(y)))$ for all
  $x,y\in\widehat S_\varepsilon$ and all $\rho\in\mc V$.
\end{lem}
\begin{proof}
  First, uniform properness of the orbit maps:  for $R>0$ the set
  \begin{displaymath}
    B(R)=\{h\in N:\dist(p,\rho(h)p)\leq R\;\text{for some}\;\rho\;\text{near}\;\rho_1\}
  \end{displaymath}
  is finite, with $p$ fixed and the parameters in a fixed closed disc about $\rho_1$
  in $\mc N_2$. Otherwise choose distinct $h_n$ and corresponding $\rho_n\to\rho_*$
  in that disc, passing to a subsequence. Bounded displacement of $p$ gives a further
  subsequence with $\rho_n(h_n)\to\gamma$ in $\PSL(2,\C)$. Conjugating back by maps
  tending uniformly to the identity as in \zcref{lem:limit-set-continuity} gives
  $\rho_*(h_n)\to\gamma$, so by discreteness and faithfulness the $h_n$ are
  eventually constant, a contradiction.  Now let $x\in F_\varepsilon$ and
  $y\in hF_\varepsilon$, $h\in N$.  By equivariance and continuity of $\hat f_\rho$
  in $\rho$ uniformly on the compact set $F_\varepsilon$ stated in \zcref{hyp:bonahon}(B1),
  $\dist(\hat f_\rho(x),\hat f_\rho(y))\geq\dist(p,\rho(h)p)-2D_1$ with
  $D_1$ a bound for $\dist(p,\hat f_\rho(F_\varepsilon))$;  so if the left side
  is at most $R$ then $h\in B(R+2D_1)$, and
  $d_\rho(x,y)\leq\max_{h\in B(R+2D_1)}d_\rho(x_0,hx_0)+2\operatorname{diam}_{d_\rho}F_\varepsilon$ for a fixed base point $x_0\in F_\varepsilon$,
  which is bounded by a constant $\kappa(R)$ independent of $\rho$ near $\rho_1$.
\end{proof}

\begin{lem}\label{lem:subclaim_5b}
  Let $3\leq a\leq b\leq\infty$, let $\lambda\in(0,1)$ be irrational, let $\rho_0\in\ms P^+_\lambda$, and let $Z$, $\rho_1$, $d_\rho$ and
  $\varepsilon$ be as introduced after \zcref{lem:analytic_step_4}.
  The function $f_\rho$ is uniformly locally injective. More precisely, there are a neighbourhood $\mc V$ of $\rho_1$ and $r_0\in(0,\varepsilon/4)$
  such that for all $\rho\in Z\inter\mc V$: if $f_\rho(y)=f_\rho(y')$ with $d_\rho(y,y')\leq r_0$, then $ y = y' $; and the same holds
  for $\hat f_\rho$ on $\widehat S$.
\end{lem}
\begin{proof}
  Nontrivial loops in $\widehat S$ project to nontrivial, non-peripheral loops
  in $\widetilde S$, since $\ker\iota_*$ contains no nonzero power of a peripheral
  class. Thus the injectivity radius upstairs is at least half the systole downstairs,
  hence at least $\varepsilon/2$ uniformly near $\rho_1$ by bilipschitz comparison.

  Since $\tilde\mu$ has
  no atoms, $\delta(s)=\sup\{t(\rho)\tilde\mu(k)\}$ over geodesic arcs $k$ of
  $d_\rho$-length at most $s$ and $\rho$ in a small closed neighbourhood
  of $\rho_1$ in $Z$ tends to $0$ with $s$. Otherwise take shrinking arcs
  of mass bounded below. By compact support and the marked metric comparison,
  they have lifts shrinking to a single point after passage to a subsequence
  with convergent parameters. By weak convergence of the corresponding
  measures on geodesics, every closed ball about that point meets geodesics
  of total mass bounded below by the same constant. Shrinking the balls gives
  positive mass to geodesics through the point, although at most one leaf
  passes through it and its mass is zero.
  On a $d_\rho$-ball $B(x,r)$ the pleated map $f_\rho$ differs from the
  totally geodesic development of the ball into a supporting plane by at
  most $\delta(2r)\sinh2r$, because bending by a total angle $\theta$ about
  lines meeting the ball moves its points by at most $\theta\sinh2r$~\cite[\S3]{epsteinCH}.

  Choose $r_0\in(0,\varepsilon/4)$ with $\delta(4s)\sinh4s<s/2$ for
  all $s\leq r_0$. If $f_\rho(y)=f_\rho(y')$ with $0<s=d_\rho(y,y')\leq r_0$,
  apply the estimate on $B(y,2s)$:  the development is isometric, so
  $\dist(f_\rho(y),f_\rho(y'))\geq s-2\delta(4s)\sinh4s>0$, a contradiction.
  The estimate is local, so it holds for $\hat f_\rho$ on $\widehat S$ as well
  (the balls of radius $r_0$ of $\widehat S$ lift isometrically to $\IH^2$
  once $r_0$ is less than the injectivity radius of $(\widehat S,d_\rho)$,
  which is at least $\varepsilon/2$ by the first paragraph of the proof).
\end{proof}

\begin{lem}\label{lem:subclaim_5c}
  Let $3\leq a\leq b\leq\infty$, let $\lambda\in(0,1)$ be irrational, let $\rho_0\in\ms P^+_\lambda$, and let $Z$ and $\rho_1$
  be as introduced after \zcref{lem:analytic_step_4}. There is a neighbourhood $\mc V$ of $\rho_1$ such that
  $\hat f_\rho$ is injective for all $\rho\in Z\inter\mc V$.
\end{lem}
\begin{proof}
  Call a point $y\in\widehat S$
  \df{deep} if it lies outside $\widehat S_\varepsilon$;  by the choice of
  $\varepsilon$ a deep point lies in the deep part of a cusp region $\widehat R$,
  whose stabiliser is the cyclic group generated by a parabolic element
  $g_{\widehat R}\in N$ with $d_\rho(y,g_{\widehat R}y)<\varepsilon$, and since
  $\hat f_\rho$ embeds $\widehat R$ isometrically in the totally geodesic
  vertical plane over the line $e(e_1)+\R w$,
  \[
    \dist\bigl(\hat f_\rho(y),\rho(g_{\widehat R})\hat f_\rho(y)\bigr)=d_\rho(y,g_{\widehat R}y)<\varepsilon.
  \]
  Suppose $\hat f_\rho$ were not injective for $\rho\in Z$ arbitrarily close to $\rho_1$: there are $\rho_n\to\rho_1$ in
  $Z$ and $x_n\neq y_n$ with $\hat f_{\rho_n}(x_n)=\hat f_{\rho_n}(y_n)=:q_n$. There are three cases: neither $ x_n $ nor
  $y_n$ is deep, one point is deep, or both points are deep. The three cases are exhaustive because, for $\varepsilon$
  below the Margulis constant and half the systole of $(\widetilde S,d_{\rho_1})$ and $\rho$ near $\rho_1$, the
  $\varepsilon$-thin part of $(\widetilde S,d_\rho)$ consists of cusp neighbourhoods only, so a point outside the thick
  part is deep in a cusp region.

  \proofsection{Case (i): Neither point is deep}  Then $x_n,y_n\in\widehat S_\varepsilon$, and by
  equivariance $x_n\in F_\varepsilon$.  By \zcref{lem:subclaim_5a}, $d_{\rho_n}(x_n,y_n)\leq\kappa(0)$,
  so $(y_n)$ lies in a compact set;  pass to a subsequence with $x_n\to x$,
  $y_n\to y$.  By \zcref{lem:subclaim_5b}, $d_{\rho_n}(x_n,y_n)\geq r_0$, so $x\neq y$, while the
  uniform convergence $\hat f_{\rho_n}\to\hat f_{\rho_1}$ on compact sets gives
  $\hat f_{\rho_1}(x)=\hat f_{\rho_1}(y)$, against the injectivity of the
  inclusion of $\partial C_{\rho_1}$.

  \proofsection{Case (ii): One point is deep}  Say $y_n$ is deep in the cusp region
  $\widehat R_n$ with parabolic $g_n=g_{\widehat R_n}$, and $x_n\in F_\varepsilon$.
  Then $q_n=\hat f_{\rho_n}(x_n)$ lies in the ball $\overline{B(p,D_1)}$ and
  $\dist(q_n,\rho_n(g_n)q_n)<\varepsilon$, so $g_n\in B(2D_1+\varepsilon)$, a
  finite set;  pass to a subsequence with $g_n=g$ constant and then, as
  exactly two cusp regions have stabiliser $\langle g\rangle$ (see the next
  case), with $\widehat R_n=\widehat R$ constant.  Fix $z_0\in\widehat R$.  Since $\hat f_{\rho_n}$ is an
  isometric embedding of $\widehat R$,
  $d_{\rho_n}(y_n,z_0)=\dist(q_n,\hat f_{\rho_n}(z_0))\leq D_1+\dist(p,\hat f_{\rho_n}(z_0))$,
  which is bounded by \zcref{hyp:bonahon}(B1);  so $(y_n)$ lies in a compact set, and we
  conclude as in the first case:  $x_n\to x$, $y_n\to y$ with
  $d_{\rho_1}(x,y)\geq r_0/\sup L_{\rho_n}>0$ by \zcref{lem:subclaim_5b}, and
  $\hat f_{\rho_1}(x)=\hat f_{\rho_1}(y)$.

  \proofsection{Case (iii): Both points are deep}  Say $x_n$ is deep in a cusp region with
  parabolic $g_n$ and $y_n$ in one with parabolic $g_n'$.  Both
  $\rho_n(g_n)$ and $\rho_n(g_n')$ move $q_n$ by less than $\varepsilon$, so
  by the Margulis lemma~\cite[Theorem~2.23]{matsuzaki} they
  generate an elementary subgroup of the discrete
  group $\rho_n(N)$;  two parabolic elements generating an elementary group
  have the same fixed point, and the stabiliser of a parabolic fixed point
  in the torsion-free group $\rho_n(N)$, all of whose cusps have rank one,
  is cyclic, generated by a primitive parabolic.  So $g_n$ and $g_n'$
  generate the same cyclic subgroup $\langle g\rangle$ of $N$.  Exactly two
  cusp regions of $\widehat S$ have stabiliser $\langle g\rangle$, because the
  parabolic fixed points are doubly cusped (\zcref{lem:compact-pleating}):
  the components of the preimage of a region $R$ are indexed by
  $N/\langle g_R\rangle$, $\langle g_R\rangle$ being its own normaliser in the
  free group $N$ ($g_R$ is not a proper power), and $\langle g\rangle$ is
  conjugate to $\langle g_R\rangle$ for exactly the two regions $R$ about the
  two punctures of $\widetilde S$ over the cusp of $H_\rho$ determined by $g$.
  If $x_n$ and $y_n$ lie in the same cusp region, then $x_n=y_n$, as
  $\hat f_{\rho_n}$ is injective there.  Otherwise they lie in the two regions
  $\widehat R^\pm$ with stabiliser $\langle g\rangle$.  Normalise the fixed point
  of $\rho_n(g)$ to $\infty$, with $\rho_n(g)(z)=z+w_n$:  by \zcref{lem:analytic_step_2},
  $\hat f_{\rho_n}$ maps $\widehat R^\pm$ into the vertical planes over two lines
  parallel to $w_n$, through the vertices $e(e_1^\pm)$ of \zcref{lem:analytic_step_2}.  These lines
  are distinct:  at $\rho_1$ they are the two support lines
  $\Im z=\max\Im\Lambda'$ and $\Im z=\min\Im\Lambda'$,
  $\Lambda'=\Lambda(\Gamma^{a,b}_{\rho_1})\setminus\{\infty\}$, of the proof of
  \zcref{lem:compact-pleating} (normalising $w=1$), which differ because
  $\Lambda(\Gamma^{a,b}_{\rho_1})$ does not lie in a circle;  the vertices
  depend continuously on $\rho$ by \zcref{hyp:bonahon}(B1);  and there are only finitely many
  $N$-orbits of such pairs of regions, one for each cusp of $H_\rho$, so for
  $\rho$ near $\rho_1$ the two lines are distinct for every pair, by
  equivariance.  Vertical planes over distinct parallel lines are disjoint,
  so $\hat f_{\rho_n}(x_n)\neq\hat f_{\rho_n}(y_n)$, a contradiction.
\end{proof}

\begin{lem}\label{lem:subclaim_5d}
  Let $3\leq a\leq b\leq\infty$, let $\lambda\in(0,1)$ be irrational, let $\rho_0\in\ms P^+_\lambda$, and let $Z$ and $\rho_1$
  be as introduced after \zcref{lem:analytic_step_4}. There is a neighbourhood $\mc V$ of $\rho_1$ such that for all $\rho\in Z\inter\mc V$
  the map $\hat f_\rho$ is proper and $\hat f_\rho(\widehat S)=\partial C_\rho$; in particular $Z\inter\mc V\subseteq\ms P^+_\lambda$.
\end{lem}
\begin{proof}
  Fix $\rho\in Z$ near $\rho_1$ and let $y_n\in\widehat S$ with
  $\hat f_\rho(y_n)$ bounded.  If $y_n\in\widehat S_\varepsilon$ then
  $d_\rho(x_0,y_n)\leq\kappa(\dist(\hat f_\rho(x_0),\hat f_\rho(y_n)))$ is bounded
  by \zcref{lem:subclaim_5a};  if $y_n$ is deep in a cusp region with parabolic $g_n$, then
  $\rho(g_n)$ moves a point of a bounded set by less than $\varepsilon$, so by
  discreteness of $\rho(N)$ the $g_n$ range over a finite set, and for each
  of the finitely many regions concerned $d_\rho(y_n,z_0)=\dist(\hat f_\rho(y_n),\hat f_\rho(z_0))$
  is bounded.  So $(y_n)$ lies in a compact set:  $\hat f_\rho$ is proper.
  Hence $\Sigma=\hat f_\rho(\widehat S)$ is a properly embedded (by \zcref{lem:subclaim_5c}), connected,
  locally convex (by \zcref{lem:analytic_step_4}) surface in $\IH^3$. It separates $\IH^3$ into two components, and the closure $K$ of the one on the convex side of
  $\Sigma$ is closed, connected and locally convex. Join any two points of $K$ by
  a path in $K$. Intersect $K$ with a closed hyperbolic ball containing the path.
  In the Klein model the component containing the path is compact and locally
  convex, hence convex by \cite{tietze28}. Thus $K$ is convex. Every ideal vertex
  is a realised leaf endpoint or a parabolic fixed point, so $\Sigma\subseteq C_\rho$.
  Since $K$ contains a $K_\rho$-orbit on $\Sigma$, its ideal boundary contains
  $\Lambda(K_\rho)$, so $C_\rho\subseteq K$. Thus $\Sigma=\partial K\subseteq\partial C_\rho$.
  This inclusion is open by invariance of domain and closed by properness.
  The dome is connected as the image of $\Omega$ under nearest-point retraction.
  Hence $\Sigma=\partial C_\rho$. It follows that
  the bending measure of $\partial C_\rho$ is $t(\rho)\tilde\mu$, and
  $\rho\in\ms P^+_\lambda$.
\end{proof}

From \zcref{lem:subclaim_5d}, we deduce:
\begin{thm}\label{lem:analytic_step_5}
  Let $3\leq a\leq b\leq\infty$, let $\lambda\in(0,1)$ be irrational, and let
  $\rho_0\in\ms P^+_\lambda$. Let $\mc N$ be an open disc containing $\rho_0$, contained in the disc $\mc N_2$ of
  \zcref{lem:analytic_step_4}, for which $Z=\{\Im L_\lambda=0\}\inter\mc N$ is connected.
  Then $ Z = \ms P^+_\lambda \inter \mc{N} $ and \zcref{thm:local-real-locus} holds.
\end{thm}
\begin{proof}
  By \zcref{lem:subclaim_5d} every point of $Z\inter\ms P^+_\lambda$ has a neighbourhood in $Z$ which is contained in $\ms P^+_\lambda$,
  so $Z\inter\ms P^+_\lambda$ is open in $Z$. This set is closed in $Z$ by \zcref{lem:irrational-first-properties}(1) and contains $\rho_0$,
  and $Z$ is connected, so $ Z \subset \ms P^+_\lambda $. Conversely $\ms P^+_\lambda\inter\mc N\subseteq Z$ by \zcref{thm:irrational-length}.
  Hence $Z=\ms P^+_\lambda\inter\mc N$, and \zcref{thm:local-real-locus} holds with this disc $\mc N$.
\end{proof}

\section{Coordinates on the slice}\label{sec:irrational-coordinates}
The unoriented slope of a pleating lamination is the same at conjugate parameters, as is its length
(\zcref{lem:compconj}), so slope and length alone cannot parametrise both halves of the slice. Put $\theta=\pl$ on $U$,
$\theta=-\pl\circ j$ on $j(U)$, $\theta=0$ on $(\mb R^{a,b},\infty)$ and $\theta=1$ on $(-\infty,\mb L^{a,b})$, a
function $\theta:\mc R^{a,b}\to\R/2\Z$; it is continuous by \zcref{thm:pl-continuity}, and
its fibres are the sets $\ms P^\pm_\lambda$ and the two real rays. The classical theorem is that $\theta$ and $\PL $
are global coordinates~\cite[\S5]{keen94}.

\begin{thm}\label{conj:irrational-rays}
  Let $3\leq a\leq b\leq\infty$.
  For every irrational $\lambda\in(0,1)$, $\ms P^+_\lambda$ is a properly
  embedded real-analytic arc in $U$, a connected component of the real locus
  of $L_\lambda$, along which $L_\lambda=\PL $ is a monotone bijection onto
  $(0,\infty)$.
\end{thm}
\begin{proof}
  The arc structure is \zcref{thm:irrational-arcs},
  with $\PL \to0$ at the boundary end from \zcref{cor:boundary-end-length}.
\end{proof}

\begin{cor}\label{prp:coordinate_system}
  Let $3\leq a\leq b\leq\infty$.  Then
  \[
    \Pi(\rho)=(\theta(\rho),\PL (\rho)):
    \mc R^{a,b}\longrightarrow(\R/2\Z)\times(0,\infty)
  \]
  is a homeomorphism.
\end{cor}
\begin{proof}
  $\Pi$ is continuous by \zcref{thm:pl-continuity} and \zcref{prp:pl-continuous}(1).
  Its fibre over $(\theta_0,t)$ is the set of points of the fibre of $\theta$
  at which $\PL =t$;  the fibres of $\theta$ are the rays $\ms P^\pm_\lambda$ and
  the real rays, on each of which $\PL $ is a bijection onto $(0,\infty)$, by
  \zcref{prp:pl-continuous}(2) for rational and real slopes and by
  \zcref{thm:irrational-arcs}(2) for irrational ones.  So $\Pi$ is a continuous bijection between
  two-dimensional manifolds, open by invariance of domain, hence a
  homeomorphism.
\end{proof}

\begin{figure}
  \centering
  \includegraphics[width=\textwidth]{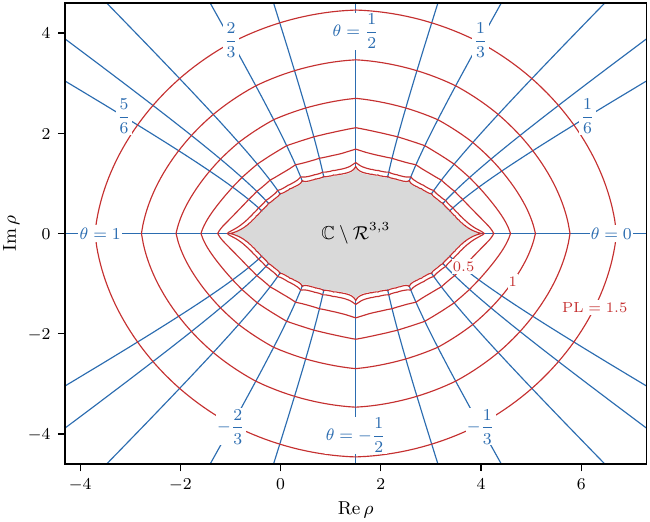}
  \caption{The pleating coordinates $\Pi=(\theta,\PL)$ of \zcref{prp:coordinate_system} on $\mc R^{3,3}$. The blue arcs
    are the fibres of $\theta$ over the rational numbers of denominator at most $6$: the rational pleating rays, their
    complex conjugates and the two real rays. The red curves are the level sets $\PL=0.1$, $0.25$, $0.5$, $0.75$, $1$,
    $1.25$, $1.5$, drawn by joining the points of the given pleating length on the rational pleating rays of denominator
    at most $60$. Computed numerically with Newton's method.\label{fig:pleating_coordinates}}
\end{figure}

Both sides are open annuli (\zcref{thm:one-deformation-space}). In \zcref{pleating-coordinate-extension}
we prove that the homeomorphism extends to the boundary.
The coordinates are shown in \zcref{fig:pleating_coordinates} for $a=b=3$.

%% file: sections/07-jordan.tex
\chapter{Jordan boundaries from ending invariants}\label{sec:jordan-proof}

In this chapter we will use the ending lamination theorem (\zcref{thm:elt}) to prove that the boundary of $ \mc{R}^{a,b} $
is a Jordan curve. We follow a similar structure to that of Ohshika and
Miyachi~\cite[Section~10]{ohshika10}, who proved the following result for the Riley slice:
\begin{thm}[{Ohshika--Miyachi,~\cite[Theorem~1.2]{ohshika10}}]\label{thm:ohshika}
  The boundary of $\mc R^{\infty,\infty}$ in $\C$ is a Jordan curve,
  and $\mc R^{\infty,\infty}$ is the interior of its closure.
\end{thm}

For orders greater than two we identify the interior of the slice with
the marked annulus $\mathcal U=\IH^2/2\mathbb Z$.  Its finite
boundary is the circle $\mathcal B=\mathbb R/2\mathbb Z$ of marked end
slopes.  For $s\in\mathcal B$ we first consider the full cluster set
$K_s$ of the conformal parametrisation at $s$; no boundary extension is
assumed at this stage.

The proof has three parts.  First, each $K_s$ is a nonempty compact
connected subset of the parameter-plane boundary.  If $s$ is rational,
every point of $K_s$ pinches the curve of slope $s$, so a nonzero trace
polynomial makes $K_s$ finite.  If $s$ is irrational, we identify the
ending lamination on a fixed manifold cover; the Ending Lamination
Theorem then gives at most two conjugate parameter values.  Connectedness
gives a single value $J(s)$ in both cases.  Secondly, we prove that
distinct marked slopes give distinct values, keeping track of the core
marking and of orientation.  Finally, compactness upgrades these full
limits to a homeomorphism of the closed parameter annulus.

The case that a generator has order $2$ is studied in \zcref{sec:quadratic_reduction}.

The Ending Lamination Theorem is used in the form stated in \zcref{thm:elt}, applied to the fixed manifold cover, whose
boundary is compressible; the marking-sensitive form which we need is recalled before \zcref{thm:jordan-irrational}.
It is used directly in two places, \zcref{thm:jordan-irrational}(2) and \zcref{prp:irrational-injectivity}. Through
these two statements it enters \zcref{thm:jordan-boundary}, \zcref{cor:jordan-consequences} (the equality in (1), and
(2)), \zcref{pleating-coordinate-extension}, the boundary extension in \zcref{prp:radial-map-not-conformal},
\zcref{thm:radial-map-not-qc} and \zcref{cor:elliptic-jordan}; and \zcref{cor:order-two-jordan} rests on
\zcref{thm:ohshika}, whose proof in \cite{ohshika10} uses the same theorem. No other statement of this chapter uses
it; in particular \zcref{thm:jordan-irrational}(1) and the results on rational labels do not.

\section{The circle of marked end data}

Fix $a,b\geq3$, allowing $\infty$ as an order, and write
$G=C_a*C_b$. We use the marked core $M_{a,b}$ of
\zcref{lem:standard-core}. Its exterior boundary is the
four-marked orbifold $S[a,b]$. Let $S^\circ$ denote the
surface obtained by deleting all four marked points,
including the finite-order cone points. A conformal
structure on $S[a,b]$ thus determines the complete
finite-area hyperbolic metric on $S^\circ$.

We also fix the normal torsion-free subgroup $N$ of
\zcref{lem:jordan-cover}, and put $d=[G:N]$ and $D=G/N$.
For a marked representation $\varphi_j$, the associated
manifold cover is
$M_j=\IH^3/\varphi_j(N)$.
The covering, its deck group and its boundary marking
are fixed topologically; only the representation varies.

The compression curve $\delta$ has slope $\infty$.
The full twist $T_\delta$ acts by $s\mapsto s+2$ \zcref{prp:twist-kernel}, so
the circle of finite marked end labels is
\[
 \mathcal B=(\widehat{\mathbb R}\setminus\{\infty\})
               /\langle T_\delta\rangle
            =\mathbb R/2\mathbb Z.
\]

We write
\[
 \mathcal U=\IH^2/\langle z\mapsto z+2\rangle,
 \qquad
 \overline{\mathcal U}
   =(\IH^2\cup\mathbb R)/\langle z\mapsto z+2\rangle.
\]
The coordinate $w=e^{\pi iz}$ identifies these spaces with
$\{0<\abs{w}<1\}$ and $\{0<\abs{w}\leq1\}$, respectively.
The added boundary is $\mathcal B=\mathbb R/2\mathbb Z$.
Throughout this chapter, $\overline{\mathcal R^{a,b}}$
denotes closure in $\mathbb C$.

The Teichm\"uller space of $S[a,b]$, with the complex structure of the Riemann surfaces $\Omega/\Gamma$, is identified
with $\IH^2$ by a holomorphic coordinate $z$ which extends to Thurston's compactification as $\IH^2\union\hat\R$. Here,
$s \in \partial \IH^2 = \hat{\R}$ is identified with the class of the curve or lamination of slope $s$. In these
coordinates, the twist $T_\delta$ is a translation by $2$. 

We choose the sign of the Farey coordinate so that the Ahlfors--Bers map is holomorphic and the positive compression twist acts by $z\mapsto z+2$. Reflection gives the opposite convention; modulo the compression twist it fixes the classes of the labels $0$ and $1$.

For irrational $s$, the proposed ending invariant $\mc E(s)$ is the geodesic lamination of slope $s$ on the exterior
boundary, with the specified core and inherited peripheral structure. An ending lamination is a lamination without
transverse measure; here this loses nothing, since on a four-punctured sphere an irrational slope determines its
projective transverse measure uniquely.

For rational $s$, we pinch the curve of slope $s$, that is, we make it an accidental parabolic. Each complementary
three-pointed orbifold then carries a unique conformal structure, and these structures are the ending invariant. The
possible signatures are $(a,b,\infty)$ on both sides for odd denominator, and $(a,a,\infty)$ and $(b,b,\infty)$ for
even denominator. They are hyperbolic under the present order restrictions. Their lifts may have positive-dimensional
Teichm\"uller spaces, but the deck-invariant conformal structures are fixed by the quotient three-pointed structures.
There is no additional conformal parameter in $\mc E(s)$.

In both cases the end invariant records its position on the oriented boundary of the core. A conjugacy class of the
pinched word alone is insufficient: opposite signed slopes can give the same unoriented class in the three-dimensional
group. This is the marking issue emphasised in~\cite[Sections~4.1--4.4]{ohshika10}.

By \zcref{thm:one-deformation-space},
$\mathcal R^{a,b}\cup\{\infty\}$ is a simply connected
domain in $\widehat{\mathbb C}$. The Riemann mapping theorem
therefore gives a conformal homeomorphism
\begin{equation}\label{eq:jordan-conformal}
 F_0:\mathbb D\longrightarrow
       \mathcal R^{a,b}\cup\{\infty\},
 \qquad F_0(0)=\infty,
\end{equation}
unique up to a rotation of $\mathbb D$. Put
$\mathbb D^*=\{0<\abs{w}<1\}$ and
$f=F_0|_{\mathbb D^*}$. We first establish compactness
properties of $f$ and then identify its marked coordinate
in \zcref{prp:jordan-marking}.

\begin{figure}
  \centering
  \includegraphics[width=\textwidth]{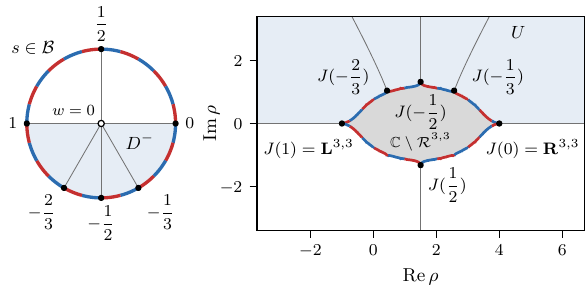}
  \caption{The circle of labels and the boundary of the slice for $a=b=3$, according to
    \zcref{prp:jordan-marking,thm:jordan-boundary}. Left: the closed unit disc in the coordinate $w=e^{\pi iz}$; the
    boundary point $e^{\pi is}$ carries the label $s\in\mc B$. Right: $\overline{\mc R^{3,3}}$. The map $F_0$ of
    \eqref{eq:jordan-conformal} extends to the closed disc and sends $e^{\pi is}$ to $J(s)$: the twenty-four arcs of
    length $1/12$ of $\mc B$, coloured alternately, are sent to the arcs of $\partial\mc R^{3,3}$ of the same colours,
    and the grey lines are six radii and their images. The half-disc $D^-=\{\abs{w}<1,\ \Im w<0\}$ is sent onto
    $U=\mc R^{3,3}\inter\IH^+$ (both shaded), so that the pleating ray $\ms P^+_\theta$ ends at $J(-\theta)$ for every
    $\theta\in(0,1)$ (\zcref{cor:cusp-labels,cor:jordan-consequences}). Computed numerically.\label{fig:boundary_labels}}
\end{figure}

The conventions are illustrated in \zcref{fig:boundary_labels}, which anticipates \zcref{thm:jordan-boundary}.

\begin{lem}
  \label{lem:jordan-analytic-compactness}
  Let $a,b\in\{3,4,\ldots,\infty\}$. The map $f$ has a simple pole at $0$. For every $\epsilon>0$,
  $f$ is bounded on $\{\epsilon\le \abs{w}<1\}$.
  Consequently, if $w_j\in\mathbb D^*$ has $\abs{w_j}\ge\epsilon$ for some
  $\epsilon>0$, then $f(w_j)$ has a subsequence converging in $\C$.
 \end{lem}
\begin{proof}
In the coordinate $\xi=1/\rho$ at infinity, conformality of
$F_0$ gives
\[
 \frac1{F_0(w)}=a_1w+a_2w^2+O(w^3),\qquad a_1\neq0.
\]
Thus $f(w)=A_F/w+B_F+O(w)$ with $A_F=1/a_1\neq0$.

Let $g=F_0^{-1}$, including its value $g(\infty)=0$.
If $f$ were unbounded on $\{\epsilon\leq\abs{w}<1\}$,
there would be a sequence in that set with
$\abs{f(w_j)}\to\infty$. Continuity of $g$ at infinity
would then give $w_j=g(f(w_j))\to0$, a contradiction.
This proves the collar bound. Every sequence of images
in a bounded subset of $\mathbb C$ has a convergent
subsequence, giving the last assertion.
\end{proof}

The two real boundary parameters can now be determined exactly.

\begin{lem}\label{lem:real-boundary}
  For $a,b\in\{3,4,\ldots,\infty\}$,
  \[
    \partial\mc R^{a,b}\cap\R=\{\mb L^{a,b},\mb R^{a,b}\}.
  \]
\end{lem}
\begin{proof}
By \zcref{cor:fuchsian_pleats,lem:realriley}, the real part
of the slice is exactly $(-\infty,\mathbf L^{a,b})\cup(\mathbf R^{a,b},\infty)$.
The endpoints $\mathbf L^{a,b},\mathbf R^{a,b}$ are limits of points on those rays
and do not belong to the slice, so they are boundary points.

Any other real boundary point would lie in $(\mathbf L^{a,b},\mathbf R^{a,b})$.
For such a point $x$, algebraic closedness gives a faithful
discrete representation. Put $A=\pi/a$, $B=\pi/b$.
The two infinite-order Farey words have traces
\[
 u=x+2\cos(A+B),\qquad v=2\cos(A-B)-x.
\]
Since $\mathbf L^{a,b}<x<\mathbf R^{a,b}$, both $u$ and $v$ are greater than $-2$.
Neither belongs to $(-2,2)$, by faithfulness, discreteness
and \zcref{lem:farey-infinite-order}. Hence $u,v\geq2$.
On the other hand,
\[
 u+v=4\cos A\cos B\leq4.
\]
If at least one order is finite, the inequality is strict,
a contradiction. If $a=b=\infty$, equality forces
$u=v=2$ and therefore $x=0$. This is excluded by
\zcref{lem:reducible-separated}. Thus there are no other
real boundary points.
\end{proof}

\begin{lem}
  \label{lem:jordan-finite-cluster}
  Let $a,b\in\{3,4,\ldots,\infty\}$. For $\zeta\in\partial\mathbb D$, the \df{cluster set}
  \[
    K_\zeta=\{\rho_*: f(w_j)\to\rho_*\;\text{for some}\;
    w_j\to\zeta\;\text{in}\;\mathbb D^*\}
  \]
  is a nonempty compact connected subset of $\partial\mc R^{a,b}$. If $K_\zeta$ is finite, then $K_\zeta=\{\rho_\zeta\}$ for some
$\rho_\zeta\in\partial\mc R^{a,b}$, and $f(w)\to\rho_\zeta$ as $w\to\zeta$ in $\mathbb D^*$. The set $K_\zeta$ is finite
if some nonzero polynomial vanishes at every point of
$K_\zeta$.
\end{lem}
\begin{proof}
For $0<r<1/2$ put
$V_r=\mathbb D\cap\{w:\abs{w-\zeta}<r\}$.
The set $V_r$ is nonempty and connected and stays away
from $0$. The collar bound implies that
$C_r=\overline{f(V_r)}$ is a nonempty compact connected
subset of $\mathbb C$. Moreover $C_{r'}\subseteq C_r$
when $r'<r$. Therefore
\[
 K_\zeta=\bigcap_{0<r<1/2}C_r
\]
is nonempty, compact and connected. To check the equality,
one inclusion follows directly from the definition of a
cluster point; for the other, approximate a point in the
intersection by $f(w_n)$ with $w_n\in V_{1/n}$.

Every point of $K_\zeta$ belongs to
$\overline{\mathcal R^{a,b}}$. If a cluster point
$\rho_*$ belonged to the open slice, continuity of
$f^{-1}$ at $\rho_*$ would imply
$w_j\to f^{-1}(\rho_*)\in\mathbb D^*$ for a sequence
$w_j\to\zeta$, a contradiction. Hence
$K_\zeta\subseteq\partial\mathcal R^{a,b}$.

If $K_\zeta$ is finite, connectedness makes it a singleton,
say $K_\zeta=\{\rho_\zeta\}$. Failure of
$f(w)\to\rho_\zeta$ as $w\to\zeta$ would give a sequence
whose images stay a positive distance from $\rho_\zeta$.
The collar bound would then give a different cluster
point, a contradiction. Finally, the zero set of a
nonzero polynomial is finite.

\end{proof}

\begin{lem}
\label{bounded-curves-thurston}
Let $m_j$ be marked complete finite-area metrics on a
four-punctured sphere converging in Thurston's
compactification to $[\lambda]$.
Suppose $\alpha_j$ are essential simple curves with
$\ell_{m_j}(\alpha_j)\leq L$.
Then $[\alpha_j]\to[\lambda]$.
If $\lambda$ has irrational slope, fix a reference metric
$m_0$ and normalise $\ell_{m_0}(\lambda)=1$. Then
\[
 t_j:=\ell_{m_0}(\alpha_j)^{-1}\longrightarrow0,
 \qquad t_j\alpha_j\longrightarrow\lambda.
\]
\end{lem}
\begin{proof}
Fix a reference metric $m_0$, choose the representative
$\lambda$ with $\ell_{m_0}(\lambda)=1$, and put
$t_j=\ell_{m_0}(\alpha_j)^{-1}$ in both the rational
and irrational cases.
The set of measured laminations of $m_0$-length one is
compact. Hence every subsequence of $t_j\alpha_j$ has
a further subsequence converging to a nonzero measured
lamination $\mu$ of $m_0$-length one. The constants $t_j$
are bounded because $m_0$ has positive systole.

Thurston convergence gives $b_j\to0$ with
$b_j\ell_{m_j}(\nu)\to i(\lambda,\nu)$, uniformly for
$\nu$ in compact sets of measured lamination space.
Consequently
\[
 i(\lambda,\mu)
 =\lim_j b_j\ell_{m_j}(t_j\alpha_j)
 \leq\lim_j b_jt_jL=0.
\]
On a four-punctured sphere this forces
$[\mu]=[\lambda]$. The reference-length normalisation
then fixes $\mu$ uniquely. The same reasoning applies
to every subsequence, so the asserted convergence holds.

If $t_j$ did not tend to zero in the irrational case,
some subsequence of the curves $\alpha_j$ would have
bounded $m_0$-length. There are only finitely many such
simple curves; a constant further subsequence would
have rational projective limit, a contradiction.
\end{proof}

\begin{lem}
\label{cover-length-transfer}
Let $\rho\in\mathcal R^{a,b}$, let $m_\rho$ be the
complete metric on the four-punctured conformal boundary,
and let $M_\rho=\IH^3/\varphi_\rho(N)$, where
$d=[G:N]$. If a simple curve $\alpha$ has
$m_\rho$-length $u$, then its full lift
$\widetilde\alpha$ satisfies
\[
 \ell_{M_\rho}(\widetilde\alpha)
 \leq B(u):=45du e^{du/2}.
\]
In particular, the translation length of
$\varphi_\rho(\alpha)$ is at most $B(u)$.
\end{lem}
\begin{proof}
Delete all points above the four marked points. The
resulting map of punctured conformal boundaries is an
ordinary covering of degree $d$, so the full lifted
curve has total Poincar\'e length $du$.
Fill back the points above finite-order cone points.
The inclusion into the filled surface is holomorphic,
so Schwarz--Pick shows that filling decreases the
Poincar\'e metric. If $v_1,\ldots,v_k$ are the conformal
geodesic lengths of the lifted components, then
$\sum_i v_i\leq du$.

Canary's estimate, in the form~\cite[Theorem~2.5]{bridgemancanary13}, gives
\[
 \ell_{M_\rho}(\widetilde\alpha)
 \leq45\sum_i v_i e^{v_i/2}
 \leq45\left(\sum_i v_i\right)e^{(\sum_i v_i)/2}
 \leq45du e^{du/2}.
\]
Trivial or peripheral lifted classes have ambient length
zero and cause no exception to the inequality.
Each lifted component represents a positive power of
the downstairs element. Its translation length is that
power times the downstairs translation length, which
proves the last assertion.
\end{proof}

\begin{lem}
  \label{lem:jordan-short-curves}
  Let $a,b\in\{3,4,\ldots,\infty\}$ and suppose $z_j\to s\in\mc B$. Remove all four marked points from
  the conformal boundary of $\Gamma^{a,b}_{F(z_j)}$ and let $m_j$ be the complete finite-area
  hyperbolic metric of the resulting surface. If $\alpha_j$ is a shortest essential simple
  curve, then, for a fixed four-punctured-sphere Bers bound $L$,
  \[
    \ell_{m_j}(\alpha_j)\le L,\qquad
    [\alpha_j]\longrightarrow[\lambda_s].
  \]
  Here $\lambda_s$ is the irrational lamination or rational curve of slope $s$. By \zcref{cover-length-transfer}, the ambient translation
  lengths of the $\alpha_j$ are at most $B(L)$. For irrational $s$, there are $t_j\to0$ such that $t_j\alpha_j\to\lambda_s$, after normalising its measure,
  and the full lifted multicurves satisfy $\ell_{M_j}(t_j\widetilde\alpha_j)\to0$.
\end{lem}
\begin{proof}
Let $z_j\in\IH^2$ converge to a finite real
representative of $s\in\mathcal B$. Let $m_j$ be the
complete finite-area metric on $S^\circ$ determined by
the marked conformal structure $z_j$, and let $M_j$ be
the corresponding fixed manifold cover. If $\alpha_j$
is a shortest essential simple curve, then, for a
four-punctured-sphere Bers bound $L$,
$\ell_{m_j}(\alpha_j)\leq L$.
The chosen marking identifies $z_j\to s$ with
$m_j\to[\lambda_s]$ in Thurston's compactification.
Apply \zcref{bounded-curves-thurston} to obtain
$[\alpha_j]\to[\lambda_s]$ and, for irrational $s$,
$t_j\to0$ with $t_j\alpha_j\to\lambda_s$.
By \zcref{cover-length-transfer},
\[
 \ell_{M_j}(\widetilde\alpha_j)\leq B(L).
\]
Therefore
$\ell_{M_j}(t_j\widetilde\alpha_j)
\leq t_jB(L)\to0$, as required.
\end{proof}

\begin{prp}\label{prp:jordan-marking}
  Let $a,b\in\{3,4,\ldots,\infty\}$. There is a conformal map $F_0$ as in \eqref{eq:jordan-conformal} such that
  $F_0(e^{\pi iz})=F([z])$ for all $z\in\IH^2$, where
  \begin{displaymath}
    F:\mc U=\IH^2/\langle z\mapsto z+2\rangle
    \longrightarrow\mc R^{a,b}
  \end{displaymath}
  is the Ahlfors--Bers biholomorphism of the marked core (\zcref{thm:one-deformation-space}).  Moreover:
  \begin{enumerate}
    \item the kernel of the oriented, peripheral-labelled marking is $\langle T_\delta\rangle$;
    \item $F(-\bar z)=\overline{F(z)}$ and $F(z+1)=c-F(z)$ on $\mc U$;
    \item the Fuchsian rays $(\mb R^{a,b},\infty)$ and $(-\infty,\mb L^{a,b})$ of \zcref{cor:fuchsian_pleats} are the $F$-images
          of the lines $\Re z\equiv0$ and $\Re z\equiv1\pmod 2$; 
    \item $\mc E(s)$ and $\mc E(t)$ are equivalent as complete marked data
          exactly when $s=t$ in $\mc B$.
  \end{enumerate}
\end{prp}
\begin{proof}
  The existence of $F$ and the determination of the kernel in (1) follow directly from \zcref{thm:one-deformation-space} and \zcref{prp:twist-kernel}.

  The map $w\mapsto F([z])$, where $w=e^{\pi iz}$, and $f$
  are biholomorphisms from $\mathbb D^*$ onto
  $\mathcal R^{a,b}$. Their transition map is an
  automorphism of $\mathbb D^*$, hence a rotation.
  After rotating $F_0$, we therefore have
  \[
  f(e^{\pi iz})=F([z]).
  \]
  In particular, the puncture is filled by $F_0(0)=\infty$.

  \proofpart{(2)}
  Let $\iota$ be the involution of \zcref{lem:fuchsian_involution}. On Teichm\"uller space
  $\iota$ acts, by composing markings with $\iota$ and conjugating complex
  structures, as the anti-holomorphic involution with boundary values
  $s\mapsto-s$, that is $z\mapsto-\bar z$.  The marked group whose conformal
  boundary is the image structure is the mirror image of the original, with
  the same marking of $G$, and its trace triple is the complex conjugate one;  hence
  $F(-\bar z)=\overline{F(z)}$.  Likewise the half-twist $\sigma_a$ induces
  $x\mapsto x^{-1}$ (proof of \zcref{prp:twist-kernel}) and translates slopes
  by $1$, so it acts on $\mc U$ by $z\mapsto z+1$, and
  \zcref{cor:slice-symmetries} gives $F(z+1)=c-F(z)$.

  \proofpart{(3)}
  The fixed set of $z\mapsto-\bar z$ in $\mc U$ is
  $\{\Re z\equiv0\}\union\{\Re z\equiv1\}$.  As $F$ is a bijection intertwining
  the two involutions, it carries this set onto
  $\R\inter\mc R^{a,b}=(-\infty,\mb L^{a,b})\union(\mb R^{a,b},\infty)$
  (\zcref{cor:fuchsian_pleats}), each line onto one ray.  
  Along $z=it$ with $t\downarrow0$, the standard cusp model
  for the four-punctured sphere gives annuli about
  $\gamma_0$ with moduli tending to infinity. Hence
  $\operatorname{Ext}_{m_t}(\gamma_0)\to0$. The complete
  four-punctured metric has area $4\pi$, so
  \[
  \ell_{m_t}(\gamma_0)^2
  \leq4\pi\operatorname{Ext}_{m_t}(\gamma_0)
  \longrightarrow0.
  \]
  Its ambient translation length tends to zero by
  \zcref{cover-length-transfer}.

    At the finite end of the image ray the limiting group is
  discrete and faithful (\zcref{lem:jordan-algebraic-closedness}), so $W_{0/1}$
  is parabolic there and $\Phi_{0/1}^2=4$, where
  $\Phi_{0/1}(x)=2\cos(A-B)-x$.  Of the two finite ends $\mb L^{a,b}$ and
  $\mb R^{a,b}$ only $\mb R^{a,b}$ satisfies this, as
  $\Phi_{0/1}(\mb L^{a,b})=2+4\cos A\cos B>2$.  So the line $\Re z\equiv0$ is
  carried onto $(\mb R^{a,b},\infty)$, and by (2) the line $\Re z\equiv1$ onto
  $c-(\mb R^{a,b},\infty)=(-\infty,\mb L^{a,b})$.

  \proofpart{(4)}
  An equivalence of complete oriented data is induced by a homeomorphism
  of the core in the prescribed marking class, preserving orientation and
  peripheral labels, whether the datum is rational or irrational.  Its
  boundary class lies in the kernel $\langle T_\delta \rangle $, which acts on slopes by
  translations by multiples of $2$;  conversely $T_\delta$ acts trivially on
  the core marking.
\end{proof}

\begin{lem}\label{rem:jordan-sign}
Let $a,b\in\{3,4,\ldots,\infty\}$. The marked conformal map satisfies
\[
 F(\{[z]:0<\Re z<1\})
       =\mathcal R^{a,b}\cap\IH^-,
 \qquad
 F(\{[z]:-1<\Re z<0\})
       =\mathcal R^{a,b}\cap\IH^+.
\]
Consequently the cluster set of a label in $(0,1)$
lies in the closed lower half-plane, and the cluster
set of a label in $(-1,0)$ lies in the closed upper
half-plane.
\end{lem}
\begin{proof}
The coordinate $w=e^{\pi iz}$ identifies the first
strip with the upper half of the punctured disc.
By \zcref{prp:jordan-marking}, the positive real radius
maps to $(\mathbf R^{a,b},\infty)$. Hence the Laurent
expansion $f(w)=A_F/w+B_F+O(w)$ has $A_F>0$.
For $w=it$ with $t>0$ sufficiently small, the imaginary
part of $f(w)$ is negative.

The preimage of the real part of the slice consists
exactly of the two real radii, again by
\zcref{prp:jordan-marking}. Therefore the connected upper
half-disc maps into the lower half-plane. Conjugation
gives the corresponding assertion for the lower
half-disc. Since $f$ is onto, these are equalities.
The assertions about cluster sets follow by taking
limits.
\end{proof}

For $s\in\mathcal B$, set
\[
 K_s:=K_{e^{\pi is}}.
\]
Thus $K_s$ consists of the finite limits of $F(z_j)$ along
sequences $z_j\in\mathcal U$ converging to $s$ in
$\overline{\mathcal U}$. The omitted point $w=0$ corresponds
to $\rho=\infty$.

\begin{lem}
\label{peripheral-endpoints}
Let $G=C_a*C_b$ with $a,b\geq3$, allowing $\infty$.
Let $\varphi:G\to\PSL(2,\mathbb C)$ be discrete
and faithful, with the infinite cyclic factors represented
parabolically. If $g\in G$ has loxodromic image and $u$
is a conjugate of a generator of either free factor,
then $\varphi(u)$ fixes neither endpoint of
$\operatorname{Ax}(\varphi(g))$.
\end{lem}
\begin{proof}
A discrete subgroup containing a loxodromic element
and fixing one of its endpoints preserves both endpoints.
Here is a direct verification. Conjugate the loxodromic
element to $A(z)=qz$, $\abs{q}>1$. An element fixing infinity
has the form $U(z)=az+b$. If $b\neq0$, the distinct
conjugates $A^{-n}UA^n(z)=az+q^{-n}b$ converge in
$\PSL(2,\mathbb C)$, contradicting discreteness.
Thus $b=0$. The case of the other endpoint is the same.

If $\varphi(u)$ is parabolic, it cannot fix two distinct
points. If $\varphi(u)$ has finite order, fixing both
endpoints makes it commute with $\varphi(g)$. Faithfulness
would then put a nontrivial torsion element in the
centraliser of $g$. This centraliser is infinite cyclic:
$g$ is not conjugate into a finite factor, and cannot be
conjugate into an infinite factor because those factors
are parabolic; its action on the free-product tree has
an axis, and its centraliser acts faithfully by translations
on that axis. This is a contradiction.
\end{proof}

\begin{lem}
\label{uniform-twist-growth}
Suppose $A_j,U_j,V_j\in\mathrm{SL}(2,\mathbb C)$ converge,
and, after conjugation,
\[
 A_j=\begin{pmatrix}\lambda_j&0\\0&\lambda_j^{-1}\end{pmatrix},
 \qquad \lambda_j\to\lambda_*,\quad \abs{\lambda_*}>1.
\]
Assume all four off-diagonal entries of $U_*$ and $V_*$
are nonzero. Then there exist $c_0>0$, $C_0<\infty$
and $r>1$ such that, for every sufficiently large $j$
and every integer $n$,
\[
 \abs{\tr(U_jA_j^nV_jA_j^{-n})}
       \geq c_0r^{2\abs{n}}-C_0.
\]
\end{lem}
\begin{proof}
Write $U_j=(u_{kl,j})$ and $V_j=(v_{kl,j})$.
Multiplication gives
\[
 \tr(U_jA_j^nV_jA_j^{-n})
 =c_{0,j}+c_{+,j}\lambda_j^{2n}
              +c_{-,j}\lambda_j^{-2n},
\]
where
\[
 c_{0,j}=u_{11,j}v_{11,j}+u_{22,j}v_{22,j},\quad
 c_{+,j}=u_{21,j}v_{12,j},\quad
 c_{-,j}=u_{12,j}v_{21,j}.
\]
Choose $1<r<\abs{\lambda_*}$. For large $j$,
$\abs{\lambda_j}\geq r$, both $\abs{c_{+,j}}$ and $\abs{c_{-,j}}$
are bounded below by a positive constant, and all three
coefficients are uniformly bounded above.
For $n\geq0$, the reverse triangle inequality bounds
the trace modulus below by
$\abs{c_{+,j}}r^{2n}-\abs{c_{0,j}}-\abs{c_{-,j}}$.
For $n\leq0$, use the coefficient $c_{-,j}$ instead.
The two bounds give the assertion.
\end{proof}

\begin{lem}
\label{farey-neighbour-separation}
Let $H$ be a connected subgraph of the Farey graph
containing a vertex $v$. Suppose the neighbours of $v$
which belong to $H$ lie in a fixed finite set.
Then there is a neighbourhood $I$ of $v$ in the
projective slope circle such that $I\cap V(H)=\{v\}$.
The same $I$ works for any family of such subgraphs
with the same finite bound on their neighbours.
\end{lem}
\begin{proof}
Change Farey coordinates so that $v=\infty$. Its neighbours
are the integers. Choose $N$ so that every integer vertex
of $H$ lies in $[-N,N]$.
For each integer $k$, the Farey edge joining $k$ to $k+1$
separates the vertices with slopes in $(k,k+1)$ from
all other nonintegral vertices. A path leaving that
interval must pass through $k$ or $k+1$.
This follows either from the embedded Farey triangulation
or directly from the determinant-one adjacency rule.
Therefore a path in $H$ starting at $\infty$ can reach
only slopes in $[-N-1,N+1]$, besides $\infty$ itself.
The complement of this closed interval is a neighbourhood
of $\infty$ in the projective slope circle, as required.
\end{proof}

\begin{lem}
  \label{lem:jordan-trace-exclusion}
  Let $a,b\in\{3,4,\ldots,\infty\}$, and let $\varphi_j\to\varphi_*$ be discrete faithful
  representations of $G$, the limit $\varphi_*$ included, with the infinite cyclic factors represented
  parabolically. Suppose that a simple curve $\gamma$ on $S[a,b]$, in the fixed boundary marking
  of $S[a,b]$, has loxodromic image
  under $\varphi_*$. For every $M<\infty$ there is a neighbourhood
  $I$ of $[\gamma]$ in the slope circle such that, for all sufficiently
  large $j$,
  \[
    [\alpha]\in I,\quad \abs{\tr\varphi_j(\alpha)}\le M
    \quad\Longrightarrow\quad \alpha \;\text{is isotopic to}\; \gamma
  \]
  for essential simple curves $\alpha$.
\end{lem}
\begin{proof}
The Farey neighbours of $\gamma$ form two orbits under
the full Dehn twist $T_\gamma$. To see the corresponding
holonomies, cut the four-punctured sphere along $\gamma$.
A neighbouring curve crosses $\gamma$ twice and surrounds
one peripheral point on each side. After choosing based
peripheral loops $U,V$ on the two sides, its $n$th twist
has holonomy, up to conjugacy and inversion,
$U_jA_j^nV_jA_j^{-n}$, where $A_j=\varphi_j(\gamma)$.
Choose one such pair for each of the two orbits.

Since $A_*$ is loxodromic, convergent conjugations
diagonalise $A_j$ with an eigenvalue $\lambda_j$ tending
to $\lambda_*$, $\abs{\lambda_*}>1$.
By \zcref{peripheral-endpoints}, the off-diagonal
entries of the limiting peripheral matrices are nonzero.
Apply \zcref{uniform-twist-growth} to both orbits.
Thus for each fixed trace bound only a fixed finite
set of neighbours of $\gamma$ can satisfy that bound,
uniformly for sufficiently large $j$.

Choose $K\geq6$ bounding both $M$ and
$\abs{\tr A_j}$ for all large $j$.
The induced Farey subgraph
\[
 H_j=\{\alpha:
      \abs{\tr\varphi_j(\alpha)}\leq K\}
\]
is connected by
\cite[Theorem~3.1(2), Notation~3.2]{maloni2015fourholed}.
Indeed the four peripheral trace moduli are at most two,
so the threshold in that theorem is at most six.
The graph $H_j$ contains $\gamma$ and only a uniformly
bounded finite set of its neighbours. Apply
\zcref{farey-neighbour-separation} to obtain a
neighbourhood $I$ independent of large $j$ with
$I\cap H_j=\{\gamma\}$. Since $M\leq K$, this is the
desired conclusion.
\end{proof}

\begin{lem}
\label{bounded-length-modulo-twist}
Fix an essential simple curve $\gamma$ on a four-punctured
sphere and constants $0<\epsilon\leq L<\infty$.
The set of marked complete metrics satisfying
$\epsilon\leq\ell_m(\gamma)\leq L$ is compact modulo
the full Dehn twist about $\gamma$.
More precisely, each such metric can be written
$m=T_\gamma^n\widehat m$, where the metrics
$\widehat m$ range over one compact set.
\end{lem}
\begin{proof}
Cutting along $\gamma$ produces two pairs of pants,
each with two cusps and one geodesic boundary.
Each pair of pants is determined by the length
$\ell=\ell_m(\gamma)$. The gluing is specified by a
Fenchel--Nielsen twist parameter $\tau$, and a full
twist changes $\tau$ by $\ell$. Choose $n$ so that
the reduced twist lies in $[0,\ell]$. The parameters
of $\widehat m$ then lie in the compact set
\[
 \{(\ell,\tau):\epsilon\leq\ell\leq L \;\text{and}\; 0\leq\tau\leq\ell\}.
\]
Continuity of Fenchel--Nielsen coordinates proves
compactness.
\end{proof}

\begin{prp}
  \label{prp:jordan-rational-parabolic}
  Let $a,b\in\{3,4,\ldots,\infty\}$, let $s\in\mc B$ be rational with curve $\gamma_s$, let $(z_j)$ be a sequence in
  $\mc U$ with $z_j\to s$, and suppose that $F(z_j)\to\rho_*\in\C$. Then the image of $\gamma_s$ under
  $\varphi_{\rho_*}$ is parabolic.
\end{prp}
\begin{proof}
  By \zcref{lem:jordan-analytic-compactness,lem:jordan-algebraic-closedness},
  pass to a faithful discrete algebraic limit $\varphi_*$.
  Suppose $\varphi_*(\gamma_s)$ is loxodromic. Choose shortest
  curves $\alpha_j$ as in \zcref{lem:jordan-short-curves}. Their
  slopes tend to $s$ and their ambient lengths are bounded, so their
  trace moduli are bounded, using
  $\abs{\tr A}\le2\cosh(\ell(A)/2)$.
  Lemma~\ref{lem:jordan-trace-exclusion} implies
  $\alpha_j=\gamma_s$ for all large $j$.

Its conformal length is at most $L$. It is also bounded
below by a positive constant: otherwise
\zcref{cover-length-transfer} would force the ambient
length of $\gamma_s$ to tend to zero along a subsequence,
contrary to the loxodromic limiting holonomy.
Apply \zcref{bounded-length-modulo-twist} to write
$m_j=T_{\gamma_s}^{n_j}\widehat m_j$, with
$\widehat m_j$ in a compact set. We use the convention
$\ell_{m_j}(T_{\gamma_s}^{n_j}\eta)
=\ell_{\widehat m_j}(\eta)$.

Since $m_j$ converges to a Thurston boundary point,
it leaves every compact subset of Teichm\"uller space.
Consequently $\abs{n_j}\to\infty$ after discarding finitely
many terms. For a fixed Farey neighbour $\eta$ of
$\gamma_s$, compactness of the reduced metrics bounds
$\ell_{m_j}(T_{\gamma_s}^{n_j}\eta)$.
The cover-length estimate and
$\abs{\tr A}\leq2\cosh(\ell(A)/2)$ then bound
the trace moduli of these curves. This contradicts
\zcref{uniform-twist-growth} applied to their twist
orbit. Thus $\varphi_*(\gamma_s)$ is not loxodromic.

Since $\varphi_*$ is discrete and faithful and
$\gamma_s$ has infinite order (\zcref{lem:farey-infinite-order}), $\varphi_*(\gamma_s)$
is parabolic.
\end{proof}

\section{Symmetries, rational labels and injectivity}\label{sec:jordan-symmetries}
The two symmetries of \zcref{cor:slice-symmetries}, transported through $F$, pin the boundary parametrisation down
enough to give injectivity at every rational label once the rational limits have been identified.

\begin{lem}
  \label{lem:conjugation-boundary}
  Let $a,b\in\{3,4,\ldots,\infty\}$. Write $w=e^{\pi iz}$, so that
  $\mc U$ is identified with $\mathbb D^*=\{0<\abs{w}<1\}$ and a label
  $s\in\mc B$ with the boundary point $w=e^{\pi is}$. Then
  \begin{enumerate}
    \item the involution $\rho\mapsto c-\rho$ corresponds to $w\mapsto-w$, that is to $s\mapsto s+1$ on $\mc B$, and $J(s+1)=c-J(s)$ whenever the full boundary limit $J(s)=\lim_{z\to s}F(z)$ exists;
    \item the involution $\rho\mapsto\bar\rho$ corresponds to $w\mapsto\bar w$, that is to $s\mapsto-s$ on $\mc B$. Equivalently
          $F(-\bar z)=\overline{F(z)}$ on $\mc U$; and $J(-s)=\overline{J(s)}$ whenever the full boundary limit $J(s)=\lim_{z\to
              s}F(z)$ exists.
  \end{enumerate}
\end{lem}
\begin{proof}
  In the coordinate $w$ the maps $z\mapsto z+1$ and $z\mapsto-\bar z$ are
  $w\mapsto-w$ and $w\mapsto\bar w$, so both statements are
  \zcref{prp:jordan-marking}(2).  
  
  Finally, if $z_j\to s$ then $-\bar z_j\to-s$ and
  $F(-\bar z_j)=\overline{F(z_j)}\to\overline{J(s)}$. Likewise $z_j+1\to s+1$ and $F(z_j+1)=c-F(z_j)\to c-J(s)$.
\end{proof}

For the infinite-order elements below, \df{primitive}
means not a proper power of a group element.

\begin{lem}
\label{primitive-lifts}
Let $N\normal G$ have finite index, and let $w\in G$ have infinite
order. Suppose that, for every integer $k\ne0$,
\[
 C_G(w^k)=N_G(\langle w^k\rangle)=\langle w\rangle.
\]
Let $m$ be the order of the image of $w$ in $G/N$. Then
\[
 N\cap\langle w\rangle=\langle w^m\rangle.
\]
Each element $gw^mg^{-1}$ is primitive in $N$. Moreover,
$g_1w^mg_1^{-1}$ and $g_2w^mg_2^{-1}$ are conjugate in $N$, up to
inversion, if and only if
\[
 Ng_1\langle w\rangle=Ng_2\langle w\rangle.
\]
Thus the components of the full lift of a simple curve representing
$w$ are primitive and represent distinct unoriented conjugacy
classes in the covering three-manifold.
\end{lem}
\begin{proof}
The equality of cyclic subgroups follows from the definition of
$m$. Suppose first that $v^r=w^m$, with $v\in N$ and $r\ge2$.
Then $v$ commutes with $w^m$, so $v=w^k$ for some integer $k$.
Since $v\in N$, we have $k=mq$ for some integer $q$. The equality
$v^r=w^m$ would imply $qr=1$, which is impossible. Conjugation
gives the same conclusion for $gw^mg^{-1}$, since $N$ is normal.

If the displayed conjugates are conjugate in $N$ up to inversion,
there is $n\in N$ such that
\[
 ng_2w^{\varepsilon m}g_2^{-1}n^{-1}
   =g_1w^mg_1^{-1},\qquad \varepsilon\in\{1,-1\}.
\]
Hence $g_1^{-1}ng_2$ normalises $\langle w^m\rangle$ and belongs
to $\langle w\rangle$. This gives equality of the double cosets.
Conversely, equality of the double cosets gives conjugacy in $N$.
The final assertion follows from the usual path-lifting
identification of the lifted components with
$N\backslash G/\langle w\rangle$.
\end{proof}

\begin{lem}
\label{equivariant-pinching}
Let $\Gamma_0=\Gamma^{a,b}_{\rho_0}$ be a group in the slice, with
$a,b\ge3$, and let $K_0=\varphi_{\rho_0}(N)$ be the fixed normal
manifold cover. Let $\gamma_s$ be an essential simple curve of
finite rational slope on the marked conformal boundary. There is
a sequence of quasiconformal deformations of $\Gamma_0$ whose
conformal structures converge to the pinching of $\gamma_s$ with
bounded twist, and whose manifold covers have a geometrically
finite algebraic limit. The only new maximal parabolic classes
of that limit are those represented by the components of the
full lift of $\gamma_s$. The complementary conformal pieces
retain the markings and orientations of the original surface.
\end{lem}
\begin{proof}
Put $w=W_s$, and let $m$ be the order of $w$ in $D=G/N$.
Lemma~\ref{lem:farey-primitive}, together with the same axis
argument applied to powers, verifies the hypothesis of
Lemma~\ref{primitive-lifts}. The full lift of $\gamma_s$ is
therefore a disjoint family of primitive simple curves in
$\Omega(\Gamma_0)/K_0$, in distinct unoriented conjugacy classes.
Every lifted curve represents a loxodromic element, because
$\rho_0$ lies in the slice. These are the curve hypotheses of
\cite[Theorem~5.1]{ohshika98}.

We use the annular construction in the proof of that theorem.
Choose a conformal annulus $A$ around $\gamma_s$ downstairs,
disjoint from the marked points, and write
\[
 A=(\R/\Z)\times(0,M),\qquad z=u+iv.
\]
Stretch $A$ by $u+iv\mapsto u+itv$, $t\ge1$, and extend the
resulting Beltrami coefficient by zero off $A$. Pull this
coefficient back to $\Omega(\Gamma_0)/K_0$. By construction the
pullback is $D$-invariant. A lifted annulus has coordinate
$u\in\R/m\Z$ and modulus $M/m$; after stretching its modulus is
$tM/m$. Thus all the lifted core curves have extremal length
at most $m/(tM)$, which tends to zero. No horizontal displacement
is introduced, so the twist parameters stay bounded.

The coefficient vanishes on the complement of these annuli.
To check the compactness input in Ohshika's proof, choose the
additional, disjoint auxiliary curves used there, and shrink
$A$ so that the full lift of $A$ misses those curves and small
annular neighbourhoods of them. This can be done downstairs:
there are only finitely many deck translates to avoid. Each
auxiliary annulus retains its conformal modulus, so it gives a
uniform upper bound for the extremal length of its core curve.
The compactness and complementary-piece arguments in
\cite[proof of Theorem~5.1, pp.~155--157]{ohshika98}
therefore apply to this invariant sequence. They give a
geometrically finite algebraic subsequential limit, exactly the
specified additional parabolic classes, and the complementary
conformal pieces in the original marking class.

Because the coefficient is $D$-invariant, the quasiconformal
conjugacies deform $\Gamma_0$ itself as well as $K_0$. The
conjugacies preserve orientation, and on the complements of the
pinched annuli they are conformal. The limiting pieces inherit
these markings and orientations. Finally, an annulus of modulus
tending to infinity pinches its core; since its twist is bounded,
the downstairs structures converge to the rational slope $s$.
\end{proof}

\begin{prp}\label{prp:rational-end-data}
  Let $a,b\in\{3,4,\ldots,\infty\}$ and let $s\in\mc B$ be rational.  Then $K_s$ is a single point $J(s)$, $F$ has a
  full limit at $s$, and $\Gamma^{a,b}_{J(s)}$ is geometrically finite with the
  complete oriented end invariants $\mc E(s)$:  its parabolic elements are the
  inherited ones and the conjugates of the non-trivial powers of $W_s$, and
  its conformal boundary consists of the two three-pointed orbifolds
  complementary to $\gamma_s$, with the marking and orientation induced from
  $S[a,b]$. Moreover $J(0)=\mb R^{a,b}$ and $J(1)=\mb L^{a,b}$.
\end{prp}
\begin{proof}
Set $P_s(\rho)=(\Phi_s^{a,b}(\rho))^2-4$. The polynomial $P_s$
is nonzero: at every point of the slice, $W_s$ is loxodromic,
so $P_s$ cannot vanish identically. Every cluster point in $K_s$
makes $W_s$ parabolic, by
\zcref{prp:jordan-rational-parabolic}. Consequently
\[
 K_s\subseteq P_s^{-1}(0).
\]
The cluster set is nonempty and connected, while $P_s^{-1}(0)$
is finite. Lemma~\ref{lem:jordan-finite-cluster} therefore gives
$K_s=\{J(s)\}$ and the full limit of $F$ at $s$.

Apply Lemma~\ref{equivariant-pinching} to one interior group.
The resulting parameters are $F(z_j)$ with $z_j\to s$, so their
normalised representations converge to
$\varphi_{J(s)}$. The corresponding normalised manifold covers
converge to $\varphi_{J(s)}(N)$; the geometrically finite limit
provided by the pinching lemma is a conjugate of this marked
limit. The cover has exactly the new parabolic classes carried
by the lifts of $\gamma_s$. Geometric finiteness passes to the
finite quotient. The quotient has exactly one new maximal
parabolic class downstairs, namely
$\langle W_s\rangle$. Indeed, any parabolic element downstairs
has a nonzero power in $N$, and the centraliser calculation of
Lemma~\ref{lem:farey-primitive} identifies the root of each new
lifted class with a conjugate of a power of $W_s$.

The complementary conformal orbifolds are the two components of
$S[a,b]\setminus\gamma_s$ with a puncture at each new boundary
curve. Their three marked points determine their conformal
structures uniquely. The pinching lemma also retains their
markings and orientations. Thus the normalised group at $J(s)$
has the complete datum $\mc E(s)$. 

Along each of the two radii $F$ tends to $\infty$ as $\abs{w}\to0$, hence to the finite endpoint of the corresponding
Fuchsian ray as $\abs{w}\to1$. So the two labels fixed by \zcref{lem:conjugation-boundary}(2) carry the real boundary
values $ J(1)=\mb L^{a,b} $ and $ J(0)=\mb R^{a,b} $.
\end{proof}

\begin{prp}\label{prp:rational-injectivity}
Let $a,b\in\{3,4,\ldots,\infty\}$. The map $J$ is injective on the rational points of
$\mathcal B$.
\end{prp}
\begin{proof}
Suppose $J(s)=J(t)$ with $s,t\in\mathcal B$ rational.
By \zcref{prp:rational-end-data} at $s$ the group has
  one class of maximal accidental parabolic subgroups, that of
  $\langle W_s\rangle$, and $W_t$ is parabolic there
  (\zcref{prp:jordan-rational-parabolic});  both words are primitive, so $W_t$
  is conjugate to $W_s^{\pm1}$, and $t=\pm s$ by \zcref{lem:farey-primitive}.
  
  If $t=-s\ne s$, conjugation symmetry makes $J(s)$ real.
By \zcref{lem:real-boundary}, $J(s)$ equals $J(\varepsilon)$
for some $\varepsilon\in\{0,1\}$. Applying the already proved
implication ``equal rational images imply labels equal up to
sign'' to $s$ and $\varepsilon$ gives
$s=\pm\varepsilon=\varepsilon$ in $\R/2\Z$. Hence $-s=s$,
contrary to our assumption. Therefore $s=t$.
\end{proof}

\section{The irrational labels on the fixed cover}
\label{sec:jordan-irrational}
Let $(H,P)$ be the cover of the standard core corresponding to the subgroup
$N$ of \zcref{lem:jordan-cover}:  a handlebody of genus $\Rank N$,
pared by the preimages of the paring annuli, one for each inherited cusp,
with free boundary $\widetilde S$, and let $\pi:\widetilde S\to S[a,b]$ be the
induced branched covering.  When $a,b<\infty$ the surface $\widetilde S=\partial H$
is closed, connected and of genus $\Rank N$;  for $(a,\infty)$ it
is a sphere with $2a$ punctures, and for $(\infty,\infty)$ the four-punctured
sphere.  By \zcref{lem:standard-core}(3), $\pi_1(\widetilde S)\to\pi_1(H)=N$ is
onto, so $(H,P)$ is a pared compression body without constituents with
distinguished free side $\widetilde S$, in the sense of
\cite{namazi2012nonrealizability}.

For a measured lamination $\mu$ on $S[a,b]$, write
$\widetilde\mu=\pi^{-1}(\mu)$ with the transferred
transverse measure. The full-lift map is continuous and
positively homogeneous; on the cone of measures
supported on a fixed lamination it is linear.
For irrational $s$, choose a nonzero transverse measure
on $\lambda_s$ and put $\nu_s=\widetilde\lambda_s$. Its scale will not matter.

We use the compact free side when discussing maps of pared
manifolds, and its punctured interior when discussing complete
hyperbolic metrics and measured laminations. A relative end means
an end after the prescribed cusp neighbourhoods have been removed.
The surface $\widetilde S$ is connected and compressible, and is
the only free side of $(H,P)$. Thus $(H,P)$ is a non-trivial
pared compression body without constituents.

By \zcref{lem:lift-fills,lem:lift-minimal,prp:masur-admissible},
the support $\abs{\nu_s}$ is minimal and filling, and $[\nu_s]$
belongs to the Masur domain of $(H,P)$.

\begin{lem}
\label{vanishing-length-nonrealisation}
Let $(C,P)$ be a pared compression body, let $S$ be its
distinguished free side, and let
$\psi_j\to\psi_\infty$ algebraically in $AH(C,P)$.
Suppose that $\eta_j$ are weighted simple multicurves on $S$,
each with at most $q$ components, such that
\[
 \eta_j\longrightarrow\nu\neq0,
 \qquad \ell_{\psi_j}(\eta_j)\longrightarrow0.
\]
Assume that $\abs{\nu}$ is minimal and filling and that $[\nu]$
belongs to the Masur domain. Then $\abs{\nu}$ is not realised in
$\IH^3/\psi_\infty(\pi_1C)$ in the marking class.
\end{lem}
\begin{proof}
Fix a complete finite-area hyperbolic metric $m$ on $S$.
Since $\ell_m(\eta_j)\to\ell_m(\nu)>0$, one component of
$\eta_j$, written $b_jc_j$, satisfies
\[
 b_j\ell_m(c_j)\geq\frac{\ell_m(\nu)}{2q}
\]
for all sufficiently large $j$. Its $m$-length is also bounded
above by $\ell_m(\eta_j)$. Compactness of the sets of bounded
$m$-length in $\ML(S)$ gives, after passage to a subsequence,
$b_jc_j\to\mu\neq0$. Since the components of each multicurve
are disjoint,
\[
 i(b_jc_j,\eta_j)=0,
 \qquad\text{and hence}\qquad i(\mu,\nu)=0.
\]
A measured lamination having zero intersection with a filling
minimal lamination is supported on that lamination. Thus
$\abs{\mu}=\abs{\nu}$.

The simple geodesics $c_j$ avoid fixed sufficiently small cusp
neighbourhoods. Passing to another subsequence, their supports
converge in the Hausdorff topology to a geodesic lamination $L$.
Weak convergence implies $\abs{\nu}\subseteq L$. Since $\abs{\nu}$
is filling, $L\setminus\abs{\nu}$ consists of finitely many isolated
non-compact leaves in complementary regions. These are the
additional diagonals which can appear in a Hausdorff limit.

Suppose that $\abs{\nu}$ is realised in the limiting manifold.
Every such finite extension $L$ is then realised as well; see
\cite[proof of Theorem~8.1, Claim~2]{namazi2012nonrealizability}.

Choose a sufficiently straight realised train track
carrying $L$, as in
\cite[Lemma~6.9]{namazi2012nonrealizability}.
Hausdorff convergence implies that this track also
carries $c_j$ for all sufficiently large $j$.
Its finitely many branches retain their near-straight
realisations under algebraic convergence, so
\cite[Proposition~6.10]{namazi2012nonrealizability}
gives a constant $c>0$, independent of large $j$, such that
\[
 \ell_{\psi_j}(c_j)\geq c \ell_m(c_j).
\]
The proposition first gives this comparison for the intrinsic
metric of the realising pleated surface. Replacing that fixed
metric by $m$ changes the constant only: their length functions
have a positive minimum ratio on the compact space $\PML(S)$.
It follows that
\[
 \ell_{\psi_j}(\eta_j)
 \geq b_j\ell_{\psi_j}(c_j)
 \geq\frac{c\ell_m(\nu)}{2q}>0,
\]
contrary to the assumed convergence to zero.
\end{proof}

\begin{lem}\label{lem:jordan-nonrealisation}
  Let $s\in\mc B$ be irrational, let $z_j\to s$, and suppose $\rho_j=F(z_j)\to\rho_*$.
  Put $\psi_j=\varphi_{\rho_j}|_N$, $\psi_*=\varphi_{\rho_*}|_N$ and
  $M_*=\IH^3/\psi_*(N)$.  Then $\abs{\nu_s}$ is not realised by a pleated surface in
  $M_*$ in the homotopy class of the marking.
\end{lem}
\begin{proof}
By \zcref{lem:jordan-short-curves}, there are shortest curves
$\alpha_j$ and numbers $t_j\to0$ such that
\[
 \eta_j=t_j\widetilde\alpha_j\longrightarrow\nu_s\neq0,
 \qquad \ell_{\psi_j}(\eta_j)\longrightarrow0.
\]
The full lift of a simple curve has at most $d=[G:N]$ components.
The representations $\psi_j\to\psi_*$ lie in $AH(H,P)$ by
\zcref{lem:jordan-algebraic-closedness}. Finally,
\zcref{lem:lift-fills,lem:lift-minimal,prp:masur-admissible}
give minimality, filling, and the Masur-domain condition for
$\nu_s$. Apply \zcref{vanishing-length-nonrealisation}.
\end{proof}

We use the marking-sensitive form of the Ending Lamination
Theorem: if an orientation-preserving homeomorphism of standard
pared cores matches the peripheral markings and the complete
end invariants, its extension over the ends is properly homotopic,
on the non-cuspidal parts, to an orientation-preserving isometry
\cite[Theorem~1.5.4]{bowditch-elt}.
The isometry therefore realises the prescribed isomorphism of
fundamental groups, up to an inner automorphism. After lifting
to $\IH^3$, it gives the corresponding equivariant
M\"obius conjugacy. In the application below every relative end is degenerate,
so reversing the target orientation introduces no
conformal-boundary condition; ending-lamination supports
are unchanged. For an orientation-reversing homeomorphism
in this setting, apply the statement after reversing the
target orientation.
This gives an anti-M\"obius conjugacy, or equivalently a
M\"obius conjugacy to the reflected representation. We match
supports of ending laminations; their transverse measures are
not part of the end invariant.

\begin{thm}\label{thm:jordan-irrational}
  Let $a,b\in\{3,4,\ldots,\infty\}$ and let $s\in\mc B$ be irrational.
  \begin{enumerate}
    \item Let $\rho_*\in K_s$, and let $(C_*,P_*)$ be a standard relative compact core of $M_*=\IH^3/\varphi_{\rho_*}(N)$. There is a
          homeomorphism of pared manifolds $h_s:(H,P)\to(C_*,P_*)$ inducing the marking on fundamental groups, possibly reversing
          orientation, which carries $\abs{\nu_s}$ to the ending lamination of the end facing $h_s(\widetilde S)$. Consequently $P_*$
          consists of the inherited cusps, $M_*$ has exactly one relative end, which is degenerate, $\Gamma^{a,b}_{\rho_*}$ has
          no parabolic element other than the inherited ones, and $\Lambda(\Gamma^{a,b}_{\rho_*})=\hat\C$.
    \item $K_s$ is a single point $J(s)$, at which $F$ has a full limit.
  \end{enumerate}
\end{thm}
\begin{proof}
(1) Such a standard relative compact core exists by tameness
\cite{agol,calegarigabai}. Choose $z_j\to s$ with $F(z_j)\to\rho_*$ and put
$\psi_* =\varphi_{\rho_*}|_N$. By
\zcref{lem:jordan-algebraic-closedness},
$\psi_*\in AH(H,P)$. The pared compression body $(H,P)$ is non-trivial
and has no constituents. The lamination $\abs{\nu_s}$ is filling,
lies in the Masur domain by \zcref{prp:masur-admissible}, and
is not realised by \zcref{lem:jordan-nonrealisation}.

Apply~\cite[Theorem~9.1]{namazi2012nonrealizability}.
Its hypothesis concerning curves on constituents is vacuous.
It gives a pared homeomorphism
\[
 h_s:(H,P)\longrightarrow(C_*,P_*)
\]
in the proper homotopy class of the marking, carrying
$\abs{\nu_s}$ onto the ending lamination of the end facing
$h_s(\widetilde S)$. The theorem states containment in the
ending lamination; equality follows from minimality of the
ending lamination and the fact that $h_s(\abs{\nu_s})$ is nonempty.

Since $h_s$ is a homeomorphism of pared pairs,
$P_*=h_s(P)$ and $h_s(\widetilde S)$ is the entire free side.
Thus there is exactly one relative end, that end is degenerate,
and the manifold cover has precisely the inherited cusps.
There is no geometrically finite end, so
$\Omega(\psi_*(N))=\emptyset$.

The same absence of accidental parabolics holds downstairs.
Indeed, a power of every element of $G$ lies in $N$. A new
parabolic downstairs would therefore give a parabolic upstairs.
When an infinite cyclic free factor is present, that factor is
root-closed in the free product: an element with a nontrivial
power conjugate into the factor is itself conjugate into the
factor. Thus an upstairs inherited cusp can only come from an
inherited cusp downstairs. Finally, finite-index subgroups have
the same limit set, so
$\Lambda(\Gamma^{a,b}_{\rho_*})=\hat\C$.

(2) Fix $\rho_0\in K_s$ and choose the marked homeomorphism
$h_0$ supplied by (1). For any $\rho\in K_s$, choose $h_\rho$
in the same way. The map $h_\rho h_0^{-1}$ identifies the
pared cores in the marking class and carries the unique ending
lamination to the unique ending lamination. Extending over the
product ends gives the corresponding proper map of manifolds.

If $h_\rho h_0^{-1}$ preserves orientation, \zcref{thm:elt} gives a M\"obius transformation $T$ such that
$T\varphi_{\rho_0}(n)T^{-1}=\varphi_\rho(n)$ for every $n\in N$. By part~(1) the limit set of $\varphi_\rho(N)$ is
$\hat\C$, so $\varphi_\rho(N)$ contains two loxodromic elements without a common fixed point. By
\zcref{lem:normal-subgroup-rigidity}, applied to the representations $T\varphi_{\rho_0}T^{-1}$ and $\varphi_\rho$ of
$G$, these two representations agree on $G$, and
\zcref{prp:marked-traces} gives $\rho=\rho_0$.
If $h_\rho h_0^{-1}$ reverses orientation, reflect the
target and apply the same argument to obtain
$\rho=\overline{\rho_0}$.

Therefore
\[
 K_s\subseteq\{\rho_0,\overline{\rho_0}\}.
\]

By \zcref{lem:jordan-finite-cluster}, $K_s=\{J(s)\}$
and $F$ has the full limit $J(s)$ at $s$.
\end{proof}
 
\begin{lem}
\label{full-limit-set-strong}
Let $C$ be a compact hyperbolisable $3$-manifold and let
$\psi_j:\pi_1C\to\PSL(2,\C)$ be discrete faithful
representations converging algebraically to a non-elementary
discrete faithful representation $\psi_\infty$. Suppose that
$\psi_\infty(\pi_1C)$ is topologically tame and has limit
set $\hat\C$. Then the convergence is strong.
\end{lem}
\begin{proof}
Pass to any subsequence having a geometric limit $\widehat K$.
The usual J{\o}rgensen compactness argument gives a Kleinian
geometric limit containing $K=\psi_\infty(\pi_1C)$.
If $g\in\widehat K\setminus K$, apply
\cite[Proposition~3.7]{andersoncanarymccullough00}
with both tame subgroups equal to $K$. It gives
\[
 \#\bigl(\Lambda(K)\cap g\Lambda(K)\bigr)\leq1.
\]
Both limit sets in the intersection equal $\hat\C$, which is
impossible. Thus $\widehat K=K$. Every subsequence has a further
subsequence with this geometric limit, so the entire sequence
converges geometrically to $K$.
\end{proof}

\begin{lem}
\label{finite-index-strong}
Let $N\leq G$ have finite index. Let
$\varphi_j:G\to\PSL(2,\C)$ converge algebraically to
$\varphi_\infty$, and suppose that all these representations
have discrete image. If
$\varphi_j(N)\to\varphi_\infty(N)$ geometrically, then
$\varphi_j(G)\to\varphi_\infty(G)$ geometrically.
\end{lem}
\begin{proof}
Choose right-coset representatives $c_1,\ldots,c_d$ for $N$
in $G$. Consider any convergent sequence
$\varphi_j(g_j)\to h$. Write $g_j=n_jc_{i_j}$ and pass to a
subsequence on which $i_j=i$ is constant. Then
\[
 \varphi_j(n_j)
 =\varphi_j(g_j)\varphi_j(c_i)^{-1}
 \longrightarrow h\varphi_\infty(c_i)^{-1}.
\]
Geometric convergence of the subgroup puts this limit in
$\varphi_\infty(N)$, so $h\in\varphi_\infty(G)$.
Conversely each $\varphi_\infty(g)$ is the limit of the fixed-word
sequence $\varphi_j(g)$. These are the two defining conditions
for geometric convergence.
\end{proof}

\begin{lem}\label{lem:jordan-strong}
  Let $s\in\mc B$ be irrational, $\rho_*\in K_s$, and $\rho_j\in\overline{\mc R^{a,b}}$
  with $\rho_j\to\rho_*$.  Then $\Gamma^{a,b}_{\rho_j}\to\Gamma^{a,b}_{\rho_*}$
  geometrically, so the convergence of the normalised representations is strong.
  This holds for finite and infinite orders and along every approach.
\end{lem}
\begin{proof}
Put $\psi_j=\varphi_{\rho_j}|_N$ and
$\psi_* =\varphi_{\rho_*}|_N$. Algebraic closedness gives
faithful discrete representations and algebraic convergence
$\psi_j\to\psi_*$. By \zcref{thm:jordan-irrational}(1),
$\Lambda(\psi_*(N))=\hat\C$. The group $\psi_*(N)$ is
finitely generated and is topologically tame
\cite{agol,calegarigabai}. Therefore
\zcref{full-limit-set-strong} gives
$\psi_j(N)\to\psi_*(N)$ geometrically. Apply
\zcref{finite-index-strong} to the fixed subgroup $N\leq G$.
\end{proof}

\begin{lem}
\label{invariant-support-measure}
Let $L$ be the support of a nonzero measured lamination on a
finite-type hyperbolic surface $S$. If a mapping class $\kappa$
preserves $L$, then $\kappa$ fixes the projective class of some
nonzero measured lamination supported on $L$. If $L$ is minimal,
that measure has support exactly $L$.
\end{lem}
\begin{proof}
Fix a hyperbolic metric $m$. The transverse measures supported
on $L$ form a closed cone in a finite-dimensional weight space.
The section
\[
 Q_m=\{\mu:\operatorname{supp}\mu\subseteq L,
                  \ \ell_m(\mu)=1\}
\]
is nonempty, compact and convex. The map
\[
 T(\mu)=\frac{\kappa_*\mu}{\ell_m(\kappa_*\mu)}
\]
is a continuous map $Q_m\to Q_m$. A fixed point of $T$, supplied
by Brouwer's theorem, gives the required invariant projective
measure. If $L$ is minimal, every nonzero measure supported on
$L$ has full support.
\end{proof}

\begin{lem}
\label{masur-support-finite-order}
Let $(C,P)$ be a non-trivial pared compression body with free
side $S$. Suppose that a homeomorphism of $(C,P)$ induces an
orientation-preserving mapping class $\kappa$ on $S$ and
preserves the support of a minimal filling Masur-domain
lamination $\nu$. Then $\kappa$ has finite order.
\end{lem}
\begin{proof}
By \zcref{invariant-support-measure}, $\kappa$ fixes
$[\mu]$ for a measure with support $\abs{\nu}$. The stabiliser
of the projective class of an arational measured lamination is
virtually cyclic; any infinite-order element of that stabiliser
has a nonzero power which is pseudo-Anosov
\cite{mccarthypapadopoulos89,ivanov92}.

If $\kappa$ had infinite order, some nonzero power
$\theta=\kappa^n$ would be pseudo-Anosov with attracting
lamination supported on $\abs{\nu}$, replacing $n$ by $-n$ if
needed. Choose a meridian $\delta$ on $S$. Since $\theta$
extends over the compression body, all curves
$\theta^j(\delta)$ are meridians. North-south dynamics gives
\[
 [\theta^j(\delta)]\longrightarrow[\lambda_+(\theta)].
\]
This is a sequence of meridians converging to a measure with
support $\abs{\nu}$, contrary to the Masur-domain alternative in
\cite[Lemma~6.1]{namazi2012nonrealizability}.
Thus $\kappa$ has finite order.
\end{proof}

\begin{lem}
\label{finite-order-marking-kernel}
Let $a,b\in\{3,4,\ldots,\infty\}$ and let $(H,P)$ be the cover of \zcref{sec:jordan-irrational}.
Let $k:(H,P)\to(H,P)$ preserve orientation and induce an inner
automorphism of $N=\pi_1H$. Suppose that the mapping class of
$k|_{\widetilde S}$ has finite order. Then $k|_{\widetilde S}$ is isotopic
to the identity.
\end{lem}
\begin{proof}
First suppose that $P=\emptyset$. Let
\[
 V=\ker\bigl(H_1(\partial H;\Z)\to H_1(H;\Z)\bigr).
\]
This is the meridian Lagrangian. Since $k_*$ is inner on $N$,
it acts trivially on $H_1(H;\Z)$. In a symplectic basis whose
first half spans $V$, preservation of the intersection form
therefore gives
\[
 k_* =\begin{pmatrix}I&B\\0&I\end{pmatrix}.
\]
The finite-order hypothesis implies $mB=0$ for some positive
integer $m$, hence $B=0$. Thus the boundary mapping class acts
trivially on integral homology.

By Nielsen realisation, represent that finite-order mapping
class by a periodic orientation-preserving homeomorphism $u$
\cite{kerckhoff83}. If $u$ is nontrivial, its fixed points
are isolated and have index $+1$. Its Lefschetz number is
therefore nonnegative. Trivial action on homology instead gives
$L(u)=2-2g<0$, where $g=\operatorname{genus}(\partial H)\geq2$.
This contradiction proves that the boundary class is trivial.

Now suppose that an order is infinite. The free side is a
sphere with $2a$ punctures, or with four punctures in the
classical case. Its positively oriented peripheral classes map
to the pairwise distinct conjugacy classes
\[
 y_i,\ y_i^{-1}\quad(0\leq i<a),
 \qquad\text{or}\qquad x,x^{-1},y,y^{-1},
\]
respectively, where the $y_i=x^iyx^{-i}$ form a free basis of
$N$. An inner automorphism of $N$ preserves each class, and
orientation preservation preserves the sign of a peripheral
loop. Hence the boundary mapping class fixes every puncture.
Its periodic representative extends over the punctures to a
periodic orientation-preserving map of the sphere fixing at
least three points. A nontrivial such map has at most two fixed
points, so this representative is the identity.
\end{proof}

\begin{lem}\label{lem:stabiliser}
  Let $k$ be an orientation-preserving homeomorphism of $(H,P)$ inducing an
  inner automorphism of $N$, and suppose that $k$ preserves $\abs{\nu_s}$ up to
  isotopy for some irrational $s$.  Then $k|_{\widetilde S}$ is isotopic to
  the identity.
\end{lem}
\begin{proof}
By \zcref{lem:lift-minimal,lem:lift-fills,prp:masur-admissible},
$\abs{\nu_s}$ is minimal and filling and belongs to the Masur
domain. Apply \zcref{masur-support-finite-order} to obtain
finite order of the boundary mapping class of $k$. Since $k$
induces an inner automorphism of $N$, the conclusion follows
from \zcref{finite-order-marking-kernel}.
\end{proof}

\begin{lem}
\label{end-action-on-core}
Let $M$ be a tame hyperbolic manifold with a standard relative
compact core $(C,P)$ which is a non-trivial pared compression
body without constituents. Let $S$ be its unique free side.
Suppose that an orientation-preserving isometry $q$ preserves
the relative end and the chosen cusp truncation. Then the automorphism
of $\pi_1M$ induced by $q$ is induced by an orientation-preserving pared
homeomorphism $\bar q:(C,P)\to(C,P)$. The boundary mapping
class of $\bar q$ is the class induced by $q$ on the product
end. If the end is degenerate, then the boundary mapping class of $\bar q$ preserves the
ending lamination of the end.
\end{lem}
\begin{proof}
Use the product structure of the truncated end and write
$C_R=C\cup(S\times[0,R])$. For sufficiently large $T$, the
isometry $q$ takes $S\times[T,\infty)$ into the complement
of $C_R$. Projection along the product collar therefore gives
a map from the level-$T$ copy of $S$ to the level-$R$ copy.

This map is a homotopy equivalence of the surface, with its
peripheral structure. Indeed, the groups of the nested product
neighbourhoods $S\times[R,\infty)$ are all naturally
$\pi_1S$, and the inclusions between these neighbourhoods
induce isomorphisms. The proper maps $q$ and $q^{-1}$ give
mutually inverse maps on this stable group at the end. The
same argument preserves peripheral conjugacy classes. Thus
the projected map is homotopic, as a map of surfaces with
peripheral structure, to a homeomorphism of $S$.

Extend the product retraction by the identity on $C_R$ and
compose it with $q|_{C_T}$. Identify both extended cores with
$C$. The result is a pared homotopy equivalence $C\to C$
which maps boundary to boundary. The homotopy of its free-side
restriction can be extended over a collar, so we may assume
that this restriction is a homeomorphism. No meridian is then
mapped to a null-homotopic curve in the target free side, and
there cannot be two free sides with the same image, since there
is only one free side. The two exceptional alternatives in
\cite[Theorem~3.12]{namazi2012nonrealizability}
are excluded. That theorem gives a finite covering, of degree
one because the map induces an isomorphism on $\pi_1C$.
This is the required pared homeomorphism $\bar q$.

The homotopy stays boundary to boundary, so the boundary class
is the one induced by $q$ on the end. Its orientation is
positive, as is that of $q$. The ending lamination is intrinsic
to the marked end, so it is preserved by this class.
\end{proof}

\begin{lem}
\label{equivariant-extremal-representative}
Let $S$ be a closed or punctured surface of finite type with
$\chi(S)<0$, equipped with a complete finite-area hyperbolic
metric, and let $D$ be a
finite group of conformal automorphisms of $S$. Suppose that
$\kappa\in\Mod^{\pm}(S)$ commutes with every element of $D$
in the extended mapping class group. Then $\kappa$ has a
representative commuting with $D$ as homeomorphisms. This
representative descends to the quotient orbifold $S/D$.
\end{lem}
\begin{proof}
Let $K$ be the unique extremal quasiconformal representative
of $\kappa$ for the chosen conformal structure
\cite{imayoshi_taniguchi}. In the orientation-reversing
case use the corresponding orientation-preserving map to the
conjugate Riemann surface; the same existence and uniqueness
statement applies. For $d\in D$, the map $dKd^{-1}$ belongs
to the same mapping class and has the same maximal dilatation
as $K$, because $d$ is conformal. Uniqueness gives
$dKd^{-1}=K$. Thus $K$ commutes with $D$ and descends. It
preserves the stabiliser order of every point, so the descended
map respects the orbifold orders.
\end{proof}

\begin{lem}
\label{marking-detected-on-normal-subgroup}
Let $N\lhd G$ satisfy $C_G(N)=\{\id \}$. If an automorphism
$\alpha$ of $G$ restricts to an inner automorphism of $N$,
then $\alpha$ is inner on $G$.
\end{lem}
\begin{proof}
Compose $\alpha$ with an inner automorphism induced by an
element of $N$ so that $\alpha|_N=\id $. For every
$g\in G$ and $n\in N$, normality gives
\[
 \alpha(g)n\alpha(g)^{-1}
 =\alpha(gng^{-1})=gng^{-1}.
\]
Thus $\alpha(g)^{-1}g$ centralises $N$ and is the identity.
Hence the corrected automorphism is the identity on $G$.
\end{proof}

\begin{prp}\label{prp:irrational-injectivity}
  Let $a,b\in\{3,4,\ldots,\infty\}$.  If $s\neq t$ are irrational labels,
  then $J(s)\neq J(t)$.
\end{prp}
\begin{proof}
Suppose that $J(s)=J(t)=\rho_*$. Choose one standard relative
compact core $(C_*,P_*)$ of
$M_* =\IH^3/\varphi_{\rho_*}(N)$, and let
\[
 h_s,h_t:(H,P)\longrightarrow(C_*,P_*)
\]
be the marked homeomorphisms given by
\zcref{thm:jordan-irrational}(1). Write
$f_s=h_s|_{\widetilde S}$ and $f_t=h_t|_{\widetilde S}$.
Both maps carry the relevant lifted lamination onto the unique
ending lamination of $M_*$.

For $d\in D$, let $d_0$ be its action on $(H,P)$ and let
$d_*$ be its isometric action on $M_*$. Choose invariant cusp
neighbourhoods by lifting them from the orbifold quotient.
The isometry $d_*$ preserves the unique relative end. By
\zcref{end-action-on-core}, choose a pared homeomorphism
$\bar d_*$ of $(C_*,P_*)$ representing that end action.
Use this same choice for both $h_s$ and $h_t$.

The homeomorphism
$h_s^{-1}\bar d_*h_s d_0^{-1}$ preserves orientation and
$\abs{\nu_s}$. It induces an inner automorphism of $N$: both
$d_0$ and $\bar d_*$ induce conjugation by the same lift of
$d$ in $G$, and $h_s$ induces the fixed marking. Hence
\zcref{lem:stabiliser} gives
\begin{displaymath}
[f_s^{-1}\circ(\bar d_*|_{h_s(\widetilde S)})\circ f_s]
=[d_0|_{\widetilde S}]
\quad\text{in}\;\Mod(\widetilde S).
\end{displaymath}

The same equation holds with $t$ in place of $s$.
Consequently $k=f_t^{-1}f_s$ commutes with every deck class.
It carries $\abs{\nu_s}$ to $\abs{\nu_t}$ and is the boundary class
of $h_t^{-1}h_s$, whose action on $N$ is inner.

Choose a conformal structure on $S[a,b]$ and lift it to
$\widetilde S$. The deck group is conformal. By
\zcref{equivariant-extremal-representative}, $k$ has a
$D$-equivariant representative $K$, which descends to an
orbifold homeomorphism $\bar k$ of $S[a,b]$. Since $K$ is
in the class of $k$, the descended class carries the support
of $\lambda_s$ to the support of $\lambda_t$.

Put $Q=\pi_1^{\mathrm{orb}}(S[a,b])$ and
$B=\pi_1(\widetilde S)$, and let $q:Q\to G$ be the core
marking. The compatible covering maps give
$B=q^{-1}(N)$ and $\ker q\subset B$. Choose basepoint paths
upstairs and downstairs compatibly. Because $K$ is isotopic
to the restriction of the core homeomorphism $h_t^{-1}h_s$,
its action on $B$ preserves $\ker(B\to N)=\ker q$.
The descended map therefore induces an automorphism $\alpha$
of $G$ whose restriction to $N$ is inner. The centraliser
$C_G(N)$ is trivial, so
\zcref{marking-detected-on-normal-subgroup}
shows that $\alpha$ is inner on $G$.

The image of $\bar k(\delta)$ in $G$ is trivial. By
\zcref{lem:cutting-word,lem:farey-infinite-order}, no finite
slope has this property. Thus $\bar k(\delta)$ is isotopic to $\delta$. If $\bar k$ preserves orientation,
\zcref{lem:extension-criterion} shows that $\bar k$ extends
over the orbifold core, and \zcref{prp:twist-kernel} gives
$\bar k\in\langle T_\delta\rangle$. Thus $t=s$ in
$\mathcal B=\R/2\Z$.

If $\bar k$ reverses orientation, first compose it with the
reflection $\iota$ of \zcref{lem:fuchsian_involution}.
The composite $\iota\bar k$ preserves orientation and the
class of $\delta$, so \zcref{lem:extension-criterion} applies
to $\iota\bar k$. Its induced outer automorphism of $G$
is trivial; hence \zcref{prp:twist-kernel} gives
$\iota\bar k\in\langle T_\delta\rangle$.
Thus $t=-s$ in $\mathcal B$.
By \zcref{lem:conjugation-boundary}(2),
\[
 J(s)=J(t)=J(-s)=\overline{J(s)},
\]
so the common parameter is real. By
\zcref{lem:real-boundary}, it is one of
$\mb L^{a,b},\mb R^{a,b}$. Each of those parameters has an
accidental parabolic, whereas
\zcref{thm:jordan-irrational}(1) excludes accidental
parabolics at an irrational label. This is a contradiction.
Therefore distinct irrational labels have distinct images.
\end{proof}

\section{Completion of the Jordan argument}

\begin{prp}\label{prp:boundary-classification}
  Let $a,b\in\{3,4,\ldots,\infty\}$. Every $\rho_*\in\partial\mc R^{a,b}$ lies in a cluster set $K_s$, $s\in\mc B$.
  If $s$ is rational, $\rho_*=J(s)$ and
$\Gamma^{a,b}_{\rho_*}$ is the geometrically finite
group of
  \zcref{prp:rational-end-data};  if $s$ is irrational, $\Gamma^{a,b}_{\rho_*}$
  has no parabolic element other than the inherited ones and
  $\Lambda(\Gamma^{a,b}_{\rho_*})=\hat\C$.  In particular $K_s\inter K_t=\emptyset$
  when $s$ is rational and $t$ irrational.
\end{prp}
\begin{proof}
  Choose $\rho_j\in\mc R^{a,b}$ converging to $\rho_*$, and let $w_j=f^{-1}(\rho_j)$
  as in \zcref{lem:jordan-analytic-compactness}.  The $w_j$ do not accumulate at
  $0$, where $f$ has a pole, nor in $\mathbb D^*$, as $\rho_*\notin\mc R^{a,b}$;
  so a subsequence converges to a point of the boundary circle, with label
  $s$ say, and $\rho_*\in K_s$.  The two cases are \zcref{prp:rational-end-data}
  and \zcref{thm:jordan-irrational}(1);  a rational $J(s)$ carries the
  accidental parabolic $W_s$, and an irrational cluster point none.
\end{proof}

\begin{cor}\label{cor:one-parabolic}
  Let $\rho_*\in\partial\mc R^{a,b}$, and let $\gamma_s$ and $\gamma_t$ be
  essential simple closed curves on $S[a,b]$, neither of them the compression
  curve, whose images under $\varphi_{\rho_*}$ are parabolic.  Then $s=\pm t$
  in $\mc B$.
\end{cor}
\begin{proof}
  An accidental parabolic excludes the irrational case of
  \zcref{prp:boundary-classification}, so $\rho_*=J(u)$ with $u$ rational, and
  its accidental parabolic elements are the conjugates of the powers of
  $W_u$.  The primitive words $W_s$ and $W_t$ are therefore conjugate to
  $W_u^{\pm1}$, and \zcref{lem:farey-primitive} gives $s=\pm u$ and $t=\pm u$.
\end{proof}
For the classical slice this says that a group in the
closure has at most one conjugacy class of maximal
accidental parabolic subgroups
\cite[\S4.4]{ohshika10}.

\begin{cor}\label{cor:cusp-labels}
  For reduced $p/q\in(0,1)$ the end $x^{a,b}(p/q)$ of the rational pleating ray
  $\ms P^+_{p/q}$ (\zcref{thm:pleating_ray_structure}) is $J(-p/q)$, and
  $\overline{x^{a,b}(p/q)}=J(p/q)$.  The points $x^{a,b}(p/q)$ and $\overline{x^{a,b}(p/q)}$ are the only points of
  $\partial\mc R^{a,b}$ at which $W_{p/q}$ is parabolic, and $F^{-1}(\rho)\to-p/q$ as
$\rho\to x^{a,b}(p/q)$ along $\ms P^+_{p/q}$.
\end{cor}

\begin{proof}
  Let $x=x^{a,b}(p/q)$;  it lies in $\IH^+$ and $W_{p/q}$ is parabolic there
  (\zcref{thm:pleating_ray_structure}(4)).  Choose $\rho_j\in\ms P^+_{p/q}$ with $\rho_j\to x$.
The preimages $F^{-1}(\rho_j)$ cannot escape to the
omitted end, since $f$ has a pole there, or accumulate
in the interior. Any accumulation label $t$ therefore
satisfies $x\in K_t$. By
\zcref{prp:boundary-classification}, $t$ is rational
and $x=J(t)$. The words
$W_t$ and $W_{p/q}$ are both
  parabolic at $x$, so $t=\pm p/q$ by \zcref{cor:one-parabolic}.  The set
  $K_{p/q}$ lies in the closure of the image of the strip $0<\Re z<1$ near
  $p/q$, which is in the closed lower half-plane (\zcref{rem:jordan-sign});  so
  $t\neq p/q$ and $t=-p/q$.  Every accumulation label is therefore $-p/q$, which
proves the asserted convergence of $F^{-1}(\rho)$.
  By \zcref{lem:conjugation-boundary}(2),
  $J(p/q)=\overline{J(-p/q)}=\bar x$.  Finally a boundary point at which $W_{p/q}$
  is parabolic is $J(u)$ with $u$ rational and $u=\pm p/q$, by
  \zcref{prp:boundary-classification} and \zcref{cor:one-parabolic}.
\end{proof}

\begin{lem}
\label{bending-annulus}

Let $C\subset\IH^3$ be the convex hull of the limit
set of a Kleinian group $\Gamma$. Suppose the convex-core
boundary $\partial C/\Gamma$ has a closed bending leaf
$\gamma$ with exterior angle $\beta\in(0,\pi)$, and let
$\widetilde\gamma\subset\partial C$ be a lift. Assume
\[
 \Stab_\Gamma(\widetilde\gamma)=\langle W\rangle,
\]
where $W$ is hyperbolic of translation length $\ell>0$.
Then $\Omega(\Gamma)/\Gamma$ contains an embedded conformal
annulus, avoiding the orbifold points, whose core represents
$\gamma$ and whose modulus is $\beta/\ell$.
Let $m$ be the complete curvature $-1$ metric on the
corresponding conformal-boundary component with its cone
points deleted. Then
\[
 \ell_m(\gamma)\leq\frac{\pi\ell}{\beta}.
\]
\end{lem}
\begin{proof}
Use the upper half-space model and arrange that
$\widetilde\gamma$ is the vertical line over $0$. Choose the
direction of $W$ so that its action at infinity is
$W(z)=e^\ell z$. The two support half-planes adjacent to the
bend can be taken to lie over the rays of arguments $0$ and
$\pi-\beta$. The convex set $C$ lies in the wedge between
these half-planes and contains their common vertical edge.

Consider the open sector
\[
 L=\{z\ne0:3\pi/2-\beta<\arg z<3\pi/2\}.
\]
The vectors in $L$ have negative scalar product with both
boundary rays of the wedge. Consequently, for $z\in L$,
the Euclidean ball tangent to the boundary plane at $z$ with
radius $\abs{z}$ is tangent to the wedge precisely on its vertical
edge. Smaller balls miss the wedge, and larger balls meet
that edge. Since $C$ lies in the wedge and contains the edge,
this is also the largest horoball based at $z$ whose interior
misses $C$. Thus $L\subset\Omega(\Gamma)$ and the nearest-point
retraction sends $L$ to $\widetilde\gamma$; see the description
of this retraction in~\cite{epsteinCH}.

The retraction is $\Gamma$-equivariant. If $gL\cap L$ is
nonempty, a point of that intersection retracts to both
$g\widetilde\gamma$ and $\widetilde\gamma$. Distinct lifts of
leaves of the bending lamination are disjoint in $\IH^3$, so
$g\widetilde\gamma=\widetilde\gamma$ and $g\in\langle W\rangle$.
Therefore $L/\langle W\rangle$ embeds in
$\Omega(\Gamma)/\Gamma$. A nonidentity stabiliser of a point of
$L$ would likewise belong to $\langle W\rangle$, which is
impossible for a loxodromic cyclic group. The annulus misses
all orbifold points.

The logarithmic coordinate $\zeta=\log z$ identifies $L$ with
a strip of height $\beta$, and $W$ acts by
$\zeta\mapsto\zeta+\ell$. The quotient annulus therefore has
modulus $\beta/\ell$. Its core has length $\pi\ell/\beta$ in
the complete curvature $-1$ metric of the annulus: on a strip
$0<\Im\zeta<\beta$ the density is
\[
 \frac{\pi/\beta}{\sin(\pi\Im\zeta/\beta)}.
\]
The inclusion of the annulus in the punctured conformal
boundary is holomorphic. Schwarz--Pick makes it length
nonincreasing, and taking the geodesic representative of the
core gives the asserted inequality.
\end{proof}

\begin{prp}\label{prp:slope-conventions}
  Let $a,b\in\{3,4,\ldots,\infty\}$ and let $p/q\in(0,1)$ be reduced.  In the
  marking of \zcref{prp:jordan-marking} the bending line $\gamma(p/q)$ of the
  points of $\ms P^+_{p/q}$ is the curve of label $-p/q$.  Consequently, for every
  $\rho\in\mc R^{a,b}\inter\IH^+$, the label of the bending lamination of $\partial\ms C(\Gamma^{a,b}_\rho)$ is
  $-\pl(\rho)$ in $\R/2\Z$;
  and the curve pinched at $x^{a,b}(p/q)=J(-p/q)$ in the datum $\mc E(-p/q)$ is
  the bending line of $\ms P^+_{p/q}$.
\end{prp}
\begin{proof}
Fix a reduced rational $p/q\in(0,1)$ and let $\gamma(p/q)$ be
the bending curve on $\ms P^+_{p/q}$. The rational ray theorem
shows that $W=W_{p/q}$ is hyperbolic on this ray. By
\zcref{lem:farey-primitive}, the stabiliser of its axis is
$\langle W\rangle$. Lemma~\ref{bending-annulus} therefore
applies and gives
\[
 \ell_{m_\rho}(\gamma(p/q))
       \leq\frac{\pi\ell_\rho(W)}{\beta_\rho}.
\]
As $\rho$ approaches the cusp $x^{a,b}(p/q)$ along the ray,
$\ell_\rho(W)\to0$ and $\beta_\rho\to\pi$
(\zcref{thm:pleating_ray_structure,cor:bending-limits}). Hence
the conformal length of $\gamma(p/q)$ tends to zero.

By \zcref{cor:cusp-labels} the corresponding points of $\mc U$ approach
$-p/q$ modulo $2$. Lift a terminal subarc to a small half-disc centred at $-p/q$
in $\IH^2$ on which the quotient map is injective. In this lift the
bending curve has a fixed class $\eta$, since its marked slope varies
continuously and is rational. The Thurston limit is $[\lambda_{-p/q}]$.
As in \zcref{lem:jordan-short-curves}, along a sequence tending to the
cusp there are $b_j\to0$ positive with
$b_j\ell_{m_{\rho_j}}(\eta)\to i(\lambda_{-p/q},\eta)$.
The left side tends to zero. Disjoint essential simple curves on the
four-marked sphere are isotopic, so the bending curve has label
$-p/q$ modulo $2$.

The two surface markings are transported along paths in
$U=\mathcal R^{a,b}\cap\IH^+$, as in
Section~\ref{sec:cont_pl}. On this set the markings are
single-valued, and their relative isotopy class is
locally constant. Since $U$ is connected, this class
is constant. Let $h$ be the induced comparison of finite
slope classes in $\mathbb R/2\mathbb Z$. The preceding
argument applies to every rational $r\in(0,1)$ and
gives $h(r)=-r$ modulo $2$. The action on projective
measured laminations is continuous, and rational slopes
are dense. Hence $h(\lambda)=-\lambda$ for every
$\lambda\in(0,1)$, including irrational bending slopes.
Finally, \zcref{prp:rational-end-data,cor:cusp-labels} identifies
the pinched curve at $x^{a,b}(p/q)$ with this same marked curve.
\end{proof}

\begin{thm}\label{thm:jordan-criterion}
  Let $a,b\in\{3,4,\ldots,\infty\}$.  Suppose that $F$ has a full limit
  $J(s)=\lim_{z\to s}F(z)$ at every $s\in\mc B$, and that $J$ is injective.  Then
  $F$ extends to a homeomorphism
  \[
    \overline{\mc U}\longrightarrow\overline{\mc R^{a,b}},
  \]
  and $\partial\mc R^{a,b}$ is a Jordan curve parametrised by $\mc B$. The slice $\mc R^{a,b}$ is the unbounded component
  of $\C\setminus\partial\mc R^{a,b}$ and is the interior of $\overline{\mc R^{a,b}}$.
\end{thm}
\begin{proof}
Work in the coordinate $w=e^{\pi iz}$ and write
$\widehat J(e^{\pi is})=J(s)$. Every value $J(s)$ lies on the
boundary of the slice. Indeed, it is an interior cluster value
and so lies in the closure. If it lay in the open slice,
continuity of $f^{-1}$ would contradict $w\to e^{\pi is}$.

We first verify continuity when the boundary point varies.
Suppose $\zeta_j\to\zeta$ on $\partial\mathbb D$. By the full
limit at $\zeta_j$, choose $v_j\in\mathbb D^*$ with
\[
 \abs{v_j-\zeta_j}<1/j,
 \qquad \abs{f(v_j)-\widehat J(\zeta_j)}<1/j.
\]
Then $v_j\to\zeta$, so the full limit at $\zeta$ gives
$f(v_j)\to\widehat J(\zeta)$. Hence
$\widehat J(\zeta_j)\to\widehat J(\zeta)$. The same argument,
or a split into interior and boundary subsequences, proves
continuity of the extension on $\{0<\abs{w}\leq1\}$.

Injectivity makes $\widehat J$ a continuous bijection from the
compact circle onto its image, hence a homeomorphism onto a
Jordan curve $C$. We now check that $C$ is the whole finite
boundary. If $\rho_j$ in the slice converges to a finite boundary
point $\rho_*$, the preimages $w_j=f^{-1}(\rho_j)$ cannot
accumulate at $0$, where $f$ has a pole, or at an interior point
of $\mathbb D^*$. A subsequence therefore approaches some
$\zeta\in\partial\mathbb D$, and the full limit yields
$\rho_*=\widehat J(\zeta)$. Thus
$\partial\mc R^{a,b}=C$.

The slice is connected and contains the exterior of a large
disc. Since its entire boundary is $C$, the slice is both open
and closed relative to the unbounded component of $\C\setminus C$.
It is therefore exactly that component. The Jordan curve
separates the plane into two domains, so the interior of the
closure of the unbounded domain is the same unbounded domain.

Finally set $f(0)=\infty$. The simple pole makes this extension
continuous at $0$ as a map into $\hat\C$. We have obtained a
continuous bijection from $\overline{\mathbb D}$ onto
$\overline{\mc R^{a,b}}\cup\{\infty\}$. The source is compact
and the target is Hausdorff, so this is a homeomorphism.
Removing $0$ and $\infty$ proves the stated result.
\end{proof}

\begin{thm}\label{thm:jordan-boundary}
  Let $a,b\in\{3,4,\ldots,\infty\}$.  Then $F$ extends to a
  homeomorphism $\overline{\mc U}\to\overline{\mc R^{a,b}}$;  $\partial\mc R^{a,b}$
  is a Jordan curve, parametrised by $\mc B$ through $J$;  and $\mc R^{a,b}$ is
  the unbounded component of $\C\setminus\partial\mc R^{a,b}$ and the interior of
  $\overline{\mc R^{a,b}}$. For rational $s$, the group $\Gamma^{a,b}_{J(s)}$ is
geometrically finite with complete oriented datum
$\mathcal E(s)$. For irrational $s$, it is degenerate
without accidental parabolics, and its fixed cover
has $\abs{\nu_s}$ as ending lamination under a marked
homeomorphism of pared cores.
  
\end{thm}
\begin{proof}
  Full limits exist at rational labels by \zcref{prp:rational-end-data} and at
  irrational labels by \zcref{thm:jordan-irrational}(2).  $J$ is injective on
  rational labels by \zcref{prp:rational-injectivity}, on irrational labels by
  \zcref{prp:irrational-injectivity}, and between the two kinds by
  \zcref{prp:boundary-classification}.  \zcref{thm:jordan-criterion} completes
  the proof of the assertions on $F$ and $\partial\mc R^{a,b}$. The descriptions of the groups are
  \zcref{prp:rational-end-data} and \zcref{thm:jordan-irrational}(1); the latter does not use the Ending Lamination Theorem.
\end{proof}

\begin{cor}\label{cor:jordan-consequences}
  Let $a,b\in\{3,4,\ldots,\infty\}$.
  \begin{enumerate}
  \item For irrational $\lambda\in(0,1)$, the set
\[
 \overline{\mathcal P^+_\lambda}^{ \mathbb C}
       \cap\partial\mathcal R^{a,b}
\]
is a nonempty subset of $K_{-\lambda}$. This set equals the single point $\{J(-\lambda)\}$.
    \item The rational cusps $x^{a,b}(p/q)$ and their conjugates are dense in $\partial\mc
            R^{a,b}$.
  \end{enumerate}
\end{cor}
\begin{proof}
Write $D^- =\{w:\abs{w}<1,\ \Im w<0\}$. By the sign convention,
$f(D^-)=U=\mc R^{a,b}\cap\IH^+$. For a rational
$r\in(0,1)$, the preimage of $\ms P^+_r$ is a simple arc from
$0$ to $e^{-\pi ir}$: the first endpoint follows from the pole
of $f$, and the second from \zcref{cor:cusp-labels}.
For rational $r<\lambda<r'$, these two arcs and the circular
arc between $e^{-\pi ir'}$ and $e^{-\pi ir}$ bound the
preimage of the region $\Omega(r,r')$ of
\zcref{prp:sandwich}. Therefore every accumulation label of
$f^{-1}(\ms P^+_\lambda)$ on $\partial\mathbb D$ belongs to
that circular arc. Intersecting over rational $r,r'$ leaves
only $e^{-\pi i\lambda}$.

To show that such an accumulation point exists, choose
$r_n\uparrow1$ and consider the lower semicircle
\[
 w_n(t)=r_n e^{-\pi it},\qquad 0\leq t\leq1.
\]
The function $t\mapsto\pl(f(w_n(t)))$ is continuous, with
endpoint values $0$ and $1$ on the two real rays. Choose
$t_n\in(0,1)$ with $\pl(f(w_n(t_n)))=\lambda$.
The preceding barrier argument gives
$w_n(t_n)\to e^{-\pi i\lambda}$. By
\zcref{lem:jordan-analytic-compactness}, the parameters
$f(w_n(t_n))$ have a finite convergent subsequence, whose
limit belongs to $K_{-\lambda}$ and lies on the boundary of
the slice. This proves nonemptiness.

The same barrier argument applies to the preimages of any
sequence on $\ms P^+_\lambda$ converging to a finite boundary
point; hence every such point belongs to $K_{-\lambda}$.
This cluster set is
$\{J(-\lambda)\}$ by \zcref{thm:jordan-irrational}(2).
Finally, rational labels are
dense in $\mc B$, and $J$ is a homeomorphism. Their images,
identified in \zcref{cor:cusp-labels} together with the two real
cusps, are therefore dense in the boundary.
\end{proof}

\begin{cor}
\label{pleating-coordinate-extension}
Let $a,b\in\{3,4,\ldots,\infty\}$. The
interior pleating-coordinate map
\[
 \Pi=(\theta,\PL):\mathcal R^{a,b}
       \longrightarrow(\mathbb R/2\mathbb Z)\times(0,\infty)
\]
is a homeomorphism (\zcref{prp:coordinate_system}), and $\Pi$ extends to a homeomorphism
\[
 \overline{\mathcal R^{a,b}}
       \longrightarrow(\mathbb R/2\mathbb Z)\times[0,\infty),
 \qquad J(s)\longmapsto(-s,0).
\]
\end{cor}
\begin{proof}
First, the signed slope $\theta$ extends continuously to the
boundary by $\theta(J(s))=-s$. To see this, bracket a label by
two rational labels. Their rational rays, joined through the
point at infinity, are crosscuts of the closed disc supplied
by \zcref{thm:jordan-boundary}. The region between them meets
the finite boundary in the intervening boundary arc. Every
sequence approaching an interior point of that arc is
eventually between those rays, so its signed pleating slopes
lie between the corresponding rational slopes. Shrinking the
rational brackets proves the assertion. At the two real cusps
use brackets in the circle $\R/2\Z$, with one ray in each
half-plane; the same argument applies.

There are two uniform length controls. By
\zcref{lem:farey_bound} there is, for every $R<\infty$, a constant
$M_R$ such that
\[
 \PL(\rho)\leq2\log M_R\qquad
 (\rho\in\mc R^{a,b},\ \abs{\rho}\leq R).
\]
Indeed, take $M_R$ to bound the norms of $X^{\pm1}$ and
$Y_\rho^{\pm1}$ on the closed parameter disc; the rational
word estimate is uniform in the slope and passes to irrational
slopes by \zcref{thm:irrational-length}.
At the other end, \zcref{lem:uniform-growth} gives
\[
 \abs{\rho}\leq3+\exp\PL(\rho)
 \qquad(\rho\in\mc R^{a,b}).
\]
For $\abs{\rho}\leq4$ this inequality is automatic, since $\PL>0$.
The estimate for the upper half-plane extends to the lower
half-plane by complex conjugation, and to the real rays by
the rational $q=1$ case.

Now let $\rho_j\to J(s)$ from inside the slice. The first
bound makes $u_j=\PL(\rho_j)$ bounded. If a subsequence had
$u_j\to u>0$, continuity of the interior inverse chart and
$\theta(\rho_j)\to-s$ would give
\[
 \rho_j\to\Pi^{-1}(-s,u)\in\mc R^{a,b},
\]
a contradiction. Thus $u_j\to0$, proving continuity of the
extended $\Pi$ at every boundary point.

Conversely, let $(\theta_j,u_j)\to(\theta,0)$ with $u_j>0$,
and put $\rho_j=\Pi^{-1}(\theta_j,u_j)$. The second bound
makes $(\rho_j)$ bounded. Every subsequential limit is on the
boundary, because $\PL$ is continuous and strictly positive
inside the slice. The extended slope identifies that limit
as $J(-\theta)$. All subsequential limits are therefore equal,
and $\rho_j\to J(-\theta)$. Boundary sequences themselves are
handled by continuity of $J$, so the extended inverse is
continuous. This proves the assertion.
\end{proof}

It is natural to ask how rigid the map $\Pi$ of \zcref{prp:coordinate_system} is. Set $D=\{1/\rho:\rho\in\mc R^{a,b}\}\union\{0\}$, and define the \df{radial pleating map} by
\begin{equation}\label{eq:radial-pleating-map}
  \mathcal B(re^{i\pi\vartheta})
  =\frac1{\Pi^{-1}(-\vartheta,-\log r)},\qquad
  0<r<1,\qquad \mathcal B(0)=0
\end{equation}
where the angular variable is taken modulo $2$. We show that $ \mathcal{B} $ is not quasiconformal in \zcref{thm:radial-map-not-qc}.

\begin{prp}
  \label{prp:radial-map-not-conformal}
  Let $a,b\in\{3,4,\ldots,\infty\}$. The map $\mathcal B:\mathbb D\to D$ is a homeomorphism and is not holomorphic.
  The map $\mathcal B$ extends to the closed
  disc with
  \[
    \mathcal B(e^{-i\pi s})=1/J(-s).
  \]
\end{prp}
\begin{proof}
  The homeomorphism on punctured discs follows from
  \zcref{prp:coordinate_system}.  The uniform length bounds
  \zcref{lem:farey_bound,lem:uniform-growth} give
  $\PL\to\infty$ if and only if $\abs{\rho}\to\infty$, and hence the
  extension and its inverse at zero.  For the boundary extension,
  parameters with $\PL\to0$ remain bounded and cannot accumulate in the
  slice.  Rational rays on either side of a label confine their
  accumulation points to the corresponding marked boundary arc.
  Continuity and injectivity of $J$ give the stated limit, also when
  the label varies.  Compactness then gives a homeomorphism of closures.

  Set $c_\pm=2\cos(\pi/a\pm\pi/b)$. The real-ray formulas give
  \[
    \mathcal B(r)=\frac{r}{1+c_-r+r^2},\qquad
    \mathcal B(-r)=-\frac{r}{1+c_+r+r^2}\qquad(0<r<1).
  \]
  Holomorphicity and the identity theorem would force $c_+=-c_-$, whereas
  \[
    c_++c_-=4\cos(\pi/a)\cos(\pi/b)>0.
  \]
\end{proof}
Thus the specified normalized pleating coordinates do not give a
conformal parametrization.  This answers, with the normalization
\eqref{eq:radial-pleating-map}, the conformality question in our survey~\cite{ems22M}.

Let $f=1/F_0:\mathbb D\to D$ be the marked conformal map, with $f(0)=0$. The maps $f$
and $\mathcal B$ have the same boundary values.
\begin{thm}
  \label{thm:radial-map-not-qc}
  Let $a,b\in\{3,4,\ldots,\infty\}$.  Then $\mathcal B$ is not quasiconformal.
  Equivalently, $\mathcal B^{-1}\circ f$ has no finite maximal dilatation.
\end{thm}
\begin{proof}
  Suppose that $k=f^{-1}\circ\mathcal B$ is $K$-quasiconformal.
  It fixes the unit circle pointwise.  Such maps have uniformly bounded
  displacement in the hyperbolic metric of the disc, with a bound
  depending only on $K$.  Indeed, conjugate by a disc automorphism
  sending a given point to zero, extend by the identity outside the
  disc, and apply \zcref{compact} with the fixed triple $1,i,-1$ after
  a fixed M\"obius change of coordinates. The images of $0$ stay in a compact
  subset of the disc, since every limit is a homeomorphism fixing the
  boundary pointwise.  Thus, for some $c=c(K)>0$,
  \begin{equation}\label{eq:qc-boundary-depth}
    1-\abs{k(w)}\geq c(1-\abs{w})\qquad(w\in\mathbb D).
  \end{equation}

  Fix a reduced $s=p/q\in(0,1)$, and put $\rho_T=\Pi^{-1}(s,T)$ and $w_T=e^{-T-i\pi s}$. Write $k(w_T)=e^{\pi iz_T}$,
  where $z_T\in\IH^2$ is the marked conformal-boundary parameter tending to $-p/q$, and set $y_T=\Im z_T$. By
  \eqref{eq:qc-boundary-depth},
  \begin{equation}\label{eq:qc-depth-lower}
    \liminf_{T\downarrow0}\frac{\pi y_T}{T}\geq c.
  \end{equation}
  The constant is independent of $p/q$.

  Let $S_{z_T}$ be the conformal boundary, with its four distinguished points removed, and let $\gamma_s$ be the bending
  curve. Its convex-core length is $\ell_T=2qT$. If $\beta_T$ denotes its bending angle, \zcref{bending-annulus}
  supplies an embedded annulus in the class $\gamma_s$ of modulus $\beta_T/\ell_T$.
  Monotonicity of extremal length gives
  \begin{equation}\label{eq:grafting-extremal-upper}
    \operatorname{Ext}_{S_{z_T}}(\gamma_s)
    \leq\frac{\ell_T}{\beta_T}=\frac{2qT}{\beta_T}.
  \end{equation}

  The double cover of the four-marked sphere branched at the marks is $\C/(\Z+z_T\Z)$. Its Euclidean metric descends to a
  conformal metric of area $y_T/2$ on the sphere. Each representative of $\gamma_s$ lifts to a curve of primitive
  homology class $\pm(p,q)$, so its length in this metric is at least $\abs{p+qz_T}$. Hence
  \[
    \operatorname{Ext}_{S_{z_T}}(\gamma_s)
    \geq\frac{2\abs{p+qz_T}^2}{y_T}\geq2q^2y_T.
  \]
  Combining this with \eqref{eq:grafting-extremal-upper} yields $y_T/T\leq1/(q\beta_T)$. Since $\beta_T\to\pi$ by
  \zcref{cor:bending-limits}(1), we obtain
  \[
    \limsup_{T\downarrow0}\frac{\pi y_T}{T}\leq\frac1q.
  \]
  This contradicts \eqref{eq:qc-depth-lower} as $q\to\infty$.
\end{proof}
The obstruction concerns the radial normalization $\PL=\ell/(2q)$.
It does not preclude uniform quasigeodesicity of the unparametrized
pleating rays.

We conjecture more than just the homeomorphism type of the closed slice.
\begin{conjecture}
  For each fixed order pair there exist $o\in D$ and $c_J>0$ such that
  every $p\in D$ can be joined to $o$ by a rectifiable curve $\gamma$,
  parametrized by Euclidean arclength from $p$, satisfying
  \[
    \operatorname{dist}(\gamma(t),\partial D)\geq c_Jt.
  \]
\end{conjecture}
This conjecture would imply a H\"older modulus for the conformal
map~\cite[Chapter~5]{pommerenke92boundary}.  It would also imply
$\dim_H\partial D<2$, since the John condition makes the boundary
uniformly porous.

\begin{problem}[Boundary dimension and approximation]
Is
$1<\dim_H\partial\mc R^{a,b}<2$?
Can one obtain explicit $C,\alpha>0$ such that
\[
  \abs{J(u)-J(v)}\leq C\abs{u-v}^\alpha
  \qquad(u,v\in\R/2\Z),
\]
where the distance on $\R/2\Z$ is the circle distance?
\end{problem}
Such a modulus would give
$\abs{x_{p_n/q_n}-J(-\lambda)}\leq Cq_n^{-2\alpha}$ for the
continued-fraction convergents of an irrational $\lambda$.
The dimension question concerns the boundary set: Makarov's theorem
already gives dimension one for harmonic measure~\cite{makarov85}.

\section{The index-two reduction}
\label{sec:quadratic_reduction}
If $a=2$, $b>2$ and $\rho\in\mc R^{2,b}$, then $ \langle X, Y_\rho \rangle $ has an index two
subgroup defined in \eqref{eq:index_two_subgp} which we will show lies in $ \mc{R}^{b,b} $.
This `quadratic reduction' allows us to reduce the $a=2$ case to the situation already studied.

\begin{lem}
\label{finite-index-faithfulness}
Let $G$ be a group with no nontrivial finite normal subgroup,
let $N\triangleleft G$ have finite index, and let
$\varphi:G\to\PSL(2,\mathbb C)$ be a representation.
If $\varphi|_N$ is faithful and discrete, then $\varphi$ is
faithful and discrete.
\end{lem}
\begin{proof}
The map $\ker\varphi\to G/N$ is injective, since
$\ker\varphi\cap N=\{1\}$. Thus $\ker\varphi$ is finite and
normal, so it is trivial. A discrete subgroup of
$\PSL(2,\mathbb C)$ is closed: a convergent sequence
of distinct subgroup elements would give nontrivial
quotients tending to the identity, contradicting
isolation of the identity. Thus every translate of
$\varphi(N)$ is closed and discrete. The image
$\varphi(G)$ is a finite union of these translates,
so every point of $\varphi(G)$ is isolated. Hence
$\varphi(G)$ is discrete.
\end{proof}

\begin{prp}\label{prp:order-two-reduction}
  For $b\in\{3,4,\ldots,\infty\}$, put $B=\pi/b$. Then
  \begin{equation}\label{eq:order-two-pullback}
    \mc R^{2,b}
    =\{\rho\in\C:(\rho-2\sin B)^2\in\mc R^{b,b}\}.
  \end{equation}
\end{prp}
\begin{proof}
  In $G=C_2*C_b=\langle x,y\rangle$ let $N$ be the kernel of the map to
  $C_2$ which sends $x$ to its nontrivial element and $y$ to the identity.
  The free-product normal form gives
  \begin{equation}\label{eq:index_two_subgp}
    N=\langle y,xyx^{-1}\rangle\cong C_b*C_b,\qquad [G:N]=2.
  \end{equation}

For $b=\infty$ the cyclic factors are represented
parabolically. In the chosen lifts, $X^2=-I$.

 Put $U=Y$, $V=XYX^{-1}$ and
$\tau=\tr(XY)=\rho-2\sin B$.
Since $X^2=-I$, we have $X^{-1}=-X$ and
$UV=-(YX)^2$. For a determinant-one matrix $T$,
$\tr(T^2)=(\tr T)^2-2$;
hence $\tr(UV)=2-\tau^2$.
The identity
$\tr(UV)+\tr(UV^{-1})
=\tr(U)\tr(V)$ gives
\[
 \tr(U)=\tr(V^{-1})=2\cos B,
 \qquad
 \tr(UV^{-1})=2\cos(2B)+\tau^2.
\]
These are the three defining traces of the standard $(b,b)$
pair with parameter $\sigma=\tau^2$. Whenever either side
belongs to the corresponding slice, that pair is irreducible,
so the trace triple determines its simultaneous conjugacy
class. Thus the subgroup generated by $U,V$ has the required
$(b,b)$ character, with the second generator marked as $V^{-1}$.

  Let $\rho\in\mc R^{2,b}$ and $\Gamma=\Gamma_\rho^{2,b}$, identifying $N$ with its image. The groups
  have the same ordinary set $\Omega$. By the torsion theorem for free products, an order-two
  point has stabiliser conjugate to $\langle X\rangle$, since a nontrivial power of a finite-order
  elliptic has the same fixed points as the generator. Its monodromy
  interchanges the sheets of $\Omega/N\to\Omega/\Gamma$. The cover is
  connected and its underlying map branches at both order-two points. For finite $b$ each
  order-$b$ stabiliser lies in $N$, giving four order-$b$ marks on a sphere.

  If $b=\infty$, then $N$ is free of rank two and
  $\chi(\Omega/N)=2\chi^{\mathrm{orb}}(\Omega/\Gamma)=-2$.
  The relative-core Euler characteristic argument in the proof of
  \zcref{lem:standard-core}(1), applied to $N$, excludes degenerate ends since
  the genus-two core boundary already has Euler characteristic $-2$.
  The free generators $U,V$ represent distinct maximal parabolic classes,
  each giving a paring annulus and hence two punctures. Thus $\Omega/N$ is connected with at least
  four punctures and Euler characteristic $-2$, hence is a four-punctured sphere.

 Conversely, suppose the subgroup at $\sigma$ lies in
$\mathcal R^{b,b}$. The representation is discrete and
faithful on $N$. A finite normal subgroup of $C_2*C_b$
fixes a subtree of its Bass--Serre tree invariant under
the whole group. Minimality and trivial edge stabilisers
force that subgroup to be trivial.
Lemma~\ref{finite-index-faithfulness} therefore makes
the full representation discrete and faithful.

The coset of $x$ induces a nontrivial holomorphic involution on the four-$b$-pointed quotient sphere. It interchanges
  the two cyclic factors and their marked fixed points, so fixes none of the four marked points. It has two ordinary
  fixed points. The quotient therefore has two order-two points and two order-$b$ points. When $b=\infty$ the latter are
  punctures. This is precisely the required conformal-boundary signature, and proves the reverse inclusion.
\end{proof}

\begin{figure}
  \centering
  \includegraphics[width=\textwidth]{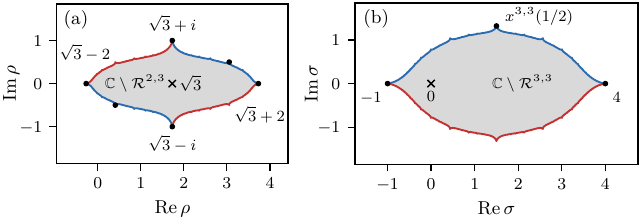}
  \caption{\zcref{prp:order-two-reduction} for $b=3$: the complement of $\mc R^{2,3}$, shown in (a), is the preimage of
    the complement of $\mc R^{3,3}$, shown in (b), under the map $\rho\mapsto\sigma=(\rho-\sqrt3)^2$. This map is
    two-to-one and is branched at $\rho=\sqrt3$ (cross); the arcs of $\partial\mc R^{3,3}$ in the upper and in the lower
    half-plane (blue and red) have two preimages each. The points $\sqrt3\pm i$ are the preimages of the real boundary
    point $-1$ of $\mc R^{3,3}$, and the two other marked points of (a) are the preimages of the cusp $x^{3,3}(1/2)$.
    Computed numerically.\label{fig:quadratic_reduction}}
\end{figure}

The case $b=3$ of \zcref{prp:order-two-reduction} is shown in \zcref{fig:quadratic_reduction}.

\begin{lem}
\label{polynomial-jordan-pullback}
Let $C\subset\C$ be a Jordan curve, let $V$ be the unbounded
component of $\C\setminus C$, and let $w_0$ be a point of the bounded
component of $\C\setminus C$. For $z_0\in\C$ and an integer $m\ge2$,
put $p(z)=(z-z_0)^m+w_0$. Then $p^{-1}(C)$ is a Jordan curve,
$p^{-1}(V)$ is the unbounded component of $\C\setminus p^{-1}(C)$, and
\[
 p^{-1}(V)=\operatorname{int}_{\C}
                      \overline{p^{-1}(V)}.
\]
\end{lem}
\begin{proof}
Choose a positively oriented parametrisation
$c:[0,1]\to C$, injective on $[0,1)$, and extend it periodically.
Since $w_0$ lies inside $C$, the winding number of $c-w_0$ around
$0$ is one. A continuous $m$th root of $c(t)-w_0$, followed for
one traversal, is therefore multiplied by $e^{2\pi i/m}$.
Follow that root for $m$ traversals and add $z_0$. It closes
for the first time at the end of the $m$th traversal.

This closed lift is injective before that final return. If
two values of the lift coincide, their images under $p$
coincide, so their parameters differ by an integer number of
traversals of $C$. A nonzero number smaller than $m$ changes
the root by a nontrivial $m$th root of unity. Equality is
therefore impossible. The lift is thus a Jordan curve and
contains every point of $p^{-1}(C)$.

A nonconstant polynomial is open and continuous. These two
facts give
$\partial p^{-1}(V)=p^{-1}(\partial V)=p^{-1}(C)$.
For example, a point above $\partial V$ has every neighbourhood
mapped onto a neighbourhood meeting both $V$ and its complement;
the reverse inclusion follows from continuity.
The set $p^{-1}(V)$ contains the exterior of a large disc,
since $p(z)\to\infty$ as $z\to\infty$. It is a union of
components of the complement of the Jordan curve just found.
It cannot contain both components, because $p(z_0)=w_0\notin V$.
It is therefore exactly the unbounded component. The last
assertion is the usual interior-of-closure property of a
Jordan domain.
\end{proof}

\begin{cor}\label{cor:order-two-jordan}
  The boundary of $\mc R^{2,\infty}$ is a Jordan curve, and $\mc R^{2,\infty}$
  is the interior of $\overline{\mc R^{2,\infty}}$.
\end{cor}
\begin{proof}
By \zcref{thm:ohshika}, the classical slice has Jordan
boundary. Since it is connected and contains the exterior
of a large disc, it is the unbounded complementary
component of that boundary. By
\zcref{lem:reducible-separated}, $0$ lies in the bounded
complementary component. Apply
Lemma~\ref{polynomial-jordan-pullback} to $p(\rho)=\rho^2$
and use \eqref{eq:order-two-pullback}.
\end{proof}

\begin{ex}
  \label{ex:order-two-cusp}
  At $\rho=2i$, the quadratic map gives $\sigma=-4$, a classical real cusp,
  so $2i\in\partial\mc R^{2,\infty}$. In the coordinate $z=iw$,
  \[
    X(w)=1-w,\qquad Y(w)=\frac{w}{1-2w}.
  \]
  The index-two subgroup is generated by
  \[
    Y=\begin{pmatrix}1&0\\-2&1\end{pmatrix},\qquad
    XYX^{-1}=\begin{pmatrix}3&-2\\2&-1\end{pmatrix}.
  \]
  Together with the product of the first and the inverse of the second, which acts as $w\mapsto w-2$, these identify the
  subgroup as $\Gamma(2)$. Its ordinary set is the union of the upper and lower half-planes. The extra element $X(w)=1-w$
  exchanges them. Hence the full group's conformal boundary is one thrice-punctured sphere, while its limit set is a
  circle. This example explains the restriction $a,b\geq3$ in the two-component rational classification above (\zcref{prp:rational-end-data}).
\end{ex}

\begin{cor}\label{cor:order-two-transfer}
  Let $b\in\{3,4,\ldots,\infty\}$. If $\partial\mc R^{b,b}$ is a Jordan curve, then
  $\partial\mc R^{2,b}$ is a Jordan curve and $\mc R^{2,b}$ is the interior of $\overline{\mc R^{2,b}}$.
\end{cor}
\begin{proof}
Assume that $\partial\mc R^{b,b}$ is Jordan. Since the slice
is connected and contains the exterior of a large disc, it
is the unbounded complementary component of its boundary.
By \zcref{lem:reducible-separated}, $0$ lies in the bounded
complementary component. Apply
Lemma~\ref{polynomial-jordan-pullback} to
$p(\rho)=(\rho-2\sin(\pi/b))^2$, and use
\zcref{prp:order-two-reduction}. This gives both the Jordan
boundary and the interior-of-closure conclusion for
$\mc R^{2,b}$.
\end{proof}

\begin{cor}\label{cor:elliptic-jordan}
For
$a,b\in\{2,3,\ldots,\infty\}$ with $(a,b)\ne(2,2)$,
the boundary $\partial\mathcal R^{a,b}$ is a Jordan curve,
and $\mathcal R^{a,b}$ is the interior of $\overline{\mathcal R^{a,b}}$.
\end{cor}
\begin{proof}
For $a,b\geq3$, apply \zcref{thm:jordan-boundary}.
If $a=2<b$, apply \zcref{cor:order-two-transfer} to
$\mathcal R^{b,b}$. If $b=2<a$, interchange the generators
and apply the same corollary to $\mathcal R^{a,a}$.
In each case the cited result gives both conclusions.
\end{proof}

%% file: sections/08-cusps.tex
\chapter{Geometry of cusp points on the boundary}\label{sec:pivots}

We study the geometry of the slice near a selected rational cusp. In \zcref{thm:cusp-root-simple} we use
Choi--Series' local coordinate theorem
\cite[Theorem~C]{choiseries06} to show that the corresponding
trace polynomial has a simple root. J{\o}rgensen's inequality and
McMullen's convergence theorems \cite[Theorems~4.1 and~5.1]{mcmullen99} will then control the whole
local length domain, as shown in \zcref{sec:cusp-shape}. We describe the shape of the
domain near each selected non-real cusp in \zcref{cor:cusp-shape}, which implies that the boundary is not a quasicircle (\zcref{cor:not-quasicircle}).
The case that $ 2 = a \leq b $ is given in \zcref{cor:order-two-cusp-shape} using the quadratic reduction of \zcref{sec:quadratic_reduction}.
Finally, we give the harmonic measure of the boundary near each selected non-real cusp in \zcref{prp:cusp-harmonic-measure}.

The corresponding cusp geometry for punctured-torus Bers, Earle and
Maskit slices was established by Miyachi \cite{miyachi03}; related
results for Schottky space and Bers--Maskit slices are due to Parkkonen~\cite{parkkonen04}
and Komori--Parkkonen~\cite{komori07}. We use essentially the same argument as Miyachi here;
it is logically independent from the Jordan curve theorem in the previous chapter.

\section{Conventions and the part determined by the trace polynomial}

Fix $3\leq a\leq b\leq\infty$, a reduced slope $p/q\in(0,1)$,
and the selected cusp $x=x^{a,b}(p/q)\in\mathbb H^+$. Write
\[
 W=W_{p/q}(X,Y_\rho),\qquad
 \Phi(\rho)=\tr W=\Phi^{a,b}_{p/q}(\rho),\qquad
 F(\rho)=\Phi(\rho)^2-4.
\]
Thus $\Phi(x)=-2$. Throughout this chapter, $\lambda$ denotes the
\df{full complex length}, normalized near this cusp by
\[
 -\Phi=2\cosh(\lambda/2),\qquad
 F=4\sinh^2(\lambda/2).
\]
On the selected pleating ray $\ms P^+_{p/q}$, the branch is
$\lambda=\ell>0$, where $\ell$ is the translation length of $W$.
We first explain why this length may require a branched parameter,
even though its square is holomorphic in $\rho$.

\begin{prp}
\label{prp:length-ramification}
Let $3\leq a\leq b\leq\infty$, let $p/q\in(0,1)$ be reduced, let $x=x^{a,b}(p/q)$, $\Phi=\Phi^{a,b}_{p/q}$ and
$F=\Phi^2-4$, so that $\Phi(x)=-2$. Suppose that
$F(\rho)=(\rho-x)^n h(\rho)$, where $n\geq1$,
$h$ is holomorphic near $x$, and $h(x)\neq0$.
Choose a holomorphic square root $q_h$ of $h$ near $x$.
On the branched parameter disc $\pi_x(t)=x+t^2$, the function
\[
 \widetilde\lambda(t)
 =2\arcsinh\!\left(\frac{t^n q_h(x+t^2)}2\right)
\]
is holomorphic and vanishes at $0$. Here $\arcsinh$
is its holomorphic branch near $0$ with value $0$ and derivative $1$.
It satisfies
\[
 4\sinh^2\bigl(\widetilde\lambda(t)/2\bigr)=F(x+t^2),
 \qquad
 -\Phi(x+t^2)=2\cosh\bigl(\widetilde\lambda(t)/2\bigr).
\]
The vanishing order of $\widetilde\lambda$ is $n$, and
\[
 \widetilde\lambda(-t)=(-1)^n\widetilde\lambda(t).
\]
In particular, $\widetilde\lambda'(0)\neq0$ if and only if $n=1$.
Changing the choice of $q_h$ changes $\widetilde\lambda$ to
$-\widetilde\lambda$.
\end{prp}
\begin{proof}
The square-root choice is possible on a sufficiently small disc
because $h$ is holomorphic and nonvanishing. The defining identity
for $\arcsinh$ gives
\[
 4\sinh^2\bigl(\widetilde\lambda(t)/2\bigr)
 =t^{2n}q_h(x+t^2)^2=t^{2n}h(x+t^2)=F(x+t^2).
\]
Consequently $2\cosh(\widetilde\lambda/2)$ and $-\Phi\circ\pi_x$
have the same square. Both functions have value $2$ at $t=0$, so
they agree near $0$.

Put $z(t)=t^nq_h(x+t^2)/2$. Since $z(t)=O(t^n)$,
the Taylor expansion
$\arcsinh z=z-z^3/6+O(z^5)$ gives
\[
 \widetilde\lambda(t)
 =t^nq_h(x+t^2)+O(t^{3n})
 =q_h(x)t^n+O(t^{n+2})+O(t^{3n}).
\]
The error $O(t^{n+2})$ comes from
$q_h(x+t^2)-q_h(x)=O(t^2)$; the error $O(t^{3n})$ comes from
the cubic and higher terms in $\arcsinh z(t)$.
Both exponents exceed $n$, and $q_h(x)\neq0$, proving the
vanishing-order assertion. Since $q_h(x+t^2)$ is even in $t$
and $\arcsinh$ is odd near $0$, the stated parity
holds identically. For $n=1$ the derivative at $0$ equals
$q_h(x)$, while for $n>1$ it vanishes.
\end{proof}

\section{Selected cusp roots are simple}

\begin{thm}\label{thm:cusp-root-simple}
Let $3\leq a\leq b\leq\infty$ and let $p/q\in(0,1)$ be reduced.  Then
\[
 \Phi_{p/q}'\bigl(x^{a,b}(p/q)\bigr)\neq0 ;
\]
equivalently $F=\Phi_{p/q}^2-4$ has a simple zero at $x^{a,b}(p/q)$, and
$n=1$ in \zcref{prp:length-ramification}.  The same holds at the conjugate
cusp $j(x^{a,b}(p/q))$ and at the real cusps $\mb L^{a,b}$ and
$\mb R^{a,b}$ of the slopes $1/1$ and $0/1$.
\end{thm}
\begin{proof}
Write $A=\pi/a$ and $B=\pi/b$, with $\pi/\infty=0$.
The endpoint formulas
\[
 \Phi_{0/1}(\rho)=2\cos(A-B)-\rho,
 \qquad
 \Phi_{1/1}(\rho)=2\cos(A+B)+\rho
\]
prove the statement at the two real cusps. Since the trace polynomials
have real coefficients, conjugation reduces the other statements to
$x=x^{a,b}(p/q)\in\mathbb H^+$.

To distinguish the abstract generators from the parameter $x$, write
$G=\langle\mathfrak a\rangle*\langle\mathfrak b\rangle=C_a*C_b$.
Let
\[
 \varphi_\rho:G\longrightarrow\PSL(2,\C),
 \qquad
 \varphi_\rho(\mathfrak a)=[X],\quad \varphi_\rho(\mathfrak b)=[Y_\rho],
 \qquad \psi_\rho=\varphi_\rho|_N,
\]
where $N\trianglelefteq G$ is the fixed subgroup of
\zcref{lem:jordan-cover}. The group $N$ is free of rank
$g=1+d(1-1/a-1/b)\geq2$, where $d=[G:N]$. Choose a free basis of $N$.
Each basis image has a holomorphic matrix lift near $\rho=x$, since
$\SL(2,\C)\to\PSL(2,\C)$
is a covering map. Evaluating words in these lifted basis matrices
gives a holomorphic family
\[
 \widetilde\psi_\rho:N\longrightarrow\SL(2,\C).
\]
For every fixed element of $N$, its trace under this lift differs by
a constant sign from the trace obtained by evaluating a fixed word
in $X,Y_\rho$. No global lift of the representation of $G$ is needed.

The representation $\varphi_x$ is discrete and faithful. By
\zcref{cor:cusp-groups}, the group $K=\psi_x(N)$ is geometrically finite.
It has no rank-two cusps, since $K\cong N$ is free and hence contains
no subgroup isomorphic to $\mathbb Z^2$.

We now show that the convex core of $ \IH^3/K $ has positive volume.
Suppose that $K$ preserves a generalized circle $C$. Its limit set
$\Lambda(K)$ has at least three points and is contained in $C$.
Normality gives $g\Lambda(K)=\Lambda(K)$ for every
$g\in\Gamma_x^{a,b}$, so $C$ and $gC$ contain the same three points.
Thus $gC=C$, and the whole group preserves $C$.
An element interchanging the complementary discs of $C$ cannot be
parabolic and, if it has finite order, must have order two: after
sending $C$ to $\widehat{\mathbb R}$, represent such an element by a
real matrix of negative determinant and compare its two real
eigenvalues of opposite signs. Consequently both $X$ and $Y_x$
preserve each complementary disc, because their prescribed types
are elliptic of order at least three or parabolic. Their product
then has real trace. This contradicts
\[
 \tr (XY_x)=x+2\cos(A+B)\notin\mathbb R.
\]
Hence $\Lambda(K)$ is not contained in a circle, and the convex
core of $\mathbb H^3/K$ has positive volume.

Let $\overline M$ be the compact handlebody core of
$\mathbb H^3/K$, and let $\alpha_P$ be the system of core curves of
its cusp annuli. By \zcref{lem:area_estimate_cusp}, the components of the
convex-core boundary are finite covers of the two totally geodesic
peripheral orbifolds. Complete $\alpha_P$ to a pants decomposition
$\mathcal A$ of $\partial\overline M$, taking the added curves to
be geodesics in these components. In this convex structure the
curves in $\alpha_P$ have bending angle $\pi$, and the added curves
have bending angle zero. Thus the structure satisfies the
hypotheses of \cite[Theorem~C]{choiseries06}; the allowance for zero
bending and the double incompressibility are as in their
Definitions~2.1--2.3 and Corollary~2.6.
It follows that the traces of the curves in $\alpha_P$, together
with the complex lengths of the other curves of $\mathcal A$,
form local holomorphic coordinates at the character of
$\widetilde\psi_x$.

Assume now for a contradiction that $\Phi'(x)=0$. We verify that the
derivative of every coordinate just described vanishes.
An accidental cusp curve on the cover represents a conjugate of
$W^k$ for some nonzero integer $k$. Its trace is, up to a constant
sign,
\[
 2T_{\abs{k}}\bigl(\Phi(\rho)/2\bigr),
\]
where $T_j$ is the Chebyshev polynomial defined by
$T_j(\cos\theta)=\cos(j\theta)$. Its derivative at $x$ is zero.
An inherited cusp curve represents a power of a prescribed
parabolic generator, conjugated by a fixed word; its trace is
constant in $\rho$.

Each added pants curve lies in a finite cover of one of the
peripheral orbifolds. Its group element is therefore conjugate,
in the fixed marking, to a word in one of the pairs $U_i,V_i$
of \zcref{lem:peripheral-pair}. The trace of a fixed word in two
determinant-one matrices is a polynomial in the three traces
$\tr U_i$, $\tr V_i$ and
$\tr (U_iV_i)$~\cite[Lemma~3.5.3]{maclachlan_reid}.
The first two traces are constant, while
$\tr (U_iV_i)=\Phi(\rho)$. Hence the trace derivative
of the added curve is zero. The curve is loxodromic at $x$, so
differentiating its trace--length relation shows that its
complex-length derivative is also zero; the coefficient
$\sinh(L/2)$ in that relation is nonzero.

All the Choi--Series coordinate derivatives vanish. Since their
coordinate map has invertible differential, the derivative of
the character $[\widetilde\psi_\rho]$ is zero at $x$.
Consequently the derivative of the trace of every fixed element
of $N$ is zero there.

The finite quotient $G/N$ has order $d$, so
$(\mathfrak a\mathfrak b)^d\in N$. Put
$z(\rho)=\rho+2\cos(A+B)$. The trace of this element under
$\widetilde\psi_\rho$ is, up to a constant sign,
$2T_d(z(\rho)/2)$, whose derivative is
\[
 d U_{d-1}\bigl(z(\rho)/2\bigr).
\]
For $d\geq2$, the zeros of $U_{d-1}(z/2)$ are
$2\cos(j\pi/d)$, $1\leq j\leq d-1$; for $d=1$ the polynomial
is the constant $1$. Since $z(x)$ is non-real, this derivative
does not vanish at $x$. The contradiction proves $\Phi'(x)\ne0$.
Finally $F'(x)=2\Phi(x)\Phi'(x)=-4\Phi'(x)$, so the equivalent
formulation for $F$ follows.
\end{proof}

\section{The squared length and the fixed-cusp estimates}\label{sec:squared-length}

Define the entire function
\[
 \mathsf H(u)=2\sum_{j=1}^{\infty}\frac{u^j}{(2j)!}
 =u+\frac{u^2}{12}+O(u^3).
\]
Equivalently, $\mathsf H(u)=4\sinh^2(\sqrt u/2)$, an expression
independent of the choice of square root. The trace--length identity
therefore reads $F=\mathsf H(\lambda^2)$. Since
$\mathsf H(0)=0$ and $\mathsf H'(0)=1$, let $\mathsf H^{-1}_0$
denote the holomorphic inverse branch near $0$, with
$\mathsf H^{-1}_0(0)=0$, and put $u=\mathsf H^{-1}_0\circ F$
near $x$.

\begin{cor}\label{cor:squared-length}
Let $3\leq a\leq b\leq\infty$, let $p/q\in(0,1)$ be reduced, let $x=x^{a,b}(p/q)$ and let
$F=(\Phi^{a,b}_{p/q})^2-4$.  There is $\delta>0$ such that $u=\mathsf H^{-1}_0\circ F$
is holomorphic on $B(x,\delta)$ and maps it biholomorphically onto a
neighbourhood of $0$, with $u(x)=0$ and $u'(x)=F'(x)=-4\Phi'(x)\neq0$.  For
$\rho\in\overline{\mc R^{a,b}}\inter B(x,\delta)$, $\rho\neq x$,
$u(\rho)\notin(-\infty,0]$;  so
\[
 \lambda_x=u^{1/2},\qquad\Re\lambda_x>0,
\]
is a complex length of $W$ on $\mc R^{a,b}\inter B(x,\delta)$, continuous on
$\overline{\mc R^{a,b}}\inter B(x,\delta)\setminus\{x\}$, which equals
$\lambda_{p/q}=\ell$ on the end of $\ms P^+_{p/q}$ in $B(x,\delta)$.
Moreover
\begin{gather*}
 \rho=x+\frac{\lambda_x^2}{F'(x)}+O(\lambda_x^4),\\
 \rho(\ell)=x+\frac{\ell^2}{F'(x)}+O(\ell^4),\qquad
 \rho'(\ell)=\frac{2\ell}{F'(x)}+O(\ell^3)
\end{gather*}
along the ray, parametrised by the translation length $\ell$ of $W$, and
for every function $h$ holomorphic near $x$
\begin{displaymath}
 \frac{d}{d\ell} h\bigl(\rho(\ell)\bigr)=\frac{2h'(x)}{F'(x)} \ell+O(\ell^3).
\end{displaymath}
\end{cor}
\begin{proof}
The inverse branch $\mathsf H^{-1}_0$ is holomorphic near $0$ and
has derivative $1$ at $0$. Thus
\[
 u(x)=0,\qquad
 u'(x)=(\mathsf H^{-1}_0)'(0)F'(x)=F'(x)=-4\Phi'(x)\neq0.
\]
The last inequality is \zcref{thm:cusp-root-simple}. The inverse
function theorem lets us shrink to a disc on which $u$ is injective
and biholomorphic onto its image.

We next show that the nearby slice closure, except $x$, maps away
from the nonpositive real axis. Suppose first that $u(\rho)<0$
is real. Put $v=\sqrt{-u(\rho)}>0$. Substitution in the entire
function gives
\[
 F(\rho)=\mathsf H(-v^2)
 =4\sinh^2(iv/2)=-4\sin^2(v/2).
\]
After the neighbourhood has been made small, $0<v<\pi$ and hence
$-4<F(\rho)<0$. It follows that
$0<\Phi(\rho)^2<4$, and hence $W$ is elliptic. At a parameter in
$\overline{\mc R^{a,b}}$ close to $x$, the marked representation
is discrete and faithful by \zcref{lem:jordan-algebraic-closedness}, and the word $W$ has
infinite order by \zcref{lem:farey-infinite-order}. This is
impossible: an elliptic element of a discrete group has finite
order. Also, injectivity of $u$ shows that $u(\rho)=0$ only
when $\rho=x$.

The principal square root on $\mathbb C\setminus(-\infty,0]$
therefore defines $\lambda_x=\sqrt u$ on the nearby slice, and
continuously on the nearby slice closure minus $x$.
It has positive real part. The identity
$\mathsf H(u)=F$ gives the squared trace relation; since both
$2\cosh(\lambda_x/2)$ and $-\Phi$ are close to $2$, their
signs agree and
$-\Phi=2\cosh(\lambda_x/2)$. Thus $\lambda_x$ is the
specified full complex length. On $\ms P^+_{p/q}$ one has
$u=\ell^2$ and $\lambda_x=\ell>0$.

Let $g$ be the local inverse of $u$, so $g(0)=x$ and
$g'(0)=1/F'(x)$. Then
\[
 g(v)=x+\frac{v}{F'(x)}+O(v^2),
 \qquad
 \rho=g(\lambda_x^2)
 =x+\frac{\lambda_x^2}{F'(x)}+O(\lambda_x^4).
\]
On the selected pleating ray, $\rho(\ell)=g(\ell^2)$.
Differentiating this holomorphic expansion gives
$\rho'(\ell)=2\ell/F'(x)+O(\ell^3)$.
For a function $h$ holomorphic near $x$,
$h'(\rho(\ell))=h'(x)+O(\ell^2)$, and the chain rule yields
\[
 \frac{d}{d\ell}h(\rho(\ell))
 =h'(\rho(\ell))\rho'(\ell)
 =\frac{2h'(x)}{F'(x)}\ell+O(\ell^3).
\]
These are the three stated normal forms.
\end{proof}

\begin{cor}\label{cor:cusp-bending}
Along $\ms P^+_{p/q}$, with $\beta$ the bending angle along $\gamma(p/q)$
and $\tau=\sigma+i\alpha$, $\alpha=\pi-\beta$, as in \zcref{sec:bending-formula},
\[
 \abs{\tau}=O(\ell),\qquad\text{so}\qquad\pi-\beta=O(\ell)\quad\text{and}\quad \sigma=O(\ell)
 \qquad(\ell\to0),
\]
with constants depending on $a$, $b$ and $p/q$.
\end{cor}
\begin{proof}
Let $U_i,V_i$, $i=1,2$, be the two peripheral pairs of
\zcref{lem:peripheral-pair}, evaluated at $X,Y_\rho$, so that
$U_iV_i=W$. Set
\[
 \begin{gathered}
 w=\tr W=\Phi_{p/q}(\rho),\qquad
 r_i=\tr U_i,\qquad s_i=\tr V_i,\\
 \kappa_i(w)=w^2+r_i^2+s_i^2-wr_is_i-4,\qquad
 U=V_2V_1^{-1},\qquad T(\rho)=\tr U.
 \end{gathered}
\]
The numbers $r_i,s_i$ are fixed positive real numbers. More explicitly,
writing $A=\pi/a$ and $B=\pi/b$, they are
\[
 (r_1,s_1)=(r_2,s_2)=(2\cos B,2\cos A)
 \quad\hbox{if $q$ is odd},
\]
and
\[
 (r_1,s_1)=(2\cos A,2\cos A),\qquad
 (r_2,s_2)=(2\cos B,2\cos B)
 \quad\hbox{if $q$ is even}.
\]
The function $T(\rho)$ is holomorphic and bounded near $x$.

By \zcref{prp:bending-formula},
\[
 \cosh\tau=
 \frac{(w^2-4)T-w(r_1s_2+r_2s_1)+2(r_1r_2+s_1s_2)}
 {2\sqrt{\kappa_1(w)\kappa_2(w)}}.
\]
Choose the square root that is positive for real $w$ near $-2$.
At $w=-2$, one has $\kappa_i(-2)=(r_i+s_i)^2$, and both
the numerator and the denominator equal
$2(r_1+s_1)(r_2+s_2)$, independently of $T$.
The denominator remains nonzero near $-2$.
The quotient minus $1$ therefore has a factor $w+2$, with a
holomorphic remaining factor bounded when $w$ is near $-2$ and $T$
stays in a fixed compact set. Along the pleating ray,
\[
 w+2=-4\sinh^2(\ell/4)=O(\ell^2),
 \qquad \abs{\cosh\tau-1}=O(\ell^2).
\]
Now $\tau=\sigma+i\alpha$ with $\sigma\in\mathbb R$ and $0<\alpha<\pi$.
The exact identity
\[
 \abs{\cosh(\sigma+i\alpha)-1}
 =2\abs{\sinh((\sigma+i\alpha)/2)}^2
 =2\left(\sinh^2(\sigma/2)+\sin^2(\alpha/2)\right)
\]
implies $\sigma=O(\ell)$ and $\alpha=O(\ell)$, since
$\abs{\sinh(\sigma/2)}\geq \abs{\sigma}/2$ and
$\sin(\alpha/2)\geq\alpha/\pi$.
Hence $\abs{\tau}=O(\ell)$ and $\pi-\beta=\alpha=O(\ell)$.
\end{proof}

\begin{cor}
\label{prp:nonspiralling-rational-rays}
Let $3\leq a\leq b\leq\infty$, let $p/q\in(0,1)$ be reduced and let $x=x^{a,b}(p/q)$. There are $t_0>0$ and a
real-analytic map $\rho:(-t_0,t_0)\to\C$ with $\rho'(0)\neq0$ such that, for $0<\ell^2<t_0$, $\rho(\ell^2)$ is the
point of $\ms P^+_{p/q}$ at which $W_{p/q}$ has translation length $\ell$.  If $H$ is the inverse branch of $\Phi$ with
$H(-2)=x$, then
\begin{displaymath}
 \rho(t)=H\bigl(-2\cosh(\sqrt t/2)\bigr)
       =x+A_xt+B_xt^2+O(t^3),
\end{displaymath}
where
\[
 A_x=-\frac{1}{4\Phi'(x)},\qquad
 B_x=-\frac{1}{192\Phi'(x)}
     -\frac{\Phi''(x)}{32\Phi'(x)^3}.
\]
In particular the ray has a limiting tangent and finite limiting
Euclidean curvature.  Moreover $\rho(t)\notin\overline{\mc R^{a,b}}$ for $-t_0<t<0$.
\end{cor}
\begin{proof}
Put $t=\ell^2$. Since $\Phi'(x)\ne0$, the inverse branch $H$ with
$H(-2)=x$ is holomorphic near $-2$. The function
$-2\cosh(\sqrt t/2)$ is holomorphic in $t$ near zero, because the
power series of $\cosh$ contains only even powers. Its expansion is
\[
 -2\cosh(\sqrt t/2)=-2-\frac t4-\frac{t^2}{192}+O(t^3).
\]
Thus $\rho(t)=H(-2\cosh(\sqrt t/2))$ is holomorphic near $t=0$.
Write $\rho(t)=x+A_xt+B_xt^2+O(t^3)$ and substitute into $\Phi$:
\[
 \Phi(\rho(t))=-2+\Phi'(x)A_xt
 +\left(\Phi'(x)B_x+\frac{\Phi''(x)}2A_x^2\right)t^2+O(t^3).
\]
Comparing coefficients gives
\[
 \Phi'(x)A_x=-\frac14,\qquad
 \Phi'(x)B_x+\frac{\Phi''(x)}2A_x^2=-\frac1{192},
\]
and hence exactly the stated formulas for $A_x$ and $B_x$.

Since $A_x\ne0$, the restriction to real $t$ is a regular
real-analytic arc through $x$. Its tangent at $t=0$ is the real
line spanned by $A_x$. Its limiting Euclidean curvature is finite;
indeed, the curvature formula for a regular complex-valued curve
gives
\[
 \lim_{t\to0}\kappa(t)
 =\frac{2\abs{\Im(\overline{A_x}B_x)}}{\abs{A_x}^3}.
\]
For real $t<0$ sufficiently close to zero,
\[
 \Phi(\rho(t))=-2\cos(\sqrt{-t}/2)\in(-2,2).
\]
Consequently $W$ is elliptic at $\rho(t)$. Such a parameter cannot
belong to $\overline{\mc R^{a,b}}$: there the marked representation
is discrete and faithful (\zcref{lem:jordan-algebraic-closedness}), whereas $W$ has infinite order in
$C_a*C_b$. A discrete elliptic element has finite order.
This proves that the continuation lies outside the closure of
the Riley slice.
\end{proof}

\section{The shape of the slice at a cusp}\label{sec:cusp-shape}

Let $u$ and $\lambda_x$ be as in \zcref{cor:squared-length}.
Write $E$ for the image of the nearby slice under $\lambda_x$.
Thus $E\subset\{\Re\lambda>0\}$, and $E$ contains the
interval $(0,\varepsilon)$ for sufficiently small $\varepsilon$,
coming from the selected pleating ray. For $R>0$ define
\[
 D_R=\{\lambda:\abs{\lambda-R}<R\},\qquad
 B_\varepsilon=\{\lambda:\abs{\lambda}<\varepsilon\}.
\]
If $\lambda=L+i\theta$ with $L>0$, then
\[
 h(\lambda):=\Im\frac{2\pi i}{\lambda}
 =\frac{2\pi L}{L^2+\theta^2},\qquad
 \lambda\in D_R\quad\Longleftrightarrow\quad
 h(\lambda)>\frac\pi R.
\]
We call $h$ the height in the reciprocal-length half-plane; it
is simply the imaginary part of $\Omega=2\pi i/\lambda$.
The goal is to prove the local inclusions
\begin{equation}\label{eq:two-disc}
 D_r\cap B_\varepsilon\subseteq E\cap B_\varepsilon
 \subseteq D_R\cap B_\varepsilon,
 \qquad 0<r<R.
\end{equation}
The use of tangent discs and squaring to describe a cusp is
the analytic construction in Miyachi's work
\cite{miyachi03}. We give the needed
argument below. The inclusions \eqref{eq:two-disc} concern the whole local domain;
they require the geometric estimates proved later in this section.

For the application, the affine coordinate
$\zeta=-F'(x)(\rho-x)$ has expansion
$\zeta=-\lambda_x^2+O(\lambda_x^4)$. It rotates and scales
the parameter plane so that the complementary cusp points along
the positive real axis and the pleating ray approaches from the
opposite side.

\begin{figure}
  \centering
  \includegraphics[width=\textwidth]{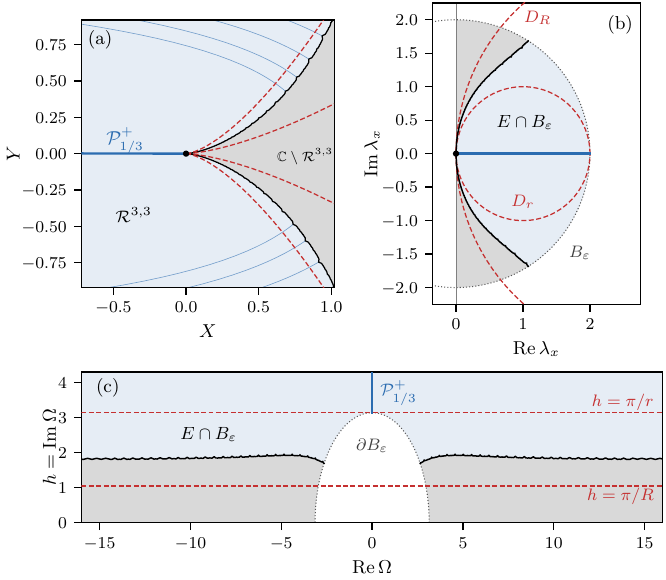}
  \caption{The slice $\mc R^{3,3}$ at the cusp $x=x^{3,3}(1/3)\approx2.5652+1.0434i$, computed numerically. The black
    curves join the images of the cusps $x^{3,3}(s)$ of denominator at most $260$ with $s$ close to $1/3$; in (b) and
    (c) only the $1111$ of these cusps with $\abs{\lambda_x}<2$ are used. (a) The coordinate
    $\zeta=-F'(x)(\rho-x)=X+iY$, with the ray $\ms P^+_{1/3}$, the pleating rays of denominator at most $40$ (thin) and
    the model cusps $Y^2=X^3/R^2$ and $Y^2=X^3/r^2$ (dashed), where $r=1$ and $R=3$. (b) The coordinate $\lambda_x$:
    the set $E\inter B_\varepsilon$ (shaded), the image of the ray (blue) and the circles $\partial D_r$,
    $\partial D_R$ (dashed) and $\partial B_\varepsilon$ (dotted), where $\varepsilon=2$; compare \eqref{eq:two-disc}.
    (c) The coordinate $\Omega=2\pi i/\lambda_x$: the heights $h$ of the cusps used lie between $1.69$ and
    $1.96$.\label{fig:cusp_coordinates}}
\end{figure}

The coordinates $\zeta$, $\lambda_x$ and $\Omega$ are illustrated in \zcref{fig:cusp_coordinates}.

\begin{lem}
\label{lem:two-disc-cusp}
Let $E$ be an open subset of the right half-plane, and suppose
that \eqref{eq:two-disc} holds near $0$. Let $\phi$ be odd and biholomorphic
near $0$, with $\phi(\lambda)=\lambda+O(\lambda^3)$.
Consider the local image
\[
 \mathcal U=\{-\phi(\lambda)^2:
                  \lambda\in E\cap B_{\varepsilon_2}\},
\]
where $\varepsilon_2>0$ is sufficiently small that $\phi$ is
defined and injective there. Write $\zeta=X+iY$.
For every $0<k_-<1/R^2$ and $k_+>1/r^2$, there is
$\delta'>0$ such that, whenever $0<\abs{\zeta}<\delta'$,
\[
 \begin{aligned}
 X>0,\quad Y^2<k_-X^3
     & \Longrightarrow \zeta\notin\overline{\mathcal U},\\
 X\leq0\quad\hbox{or}\quad Y^2>k_+X^3
     & \Longrightarrow \zeta\in\mathcal U.
 \end{aligned}
\]
Consequently $\partial\mathcal U$ lies locally in the two horns
$X>0$, $k_-X^3\leq Y^2\leq k_+X^3$.
For every sufficiently small $h_0>0$, each segment
\[
 \{h_0+iY:0<\pm Y<2\sqrt{k_+} h_0^{3/2}\}
\]
meets $\partial\mathcal U$.
\end{lem}
\begin{proof}
The expansion of $\phi$ gives
\[
 \frac{2\pi i}{\phi(\lambda)}
   -\frac{2\pi i}{\lambda}=O(\lambda).
\]
Choose $r'<r$ and $R'>R$ so close to $r$ and $R$ that
$1/r'^2<k_+$ and $k_-<1/R'^2$. The height thresholds have
strict gaps:
\[
 \frac\pi{r'}>\frac\pi r,\qquad
 \frac\pi R>\frac\pi{R'}.
\]
For sufficiently small arguments the $O(\abs{\lambda})$ error in
height is less than both gaps. If $\lambda\in E$ is small,
then $h(\lambda)>\pi/R$ and hence
$h(\phi(\lambda))>\pi/R'$. Thus $\phi(\lambda)\in D_{R'}$.
Conversely, for sufficiently small $\mu\in D_{r'}$,
the same calculation with $\phi^{-1}(\mu)=\mu+O(\mu^3)$
gives $h(\phi^{-1}(\mu))>\pi/r$.
Therefore $\phi^{-1}(\mu)\in D_r\cap B_\varepsilon\subset E$.
We have proved the local inclusions
\[
 D_{r'}\subseteq\phi(E)\subseteq D_{R'}.
\]
All these sets are restricted to suitable neighbourhoods of
$0$. In particular $\phi(E)$ lies locally in the right
half-plane, where $\mu\mapsto-\mu^2$ is injective.

For any fixed radius $s>0$, parametrize its boundary near $0$ by
$\mu=s(1-e^{it})$, with real $t$ close to $0$. Direct expansion
gives
\[
 -\mu^2=X(t)+iY(t),\qquad
 X(t)=s^2t^2+O(t^4),\quad
 Y(t)=s^2t^3+O(t^5).
\]
The function $X(t)$ is even and is strictly increasing with
$t>0$ sufficiently small. Inverting the analytic function of
$t^2$ gives $t^2=X/s^2+O(X^2)$. Substitution in $Y(t)$
shows that the two image arcs are
\[
 Y=\pm\frac{X^{3/2}}s\bigl(1+O(X)\bigr),\qquad X>0.
\]
The image of $D_s$ lies locally on the side of these arcs
containing the negative real axis: positive real $\mu$ belongs
to $D_s$ and has $-\mu^2<0$. The narrow region between the
two arcs, pointing along the positive real axis, is the
complement of the image. This also follows directly from
$\abs{\mu-s}<s$ and the root of $-\mu^2=\zeta$ with
$\Re\mu>0$.

Apply this calculation to $s=r'$ and $s=R'$. The strict
inequalities $1/r'^2<k_+$ and $k_-<1/R'^2$ absorb the
$O(X)$ terms after shrinking the neighbourhood. The larger
disc supplies an open excluded region, disjoint from the
closure of its image, and hence exclusion from
$\overline{\mathcal U}$. The smaller disc supplies the
asserted included region. The artificial outer circles from
the neighbourhood choices are kept away by choosing
$\delta'$ smaller.

Every sufficiently close nonzero boundary point must therefore
lie in one of the two horns. For each small $h_0>0$, the point
$h_0$ is outside $\overline{\mathcal U}$, whereas
$h_0\pm2i\sqrt{k_+} h_0^{3/2}$ lies in $\mathcal U$.
Each connecting vertical segment must meet the boundary,
which proves the crossing assertion.
\end{proof}

\begin{lem}
\label{lem:height-reduction}
Let $E$ be an open subset of $\{\Re\lambda>0\}$ which
contains $(0,\varepsilon_1)$ for some $\varepsilon_1>0$.
Suppose that, for all sufficiently small $\abs{\lambda}$,
\[
 h(\lambda):=\Im\frac{2\pi i}{\lambda}\geq m>0
       \quad(\lambda\in E),
\]
and
\[
 h(\lambda)\leq M
       \quad(\lambda\in\partial E,\ \Re\lambda>0),
 \qquad M\geq m.
\]
Then \eqref{eq:two-disc} holds, after shrinking $\varepsilon$, with
\[
 r=\frac\pi{M'},\qquad R=\frac\pi{m'}
 \quad\text{for every }M'>M\text{ and }0<m'<m.
\]
\end{lem}
\begin{proof}
The interior bound gives $h\geq m>m'$, so
$E\cap B_\varepsilon\subseteq D_R$ for small
$\varepsilon$. For the other inclusion consider
$V=D_r\cap B_\varepsilon$. It is a nonempty connected
open set, since it is the intersection of two open discs.
It lies in the right half-plane and satisfies $h>M'>M$.
Consequently $V$ contains no point of $\partial E$.

The set $E\cap V$ is open in $V$ and also closed in $V$:
a point of its relative closure outside $E$ would belong
to $\partial E\cap V$. The positive real interval
contained in $E$ meets $V$, so $E\cap V$ is nonempty.
Connectedness of $V$ gives $V\subseteq E$, as required.
\end{proof}

We now identify the analytic objects for the slice. Let
$g=u^{-1}$ near $0$. Since $g(v)=x+v/F'(x)+O(v^2)$,
the function
\[
 \chi(v)=\frac{F'(x)(g(v)-x)}v
\]
extends holomorphically across $v=0$ with $\chi(0)=1$.
Choose the holomorphic square root of $\chi$ with value $1$
at $0$, and set
\[
 \phi(\lambda)=\lambda\sqrt{\chi(\lambda^2)}.
\]
Then $\phi$ is odd, $\phi'(0)=1$, and
\[
 -F'(x)(g(\lambda^2)-x)=-\phi(\lambda)^2.
\]
Thus the image of the slice in the affine coordinate
$\zeta=-F'(x)(\rho-x)$ is precisely the local image
$\mathcal U$ in \zcref{lem:two-disc-cusp}.

The map $\lambda\mapsto g(\lambda^2)$ is a local
biholomorphism at every sufficiently small nonzero point
of the right half-plane, with inverse given by the principal
square root of $u$. It identifies $E$ with the nearby
slice. Within the right half-plane it identifies their boundaries,
away from $0$ and from the artificial edge of the coordinate
neighbourhood. Corollary~\ref{cor:squared-length} excludes additional
boundary points on the imaginary axis away from $0$.
Consequently a lower bound for $\Im\Omega_x$ on the slice
and an upper bound on its nearby boundary are exactly the
hypotheses of \zcref{lem:height-reduction}.
The next two estimates establish these bounds.

For a loxodromic M\"obius transformation $W$, choose the order of its
fixed points so that a conjugacy sends $W$ to $z\mapsto e^\lambda z$
with $\Re\lambda>0$. This explains the word \emph{multiplier} in
\zcref{lem:tube-jorgensen}: the multiplier used here is the expanding multiplier
$e^\lambda$. The multiplier at the attracting fixed point is its
reciprocal. Choosing a logarithm determines $\lambda$ modulo
$2\pi i\mathbb Z$; near the selected cusp the branch has already been
specified by \zcref{cor:squared-length}. A suitable determinant-one lift is
$\operatorname{diag}(e^{\lambda/2},e^{-\lambda/2})$. The originally
chosen lift of $W$ may be the negative of this matrix. This sign causes
no difficulty because the argument uses only trace squares and traces
of commutators.

\begin{lem}\label{lem:tube-jorgensen}
Let $\rho\in\overline{\mc R^{a,b}}$ and let $p/q\in(0,1)$ be reduced.
Suppose that $W=W_{p/q}(X,Y_\rho)$ is loxodromic, with multiplier
$e^{\lambda}$, and let $\kappa_i=\tr\,[U_i,V_i]-2$ for the words $U_i,V_i$ of
\zcref{lem:peripheral-pair}, $i=1,2$.  Then for $i=1,2$ and every
$k\in\Z\setminus\{0\}$
\begin{equation}\label{eq:tube-jorgensen}
 \abs{\sinh(k\lambda/2)}^2\Bigl(4+\frac{\abs{\kappa_i}}{\abs{\sinh(\lambda/2)}^2}\Bigr) \geq 1 .
\end{equation}
\end{lem}
\begin{proof}
Fix $i\in\{1,2\}$ and write $U=U_i$, $V=V_i$ and
$\kappa=\tr\,[U,V]-2$. The identity $W=UV$ gives
$[W,U]=U[V,U]U^{-1}$. Since a determinant-one matrix and its inverse
have the same trace, $\tr\,[W,U]-2=\kappa$.

Conjugate the fixed points of $W$ to $0$ and $\infty$. Up to the
irrelevant sign of a determinant-one lift, write
\[
 W=\begin{pmatrix}e^{\lambda/2}&0\\0&e^{-\lambda/2}\end{pmatrix},
 \qquad
 U=\begin{pmatrix}\alpha&\beta\\\gamma&\delta\end{pmatrix}.
\]
Multiplication of these matrices gives, for every nonzero integer $k$,
\[
 \tr\,[W^k,U]-2
 =-\beta\gamma\bigl(e^{k\lambda/2}-e^{-k\lambda/2}\bigr)^2
 =\kappa\frac{\sinh^2(k\lambda/2)}{\sinh^2(\lambda/2)}.
\]
The denominator is nonzero because $W$ is loxodromic. Also
$\tr^2(W^k)-4=4\sinh^2(k\lambda/2)$.

The subgroup $\langle W^k,U\rangle$ is discrete. Suppose it were
elementary. An elementary discrete group containing a loxodromic
element preserves that element's two fixed points. A parabolic $U$
cannot preserve this pair. If $U$ is elliptic, its order is at least
three, so $U$ cannot exchange the two points. Thus $U$ fixes both and
commutes with $W$. Faithfulness transfers this commutation relation to
$C_a*C_b$. The centraliser of the nontrivial finite-order element
represented by $U$ is the conjugate of its finite cyclic factor,
whereas $W$ has infinite order by \zcref{lem:farey-infinite-order}.
This is a contradiction.

\zcref{lem:jinq} therefore applies to
$(W^k,U)$ and gives
\[
 4\abs{\sinh(k\lambda/2)}^2+
 \abs{\kappa}\frac{\abs{\sinh(k\lambda/2)}^2}{\abs{\sinh(\lambda/2)}^2}
 \geq1.
\]
\end{proof}

\begin{cor}\label{cor:height-lower}
For $i=1,2$ let $\varrho_i=1/(r_i+s_i)$, with $r_i=\tr U_i$ and
$s_i=\tr V_i$ as in \zcref{prp:bending-formula}, and let
$\varrho=\max\{\varrho_1,\varrho_2\}$;  thus $\frac14\leq\varrho\leq\frac12$,
and $\varrho=1/(2\cos(\pi/a)+2\cos(\pi/b))$ when $q$ is odd.  For every
$\eta\in(0,1)$ there is an absolute constant $\varepsilon_0=\varepsilon_0(\eta)>0$
with the following property.  Let $\rho\in\overline{\mc R^{a,b}}$, let
$p/q\in(0,1)$ be reduced, and suppose that $W_{p/q}(X,Y_\rho)$ is loxodromic
with complex length $\lambda$, where $\Re\lambda>0$ and
$\abs{\lambda}<\varepsilon_0$.  Put $\Omega=2\pi i/\lambda$.  Then
\begin{enumerate}
\item $\abs{k-m\Omega}\geq(1-\eta)\varrho$ for all integers $k$ and $m\neq0$, and
\item $\Im\Omega\geq\frac{\sqrt3}{2}(1-\eta)^2\varrho^2$.
\end{enumerate}
\end{cor}
\begin{proof}
Fix $i\in\{1,2\}$ and abbreviate $r=r_i$, $s=s_i$ and
$\varrho_i=(r+s)^{-1}$. Here $1\leq r,s\leq2$, so
$1/4\leq\varrho_i\leq1/2$. Suppose, for some integers $k,m$ with
$m\neq0$, that
\[
 v=k-m\Omega,\qquad \abs{v}<(1-\eta)\varrho_i.
\]
For sufficiently small $\varepsilon_0$, the inequality
$\abs{\Omega}=2\pi/\abs{\lambda}>1/2$ shows that $k\neq0$.
Since $k\lambda=2\pi im+\lambda v$, we have
$\sinh(k\lambda/2)=(-1)^m\sinh(\lambda v/2)$. Lemma
\ref{lem:tube-jorgensen} now gives
\[
 1\leq 4\abs{\sinh(\lambda v/2)}^2+
 \abs{\kappa_i}
 \abs{\frac{\sinh(\lambda v/2)}{\sinh(\lambda/2)}}^2.
\]
The Fricke identity, with $w=\tr W=\pm2\cosh(\lambda/2)$, gives
\[
 \kappa_i=w^2+r^2+s^2-wrs-4,
 \qquad
 \abs{\kappa_i}\leq(r+s)^2+C\abs{\lambda}^2.
\]
The constant $C$ can be chosen absolutely because $r,s\in[1,2]$.
Uniformly for $\abs{v}\leq1/2$ and $\lambda$ sufficiently small,
\[
 4\abs{\sinh(\lambda v/2)}^2
   =\abs{\lambda v}^2\bigl(1+O(\abs{\lambda}^2)\bigr),
 \qquad
 \abs{\frac{\sinh(\lambda v/2)}{\sinh(\lambda/2)}}^2
   =\abs{v}^2\bigl(1+O(\abs{\lambda}^2)\bigr).
\]
The right-hand side of the preceding inequality is consequently at
most $(1-\eta)^2+C'\abs{\lambda}^2$, with $C'$ absolute. Choosing
$\varepsilon_0=\varepsilon_0(\eta)$ sufficiently small makes this
quantity less than one, a contradiction. Thus
$\abs{k-m\Omega}\geq(1-\eta)\varrho_i$ for each $i$; taking the maximum
over $i$ proves (1).

Let $s_0$ be the length of a shortest nonzero vector in
$\Lambda_\Omega=\mathbb Z+\Omega\mathbb Z$. Vectors with $m=0$
have length at least one, and (1) bounds every other nonzero vector
below by $(1-\eta)\varrho$. Hence
$s_0\geq(1-\eta)\varrho$.

For completeness, choose a shortest vector $v_0$ and extend $v_0$
to an integral basis $v_0,w_0$ of the lattice. This is possible
because a shortest vector is primitive. Replace $w_0$ by
$w_0+jv_0$ so that the component of $w_0$ parallel to $v_0$ has
absolute value at most $s_0/2$. Since $\abs{w_0}\geq s_0$, the
perpendicular component has absolute value at least
$\sqrt3 s_0/2$. Therefore
\[
 \operatorname{covol}(\Lambda_\Omega)
   \geq\frac{\sqrt3}{2}s_0^2.
\]
Since $\operatorname{covol}(\Lambda_\Omega)=\Im\Omega$, this gives
\[
 \Im\Omega\geq\frac{\sqrt3}{2}(1-\eta)^2\varrho^2,
\]
as required.
\end{proof}

An \df{inherited parabolic} is a conjugate of a nonzero power of an
infinite cyclic factor of $G=C_a*C_b$. Such a factor is present only
when $a=\infty$ or $b=\infty$. Its image is parabolic for every
parameter in the family. The \df{accidental
parabolic} of a boundary group means a parabolic element which is not conjugate into either factor. At the selected cusp $x$, the
additional parabolic classes are the conjugates of powers of
$W=W_{p/q}$, by \zcref{cor:cusp-groups}.

In McMullen's convergence theorem, an accidental parabolic is a parabolic element
of the \emph{limit group} whose corresponding elements in the
approximating groups are loxodromic. In the present application these
are precisely the classes arising from $W$. In the proof below we
choose accidental cusps of the \emph{approximating boundary groups},
relative to the prescribed factor parabolics.

The ``fixed finite cover'' is the one determined by the same abstract
torsion-free normal subgroup $N\trianglelefteq G$ for every parameter.
If $\varphi_\rho:G\to\Gamma_\rho^{a,b}$ is the marked representation,
put $\psi_\rho=\varphi_\rho|_N$ and $K_\rho=\psi_\rho(N)$. At the
discrete faithful parameters under discussion there is a degree
$[G:N]$ covering of orbifolds
\[
 \mathbb H^3/K_\rho\longrightarrow
 \mathbb H^3/\Gamma_\rho^{a,b}.
\]
The source is a manifold because $N$ is torsion-free.

\begin{lem}\label{lem:height-upper}
Let $x=x^{a,b}(p/q)$, and let $\delta$ and $\lambda_x$ be as in
\zcref{cor:squared-length}.  There are $\delta'\in(0,\delta]$ and $M<\infty$
such that $\Im(2\pi i/\lambda_x)\leq M$ on
$\partial\mc R^{a,b}\inter B(x,\delta')\setminus\{x\}$.
\end{lem}
\begin{proof}
Suppose that the asserted bound fails. Choose
$\rho_n\in\partial\mc R^{a,b}\setminus\{x\}$ with
$\rho_n\to x$ and, writing
$\lambda_n=\lambda_x(\rho_n)$,
\[
 \Im\frac{2\pi i}{\lambda_n}\longrightarrow\infty.
\]
Put $K_n=\psi_{\rho_n}(N)$ and $K=\psi_x(N)$. The marked
representations converge algebraically, and $K$ is geometrically
finite by \zcref{cor:cusp-groups}.

Every parabolic of $K$ is represented in $G$ by a conjugate of a
power of $W$ or of an inherited parabolic. Inherited parabolics
remain parabolic throughout the sequence. For a fixed nonzero
power $W^j$, the small complex length with positive real part is
$\abs{j}\lambda_n$. Write this as $L_{j,n}+i\theta_{j,n}$. Then
\[
 \frac{\theta_{j,n}^2}{L_{j,n}}
 =\abs{j}\frac{(\Im\lambda_n)^2}{\Re\lambda_n}
 \leq \abs{j}\frac{\abs{\lambda_n}^2}{\Re\lambda_n}
 =\frac{2\pi\abs{j}}{\Im(2\pi i/\lambda_n)}
 \longrightarrow0.
\]
Thus all parabolics of $K$ which become loxodromic converge
horocyclically. McMullen's Theorem~5.1
\cite{mcmullen99} gives $K_n\to K$ strongly.

Write $M_n=\mathbb H^3/K_n$ and $M=\mathbb H^3/K$.
McMullen's Theorem~4.1 implies that $K_n$ is geometrically finite
for all sufficiently large $n$. Geometric finiteness passes across
a finite-index extension: the two groups have the same limit set
and convex hull. A fixed-radius neighbourhood of this hull has
finite quotient volume for $K_n$; the quotient volume downstairs
is divided by the finite index. Equivalently, the relevant quotient
map is a finite orbifold covering. Consequently $\Gamma_{\rho_n}^{a,b}$ is also
geometrically finite. Since $\rho_n$ lies on the boundary,
\zcref{lem:gf-boundary-accidental} supplies an accidental parabolic
in $\Gamma_{\rho_n}^{a,b}$. Choose a cusp of $M_n$ lying above
this accidental cusp.

Choose $\epsilon>0$ below the Margulis constant and small enough
that the $\epsilon$-thin part of $M$ contains no closed geodesic.
Use the convention
\[
 M_n^{<\epsilon}=\{z:\operatorname{inj}_{M_n}(z)<\epsilon\},
 \qquad
 C_\epsilon(M_n)=C(M_n)\setminus M_n^{<\epsilon},
\]
where $C(M_n)$ is the convex core. McMullen's Theorem~4.1 gives
strong convergence of these truncated cores. In particular, every
point of $C_\epsilon(M_n)$ has uniformly bounded distance from
the chosen basepoint of $M_n$.

The selected cusp of $M_n$ has rank one: $K_n\cong N$ is free
and therefore contains no subgroup isomorphic to $\mathbb Z^2$.
Let $B_n$ generate its maximal cyclic parabolic subgroup. Let $p_n$ be the cusp's fixed point and choose
$q_n\in\Lambda(K_n)\setminus\{p_n\}$. The geodesic joining
$p_n$ to $q_n$ lies in the convex hull and crosses the horosphere
bounding this $\epsilon$-thin cusp. Choose the intersection
point on that horosphere. The projection of this point
belongs to $C_\epsilon(M_n)$. By changing the lift, equivalently
conjugating $B_n$ by an element of $K_n$, we can choose such a
point $y_n\in\mathbb H^3$ in a fixed compact set.

Below the Margulis threshold the cusp thin component is the
quotient of a horoball by its maximal cyclic parabolic subgroup.
Its boundary horosphere is defined by injectivity radius
$\epsilon$. In a rank-one cusp the shortest nontrivial
displacement is that of a primitive generator or its inverse.
Consequently
\[
 d(y_n,B_ny_n)=2\epsilon.
\]

Fix $o_0\in\mathbb H^3$. Since the $y_n$ remain in a compact
set, the triangle inequality bounds
$d(o_0,B_no_0)$ uniformly. Properness of the isometry-group action
therefore gives a subsequence for which $B_n\to B$ and $y_n\to y$.
The equality above gives $d(y,By)=2\epsilon$, so $B\neq1$.
Each $B_n$ is parabolic, and a nonidentity limit of parabolics
has trace square four and is parabolic. Geometric convergence
gives $B\in K$.

Write $B_n=\psi_{\rho_n}(w_n)$, with $w_n\in N$.
McMullen's Lemma~4.5, applied to the isomorphisms
$\psi_{\rho_n}\circ\psi_x^{-1}:K\to K_n$, shows that the
$w_n$ cannot escape every finite subset of $N$. After passing to
a subsequence, $w_n=w$ is fixed, and $B=\psi_x(w)$.

By \zcref{cor:cusp-groups}, the word $w$ is conjugate in $G$ to a
nonzero power of $W$ or of an inherited parabolic generator.
The first case is impossible: Corollary~\ref{cor:squared-length}
makes $W$ loxodromic at every sufficiently close
$\rho_n\neq x$ on the slice closure, whereas $B_n$ is parabolic.

In the second case $B_n$ belongs to an inherited cusp. This
contradicts the choice of a cusp above an accidental cusp.
To justify the descent even in the presence of torsion downstairs,
let $v_n\in G$ represent the chosen accidental parabolic, after
making the same conjugation as for the lifted cusp, and put
$d=[G:N]$. Then $v_n^d\in N$. Its image fixes the same cusp
as $B_n$, so for some nonzero integer $e_n$,
\[
 \psi_{\rho_n}(v_n^d)=B_n^{e_n}
                    =\psi_{\rho_n}(w^{e_n}).
\]
Faithfulness gives $v_n^d=w^{e_n}$. If $w$ belongs to a conjugate
$P$ of an inherited infinite cyclic factor, then
$v_n^d\in P\setminus\{1\}$. Such a factor conjugate is
root-closed: if a nonzero power of an element belongs nontrivially
to $P$, then the element belongs to $P$ itself. This follows
from the free-product normal form, or from the action on the
Bass--Serre tree. Hence $v_n\in P$, contradicting the choice
of an accidental parabolic. Both possibilities are excluded,
proving the upper bound.
\end{proof}

\begin{thm}\label{thm:cusp-length-domain}
Let $3\leq a\leq b\leq\infty$ and let $x=x^{a,b}(p/q)$ with $p/q\in(0,1)$
reduced.  Let $E$ be the image of $\mc R^{a,b}\inter B(x,\delta)$ under the function $\lambda_x$ of
\zcref{cor:squared-length}, let $D_r$, $D_R$ and $B_\varepsilon$ be the discs defined before \eqref{eq:two-disc}, and
let $\varrho$ be as in \zcref{cor:height-lower}.  For every $R>2\pi/(\sqrt3 \varrho^2)$ there are $r\in(0,R)$ and
$\varepsilon>0$ such that \eqref{eq:two-disc} holds.  The number $2\pi/(\sqrt3 \varrho^2)$
depends only on $a$, $b$ and the parity of $q$ and is at most $32\pi/\sqrt3$, while $r$ and $\varepsilon$
depend on $p/q$.
\end{thm}
\begin{proof}
Put $m_0=\sqrt3 \varrho^2/2$ and fix $R>\pi/m_0$.
Choose $\eta\in(0,1)$ so small that
$m=(1-\eta)^2m_0>\pi/R$. By
\zcref{cor:height-lower}, the height is at least $m$ whenever
$\abs{\lambda_x}<\varepsilon_0(\eta)$. Shrink the parameter
neighbourhood so that this holds on
$\overline{\mc R^{a,b}}\cap B(x,\delta')\setminus\{x\}$;
this is possible because $\abs{\lambda_x}=\abs{u}^{1/2}$ and $u(x)=0$.
Shrink once more so that \zcref{lem:height-upper} bounds the
height on the boundary by some $M$; increase $M$ if necessary
so that $M\geq m$.

Take $m'=\pi/R$ and choose $M'>M$. Then
$0<m'<m\leq M<M'$.
Lemma~\ref{lem:height-reduction} gives \eqref{eq:two-disc}
with inner radius $r=\pi/M'$ and outer radius $R$.
Finally $\varrho\geq1/4$ implies
$\pi/m_0=2\pi/(\sqrt3 \varrho^2)\leq32\pi/\sqrt3$.
\end{proof}

\begin{cor}\label{cor:cusp-shape}
Let $x=x^{a,b}(p/q)$ be a selected non-real cusp, and put
$\zeta=-F'(x)(\rho-x)=X+iY$.  There are positive constants
$k_-<k_+$ and $\delta'>0$ such that, for $0<\abs{\zeta}<\delta'$,
\[
 \begin{aligned}
 X>0,\quad Y^2<k_-X^3
   & \Longrightarrow \rho\notin\overline{\mc R^{a,b}},\\
 X\leq0\quad\hbox{or}\quad Y^2>k_+X^3
   & \Longrightarrow \rho\in\mc R^{a,b}.
 \end{aligned}
\]
Within $0<\abs{\zeta}<\delta'$ the boundary lies in the two regions
$X>0$, $k_-X^3\leq Y^2\leq k_+X^3$, and meets both regions at every
sufficiently small positive value of $X$.
\end{cor}
\begin{proof}
\zcref{thm:cusp-length-domain,lem:two-disc-cusp}.
\end{proof}
This is a two-sided comparison with the model cusps $Y^2=kX^3$, not an
equation for the boundary;  in particular no claim is made that the two
arms of $\partial\mc R^{a,b}$ at $x$ are real analytic.

\begin{cor}\label{prp:cusp-tangent}
At a selected non-real cusp $x$, put $A_x=1/F'(x)$.  Then
\[
 \frac{\rho-x}{\abs{\rho-x}}\longrightarrow-\frac{A_x}{\abs{A_x}}
 \qquad
 (\rho\in\partial\mc R^{a,b}\setminus\{x\},\ \rho\to x).
\]
If $\partial\mc R^{a,b}$ is a Jordan curve, then the two local boundary arcs at $x$ occupy the two different horns in
\zcref{cor:cusp-shape}.  Points on the pleating ray approaching $x$ have
limiting secant direction $A_x/\abs{A_x}$.
\end{cor}
\begin{proof}
For boundary points in either horn, $X>0$ and
$\abs{Y}/X\leq\sqrt{k_+X}\to0$.  Since
$\rho-x=-A_x(X+iY)$, normalization gives the claimed limit.
Suppose now that the boundary is a Jordan curve.
Choose sufficiently short parameter arcs on the two sides of $x$ in
that Jordan parametrisation.  Each arc, with $x$ removed, is connected
and lies in the union of the two disjoint horns, so lies in one horn.
Both horns contain boundary points arbitrarily close to $x$; hence the
two arcs occupy different horns.  Finally,
$\rho(t)-x=A_xt+O(t^2)$ for $t=\ell^2>0$ on the pleating ray, which
gives its secant direction.
\end{proof}

\begin{cor}\label{cor:not-quasicircle}
Let $3\leq a\leq b\leq\infty$. The set $\partial\mc R^{a,b}$ is not a quasicircle.
\end{cor}
\begin{proof}
Write $J=\partial\mc R^{a,b}$. A quasicircle is a Jordan curve, so we may assume that $J$ is a Jordan curve.
Fix a selected cusp $x$.
A quasicircle satisfies the bounded-turning condition: there is a
constant $C$ such that, for any distinct $z_1,z_2\in J$, the smaller
of the diameters of the two arcs joining $z_1$ to $z_2$ is at most
$C\abs{z_1-z_2}$.  This is the diameter formulation of Ahlfors' three-point
condition; see \cite[Chapter~IV]{ahlforsQC}.

For each sufficiently small $h>0$, choose boundary points $\rho_\pm$
with
\[
 \zeta(\rho_\pm)=h+iY_\pm,
 \qquad 0<\pm Y_\pm<2\sqrt{k_+} h^{3/2}.
\]
Their distance is at most $4\sqrt{k_+} h^{3/2}/\abs{F'(x)}$.
The arc joining them through $x$ has diameter at least
$h/\abs{F'(x)}$.  The other arc must leave $\{\abs{\zeta}<\delta'\}$:
otherwise it would join the two disjoint horns without passing
through $x$.  Since $\abs{\zeta(\rho_\pm)}\leq2h$ for small $h$, that arc
has diameter at least $(\delta'-2h)/\abs{F'(x)}$.
For $h<\delta'/3$, both arc diameters are therefore at least
$h/\abs{F'(x)}$.  Dividing by $\abs{\rho_+-\rho_-}$ gives a lower bound
$(4\sqrt{k_+h})^{-1}$, which tends to infinity.  Thus $J$ fails
bounded turning and is not a quasicircle.
\end{proof}

\begin{cor}[Geometric cusps for an order-two generator]\label{cor:order-two-cusp-shape}
Let $3\leq b\leq\infty$, let
$Q(\rho)=(\rho-2\sin(\pi/b))^2$, and let $\sigma$ be a
selected non-real cusp of $\mc R^{b,b}$ or its conjugate.
Every $\rho_0$ with $Q(\rho_0)=\sigma$ belongs to
$\partial\mc R^{2,b}$ and has the geometric $(2,3)$-cusp
estimates of \zcref{cor:cusp-shape}, in the local holomorphic
coordinate $\zeta(\rho)=-F_{b,b}'(\sigma)(Q(\rho)-\sigma)$, where $F_{b,b}=(\Phi^{b,b}_{p/q})^2-4$ and $p/q$ is the
slope of the cusp $\sigma$.  If $\Phi^{b,b}_{p/q}(\sigma)=-2$ is the
corresponding simple root, then
$\Phi^{b,b}_{p/q}(Q(\rho))+2$ has a simple zero at $\rho_0$.
In particular $\partial\mc R^{2,b}$ is not a quasicircle.
\end{cor}
\begin{proof}
By \zcref{prp:order-two-reduction},
$\mc R^{2,b}=Q^{-1}(\mc R^{b,b})$.
The critical point of $Q$ is $2\sin(\pi/b)$ and its critical value is
$0$.  Since the chosen cusp $\sigma$ is non-real, $\sigma\neq0$.
Thus every preimage $\rho_0$ satisfies $Q'(\rho_0)\neq0$, and $Q$
restricts to a biholomorphism between neighbourhoods of $\rho_0$ and
$\sigma$.  Within these neighbourhoods, $Q$ carries the slice,
its closure, and its boundary to their $(b,b)$ counterparts.
Consequently the coordinate
\[
 \zeta(\rho)=-F_{b,b}'(\sigma)\bigl(Q(\rho)-\sigma\bigr),
 \qquad F_{b,b}=(\Phi^{b,b}_{p/q})^2-4,
\]
pulls back all the horn inclusions and crossings of
\zcref{cor:cusp-shape}.  Also
\[
 \left.\frac{d}{d\rho}\Phi^{b,b}_{p/q}(Q(\rho))\right|_{\rho_0}
 = (\Phi^{b,b}_{p/q})'(\sigma)Q'(\rho_0)\neq0.
\]
After shrinking the neighbourhoods, $Q$ and its inverse are
Lipschitz.  The unbounded ratio of arc diameter to chord length
in \zcref{cor:not-quasicircle} therefore persists at $\rho_0$.
Hence $\partial\mc R^{2,b}$ is not a quasicircle.
\end{proof}

\section{Harmonic measure at a cusp}\label{sec:cusp-harmonic-measure}

Put
\[
 D=\{1/\rho:\rho\in\mc R^{a,b}\}\cup\{0\}.
\]
The slice contains a neighbourhood of infinity and its closure is
separated from $0$.  Thus inversion, with $\infty$ mapped to $0$,
gives a bounded simply connected domain $D$.

For a Borel set $E\subseteq\partial D$ and a point $o\in D$, write $\omega_o(E)$ for the harmonic measure of $E$ at
$o$: the value at $o$ of the Perron solution of the Dirichlet problem on $D$ with boundary values $1$ on $E$ and $0$
on $\partial D\setminus E$.  The point $o$ is called the \df{pole}.  Every boundary point of $D$ is regular for the
Dirichlet problem, because $\hat\C\setminus D$ is connected and contains more than one point; in particular, if $E$ is
relatively open in $\partial D$, then $\omega_z(E)\to1$ as $z\in D$ tends to a point of $E$.  For fixed $E$, the function
$z\mapsto\omega_z(E)$ is harmonic on $D$ and takes values in $[0,1]$.  See
\cite[Chapters~I--III]{garnettmarshall05}.

\begin{prp}[Harmonic measure of a cusp neighbourhood]
\label{prp:cusp-harmonic-measure}
Let $x=x^{a,b}(p/q)$ be a selected non-real cusp and let $\xi=1/x$.
For every $o\in D$ there are $c,C,r_0>0$ such that
\begin{displaymath}
 c\sqrt r \leq
 \omega_o\bigl(\partial D\inter B(\xi,r)\bigr)
  \leq C\sqrt r\qquad(0<r<r_0).
\end{displaymath}
The constants may depend on the cusp and the pole.
\end{prp}
\begin{proof}
The Beurling estimate for a simply connected domain gives
\[
 \omega_o\bigl(\partial D\cap B(\xi,r)\bigr)\leq C\sqrt r
\]
for sufficiently small $r$; see
\cite[Chapter~III, Theorem~9.2 and Corollary~9.3, p.~107]
{garnettmarshall05}.  We prove the lower bound.

On a neighbourhood of $\xi=1/x$, put
\[
 \zeta(z)=-F'(x)(1/z-x).
\]
Then $\zeta(\xi)=0$ and $\zeta'(\xi)=x^2F'(x)\neq0$.
Choose $t_0>0$ so small that this coordinate is defined on the
preimage of $B(0,t_0)$.  The positive real segment $[0,t_0)$ lies
outside $\zeta(D)$, by \zcref{cor:cusp-shape}.
For $0<t<t_0$ set
\[
 E_t=\{z\in\partial D:\abs{\zeta(z)}<t\},
 \qquad h_t(z)=\omega_z(E_t),
\]
where $E_t$ is taken in this coordinate neighbourhood.

The map $w=\sqrt{-\zeta/t}$ with $\Re w>0$ carries
$B(0,t)\setminus[0,t)$ onto the right half of the unit disc.
The harmonic measure of its semicircular boundary is
\[
 q(w)=\frac4\pi\Re(\arctan w).
\]
Indeed, $q=0$ on the imaginary diameter and $q=1$ on the open
semicircle.  For $\abs{w}\leq1/2$, integration of
$(\arctan w)'=(1+w^2)^{-1}$ gives
$0\leq q(w)\leq2\abs{w}$.
On each component of $\zeta(D)\cap B(0,t)$, comparison with this
function gives
\[
 1-h_t(z)\leq2\sqrt{\abs{\zeta(z)}/t}
 \qquad (\abs{\zeta(z)}\leq t/4).
\]
For the comparison, $h_t$ has boundary limit one at every
point of the relatively open boundary set $E_t$, because every point of $\partial D$ is regular. Thus $1-h_t$ has boundary limit zero there,
whereas $q$ is nonnegative;
on the artificial circular boundary, $q=1\geq1-h_t$.
The maximum principle proves the inequality.  In particular, with
an absolute $L\geq16$,
\begin{equation}\label{eq:cusp-local-hitting}
 h_t(z)\geq\tfrac12
 \qquad(z\in D,\ \abs{\zeta(z)}<t/L).
\end{equation}

Let $u$ be the squared-length coordinate and let
\[
 \psi(\lambda)=\frac1{u^{-1}(\lambda^2)}.
\]
Choose $r_*>0$ strictly smaller than the inner radius in
\zcref{thm:cusp-length-domain}, and also small enough that the entire
closed disc $\overline{D_{r_*}}$ lies in the coordinate neighbourhood.
Here $D_{r_*}=\{\abs{\lambda-r_*}<r_*\}$.  If
$\lambda\in\partial D_{r_*}\setminus\{0\}$, then
\[
 \Re\lambda=\frac{\abs{\lambda}^2}{2r_*}
   >\frac{\abs{\lambda}^2}{2r},
\]
where $r>r_*$ is the inner radius.  Thus
$\overline{D_{r_*}}\setminus\{0\}\subset D_r$, and
\[
 \psi(D_{r_*})\subset D,
 \qquad \psi(\partial D_{r_*}\setminus\{0\})\subset D.
\]
The map $\psi$ is conformal on $D_{r_*}$ because squaring is injective
on $\Re\lambda>0$.  Moreover, the normal form gives
\[
 \zeta(\psi(\lambda))=-\lambda^2+O(\lambda^4),
 \qquad \abs{\zeta(\psi(\lambda))}\leq C_2\abs{\lambda}^2.
\]

The function $h_t\circ\psi$ is bounded and harmonic on $D_{r_*}$,
and extends continuously to every point of its boundary except
possibly $0$.  By \eqref{eq:cusp-local-hitting}, its boundary values
are at least $1/2$ on the arc
\[
 I_t=\{\lambda\in\partial D_{r_*}:
             0<\abs{\lambda}<\sqrt{t/(LC_2)}\}.
\]
Writing $\lambda=r_*(1-e^{is})$ shows that the arclength of $I_t$
is comparable to $\sqrt t$.  The Poisson formula at the centre,
where harmonic measure on the circle is normalized arclength,
therefore gives
\[
 h_t(\psi(r_*))\geq
 \frac{\abs{I_t}}{4\pi r_*}\geq c_1\sqrt t.
\]
The exceptional boundary point $0$ has zero arclength and does not
affect this formula.  Harnack's inequality on a fixed compact path
in $D$ from $o$ to $\psi(r_*)$ yields
\[
 h_t(o)\geq c_2h_t(\psi(r_*))\geq c_3\sqrt t.
\]
The Harnack constant is independent of $t$; for this compact-set
form see \cite[Theorem~3.6]{axlerbourdonramey01}.

Finally, since $\zeta'(\xi)\neq0$, there are $d_1,d_2>0$ with
$d_1\abs{z-\xi}\leq\abs{\zeta(z)}\leq d_2\abs{z-\xi}$ near $\xi$.
In particular $E_{d_1r}\subseteq\partial D\cap B(\xi,r)$ for
small $r$.  Monotonicity of harmonic measure and the preceding
bound with $t=d_1r$ prove the required lower estimate.
\end{proof}

%% file: sections/09-quasigeodesics.tex
\chapter{Hyperbolic geometry of pleating rays}\label{sec:pleating-quasigeodesics}
Throughout this chapter $3\leq a\leq b\leq\infty$, unless explicitly stated otherwise, and $\Omega=\mc R^{a,b}$. In
the complete Poincar\'e metric of curvature $-1$, with distance $d_\Omega$ and arclength $\ell_\Omega$, we show
that rational pleating rays are quasigeodesics (\zcref{thm:rational-quasigeodesics}). We also give a conditional
proof that irrational pleating rays are quasigeodesics in \zcref{cor:irrational-quasigeodesics-conditional},
modulo a conjecture on uniformity of constants for the rational rays that we state in \zcref{conj:uniform-rational-quasigeodesics}.

\section{The Teichm\"uller metric and the hyperbolic metric}
\begin{prp}[Metric normalization]\label{prp:ray-metric-normalization}
  The quotient Teichm\"uller distance on $\Omega$ is
  $\tfrac12d_\Omega$, with the convention $d_T=\tfrac12\log K$.
  In particular the two metrics have the same geodesics and the same
  unparametrized quasigeodesics.
\end{prp}
\begin{proof}
  The conformal boundary is a four-marked sphere, with the prescribed cone
  orders or punctures. Its Teichm\"uller space is $\IH^2$, and its
  Teichm\"uller metric is the hyperbolic metric of curvature $-4$
  \cite{imayoshi_taniguchi}; see also \zcref{prp:qc-distance}.
  By \zcref{thm:one-deformation-space,prp:jordan-marking}, the marked
  Ahlfors--Bers covering identifies $\Omega$ with
  $\IH^2/\langle z\mapsto z+2\rangle$. Taking the infimum over deck
  transformations gives the assertion about quotient distances. Scaling
  both distance and arclength by the same constant preserves the asserted
  classes of curves.
\end{proof}

\begin{defn}[Quasigeodesic convention]\label{def:ray-quasigeodesic}
  A locally rectifiable embedded arc $\gamma\subset\Omega$ is a
  $(K,C)$-quasigeodesic if $K\geq1$, $C\geq0$, and every compact subarc
  with endpoints $p,q$ satisfies
  \begin{equation}\label{eq:ray-chord-arc}
    \ell_\Omega(\gamma[p,q])\leq Kd_\Omega(p,q)+C.
  \end{equation}
  For $C=0$ we also call this the $K$ chord--arc inequality. With
  hyperbolic arclength as parameter, \eqref{eq:ray-chord-arc} is equivalent
  to the usual quasigeodesic inequalities, after changing the additive
  constant by a factor $K$.
\end{defn}
Neither translation length nor normalized pleating length is asserted to be an arclength parameter.

\section{Directions and metric control at infinity}
Let $F:\mc U\to\Omega$ be the marked map of \zcref{prp:jordan-marking}, where $\mc U=\IH^2/\langle z\mapsto z+2\rangle$,
and write $F(z)=F_0(w)$ with $w=e^{\pi iz}$. Thus $F_0$ maps the disc biholomorphically onto $\Omega\union\{\infty\}$,
with $F_0(0)=\infty$.

\begin{prp}\label{prp:ray-angle-infinity}
  For $s=p/q\in(0,1)$ reduced, the hyperbolic geodesic joining the puncture
  at infinity to $x^{a,b}(s)=J(-s)$ is
  \[
    G_s=\{F(-s+iy):y>0\}.
  \]
  Both $G_s$ and $\ms P_s^+$ have asymptotic direction $e^{i\pi s}$ in the $\rho$-plane, and
  \[
    \sup\{d_\Omega(\rho,\rho'):\rho\in G_s,\ \rho'\in\ms P^+_s,\ \abs{w(\rho)}=\abs{w(\rho')}=r\}\longrightarrow0
    \qquad(r\to0).
  \]
\end{prp}
\begin{proof}
  The vertical line $\Re z=-s$ is a geodesic in $\IH^2$, and its projection
  is a distance-minimizing geodesic in $\mc U$: among translates of two
  points on that line, zero horizontal displacement minimizes the
  hyperbolic distance. Its finite endpoint maps to $J(-s)=x^{a,b}(s)$ by
  \zcref{cor:cusp-labels}. The simple pole of $F_0$ at zero gives
  \begin{equation}\label{eq:uniformization-at-infinity}
    F_0(w)=A_F/w+B_F+O(w),\qquad A_F>0.
  \end{equation}
  The sign of $A_F$ follows from the positive Fuchsian ray in
  \zcref{prp:jordan-marking}(3). Substitution yields
  \[
    F(-s+iy)=A_Fe^{\pi y}e^{i\pi s}+B_F+O(e^{-\pi y}).
  \]
  On the other hand \zcref{thm:pleating_ray_structure} selects, by Farey induction, the branch with
  $\rho\sim(-\Phi_s(\rho))^{1/q}e^{i\pi s}$. The polynomial leading term gives the possible directions; branch selection
  gives this particular one.

  In the punctured-disc coordinate the metric is
  \begin{equation}\label{eq:punctured-disc-ray-metric}
    ds_\Omega=\frac{\abs{dw}}{\abs{w}\log(1/\abs{w})}.
  \end{equation}
  On $\abs{w}=r$ an angular arc of size at most $\pi$ has length at most
  $\pi/\log(1/r)$, which tends to zero. The pleating ray meets each
  sufficiently small circle once (proof of \zcref{lem:ray-infinity-tail}, which does not use this proposition).
  This proves the last assertion.
\end{proof}

\begin{lem}\label{lem:ray-infinity-tail}
  Let $3\leq a\leq b\leq\infty$ and let $s\in(0,1)$ be rational. For every sufficiently small $r_\infty\in(0,1)$,
  depending on $a$, $b$ and $s$, there is a subarc of $\ms P_s^+$, the tail at infinity, which begins at a point of
  $\{\abs{w}=r_\infty\}$, tends to $\infty$ and lies in $\{\abs{w}\leq r_\infty\}$, with the following properties, where
  \[
    B(p)=\log\frac{\log(1/\abs{w(p)})}{\log(1/r_\infty)}.
  \]
  \begin{enumerate}
    \item The tail satisfies the $2$ chord--arc inequality.
    \item For every point $p$ of the tail, the length of the tail from its initial point to $p$ is at most $2B(p)$.
    \item For every $p\in\Omega$ with $\abs{w(p)}<r_\infty$, every path in $\Omega$ from $p$ to the complement of
          $\{\abs{w}<r_\infty\}$ has length at least $B(p)$.
  \end{enumerate}
\end{lem}
\begin{proof}
  Put $T=(-\Phi_s(\rho))^{1/q}>0$ on the selected branch. The inverse
  polynomial expansion at infinity is a convergent Laurent expansion
  \[
    \rho(T)=e^{i\pi s}T+b_s+O(T^{-1}).
  \]
  Together with \eqref{eq:uniformization-at-infinity} this gives, for $t=T^{-1}\downarrow0$, $w(t)=A_Fe^{-i\pi s}t+O(t^2)$,
  with the differentiated expansion. Consequently $r=\abs{w}$ is strictly monotone and $\abs{dw}\leq2\abs{dr}$ on a sufficiently
  short terminal interval. By \eqref{eq:punctured-disc-ray-metric}, its subarc length is at most twice the change in
  $\log\log(1/r)$. On every path in the punctured disc,
  \[
    \abs{d\log\log(1/\abs{w})}\leq ds_\Omega.
  \]
  Taking infima over paths proves the chord--arc and escape estimates.
\end{proof}

\begin{nrem}[Symmetry geodesics]\label{rem:ray-symmetry-geodesics}
  The real Fuchsian rays are exact geodesics by
  \zcref{prp:jordan-marking}(3). The involution $\rho\mapsto c-\bar\rho$
  of \zcref{cor:slice-symmetries} fixes the line $\Re\rho=c/2$ and preserves
  the slope-$1/2$ ray. The unique point of that ray at each trace value is
  fixed, so the ray lies on this line. In the marked coordinate it is the
  image of $\Re z\equiv-1/2$ for the upper ray, and hence is also an exact
  geodesic. These examples use symmetry throughout the ray; matching
  directions at infinity alone does not prove exact geodesicity.
\end{nrem}

\section{Metric control at the finite cusp}
The horn in \zcref{cor:cusp-shape} is an excluded region, not a thin channel through which the pleating ray travels. In
the normalized coordinate $\zeta=-F_s'(x)(\rho-x)$ it points towards the positive real axis, whereas the ray satisfies
$\zeta=-\ell^2+O(\ell^4)$. Thus a fixed angular sector about the negative real axis lies inside the slice near the
terminal ray.

\begin{lem}\label{lem:ray-finite-tail}
  Let $3\leq a\leq b\leq\infty$, let $s\in(0,1)$ be a reduced rational and let $x=x^{a,b}(s)$. There is a
  M\"obius coordinate $z$ with $z(x)=0$ such that for every sufficiently small $r_0>0$, depending on $a$, $b$ and $s$,
  there is a subarc of $\ms P_s^+$, the tail at $x$, which begins at a point of $\{\abs{z}=r_0\}$, tends to $x$ and
  lies in $\{\abs{z}\leq r_0\}$, with the following properties, where
  \[
    A(p)=\tfrac12\log(r_0/\abs{z(p)}).
  \]
  \begin{enumerate}
    \item The tail satisfies the $32$ chord--arc inequality.
    \item For every point $p$ of the tail, the length of the tail from its initial point to $p$ is at most $32A(p)$.
    \item For every $p\in\Omega$ with $0<\abs{z(p)}<r_0$, every path in $\Omega$ from $p$ to the complement of
          $\{\abs{z}<r_0\}$ has length at least $A(p)$.
  \end{enumerate}
\end{lem}
\begin{proof}
  Choose another boundary point and send it to infinity by a M\"obius
  map, sending $x$ to zero. By \zcref{thm:one-deformation-space}, the image $D$
  of the completed slice is a simply connected plane domain. The image
  of $\Omega$ is $D\setminus\{a_0\}$, where $a_0\neq0$ is the image of
  the original puncture. We use the same notation for the transported
  hyperbolic density.

  The horn inclusion of \zcref{cor:cusp-shape} supplies a half-disc on the side opposite the horn in the $\zeta$
  coordinate. The analytic normal form and its derivative in \zcref{cor:squared-length}, followed by the M\"obius change,
  give $z(t)=v t+O(t^2)$, $z'(t)=v+O(t)$, $v\neq0$, with $t=\ell^2$. Since the limiting ray direction is in the middle of
  that half-disc, shrinking the tail gives
  \begin{equation}\label{eq:ray-interior-discs}
    B(z,\abs{z}/4)\subset D\setminus\{a_0\},\qquad
    \abs{dz}\leq2 \abs{d\abs{z}},
  \end{equation}
  and $\abs{z}$ is strictly monotone. The fixed fraction $1/4$ absorbs the
  distortion of the local coordinate changes; their derivatives are
  non-zero.

  For curvature $-1$, Koebe's quarter theorem and monotonicity of hyperbolic density give, throughout
  $D\setminus\{a_0\}$,
  \begin{equation}\label{eq:ray-koebe-lower}
    h_\Omega(z)\geq h_D(z)
    \geq\frac{1}{2\operatorname{dist}(z,\partial D)}
    \geq\frac{1}{2\abs{z}}.
  \end{equation}
  For completeness, if a Riemann map from the disc to $D$ takes zero to
  $z$ and has derivative of modulus $R$, Koebe gives
  $R\leq4\operatorname{dist}(z,\partial D)$, while $h_D(z)=2/R$.
  The last inequality uses $0\in\partial D$.
  On the tail, comparison with the disk in
  \eqref{eq:ray-interior-discs} also gives $h_\Omega(z)\leq8/\abs{z}$.
  For tail endpoints with $r_1>r_2$, these estimates imply
  \[
    \ell_\Omega(\gamma[p,q])\leq16\log(r_1/r_2),\qquad
    d_\Omega(p,q)\geq\tfrac12\log(r_1/r_2).
  \]
  The distance lower bound holds for all joining paths, not just paths remaining near the cusp, since
  \eqref{eq:ray-koebe-lower} is global. Integrating the same lower bound up to the first exit from $\abs{z}<r_0$ proves the
  escape estimate and the stated bound in terms of $A(p)$.
\end{proof}

\section{Rational quasigeodesics and the uniformity question}
\begin{thm}
  \label{thm:rational-quasigeodesics}
  For $3\leq a\leq b\leq\infty$ and every rational slope $s\in(0,1)$,
  there is $C_s<\infty$ such that
  \[
    \ell_\Omega(\ms P_s^+[p,q])\leq32d_\Omega(p,q)+C_s
    \quad(p,q\in\ms P_s^+).
  \]
  The same holds for the conjugate ray; the two real rays are geodesics.
\end{thm}
\begin{proof}
  By \zcref{thm:pleating_ray_structure} the ray is a properly embedded
  real-analytic arc with non-vanishing tangent, with ends $x(s)$ and
  $\infty$. Choose terminal tails as in
  \zcref{lem:ray-finite-tail,lem:ray-infinity-tail}. Shrink their ambient
  neighbourhoods $V_0=\{\abs{z}<r_0\}\cap\Omega$ and
  $V_\infty=\{\abs{w}<r_\infty\}$ so that their closures are disjoint in
  $\Omega$ and the ray meets each neighbourhood only in the corresponding
  tail. This is possible by the endpoint limits, properness, and radial
  monotonicity on each tail. The intervening subarc $M$ is compact in
  $\Omega$ and has finite hyperbolic length $C_s=\ell_\Omega(M)$.

  For two points on the same tail use its chord--arc estimate. For a point $p$ on the finite tail and $q\in M$, any path
  from $p$ to $q$ must exit $V_0$, so $d_\Omega(p,q)\geq A(p)$; the ray subarc has length at most $32A(p)+C_s$. The
  analogous assertion on the infinite tail uses $B$ and the bound $2B(q)$. For points on opposite tails, any joining path
  first leaves one neighbourhood and eventually enters the other. The initial and final portions are disjoint and the
  escape estimates give
  \[
    d_\Omega(p,q)\geq A(p)+B(q),\qquad
    \ell_\Omega(\ms P_s^+[p,q])
    \leq32A(p)+C_s+2B(q).
  \]
  Finally, if both points belong to $M$, their subarc length is at most $C_s$. These cases prove the assertion.
  Conjugation is an isometry; the real-ray assertion is \zcref{rem:ray-symmetry-geodesics}.
\end{proof}
No Ending Lamination Theorem is used in the proof. The multiplicative constant $32$ is universal. The additive constant $C_s$
is the hyperbolic length of the part of the ray between the two tails; no bound for $C_s$ which is uniform in $s$ is
known (\zcref{conj:uniform-rational-quasigeodesics}).
For $a=b=\infty$ this proves a conjecture of the authors which we stated in~\cite[Conjecture~5.5]{ems22M}, with the convention of~\eqref{eq:ray-chord-arc}.

There is also a shorter route in the parabolic case. Our inverse-branch neighbourhood theorem~\cite{ems21} already
supplies an included sector at each rational endpoint. Indeed, a Puiseux coordinate for the selected inverse of the
trace polynomial maps a half-disc in $\{\Re z<-2\}$ to such a sector, with the ray in its interior. The density
comparison of \zcref{lem:ray-finite-tail} then proves the terminal chord--arc estimate, even without first knowing that
the root is simple. We give the argument for all the prescribed orders and retain the universal terminal constant.

\begin{cor}\label{cor:rational-geodesic-tracking}
  For each rational slope $s\in(0,1)$ the pleating ray $\ms P^+_s$ and $G_s$ have finite
  hyperbolic Hausdorff distance, with a bound that may depend on $s$.
  There is a constant $H$, independent of $a$, $b$ and $s$, such that
  \[
    d_{\mathrm{Haus}}(\ms T_s,\ms G_s)\leq H,
  \]
  where $\ms T_s$ is a terminal tail of $\ms P^+_s$ at the finite cusp as in \zcref{lem:ray-finite-tail}, $\ms G_s$ is
  the projection of the geodesic ray in $\IH^2$ from the initial point of a lift
  of $\ms T_s$ to the ideal endpoint of that lift, and
  $d_{\mathrm{Haus}}$ is the Hausdorff distance for $d_\Omega$.
\end{cor}
\begin{proof}
  Lift the ray to $\IH^2$. Its arclength is unchanged, and quotient
  distance is at most the distance between the chosen lifts. Thus the
  lift is a quasigeodesic with the same constants. Its endpoints are
  $\infty$ and a lift of $-s$, by \zcref{cor:cusp-labels} and the expansion
  at infinity. Quasigeodesic stability in $\IH^2$
  \cite[III.H, Theorem~1.7]{bridson_haefliger} gives tracking of the
  geodesic between these endpoints; projection gives the first assertion.
  Apply the ray version of the same result to the $(32,0)$ terminal tail
  for the second. This latter comparison geodesic starts at the cutoff
  point; it is not asserted to be the entire canonical geodesic $G_s$.
\end{proof}

\begin{figure}
  \centering
  \includegraphics[width=\textwidth]{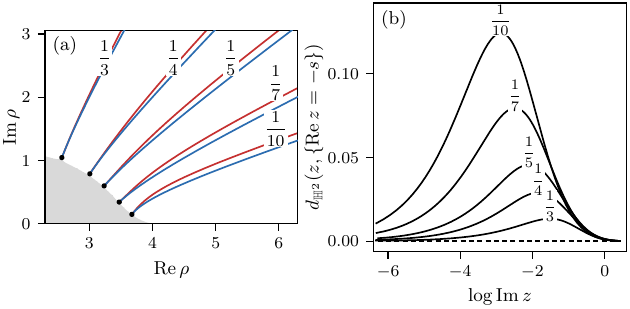}
  \caption{Pleating rays and geodesics in $\mc R^{3,3}$, computed numerically. (a) The rays $\ms P^+_s$ (blue) and the
    geodesics $G_s$ of \zcref{prp:ray-angle-infinity} (red) for $s=\frac13,\frac14,\frac15,\frac17,\frac1{10}$; the
    complement of the slice is grey. (b) The hyperbolic distance from the point $z$ of the lift of $\ms P^+_s$ to
    $\IH^2$ which ends at $-s$ to the geodesic $\{\Re z=-s\}$, as a function of $\log\Im z$, for the same values of
    $s$. For $s=\frac12$ the distance is zero (dashed), in accordance with
    \zcref{rem:ray-symmetry-geodesics}.\label{fig:rays_geodesics}}
\end{figure}

Some rational pleating rays and the corresponding geodesics are compared in \zcref{fig:rays_geodesics}.

\section{What passes to irrational rays}\label{sec:qd_irr}
\begin{lem}\label{lem:quasigeodesic-arc-limit}
  Suppose parametrized embedded arcs $\gamma_n:I\to\Omega$ converge
  uniformly on compact parameter intervals to an embedded arc $\gamma$.
  If every $\gamma_n$ satisfies \eqref{eq:ray-chord-arc} with common
  constants $K,C$, then so does $\gamma$.
\end{lem}
\begin{proof}
  For $u<v$ in $I$, continuity of distance and lower semicontinuity of
  metric length under uniform convergence give
  \[
    \ell_\Omega(\gamma|_{[u,v]})
    \leq\liminf_n\ell_\Omega(\gamma_n|_{[u,v]})
    \leq Kd_\Omega(\gamma(u),\gamma(v))+C.
  \]
  Lower semicontinuity follows directly by taking any finite partition of $[u,v]$, passing to the limit in its distance
  sum, and then taking the supremum over partitions. In particular the limiting arc is locally rectifiable; derivative
  convergence is not required.
\end{proof}

\begin{problem}[Uniform cusp height]\label{prob:cusp-uniform}
For an order pair with at least one finite order, does there exist
$M=M(a,b)<\infty$ such that, at every selected non-real cusp
$x=x^{a,b}(p/q)$,
\[
  \Im\frac{2\pi i}{\lambda_x(\rho)}\leq M
  \qquad
  (\rho\in\partial\mc R^{a,b}\inter B(x,\delta_x),\ \rho\neq x)
\]
for some $\delta_x>0$?
\end{problem}
Together with \zcref{cor:height-lower}, this would make both tangent-disc
radii in \zcref{thm:cusp-length-domain} independent of the slope; the
neighbourhood size may still depend on it.  The model theory for the
parabolic Riley slice \autocite{ohshika10} provides the comparison
case.  The fixed-cusp compactness argument above gives no such
uniform bound.

\begin{conjecture}[Uniform rational quasigeodesics]
  \label{conj:uniform-rational-quasigeodesics}
  For every fixed pair $(a,b)$ there exist $K\geq1$ and $C\geq0$ such
  that every rational pleating ray satisfies
  \[
    \ell_{\mc R^{a,b}}(\gamma[p,q])
    \leq Kd_{\mc R^{a,b}}(p,q)+C
    \qquad(p,q\in\gamma).
  \]
\end{conjecture}
The metric has curvature $-1$, and the convention is
\zcref{def:ray-quasigeodesic}.  The endpoint estimates already have
universal multiplicative constants; the question is control of the
intervening arcs.  Uniform bounds would pass to irrational rays by
\zcref{cor:irrational-quasigeodesics-conditional}.

\begin{cor}[Conditional irrational quasigeodesicity]
  \label{cor:irrational-quasigeodesics-conditional}
  For $3\leq a\leq b\leq\infty$, \zcref{conj:uniform-rational-quasigeodesics}
  implies that for every irrational $\lambda\in(0,1)$ the arcs $\ms P^+_\lambda$ and $j(\ms P^+_\lambda)$ satisfy
  \eqref{eq:ray-chord-arc} with the constants $K,C$ of the conjecture. The same conclusion holds for a given irrational
  $\lambda$ if the rays $\ms P^+_{s_n}$ of a sequence of rational slopes $s_n\to\lambda$ satisfy
  \eqref{eq:ray-chord-arc} with common constants $K,C$.
\end{cor}
\begin{proof}
  Write
  $\gamma_s(t)=\Pi^{-1}(s,t)$, $t>0$, using
  \zcref{prp:coordinate_system}. Continuity of $\Pi^{-1}$ on a compact
  rectangle about $\{\lambda\}\times[u,v]$ gives uniform convergence of
  $\gamma_{s_n}$ to $\gamma_\lambda$ on every $[u,v]\subset(0,\infty)$.
  Apply \zcref{lem:quasigeodesic-arc-limit}. Conjugation is an isometry of $\Omega$, which gives the statement for
  $j(\ms P^+_\lambda)$.
\end{proof}